%% file: main.tex
\documentclass[11pt]{article}

\usepackage[numbers]{natbib}
\usepackage{amsmath}
\usepackage{amssymb}
\usepackage{amsthm}
\usepackage{xcolor}
\usepackage{array}
\usepackage{booktabs}
\usepackage{tabularx}
\usepackage{longtable}
\usepackage{hyperref}
\usepackage{enumitem}\usepackage[margin=1in]{geometry}

\hypersetup{colorlinks=true,citecolor=blue,linkcolor=blue,urlcolor=blue,hypertexnames=false}
\allowdisplaybreaks

\input{_0_vars}

\input{_1_maths}

\theoremstyle{plain}
\newtheorem{theorem}{Theorem}[section]
\newtheorem{lemma}[theorem]{Lemma}

\theoremstyle{definition}
\newtheorem{definition}[theorem]{Definition}

\begin{document}

\date{December 1, 2026}
\title{\paperTitle}
\author{\paperAuthor}
\maketitle

\begin{abstract}
\input{00_abstract}
\end{abstract}
\newpage
\tableofcontents
\newpage

\input{_2_body}

\bibliographystyle{alpha}
\bibliography{ref}

\appendix

\input{_3_app}
\input{99_llm_disclaimer}
\end{document}

%% file: _0_vars.tex
\newcommand{\paperTitle}{Bounded Gaps Between Primes: An Upper Bound of 176}
\newcommand{\paperAuthor}{Zhao Song\thanks{\texttt{magic.linuxkde@gmail.com}. The authors would like to thank Josh Alman, Brayden Letwin, Victor Reis, Eleanor M. Song, and Lichen Zhang for helpful discussions.} \and Song Yue}

%% file: _1_maths.tex
\DeclareMathOperator{\tr}{tr}
\newcommand{\E}{\mathbb E}

\renewcommand{\d}{\mathrm{d}}

%% file: 00_abstract.tex
Let $p_n$ denote the $n$th prime and define $H_1:=\liminf_{n\to\infty}(p_{n+1}-p_n)$.
Zhang~\cite{zha14} proved $H_1<7\times 10^7$.
Polymath8a~\cite{pol14} lowered the upper bound to $4680$, Maynard~\cite{may15} to $600$, and Polymath8b~\cite{polb14} to $246$.
Stadlmann~\cite{sta26} obtained $240$, and Song and Yue~\cite{sy26} obtained $236$.
Axiom~\cite{axi26} reported $212$, OpenAI~\cite{oai26} reported $186$, and Sharifi~\cite{g26} reported $182$.
In this paper we prove $H_1\le176$, so infinitely many pairs of consecutive primes differ by at most $176$.

%% file: _2_body.tex
\input{01_intro}
\input{03_tech}
\input{10_preli} 
\input{40_proof}

\input{50_proof}

\input{60_proof}

\input{70_proof}

\input{80_proof}

%% file: 01_intro.tex
\section{Introduction}
\label{sec:introduction}

How short can an interval be and still contain two primes arbitrarily
far out on the number line? If $p_n$ denotes the $n$-th prime, the
least such length is
\[
H_1:=\liminf_{n\to\infty}(p_{n+1}-p_n).
\]
The twin-prime conjecture predicts that infinitely many pairs of primes
differ by two, or equivalently that $H_1=2$. It is a special case of
the prime-tuple conjecture of Hardy and Littlewood~\cite{hl23}, which
predicts infinitely many simultaneous prime values for every fixed
collection of shifts with no local congruence obstruction. The
bounded-gap theorem establishes that $H_1$ is finite. To bound $H_1$
explicitly, sieve methods use the distribution of primes in arithmetic
progressions to detect two primes in translates of a fixed set of shifts.

We first relate the length of a prime gap to the number of shifts in an admissible tuple, then trace how successive sieve bounds reduced the number of shifts. Section~\ref{sec:intro:our:result} states our bound.

A finite set $\mathcal H:=\{h_1,\ldots,h_k\}$ of distinct integers is
\emph{admissible} if its reductions modulo every prime omit at least
one residue class. Its diameter is
$\operatorname{diam}(\mathcal H):=\max_i h_i-\min_i h_i$. For $k\ge2$,
let $D(k)$ be the minimum diameter of an admissible $k$-tuple.
Following Polymath~\cite{polb14}, $\operatorname{DHL}[k,2]$ denotes
the assertion that every admissible $k$-tuple has infinitely many
translates containing at least two primes. Two primes in such a
translate enclose a pair of consecutive primes whose gap is at most
$\operatorname{diam}(\mathcal H)$. Taking a tuple of minimum diameter
gives
\[
\operatorname{DHL}[k,2]\quad\Longrightarrow\quad H_1\le D(k).
\]
Thus the number of shifts required by the sieve determines which tuple
diameter gives the gap bound. Section~\ref{sec:prelim:admissible:tuple:diameters}
describes how to compute $D(k)$.

Goldston, Pintz, and Y{\i}ld{\i}r{\i}m~\cite{gpy09} proved
\[
\liminf_{n\to\infty}\frac{p_{n+1}-p_n}{\log p_n}=0.
\]
Thus some consecutive prime gaps are arbitrarily small compared with the
average spacing $\log p_n$. To bound the gap itself, their sieve would
suffice if the primes had a level of distribution greater than $1/2$.
Zhang~\cite{zha14} obtained the needed gain beyond $1/2$ for squarefree
moduli composed of small prime factors and proved $H_1<7\times10^7$.
Polymath8a~\cite{pol14} sharpened these distribution estimates and
refined the sieve, bringing the bound down to $4680$.

Maynard~\cite{may15} used the classical Bombieri--Vinogradov theorem~\cite{bom65,vin65}
to obtain bounded gaps. His multidimensional Selberg sieve,
independently developed by Tao, assigns a separate divisor variable to
each shift. Optimizing the weight in these variables gave $H_1\le600$.
The same method gives bounded intervals containing any prescribed
number of primes infinitely often. Polymath8b~\cite{polb14} enlarged
the region on which the sieve weights could be supported and showed
that every admissible $50$-tuple has infinitely many translates
containing two primes. An admissible $50$-tuple of diameter $246$ then gave
$H_1\le246$.

Could stronger distribution estimates reduce the number of shifts
further? Expanding the square in the sieve weight pairs two tuples of
divisors. Their least common multiples determine the moduli for which
the sieve needs estimates for primes in arithmetic progressions.
Stadlmann~\cite{sta26} combined the Bombieri--Vinogradov theorem with
stronger estimates for smooth moduli~\cite{sta25}. This enlarged the
range of divisor tuples and gave $H_1\le240$ with $49$ shifts.
Song and Yue~\cite{sy26} changed the size restrictions on the larger
divisor coordinates and constructed a weight for $48$ shifts, giving
$H_1\le236$. Axiom~\cite{axi26} used the individual ranges
of divisor sizes in the distribution estimates to choose a weight for
$45$ shifts and obtained $H_1\le212$.

OpenAI~\cite{oai26} imposed complementary conditions on the paired
divisor tuples so that their combined modulus had the required
factorizations. The resulting sieve detected two primes with $40$
shifts and gave $H_1\le186$. The fixed-profile argument posted by
Sharifi~\cite{g26} combined new Type~II and Type~III estimates with a
sieve weight in $39$ variables to obtain $H_1\le182$.
Can the sieve guarantee two primes in infinitely many translates of
every admissible set of $38$ shifts?

\subsection{Our result}
\label{sec:intro:our:result}

We state our result as follows.

\begin{theorem}[Informal version of Theorem~\ref{thm:hereditary:two:primes}]
\label{thm:intro:hereditary:two:primes}
We have $H_1\le176$.
\end{theorem}

This improves the previous best upper bound for $H_1$ from $182$ in~\cite{g26} to $176$.

\begin{table}[!ht]
\centering
\caption{Upper bounds for $H_1$ by year of announcement.}
\begin{tabular}{|c|l|l|r|}
\hline
\textbf{Year} & \textbf{Authors} & \textbf{Reference} & \textbf{$H_1\leq$}\\
\hline
2013 & Zhang & \cite{zha14} & $7\times 10^7$\\
2013 & Polymath8a & \cite{pol14} & $4680$\\
2013 & Maynard & \cite{may15} & $600$\\
2014 & Polymath8b & \cite{polb14} & $246$\\
2026 & Stadlmann & \cite{sta26} & $240$\\
2026 & Song and Yue & \cite{sy26} & $236$\\
2026 & Axiom & \cite{axi26} & $212$\\
2026 & OpenAI & \cite{oai26} & $186$\\
2026 & Sharifi & \cite{g26} & $182$\\
\hline
2026 & This paper & Theorem~\ref{thm:intro:hereditary:two:primes} & $176$\\
\hline
\end{tabular}
\end{table}

\paragraph{Organization.}
In Section~\ref{sec:technical_overview}, we introduce earlier approaches to bounded gaps between primes, including those of Zhang, Maynard, Stadlmann, Song and Yue, Axiom, and OpenAI.
Section~\ref{sec:sieve-preliminaries} introduces the distribution estimates and sieve weights.
Section~\ref{sec:prime-quotient-and-gap-bound} deduces the gap bound from the prime quotient.
Section~\ref{sec:signed-sieve-pairings-and-support-restoration} develops the signed sieve pairings.
Section~\ref{sec:actual38_restoration} evaluates the norm of the chosen profile and the forms obtained by erasing one coordinate.
Section~\ref{sec:arithmetic-support-projection-loss} bounds the loss from restricting the profile to its arithmetic support.
Section~\ref{sec:retained-five-prime-distribution} treats the distribution of the retained five-prime terms.
Appendix~\ref{sec:typeiii_expanded} gives the finite-field Fourier bounds for the four-cycle.
Appendix~\ref{arc:section} uses harmonic measure to transfer the sieve pairings to arithmetic progressions.
Appendix~\ref{app:38-trial-data} gives the kernel bounds and support covers for the three trial weights.
Appendix~\ref{app:hereditary_integrals} bounds the physical integrals used to compare the prime numerator and the denominator for the hereditary weight.

%% file: 03_tech.tex
\section{Technique overview}
\label{sec:technical_overview}

Section~\ref{sec:zhang_distribution} explains how Zhang uses the distribution of primes on smooth moduli to obtain bounded gaps.
Section~\ref{sec:maynard_sieve} introduces Maynard's sieve weight, which assigns a separate divisor variable to each shift.
Section~\ref{sec:stadlmann_support} describes how Stadlmann enlarges the support of the sieve weight by controlling its large divisor coordinates.
Section~\ref{sec:song_yue_48} explains how Song and Yue choose a single cap on the product of the large divisors for a sieve with $48$ shifts.
Section~\ref{sec:axiom_refinement} describes how Axiom matches the allowed divisor sizes to the factorizations required by its distribution estimates.
Section~\ref{sec:openai_refinement} explains how OpenAI uses a second inner divisor sum to recover part of a discarded square.
Section~\ref{sec:overview:38-comparison} shows how we compare the prime sum with the ordinary sieve sum on the same weight for $38$ shifts.

\subsection{Zhang's approach}
\label{sec:zhang_distribution}

\phantomsection\label{step:zhang:positivity}\hspace*{\parindent}\textbf{Step 1 Set the positivity target.}
Fix an admissible tuple $\mathcal H:=\{h_1,\ldots,h_{k_0}\}$. To detect two primes in a translate, Zhang~\cite[Eqs.~(2.1)--(2.3)]{zha14} uses a nonnegative weight $w_Z(n)$. Let $S_1$ be its sum over $X\le n<2X$. To form $S_2$, multiply each $w_Z(n)$ by the sum of $\log(n+h_i)$ over the prime entries of $n+\mathcal H$. The aim is to prove
\begin{equation}
S_2>(\log 3X)S_1.\label{eq:overview:zhang:positivity}
\end{equation}
For sufficiently large $X$, every $n+h_i$ is below $3X$. If every translate contained at most one prime, then $S_2\le(\log 3X)S_1$. Thus Eq.~\eqref{eq:overview:zhang:positivity} forces two primes in a single translate.

\phantomsection\label{step:zhang:support}\textbf{Step 2 Restrict to smooth divisors.}
To make the GPY main term in $S_2-(\log 3X)S_1$ positive, Zhang takes the divisor cutoff $D:=X^{1/4+\varpi}$ with $\varpi:=1/1168$. Squaring the divisor sum then requires estimates for progression moduli up to $D^2>X^{1/2}$. Zhang~\cite[Eq.~(2.11)]{zha14} restricts the divisors to those with all prime factors below $X^\varpi$. For a positive integer $l_0$, define $g(d):=(\log(D/d))^{k_0+l_0}/(k_0+l_0)!$ for $d<D$. With $P_{\mathcal H}(n):=\prod_{i=1}^{k_0}(n+h_i)$, the weight is
\begin{equation}
w_Z(n):=(\sum_{\substack{d\mid P_{\mathcal H}(n),\ d<D\\p\mid d\Rightarrow p<X^\varpi}}\mu(d)g(d))^2.\label{eq:overview:zhang:weight}
\end{equation}
The coefficient $\mu(d)g(d)$ depends on a single divisor of $P_{\mathcal H}(n)$. Since the M\"obius function $\mu$ vanishes on nonsquarefree integers, the modulus $q=\operatorname{lcm}(d_1,d_2)$ from each surviving pair in the square is squarefree and has all prime factors below $X^\varpi$. This lets Zhang~\cite[Lemma~4]{zha14} choose a factor of each large modulus at the scale required by the distribution estimate.

\phantomsection\label{step:zhang:moments}\textbf{Step 3 Evaluate the main terms.}
The upper bound for $S_1$ and the lower bound for $S_2$ share the singular series of $\mathcal H$, which is positive by admissibility. After factoring it out, Zhang~\cite[Eqs.~(4.20) and (5.6)--(5.8)]{zha14} compares the leading coefficients in the bounds for $(\log 3X)S_1$ and $S_2$. For $k_0:=3.5\times10^6$ and $l_0:=180$, the loss from discarding divisors with a large prime factor is small enough that the lower coefficient for $S_2$ still exceeds the upper coefficient for $(\log 3X)S_1$. It remains to control the errors from counting primes in arithmetic progressions.

\phantomsection\label{step:zhang:distribution}\textbf{Step 4 Bound the progression errors.}
For each shift $h_i$, Zhang~\cite[Theorem~2, Eq.~(2.12)]{zha14} bounds the sum of the absolute progression errors over the squarefree moduli $q$ with prime factors below $X^\varpi$ in the range
\begin{equation}
q<D^2=X^{1/2+1/584},\label{eq:overview:zhang:range}
\end{equation}
and over the reduced residue classes $a\bmod q$ satisfying $P_{\mathcal H}(a-h_i)\equiv0\pmod q$. This sum is $O(X/(\log X)^A)$ for every fixed $A>0$. To prove the estimate, Zhang~\cite[Lemmas~6, 11, and~12]{zha14} uses Heath--Brown's identity to group the resulting convolutions into three types. For Types I and II, dispersion reduces the errors to incomplete Kloosterman sums. For Type III, the convolution has three interval factors, and Zhang combines the modulus factorization with the Birch--Bombieri estimate.

\phantomsection\label{step:zhang:conclusion}\textbf{Step 5 Obtain a finite gap.}
The positive main term now dominates the error for all sufficiently large $X$, so every admissible $k_0$-tuple has infinitely many translates containing two primes. To obtain a numerical gap bound, Zhang~\cite[Theorem~1]{zha14} observes that $(k_0,7\times10^7]$ contains more than $k_0$ primes. Any $k_0$ of these form an admissible tuple. For $p\le k_0$ they miss the class $0\bmod p$, and for $p>k_0$ they occupy at most $k_0<p$ classes. The tuple has diameter below $7\times10^7$, so each translate containing two primes spans a consecutive prime gap of at most that diameter. Hence $H_1<7\times10^7$.

\subsection{Maynard's approach}
\label{sec:maynard_sieve}

\phantomsection\label{step:maynard:positivity}\hspace*{\parindent}\textbf{Step 1 Retain GPY positivity.}
Maynard~\cite{may15} retains the positivity principle of
Eq.~\eqref{eq:overview:zhang:positivity} for a fixed admissible tuple
$\{h_1,\ldots,h_k\}$, but counts primes without logarithmic weights.
Here $S_1$ is the total weight of integers $n\in[N,2N)$ and $S_2$ is
the same sum weighted by the number of prime translates $n+h_i$.
Thus the corresponding target is $S_2>S_1$. Nonnegative weights then
force at least two translates to be prime for some $n$. Establishing this
inequality for all sufficiently large $N$ gives infinitely many such
translates.

\phantomsection\label{step:maynard:weights}\textbf{Step 2 Introduce independent divisor coordinates.}
The one-divisor coefficient in Eq.~\eqref{eq:overview:zhang:weight}
is replaced by a coefficient with one divisor coordinate for each translate:
\begin{equation}
w_M(n):=(\sum_{\substack{d_1,\ldots,d_k\\d_i\mid n+h_i\ (1\le i\le k)}}
\lambda_{d_1,\ldots,d_k})^2.\label{eq:overview:maynard:weight}
\end{equation}
The square still ensures nonnegativity without imposing signs on
individual coefficients. The coefficients can now respond separately
to the divisors while sharing the budget $d_1\cdots d_k\le R$.
Their defining transform is governed by a real function $F$ with
\begin{equation*}\operatorname{supp}F\subseteq\{t\in\mathbb R_{\ge0}^k:\ \sum_i t_i\le1\}.
\end{equation*}
Pre-sieving restricts $n$ to one residue
class modulo a small primorial on which every $n+h_i$ is coprime to
that primorial; admissibility guarantees such a class.

\phantomsection\label{step:maynard:moments}\textbf{Step 3 Replace radial moments by marginal integrals.}
Extend $F$ by zero outside the simplex. The mass functional is
$I(F):=\int_{[0,1]^k}F(t)^2\,\d t$, while $J_i(F)$ integrates $F$ first in
the $i$th coordinate, squares that integral, and integrates over the
remaining coordinates. For $I(F)>0$, the common arithmetic factors
in the two moments cancel, giving
\begin{equation}
\frac{S_2}{S_1}=\frac{\log R}{\log N}\frac{\sum_{i=1}^kJ_i(F)}{I(F)}+o(1)\label{eq:overview:maynard:quotient}
\end{equation}
(see Proposition~4.1 of~\cite{may15}).
The single polynomial profile in Eq.~\eqref{eq:overview:zhang:weight}
is therefore replaced by a variational problem involving all coordinate
marginals of $F$.

\phantomsection\label{step:maynard:distribution}\textbf{Step 4 Use classical distribution.}
At level of distribution $\theta$, choose
$R:=N^{\theta/2-\eta}$ with fixed small $\eta>0$. Expanding the square
produces moduli, including the pre-sieving factor, with
\begin{equation*}q\le R^2N^{o(1)}=N^{\theta-2\eta+o(1)}.
\end{equation*}
Bombieri--Vinogradov supplies the required estimates for every
$\theta<1/2$. In contrast to the gain beyond $1/2$ in
Eq.~\eqref{eq:overview:zhang:range}, the improvement comes from the
quotient in Eq.~\eqref{eq:overview:maynard:quotient}: independent divisor
coordinates make classical distribution sufficient for positivity.

\phantomsection\label{step:maynard:optimization}\textbf{Step 5 Optimize the new quotient.}
Define $M_k:=\sup_F\sum_iJ_i(F)/I(F)$ over nonzero smooth functions
supported on the simplex. The condition $\theta M_k/2>1$ yields two
primes (see Proposition~4.2 of~\cite{may15}).
Consequently, a strict inequality $M_k>4$ suffices with classical
distribution. Maynard's finite calculation gives
\begin{equation*}M_{105}>4
\end{equation*}
(see Proposition~4.3 of~\cite{may15}). An admissible
$105$-tuple of diameter $600$ then gives $H_1\le600$. Thus the change
from Eq.~\eqref{eq:overview:zhang:weight} to
Eq.~\eqref{eq:overview:maynard:weight} reduces the required number of
shifts from $3.5\times10^6$ to $105$ and the gap bound from
$7\times10^7$ to $600$.
The same proposition gives $M_k>\log k-2\log\log k-2$ for sufficiently large $k$.
The growth in $k$ makes the weighted count arbitrarily large,
producing bounded intervals with any prescribed number of primes.

\subsection{Stadlmann's approach}
\label{sec:stadlmann_support}

\phantomsection\label{step:stadlmann:positivity}\hspace*{\parindent}\textbf{Step 1 Retain the multidimensional positivity test.}
Stadlmann~\cite{sta26} uses the multidimensional square in
Eq.~\eqref{eq:overview:maynard:weight} and the same target $S_2>S_1$.
The refinement combines the support available from
Bombieri--Vinogradov with additional divisor configurations covered by
stronger distribution estimates. Its proof uses $49$ shifts.

\phantomsection\label{step:stadlmann:support}\textbf{Step 2 Budget the large divisor coordinates.}
Use logarithmic divisor coordinates $t_i:=\log d_i/\log N$ and define
$m(t):=\#\{i:t_i>\delta\}$. In the single band used for the final
bound, the support has the form
\begin{equation}
T:=\{t\in\mathbb R_{\ge0}^k:
\sum_i t_i<a+\varepsilon,\quad
\sum_{i:t_i>\delta}t_i\le B_{m(t)}\}.\label{eq:overview:stadlmann:support}
\end{equation}
Here $0<\varepsilon<a$ and $a+\varepsilon<1/2$; $a$ is the band's
upper radial parameter. The budgets satisfy
$\delta<B_m\le B_{m+1}\le B_m+\delta$ for $m\ge1$, with $B_0:=0$
(see Definition~1 of~\cite{sta26}). The large coordinates represent
whole divisor factors. For moduli beyond the classical range, the
chosen budgets leave a large smooth factor available for further
factorization.

\phantomsection\label{step:stadlmann:marginals}\textbf{Step 3 Separate outer and retained contributions.}
For a nonzero real symmetric square-integrable function $F$ supported
on $T$, extend $F$ by zero
and define $I(F):=\int_{\mathbb R_{\ge0}^k}F(t)^2\,\d t$.
Maynard's quotient in Eq.~\eqref{eq:overview:maynard:quotient} involves one marginal for each coordinate. For the $k$th coordinate, Stadlmann restricts the outer integral to $t_1+\cdots+t_{k-1}\le a-\varepsilon$, giving the retained marginal
\begin{equation}
J(F):=\int_{\substack{t_1,\ldots,t_{k-1}\ge0\\
t_1+\cdots+t_{k-1}\le a-\varepsilon}}
(\int_0^\infty F(t)\,\d t_k)^2
\,\d t_1\cdots\d t_{k-1}.\label{eq:overview:stadlmann:marginal}
\end{equation}
Polymath's support enlargement separates the retained mixed terms
from a nonnegative discarded square. An outer factor has total
exponent below $a+\varepsilon$, while the retained marginal has
exponent at most $a-\varepsilon$. The mixed progression moduli therefore
satisfy
\begin{equation}
q\le N^{2a+o(1)}.\label{eq:overview:stadlmann:range}
\end{equation}
These are the single-band forms of Definitions~2 and~5
of~\cite{sta26}.

\phantomsection\label{step:stadlmann:distribution}\textbf{Step 4 Supply the required factorizations.}
Stadlmann~\cite[Theorem~1 and Proposition~1]{sta25} strengthens the
bilinear distribution estimates. Together with Polymath~8a's Type~III
estimates~\cite{pol14}, this gives the limiting exponent $21/40$ for
primes on sufficiently smooth squarefree moduli. The mixed moduli
need only have a large smooth factor, so the 2026 argument relaxes
these modulus restrictions. Lemmas~11--13 and Proposition~3
of~\cite{sta26} translate the support budgets into the required
factorizations. The proof also allows a Harman minorant, but the
chosen parameters $\xi_1:=19/50$ and $(\xi_2,\xi_3):=(2/5,2/5)$ make it
equal to the prime indicator (see Section~6.2 of~\cite{sta26}).

\phantomsection\label{step:stadlmann:optimization}\textbf{Step 5 Optimize the mixed support.}
The final parameters are $a:=253/1000$, $\varepsilon:=3/400$,
$\delta:=7/250$, $(B_1,B_2):=(3/20,3/20)$, and $B_m:=17/100$ for $m\ge3$.
Thus the outer and marginal cutoffs are $521/2000$ and $491/2000$.
For this direct-prime specialization, Proposition~1 of~\cite{sta26}
reduces positivity to
\begin{equation}
\frac{kJ(F)}{I(F)}>1.\label{eq:overview:stadlmann:criterion}
\end{equation}
The polynomial calculation evaluates the integral matrices exactly
and verifies Eq.~\eqref{eq:overview:stadlmann:criterion} for $k=49$, using degree at most $21$
(see Sections~5--6 of~\cite{sta26}). An admissible $49$-tuple of
diameter $240$ then gives $H_1\le240$.

\subsection{Song and Yue's approach}
\label{sec:song_yue_48}

\hspace*{\parindent}\textbf{Step 1 Choose a weight for 48 shifts.}
Song and Yue~\cite{sy26} use the multidimensional square in
Eq.~\eqref{eq:overview:maynard:weight} for a fixed admissible $48$-tuple.
They adapt the support of Stadlmann~\cite{sta26}, described in
Section~\ref{sec:stadlmann_support}, to make the prime sum $S_2$ exceed
the total weight $S_1$ with one fewer shift.

\textbf{Step 2 Cap the large divisor coordinates.}
For $t_i:=\log d_i/\log N$, retain Stadlmann's bound
$\sum_i t_i<U:=521/2000$. Song and Yue~\cite[Eqs.~(21)--(23)]{sy26}
lower the threshold for a large coordinate from $7/250$ to
$\delta:=91/5000$. They allow these coordinates a combined exponent
$\sum_{i:t_i>\delta}t_i\le B:=1899/10000$, independent of how many
are large. The lower threshold counts more divisor coordinates toward the cap,
while the larger cap permits a product of divisors as large as $N^B$.

\textbf{Step 3 Bound the progression errors on this support.}
In the prime sum, each retained pair has one divisor vector of total
exponent at most $U$ and one with the $47$ unmarked coordinates of
total exponent at most $L:=491/2000$. Thus the modulus exponent before
contraction is at most $U+L=253/500$. Each vector contributes a group
of large factors subject to the cap, and the remaining prime factors
are at most $N^\delta$. Song and Yue~\cite[Propositions~4.2, 4.4, and~4.6]{sy26}
use these factorizations in their Type~IIa, IIb, and III estimates.
Their Theorem~4.18 bounds the sum of absolute prime-counting errors
over the contracted squarefree moduli for residue classes obtained
from one fixed choice of nonzero residue at each prime.

\textbf{Step 4 Estimate the retained marginal.}
As in Eq.~\eqref{eq:overview:maynard:quotient}, there is one marginal
for each shift. For a symmetric weight all $48$ marginals agree. Let $F$ be the symmetric
polynomial of degree at most $25$ restricted to the capped support,
and let $I(F)$ be its squared $L^2$ norm. To form $J(F)$, integrate
out one coordinate, square, and integrate over the bases of total
exponent at most $L$. Removing the cap in the mass integral gives an
upper bound $I_0$ for $I(F)$. The integer comparison reported by
Song and Yue~\cite[Proposition~4.21 and Lemma~4.22]{sy26} gives
\[
  \frac{48J(F)}{I(F)}\ge\frac{48J(F)}{I_0}>\frac{2001}{2000}.
\]
Appendix~C of~\cite{sy26} checks the sign using the tabulated values
and records that a fresh evaluation of the capped numerator is pending.

\textbf{Step 5 Pass from the strict inequality to a prime gap.}
The margin above $1$ allows the weight to be contracted and smoothed
while preserving positivity. Song and Yue~\cite[Lemma~4.26 and Proposition~4.31]{sy26}
use the resulting weight to obtain a translate containing two primes at every sufficiently large
scale. Their admissible $48$-tuple has diameter $236$, so infinitely
many consecutive prime gaps are at most $236$~\cite[Lemma~4.32 and Theorem~4.33]{sy26}.

\subsection{Axiom's approach}
\label{sec:axiom_refinement}

\phantomsection\label{step:axiom:positivity}\hspace*{\parindent}\textbf{Step 1 Retain the multidimensional positivity test.}
Axiom~\cite{axi26} refines the mixed-support sieve of
Section~\ref{sec:stadlmann_support}. Its sieve uses the multidimensional
square in Eq.~\eqref{eq:overview:maynard:weight} with an admissible
$45$-tuple and the prime-counting target $S_2>S_1$. The refinement
coordinates the support of the divisor coefficients with the particular
factorizations required by the progression estimates.

\phantomsection\label{step:axiom:support}\textbf{Step 2 Control the large divisor coordinates.}
In Eq.~\eqref{eq:overview:stadlmann:support}, take $k:=45$,
$a:=257/1000$, $\varepsilon:=1/125$, and $\delta:=41/2500$,
and replace the budgets $B_m$. With $m:=m(t)$, the support satisfies
\begin{equation}
\sum_{i=1}^{45}t_i<\frac{53}{200},
\qquad
\sum_{i:t_i>\delta}t_i\le B_m.\label{eq:overview:axiom:support}
\end{equation}
Here the $B_m$ are the rational budgets in Table~3
of~\cite{axi26}, with $B_0:=0$. They increase from
$B_1=777/5000$ to $B_{10}=1081/5000$ and remain constant for $m\ge10$.
Thus the support permits total divisor exponent $0.265$ while imposing
a separate budget on the whole divisor factors exceeding $N^\delta$.
The smaller factors supply flexibility when the modulus must be split
into products of prescribed sizes.

\phantomsection\label{step:axiom:marginals}\textbf{Step 3 Restrict the prime marginals.}
Let $f$ be a nonzero real symmetric trial function on the support in
Eq.~\eqref{eq:overview:axiom:support}, extended by zero, and define
$I_{\mathrm{phys}}(f):=\int_{\mathbb R_{\ge0}^{45}}f(t)^2\,\d t$.
The coordinate versions of Eq.~\eqref{eq:overview:stadlmann:marginal}
now have cutoff $a-\varepsilon=249/1000$:
\begin{equation}
J_{i,\mathrm{phys}}(f):=
\int_{\substack{t_j\ge0\ (j\ne i)\\
\sum_{j\ne i}t_j<249/1000}}
(\int_0^\infty f(t)\,\d t_i)^2
\prod_{j\ne i}\,\d t_j\label{eq:overview:axiom:marginals}
\end{equation}
(see Definition~4.6 of~\cite{axi26}).
The retained cross terms pair an outer factor with a factor whose
marginal support has total exponent below $0.249$. Their moduli
therefore have exponent at most $0.265+0.249=0.514$.
Two outer factors may produce exponent $0.530$ in the ordinary
counting moment, while two retained factors produce exponent $0.498$.
Separating these contributions enlarges the outer support while
preserving the available estimates for the prime moment.

\phantomsection\label{step:axiom:distribution}\textbf{Step 4 Match the factors to distribution estimates.}
The mixed-modulus bound in Eq.~\eqref{eq:overview:stadlmann:range}
becomes
\begin{equation*}q\le N^{257/500+o(1)}.
\end{equation*}
The support restrictions let the divisor factors be grouped at the
scales required by Type I, Type IIa, Type IIb, Type IIc, and Type III
estimates. The refinement retains the individual divisor intervals
in these estimates and checks the packing conditions across the
allowed sizes of the large factors. A separate transition argument
handles modulus exponents near $1/2$ (see Sections~7--8
of~\cite{axi26}). At the chosen Buchstab parameters
$(\xi_2,\xi_3):=(2/5,2/5)$, the discarded regions are empty and the prime
minorant equals the prime indicator.

\phantomsection\label{step:axiom:optimization}\textbf{Step 5 Optimize on the enlarged support.}
The dilation $u_i:=4t_i$ gives total cutoff $53/50$ and marginal
cutoff $249/250$. Let $I$ be the rescaled mass and $J$ the sum of
the $45$ rescaled retained marginals. Then
$I_{\mathrm{phys}}=4^{-45}I$ and
$\sum_iJ_{i,\mathrm{phys}}=4^{-46}J$. Thus the positivity criterion
in Eq.~\eqref{eq:overview:stadlmann:criterion} becomes $J/I>4$.
The Axiom paper~\cite{axi26} reports an $846$-dimensional symmetric polynomial
trial of degree at most $21$ with
\begin{equation*}\frac{J}{I}=4.004384\ldots>4
\end{equation*}
(see Theorem~11.1 of~\cite{axi26}).
Together with its distribution estimates, this is the criterion used
to obtain two primes in infinitely many translates of an admissible
$45$-tuple. The tuple of diameter $212$ in Lemma~12.1
of~\cite{axi26} supplies the bound $H_1\le212$.

\subsection{OpenAI's approach}
\label{sec:openai_refinement}

\phantomsection\label{step:openai:positivity}\hspace*{\parindent}\textbf{Step 1 Retain the multidimensional positivity target.}
OpenAI~\cite{oai26} uses the multidimensional square in
Eq.~\eqref{eq:overview:maynard:weight} and the target $S_2>S_1$ with
$k:=40$ shifts. An outer divisor sum $A$ defines the nonnegative
weight $A^2$, and two inner sums for each coordinate approximate
its restriction when that coordinate divisor equals $1$.
The construction builds on Polymath~8b's enlarged-support argument
and the distribution estimates of Polymath~8a~\cite{pol14} and
Stadlmann~\cite{sta25}.

\phantomsection\label{step:openai:support}\textbf{Step 2 Match complementary divisor supports.}
The coefficient construction retains individual prime-factor sizes
$\log_R p$ as well as their totals. If $D$ and $E$ are squarefree
divisor products from outer and inner supports, define $Q:=[D,E]$ and
$Q_{<p}:=\prod_{\ell\mid Q,\,\ell<p}\ell$. For $Y\ge2$, a sufficient
condition for $Q$ to be strongly triply $Y$-densely divisible is
\begin{equation*}p^3\le YQ_{<p}\qquad(p\mid Q,\ p>Y).
\end{equation*}
This supplies divisors at prescribed scales through successive
factorizations. Complementary conditions on $D$ and $E$ ensure the
required dense divisibility of their combined modulus, including when
they share primes (see Lemma~2.2 and Proposition~2.3
of~\cite{oai26}). Small factors from either product can
support the required factorizations around a larger prime.
Outer--outer terms enter the ordinary counting moment; the mixed
outer--inner terms determine the prime-distribution requirements.

\phantomsection\label{step:openai:recovery}\textbf{Step 3 Recover part of the discarded square.}
Fix a coordinate, let $P$ indicate that its translate is prime, and
let $B_0$ be the base inner sum. The identity
\begin{equation}
PA^2=P(2AB_0-B_0^2)+P(A-B_0)^2\label{eq:overview:openai:square}
\end{equation}
gives a lower bound by discarding the last term. The refinement
recovers part of this term using an inner sum $B_1$ on an enlarged
support and the signed minorant of
Stadlmann~\cite[Proposition~2]{sta25}, $\varrho:=P-b$, where
$b\ge0$ is supported on composites. Completing squares introduces
the correction $C:=B_1-B_0$, with its mixed term weighted by
$\varrho$. The resulting errors are controlled by a mean-deficit
bound $\kappa:=1/50000$ and a separate $b$-weighted square estimate
with constant $K:=17/50$ (see Section~3.4 and
Eq.~(4.22) of~\cite{oai26}).

\phantomsection\label{step:openai:moments}\textbf{Step 4 Evaluate the recovered marginal contribution.}
Integration over the retained prime factors gives a finite
Dickman--Poisson measure $\nu$. For the coefficient profile $F$, define
$I:=\|F\|^2$ and let $V_i$ be its integral in coordinate $i$; all
norms use the appropriate product of $\nu$. For the base and
enlarged inner domains $L_0\subseteq L_1$, define
$J_{0,i}:=\|1_{L_0}V_i\|^2$,
$J_{+,i}:=\|1_{L_1\setminus L_0}V_i\|^2$, and
$E_{0,i}:=\|V_i\|^2-J_{0,i}$.
Optimizing the recovery parameters gives the sufficient condition
\begin{equation}
\frac{r}{I}\sum_{i=1}^{40}
(J_{0,i}+((1-\kappa)\sqrt{J_{+,i}}
-\sqrt{\kappa K E_{0,i}})_+^2)>1,\label{eq:overview:openai:quotient}
\end{equation}
where $x_+:=\max\{x,0\}$ and $r:=\log R/\log N$
(see Theorem~4.5 of~\cite{oai26}).
On the required structured moduli, the limiting distribution
exponents are $21/40$ for primes and $5253/10000$ for the minorant
(see Corollary~2.19 and Proposition~2.22 of~\cite{oai26}).
These extend the smooth-modulus inputs of~\cite{sta25} to the
required densely divisible moduli. The base mixed terms use the prime
range, while the enlarged mixed
terms use the additional minorant range.

\phantomsection\label{step:openai:certificate}\textbf{Step 5 Certify the improved quotient.}
The trial has $77$ rational coefficients, combining $11$ symmetric
polynomial signatures with seven radial degrees. With
$r:=2624989/10^7$, interval arithmetic bounds its quadratic forms
and the losses from imposing the required divisor supports.
After these corrections, the normalized positivity margin exceeds
$1/50000$ (see Corollary~2.6 of~\cite{oainum26} and
Proposition~4.6 of~\cite{oai26}).
This gives two primes in infinitely many translates of every
admissible $40$-tuple. The explicit tuple of diameter $186$ in
Eq.~(1.3) of~\cite{oai26} therefore yields
\begin{equation*}H_1\le186.
\end{equation*}

\subsection{Our approach}
\label{sec:overview:38-comparison}

For a fixed admissible $38$-tuple, we use the multidimensional sieve weight
of Maynard~\cite{may15} in Eq.~\eqref{eq:overview:maynard:weight}.
As in Eq.~\eqref{eq:overview:maynard:quotient}, the quotient $S_2/S_1$ is
the weighted average number of prime shifts in a translate. To raise this average
above one, we choose a perturbation that lowers the ordinary sieve mass. We then
recover prime mass on two disjoint parts of the divisor support for
that same choice of coefficients.

\textbf{Step 1 Lower the ordinary sieve mass.}
Let $F$ be the initial profile of divisor coefficients and let $PF$ be
its restriction to the allowed outer support. We use the profile
$U_h:=PF+bG_h$ with $b:=93/100$. The correction $G_h$ restricts the
sizes of the large prime factors of the divisors. Its restriction is
hereditary in the sense that removing prime factors preserves the size
conditions (Lemma~\ref{def:trial_hereditary_perturbation}). The ordinary
sieve mass is proportional to the squared harmonic norm of $U_h$.
In its expansion, the mixed term $2b\langle PF,G_h\rangle$ is negative
and its magnitude exceeds $b^2\|G_h\|^2$
(Lemma~\ref{lem:her_five_endpoints}). It remains to bound the
prime mass of the perturbed profile from below.

\textbf{Step 2 Bound the mixed term at each radius.}
Fix a shift $h_i$. Let $A$ be the divisor sum for $U_h$. When $n+h_i$
is prime, its sieve divisor is $1$, so the other $37$ coordinates
determine the sum. We integrate out the detected coordinate before restricting
the remaining coordinates, as in the retained marginals in
Eq.~\eqref{eq:overview:stadlmann:marginal} and~Eq.~\eqref{eq:overview:axiom:marginals}
(see Stadlmann~\cite[Definition~5]{sta26} and Axiom~\cite[Definition~4.6]{axi26}). Let $B$ be the divisor sum for the marginal restricted to
our base region and its retained annulus. We use the square completion of
Polymath~8b~\cite[Section~5.3]{polb14} in the form of
Eq.~\eqref{eq:overview:openai:square} (see OpenAI~\cite[Eq.~(1.6)]{oai26}). Summing that identity with $B$ in place of
$B_0$ gives, in the inner product weighted by $1_{\mathbb P}(n+h_i)$,
\[
 \|A\|_{\mathbb P}^2
 =\|B\|_{\mathbb P}^2+2\langle A-B,B\rangle_{\mathbb P}
  +\|A-B\|_{\mathbb P}^2 .
\]
The Type~II and Type~III estimates in
Lemma~\ref{lem:her_actual_product_transfer} apply to the moduli formed
by the paired divisors. On the disjoint support pairs covered by prime
distribution, the limiting mixed product vanishes. On the remaining
annulus we use nine radii. At each radius we bound the exterior
functional on the portion inside that radius and the squared marginal
on the portion outside it. Applying Cauchy--Schwarz with these
restrictions reduces the loss in the mixed term while leaving the
residual square available (Lemma~\ref{lem:her_signed_annulus}).

\textbf{Step 3 Recover two contributions from the residual square.}
In Eq.~\eqref{eq:overview:openai:quotient}, OpenAI~\cite[Theorem~4.5]{oai26}
uses an enlarged inner support to recover part of the residual square.
We test $A-B$ on two families of configurations missed by $B$. One
extends beyond the retained annulus through $26$ nested regions. The
other uses $16$ nested regions at smaller radii, where a prime factor
exceeds the cap imposed by the base test. Taking successive differences
within each family gives disjoint layers. Lemma~\ref{lem:joint_prime_test_products}
identifies the limiting prime inner products of their divisor sums with
the harmonic inner products of the layer profiles. The test sums are
therefore mutually orthogonal in the limit. Projecting the residual
onto their span lets us add the two lower bounds for its squared norm
(Lemma~\ref{lem:two_prime_credits}).

\textbf{Step 4 Compare both masses for the same weight.}
The fraction of the squared norm of $F$ removed by the outer support
restriction affects both masses. We divide its possible range into five
intervals. On each interval we sum the prime contributions over all
$38$ shifts and compare their lower bound with the corresponding upper
bound for the ordinary mass, both in units of $\|F\|^2$. Even in the
interval with the smallest quotient, these bounds are respectively
greater than $0.91741307$ and less than $0.91741303$
(Lemma~\ref{lem:hereditary:direct:bounds}). Thus $S_2>S_1$. This is the prime-indicator version
of the positivity test used by Zhang~\cite{zha14} in
Eq.~\eqref{eq:overview:zhang:positivity}. Since each prime shift
contributes one, this forces two prime shifts in arbitrarily large translates.
The admissible $38$-tuple of diameter $176$ in
Theorem~\ref{thm:hereditary:two:primes} then gives $H_1\le176$.

%% file: 10_preli.tex
\section{Preliminaries}
\label{sec:sieve-preliminaries}

We introduce the distribution estimates, the five-prime minorant, and the Fourier bounds used in the sieve. Starting in Section~\ref{subsec:sieve-domains-and-arithmetic-inputs}, we specify the arithmetic domains and the estimates for marked prime products. Section~\ref{sec:prelim:admissible:tuple:diameters} explains how the diameter of an admissible tuple gives a bound on prime gaps.

\subsection{Discrepancy, dense divisibility, and prime distribution}

To compare a progression count with its coprime mean, we specify how the chosen residue varies with the modulus.

\begin{definition}[Progression discrepancy and coherent residues]
\label{def:coherent_discrepancy}
For a finitely supported sequence $f$ and a primitive residue $a$ modulo
$q$, write
\begin{equation*}
\Delta_f(q,a):=\sum_{n\equiv a\pmod q}f(n)
 -\frac{1}{\varphi(q)}\sum_{(n,q)=1}f(n).
\end{equation*}
A coherent family chooses one unit $a_p$ at each prime and takes its
Chinese remainder combinations $a(q)$ at squarefree moduli.
\end{definition}

We measure distribution by summing these discrepancies over the moduli used by the sieve.

\begin{definition}[Distribution on a family of moduli]
\label{def:tools_distribution_norm}
Let $x$ tend to infinity. At scale $N$ a coefficient sequence is supported in
$[cN,CN]$ for fixed $0<c<C$ and bounded by a fixed divisor function times a fixed
power of $\log x$. A smooth sequence at this scale has the form
$\psi(n/N)$, where $\psi$ has fixed compact support in $(0,\infty)$ and
$\|\psi^{(j)}\|_\infty\ll_j(\log x)^{C_j}$ for every fixed $j$.
A coefficient $\beta$ at scale $N$ has the Siegel--Walfisz property if, for some
fixed $C_0$ and every $A>0$, uniformly in $q,s\ge1$ and $(b,q)=1$,
\begin{equation*}
 |\Delta_{\beta 1_{(\cdot,s)=1}}(q,b)|\ll_A \tau(qs)^{C_0}N(\log x)^{-A}.
\end{equation*}
For $Y\ge1$ define $\mathcal D^{(0)}(Y):=\mathbb Z_{>0}$. For $r\ge1$ write $m\in\mathcal D^{(r)}(Y)$
if, for every $j,k\ge0$ with $j+k=r-1$ and every $1\le U\le Ym$, there is a
factorization $m=uv$ with $U/Y\le v\le U$, $u\in\mathcal D^{(j)}(Y)$ and
$v\in\mathcal D^{(k)}(Y)$.
We also write $D^{(r)}(Y)$ for $\mathcal D^{(r)}(Y)$. For a finite family $\mathcal Q$ of squarefree moduli and a coherent primitive system
$b(q)$ as in Definition~\ref{def:coherent_discrepancy}, define
\begin{equation*}
 \mathcal E_K(f;\mathcal Q,b):=\sum_{q\in\mathcal Q}\tau(q)^K|\Delta_f(q,b(q))|.
\end{equation*}
The distribution estimate on $\mathcal Q$ means
$\mathcal E_K(f;\mathcal Q,b)\ll_{K,A}x(\log x)^{-A}$ for every fixed $K\ge0$ and
$A>0$, uniformly in the coherent system. For $\omega,\delta,\epsilon>0$ and a
squarefree $P$, let $\mathcal Q_r(P;\omega,\delta,\epsilon)$ consist of the
divisors $q$ of $P$ in $\mathcal D^{(r)}(x^\delta)$ with
$q\le x^{1/2+2\omega-\epsilon}$. Uniformity in $P$ is understood when this family is used.
\end{definition}

The distribution estimates require divisors in prescribed size ranges. A test on successive prime factors verifies this condition after pre-sieving.

\begin{lemma}[Prime-factor test and smooth pre-sieve factors]
\label{lem:squarefree_dense_tool}
For $r\ge1$, $Y\ge2$ and squarefree $Q$, define $Q_{<p}:=\prod_{p'\mid Q,\ p'<p}p'$.
If $p^r\le YQ_{<p}$ for every $p\mid Q$ with $p>Y$, then $Q\in\mathcal D^{(r)}(Y)$~\cite[Theorem~2]{sw25}.
If $Q\in\mathcal D^{(r)}(Y)$ and $W$ is squarefree, $Y$-smooth and coprime to $Q$,
then $WQ\in\mathcal D^{(r)}(Y)$~\cite[Lemma~2.2]{oai26}.
\end{lemma}
\begin{proof}
The lower inclusion of Sarajian and Weingartner
gives the first assertion for the recursive class of Definition~\ref{def:tools_distribution_norm}.
For the second assertion, every prime factor of $W$ is at most $Y$ and is coprime to $Q$, so the smooth-factor closure applies.
\end{proof}

We apply the divisor test to the least common multiple of two roots, using the size of each root to determine which conditions are active.

\begin{lemma}[Activated two-root transfer]
\label{lem:two_root_density_tool}
Fix $R>1$, $\xi>0$ with $Y:=R^\xi\ge2$, and $B,S,T\ge0$.
Write $s_D:=\log_R D$, $a:=B-T$ and $b:=B-S$.
For a positive squarefree integer $D$ let $M_D$ be the largest $u:=\log_R p>\xi$
with $p\mid D$, and for $\phi\ge0$ define
\begin{equation*}
 H_\phi(D):=\max_{p\mid D,\ u=\log_R p>\xi}
       (\sum_{p'\mid D,\ p'\ge p}\log_R p'+\phi(u)).
\end{equation*}
Both empty maxima are zero. Suppose $D,E$ are squarefree, $s_D\le S$ and
$s_E\le T$. For any $d\mid D$, $e\mid E$ with $Q:=[d,e]>R^B$ the following forms of the two-root tests apply~\cite[Section~3.5]{g26}.

\textup{(a)} If $B+\xi\ge\max(2S-T,2T-S)$ and the root tests are
$s_D\le a$ or $H_{\rm id}(D)\le a+\xi$, and
$s_E\le b$ or $H_{\rm id}(E)\le b+\xi$, then $Q\in\mathcal D^{(2)}(Y)$~\cite[Lemma~4.1(ii)]{oai26}.
Here $\mathrm{id}(u):=u$.

\textup{(b)} Suppose $A+C\le B+\xi$ and $\phi_D,\phi_E$ are nonnegative,
nondecreasing functions on $[0,\infty)$ with $\phi_D(u)+\phi_E(u)=3u$.
Suppose $s_D\le a$ or both $H_{\phi_D}(D)\le A$ and $\phi_E(M_D)\le C$.
Suppose $s_E\le b$ or both $H_{\phi_E}(E)\le C$ and $\phi_D(M_E)\le A$.
Then $Q\in\mathcal D^{(3)}(Y)$~\cite[Proposition~4.2]{oai26}.
\end{lemma}
\begin{proof}
Deleting prime factors weakly decreases the total, the largest active prime, and
every inclusive tail at a surviving prime. Thus the stated tests pass from $D,E$
to $d,e$. Since $[d,e]\le de$, the condition $[d,e]>R^B$ forces
$s_d>a$ and $s_e>b$; both active tests apply. The order-two and order-three tests now give the respective conclusions for $[d,e]$.
\end{proof}

The prime indicator and the bilinear terms in its decomposition require different distribution estimates.

\begin{lemma}[Distribution of the prime indicator and bilinear convolutions]
\label{lem:prime_dense_distribution}
Fix $\omega,\delta>0$ and a level retreat $\epsilon>0$. Use Definition~\ref{def:tools_distribution_norm}.
\textup{(a)} The prime indicator on any subinterval of $[x,2x)$ satisfies the distribution
estimate on $\mathcal Q_r(P;\omega,\delta,\epsilon)$ under the corresponding condition from~\cite[Corollary~2.19]{oai26}
\begin{equation*}
\begin{array}{c|c}
r&\text{condition}\\ \hline
1&108\omega+30\delta<1\\
2&280\omega+80\delta<3\\
3&240\omega+80\delta<3 .
\end{array}
\end{equation*}
For any fixed $\epsilon>0$, the prime indicator also satisfies the estimate on squarefree moduli up to $x^{1/2-\epsilon}$~\cite[Propositions~2.12(iii) and~2.15]{oai26}.

\textup{(b)} Let $\alpha,\beta$ be coefficient sequences at scales $M,N$ with
$MN\asymp x$, $x^{1/2-\sigma}\le N\le x^{1/2}$ and $\beta$ Siegel--Walfisz.
For $r=1,2$ suppose $0<\omega<1/12$, $0<\delta<1/4+\omega$, $0<\sigma<1/2$ and
$68\omega+14\delta<1$. By~\cite[Proposition~2.16]{oai26}, the convolution $\alpha*\beta$ satisfies the distribution
estimate on the same family if $54\omega+15\delta+5\sigma<1$ for $r=1$ or
$56\omega+16\delta+4\sigma<1$ for $r=2$.
For $r=3$, it suffices by~\cite[Proposition~2.18]{oai26} that $\omega,\delta,\sigma>0$ and
\begin{equation*}
72\omega+24\delta<1,\qquad 48\omega+16\delta+4\sigma<1,\qquad
64\omega+20\delta+2\sigma<1 .
\end{equation*}
\end{lemma}
\begin{proof}
For $K=0$, the three prime estimates use the distribution bounds of~\cite[Propositions~2.16--2.18]{oai26} and include uniformity in the interval. The initial range is the
Bombieri--Vinogradov range. For the convolutions, apply the bilinear estimate at the stated order. On squarefree
smooth moduli the order-three bilinear range also follows from~\cite[Proposition~1]{sta25}.
In each case
\cite[Proposition~2.11]{oai26} supplies the fixed divisor power in the discrepancy sum.
\end{proof}

The sieve expansion counts some moduli with multiplicity. We absorb this multiplicity into a fixed divisor weight.

\begin{lemma}[Insertion of fixed divisor weights]
\label{lem:tools_divisor_weights}
Let $f$ be a coefficient sequence at scale $x$ and let $\mathcal Q$ be a family
of squarefree moduli $q\le x^\theta$, where $0<\theta<1$ is fixed. If the
distribution estimate of Definition~\ref{def:tools_distribution_norm} holds for $K=0$
with every logarithmic saving, then it holds for each fixed $K\ge0$, with the
same residue uniformity~\cite[Proposition~2.11]{oai26}.
\end{lemma}
\begin{proof}
Apply the divisor-weight transfer to the prescribed primitive class at each modulus. The stated unweighted estimate gives every logarithmic saving.
\end{proof}

When one or more factors have smooth weights, their lengths determine which distribution estimate applies.

\begin{lemma}[Distribution with smooth factors]
\label{lem:smooth_factor_distribution_inputs}
Let $\omega,\delta>0$, $\theta:=1/2+2\omega<1$, and let $\mathcal Q$ consist
of squarefree singly $x^\delta$-densely divisible moduli $q\ll x^\theta$.
Use Definition~\ref{def:tools_distribution_norm} for coefficients, smoothness,
and coherent residues.

\textup{(a)} Suppose $0<a<1/2$, $a+\theta<1$ and
$1/4+7\omega+2\delta<I<1/2$. Define $f:=\alpha*\psi$ with $MN\asymp x$,
where $\psi$ is smooth of scale $N\ge x^I$ and $\alpha$ is a coefficient of scale $M$.
Restrict to $q\le x^{\theta-\epsilon}$ with fixed $\epsilon>0$.
Suppose the full bilinear estimate is available on the family being used for
shorter-factor exponents in $[a,1/2]$, with small fixed endpoint slack, and
that the complementary coefficient satisfies its Siegel--Walfisz condition
where this bilinear estimate is used. Then $f$ satisfies the distribution estimate
on that family~\cite[Lemma~2.20]{oai26}~\cite[incidence companion, Proposition~10.1(i)]{g26}.

\textup{(b)} Define $f:=\alpha*\psi_1*\psi_2*\psi_3$, where $\alpha$ is
a coefficient at scale $M$ and each $\psi_i$ is smooth at scale $N_i$.
Suppose $0<\sigma<1/6$,
\begin{equation*}
 \sigma>1/30+(56/15)\omega+(4/15)\delta,\qquad 108\omega+2\delta>1,
\end{equation*}
and
\begin{equation*}
 MN_1N_2N_3\asymp x,\quad x^{2\sigma}\ll N_i\ll x^{1/2-\sigma},\quad
 N_iN_j\gg x^{1/2+\sigma}\quad(i\ne j).
\end{equation*}
Then $f$ satisfies the distribution estimate on $\mathcal Q$~\cite[Type~III companion, Theorem~1.1]{g26}. The coefficient
$\alpha$ is subject only to its support and divisor bounds.
\end{lemma}
\begin{proof}
For part~\textup{(a)}, if $x^I\le N\le x^{1/2}$, define $\sigma:=1/2-I$.
Then $4\sigma+28\omega+8\delta<1$, so the short smooth-factor bound applies. Choose a fixed $\eta>0$ with
$a+\theta+\eta<1$. If $x^{1/2}<N<x^{\theta+\eta}$, the shorter factor
has exponent between $a$ and $1/2$ up to fixed scale constants, since
$M\asymp x/N$. Apply the assumed bilinear estimate with its coefficient
hypotheses. If $N\ge x^{\theta+\eta}$, the long-variable bound applies.
Part~\textup{(b)} is the three-smooth-factor theorem on singly densely divisible
moduli, also stated
in~\cite[incidence companion, Proposition~10.1(ii)]{g26}.
Lemma~\ref{lem:tools_divisor_weights} inserts the fixed divisor weights in both parts.
\end{proof}

Short intervals and small moduli enter when we separate the prime variables in an ordered product.

\begin{lemma}[Primes in intervals and small arithmetic progressions]
\label{lem:tools_prime_progressions}
Write $\pi(y;q,a)$ for the number of primes $p\le y$ with $p\equiv a\pmod q$ and $\pi(y)$ for the number of all such primes without a congruence restriction. Then $\pi(y)\sim y/\log y$. For fixed $A,B>0$ and $c>1$, uniformly for $q\le(\log T)^B$, $(a,q)=1$, and intervals $J\subseteq[T,cT]$, the Siegel--Walfisz theorem~\cite[Theorem~12.1]{kou19} gives
\begin{equation*}
 |\sum_{p\in J,\ p\equiv a\ (q)}1
 -\frac{1}{\varphi(q)}\sum_{p\in J,\ (p,q)=1}1|
 \ll_{A,B,c} T(\log T)^{-A}.
\end{equation*}
\end{lemma}
\begin{proof}
In its initial-interval form the theorem gives
$\pi(y;q,a)=\operatorname{li}(y)/\varphi(q)+O_{A,B}(y(\log y)^{-A})$
for $q\le(\log y)^B$. Taking $q=1$ gives the first assertion since
$\operatorname{li}(y)\sim y/\log y$. Subtract the estimates at the two
endpoints of $J$ and subtract the average of the same estimates over
the primitive classes. The common integral cancels. Each endpoint is
comparable to $T$, and changing its inclusion changes each count by
at most one, which is absorbed in the error.
\end{proof}

\subsection{Bilinear and trilinear distribution estimates}

We specify the two divisor windows used to apply the incidence estimate to a bilinear sum.

\begin{definition}[Incidence parameters and divisor windows]
\label{def:incidence_parameters}
Let $x>1$, $\omega,\delta>0$, and $\theta:=1/2+2\omega$.
A short-factor exponent $\gamma$ is admissible when
\begin{equation}
\begin{aligned}[b]
 12\omega+6\delta&<\gamma<1/2-2\omega,&
 2\gamma+4\omega+2\delta&<1,\\
 16\omega+7\delta&<\gamma,&
 3/2+40\omega+16\delta&<5\gamma. \end{aligned}\label{eq:tools_incidence_range}
\end{equation}
For a fixed retreat $\epsilon>0$, a squarefree modulus $Q\ll x^\theta$
has incidence witnesses if there exist $r\mid Q$, $u\mid Q/r$ and
$d\mid r$ such that
\begin{equation}
\begin{aligned}[b]
 x^{\gamma-3\epsilon-\delta}&<r<x^{\gamma-3\epsilon},\\
 x^{1-\gamma-6\epsilon-\delta}/Q&<u<x^{1-\gamma-6\epsilon}/Q,\\
 r^2x^{2-\gamma-52\epsilon-\delta}/Q^4&<d<r^2x^{2-\gamma-52\epsilon}/Q^4. \end{aligned}\label{eq:tools_incidence_windows}
\end{equation}
\end{definition}

The incidence estimate gives cancellation on moduli that admit a split in these windows.

\begin{lemma}[Incidence Type II distribution]
\label{lem:incidence_type_ii_tool}
Define $N:=x^\gamma$, suppose $MN\asymp x$, and assume
Eq.~\eqref{eq:tools_incidence_range}. Let $\alpha,\beta$ be
divisor-bounded coefficient sequences supported at scales $M,N$,
respectively, with the uniform bounds of Definition~\ref{def:tools_distribution_norm}.
Suppose the short coefficient $\beta$ satisfies the Siegel--Walfisz
estimate of that definition, including the auxiliary coprimality restriction.
For every fixed $A>0$ and every coherent primitive residue system $b$,
\begin{equation*}
 \sum_{q\in\mathcal Q}|\Delta_{\alpha*\beta}(q,b(q))|
 \ll_A x(\log x)^{-A}
\end{equation*}
for each of the following families of squarefree moduli $q\ll x^\theta$, by the incidence companion~\cite[Theorem~2.1 and Corollaries~9.2--9.3]{g26}.
\begin{enumerate}[label=(\alph*),ref=(\alph*)]
\item\label{itm:tools_incidence_smooth} Every prime factor of $q$ is at most $x^\delta$.
\item\label{itm:tools_incidence_witness} Either $q<x^{1/2-\epsilon}$ or $q$ has the witnesses of Eq.~\eqref{eq:tools_incidence_windows}, for sufficiently small fixed $\epsilon>0$.
\item\label{itm:tools_incidence_dense} The modulus $q$ belongs to $D^{(3)}(x^{\delta'})$, for fixed $0<\delta'<\delta$, with the strong recursive divisibility of Definition~\ref{def:tools_distribution_norm}.
\end{enumerate}
The estimate is uniform in the residue system and in coefficient families
with common support, divisor, and Siegel--Walfisz bounds. The estimate also holds
with a factor $\tau(q)^K$ in the sum for each fixed $K\ge0$. On compact subsets of the
strict parameter range the margins, and then the sufficiently small
retreat in part~\ref{itm:tools_incidence_witness}, may be chosen uniformly.
\end{lemma}
\begin{proof}
Apply the incidence Type~II theorem~\cite[incidence companion, Section~2 and Theorem~2.1]{g26}
to the long coefficient $\alpha$ and the short coefficient $\beta$.
Its parameter inequalities are Eq.~\eqref{eq:tools_incidence_range}.
Taking the squarefree product of the allowed primes gives
part~\ref{itm:tools_incidence_smooth}. To include a prime equal to
$x^\delta$ when the smooth-prime bound is stated strictly, increase
$\delta$ by a sufficiently small fixed amount inside the strict parameter range.
For part~\ref{itm:tools_incidence_witness}, the three divisor conditions are
precisely the hypotheses of the witness extension~\cite[incidence companion, Definition~9.1 and Corollary~9.2]{g26}.
That result also includes the small-modulus range by the bilinear
Bombieri--Vinogradov estimate. The dense-modulus extension~\cite[incidence companion, Corollary~9.3]{g26}
gives part~\ref{itm:tools_incidence_dense} with the strict gap
$\delta-\delta'>0$. These estimates use the same coprime mean and are
uniform for the coefficient bounds and compact strict parameter ranges
in the statement. Lemma~\ref{lem:tools_divisor_weights} gives the weighted assertion.
\end{proof}

Bounds for divisor moments control the progressions discarded when the coefficients are truncated.

\begin{lemma}[Divisor moments in progressions]
\label{lem:divisor_moment_tools}
Fix $D,C>0$. Uniformly for $1<y\le x^C$, $q\ge1$ and any residue $b$ modulo $q$, the divisor moment bounds of~\cite[Lemma~1.3(ii),(iii)]{pol14} give a constant $B$ depending only on $D,C$ such that
\begin{equation*}
 \sum_{n\le y}\tau(n)^D\ll y(\log x)^B,\qquad
 \sum_{\substack{n\le y\\n\equiv b\pmod q}}\tau(n)^D
 \ll_\epsilon \frac yq\tau(q)^B(\log x)^B+x^\epsilon
\end{equation*}
for every fixed $\epsilon>0$.
\end{lemma}
\begin{proof}
The moment estimates hold for each fixed divisor power. Their $x^{o(1)}$ term is bounded by $O_\epsilon(x^\epsilon)$ for every fixed $\epsilon>0$.
\end{proof}

A smooth factor can supply the small-modulus cancellation required of a convolution.

\begin{lemma}[A smooth factor and the Siegel--Walfisz property]
\label{lem:smooth_factor_siegel_walfisz}
In Definition~\ref{def:tools_distribution_norm}, a smooth sequence $\psi$ at scale
$x^\rho\le N\le x^C$ has the Siegel--Walfisz property for fixed $\rho,C>0$~\cite[proof of Lemma~3.4(iii)]{pol14}.
If $\beta$ has this property at scale $N$ and $\alpha$ is any coefficient
sequence at scale $1\le M\le x^C$, then $\alpha*\beta$ has the property at
scale $MN$.
\end{lemma}
\begin{proof}
The first assertion is the smooth-factor case of the cited argument. For the second, fix the progression
modulus $q$, the primitive class $b$, and the auxiliary coprimality modulus $s$.
In both terms of the discrepancy, the outer variable $m$ from $\alpha$
must be coprime to $qs$. Its inner discrepancy is that of
$\beta 1_{(\cdot,s)=1}$ at $b m^{-1}\pmod q$. Sum its Siegel--Walfisz
bound against $|\alpha(m)|$, using Lemma~\ref{lem:divisor_moment_tools} to bound
$\sum_m|\alpha(m)|\ll M(\log x)^{O(1)}$. Increasing the input logarithmic
saving proves the assertion for every output saving.
\end{proof}

We record the factor lengths and divisibility hypotheses under which the three distribution estimates apply.

\begin{lemma}[Type I, II and III estimates on densely divisible moduli]
\label{lem:polymath_dense_sums}
Let $0<\omega<1/4$, $0<\delta<1/4+\omega$ and $0<\sigma<1/2$ be fixed.
For $r\ge1$, let $\mathcal Q$ be any family of squarefree moduli in
$\mathcal D^{(r)}(x^\delta)$ up to $x^{1/2+2\omega}$.
Use the distribution estimate and the coefficient hypotheses of
Definition~\ref{def:tools_distribution_norm}. Parts~\textup{(a)}, \textup{(b)}, and \textup{(c)}
use, respectively, parts~\textup{(i)--(iii)}, \textup{(iv)}, and \textup{(v)} of the distribution theorem in~\cite[Theorem~2.8]{pol14}.

\textup{(a)} Let $\alpha,\beta$ have scales $M,N$ with $MN\asymp x$, and
suppose $\beta$ has the Siegel--Walfisz property. If
$x^{1/2-\sigma}\ll N\ll x^{1/2-2\omega-c}$ for some fixed $c>0$,
then $\alpha*\beta$ satisfies the distribution estimate on $\mathcal Q$
under the corresponding condition
\begin{equation*}
\begin{array}{c|l}
 r&\text{condition}\\ \hline
 1&54\omega+15\delta+5\sigma<1,\\
 2&56\omega+16\delta+4\sigma<1,\\
 4&(160/3)\omega+16\delta+(34/9)\sigma<1,\quad64\omega+18\delta+2\sigma<1.
\end{array}
\end{equation*}

\textup{(b)} For $r=1$, the same bilinear conclusion holds if
$68\omega+14\delta<1$ and $x^{1/2-2\omega-c}\ll N\ll x^{1/2}$ for a
sufficiently small fixed $c>0$.

\textup{(c)} For $r=1$ suppose $\omega<1/12$ and
$\sigma>1/18+(28/9)\omega+(2/9)\delta$.
Let $\alpha$ be a coefficient sequence at scale $M\gg1$ and
$\psi_j$ smooth sequences at scales $N_j$ for $1\le j\le3$. If
\begin{equation*}
 MN_1N_2N_3\asymp x,\qquad x^{2\sigma}\ll N_j\ll x^{1/2-\sigma},\qquad
 N_jN_k\gg x^{1/2+\sigma}\quad(j\ne k),
\end{equation*}
then $\alpha*\psi_1*\psi_2*\psi_3$ satisfies the distribution estimate on $\mathcal Q$.
\end{lemma}
\begin{proof}
For $K=0$, use the distribution hypotheses of~\cite[Definitions~2.1, 2.2, and~2.6]{pol14} and
take $I$ to be the finite set of primes dividing members of $\mathcal Q$.
The Chinese remainder theorem realizes every coherent primitive system
by one unit modulo $P_I:=\prod_{p\in I}p$. Restriction to $\mathcal Q$ only
decreases the absolute discrepancy sum. Lemma~\ref{lem:tools_divisor_weights}
supplies every fixed divisor power.
\end{proof}

Completing the square produces two coprime modulus factors whose local sums can be treated separately.

\begin{lemma}[The two coprime modulus factors in the completed square]
\label{lem:tools_completed_square_factors}
Let $u,v,s$ be pairwise coprime squarefree positive integers and define
$D:=uvs$. Let $a$ be a unit modulo $D$, $m$ a unit modulo $us$ and
$n$ a unit modulo $vs$. Write $e_r(z):=\exp(2\pi i z/r)$ and
\begin{equation*}
 K_r(z):=\frac1r\sum_{i,j\bmod r}^{*}e_r(i+j+z/(ij)),\qquad
 T_r(A,d):=\sum_{h\bmod r}^{*}K_r(Ah)e_r(dh).
\end{equation*}
Here the stars restrict each variable to the units. Define
$C_s(A,B;d):=\sum_{h\bmod s}^{*}K_s(Ah)\overline{K_s(Bh)}e_s(dh)$.
For an integer $c$, the relatively prime case of the completed-square formula in the Type~III companion~\cite[Eqs.~(12.5)--(12.9)]{g26} is
\begin{equation}
\begin{aligned}[b]
 &\sum_{h\bmod D}^{*}K_{us}(ah/m)\overline{K_{vs}(ah/n)}e_D(ch)\\
 &\quad=T_u(am^{-1}s^{-3},c(vs)^{-1}) 
          \overline{T_v(an^{-1}s^{-3},-c(us)^{-1})}\\
 &\qquad\quad\cdot C_s(am^{-1}u^{-3},an^{-1}v^{-3};c(uv)^{-1}). \end{aligned}\label{eq:tools_coprime_square}
\end{equation}
Every inverse is taken modulo the subscript of its factor.
\end{lemma}
\begin{proof}
For coprime $r,t$, split the two variables defining $K_{rt}$ by
the Chinese remainder theorem. Since $e_{rt}(z)=e_r(zt^{-1})e_t(zr^{-1})$,
rescaling both local variables gives
$K_{rt}(z)=K_r(zt^{-3})K_t(zr^{-3})$.
Apply this identity to the two Kloosterman sums on the left of
Eq.~\eqref{eq:tools_coprime_square} and split $e_D(ch)$ into its three
local characters. The sums over the components of $h$ modulo $u,v,s$
give the displayed factors. Conjugating the $v$-factor accounts for
the sign of its second argument.
\end{proof}

\subsection{The ordered five-prime minorant}

Ordering the five primes distinguishes the two error terms in the minorant and fixes their multiplicities.

\begin{lemma}[The two ordered five-prime errors]
\label{lem:ordered_five_prime_inputs}
Fix $a,I,c$, define $L:=1-a$, $\lambda:=1-2a$, $b:=8a-3$ and $\zeta:=1-I-a$, and suppose
\begin{equation}
 \frac25<a<\frac5{12},\qquad
 \frac1{10}<\lambda<\zeta<I<a<c<\frac12,\qquad
 2I+3a<2,\quad 3I+7a<4,\quad 2I+a>1.\label{eq:harman_combinatorial_region}
\end{equation}
For $n\in[x,2x]$ write $\alpha_j:=\log_x p_j$ for the exponent of a prime factor bearing label $j$.

\textup{(a)} The errors subtracted from $1_{\mathbb P}$ in the pre-addback minorant are the following nonnegative labeled counts. Each factorization satisfying the listed inequalities is counted once in the incidence companion's expansion~\cite[Sections~11.2--11.6]{g26}.
\begin{equation}
\begin{aligned}[b]
 E_1(n):\quad &n=p_1p_2p_3p_4p_5,\quad
    \lambda<\alpha_4<\alpha_3<\alpha_2<\alpha_1<a,\quad p_5>p_4,\\
 &\alpha_1+\alpha_2<a,\qquad \alpha_2+\alpha_3+\alpha_4>L;\\
 E_2(n):\quad &n=p_2p_3p_4p_5p_6,\quad
    \lambda<\alpha_j<b\quad (2\le j\le6),\\
 &p_2,p_4>p_3,\qquad p_6>p_5,\qquad
   \alpha_2+\alpha_4<a,\quad \alpha_3+\alpha_4+\alpha_5>L . \end{aligned}\label{eq:ordered_five_prime_errors}
\end{equation}
In particular the literal function $1_{\mathbb P}-E_1-E_2$ depends on $a$ and $x$, independently of $I$ within Eq.~\eqref{eq:harman_combinatorial_region}.

\textup{(b)} Before extracting $E_1$, the positive Buchstab remainder in the incidence companion~\cite[Eq.~(11.8)]{g26} is
\begin{equation}
 \Gamma_5(n):=
 \sum_{\substack{n=p_1p_2p_3p_4m\\
                  \lambda\le\alpha_4<\alpha_3<\alpha_2<\alpha_1<a\\
                  \alpha_1+\alpha_2<a,\ \alpha_3<\zeta}}
  1_{P^-(m)\ge p_4},
 \qquad P^-(1):=+\infty ,\label{eq:harman_gamma_five}
\end{equation}
where $P^-(m)$ is the least prime factor for $m>1$. One has $0\le E_1\le\Gamma_5$. On squarefree integers away from $p_4=x^\lambda$, the complementary part $\Gamma_5-E_1$ is given by the triple cutoff $\alpha_2+\alpha_3+\alpha_4\le L$ for all sufficiently large $x$.

\textup{(c)} Call a pair eligible if its product is at least $x^a$. Assign each eligible labeling to its first eligible pair in lexicographic order, as in~\cite[Section~4.2]{g26}. Let $A_j$ count the assigned labelings of $E_j$, and $B_j$ those without an eligible pair. Then $E_j=A_j+B_j$, and
\begin{equation*}
 1_{\mathbb P}-E_1-E_2+A_1+A_2=1_{\mathbb P}-B_1-B_2 .
\end{equation*}
\end{lemma}
\begin{proof}
For (a), the first positive Buchstab remainder and the reversal of the second remainder give the two counts and their signs in the incidence companion~\cite[Sections~11.2--11.6, Eqs.~(11.6), (11.11), (11.13), (11.16), and~(11.17)]{g26}. The strict ordering and lower endpoints in Eq.~\eqref{eq:ordered_five_prime_errors} are those of the literal errors. For the reversal, on the limiting simplex $\sum_j\alpha_j=1$, suppose all exponents are at least $\lambda$ and no subset sum belongs to $[a,L]$. Each pair has sum at most $1-3\lambda<L$ and hence strictly less than $a$. Each triple has sum at least $3\lambda>a$ and hence strictly greater than $L$. Summing the four pair inequalities containing a fixed index gives $1+3\alpha_j<4a$. Thus $\alpha_j<(4a-1)/3<\zeta$ by Eq.~\eqref{eq:harman_combinatorial_region}. Up to boundary equalities, the reversal remainder (denoted by $\Upsilon_3$) agrees with $E_2$ on this set. The preceding cited reversal groups the signed difference on the remaining tuples by a Type~II subset, retaining its boundary terms. The two final counting rules in Eq.~\eqref{eq:ordered_five_prime_errors} involve $a$ alone.

For (b), Eq.~\eqref{eq:harman_gamma_five} is the initial remainder before the triple cutoff. The two leading exponents satisfy $2\alpha_3<\alpha_1+\alpha_2<a$ and $a/2<\zeta$ by $2I+3a<2$, so the condition $\alpha_3<\zeta$ is automatic. The product of the four explicit primes is less than $x^{2a}<x$, giving $m>1$. If $m$ were composite, its two least prime factors counted with multiplicity would each be at least $p_4\ge x^\lambda$. This would imply $n\ge x^{6\lambda}>2x$ for sufficiently large $x$. Thus $m$ is prime, and on the stated squarefree range $m>p_4$. The strict triple cutoff picks out exactly $E_1$. Every $E_1$ labeling is included in $\Gamma_5$ even without the squarefreeness restriction. Part (c) follows by the disjoint partition according to the first eligible pair.
\end{proof}

To transfer distribution to the minorant, we must control the products selected by this ordering on the same moduli.

\begin{lemma}[Distribution transfer for the literal minorants]
\label{lem:harman_minorant_transfer}
Use Eq.~\eqref{eq:harman_combinatorial_region} and suppose $\theta+a<1$. Fix a family of squarefree moduli $q\le x^\theta$ and coherent primitive residues. Assume the following three discrepancy estimates on that same family, with arbitrary logarithmic saving, the fixed divisor bounds, and uniformity under the smooth scale subdivisions required by the decomposition:
\begin{enumerate}[label=(\alph*)]
\item The bilinear estimate applies when the shorter factor has exponent between $a$ and $1/2$ and both factors have the Siegel--Walfisz property.
\item The long-smooth-factor estimate applies to products $MN\asymp x$ with the smooth factor of length $N\ge x^I$ and the required Siegel--Walfisz property of the complementary coefficient.
\item The three-smooth-factor estimate applies to the divisor-bounded residual coefficient and the three smooth factors at lengths $MN_1N_2N_3\asymp x$, $x^{1-2c}\ll N_i\ll x^c$ and $N_iN_j\gg x^{1-c}$ for $i\ne j$.
\end{enumerate}
For the original smooth-modulus implementation at $\theta=1/2+2\omega$ with smoothness exponent $\delta$, the transition to the upper bilinear estimate at a fixed shorter-factor exponent $h<1/2$ uses the scalar tests from the incidence companion~\cite[Eq.~(10.3)]{g26}
\begin{equation}
 h>\tfrac14+14\omega+4\delta,\qquad 68\omega+14\delta<1 .\label{eq:harman_upper_handoff}
\end{equation}
For the distribution transfer, assume small fixed slack in the length ranges used to apply the three discrepancy estimates. Then the incidence companion's minorant transfer~\cite[Section~10 and Theorem~11.1]{g26} gives the same discrepancy estimate for $1_{\mathbb P}-E_1-E_2$. If the bilinear input also covers the prime-product boxes for each first eligible pair and their positive boundary majorants in the interval subdivision of~\cite[Section~4.3]{g26}, including the endpoint padding up to $2x^{1-3\lambda}$, then the same conclusion holds with the error replaced by $24\,1_{\mathcal S_5(a;x)}$. Here $\mathcal S_5(a;x)$ consists of squarefree products of five primes in $[x,2x]$ all of whose pair products are less than $x^a$.
\end{lemma}
\begin{proof}
Eq.~\eqref{eq:harman_upper_handoff} gives sufficient conditions for the upper bilinear estimate at exponent $h$, as in the incidence companion~\cite[Section~10.1, Eq.~(10.3)]{g26}. The three discrepancy estimates and the strict parameter inequalities give the parametric Harman minorant. Its literal form is $1_{\mathbb P}-E_1-E_2$ by Lemma~\ref{lem:ordered_five_prime_inputs}. For the second assertion use the first-pair partition in that lemma. The assumed interior and positive boundary estimates transfer each eligible count $A_j$ on the same moduli, by interval subdivision. On a residual tuple, each complementary triple exceeds $x^{1-a}$. Multiplication of the four pair inequalities containing any fixed $p_i$ gives $np_i^3<x^{4a}$, hence $p_i<x^{(4a-1)/3}$. Dividing $n\ge x$ by two disjoint pair products gives $p_i>x^\lambda$. Since $(4a-1)/3<\min(a,b)$, the remaining individual cutoffs are automatic. For five distinct primes the first error has four labelings: its smallest prime is $p_4$ and each choice of $p_5$ forces the other labels. The second has $\binom53\cdot2=20$ labelings by choosing the three primes at labels $2,3,4$, giving their minimum label $3$, and ordering the last two primes. The repeated-prime terms and their coprime means cost at most $x^{1-\lambda+o(1)}+x^{\theta+a+o(1)}$ in the summed discrepancy by the prime-square bound of the incidence companion~\cite[Section~11.6]{g26}. Both exponents are below one, which completes the transfer.
\end{proof}

\subsection{Fourier transforms and sheaf estimates}

We fix the Fourier and weight conventions used to pass between sheaves and their trace functions.

\begin{lemma}[Constructible sheaves, Fourier inversion, and weights]
\label{lem:tools_sheaf_formalism}
Work with bounded constructible $\overline{\mathbb Q}_\ell$-complexes
over a finite field of characteristic $p\ne\ell$, using geometric
Frobenius and an embedding into $\mathbb C$ for weights. Fix a
nontrivial additive character $\psi$ of $\mathbb F_p$ and extend it
by the field trace. In the geometric statements one may pass to the
algebraic closure.
\begin{enumerate}[label=(\alph*),ref=(\alph*)]
\item\label{itm:tool_sheaf_operations}
The six operations satisfy composition, proper and compact-support base
change, the projection formula, and Verdier duality~\cite{bbd82}. Finite morphisms
have no higher direct images on ordinary constructible sheaves. On a
smooth curve the intermediate extension of a lisse sheaf $L[1]$ from
a dense open $j$ is $(j_*L)[1]$, with boundary stalk the inertia
invariants in degree $-1$. On an irreducible singular curve take this
extension on its normalization and push it forward.
The alternating trace of compactly supported cohomology of a separated
finite-type scheme is the sum of the stalk traces over its rational points~\cite[Rapport, Theorem~3.2]{del77}.
\item\label{itm:tool_perverse_fourier}
For the projections $\pi_1,\pi_2$ from affine $d$-space times its dual,
define the Fourier transform by
\begin{equation}
 \operatorname{FT}_d(A):=
 R\pi_{2!}(\pi_1^*A\otimes\mathcal L_\psi(x\cdot\xi))[d].\label{eq:expanded_fourier_definition}
\end{equation}
It is a perverse equivalence~\cite[Theorem~1.3.2.3]{l87}, takes pure perverse weight $w$ to weight
$w+d$~\cite[Theorem~2.2.1]{kl85}, and obeys
\begin{equation}
 \operatorname{FT}_d\operatorname{FT}_d(A)\simeq[-1]^*A(-d).\label{eq:expanded_fourier_inversion}
\end{equation}
Here $[-1]$ is multiplication by $-1$ and $(-d)$ is the Tate twist.
\item\label{itm:tool_perverse_weights}
A simple perverse sheaf is the intermediate extension of a shifted
irreducible local system on a smooth dense open of its irreducible
support. Intermediate extension preserves purity, and pure perverse
sheaves are geometrically semisimple~\cite[Corollary~5.3.2 and Theorem~5.3.8]{bbd82}. A mixed complex of weights
at most $w$ has ordinary degree-$i$ stalks of weights at most $w+i$.
For a full-support intermediate extension $P$ of a shifted lisse sheaf
on a smooth surface,
\begin{equation}
 \mathcal H^i(P)=0\quad(i\notin\{-2,-1\}),\qquad
 \dim\operatorname{supp}\mathcal H^{-1}(P)\le0.\label{eq:expanded_strict_support}
\end{equation}
\item\label{itm:tool_curve_cohomology}
Let $U$ be a smooth geometrically connected affine curve with smooth
projective completion $X$, and let $L$ be lisse of rank $r$ on $U$.
Over the algebraic closure the Euler characteristic formula is~\cite[Section~2.3, Eq.~(2.3.1)]{k88}
\begin{equation*}
 \chi_c(U,L)=r\chi_c(U,\overline{\mathbb Q}_\ell)
 -\sum_{a\in X\setminus U}\operatorname{Swan}_a(L).
\end{equation*}
The dual of $H_c^2(U,L)$ is $H^0(U,L^\vee(1))$.
If $L$ is pure of weight $w$ over the finite field and $j:U\hookrightarrow X$,
then $H^i(X_{\overline{\mathbb F}_p},j_*L)$ is pure of weight $w+i$~\cite{bbd82,d80}.
\end{enumerate}
\end{lemma}
\begin{proof}
Part~\ref{itm:tool_sheaf_operations} uses the constructible six-operation
formalism and curve intermediate extension in Beilinson, Bernstein,
and Deligne~\cite[Sections~2.1--2.2]{bbd82}. The trace identity is the compact-support trace formula. A finite map has
zero-dimensional geometric fibers, so proper base change gives
vanishing of its higher direct images. Applying this to normalization
gives the stated description at a singular point.
For part~\ref{itm:tool_perverse_fourier}, inversion and perverse
exactness are Laumon~\cite[Theorem~1.2.2.1, Corollary~1.2.2.3, and
Theorem~1.3.2.3]{l87}. The weight shift for the displayed normalization
is Katz and Laumon~\cite[Corollary~2.1.5 and Theorem~2.2.1]{kl85}.
For part~\ref{itm:tool_perverse_weights}, use the classification,
purity, and geometric semisimplicity theorems in Beilinson, Bernstein,
and Deligne~\cite[Theorem~4.3.1, Corollary~5.3.2, and Theorem~5.3.8]{bbd82}.
The ordinary stalk bound is the defining weight bound for a complex.
For the surface estimate, on the dense lisse open only degree $-2$
occurs. On the complement the strict boundary support condition
for intermediate extension bounds the dimension of the support in
degree $i$ by $-i-1$. Together with the ordinary amplitude $[-2,0]$
this gives Eq.~\eqref{eq:expanded_strict_support}~\cite[Corollaries~1.4.24--1.4.25 and Proposition~2.2.4]{bbd82}.
For part~\ref{itm:tool_curve_cohomology}, apply the
Grothendieck--Ogg--Shafarevich formula and curve duality. Purity follows by applying
middle-extension purity to $(j_*L)[1]$ and proper pushforward to
the point.
\end{proof}

The local Fourier transforms determine the rank and local behavior of the sheaf underlying the Kloosterman sums.

\begin{lemma}[Local Fourier transforms and the normalized rank-three sheaf]
\label{lem:tools_local_fourier}
Use the conventions of Lemma~\ref{lem:tools_sheaf_formalism}. For the
rank-three and monomial assertions assume $p>3$.
\begin{enumerate}[label=(\alph*),ref=(\alph*)]
\item\label{itm:tool_kl_three}
The normalized Kloosterman sheaf $\mathcal K:=\operatorname{Kl}_3(\psi)(1)$
is lisse of rank three and pure of weight zero on $\mathbb G_m$.
For every finite extension $E/\mathbb F_p$, writing
$\psi_E(x):=\psi(\tr_{E/\mathbb F_p}[x])$, its trace at
$a\in E^\times$ is
\begin{equation*}
 K_{3,E}(a):=|E|^{-1}\sum_{u,v\in E^\times}\psi_E(u+v+a/(uv)).
\end{equation*}
At zero there is one unipotent Jordan block of size three, with
geometric Frobenius eigenvalue $|E|^{-1}$ on the invariant line over $E$~\cite[Theorems~4.1.1 and~7.4.3]{k88}.
At infinity its geometric inertia representation is
$[3]_*\mathcal L_\psi(3u)$ for the map $x=u^3$~\cite[Proposition~0.8]{f10}.
\item\label{itm:tool_stationary_phase}
For a middle extension on the affine line, the local contributions
to its Fourier transform at infinity form the stationary-phase direct sum~\cite[Proposition~2.3.3.1(iii) and Theorem~2.4.3]{l87}. A nontrivial
tame character at a finite singular point $a$ contributes a nonzero
tame factor of the same dimension tensored with
$\mathcal L_\psi(\pm a\xi)$, with sign determined by the Fourier
convention. An original infinity summand with slopes at most one has
zero infinity-to-infinity transform. In particular a tame finite
singularity at zero contributes a tame summand at Fourier infinity.
\item\label{itm:tool_finite_fourier}
For a perverse sheaf $P$ on the affine line and $P':=\operatorname{FT}_1(P)$,
the nearby- and vanishing-cycle sequence at a finite Fourier point $a$ is
\begin{equation}
 0\longrightarrow\mathcal H^{-1}(P'_a)
 \longrightarrow(\mathcal H^{-1}P')_{\bar\eta_a}
 \longrightarrow R^{-1}\Phi_a(P')
 \longrightarrow\mathcal H^0(P'_a)\longrightarrow0 .\label{scg:vanishing-sequence}
\end{equation}
The two end stalks have trivial geometric inertia. At $a=0$ the middle
vanishing-cycle term identifies functorially with the infinity-to-zero
local Fourier transform of the original generic inertia representation
at infinity, with the perverse shift removed~\cite[Proposition~2.3.2.1(iii) and Lemma~2.4.2.1(ii)]{l87}.
\item\label{itm:tool_cubic_transform}
For $d\ne0$ the infinity-to-zero local Fourier transform of
$[3]_*\mathcal L_\psi(3du)$, with $x=u^3$, is the pushforward along
$\xi=-d/u^2$ of $\mathcal L_\psi(2du)$ tensored with
$\mathcal K_{\chi_2}(-3du)$ and the unramified Gauss factor.
This is the cubic-cover case of Fu's formula~\cite[Theorem~0.1(iii)]{f10} and has rank two. For $d=1-q$ and $q\ne1$, the derivative coordinate
and phase are
\begin{equation}
 \xi:=\frac{q-1}{u^2},\qquad b:=2(1-q)u .\label{eq:expanded_fu_coordinates}
\end{equation}
\end{enumerate}
\end{lemma}
\begin{proof}
For part~\ref{itm:tool_kl_three}, Katz's description
gives the trace, weight two before twisting, and the single Jordan
block with Frobenius eigenvalue one on the invariant line. A Tate
twist by one lowers the weight by two and multiplies each Frobenius
eigenvalue over $E$ by $|E|^{-1}$. Fu's local description
gives the geometric inertia description at infinity for $p>3$ and
trivial multiplicative characters.
Part~\ref{itm:tool_stationary_phase} follows from Laumon's local
stationary-phase decomposition and its slope ranges~\cite[Proposition~2.3.3.1(iii),
Theorem~2.4.3, and Proposition~2.5.3.1(ii)]{l87}. For
part~\ref{itm:tool_finite_fourier}, take ordinary cohomology in the
nearby- and vanishing-cycle triangle for a perverse sheaf on a curve.
The canonical identification at zero is the local Fourier comparison
in Laumon~\cite[Section~2.3.2, Proposition~2.3.2.1(iii), and
Lemma~2.4.2.1(ii)]{l87}. For part~\ref{itm:tool_cubic_transform},
apply the local transform formula with the cover $u^3$ and the
linear phase $3du$. Its hypotheses $1<3$, $1<p$, $d\ne0$, and
$p\nmid 2\cdot3\cdot1\cdot(1-3)$ hold. Its derivative expression is
$-(3d)/(3u^2)=-d/u^2$ and the transformed phase is $3du+u^3(-d/u^2)=2du$.
The derivative cover has degree two, giving the asserted rank.
\end{proof}

Uniform estimates for the resulting trace functions require control of complexity throughout the construction.

\begin{lemma}[Uniform complexity for a fixed sheaf construction]
\label{lem:tools_sheaf_complexity}
Fix ambient projective embeddings and their dimensions. Start from
bounded-complexity constructible complexes over finite fields of
characteristic $p\ne\ell$. Apply a fixed finite sequence of the six
operations, tensor products, duals, Fourier transforms, passage to
ordinary cohomology or simple perverse constituents, and intermediate
extensions. Assume that all morphisms have bounded complexity in the
chosen embeddings. Then the output has bounded complexity, stalk
dimensions, and degrees of supports of simple constituents. It admits
a stratification with bounded degrees on which its cohomology sheaves
are lisse. In generic base change one may choose the good dense open
with bounded-degree complement~\cite[Theorems~6.8, 6.15, 6.23, and~6.27]{sffk23}. The bounds depend only on the given
complexity bounds, embeddings, and construction. The fixed rank-three
Kloosterman and Artin--Schreier sheaves used here satisfy the input
bounds, as do the graphs of the fixed rational maps on the open sets
where their denominators are invertible~\cite[Type~III companion, Section~4.3]{g26}.
\end{lemma}
\begin{proof}
Use the bounds for the six operations, simple factors, and intermediate
extensions of Sawin, Forey, Fres\'an, and Kowalski~\cite[Theorems~6.8
and~6.15 and Corollary~6.16]{sffk23}. Ordinary cohomology, strata,
and generic base change are controlled by their Theorem~6.23,
Proposition~6.24, Lemma~6.26, and Theorem~6.27. For Betti numbers,
the starting sheaves, and Fourier transforms use Proposition~7.1,
Corollary~7.4, and Propositions~7.5 and~7.18 of the same work
(with its arXiv v4 numbering). Represent each rational map by its graph,
adjoining inverse-denominator variables on its domain. The fixed number
and degrees of the graph equations bound its complexity. Composing the
finitely many bounds gives a constant uniform in the residue parameters
and in $p$.
\end{proof}

\subsection{Sieve profiles, the signed hybrid bound, and restoration}

Deleting a coordinate changes the fragment integral. The erasure bound controls this change after summing over the deleted coordinate.

\begin{lemma}[Erasure for the fragment measure]
\label{lem:fragment_erasure_input}
Fix $\zeta,S>0$ and an integer $k>1$. With the normalization of
\cite[Sections~2.1--2.2, Lemma~2.1]{g26}, let $\Pi_\zeta$ be the Poisson
process of intensity $\d u/u$ on $(0,\zeta]$ and define
$\nu:=e^{\gamma_E}\zeta\operatorname{Law}(\Pi_\zeta)$, where $\gamma_E$
is Euler's constant. Write $|X|$ for the sum of the fragments in $X$ and
$E_i$ for integration in the $i$th coordinate against $\nu$. If
$f\in L^2(\nu^k)$ vanishes outside $\sum_i|X_i|\le S$, then
\begin{equation*}
 \sum_{i=1}^k\|E_i f\|_{L^2(\nu^{k-1})}^2
 \le \frac{Sk\log k}{k-1}\|f\|_{L^2(\nu^k)}^2 .
\end{equation*}
\end{lemma}
\begin{proof}
By Lemma~\ref{scp:law}, the image of $\nu$ under $X\mapsto |X|$ has
density at most one. Define $t_i:=|X_i|$ and
$a_i:=S-\sum_{j\ne i}t_j$. When $a_i>0$, the fiber in the support has
$t_i\le a_i$. For $w_i:=a_i+(k-1)t_i$, its reciprocal satisfies
\begin{equation*}
 \int_{t_i\le a_i}\frac{\d \nu(X_i)}{w_i}
 \le \int_0^{a_i}\frac{\d t}{a_i+(k-1)t}
 =\frac{\log k}{k-1}.
\end{equation*}
If $a_i<0$ the fiber is empty, and if $a_i=0$ it has measure zero by
absolute continuity. Weighted Cauchy--Schwarz therefore bounds $|E_i f|^2$
by $\log(k)/(k-1)$ times the integral of $w_i|f|^2$ on the fiber.
Integrate in the retained coordinates and sum over $i$. On the support,
$\sum_i w_i=kS$, giving the inequality.
\end{proof}

The seven pairing limits enter a single lower bound for the prime-weighted square at a detected coordinate.

\begin{lemma}[Signed hybrid bound from seven pairing limits]
\label{lem:tools_signed_tail_hybrid}
The argument for one detected coordinate of the $39$-coordinate profile in~\cite[Proposition~6.1]{g26} gives the following moment inequality. Define
$\mathcal M_x(f):=\int f\,\d \lambda_x$ for positive measures $\lambda_x$.
Let $p,b$ be nonnegative weights, define $r:=p-b$, and let
$A,B_0,B_1,B_C,T$ be real functions with $A=B_C+T$ on $\{b>0\}$.
All these data may depend on $x$. Assume that the displayed moments
are finite and that, for fixed $J_0,J_1,E\ge0$ and $0\le\kappa\le1$,
\begin{equation*}
\begin{aligned}
 \mathcal M_x(pAB_0)&\longrightarrow J_0,&
 \mathcal M_x(pB_0^2)&\longrightarrow J_0,\\
 \mathcal M_x(pB_0B_1)&\longrightarrow 0,&
 \mathcal M_x(pB_1^2)&\longrightarrow J_1,\\
 \mathcal M_x(rAB_1)&\longrightarrow (1-\kappa)J_1,&
 \mathcal M_x(b B_CB_1)&\longrightarrow\kappa J_1,\\
 \mathcal M_x(bB_1^2)&\longrightarrow\kappa J_1,&
 \limsup_{x\to\infty}\mathcal M_x(bT^2)&\le E.
\end{aligned}
\end{equation*}
Then $\liminf_{x\to\infty}\mathcal M_x(pA^2)
\ge J_0+(\sqrt{J_1}-\sqrt{\kappa E})_+^2$.
\end{lemma}
\begin{proof}
Using $p=r+b$ and the support identity gives
$\mathcal M_x(pAB_1)=J_1+\mathcal M_x(bTB_1)+o(1)$.
Cauchy--Schwarz for $b\,\d \lambda_x$ bounds the lower limit of the last
mixed moment by $-\sqrt{\kappa EJ_1}$.
For each fixed $\alpha\ge0$, expand
$\mathcal M_x(p(A-B_0-\alpha B_1)^2)\ge0$ and take the lower limit.
The resulting lower bound for $\mathcal M_x(pA^2)$ is
$J_0+2\alpha(J_1-\sqrt{\kappa EJ_1})-\alpha^2J_1$.
For $J_1>0$ its maximum occurs at
$\alpha=(1-\sqrt{\kappa E/J_1})_+$, and for $J_1=0$ take $\alpha=0$.
\end{proof}

Imposing arithmetic support removes mass from the profile. We estimate its effect separately on each component.

\begin{lemma}[Componentwise support restoration]
\label{lem:tools_component_restoration}
The proof of the restoration inequality for the $39$-coordinate profile in~\cite[Theorem~8.1]{g26} applies in the following setting. Let
$P$ be multiplication by $1_O$ on $L^2(\Omega)$, and let $C,T$
be bounded self-adjoint operators. Suppose
$D:=C-T$ satisfies $0\le D\le\Gamma\operatorname{Id}$ and
$T+\operatorname{Id}\ge\gamma\operatorname{Id}$.
Define $I:=\|F\|^2>0$ and suppose
$\langle F,(C-\operatorname{Id})F\rangle/I\ge\mu$.
Let $p_j\ge0$ be a finite measurable partition of $1_{\Omega\setminus O}$,
so that $\sum_j p_j=1_{\Omega\setminus O}$. Suppose
\begin{equation*}
 \int p_j|F|^2\le IA_j,\qquad \int p_j|CF|^2\le IM_j,\qquad
 \langle F,DF\rangle\le Ib .
\end{equation*}
For every $t>\max(0,\gamma)$,
\begin{equation*}
 \frac{\langle PF,(T-\operatorname{Id})PF\rangle}{I}
 \ge\mu-b-\frac{\Gamma b}{t}
       -2\sum_j\sqrt{A_jM_j}-(t-\gamma)\sum_j A_j .
\end{equation*}
\end{lemma}
\begin{proof}
Define $e:=(1-P)F$, $u_j:=I^{-1}\int p_j|F|^2$ and $u:=\sum_j u_j$.
Then $\|e\|^2=Iu$ and $\langle e,F\rangle=Iu$.
Expanding $PF=F-e$ gives
\begin{equation*}
\begin{aligned}
 \langle PF,(T-\operatorname{Id})PF\rangle
 ={}&\langle F,(C-\operatorname{Id})F\rangle-\langle F,DF\rangle
       -2\operatorname{Re}\langle e,CF\rangle\\
 &+2\operatorname{Re}\langle e,DF\rangle
       +\langle e,(T+\operatorname{Id})e\rangle .
\end{aligned}
\end{equation*}
Cauchy--Schwarz on each $p_j$ bounds $|\langle e,CF\rangle|/I$
by $\sum_j\sqrt{u_jM_j}$. Since $D^2\le\Gamma D$, we have
$\|DF\|^2\le\Gamma Ib$, so $|\langle e,DF\rangle|/I\le\sqrt{u\Gamma b}$.
The last quadratic form is at least $\gamma Iu$.
Use $2\sqrt{u\Gamma b}\le tu+\Gamma b/t$ and then
$u_j\le A_j$ with $t-\gamma>0$.
\end{proof}

\subsection{Domains and arithmetic inputs}
\label{subsec:sieve-domains-and-arithmetic-inputs}

Fix an admissible set $\mathcal H:=\{h_1,\ldots,h_k\}$ with $k:=38$.
We use a fragment measure to express sieve masses and coordinate
marginals as integrals.

\begin{definition}[Fragment measure and profiles]
\label{def:fragment-measure-and-profiles}
Fix a largest-fragment cutoff $\zeta>0$ and take the measure $\nu$
of Lemma~\ref{lem:fragment_erasure_input}. For a fragment configuration $X$,
its total $|X|$ is the sum of its fragments, counted with multiplicity.
A profile in $k$ coordinates is a real function in $L^2(\nu^k)$.
All norms and inner products use the corresponding product measure.
Define $I(U):=\|U\|^2$ and the coordinate integration operator by
\begin{equation*}
(E_iU)(X_1,\ldots,\widehat X_i,\ldots,X_k)
:=\int U(X_1,\ldots,X_k)\,\d \nu(X_i).
\end{equation*}
The hat indicates that the $i$th coordinate is omitted.
\end{definition}

The image of $\nu$ under $X\mapsto|X|$ is
$\rho_D(t/\zeta)\d t$, where $\rho_D$ is the Dickman function and
$0\le\rho_D\le1$; a proof, including the normalization, is given in
Lemma~\ref{scp:law}.

We use the following total-size cutoff, arithmetic normalization, and hybrid parameter.

\begin{definition}[Fixed parameters]
\label{def:fixed-sieve-parameters}
Define
\begin{equation*}
\begin{gathered}
S:=\frac{1379373467}{1312494500},\qquad
\rho_*:=\frac{2624989}{10000000},\qquad
\overline\kappa:=\frac{46653544162031}{500000000000000000},\\
0<\ell<1,\qquad
d_h:=\overline\kappa(1/\ell-1).
\end{gathered}
\end{equation*}
All outer profiles vanish when $\sum_{i=1}^k|X_i|>S$.
\end{definition}

\begin{samepage}
We distinguish the full arithmetic supports from their cap relaxations
to quantify the loss from imposing the required factorization conditions.

\begin{definition}[Arithmetic domains and restriction]
\label{def:arithmetic-domains-and-restriction}
Let $O$ be the outer domain and let $L_0,L_1,\mathcal C$ be the retained domains on the $k-1$ coordinates left after erasure. The full activated fragment predicates specify these arithmetic domains for the trial under consideration.
Their radius and largest-fragment relaxations are
$\mathcal H_O,\mathcal H_0,\mathcal H_1,\mathcal H_C$, respectively.
The domain inclusions used below are
\begin{equation*}
L_0\subseteq L_1\subseteq\mathcal C,\qquad
O\subseteq\mathcal H_O,\qquad
L_0\subseteq\mathcal H_0,\qquad
L_1\subseteq\mathcal H_1,\qquad
\mathcal C\subseteq\mathcal H_C.
\end{equation*}
Define the restriction operator $PU:=1_OU$ and, for each detected
coordinate $i$, the retained profile $V_i:=E_iU$.
Complements of retained domains are taken in the full product space of the $k-1$ retained coordinates.
\end{definition}
\end{samepage}

Definitions~\ref{def:minorant-and-counting-normalization}--\ref{def:inward-profile-approximation}
specify the arithmetic conditions used in the fixed-profile argument.
Theorem~\ref{arc:seven} derives the seven pairing limits from distribution estimates on the
required products. Section~\ref{sec:actual38_restoration} studies
the erased forms of the frozen $38$-coordinate trial.
Every limit as $x\to\infty$ is taken for each fixed admissible tuple,
fixed profile and fixed approximation data. All arithmetic sums use
the same presieved interval at scale $x$.

The counting normalization relates the arithmetic square to the norm of the chosen profile.

\begin{definition}[Minorant and counting normalization]
\label{def:minorant-and-counting-normalization}
The sieve data satisfy the \emph{counting normalization} if there is
a nonnegative exceptional function $b_x$ and a signed
minorant $\varrho_x:=1_{\mathbb P}-b_x$, with a fixed mean deficit
$0\le\kappa\le\overline\kappa$, and if every arithmetically allowed
profile $U$ has a real sieve sum $A_U(n)$ and positive normalizations
$\mathfrak C_x,\mathfrak P_x$ satisfying
\begin{equation*}
\mathfrak P_x=\rho_*\mathfrak C_x,
\qquad
\frac{1}{\mathfrak C_x}\sum_n A_U(n)^2\longrightarrow I(U).
\end{equation*}
\end{definition}

We specify the seven products of sieve weights whose limits enter the prime numerator.

\begin{definition}[Retained sieve pairings]
\label{def:retained-sieve-pairings}
For each arithmetically allowed profile $U$ and detected coordinate
$i$, define $V:=E_iU$, $V_0:=1_{L_0}V$,
$v:=1_{L_1\setminus L_0}V$ and $V_C:=1_{\mathcal C}V$.
For fixed $\alpha\ge0$, define $H:=\alpha v$.
When $H$ is permitted, let $B_0,B_C,B_H$ be the canonical retained sums associated with
$V_0,V_C,H$, respectively, and define $A:=A_U$. Define
\begin{equation*}
\mathcal M_x(fQ):=\frac{1}{\mathfrak P_x}
\sum_n f(n+h_i)Q(n).
\end{equation*}
With the minorant and normalizations of Definition~\ref{def:minorant-and-counting-normalization},
the sieve data satisfy the \emph{retained pairing condition} if, for every
such $U$, $i$, and fixed $\alpha\ge0$, $H$ is permitted and
\begin{equation}
\begin{aligned}[b]
\mathcal M_x(1_{\mathbb P}AB_0)&\longrightarrow\|V_0\|^2,
&\mathcal M_x(1_{\mathbb P}B_0^2)&\longrightarrow\|V_0\|^2,\\
\mathcal M_x(1_{\mathbb P}B_0B_H)&\longrightarrow0,
&\mathcal M_x(1_{\mathbb P}B_H^2)&\longrightarrow\|H\|^2,\\
\mathcal M_x(\varrho_xAB_H)&\longrightarrow(1-\kappa)\langle V,H\rangle,
&\mathcal M_x(b_xB_CB_H)&\longrightarrow\kappa\langle V,H\rangle,\\
\mathcal M_x(b_xB_H^2)&\longrightarrow\kappa\|H\|^2. \end{aligned}\label{eq:seven-pairing-limits}
\end{equation}
\end{definition}

\noindent\begin{minipage}{\linewidth}
The seven pairings leave a square supported on the exceptional part of the minorant. Its tail requires a separate bound.

\begin{definition}[Exceptional-square bound]
\label{def:exceptional-square-bound}
For each profile $U$ and coordinate $i$ of Definition~\ref{def:retained-sieve-pairings},
let $A_i^0$ be the exact erased sum and define $T_i:=A_i^0-B_C$.
The sieve data satisfy the \emph{exceptional-square condition} if
$A(n)=A_i^0(n)$ whenever $b_x(n+h_i)>0$ for each such $U$ and $i$,
and if a fixed bounded nonnegative kernel $K$ satisfies, for all such $U$ and $i$,
\begin{equation}
\limsup_{x\to\infty}\mathcal M_x(b_xT_i^2)
\le E_i^{\mathrm{tail}}(U):=
\int_{\mathcal C^c}K|E_iU|^2 \d \nu^{k-1}.\label{eq:exceptional-tail-second-moment}
\end{equation}
Here $\mathcal C^c$ is the complement specified in
Definition~\ref{def:arithmetic-domains-and-restriction}.
\end{definition}
\end{minipage}
\par

\begin{samepage}
Approximation from inside the admissible region allows the sieve limits to be applied to a restricted profile.

\begin{definition}[Inward approximation]
\label{def:inward-profile-approximation}
A fixed bounded trial profile $F$ has the \emph{inward approximation
property} if its restriction $PF$ admits a sequence of arithmetically
allowed inward approximations $U_j$ with the following properties.
For every $1\le i\le k$, as $j\to\infty$,
\begin{equation*}
\begin{aligned}
I(U_j)&\longrightarrow I(PF),\\
\|1_{L_0}E_iU_j\|^2&\longrightarrow\|1_{L_0}E_i(PF)\|^2,\\
\|1_{L_1\setminus L_0}E_iU_j\|^2
&\longrightarrow\|1_{L_1\setminus L_0}E_i(PF)\|^2,\\
E_i^{\mathrm{tail}}(U_j)&\longrightarrow E_i^{\mathrm{tail}}(PF).
\end{aligned}
\end{equation*}
For each fixed $j$, the sieve data for $U_j$ and its required retained
profiles satisfy the conditions of
Definitions~\ref{def:minorant-and-counting-normalization}--\ref{def:exceptional-square-bound}
with the same parameters and kernel $K$ for every $j$.
\end{definition}
\end{samepage}

The counting normalization in Definition~\ref{def:minorant-and-counting-normalization}
uses ordinary counting on $O\times O$. For the retained pairings in
Definition~\ref{def:retained-sieve-pairings}, Theorem~\ref{arc:seven} uses
prime distribution on $O\times L_0$, minorant distribution on
$O\times L_1$, and both sequences on $\mathcal C\times L_1$.
The last pairing includes $L_1\times L_1$ by domain inclusion.
The transfer requires no $\mathcal C\times\mathcal C$ distribution
estimate. The upper bound for the exceptional square is a separate
requirement in Definition~\ref{def:exceptional-square-bound}.

\subsection{Fourier and correlation inputs for the marked ranges}
For a fixed Kloosterman column, we need local Fourier information at the singular points.

\begin{lemma}[Fourier inputs for a fixed Kloosterman column]
\label{lem:her_fourier_inputs}
Work with a nontrivial additive character in characteristic $p\ge7$ and the middle-extension Fourier convention of Lemma~\ref{lem:tools_local_fourier}.
The normalized rank-two Kloosterman sheaf is geometrically irreducible of weight zero, with one unipotent block at zero and break $1/2$ at infinity~\cite[Theorem~4.1.1, Corollary~4.1.2, Theorem~7.4.3]{k88}.
On irreducible nonpunctual perverse sheaves the Fourier equivalence preserves irreducibility, with Fourier inversion up to reflection and twist. For a pure middle extension the Fourier transform has the usual Fourier purity on its lisse locus~\cite[Theorems~2--3]{k88b}\cite{l87}.
At a finite singularity its local contribution is the stationary-phase transform, with the additive translation coming from the position of that singularity. For a tame unipotent block the local contribution for extension by zero has the same rank and trivial geometric semisimplification at the origin. Restoring the invariant stalk removes its constant contribution~\cite[Lemma~5 and Proposition~6]{k88b}. For the tame quadratic cover with a simple wild pole, the local phase is given by the derivative equation of~\cite[Theorem~0.2]{f10}.
At Fourier zero the four-term sequence has geometrically constant outside cohomology terms and local Fourier term from infinity. This local functor is exact, preserves the rank on tame representations, and sends an unramified representation to its Tate twist~\cite[Theorem~10, Lemma~11 and Proposition~12]{k88b}.
\end{lemma}
\begin{proof}
The local monodromy and purity statements for the Kloosterman sheaf are the cited Kloosterman theorems. Apply the cited Fourier equivalence to the shifted middle extension. The stationary-phase decomposition and the exact sequence relating extension by zero to middle extension give the local contributions in this convention. The formula for a wild pole on the double cover specializes the cited derivative formula to orders two and one. The final assertions are the cited exact sequence and the formulas for the local transform on tame inertia.
\end{proof}
Local acyclicity controls how the cohomology used in a correlation sum varies with its parameters.

\begin{lemma}[Local acyclicity and correlation sums]
\label{lem:her_correlation_inputs}
For a smooth proper relative curve with disjoint boundary sections and a lisse sheaf on their complement, local constancy of the total conductor in the fibers gives universal local acyclicity of extension by zero under the hypotheses of~\cite[Theorem~2.1.1 and Corollary~2.1.2]{laumon81swan}. The resulting compact direct images are lisse where these hypotheses hold. On a common lisse open the weight filtration and trace formula apply, with uniform complexity bounds for a fixed sequence of operations of bounded complexity~\cite{d80}\cite[Theorems~6.8 and~6.23, Proposition~6.24]{sffk23}.
For complete correlations of boundedly many transforms of a bountiful Kloosterman sheaf, the sum is $O(\sqrt p)$ on the normal tuples of transformations in~\cite[Corollaries~3.3--3.4]{fkm15}, with the dual factors and the special involution taken into account. In particular a singleton up to sign rules out the exceptional six-dilation configuration for the rank-three trace. For four transformed rank-two traces one may apply the estimate when some transformation occurs with odd multiplicity.
\end{lemma}
\begin{proof}
Apply the cited conductor criterion to the relative curve, followed by proper base change. The weight and complexity statements are the cited estimates for the compact direct images. The last two assertions specialize the cited correlation estimates to the rank-three special involution and to the symplectic rank-two case respectively.
\end{proof}

\subsection{Dispersion estimates for the marked prime products}
We reduce the three-factor discrepancy to sums on the original moduli so that the prescribed residue is retained.

\begin{lemma}[Smoothed three-factor reduction on the original moduli]\label{lem:her_dispersion_input}
Use the notation of the smoothed discrepancy in \cite[Kloosterman companion, Eqs.~(11.9)--(12.10)]{g26}. Write $Q$ for the modulus scale, $P$ for the product of the three removed Fourier divisors, $b=\operatorname{rad}(P)$, and $A$ for the product of their radicals. The squarefree $u,v,w$ are pairwise coprime, $s\asymp V$, $w=sg\asymp W=gV$, and $u,v\asymp U=Q/(bVg)$. Define $H:=U/W$ and $Z:=U^2/W$. Write $K=xPU/(bQ^2M)$ up to the smooth retreat. A fixed-sign frequency shell $|c|\asymp C$ has scalar weight $O(r_C/C)$, where $r_C=(C/K)(1+C/K)^{-3}$. Fix the effective coherent residue at every prime and the three Fourier divisors. These scalar weights are independent of the short labels. In the notation of that companion, the long-factor product is $N_0\asymp x/M$, the initial Fourier product length is $H_0=Q^3/N_0$, $H_b=x^{3\varepsilon/2}H_0/P$, and $Q_0=Q/b$. The cutoff and its small exponent retreat come from its Eq.~(11.1). In particular its central frequency $c=0$ is a different term from a vanishing one of the initial three Fourier coordinates. The initial zero-coordinate terms are independent of the chosen coherent primitive class and cancel in the discrepancy by its Eq.~(11.3). For the remaining terms its Eqs.~(11.11), (12.3), (12.8), and (12.9), in the article \emph{Kloosterman correlations with finitely many exceptional Fourier frequencies}, give
\begin{equation}
 |\Sigma_{\rm error}(Q)|\ll x^{o(1)}\frac{Q}{H_0}
 \sum_{b_1,b_2,b_3}\frac{A}{b^2} T(\mathbf b),\qquad
 T(\mathbf b)^2\ll x^{o(1)}H_b T_{2,\mathbf b}.\label{eq:moving_row_dispersion_bounds}
\end{equation}
\end{lemma}
\begin{proof}
Here each $b_i$ contains exactly the prime-power factors of the $i$th nonzero Fourier coordinate supported on the original squarefree modulus. At a prime dividing $j$ of the $b_i$, the local factor equals $(-1)^{3-j}(p-1)^{j-1}/p$ by unit orthogonality, yielding $A/b^2$. Choose one factorization $q_0=r s$ on the reduced modulus at width $b x^\delta$. Cauchy over $s$ with weights $s$ and $1/s$ and the divisor bound for the factorizations of the remaining Fourier product give the second inequality in Eq.~\eqref{eq:moving_row_dispersion_bounds}. Writing the two outer factors of the resulting square as $gu,gv$, one Poisson summation at modulus $uvw$ gives the product
\[
 T_u(a^\dagger/(mw^3),c/(vw))\,
 T_v(a^\dagger/(nw^3),-c/(uw))\,
 C_w(a^\dagger/(mu^3),a^\dagger/(nv^3),c/(uv)) .
\]
Here $a^\dagger$ is the original coherent unit multiplied by $P/b^3$ at the surviving primes, and $T_u,T_v$ are the local Fourier transforms of the rank-three sums in the convention of that companion's Eq.~(2.6). Opening the two Kloosterman variables shows that at a unit frequency $h$ the normalized local factor is $J_p(-A/h)-p^{-3/2}$ with the sign reversed under conjugation, and that at $h=0$ it has modulus $p^{-3/2}$. Equivalently $q^{-1/2}T_q$ is the product of these normalized local transforms with their prescribed CRT units. The Poisson factor is $O(K^{-1}(1+|c|/K)^{-3})$. This identifies on the actual samples the $X$, $L$ and $Y$ used below.

\end{proof}

For longer short factors, dense divisibility gives a separate estimate for the bilinear discrepancy.

\begin{lemma}[Upper bilinear discrepancy under dense divisibility]
\label{lem:her_bilinear_input}
Let $\alpha,\beta$ be coefficient sequences of scales $M,N$ with
$MN\asymp x$, $N=x^\gamma$ and $0.4635\le\gamma\le1/2$.
Assume that $\beta$ has the Siegel--Walfisz property of
Definition~\ref{def:tools_distribution_norm}. Let $\mathcal Q$ be a
set of squarefree, triply $x^\delta$-densely divisible moduli of
dyadic size $x^t$. Suppose that the strict width and level tests for
the chosen extraction below hold on the cell, or that the corresponding
case of~\cite[Theorem~5.1]{pol14} applies. For each coherent primitive
system $a$, every $A>0$ and every fixed $K\ge0$,
\begin{equation}
 \mathcal E_K(\alpha*\beta;\mathcal Q,a)\ll_{A,K}x(\log x)^{-A}.\label{eq:upper_bilinear_log_discrepancy}
\end{equation}
For a prime mark or a pair of prime marks of product scale $x^c$ with
$0<c<1-t$, smoothing a sharp endpoint over relative length $(\log x)^{-D}$
costs $O(x(\log x)^{C-D}+x^{t+c+o(1)})$ in the summed discrepancy,
where $C$ depends on the fixed coefficient and divisor bounds.
\end{lemma}
\begin{proof}
Write $MN\asymp x$, $N=x^\gamma$, $\gamma\le1/2$, and $D=x^t$ for
the dyadic size of the original squarefree modulus. Assume the coherent
residue and coefficient hypotheses of \cite[Theorem~5.1]{pol14}, including
the Siegel--Walfisz hypothesis on the $N$-coefficient. Let $d$ be
triply $x^\delta$-densely divisible in the sense of Definition~2.1 of
that paper. We use the reduction in~\cite[Sections~5C--5D]{pol14} with $D\asymp QR$ and
$Nx^{-3\epsilon-\delta+o(1)}\ll R\ll Nx^{-3\epsilon+o(1)}$.
For $t\le0.528$, write $\omega=(t-1/2)/2$. The two tests
$54\omega+15\delta+5(1/2-0.4635)<1$ and
$68\omega+14\delta<1$ allow Theorem~5.1(i),(iv) throughout
$[0.4635,\allowbreak 1/2]$. Alternatively, the extractions below apply on any interval satisfying their individual tests. For the three-interval choice the shorter-factor ranges and shared-divisor exponents are
\begin{equation}
 [0.4635,0.470],\ 0.056\quad
 \qquad [0.470,0.4765],\ 0.045\quad
 \qquad [0.4765,0.5],\ \text{no shared divisor}.\label{eq:bilinear_divisor_exponents}
\end{equation}
The following derivation gives the width and level tests on each
interval. Endpoints shared by two intervals may use either estimate.

Fix the variables in \cite[Eq.~(5-36)]{pol14}. The local phases \cite[Eq.~(5-38)]{pol14}, away from at
most a bounded number of points per prime, are additive characters
of strictly proper rational functions with at most two simple poles.
Expand their exceptional values as bounded multiples of indicators
of single residues. Treat constant local phases by the same expansion,
and treat the finitely many small characteristics by direct expansion.
Each resulting progression has step $q_0b$ and a squarefree period
$l$ coprime to the step. Its local middle-extension sheaves are
nonconstant rational additive characters. They and their Fourier
transforms are infinitely amiable by the rank formula in
\cite[Section~2.3, Eq.~(2.4)]{wuxi21}. For $l=d_1d_2d_3$ with the factors pairwise coprime,
Proposition~3.1 and Theorem~4.1 of~\cite{wuxi21} (or Proposition~4.1
with $J=3$) bound the dual interval sum at $T\le l$ by
\[
 x^{o(1)}(T^{1/2}d_3^{1/2}+T^{3/4}d_2^{1/4}
                         +T^{3/4}d_1^{1/8}).
\]
Their modulus-one convention allows empty factors. A linear additive
twist of the dual amounts to translation of the original sheaf.
The number of expanded progressions costs $x^{o(1)}$. For physical
length $Y\asymp N/(q_0b)$, completion and partial summation on
dual intervals of length $l/Y$ bound the nonzero frequencies by
\[
 x^{o(1)}((Yd_3)^{1/2}+(Yld_2)^{1/4}+(Yl)^{1/4}d_1^{1/8}).
\]
For $Y\ge l$, smooth completion costs $O(x^{o(1)}\sqrt l)$, covered
by the first term. For $Y<1$ direct summation and its integral cost
$O(x^{o(1)})$. At zero frequency the residue indicators supply their
reciprocal densities. Their sum recovers the original local mean
on each class modulo $q_0$. At a prime $p\mid r$ the phase in~\cite[Eq.~(5-38)]{pol14} is a unit multiple of $\Delta/n$, where $\Delta$ is the determinant in \cite[Eq.~(5-37)]{pol14}. Inversion permutes the units modulo $p$. Thus the absolute normalized mean there is at most $(\Delta,p)/p$. Since $r$ is squarefree, multiplication gives $(\Delta,r)/r$ as an upper bound at $r$. The other local means have modulus at most one.

For the unshared interval take the splitting orders $(0,\allowbreak 2)$ in \cite[Eq.~(5-10)]{pol14},
so the retained factor $r\asymp R$ is doubly densely divisible
after the small-prime transfer of Lemma~2.10. Define
$u:=4t-3(\gamma-\delta)$, $t_2:=(u+\gamma)/7$ and $t_3:=(4u-3\gamma)/7$.
Extract divisors of $r$ below $x^{t_3}$ and $x^{t_2}$ in succession,
each with lower exponent within $\delta+o(1)$ of its upper exponent.
This requires $t_i>\delta$ for $i=2,\allowbreak 3$ and
$t_2+t_3<\gamma-\delta$ with a fixed margin. Intersect these divisors
with the reduced period $l$ to obtain $d_3,d_2$. The remaining
factor divides the complement of these two chosen divisors in the
ambient period. Since $rQ^4\le x^{u+O(\epsilon)}$,
$u-t_2-t_3=2t_2$ and $2t_3=u-\gamma+t_2$, the oscillatory
cost per class has exponent at most
$E=2(4t-2\gamma+3\delta)/7+\delta/4+O(\epsilon)$.
Define $H_0:=x^\epsilon RQ^2/M$, $H:=H_0/q_0$. After opening the square following \cite[Eq.~(5-35)]{pol14}
there are $O((Q/q_0)^4H^2)$ tuples and at most $(q_0,\ell)$
classes per tuple. Cauchy's first factor is
$Nx^{o(1)}(q_0,\ell)/q_0$. Division by the squared target
$N^2Q^4(q_0,\ell)^2/q_0^4$ in \cite[Eq.~(5-33)]{pol14} costs at most
$x^{E+o(1)} H_0^2/(Nq_0^3)$. The determinant count in \cite[Eq.~(5-37)]{pol14} bounds
the two mean terms by $O(x^{2\epsilon}RQ^4/M^2+x^\epsilon R/M)$.
The first two powers to test are therefore
\[
 (36t-14-11\gamma)/7+87\delta/28,\qquad 4t-2-\gamma+3\delta.
\]
The last term saves a power by \cite[Eq.~(5-12)]{pol14} even at $\gamma=1/2$.

In the two shared intervals let $\alpha$ be the divisor exponent in Eq.~\eqref{eq:bilinear_divisor_exponents} and take splitting orders $(1,\allowbreak 1)$. Retain the original
support $rq_0q_1,rq_0q_2\in\mathcal D^{(3)}(x^{\delta+o(1)})$ in
the coefficients from \cite[Eq.~(5-19)]{pol14} through \cite[Eq.~(5-29)]{pol14}. It is needed for
the second divisor extraction. Since $q_0q_2$ is singly densely
divisible and $t-\gamma>\alpha$, Lemma~2.10 supplies $s\mid q_2$ with
$x^{\alpha-\delta-o(1)}/q_0\ll s\le x^\alpha$. If $q_2<x^\alpha$,
take $s=q_2$. Fix one choice for each pair $(q_0,q_2)$. Write
$q_2=sv$, $s\asymp S$, $J=Q/q_0$ and $v\asymp J/S=:V$.
Keeping $s,n$ outside Cauchy in \cite[Eq.~(5-34)]{pol14} gives first factor
$O(x^{o(1)}NS(q_0,\ell)/q_0)$ and $O(SJ^2V^2H^2)$ tuples in the
second factor. An ambient period is the least common multiple of
$r q_0 q_1,r q_0 q'_1,r q_0 sv,r q_0 sv'$.
It is at most $r q_0J^4/S\le x^{u+O(\epsilon)}$ with
$u=4t-3(\gamma-\delta)-\alpha+\delta$. Extract the two divisors
of sizes $x^{t_3}$ and $x^{t_2}$, defined as above, from the retained
triply dense $rq_0q_1$. Here $t_2,t_3>\delta$ and
$t_2+t_3+\delta<t$ suffice. Intersect them with the actual period
before completion. The oscillatory expense has exponent
$(36t-14-11\gamma-2\alpha)/7+95\delta/28$ relative to \cite[Eq.~(5-33)]{pol14}.
For the mean determinant $\Delta=h_1q'_1v'-h_2q_1v$, the common
$s$ is a unit modulo $r$. At fixed $s$ define $X:=JV$. Fix the first
triple. Each nonzero second product has $x^{o(1)}$ representations.
Summing $(\Delta,r)$ over the interval $O(HX)$, including $\Delta=0$,
costs $O(x^{o(1)}(HX+r))$. Summing over $s$ and restoring the first
factor bounds the two relative mean terms by
$x^{o(1)}(H^2/(Rq_0^2)+HS/Q^2)$. Their exponents are at most
$4t-2-\gamma+3\delta+O(\epsilon)$ and
$2\gamma-1+\alpha+O(\epsilon)$.

The tests also require $2t-\gamma+\delta<1$ for the preliminary
dispersion reduction. For each chosen extraction these tests are affine in $t,\gamma,\delta$. It suffices to check the endpoints of its level and shorter-factor intervals at the prescribed width, with fixed strict slack. For the three standard intervals use level endpoints $0.528$ and the padded upper level, with margin $10^{-8}$. An ordinary extraction on a shorter subinterval needs only its own tests. In particular, for $\gamma\ge a$ its space constraint $t_2+t_3<\gamma-\delta$ follows from $22\delta<24a-20t$, by substituting $u,t_2,t_3$. This is the third width constraint in $V(a)$ of Lemma~\ref{lem:her_width_verification}. Take $\epsilon>0$ small relative to the strict margins. The calculations
above give the fixed-$r$ bound~\cite[Eq.~(5-33)]{pol14} on every
admitted cell. Summing over the $O(R)$ choices of $r$ gives
\cite[Eq.~(5-32)]{pol14} for the nonzero Poisson frequencies.

To recover the original discrepancy, split it as $\Delta_1+\Delta_2$ as in~\cite[Lemma~5.6]{pol14}. For the dispersion term $\Delta_1$, keep the indicator of the
chosen modulus family in the coefficients $c_{q,r}$ of
\cite[Eq.~(5-19)]{pol14}, assigning zero to omitted products $qr$.
After squaring, both $q_1r$ and $q_2r$ still lie in that family.
The main term in~\cite[Eq.~(5-21)]{pol14} is independent of the
two comparison residues and cancels in the four terms of
\cite[Eq.~(5-20)]{pol14}. The remaining dispersion error has
arbitrary logarithmic saving by~\cite[Eqs.~(5-27)--(5-32)]{pol14}.
The discarded moduli with large small-prime part have the same saving
by~\cite[Corollary~5.3]{pol14}. Since $R\ll N x^{-3\epsilon+o(1)}$
and $N\le x^{1/2}$, the coprime-mean term $\Delta_2$ is in the
Bombieri--Vinogradov range of~\cite[Lemma~5.6]{pol14}. Its proof uses
Siegel--Walfisz for $\beta$ with the imposed coprimality restriction.
These bounds give~\cite[Eq.~(5-3)]{pol14} for $K=0$, uniformly in
the coherent residue. One starts with an arbitrarily large logarithmic
saving to absorb the dyadic sums and the square root in Cauchy's
inequality. Lemma~\ref{lem:tools_divisor_weights} supplies each fixed
$K$. On separated prime-colour
factors the Siegel--Walfisz condition is the subset condition of the
incidence companion to \cite{g26}, \S\S4.3 and 11. For a marked
prime or product of two marked primes $m\asymp x^c$, smoothing a
sharp endpoint over relative length $(\log x)^{-D}$ costs
$O(x(\log x)^{C-D}+x^{t+c+o(1)})$ after the modulus sum. Indeed,
write $X=x^c$ and $U=x^t$. At a product endpoint there are $O(1+X(\log x)^{-D})$ integers in the transition, and each prime pair has at most two orderings. For an endpoint on one prime of scale $Y=x^{c_1}$, $c_1>0$ fixed, sum over its partner of scale $X/Y$. The number of pairs is $O((X/Y)(1+Y(\log x)^{-D}))=O(X(\log x)^{-D})$.
For each resulting product $m\asymp X$ coprime to a modulus
$d\asymp U$, the remaining factor lies in one primitive class
modulo $d$. Lemma~\ref{lem:divisor_moment_tools} bounds its weighted
count by
$O((x/(m d))\tau(d)^{O(1)}(\log x)^{O(1)}+x^{o(1)})$.
The coprime mean satisfies the same bound by the unrestricted divisor
moment and $d/\varphi(d)\ll\log x$. Summing over the marks and moduli,
including $\tau(d)^K$, gives the stated cost.
\end{proof}
\subsection{Conventions for discrepancies and local Fourier transforms}

We fix the centering used when a discrepancy is evaluated at a prescribed primitive residue.

\begin{definition}[The coprime discrepancy]
\label{def:coprime-discrepancy}
For a finitely supported sequence $f$ write
\begin{equation*}
 \mathcal E_q(f;b):=\sum_{n\equiv b\ (q)}f(n)
       -\frac1{\varphi(q)}\sum_{(n,q)=1}f(n),\qquad (b,q)=1.
\end{equation*}
The mean in this definition is always the coprime mean.
\end{definition}

The geometric support argument uses the Fourier and translation operations in a common category of sheaves.

\begin{definition}[Foundational inputs for the Type III support argument]
\label{def:app_c_foundations}
For the field, coefficient prime, and character of Lemma~\ref{def:app_c_corners}, take the following inputs in a common constructible sheaf theory.
\begin{enumerate}[label=(\alph*),ref=(\alph*)]
\item\label{itm:six_operations} Use the six operations, base change, and the curve intermediate extension in Lemma~\ref{lem:tools_sheaf_formalism}\ref{itm:tool_sheaf_operations}.
\item\label{itm:fourier_equivalence} Use the Fourier normalization and inversion in Lemma~\ref{lem:tools_sheaf_formalism}\ref{itm:tool_perverse_fourier}, and its description of simple perverse sheaves in part~\ref{itm:tool_perverse_weights}.
\item\label{itm:stationary_phase} Use the local stationary-phase decomposition in Lemma~\ref{lem:tools_local_fourier}\ref{itm:tool_stationary_phase}.
\item\label{itm:local_fourier_formula} Use the normalized rank-three sheaf and the cubic-cover local transform of Lemma~\ref{lem:tools_local_fourier}\ref{itm:tool_kl_three} and~\ref{itm:tool_cubic_transform}, with $d:=1-q\ne0$ in Eq.~\eqref{eq:expanded_fu_coordinates}.

The following \emph{actual-correlation identification} is proved in
Lemma~\ref{thm:physical_core_phases} from the listed general sheaf theorems.
Let $\mathcal K$ be the normalized rank-three
Kloosterman sheaf, define
$\mathcal F_\lambda:=\mathcal K\otimes[\lambda]^*\mathcal K^\vee$,
and let $j:\mathbb G_m\hookrightarrow\mathbb A^1$.
The generic cohomology sheaf with fibers
\begin{equation*}
 (\mathcal H_\lambda)_\xi
 :=H_c^1(\mathbb A^1,
 j_*\mathcal F_\lambda\otimes\mathcal L_\psi(\xi x)),
 \qquad \xi\ne0,
\end{equation*}
has rank six, and, for $\lambda\ne0,1$, the canonical local
comparison at $\xi=0$ is an isomorphism
\begin{equation}
 \mathcal H_\lambda|_{I_{\xi=0}}
 \simeq
 \operatorname{FT}^{(\infty,0)}_\psi
       (\mathcal F_\lambda|_{I_{x=\infty}}).\label{eq:expanded_actual_core_identification}
\end{equation}
The family used on the physical parameter torus must be this same
cohomological family under $(\lambda,\xi)=(B/A,1/A)$, up to the
constant sign twist, with compatible base change. Its purity and
corrected prime-field trace must also be established for this actual
family. These assertions use the origin invariant calculation,
GOS, duality, projective-curve purity and the vanishing-cycle exact
sequence. Lemmas~\ref{scg:rank-purity} and
\ref{scg:canonical-core} deduce these assertions for the actual family
from the cohomological and local Fourier transform results in Lemmas~\ref{lem:tools_sheaf_formalism} and~\ref{lem:tools_local_fourier}.
Thus the exhaustiveness of the phase list in
Eq.~\eqref{eq:expanded_corner_phase} below uses
Eq.~\eqref{eq:expanded_actual_core_identification}.
The number six alone, or a critical-point computation on a different
local model, would not justify it.

\item\label{itm:perverse_weights} Use the weight and strict-support estimates in Lemma~\ref{lem:tools_sheaf_formalism}\ref{itm:tool_perverse_weights}, together with the weight shift in part~\ref{itm:tool_perverse_fourier} and the trace formula in part~\ref{itm:tool_sheaf_operations}. Traces and weights refer to the entire arithmetic complex.
\item\label{itm:sheaf_complexity} Use the uniform complexity estimates in Lemma~\ref{lem:tools_sheaf_complexity} with the fixed sheaves and rational maps of the four-cycle, before choosing the large-characteristic cutoff.
\end{enumerate}
\end{definition}

\subsection{Ordered coefficients and prime-product densities}

Separating the ordered prime factors produces coefficients that must still satisfy the progression estimates.

\begin{lemma}[Ordered prime and stopping coefficients]
\label{lem:ordered_stop_coefficients}
Consider the separated prime-product and squarefree stopping coefficients of the incidence companion~\cite[proof of the Harman minorant, Sections~4 and~11]{g26}. On a group of polynomial scale, retain interval restrictions on the labelled factors, their order, endpoint products, and the first eligible subset among a fixed list. The short coefficient satisfies Definition~\ref{def:tools_distribution_norm} provided that, after fixing the other factors and the label of the largest prime, the remaining prime ranges over a union of intervals of polylogarithmic complexity with weights of polylogarithmic total variation. The multiplicity of the remaining factorizations must be bounded by a fixed divisor function times a fixed power of $\log x$. The same assertion holds for the separated smooth coefficients of Lemma~\ref{lem:smooth_factor_siegel_walfisz}.
\end{lemma}
\begin{proof}
Write $N\ge x^\eta$ for the group scale, with $\eta>0$ fixed, and $Y:=\exp(\sqrt{\log x})$. The contribution of $Y$-smooth group products is $O_A(N(\log x)^{-A})$ for every $A$. Indeed, Rankin's bound with exponent $1-1/\log Y$ bounds their divisor-weighted count by $N\exp(-\eta\sqrt{\log x})$ times a fixed power of $\log x$. The Euler product contributes only this power since $p^{1/\log Y}\le e$ for $p\le Y$. Products divisible by $p^2$ for a prime $p>Y$ also contribute $O_A(N(\log x)^{-A})$, by summing $N/p^2$ and using Cauchy--Schwarz with a divisor second moment.

On the remaining terms remove the unique largest prime $p$. Fixing its label and the complementary factors makes its M\"obius sign fixed. For a dyadic prime scale $P\ge Y/2$ apply Lemma~\ref{lem:tools_prime_progressions} and partial summation on the prescribed intervals. For $q\le(\log x)^B$ we have $q\ll_B(\log P)^{2B}$, so an arbitrarily large saving in $\log P$ absorbs the variation, the dyadic sum and the divisor bounds on the cofactor. The restriction $(n,s)=1$ first restricts the cofactor, then deletes at most $\omega(s)$ primes for each cofactor. This last error is $\ll \tau(s)N(\log x)^{O(1)}/Y$. For $q>(\log x)^B$ Cauchy--Schwarz on a single progression and the divisor second moment give $\ll (N/q+1)^{1/2}N^{1/2}(\log x)^{O(1)}$. The coprime mean satisfies the same bound by averaging over the reduced residues. Choose $B$ after the required saving. A smooth factor is covered by Lemma~\ref{lem:smooth_factor_siegel_walfisz}.
\end{proof}

For a fixed mark on the ordered prime exponents, the main term is expressed by an integral over their feasible region.

\begin{lemma}[Density for ordered prime marks]
\label{lem:ordered_mark_density}
For a fixed $k\ge2$ let $H$ be a bounded piecewise continuous function of the ordered prime exponents, supported away from zero. Suppose its possible discontinuities lie on finitely many size or order boundaries whose intersections with the simplex have measure zero. Count a squarefree product of $k$ distinct primes in $[x,2x]$ once in increasing order, with weight $H$. Its count divided by $x/\log x$ tends to
\begin{equation*}
 \int_{u_1<\cdots<u_k}\frac{H(u_1,\ldots,u_k)}{u_1\cdots u_k}\,\d u_1\cdots\d u_{k-1},
 \qquad u_k:=1-\sum_{j<k}u_j .
\end{equation*}
\end{lemma}
\begin{proof}
First restrict the first $k-1$ exponents to a closed box away from the boundaries. For their product $a$, the last prime lies in $[x/a,2x/a]$ and its exponent differs from $1-\log_x a$ by at most $\log_x2$. Uniform prime counting on this interval contributes $(1+o(1))x/(a(1-\log_x a)\log x)$. Prime partial summation in each of the first $k-1$ variables gives $\d u/u$ there. Repeated primes above $x^\eta$ for fixed $\eta>0$ occur in $O(x^{1-\eta})$ integers. For a fixed partition, bound a signed mark on each box by its infimum and supremum on the allowed $O(1/\log x)$ neighbourhood of the simplex. The unique ordered count is squeezed between these sums, including the boundary boxes with their full oscillation. As the mesh tends to zero the density is bounded on the support and the boundary boxes have vanishing volume. This proves the limit.
\end{proof}

\subsection{Diameters of admissible tuples}
\label{sec:prelim:admissible:tuple:diameters}

For integers $k\ge b\ge2$, the assertion $\operatorname{DHL}[k,b]$
means that every admissible $k$-tuple has infinitely many translates
containing at least $b$ primes~\cite{polb14}. If the assertion holds
for $k$ shifts, it also holds for $k+1$, since any $k$-element subset
of an admissible $(k+1)$-tuple is admissible. For $m\ge1$, let
$H_m:=\liminf_{n\to\infty}(p_{n+m}-p_n)$. An interval containing
at least $b$ primes contains $b$ consecutive primes whose total span
is at most its length. Applying this to the translates of an admissible
$k$-tuple of minimum diameter $D(k)$ gives
\[
\operatorname{DHL}[k,b]\quad\Longrightarrow\quad H_{b-1}\le D(k).
\]

The first $k$ primes exceeding $k$ give an explicit upper bound for
$D(k)$, as in Sutherland~\cite{sut15}. They omit the residue $0$ modulo
every prime $p\le k$. For $p>k$, any set of $k$ integers omits a residue
class modulo $p$. These $k$ primes therefore form an admissible tuple.
If $\pi(k)$ denotes the number of primes at most $k$, its diameter gives
\begin{equation}
D(k)\le p_{\pi(k)+k}-p_{\pi(k)+1}.\label{eq:admissible_tuple_prime_diameter}
\end{equation}

To find $D(k)$ exactly, translate the least shift to $0$.
Admissibility modulo $2$ then forces every shift to be even. For each
even $L$ from $2$ up to the bound in Eq.~\eqref{eq:admissible_tuple_prime_diameter}, test the $k$-element subsets
of $\{0,2,\ldots,L\}$ containing $0$. A subset is admissible precisely
when it omits at least one residue class modulo each prime $p\le k$.
The first $L$ for which a subset passes is $D(k)$. The admissible-tuple
database~\cite{narrow_tuples}, described by Sutherland~\cite{sut15},
records these minimum diameters for $2\le k\le39$.

%% file: 40_proof.tex
\section{The prime quotient and the gap bound}
\label{sec:prime-quotient-and-gap-bound}

We deduce the gap bound from a strict comparison between the prime numerator and the ordinary denominator. Section~\ref{sec:hereditary:direct} makes this comparison on each of the five deletion intervals for the hereditary weight. Section~\ref{sec:38-same-weight-prime-comparison} expresses the same criterion in terms of the loss allowed in the fifth pairing.

\subsection{Main result}
If the weighted average number of prime shifts exceeds one, some translate of the tuple contains at least two primes.

\begin{theorem}[Two prime shifts in an admissible $38$-tuple]
\label{thm:hereditary:two:primes}
Fix an admissible $38$-tuple and let $U_h:=PF+(93/100)G_h$ be its hereditary weight. Let $p$ and $d$ denote its limiting lower prime numerator and ordinary denominator, each in units of the squared norm $I(F)$ of the frozen profile. Then
$p/d\ge1.000000059356864$. Consequently
$\operatorname{DHL}[38,2]$ holds and $H_1\le176$.
\end{theorem}
\begin{proof}
Divide each lower numerator in Lemma~\ref{lem:hereditary:direct:bounds}
by the corresponding positive upper denominator. The least of the
five ratios is at least
\[
 \frac{0.917413077334914134}{0.917413022880153}
 >1.000000059356864 .
\]
Thus the prime-weighted sieve sum exceeds the ordinary sieve sum on
arbitrarily large intervals. If every translate in such an interval
contained at most one prime, its prime count times its nonnegative
sieve weight would be at most that weight. Summing over translates
would give the reverse inequality. This proves
$\operatorname{DHL}[38,2]$.

For the gap bound, take the following $38$ shifts.
\[
\begin{gathered}
0,6,8,14,18,20,24,30,36,38,44,50,56,60,\\
66,74,78,84,86,90,98,104,108,116,120,126,128,\\
134,140,144,146,150,156,164,168,170,174,176 .
\end{gathered}
\]
In increasing order of the primes up to $37$, the omitted residues
are $1,1,2,5,4,2,12,15,22,13,3,3$, respectively.
Every larger prime has more than $38$ residue classes, so the tuple
is admissible. Its diameter is $176$. The interval spanned by each translate containing two
primes therefore contains two consecutive primes at distance at most
$176$, and these translates occur arbitrarily far out. Hence
$H_1\le176$.
\end{proof}

\subsection{The prime quotient for the hereditary weight}
\label{sec:hereditary:direct}

To make this comparison, we evaluate the numerator and denominator on the same hereditary weight.

\begin{lemma}[Prime numerator and ordinary denominator on the same weight]
\label{lem:hereditary:direct:bounds}
Fix an admissible tuple $\mathcal H:=\{h_1,\ldots,h_{38}\}$ and take
$U_h:=PF+(93/100)G_h$, with $F$ and $G_h$ as in
Lemmas~\ref{def:trial_frozen} and~\ref{def:trial_hereditary_perturbation}.
Let $p$ and $d$ be its lower limiting prime numerator and ordinary
denominator in the normalization of Lemma~\ref{def:fifth_pairing_budget}.
Both are in units of the original squared norm $I(F)$. By
Lemma~\ref{lem:frozen-profile-outer-loss}, the fraction
$v:=\|(1-P)F\|^2/I(F)$ lies in $[0,V]$, where
$V:=0.000016238421666689$. We compare $p$ and $d$ on successive
intervals for $v$. The endpoint fractions below multiply $V$.

In each interval $p$ is at least the entry in the second column and
$0<d$ is at most the entry in the third.
\[
\begin{array}{c|cc}
\text{Upper endpoint}/V & \text{Prime numerator} & \text{Ordinary denominator}\\ \hline
1/2   &0.917433828231241342&0.917428246400466\\
3/4   &0.917422020404673611&0.917420127189632\\
7/8   &0.917416990528983941&0.917416067584216\\
15/16 &0.917414925469108533&0.917414037781507\\
1     &0.917413077334914134&0.917413022880153
\end{array}
\]
\end{lemma}
\begin{proof}
The normalized ordinary sieve square converges to $I(U_h)/I(F)$. Expand $I(U_h)$, using
$I(PF)/I(F)=1-v$. On each interval use its left endpoint in $1-v$
and bound the mixed term and the square of $G_h$ on their actual
supports. The trial is nonzero on a set of positive harmonic
measure, so $d>0$.

By Lemma~\ref{lem:her_actual_product_transfer}, the prime numerator on interval $j$ is at least $p_{0,j}+A_j+J_j+H_j$ for this same weight, where $A_j$ is the recovered annular contribution. Lemma~\ref{lem:her_five_endpoints} gives lower endpoints for the four summands and the corresponding upper bound on the ordinary denominator. Theorem~\ref{thm:hereditary_integral_comparison} combines these physical bounds. Express the four lower endpoints in units of $10^{-19}$, add them within each interval, and round down to the displayed numerator.
\end{proof}

\subsection{The fifth-pairing budget and the genuine-prime loss for 38 shifts}
\label{sec:38-same-weight-prime-comparison}

The difference between the available budget and the total loss determines whether the quotient exceeds one.

\begin{lemma}[Strict budget criterion]
\label{lem:strict_budget_criterion}
\label{def:fifth_pairing_budget}
Fix an admissible $38$-tuple. Let $F$ be the frozen profile, $P$ its arithmetic support projection, and $I(V)$ the squared harmonic norm of a profile $V$. For a trial weight $U$, write $p$ for the lower limiting genuine-prime numerator summed over the $38$ tested shifts and $d>0$ for the ordinary denominator, each divided by $I(F)$ in the order of limits of the coherent transfer. The score is $p/d$. Write $r:=I(PF)/I(F)$, $c:=0.001226394051526$, and $a:=2(0.871514)/(134/135)$. Here $c$ is the reference excess for the projected profile and $a$ converts a unit of the original fifth-pairing discrepancy into numerator units. If $\gamma_U$ is the certified excess gained by changing the weight, the budget $B_U$ and total effective loss $L_U$ are
\begin{equation*}
 B_U:=\frac{rc+\gamma_U}{ar},\qquad
 L_U:=\max\{0,\frac{rc+\gamma_U-(p-d)}{ar}\}.
\end{equation*}

If $ar>0$ and $B_U>0$, then $L_U<B_U$ if and only if $p>d$.
\end{lemma}
\begin{proof}
The definition of effective loss gives $L_U=\max\{0,B_U-(p-d)/(ar)\}$. Its first entry is strictly below $B_U$. The second entry is strictly below $B_U$ precisely when $p-d>0$.
\end{proof}

%% file: 50_proof.tex
\section{Signed sieve pairings and support restoration}
\label{sec:signed-sieve-pairings-and-support-restoration}

Section~\ref{subsec:fixed-profile-prime-bound} gives the signed lower bound for the prime sum of a fixed profile. We then determine which pairs survive coordinate erasure and bound the errors incurred in restoring the arithmetic support. Section~\ref{subsec:mass-and-spectral-restoration} combines the mass removed by projection with bounds on the spectrum of the sieve operator.

\subsection{Main result}
\label{subsec:fixed-profile-prime-bound}

We first express the contribution of a detected shift in terms of the seven pairings for a single profile.

\begin{theorem}[Signed hybrid prime bound for a fixed profile]
\label{thm:fixed_profile_signed_hybrid}
Fix an admissible $38$-tuple, an arithmetically allowed profile $U$,
and its approximation data. Suppose the sieve data satisfy the conditions
in Definitions~\ref{def:minorant-and-counting-normalization}--\ref{def:exceptional-square-bound}.
For each detected coordinate $i$ use the retained profiles of
Definition~\ref{def:retained-sieve-pairings} and define
$J_{0,i}:=\|V_0\|^2$ and $J_{+,i}:=\|v\|^2$. Then
\begin{equation}
\liminf_{x\to\infty}\mathcal M_x(1_{\mathbb P}A^2)
\ge J_{0,i}+
(\sqrt{J_{+,i}}-\sqrt{\kappa E_i^{\mathrm{tail}}(U)})_+^2.\label{eq:single-shift-hybrid-prime-bound}
\end{equation}
Define
\begin{equation*}
J_0(U):=\sum_iJ_{0,i},\qquad J_+(U):=\sum_iJ_{+,i},\qquad
E_{\mathcal C^c}(U):=\sum_i E_i^{\mathrm{tail}}(U),
\end{equation*}
\begin{equation*}
\mathcal J(U):=J_0(U)+(1-\ell)J_+(U)-d_hE_{\mathcal C^c}(U).
\end{equation*}
The genuine-prime numerator satisfies
\begin{equation}
\liminf_{x\to\infty}\frac{1}{\mathfrak C_x}
\sum_n\sum_{i=1}^{k}1_{\mathbb P}(n+h_i)A_U(n)^2
\ge\rho_*\mathcal J(U).\label{eq:prime-numerator-lower-bound}
\end{equation}
\end{theorem}
\begin{proof}
Apply Lemma~\ref{lem:tools_signed_tail_hybrid} with the positive
counting measure on the presieved interval divided by $\mathfrak P_x$.
For a fixed $i$, take $p(n):=1_{\mathbb P}(n+h_i)$,
$b(n):=b_x(n+h_i)$ and $r(n):=\varrho_x(n+h_i)$.
Take $A:=A_U$, $B_1:=B_H$ at $H=v$, and $T:=T_i$.
The exceptional-square condition in Definition~\ref{def:exceptional-square-bound}
gives $A=B_C+T_i$ on the support of $b$.
Since $v=1_{L_1\setminus L_0}V$, we have
$\langle V,v\rangle=\|v\|^2=J_{+,i}$. Thus
Eq.~\eqref{eq:seven-pairing-limits} gives the seven limits with
$J_0=J_{0,i}$ and $J_1=J_{+,i}$, and
Eq.~\eqref{eq:exceptional-tail-second-moment} gives the exceptional second-moment bound.
In particular the coefficients $(1-\kappa)J_{+,i}$ and
$\kappa J_{+,i}$ add to $J_{+,i}$ at the true mean deficit.
Lemma~\ref{lem:tools_signed_tail_hybrid} therefore gives Eq.~\eqref{eq:single-shift-hybrid-prime-bound}.

More explicitly, for each fixed $\eta>0$ the seven limits give
the finite inequalities of Lemma~\ref{thm:localized_robust_hybrid}
with every error at most $\eta$ for sufficiently large $x$.
The exceptional-square ceiling is then $E_i^{\mathrm{tail}}(U)+\eta$.
For each fixed pair of nonnegative coefficients, take the lower limit in
$x$ and then let $\eta\downarrow0$. Maximizing the limiting quadratic
by Lemma~\ref{lem:exact-pairing-hybrid-bound} gives Eq.~\eqref{eq:single-shift-hybrid-prime-bound},
including when $J_{+,i}=0$. All limits use the same fixed profile
and presieving data.

For $u,v\ge0$ and $0<\ell<1$,
\begin{equation}
(\sqrt u-\sqrt v)_+^2\ge(1-\ell)u-(1/\ell-1)v.\label{eq:positive-part-young-inequality}
\end{equation}
If $u\ge v$, the difference of the two sides is
$(\sqrt{\ell u}-\sqrt{v/\ell})^2$. If $u<v$, the right side equals
$(1-\ell)(u-v/\ell)\le0$. These two cases prove the inequality.
Apply Eq.~\eqref{eq:positive-part-young-inequality} with $u=J_{+,i}$ and
$v=\kappa E_i^{\mathrm{tail}}(U)$. Replacing $\kappa$ by
$\overline\kappa$ in the negative term preserves the lower bound.
Summing over the finitely many coordinates and using
$\mathfrak P_x=\rho_*\mathfrak C_x$ from the counting normalization in
Definition~\ref{def:minorant-and-counting-normalization} gives Eq.~\eqref{eq:prime-numerator-lower-bound}.
\end{proof}

\subsection{Erasure on the arithmetic domain}
The restoration argument needs a uniform bound for the combined norms of the coordinate erasures.

\begin{lemma}[Erasure bound]
\label{lem:summed-coordinate-erasure-bound}
On profiles in $k>1$ coordinates supported on total at most $S$,
\begin{equation}
\sum_{i=1}^k\|E_if\|^2\le\frac{Sk\log k}{k-1}\|f\|^2.\label{eq:summed_erasure_bound}
\end{equation}
For the present $S$ and $k=38$, the coefficient is less than $4$.
\end{lemma}
\begin{proof}
Definition~\ref{def:fragment-measure-and-profiles} uses the same measure and erasure
operators as Lemma~\ref{lem:fragment_erasure_input}. Its support
hypothesis gives Eq.~\eqref{eq:summed_erasure_bound}. For $k=38$, define
$q:=363758616/10^8$. The finite rational sum
$\sum_{j=0}^{21}q^j/j!>38$ implies $e^q>38$ and hence $\log 38<q$.
Substituting the value of $S$ from Definition~\ref{def:fixed-sieve-parameters} gives
\begin{equation*}
 \frac{38S\log 38}{37}<\frac{38Sq}{37}
 =\frac{1191677585344723971}{303514353125000000}
 <3.926265<4 .
\end{equation*}

\end{proof}

\subsection{Restoring the arithmetic support}
\label{subsec:arithmetic-support-restoration}
We apply the erasure estimate to the parts of the frozen profile removed by the support restriction.

\begin{lemma}[Componentwise restoration for the fixed profile]
\label{lem:fixed_profile_component_restoration}
Let $F\in L^2(\mathcal H_O,\nu^{38})$ be a cap profile with
$I:=\|F\|^2>0$, and let $P$ be the restriction of
Definition~\ref{def:arithmetic-domains-and-restriction}. Assume $0\le K\le2.194$
on the retained configurations of cap profiles. For a retained face define the multipliers
\begin{equation*}
a_H:=\ell1_{\mathcal H_0}+(1-\ell)1_{\mathcal H_1}
+d_hK1_{\mathcal H_C}-d_hK,
\qquad
a:=\ell1_{L_0}+(1-\ell)1_{L_1}+d_hK1_{\mathcal C}-d_hK.
\end{equation*}
Define $C:=\rho_*\sum_iE_i^*a_HE_i$, $T:=\rho_*\sum_iE_i^*aE_i$,
$D:=C-T$ and
\begin{equation*}
\epsilon_h:=\overline\kappa(1/\ell-1)2.194,\quad
\delta_{\mathrm{op}}:=4\rho_*\epsilon_h,\quad
\gamma_{\mathrm{op}}:=1-\delta_{\mathrm{op}},\quad
\Gamma:=4\rho_*(1+\epsilon_h).
\end{equation*}
Then
\begin{equation}
0\le D\le\Gamma\operatorname{Id},\qquad
T+\operatorname{Id}\ge\gamma_{\mathrm{op}}\operatorname{Id}.\label{eq:restoration-operator-bounds}
\end{equation}
Suppose $\langle F,(C-\operatorname{Id})F\rangle/I\ge\mu$.
Let $p_j\ge0$ be a finite measurable partition of the true outer
failure set, so that $\sum_jp_j=1_{\mathcal H_O\setminus O}$, and assume
\begin{equation*}
\frac{\int p_j|F|^2}{I}\le A_j,\qquad
\frac{\int p_j|CF|^2}{I}\le M_j,\qquad
\frac{\langle F,DF\rangle}{I}\le b.
\end{equation*}
For every $t>0$ with $t>\gamma_{\mathrm{op}}$,
\begin{equation}
\frac{\langle PF,(T-\operatorname{Id})PF\rangle}{I}
\ge\mu-b-\frac{\Gamma b}{t}
-2\sum_j\sqrt{A_jM_j}-(t-\gamma_{\mathrm{op}})\sum_jA_j.\label{eq:componentwise-restoration-bound}
\end{equation}
\end{lemma}
\begin{proof}
For the trial kernel the required ceiling is proved in
Lemma~\ref{lem:exceptional-kernel-ceiling} on $0\le q\le\rho_* S$.
The inclusions of Definition~\ref{def:arithmetic-domains-and-restriction} give $a\le a_H$,
and both multipliers lie between $-\epsilon_h$ and $1$.
Thus $0\le a_H-a\le1+\epsilon_h$. Applying the erasure bound
of Lemma~\ref{lem:summed-coordinate-erasure-bound} to $\sum_i\|E_if\|^2$ gives
$0\le D\le4\rho_*(1+\epsilon_h)\operatorname{Id}$ and
$T\ge-4\rho_*\epsilon_h\operatorname{Id}$, proving
Eq.~\eqref{eq:restoration-operator-bounds}. These are the operator
hypotheses of Lemma~\ref{lem:tools_component_restoration} on
$L^2(\mathcal H_O,\nu^{38})$.

The other hypotheses of that lemma are exactly the stated partition
and its three energy bounds, so Lemma~\ref{lem:tools_component_restoration}
gives Eq.~\eqref{eq:componentwise-restoration-bound}. To see the resulting loss in the
projection estimate, apply Lemma~\ref{lem:unified-support-restoration} with
these constants. Its projection-covariance loss obeys, for $0\le u\le1$,
\begin{equation}
 H_\Gamma(u,b)\leq b+2\sqrt{\Gamma bu}
              \leq b+\Gamma b/t+tu.\label{eq:variance_envelope_bound}
\end{equation}
The first inequality in Eq.~\eqref{eq:variance_envelope_bound} follows by bounding the maximizing expression
\begin{equation*}
 (1-2u)v+2\sqrt{u(1-u)v(\Gamma-v)},
 \qquad 0\leq v\leq\min(b,\Gamma);
\end{equation*}
the second is Young's inequality.  With the componentwise mixed-term ceiling,
the restoration loss is therefore at most
\begin{equation*}
 b+\Gamma b/t+
 \max_{\substack{0\leq u_j\leq A_j\\\sum_j u_j\leq1}}
   \sum_j(2\sqrt{M_ju_j}+(t-\gamma_{\mathrm{op}})u_j).
\end{equation*}
Since $t>\gamma_{\mathrm{op}}$, every summand is nondecreasing in $u_j$.
Replacing $u_j$ by $A_j$ proves the fixed-certificate bound in Eq.~\eqref{eq:componentwise-restoration-bound}.
For a cover of the true failure set by events, one may form
$p_j$ there by dividing the indicator of event $j$ by the number of
active events and extending by zero. This keeps each $p_j$ supported
on its own event when one bounds $CF$ there. The comparison applies
to signed $F$ and arbitrary relative positions of $P,C,T,D$.
\end{proof}

\subsection{The amount of additional face energy required}
\label{sec:proved_support_extensions}
\label{subsec:extension_face_budget}

Optimizing the hybrid parameter gives a threshold for the additional face contribution needed to raise the score.

\begin{lemma}[Face-gain criterion]
\label{thm:extension_face_gain}
Let $a,b,e\ge0$ and define, for $0<\ell\le1$,
\begin{equation*}
q_\ell:=a+(1-\ell)b-(1/\ell-1)e.
\end{equation*}

\textup{(a)}\enspace Then
\begin{equation}
\sup_{0<\ell\le1}q_\ell=a+(\sqrt b-\sqrt e)_+^2.\label{eq:extension_optimized_score}
\end{equation}

\textup{(b)}\enspace Suppose $\Delta\ge0$ replaces $b$ by $b+\Delta$, with $a,e$
unchanged. Fix $L\ge0$ and assume $a<1+L$. The optimized score
after this replacement exceeds $1+L$ if and only if
\begin{equation}
\Delta>(\sqrt{1+L-a}+\sqrt e)^2-b.\label{eq:extension_optimized_gain}
\end{equation}

\textup{(c)}\enspace For a fixed $0<\ell_0<1$ and any loss ceiling $L_{\ell_0}$,
the corresponding fixed-parameter criterion is
\begin{equation}
\Delta>\frac{1+L_{\ell_0}-q_{\ell_0}}{1-\ell_0}.\label{eq:extension_fixed_gain}
\end{equation}

\textup{(d)}\enspace Finally, if $a+b\le1+L$, reducing $e$ alone cannot make the optimized
score exceed $1+L$.
\end{lemma}
\begin{proof}
We first optimize $q_\ell$ over $0<\ell\le1$.
Suppose $0<e<b$ and define $\ell_*:=\sqrt{e/b}$, so that
$0<\ell_*<1$.
\par\noindent\begin{minipage}{\linewidth}
We have
\begin{equation*}
\begin{aligned}[b]
q_\ell&=a+b+e-(\ell b+e/\ell)\\
&\le a+b+e-2\sqrt{be}\\
&=a+(\sqrt b-\sqrt e)^2.
\end{aligned}
\end{equation*}
The first step follows from simple algebra. The second step is the
arithmetic--geometric mean inequality. The last step follows from
simple algebra. Equality holds at $\ell=\ell_*$.
Since $\sqrt b>\sqrt e$, this proves
Eq.~\eqref{eq:extension_optimized_score} when $0<e<b$.
\end{minipage}\par

\noindent\begin{minipage}{\linewidth}
Suppose next that $e\ge b$.
We have
\begin{equation*}
\frac{\d q_\ell}{\d\ell}
=e/\ell^2-b\ge e-b\ge0.
\end{equation*}
The first step differentiates the definition of $q_\ell$.
The second step uses $0<\ell\le1$ and $e\ge0$.
The last step uses $e\ge b$.
Thus $q_\ell$ is nondecreasing on $(0,1]$, and its maximum is
$q_1=a$. Since $(\sqrt b-\sqrt e)_+=0$, this proves
Eq.~\eqref{eq:extension_optimized_score} in this case.
\end{minipage}\par

If $e=0<b$, then $q_\ell=a+(1-\ell)b<a+b$ and
$q_\ell\to a+b$ as $\ell\downarrow0$.
Hence its supremum is $a+b$, as required by
Eq.~\eqref{eq:extension_optimized_score}.
These cases exhaust $b,e\ge0$.

For an added face of energy $\Delta$, write $q_\ell^\Delta:=q_\ell+(1-\ell)\Delta$
and define $d:=1+L-a>0$. Applying Eq.~\eqref{eq:extension_optimized_score}
with $b+\Delta$ in place of $b$ and subtracting $a$, we see that the
optimized score exceeds $1+L$ exactly when
$(\sqrt{b+\Delta}-\sqrt e)_+^2>d$.
Since $d>0$, taking square roots gives
$\sqrt{b+\Delta}-\sqrt e>\sqrt d$. Adding $\sqrt e$, squaring
the nonnegative sides, and subtracting $b$ gives the equivalent criterion
\begin{equation*}
 \Delta>(\sqrt d+\sqrt e)^2-b.
\end{equation*}
Substituting $d=1+L-a$ gives Eq.~\eqref{eq:extension_optimized_gain}.
For a fixed cap profile with denominator $I$, take $a:=\rho_*J_0/I$,
$b:=\rho_*J_+/I$ and $e:=\rho_*\overline\kappa E_{\mathcal C^c}/I$.
A lower bound for the score uses lower endpoints for $a,b+\Delta$
and an upper endpoint for $e$, since $1-\ell\ge0$ and $1/\ell-1\ge0$.
To deduce positivity after restoration from this optimized criterion,
$L$ must bound the loss throughout the parameter range used to optimize.
Indeed, $d_h=\overline\kappa(1/\ell-1)$ varies with $\ell$, so the operator
bounds in Eq.~\eqref{eq:restoration-operator-bounds} and the discarded-region
energy bounds must hold at the chosen parameter.

\noindent\begin{minipage}{\linewidth}
For the fixed parameter $0<\ell_0<1$, we use $1-\ell_0>0$.
We have
\begin{equation*}
\begin{aligned}[b]
q_{\ell_0}^\Delta>1+L_{\ell_0}
&\quad\Longleftrightarrow\quad
 q_{\ell_0}+(1-\ell_0)\Delta>1+L_{\ell_0}\\
&\quad\Longleftrightarrow\quad
 (1-\ell_0)\Delta>1+L_{\ell_0}-q_{\ell_0}\\
&\quad\Longleftrightarrow\quad
 \Delta>\frac{1+L_{\ell_0}-q_{\ell_0}}{1-\ell_0}.
\end{aligned}
\end{equation*}
The first step uses the definition of $q_{\ell_0}^\Delta$.
The second step subtracts $q_{\ell_0}$.
The last step divides by the positive number $1-\ell_0$.
This proves Eq.~\eqref{eq:extension_fixed_gain}, which requires
a restoration-loss ceiling only at $\ell_0$.
\end{minipage}\par

\noindent\begin{minipage}{\linewidth}
Finally, suppose $a+b\le1+L$ and let $e'\in[0,e]$ be a reduced
penalty. Eq.~\eqref{eq:extension_optimized_score} identifies
the optimized score with penalty $e'$ as
$a+(\sqrt b-\sqrt{e'})_+^2$.
We have
\begin{equation*}
a+(\sqrt b-\sqrt{e'})_+^2\le a+b\le1+L.
\end{equation*}
The first step uses $0\le(\sqrt b-\sqrt{e'})_+\le\sqrt b$.
The last step is the hypothesis $a+b\le1+L$.
\end{minipage}\par

Thus reducing $e$ alone cannot make the optimized score exceed $1+L$.
\end{proof}

\subsection{Localized divisor pairings and a quantitative error budget}
\label{subsec:localized_pairing_budget}\label{subsec:localized_four_tasks}

The arithmetic estimates use coherent residue choices, whereas a sieve expansion can involve several allowed residues at each prime.

\begin{lemma}[Mean and uniform finite-alphabet transfer]
\label{thm:localized_residue_transfer}\label{thm:mean_only_alphabet_transfer}
Let $\mathcal Q$ be a finite set of squarefree moduli. For each prime
that divides one of these moduli, fix a nonempty set
$\mathcal A_p\subseteq(\mathbb Z/p\mathbb Z)^*$.
Let $\mathcal A(q)$ be the Chinese remainder product of these sets, and define
\begin{equation*}
 K_{\mathcal A}(q):=\prod_{p\mid q}|\mathcal A_p|,
 \qquad
 \mathfrak D_{\mathcal A}(f):=
 \E_{\mathcal A}[\sum_{q\in\mathcal Q}|\Delta_f(q,a(q))|],
\end{equation*}
where $\E_{\mathcal A}[\cdot]$ denotes expectation over independent uniform choices
$a_p\in\mathcal A_p$. For arbitrary nonnegative modulus weights $w_q$,
\begin{equation*}
 \sum_{q\in\mathcal Q}w_q\sum_{a\in\mathcal A(q)}|\Delta_f(q,a)|
 \le \max_{q\in\mathcal Q}(w_qK_{\mathcal A}(q))
                               \mathfrak D_{\mathcal A}(f).
\end{equation*}
In particular, if
\begin{equation}
 \sup_{(a_p)}\sum_{q\in\mathcal Q}|\Delta_f(q,a(q))|\le\mathcal E,\label{eq:localized_coherent_bound}
\end{equation}
then
\begin{equation*}
 \sum_{q\in\mathcal Q}w_q\sum_{a\in\mathcal A(q)}|\Delta_f(q,a)|
 \le \max_{q\in\mathcal Q}(w_qK_{\mathcal A}(q))\mathcal E.
\end{equation*}
Every displayed bound is zero for an empty modulus family.
\end{lemma}
\begin{proof}
Each marginal $a(q)$ is uniform on $\mathcal A(q)$. Hence
\begin{equation*}
 \sum_qw_q\sum_{a\in\mathcal A(q)}|\Delta_f(q,a)|
 =\E_{\mathcal A}[\sum_qw_qK_{\mathcal A}(q)|\Delta_f(q,a(q))|].
\end{equation*}
Taking out the maximum nonnegative factor proves the mean bound.
Every realized residue family is coherent, so
$\mathfrak D_{\mathcal A}(f)\le\mathcal E$ under
Eq.~\eqref{eq:localized_coherent_bound}, proving the specialization.
No independence of residues at different moduli is asserted or needed.
\end{proof}

When several choices give the same progression, their multiplicities enter the discrepancy bound.

\begin{lemma}[Multiplicity-weighted coherent transfer]
\label{lem:multiplicity-weighted-coherent-transfer}\label{thm:localized_divisor_pairing}\label{lem:coherent-transfer-with-pair-multiplicities}
Let $f$ be finitely supported, and for a primitive residue $a$ modulo $q$ define
\begin{equation*}
 \Delta_f(q,a):=\sum_{n\equiv a\pmod q}f(n)
            -\frac1{\varphi(q)}\sum_{(n,q)=1}f(n).
\end{equation*}
Fix integers $h_1,\ldots,h_k$ and a finite family of ordered pairs
$(\mathbf d,\mathbf e)$ of squarefree divisor tuples.  For every permitted
pair assume that $q_j:=[d_j,e_j]$ are pairwise coprime,
$(h_j,q_j)=1$, and $q:=\prod_jq_j$ belongs to a finite family
$\mathcal Q$ of squarefree moduli.  Its primitive residue $a(\mathbf d,\mathbf e)$
is specified by $a\equiv-h_j\pmod{q_j}$.
Suppose $|\lambda_{\mathbf d}|\leq L$, $|\nu_{\mathbf e}|\leq N$
and $|\chi(\mathbf d,\mathbf e)|\leq1$.
For each prime define
\begin{equation*}
 k_p:=\#\{j:p\nmid h_j\},\qquad B(q):=\prod_{p\mid q}3k_p.
\end{equation*}
Moduli with $k_p=0$ at some dividing prime support no permitted pair and
may be omitted.

\textup{(a)}\enspace Then
\begin{equation}
 |\sum_{\mathbf d,\mathbf e}
   \chi(\mathbf d,\mathbf e)\lambda_{\mathbf d}\nu_{\mathbf e}
   \Delta_f(q,a(\mathbf d,\mathbf e))|
 \leq LN\sup_{(a_p)}\sum_{q\in\mathcal Q}
                  B(q)|\Delta_f(q,a(q))|,\label{eq:multiplicity-weighted-discrepancy}
\end{equation}
where the supremum runs over coherent primitive residue families.

\textup{(b)}\enspace In particular, if
\begin{equation*}
\sup_{(a_p)}\sum_{q\in\mathcal Q}|\Delta_f(q,a(q))|\leq E,
\end{equation*}
then
\begin{equation}
\begin{aligned}[b]
 |\sum_{\mathbf d,\mathbf e}
   \chi\lambda_{\mathbf d}\nu_{\mathbf e}\Delta_f(q,a)|
 &\leq LN\max_{q\in\mathcal Q} B(q)E\\
 &\leq LN\max_{q\in\mathcal Q}(3k)^{\omega(q)}E. \end{aligned}\label{eq:localized_divisor_bound}
\end{equation}

\textup{(c)}\enspace For each $q$ one also has $B(q)\leq\tau(q)^K$ whenever
$K\geq\log_2(3k)$. At $k=38$, one may take $K=7$.
An empty family gives zero.  In particular, if $q\leq x^\theta$ for fixed
$\theta$, $k$ is fixed, $LN=x^{o(1)}$ and $E\ll x^{1-\sigma}$ for fixed
$\sigma>0$, the left side is $O_\epsilon(x^{1-\sigma+\epsilon})$ for every
fixed $\epsilon>0$.
\end{lemma}

\begin{proof}
For each permitted pair the conditions $d_j\mid n+h_j$ and
$e_j\mid n+h_j$ are equivalent to $q_j\mid n+h_j$. The pairwise
coprimality of the $q_j$ then identifies the joint conditions with
$n\equiv a(\mathbf d,\mathbf e)\pmod q$. Thus the discrepancy in
Eq.~\eqref{eq:multiplicity-weighted-discrepancy} is exactly the error when the
sum over these conditions is replaced by
$\varphi(q)^{-1}\sum_{(n,q)=1}f(n)$. For detection at $h_i$, use
$n+h_i$ as the variable and $h_j-h_i$ as the remaining shifts. The same
argument requires primitive compatible classes for the resulting moduli,
including any growing pre-sieve factor. The discrepancy estimate for
$f$ must cover all such moduli and permitted pairs. Evaluating the
coprime main terms is a separate step, as in Lemma~\ref{arc:prime-Gram}.

For each unit residue $r$ modulo $p$, define
\begin{equation*}
 m_p(r):=\#\{j:p\nmid h_j,\ -h_j\equiv r\pmod p\}.
\end{equation*}
Thus $\sum_rm_p(r)=k_p$.  Fix $q$ and a primitive residue $a$.
Each prime $p\mid q$ belongs to exactly one coordinate and has one of
three membership patterns: only $d_j$, only $e_j$, or both.
There are exactly $3m_p(a\bmod p)$ local choices consistent with $a$.
Their product determines a unique ordered pair of unrestricted squarefree
tuples.  The permitted family and its cutoffs only reduce this count.
After grouping the original sum by $(q,a)$, its coefficient therefore has
absolute value at most
\begin{equation}
 LN\prod_{p\mid q}3m_p(a\bmod p).\label{eq:residue_partition_bound}
\end{equation}
Independently at each prime choose a unit $a_p$ with probability
$\pi_p(r):=m_p(r)/k_p$.  The induced coherent residue $a(q)$ has probability
$\pi_q(a):=\prod_{p\mid q}\pi_p(a\bmod p)$.  The coefficient bound in Eq.~\eqref{eq:residue_partition_bound} is
$LN B(q)\pi_q(a)$, so the triangle inequality bounds the original sum by
\begin{equation*}
 LN\,\E[\sum_{q\in\mathcal Q}
                         B(q)|\Delta_f(q,a(q))|].
\end{equation*}
Every realization is a coherent primitive family, so the supremum
bounds the expectation for the multiplicity weights $\pi_p$. An estimate
averaged only over uniform alphabet choices would require an additional
comparison of the measures. This proves Eq.~\eqref{eq:multiplicity-weighted-discrepancy}.
Taking out the largest nonnegative $B(q)$ gives Eq.~\eqref{eq:localized_divisor_bound}.
Since $q$ is squarefree, $\tau(q)=2^{\omega(q)}$. Hence
$B(q)\leq(3k)^{\omega(q)}\leq\tau(q)^K$ for the stated $K$, and
$3\cdot38=114\leq2^7$ gives the numerical choice. Each factor $3k_p$
counts only the coordinates eligible at $p$.
For each fixed $C\geq1$ and $v>0$, $C^{\omega(q)}\ll_{C,v}q^v$:
primes $p\geq C^{1/v}$ contribute at most $p^v$, and the finitely many
smaller primes contribute a bounded factor.  Applying this with $C=3k$
and sufficiently small $v$ proves part~\textup{(c)}. This step
absorbs the multiplicities using the power saving in $E$. With only
a logarithmic saving, one can instead bound the divisor-weighted
discrepancy directly, as in Lemma~\ref{thm:logarithmic_pairing_transfer}.
\end{proof}

Once the localized convolution errors are bounded, they must be summed with the coefficients of the original pairing.

\begin{lemma}[Assembly of covered convolution blocks]
\label{cor:localized_block_assembly}
Fix constants $k_0\ge1$ and $\Theta>0$. Suppose a localized pairing
error is a sum of blocks satisfying Lemma~\ref{thm:localized_divisor_pairing},
with $k\le k_0$ and every modulus in every block bounded by $x^\Theta$.
Assume that the sum of
the absolute block coefficients is $x^{o(1)}$, all divisor coefficient
bounds are uniformly subpolynomial, and every block has a uniform
coherent discrepancy bound $O(x^{1-\sigma})$ for one fixed $\sigma>0$.
Then their sum is $O_\epsilon(x^{1-\sigma+\epsilon})$.
\end{lemma}
\begin{proof}
For every fixed $\eta>0$, the prime-factor estimate in the proof of
Lemma~\ref{thm:localized_divisor_pairing} gives
\begin{equation*}
 (3k)^{\omega(q)}\ll_{\eta,k_0}q^\eta\le x^{\Theta\eta}
\end{equation*}
uniformly over all blocks. Choose $\eta$ sufficiently small in terms of $\epsilon$
and $\Theta$. Apply that theorem to each block, multiply by its absolute
coefficient, and sum. Uniformly subpolynomial divisor bounds and the
subpolynomial total block coefficient are absorbed by the remaining
part of $\epsilon$.
\end{proof}

Deleting entries of a positive semidefinite matrix can increase the value of its quadratic form.

\begin{lemma}[Deletion of entries in a quadratic form]
\label{lem:root_pair_deletion}
There are a positive semidefinite matrix $K$ and a real vector $v$
for which retaining only the diagonal entries of $K$ strictly increases
$v^{\top}Kv$, while retaining only the off-diagonal entries makes the
quadratic form negative.
\end{lemma}
\begin{proof}
Define $K:=\begin{pmatrix}1&1\\1&1\end{pmatrix}$ and $v:=(1,-1)^{\top}$.
For every real $u=(u_1,u_2)^{\top}$, one has $u^{\top}Ku=(u_1+u_2)^2$, so
$K$ is positive semidefinite and $v^{\top}Kv=0$. At $v$, the diagonal
terms sum to $2$ and the off-diagonal terms sum to $-2$.
\end{proof}

\subsection{Hybrid error bounds and the additional face}
To track errors in the seven limits, we retain the two coefficients of the hybrid square separately.

\begin{lemma}[Two-coefficient finite-error hybrid bound]
\label{lem:finite-error-two-coefficient-hybrid}\label{thm:localized_robust_hybrid}
Let $\mathcal M$ be integration against a positive measure, and let
$p,b\geq0$, $r:=p-b$.  Let $A,B_0,B_v,B_C,T$ be real functions with
all integrals below finite, and suppose $A=B_C+T$ wherever $b>0$.
Let $J_0,J,\kappa,E,\epsilon_1,\ldots,\epsilon_7$ be nonnegative.
Assume
\begin{equation*}
\begin{aligned}
 \mathcal M(pAB_0)&\geq J_0-\epsilon_1,&
 \mathcal M(pB_0^2)&\leq J_0+\epsilon_2,\\
 |\mathcal M(pB_0B_v)|&\leq\epsilon_3,&
 \mathcal M(pB_v^2)&\leq J+\epsilon_4,\\
 \mathcal M(rAB_v)&\geq(1-\kappa)J-\epsilon_5,&
 \mathcal M(bB_CB_v)&\geq\kappa J-\epsilon_6,\\
 \mathcal M(bB_v^2)&\leq\kappa J+\epsilon_7,&
 \mathcal M(bT^2)&\leq E.
\end{aligned}
\end{equation*}
Define
\begin{equation*}
 a:=J_0+\epsilon_2,\quad d:=J+\epsilon_4,\quad c:=\epsilon_3,
 \qquad s:=J_0-\epsilon_1,
\end{equation*}
\begin{equation*}
 t:=J-\epsilon_5-\epsilon_6-\sqrt{E(\kappa J+\epsilon_7)}.
\end{equation*}

\textup{(a)}\enspace Then
\begin{equation}
 \mathcal M(pA^2)\geq
 \sup_{x,y\geq0}(2sx+2ty-ax^2-2cxy-dy^2).\label{eq:localized_robust_hybrid}
\end{equation}

\textup{(b)}\enspace If $a,d>0$ and $\Delta:=ad-c^2>0$, define
$x_*:=(ds-ct)/\Delta$ and $y_*:=(at-cs)/\Delta$.
When both are nonnegative, the supremum equals
\begin{equation}
 \frac{ds^2-2cst+at^2}{\Delta}.\label{eq:two_coefficient_value}
\end{equation}
Otherwise it equals $\max\{0,(s_+)^2/a,(t_+)^2/d\}$.
The variational bound in Eq.~\eqref{eq:localized_robust_hybrid} also applies
without these strict positivity conditions.
\end{lemma}

\begin{proof}
The identity $p=r+b$, the exceptional-support equality, and
Cauchy--Schwarz for the positive measure with density $b$ give
\begin{equation*}
\begin{split}
 \mathcal M(pAB_v)
 &=\mathcal M(rAB_v)+\mathcal M(bB_CB_v)+\mathcal M(bTB_v)\\
 &\geq J-\epsilon_5-\epsilon_6-
                  \sqrt{E(\kappa J+\epsilon_7)}=t.
\end{split}
\end{equation*}
In particular the two coefficients $1-\kappa$ and $\kappa$ are
combined before being estimated.  For $x,y\geq0$, expand
$\mathcal M(p(A-xB_0-yB_v)^2)\geq0$ and apply the stipulated bounds.
Nonnegativity of $x,y$ gives
\begin{equation*}
 \mathcal M(pA^2)\geq2sx+2ty-ax^2-2cxy-dy^2.
\end{equation*}
Taking the supremum proves part~\textup{(a)}.  If
$a,d>0$ and $ad>c^2$, the quadratic is strictly concave and tends to
$-\infty$ at infinity.  Its unconstrained critical point is
$(x_*,y_*)$, giving Eq.~\eqref{eq:two_coefficient_value} when feasible.  Otherwise the
maximum lies on a coordinate axis.  The respective axis maxima are
$(s_+)^2/a$ and $(t_+)^2/d$, including their common origin.
\end{proof}

When the seven errors vanish, the finite-error bound reduces to an optimization of the exact pairings.

\begin{lemma}[Exact-pairing specialization]
\label{lem:exact-pairing-hybrid-bound}
Under the hypotheses of Lemma~\ref{thm:localized_robust_hybrid},
suppose $\epsilon_1=\cdots=\epsilon_7=0$. The supremum in
Eq.~\eqref{eq:localized_robust_hybrid} is
\begin{equation}
 J_0+(\sqrt J-\sqrt{\kappa E})_+^2.\label{eq:reversible_one_mask_bound}
\end{equation}
For $J_0>0$ the optimal first coefficient is one.
\end{lemma}
\begin{proof}
With zero errors the objective separates into $J_0(2x-x^2)$ and
$2(J-\sqrt{\kappa EJ})y-Jy^2$. The first term equals
$J_0(1-(x-1)^2)$, with maximum $J_0$ for $x\geq0$, including
$J_0=0$. For $J>0$, define $z:=\sqrt J\,y$. The second maximum is
\begin{equation*}
 \max_{z\geq0}(2(\sqrt J-\sqrt{\kappa E})z-z^2)
 =(\sqrt J-\sqrt{\kappa E})_+^2,
\end{equation*}
attained at $z=(\sqrt J-\sqrt{\kappa E})_+$. When $J=0$, the
second term vanishes identically, giving Eq.~\eqref{eq:reversible_one_mask_bound}.
\end{proof}

\subsection{Weighted residual pairings beyond the square-root level}
\label{subsec:weighted_residual_pairing}

Divisor weights account for repeated appearances of a modulus in the coherent transfer.

\begin{lemma}[Divisor-weighted coherent transfer]
\label{thm:logarithmic_pairing_transfer}
Fix $0<\vartheta<1$ and $D\ge0$. Let $f_x$ be supported in
$[c x,C x]$, where $0<c<C$ are fixed, and suppose
$|f_x(n)|\le\tau(n)^D(\log x)^D$. Let $\mathcal Q_x$ be a family
of squarefree moduli at most $x^\vartheta$. Suppose that for every
fixed $A>0$,
\begin{equation}
\sup_{(a_p)}\sum_{q\in\mathcal Q_x}|\Delta_{f_x}(q,a(q))|
\ll_A x(\log x)^{-A}.\label{eq:logarithmic_coherent_input}
\end{equation}

\textup{(a)}\enspace Then, for every fixed $K,A>0$,
\begin{equation}
\sup_{(a_p)}\sum_{q\in\mathcal Q_x}
 \tau(q)^K|\Delta_{f_x}(q,a(q))|
\ll_{K,A}x(\log x)^{-A}.\label{eq:logarithmic_weighted_output}
\end{equation}

\textup{(b)}\enspace Consequently, for the divisor pairs, primitive classes and joint cutoff
in Lemma~\ref{thm:localized_divisor_pairing}, if $k$ is fixed and
$LN\ll(\log x)^{C_0}$ for a fixed $C_0$, their localized pairing
error is $O_A(x(\log x)^{-A})$ for every fixed $A>0$.
\end{lemma}
\begin{proof}
Apply Lemma~\ref{lem:divisor_moment_tools}.
They imply that, for a fixed $b$ and every fixed $\epsilon>0$,
uniformly for $q\le x^\vartheta$ and $(a,q)=1$,
\begin{equation}
|\Delta_{f_x}(q,a)|
\ll_\epsilon \frac{x}{q}\tau(q)^b(\log x)^b+x^\epsilon.\label{eq:weighted_crude_discrepancy}
\end{equation}
Indeed, bound $f_x$ by its divisor majorant in the progression sum
and in the coprime main term; use $1/\varphi(q)\le\tau(q)/q$ for
the latter. The powers in the majorant and hence $b$ are fixed.
The same divisor estimates and partial summation give, for every
fixed $s$, a fixed $b_s$ with
\begin{equation*}
\sum_{q\le x^\vartheta}\frac{\tau(q)^s}{q}
\ll(\log x)^{b_s},\qquad
\sum_{q\le x^\vartheta}\tau(q)^s
\ll x^\vartheta(\log x)^{b_s}.
\end{equation*}

Split the moduli according as $\tau(q)^K\le(\log x)^T$ or not.
On the first set, Eq.~\eqref{eq:logarithmic_coherent_input} with
exponent $A+T$ gives the required bound. On the second set use
$\tau(q)^K\le(\log x)^{-T}\tau(q)^{2K}$ in the first term of
Eq.~\eqref{eq:weighted_crude_discrepancy}. The contribution of that
term is at most
\begin{equation*}
x(\log x)^{b-T}
 \sum_{q\le x^\vartheta}\frac{\tau(q)^{2K+b}}q
\ll x(\log x)^{b+b_{2K+b}-T}.
\end{equation*}
The first inequality uses the high-divisor cutoff, and the second is
the harmonic divisor estimate. Choose $T>A+b+b_{2K+b}$.
The additive $x^\epsilon$ term contributes at most
$x^{\vartheta+\epsilon}(\log x)^{b_K}$, which is
$o(x(\log x)^{-A})$ after fixing $\epsilon<1-\vartheta$.
All estimates are uniform in the coherent residues, proving
Eq.~\eqref{eq:logarithmic_weighted_output}.

For part~\textup{(b)}, Lemma~\ref{thm:localized_divisor_pairing}
bounds the sum by
\begin{equation*}
 LN\sup_{(a_p)}\sum_{q\in\mathcal Q_x}
       B(q)|\Delta_{f_x}(q,a(q))|,
 \qquad B(q)=\prod_{p\mid q}3k_p\leq(3k)^{\omega(q)}.
\end{equation*}
Since $q$ is squarefree, $B(q)\leq\tau(q)^K$ for any fixed
$K\geq\log_2(3k)$. Apply Eq.~\eqref{eq:logarithmic_weighted_output}
with logarithmic exponent $A+C_0$. This absorbs the factor $LN$
under the stated polylogarithmic bound. For example,
$\lambda_{\boldsymbol d}:=\prod_j\mu(d_j)
F(\log d_1/\log R,\ldots,\log d_k/\log R)$ has absolute value at
most $\|F\|_\infty$ for fixed bounded $F$. A bound $LN=x^{o(1)}$
alone need not be polylogarithmic. If the pairing includes a
presieving factor, Eq.~\eqref{eq:logarithmic_coherent_input} is
needed for the full moduli containing it.
\end{proof}

\subsection{Support restoration with mass and spectral information}
\label{subsec:mass-and-spectral-restoration}
\label{subsec:support-restoration-loss-bounds}

We write the loss under support restriction as a single Hilbert-space estimate that keeps the removed components coupled.

\begin{lemma}[Unified support restoration]
\label{lem:unified-support-restoration}
\label{lem:two-sided-mass-restoration}
\label{thm:centered_cap_restoration}
Work in one real Hilbert space of profiles with fixed measure and
normalization, including any arithmetic factor $\rho_*$ in the
operators and their bounds. Let $F\ne0$, $I:=\|F\|^2$, and let $P$ be multiplication by the indicator
of the allowed domain. Suppose the bounded self-adjoint operators satisfy
\begin{equation*}
 T=C-D,\qquad 0\le D\le\Gamma\operatorname{Id},\qquad
 T+\operatorname{Id}\ge\gamma\operatorname{Id},\qquad\Gamma>0.
\end{equation*}
Suppose $b\ge0$ and $\mu\in\mathbb R$ are certified bounds with
\begin{equation*}
 \langle F,CF\rangle/I\ge1+\mu,
 \qquad \langle F,DF\rangle/I\le b.
\end{equation*}
Let $p_j\ge0$ sum to the indicator of the removed domain, and suppose
\begin{equation*}
 v_j:=I^{-1}\int p_j|F|^2\le A_j,
 \qquad I^{-1}\int p_j|CF|^2\le M_j,
 \qquad A_j,M_j\ge0.
\end{equation*}
Let $\mathcal K$ be any nonempty compact subset of
$\{\mathbf v:0\le v_j\le A_j,\ \sum_jv_j\le1\}$ known to contain
the actual mass vector. Write $v:=\sum_jv_j$ and
$W(\mathbf v):=\sum_j\sqrt{M_jv_j}$. Define
\begin{equation*}
 \bar b:=\min(b,\Gamma),\qquad s_*(v):=\min\{\bar b,\Gamma(1-v)\},
\end{equation*}
\begin{equation}
 H_\Gamma(v,b):=(1-2v)s_*(v)
     +2\sqrt{v(1-v)s_*(v)(\Gamma-s_*(v))}.\label{eq:deletion-variance-envelope}
\end{equation}

\textup{(a)}\enspace Then
\begin{equation}
 \frac{\langle PF,(T-\operatorname{Id})PF\rangle}{I}
 \ge\mu-\mathcal R_{\mathcal K},
 \qquad
 \mathcal R_{\mathcal K}
 :=\max_{\mathbf v\in\mathcal K}
       (2W(\mathbf v)-\gamma v+H_\Gamma(v,b)).\label{eq:restored-surplus-loss-bound}
\end{equation}
For the upper-only box we also write $\mathcal R:=\mathcal R_{\mathcal K}$.
If certified lower bounds $a_j,u_-$ and an upper bound $u_+$ are available,
one may instead take
\begin{equation*}
 \mathcal K:=\{\mathbf v:a_j\le v_j\le A_j,
                  \ u_-\le\textstyle\sum_jv_j\le u_+\},
 \qquad 0\le a_j\le A_j,\quad 0\le u_-\le u_+\le1.
\end{equation*}
The loss can be negative for this smaller feasible set.

\textup{(b)}\enspace If in addition $L\operatorname{Id}\le C\le U\operatorname{Id}$ with
$L<U$ and $q_+$ is a certified upper bound for $\langle F,CF\rangle/I$,
define $J:=[1+\mu,q_+]\cap[L,U]$ and
\begin{equation*}
 A(v,q):=vq+\sqrt{v(1-v)(q-L)(U-q)}.
\end{equation*}
Then the stronger bound is
\begin{equation*}
 \frac{\langle PF,(T-\operatorname{Id})PF\rangle}{I}
 \ge \min_{\mathbf v\in\mathcal K,\ q\in J}
 (q-1-2\min(W(\mathbf v),A(v,q))
                        +\gamma v-H_\Gamma(v,b)).
\end{equation*}
This minimum exists and is at least $\mu-\mathcal R_{\mathcal K}$.

\textup{(c)}\enspace For either certified lower bound $m>0$, one has $PF\ne0$ and
\begin{equation*}
 \frac{\langle PF,TPF\rangle}{\|PF\|^2}
 \ge1+\frac{m}{1-v_{\min}},\qquad
 v_{\min}:=\min_{\mathbf v\in\mathcal K}\sum_jv_j<1.
\end{equation*}
For the two-sided set, the weaker denominator $1-u_-$ is also valid.
\end{lemma}
\begin{proof}
Normalize $f:=F/\sqrt I$, define $e:=(1-P)f$, and define $v:=\|e\|^2$,
$q:=\langle f,Cf\rangle$, $b_0:=\langle f,Df\rangle$.
Orthogonality gives $\langle e,f\rangle=v$ and
$\|e-vf\|^2=v(1-v)$. Since $D^2\le\Gamma D$,
\begin{equation*}
 \|Df-b_0f\|^2\le b_0(\Gamma-b_0),\qquad 0\le b_0\le\bar b.
\end{equation*}
Cauchy--Schwarz consequently gives
\begin{equation*}
 \langle e,Df\rangle
 \ge vb_0-\sqrt{v(1-v)b_0(\Gamma-b_0)}.
\end{equation*}
Weighted Cauchy--Schwarz also gives $\langle e,Cf\rangle\le W(\mathbf v)$.
The exact expansion is
\begin{equation}
\begin{aligned}[b]
 \langle Pf,(T-\operatorname{Id})Pf\rangle
 =q-1-b_0-2\langle e,Cf\rangle
       +2\langle e,Df\rangle+\langle e,(T+\operatorname{Id})e\rangle. \end{aligned}\label{eq:projected_test_identity}
\end{equation}
For fixed $v$, the function
\begin{equation*}
 (1-2v)s+2\sqrt{v(1-v)s(\Gamma-s)}
\end{equation*}
is increasing up to $s=\Gamma(1-v)$ and decreasing afterwards.
Indeed, setting $s:=\Gamma(1+z)/2$ reduces its variable part to
$(1-2v)z+2\sqrt{v(1-v)}\sqrt{1-z^2}$; its coefficient vector has
norm one and its maximum is at $z=1-2v$. Restricting $s$ to
$[0,\bar b]$ gives precisely $H_\Gamma(v,b)$, including $v=0,1$.
The expansion at the actual mass vector therefore proves the bound in Eq.~\eqref{eq:restored-surplus-loss-bound}
after maximizing over $\mathcal K$.

For the spectral improvement, the operator inequality
$(C-L\operatorname{Id})(U\operatorname{Id}-C)\ge0$ gives
\begin{equation*}
 \|Cf-qf\|^2\le(q-L)(U-q).
\end{equation*}
Decomposing $e=vf+e_\perp$ and $Cf=qf+z$ with both remainders
orthogonal to $f$ proves
\begin{equation*}
 \langle e,Cf\rangle\le A(v,q).
\end{equation*}
Use the smaller of the two cap cross-term bounds in the same expansion,
and minimize over $\mathcal K\times J$. This set contains the actual
data because the Rayleigh quotient, removed masses and component energies
all refer to the same profile and support.
Every feasible expression is at least
$\mu-2W(\mathbf v)+\gamma v-H_\Gamma(v,b)$; this proves domination
of the bound in Eq.~\eqref{eq:restored-surplus-loss-bound}. Continuity on the nonempty compact sets proves
existence of all extrema. Finally a positive lower surplus forces
$PF\ne0$, and $\|PF\|^2/I=1-v\le1-v_{\min}$ proves the quotient bound.
No commutation or independence of the quantities is assumed.
\end{proof}

When only upper bounds on the removed components are available, the restoration loss reduces to a scalar optimization.

\begin{lemma}[Scalar evaluation of the restoration loss]
\label{lem:scalar-restoration-loss}
In Lemma~\ref{lem:unified-support-restoration}, take the upper-only box and define
$V:=\min(1,\sum_j A_j)$. For $0\le v\le V$ define
\begin{equation*}
 W_*(v):=\max_{\substack{0\le v_j\le A_j\\\sum_jv_j=v}}
                                  \sum_j\sqrt{M_jv_j}.
\end{equation*}
Then
\begin{equation}
 \mathcal R=\max_{0\le v\le V}
     (2W_*(v)-\gamma v+H_\Gamma(v,b)).\label{eq:scalar_frame_remainder}
\end{equation}
Both $W_*$ and $H_\Gamma(\cdot,b)$ are concave. Whenever an optimal
allocation has a positive-energy coordinate strictly between its
endpoints, every such coordinate satisfies $v_j=M_j/(4\xi^2)$ for
one common $\xi>0$. Moreover
$H_\Gamma(v,b)\le b+2\sqrt{\Gamma b v}$.
\end{lemma}
\begin{proof}
The total masses in the box fill $[0,V]$. Maximizing first at a fixed
total gives $W_*(v)$ and the scalar formula in Eq.~\eqref{eq:scalar_frame_remainder}. A convex
combination of two optimal allocations is feasible for the corresponding
convex combination of their totals. Concavity of each square root then
gives concavity of $W_*$. Transferring a sufficiently small amount of
mass between any two interior positive-energy coordinates gives equal
derivatives $\sqrt{M_j}/(2\sqrt{v_j})=\xi$. Coordinates with $M_j=0$
can receive any remaining required mass within their capacities.

Define $b_*:=\min(b,\Gamma)$. When $0<b_*<\Gamma$, the formula
in Eq.~\eqref{eq:deletion-variance-envelope} is
\begin{equation*}
 (1-2v)b_*+2\sqrt{b_*(\Gamma-b_*)}\sqrt{v(1-v)} \qquad (v\le1-b_*/\Gamma).
\end{equation*} This branch is concave, with derivative
$-\Gamma$ at the junction. Beyond it $H_\Gamma(v,b)=\Gamma(1-v)$.
The endpoint cases $b_*=0$ and $b_*=\Gamma$ give respectively the
zero function and the same affine function. Finally, in
Eq.~\eqref{eq:deletion-variance-envelope} we have
\begin{equation}
 0\le s_*(v)\le b,\qquad (1-2v)s_*(v)\le b,\qquad
 v(1-v)s_*(v)(\Gamma-s_*(v))\le v b\Gamma .\label{eq:frame_scalar_bounds}
\end{equation}
The bounds in Eq.~\eqref{eq:frame_scalar_bounds} give the asserted envelope.
\end{proof}

A spectral enclosure can sharpen the loss even when the available mass bounds are fixed.

\begin{lemma}[Strict improvement from a spectral enclosure]
\label{lem:strict_spectral_restoration}
There are data satisfying Lemma~\ref{lem:unified-support-restoration} for which
the mass bound is $-1/4$ and the spectral bound is $3/4$, equal to the
actual surplus.
\end{lemma}
\begin{proof}
Take $F:=(\sqrt3/2,1/2)$, $P:=\operatorname{diag}(1,0)$,
$C:=2\operatorname{Id}$, $T:=C$, $D:=0$, $\Gamma:=1$, $b:=0$, $\gamma:=3$,
$L:=0$ and $U:=2$. Use one removed component with ceiling $M_1:=4$, 
the exact feasible mass $v=1/4$ and exact cap quotient $q=2$.
Then $W=1$, $H_\Gamma(v,0)=0$, and $A(v,2)=1/2$.
The mass bound is $2-1-2+3/4=-1/4$. The spectral bound is
$2-1-2(1/2)+3/4=3/4$, which equals $\|PF\|^2$.
\end{proof}

%% file: 60_proof.tex
\section{The norm and erased forms of the frozen profile}
\label{sec:actual38_restoration}

Sections~\ref{subsec:frozen-sieve-profile}--\ref{subsec:erasure-prefix-moments} specify the frozen profile, compute its norm, and evaluate the forms obtained by erasing one coordinate. We then bound the tail kernel and the associated operators. The final subsections use these bounds to test how much the sieve score can change when the profile is restricted to the arithmetic support.

\subsection{Main result}
We begin with the three erased forms that enter the numerator for the frozen trial.

\begin{theorem}[Physical erased forms for the frozen 38-coordinate trial]
\label{thm:frozen-profile-erased-forms}
Use the frozen profile and physical fragment measure of Lemma~\ref{lem:frozen-physical-norm}. The three normalized physical forms have the following enclosures:
\begin{equation*}
\begin{array}{c|cc}
 &\text{lower endpoint}&\text{upper endpoint}\\ \hline
 J_0/I_{38}&3.761461815464&3.761461816895\\
 J_+/I_{38}&0.026929008632&0.026929008664\\
 T_{\rm step}/I_{38}&0.034586428824&0.034586428830
\end{array}
\end{equation*}
All displayed decimal endpoints are exact rationals. Define
\begin{equation*}
 q_*^{\rm step}:=\sup_{0<\ell<1}\frac{\rho_*}{I_{38}}
 (J_0+(1-\ell)J_+-\overline\kappa(\ell^{-1}-1)T_{\rm step}).
\end{equation*}
Then
\begin{align*}
 q_*^{\rm step}&\in[0.994294504405,\ 0.994294504790],\\
 1-q_*^{\rm step}&\in[0.005705495210,\ 0.005705495595].
\end{align*}
The quotient at the frozen parameter $\ell_{38}$ lies in
$[0.994294504405,\ 0.994294504790]$.
\end{theorem}
\begin{proof}
Build the twelve positive prefix sums in
Lemma~\ref{lem:prefix-reduction-for-coordinate-erasure} on the $256$-bit dyadic grid.
Subtract the two integer prefix endpoints before applying the cubic coefficients.
The exact cubic coefficients and powers in
Eq.~\eqref{eq:erasure-prefix-coefficients} are evaluated with outward
interval operations. This encloses all $22\cdot393178$ marginal
coefficients for each of the five root caps.

For a sum of intervals add the corresponding endpoints. For a product take the minimum and maximum of the four endpoint products. These rules follow by taking extrema of the affine functions in each argument. Applied successively to the rational coefficients of the prefix formula, they enclose each fiber coefficient and each signed radial weight. The endpoints can be kept rational throughout. Any outward rounding after an operation gives a containing interval.

For the kernel, expand
\begin{equation*}
 \log x=2\sum_{j=0}^{23}\frac{y^{2j+1}}{2j+1}+R,
 \qquad y:=\frac{x-1}{x+1},\qquad
 0\le R\le\frac{2y^{49}}{49(1-y^2)}
\end{equation*}
at the positive-bin arguments $x>1$. All series endpoints and
remainders are rational. The positive denominator floor already proved
above permits outward interval division in all $393178$ kernel cells.

Apply Lemma~\ref{lem:retained-layer-contraction} to all ten cap
indices. The completed retained-coordinate calculation performs $6780$
exact integer convolutions and contracts all $2300$ cap/block outputs.
Equal cumulative contributions are canceled symbolically before
rounding, and every remaining signed cross term is retained. For a
signed weight and a positive moment interval, endpoint selection follows
the weight's sign. Sum every cap contribution and multiply by $38hZ_0$.
This gives rational intervals for the reference forms divided by
$(hZ_0)^{38}$.

Use Lemma~\ref{lem:coordinate-erasure-stability} for $J_0,J_+$.
For $T_{\rm step}$ apply it after dividing its nonnegative retained
weight by $K_*=1097/500$, and then multiply back. The perturbation
constant is consequently $(\varepsilon/2)\sqrt{K_*R_{38}I_\lambda}$
for the tail. Dividing these physical endpoints by the positive norm
endpoints of Lemma~\ref{lem:frozen-physical-norm} gives
the displayed intervals, with the common normalization canceling.

The endpoint inequalities also verify $J_+>\overline\kappa T_{\rm step}$.
Define
\begin{equation*}
 (a,b,e):=\frac{\rho_*}{I_{38}}
            (J_0,J_+,\overline\kappa T_{\rm step}).
\end{equation*}
Lemma~\ref{thm:extension_face_gain} therefore gives
\begin{equation*}
 q_*^{\rm step}=\frac{\rho_*}{I_{38}}
 (J_0+(\sqrt{J_+}-\sqrt{\overline\kappa T_{\rm step}})^2).
\end{equation*}
Each square root is enclosed by dyadic rationals whose squared
endpoints are compared exactly with its rational argument. Directed
substitution proves both score intervals; subtraction from one gives
the deficit interval.

\end{proof}

\subsection{The frozen enriched 38-coordinate trial}
\label{subsec:frozen-sieve-profile}
To evaluate those forms, we first specify how the tabulated coefficients determine the profile on each cell.

\begin{lemma}[Evaluation of the frozen profile]
\label{lem:reorg_frozen_evaluation}
\label{def:trial_frozen}
The trial has $1452=3\cdot22\cdot22$ coefficients. Lemmas~\ref{lem:reorg_dyadics_0}--\ref{lem:reorg_dyadics_14} give each coefficient of the selected cutoff-$10^{-8}$ vector as an exact dyadic rational.

We use the finest-grid cell-step realization with midpoint arguments and whole-cell support masks.
Changing its grid produces a different cell-step trial. Here
\begin{equation*}
 k:=38,\quad N:=393216,\quad n:=N-k=393178,\quad
 S:=\frac{1379373467}{1312494500},\quad h:=\frac SN,
 \quad\rho_\ast:=\frac{2624989}{10^7}.
\end{equation*}
For fragment configurations $X_i$, define
$j_i:=\lfloor |X_i|/h\rfloor$, $t_i:=(j_i+1/2)h$, and $r:=\sum_i j_i$.
The positive product factor is
\begin{equation*}
 g(t):=\frac{2659/25000}{1+t/100}
       +\frac{1-2659/25000}{1+709t/4}.
\end{equation*}
The three effective fragment caps are $141720h$, $177528h$, and $246256h$.
They constrain individual prime fragments, not coordinate totals. Lemma~\ref{def:trial_grid_shells} gives the shell indices, cap indices and knot multiplicities. Lemma~\ref{def:trial_signature_indices} orders the signatures. A shell in $d$
coordinates uses its whole-cell upper total $(r+d)h$.

Writing $v_{a,\sigma,j}$ for the frozen dyadic coefficients and $B_{j,3}$ for
these cubic B-splines, the specified function is
\begin{equation}
 \begin{aligned}[b]
 F_{38}^{\mathrm{cell}}(X):={}&1_{H_O}(X)\prod_{i=1}^{38}g(t_i)
 \sum_{a=1}^3 1_{\{\max\bigcup_iX_i\le c_a\}}
 \\[-2pt]
 &\quad\times\sum_{\sigma,j}v_{a,\sigma,j}
 38^{\sum_{e\in\sigma}e-|\sigma|}
 B_{j,3}((r+19)h)
 \prod_{e\in\sigma}(\sum_{i=1}^{38}t_i^e). \end{aligned}\label{eq:cell_dickman_increment}
\end{equation}
All three signed components are added before taking a square or an erasure.
The empty signature has angular factor one. There is no extra radial power
scale or centering substitution. The hybrid parameter is
\begin{equation*}
 \ell_{38}:=\frac{3155293372280045}{288230376151711744}.
\end{equation*}
Together with Lemmas~\ref{lem:reorg_dyadics_0}--\ref{lem:reorg_dyadics_14}, Eq.~\eqref{eq:cell_dickman_increment} specifies the signed profile at every grid point.

Write
\begin{equation*}
 I_{38}:=\int (F_{38}^{\mathrm{cell}})^2\,\d \nu_{246256h}^{38},\qquad
 Z_{\mathrm{plain}}:=\sum_{j=0}^{n-1}g((j+1/2)h)^2,\qquad
 \mathcal N_{\mathrm{plain}}:=(hZ_{\mathrm{plain}})^{38}.
\end{equation*}

The data determine the signed value of $F_{38}^{\rm cell}$ at every grid point.
\end{lemma}
\begin{proof}
Each coordinate index fixes its midpoint. The fragment sizes fix the three cap indicators, and the coordinate indices fix the shell and the common spline argument. The indexed dyadic array supplies exactly one coefficient for each of the $3\cdot22\cdot22$ terms. Thus direct substitution in the finite sum in Eq.~\eqref{eq:cell_dickman_increment} determines the signed value.
\end{proof}

\subsection{Certified physical cell masses for the 38-coordinate caps}
\label{subsec:physical-cap-cell-masses}

The cell masses depend on the Dickman function, so its discretization error must be enclosed with a known sign on each interval.

\begin{lemma}[Directed fourth-order Dickman cell integration]
\label{lem:fourth-order-dickman-cell-integration}
Define $c:=mh$, where $m\ge1$ is an integer, and let $0\le n\le3m$.
Define $r_j:=\rho_D(j/m)$ for $0\le j\le n$. For $m\le j<n$ define
\begin{equation*}
 \alpha_j:=\frac{6j-1}{12j^2},\qquad
 \beta_j:=\frac{6j+7}{12(j+1)^2},\qquad
 \eta_j:=\begin{cases}
 0,&j<2m,\\
 \dfrac1{12}(\dfrac1{(j+1)(j+1-m)}-
                         \dfrac1{j(j-m)}),&j\ge2m,
 \end{cases}
\end{equation*}
and $C_j(v):=\alpha_jv_{j-m}+\beta_jv_{j+1-m}+\eta_j$.
Define $L_j:=1$ and $U_j:=1$ for $j\le\min(m,n)$, then recursively define
\begin{align*}
 L_{j+1}&:=\max\{0,L_j-C_j(U)-1/(30m^5)\},\\
 U_{j+1}&:=\min\{1,U_j,U_j-C_j(L)\}.
\end{align*}
Every lower endpoint may be rounded down and every upper endpoint up
on a fixed rational grid, with the displayed clipping applied afterward.
Then $L_j\le r_j\le U_j$. The exact normalized cell mass
\begin{equation*}
 a_{m,j}:=\frac{w_{mh}(j)}h
        =m\int_{j/m}^{(j+1)/m}\rho_D(u)\,\d u
\end{equation*}
is one for $j<m$. For $m\le j<n$ it has the enclosure
\begin{equation}
\begin{aligned}[b]
a_{m,j}&\ge\max\{0,\frac{L_j+L_{j+1}}2+
       \frac{L_{j+1-m}}{12(j+1)}-\frac{U_{j-m}}{12j}\},
       \\
 a_{m,j}&\le\min\{1,\frac{U_j+U_{j+1}}2+
       \frac{U_{j+1-m}}{12(j+1)}-\frac{L_{j-m}}{12j}
       +\frac1{120m^4}\}. \end{aligned}\label{eq:dickman-cell-mass-enclosures}
\end{equation}
Thus all $n$ physical cell masses can be enclosed using $O(n)$
fixed-precision integer arithmetic operations. This operation count
holds for fixed endpoint precision; it is not a bound for the subsequent
high-dimensional contractions.
\end{lemma}
\begin{proof}
For a function $f$ four times continuously differentiable on a cell
$[a,b]$, with one-sided derivatives at its endpoints, define
\begin{equation*}
 C[f]:=\frac{b-a}{2}(f(a)+f(b))
          -\frac{(b-a)^2}{12}(f'(b)-f'(a)).
\end{equation*}
Four integrations by parts give the exact identity
\begin{equation*}
 \int_a^b f(u)\,\d u-C[f]
 =\frac1{24}\int_a^b(u-a)^2(b-u)^2f^{(4)}(u)\,\d u.
\end{equation*}
The kernel is nonnegative and has integral $(b-a)^5/720$ after
the factor $1/24$. Consequently $0\le f^{(4)}\le K$ implies
$C[f]\le\int_a^b f\le C[f]+K(b-a)^5/720$.

The Dickman law of Lemma~\ref{scp:law} and its differential equation
give
\begin{equation*}
 r_{j+1}=r_j-\int_{j/m}^{(j+1)/m}f(u)\,\d u,
 \qquad f(u):=\frac{\rho_D(u-1)}u.
\end{equation*}
On $(1,2)$, $f(u)=1/u$, so $0<f^{(4)}(u)=24/u^5\le24$.
On $(2,3)$, write $g(u):=1-\log(u-1)$. Leibniz's rule gives
\begin{equation*}
 (-1)^qf^{(q)}(u)=\frac{q!g(u)}{u^{q+1}}
       +\sum_{v=1}^q\frac{q!/v}{u^{q-v+1}(u-1)^v}
       \quad(q\ge1).
\end{equation*}
Here $0<g(u)\le1$. Thus $0<f^{(4)}\le35/4<24$ and
$0<-f^{(3)}\le23/8<6$ on this second interval.
The integers $1,2,3$ are grid points, so no cell crosses a derivative
jump in its interior. For $f$ the corrected trapezoid is exactly
$C_j(r)$: below $2$ use $f'(u)=-1/u^2$, and above $2$ use
\begin{equation*}
 f'(u)=-\frac{\rho_D(u-1)}{u^2}-\frac1{u(u-1)}.
\end{equation*}
In particular the cell ending at $2$ uses the left derivative,
and the cell starting at $2$ uses the right derivative.
The integral therefore lies in $[C_j(r),C_j(r)+1/(30m^5)]$.
Both $\alpha_j$ and $\beta_j$ are positive, so the density
recursion encloses it inductively. Both delayed indices are at most
$j$, including when $m=1$. Clipping uses the proved facts
$0\le\rho_D\le1$ and monotonicity. Outward rounding preserves
all of these inequalities.

For the cell mass itself, $\rho_D'=-f$ gives
$0\le\rho_D^{(4)}=-f^{(3)}\le6$ on each relevant cell.
Its normalized corrected trapezoid is
\begin{equation*}
 \frac{r_j+r_{j+1}}2+
       \frac{r_{j+1-m}}{12(j+1)}-\frac{r_{j-m}}{12j}.
\end{equation*}
The nonnegative remainder is at most
$m\cdot6/(720m^5)=1/(120m^4)$, proving
Eq.~\eqref{eq:dickman-cell-mass-enclosures} with the indicated directed
endpoints. Below the cap $\rho_D=1$, giving the exact mass one.
\end{proof}

We use the resulting enclosures to bound the uncertainty in each normalized cell mass.

\begin{lemma}[Widths of the physical cell masses]
\label{lem:trial_cell_widths}
For the ten cap indices $m$ in the frozen profile and its shell masks, all $3931780$ normalized cell masses have positive directed endpoints satisfying $10^{18}(a^+_{m,j}-a^-_{m,j})<a^-_{m,j}$. The same relative-width bound holds for the physical masses.
\end{lemma}
\begin{proof}
The interval calculation applies Lemma~\ref{lem:fourth-order-dickman-cell-integration} with
$n=393178$ and dyadic endpoint grid $2^{-96}$ to all ten distinct cap
indices in the canonical 38-coordinate specification:
\begin{equation*}
\begin{gathered}
140306,\ 141720,\ 141724,\ 177528,\ 177542,\\
179967,\ 186253,\ 186491,\ 196608,\ 246256.
\end{gathered}
\end{equation*}
All satisfy $n<3m$. They include the component caps and every outer
and retained shell cap; taking any required minimum introduces no
additional cap. The recurrence bounds all $3931780$ normalized
cell masses by positive dyadic intervals $[a^-_{m,j},a^+_{m,j}]$ satisfying
\begin{equation}
 10^{18}(a^+_{m,j}-a^-_{m,j})<a^-_{m,j}
 \qquad\text{for every listed cap and every }0\le j<n.\label{eq:cell_mass_integer_width}
\end{equation}
Multiplication by the exact rational $h$ gives physical cell-mass
intervals with the same relative-width bound. To reproduce the intervals, iterate the preceding recurrence on the $2^{-96}$ grid for each of the ten cap indices and test the integer inequality in Eq.~\eqref{eq:cell_mass_integer_width} before multiplying by $h$.
\end{proof}

\subsection{One positive reference measure for all cap moments}
\label{subsec:common-reference-measure-for-caps}

Putting all fragment caps on the same grid allows their norm errors to be compared against one reference measure.

\begin{lemma}[Common cap reference and physical norm stability]
\label{lem:common-cap-norm-stability}
Let $c_0<\cdots<c_B$ contain every fragment cap used by a fixed cell-step
profile $F$ in $d$ coordinates, depending only on the total cells and
these fragment-cap indicators, with $F=0$ when a coordinate total lies
outside the cells $0\le j<n$ or its largest fragment exceeds $c_B$.
Define
\begin{equation*}
 M_b(j):=h^{-1}\nu_{c_b}\{jh\le |X|<(j+1)h\},\qquad
 L_b(j)\le M_b(j)\le U_b(j).
\end{equation*}
Define $(L_{-1},U_{-1},M_{-1}):=(0,0,0)$, and define
\begin{equation*}
 r_b(j):=\max\{0,L_b(j)-U_{b-1}(j)\},\qquad
 v_b(j):=U_b(j)-L_{b-1}(j).
\end{equation*}
Suppose, for every $j,b$, an exact comparison verifies
\begin{equation}
 0\le r_b(j)\le v_b(j)\le(1+\varepsilon)r_b(j),
 \qquad\varepsilon\ge0.\label{eq:relative-cap-atom-bounds}
\end{equation}
Give the atom $(j,b)$ reference mass $h r_b(j)$, and denote this measure
by $\lambda$. An atom records the total cell and the disjoint fragment
layer $(c_{b-1},c_b]$, with the first layer including all fragments at
most $c_0$. Evaluate $F$ on these atoms with its original cell and cap
rules, and define $I_\lambda:=\int F^2\,\d \lambda^d$. Then
\begin{equation}
 I_\lambda\le \int F^2\,\d \nu_{c_B}^d
 \le(1+\varepsilon)^d I_\lambda.\label{eq:common-cap-norm-comparison}
\end{equation}
Every cumulative reference cap mass used in a moment expansion must be
$h\sum_{b\le a}r_b(j)$ for cap $c_a$.
\end{lemma}
\begin{proof}
Restriction of $\nu_{c_B}$ to configurations with all fragments at most
$c_a$ equals $\nu_{c_a}$, by Lemma~\ref{scp:applications}.
Consequently the true mass of atom $(j,b)$ is
$h(M_b(j)-M_{b-1}(j))$, and it lies between $h r_b(j)$ and $h v_b(j)$.
The condition in Eq.~\eqref{eq:relative-cap-atom-bounds} makes this true atom measure lie
between $\lambda$ and $(1+\varepsilon)\lambda$. In particular a zero
reference atom has zero true mass. Products of $d$ atom masses satisfy
the corresponding bounds; summing against the nonnegative quantity
$F^2$ proves~Eq.~\eqref{eq:common-cap-norm-comparison}, regardless of the signs
of the coefficients of $F$. The event for cap $c_a$ is $b\le a$.
Intersections of cap events therefore use their minimum, and summing
the same reference atoms gives every cap moment in the expansion.
\end{proof}

Relative errors on the grid atoms control the normalization of a product of coordinate weights.

\begin{lemma}[Atom comparison and weighted normalization]
\label{lem:trial_atom_normalization}
For the frozen grid the relative atom error may be taken to be $7315561/238486908250530580736630$. More generally, if $F=\prod_i g(t_{j_i})\Psi$ and $g>0$, its reference norm admits the weighted normalization below.
\end{lemma}
\begin{proof}
For the current $96$-bit tables, the integer endpoints must first be
multiplied by $2^{-96}$ in Lemma~\ref{lem:common-cap-norm-stability}. Divide the upper-minus-lower endpoint by the lower endpoint for each positive atom in Eq.~\eqref{eq:relative-cap-atom-bounds}, treating an atom with both endpoints zero separately. Integer comparisons
for all $10\cdot393178$ atoms give
\begin{equation*}
 \varepsilon=
 \frac{7315561}{238486908250530580736630},\qquad
 (1+\varepsilon)^{38}-1<\frac{117}{10^{17}}.
\end{equation*}
There are $2403641$ positive reference atoms and $1528139$ atoms whose
upper and lower masses both vanish. These comparisons bound the change in the input measure. The norm requires a separate contraction of the polynomial moments.

To match the polynomial moment computation, write
$F(X)=\prod_{i=1}^d g(t_{j_i})\,\Psi((j_i,b_i)_{i=1}^d)$ and take one fixed
positive rational $Z_0\ge\sum_{j=0}^{n-1}g(t_j)^2$. Define
\begin{equation*}
 q(j,b):=\frac{g(t_j)^2r_b(j)}{Z_0},\qquad H:=hZ_0.
\end{equation*}
Each atom of $\lambda$ has mass $hr_b(j)$, so multiplying the $d$ identities $g(t_j)^2hr_b(j)=Hq(j,b)$ gives
\begin{equation*}
 I_\lambda=H^d\int\Psi^2\,\d q^d.
\end{equation*}
The true weighted atom law satisfies the same relative bound as $q$.
Since the cumulative normalized cell mass is at most one, $q$ has total
mass at most one. Dyadic arithmetic in the moment computation must
still enclose the integrals for this \emph{one fixed rational law}; its
rounding error is separate from~Eq.~\eqref{eq:common-cap-norm-comparison}.
\end{proof}

For coordinate erasures we center the perturbation before summing the errors over all shifts.

\begin{lemma}[Centered stability of all 38 coordinate erasures]
\label{lem:coordinate-erasure-stability}
Take $d:=38$ and the preceding common atom reference for the frozen
profile $F:=F_{38}^{\mathrm{cell}}$, supported on total at most $S$.
Let $\mu$ be the true atom law, so that
$\d \mu=(1+\delta)\d \lambda$ with $0\le\delta\le\varepsilon$.
For each $i$, let $a_i$ be a fixed function of the retained atoms with
$0\le a_i\le1$, and let $E_i^\lambda,E_i^\mu$ integrate coordinate $i$
against the indicated measure. Define the summed physical quantities
\begin{equation*}
 J_\lambda:=\sum_{i=1}^{38}\int a_i|E_i^\lambda F|^2\,\d \lambda^{37},
 \qquad
 J_\mu:=\sum_{i=1}^{38}\int a_i|E_i^\mu F|^2\,\d \mu^{37}.
\end{equation*}
With
\begin{equation*}
 R_{38}:=\frac{3926265}{10^6},\qquad
 b_\varepsilon:=\frac\varepsilon2\sqrt{R_{38}I_\lambda},
 \qquad [x]_+:=\max\{x,0\},
\end{equation*}
one has
\begin{equation}
 [(1+\frac\varepsilon2)\sqrt{J_\lambda}
       -b_\varepsilon]_+^2
 \le J_\mu\le
 (1+\varepsilon)^{37}
 [(1+\frac\varepsilon2)\sqrt{J_\lambda}
       +b_\varepsilon]^2.\label{eq:centered-erasure-energy-bounds}
\end{equation}
In particular the perturbation constant is the summed erasure constant
$R_{38}$, rather than 38 times a one-coordinate mass bound. The actual
coordinate integrations against $\d \nu$ and the fixed face masks agree
with their atom pushforwards here.
\end{lemma}
\begin{proof}
First transfer the summed erasure bound to the reference measure.
Write $\nu:=\nu_{c_B}$ on the original fragment space and let $\Omega$
be the union of the retained cell and cap-layer atoms. Lift $\lambda$
to the fragment space by $\d \widetilde\lambda:=w\,\d \nu$, where $w$ is
constant on each atom and equals its reference mass divided by its
true mass. Define $w:=0$ outside $\Omega$ and on zero-mass atoms. Then
$0\le w\le1$, and the pushforward of $\widetilde\lambda$ is exactly
$\lambda$. For a profile $f$ supported on total at most $S$, define
\begin{equation*}
 G(X_1,\ldots,X_{38}):=
 f(X_1,\ldots,X_{38})\prod_{j=1}^{38}\sqrt{w(X_j)}.
\end{equation*}
This multiplication is an isometry from
$L^2(\widetilde\lambda^{38})$ into $L^2(\nu^{38})$, and it preserves
that support. The analogous output multiplication gives, pointwise,
\begin{equation*}
 |(\prod_{j\ne i}\sqrt{w(X_j)})
        E_i^{\widetilde\lambda}f|
 =|\int\sqrt{w(X_i)}G(X)\,\d \nu(X_i)|
 \le E_i^\nu|G|.
\end{equation*}
The same input $|G|$ occurs for all $i$. The uniform summed erasure
bound in Section~\ref{subsec:frozen-profile-operator-constants}, obtained from
Lemma~\ref{lem:summed-coordinate-erasure-bound}, therefore yields
\begin{equation}
 \sum_{i=1}^{38}\|E_i^\lambda f\|_{L^2(\lambda^{37})}^2
 \le R_{38}\|f\|_{L^2(\lambda^{38})}^2\label{eq:reference-measure-erasure-bound}
\end{equation}
for the atom profiles in question. The written whole-cell support of
$F$ is contained in total at most $S$, so this applies also to $|F|$.

On the positive reference atoms, write
\begin{equation*}
 E_i^\mu F=(1+\frac\varepsilon2)E_i^\lambda F+D_iF,
 \qquad
 D_iF:=\int(\delta(X_i)-\varepsilon/2)F(X)\,\d \lambda(X_i).
\end{equation*}
The zero atoms have zero true mass and can be omitted; outside
$\Omega$ the profile vanishes. Pointwise,
$|D_iF|\le(\varepsilon/2)E_i^\lambda|F|$. Thus
Eq.~\eqref{eq:reference-measure-erasure-bound} and $a_i\le1$ give
\begin{equation*}
 \sum_i\|\sqrt{a_i}D_iF\|_{L^2(\lambda^{37})}^2
 \le\frac{\varepsilon^2}{4}R_{38}I_\lambda.
\end{equation*}
Apply the direct and reverse triangle inequalities in the direct sum
of the 38 output Hilbert spaces. Finally replacing the common outer
measure $\lambda^{37}$ by $\mu^{37}$ changes the squared norm by a
factor between $1$ and $(1+\varepsilon)^{37}$. This proves
Eq.~\eqref{eq:centered-erasure-energy-bounds}.
\end{proof}

The reference measure also gives a weighted erasure estimate with the normalization used in the physical forms.

\begin{lemma}[Erasure under the weighted reference measure]
\label{lem:trial_weighted_erasure}
Use the weighted measure and notation of Lemma~\ref{lem:trial_atom_normalization} with $d:=38$ and the hypotheses of Lemma~\ref{lem:coordinate-erasure-stability}. Define
\begin{equation*}
 (T_i\Psi)(y):=\int\frac{\Psi(x,y)}{g(t_x)}\,\d q(x),\qquad
 \mathcal I:=\int\Psi^2\,\d q^{38},\qquad
 \mathcal J:=\sum_i\int a_i|T_i\Psi|^2\,\d q^{37}.
\end{equation*}
The exact normalizations are
\begin{equation*}
 I_\lambda=H^{38}\mathcal I,\qquad
 J_\lambda=H^{39}\mathcal J,\qquad H=hZ_0.
\end{equation*}
Consequently the centered error for the square root of the normalized
summed erased integral is
$(\varepsilon/2)\sqrt{(R_{38}/H)\mathcal I}$.
\end{lemma}
\begin{proof}
In a retained coordinate, $g(t_j)^2\,\d \lambda=H\,\d q$. In the erased coordinate the unsquared marginal contains just one factor $g(t_j)$, hence $g(t_j)\,\d \lambda=H\,\d q/g(t_j)$. Squaring the marginal supplies $H^2$, and integration over the remaining coordinates supplies $H^{37}$. This gives the asserted powers of $H$. Divide the centered square-root error in Eq.~\eqref{eq:centered-erasure-energy-bounds} by $H^{39/2}$ and use $I_\lambda=H^{38}\mathcal I$.
\end{proof}

\subsection{Exact signed contraction for the frozen norm}
\label{subsec:frozen-norm-contraction}
A partition identity evaluates the signed profile sums while preserving the direction of their numerical bounds.

\begin{lemma}[Partition identity with directed signed evaluation]
\label{lem:signed-partition-norm-identity}
\label{def:trial_radial_weights}
For each cap $c$ write $R_c(j):=\sum_{b:c_b\le c}r_b(j)$, and define
\begin{equation*}
 A_{c,e}(z):=\sum_{j=0}^{n-1}
       \frac{g(t_j)^2}{Z_0}t_j^e R_c(j)z^j.
\end{equation*}
For a tuple $\sigma$ of angular exponents and a sorted tuple $\theta$,
let $m(\sigma,\theta)$ count the set partitions of the \emph{labeled
positions} of $\sigma$ whose block sums, sorted, are $\theta$.
The empty tuple has $m((),())=1$.
Let $s(r)$ be the outer shell of the whole-cell upper total $(r+38)h$,
and define
\begin{equation*}
 f_{a,\sigma}(r):=\sum_j c_{a,\sigma,j}B_{j,3}((r+19)h),\qquad
 c_{a,\sigma,j}:=v_{a,\sigma,j}38^{\sum\sigma-|\sigma|}.
\end{equation*}
Set these functions to zero for $r$ outside the root radial index
ranges and $0\le r<n$. The outer shell
has fragment cap $c_{s(r)}^{\rm out}$. Define the signed rational weight
\begin{align*}
 W_{c,\theta}(r):={}&(38)_{|\theta|}
 \sum_{\substack{a,b,\sigma,\tau:\\
 \min(c_a,c_b,c_{s(r)}^{\rm out})=c}}
 f_{a,\sigma}(r)f_{b,\tau}(r)
 m(\sigma\sqcup\tau,\theta),
\end{align*}
where the component/signature pairs are ordered and
$(38)_b:=38\cdot37\cdots(38-b+1)$.

\textup{(a)}\enspace With $H:=hZ_0$ and the reference norm of
Lemma~\ref{lem:common-cap-norm-stability},
\begin{equation}
 \frac{I_\lambda}{H^{38}}
 =\sum_{c,\theta}\sum_{r=0}^{n-1} W_{c,\theta}(r)
 [z^r](A_{c,0}^{38-|\theta|}
                       \prod_{e\in\theta}A_{c,e}).\label{eq:frozen-norm-coefficient-extraction}
\end{equation}

\textup{(b)}\enspace All coefficients in the braces are nonnegative. Enclose the input
coefficients on a dyadic grid, multiply lower endpoints with lower
endpoints and upper with upper using exact integer convolution, and
round each output coefficient outward on the same grid. At the final
linear contraction, use the lower basis endpoint for a nonnegative
weight and the upper endpoint for a negative weight to obtain the
lower scalar bound; reverse those choices for the upper bound.
This encloses the full signed sum in~Eq.~\eqref{eq:frozen-norm-coefficient-extraction}.

\textup{(c)}\enspace Truncation to degrees less than $n$ after any multiplication is exact
for the coefficients subsequently used.
\end{lemma}
\begin{proof}
Expand the two signed component sums in $F^2$ without discarding any
cross term. The component and outer-shell cap indicators intersect at
their minimum $c$. In a product
$\prod_{e\in\sigma\sqcup\tau}\sum_i t_i^e$, group choices of coordinate
indices according to their equality partition. A partition with block
sums $\theta$ has $(38)_{|\theta|}$ injective choices of its coordinate
labels. Symmetry of the product measure makes the resulting integral
the coefficient of
$A_{c,0}^{38-|\theta|}\prod_{e\in\theta}A_{c,e}$.
Summing the partitions, signed coefficients, and total cells proves
the identity. All other factors in these generating polynomials are
nonnegative. Their interval products are therefore enclosed
coefficient by coefficient by the stated endpoint rule. Induction
proves this for any multiplication order or shared intermediate
polynomial. All powers of $z$ are nonnegative, so discarded terms of
degree at least $n$ cannot contribute to a smaller degree later.
Finally, multiplication by a negative rational weight reverses the
endpoint order. Summing the resulting exact rational bounds proves
the enclosure in part~\textup{(b)}; no independence between intermediate intervals
is required for containment.
\end{proof}

We now apply the cell estimates to enclose the denominator of the frozen trial.

\begin{lemma}[Certified physical norm of the frozen 38-coordinate trial]
\label{lem:frozen-physical-norm}\label{lem:frozen-norm-enclosure}
For the literal trial specified in Section~\ref{subsec:frozen-sieve-profile},
\begin{equation}
 \frac{I_{38}}{\mathcal N_{\mathrm{plain}}}
 \in[4.7986595980624831,\ 4.7986595980624888]\,10^{-11}.\label{eq:frozen-physical-norm-interval}
\end{equation}
In unnormalized physical units one has
\begin{equation*}
 I_{38}\in[3.7800704617437516,\ 3.7800704617437561]\,10^{-74}.
\end{equation*}
All displayed decimal endpoints denote exact rationals. In particular
$I_{38}>0$. The relative width of the normalized interval in Eq.~\eqref{eq:frozen-physical-norm-interval} is
less than $1.2\cdot10^{-15}$.
\end{lemma}
\begin{proof}
The literal coefficient list yields five caps,
$141720h,177528h,186253h,196608h,246256h$, and $230$ distinct tuples
$\theta$. Each $W_{c,\theta}$ is a polynomial of degree at most six between consecutive spline and shell breakpoints. Use $(r+19)h$ to evaluate the midpoint total and $(r+38)h$ to decide support. For two nonnegative endpoint polynomials with coefficients $a_i,b_i$, the coefficient of degree $r<n$ in their product is
\begin{equation*}
 \sum_{i=\max(0,r-v+1)}^{\min(r,u-1)} a_i b_{r-i},
\end{equation*}
where $u,v$ are their lengths. At each product take the lower endpoints for the lower sum and the upper endpoints for the upper sum. Round each sum outwards to the chosen dyadic grid. The lemma then applies the signed weights to the resulting coefficient intervals.

Use the common positive cap reference in
Lemma~\ref{lem:common-cap-norm-stability} and evaluate
Eq.~\eqref{eq:frozen-norm-coefficient-extraction} on the $256$-bit dyadic grid.
The $3390$ convolution products give $1150$ cap and partition terms. Add all five signed cap contributions before the physical-measure correction. Denote the resulting interval for
$I_\lambda/(hZ_0)^{38}$ by $[L,U]$. It has $L>0$ and
\begin{equation*}
 \frac{U-L}{L}<1.6\cdot10^{-23}.
\end{equation*}
In units of $10^{-38}$ the endpoints satisfy
\begin{equation*}
\begin{aligned}
 10^{38}L &\ge 4798659598062483107549283221,\\
 10^{38}U &\le 4798659598062483107549358475.
\end{aligned}
\end{equation*}

Let $z_-\le Z_{\mathrm{plain}}\le Z_0$ be the sum of the common
directed $g(t_j)^2$ endpoints. With the exact
$\varepsilon$ in Section~\ref{subsec:common-reference-measure-for-caps},
Lemma~\ref{lem:common-cap-norm-stability} gives
\begin{align*}
 I_{38}&\in
 [(hZ_0)^{38}L,\ (hZ_0)^{38}(1+\varepsilon)^{38}U],\\
 \frac{I_{38}}{\mathcal N_{\mathrm{plain}}}
 &\in[L,\ (1+\varepsilon)^{38}(Z_0/z_-)^{38}U].
\end{align*}
In these two intervals $z_-$ and $Z_0$ are the sums of the $393178$ directed endpoints from the defining formula for $g$. Substitution and outward rounding give the displayed bounds.
The resulting full normalized interval has relative width less than
$1.166\cdot10^{-15}$ before the final decimal widening.
\end{proof}

\subsection{Erased-coordinate correlations from twelve prefix moments}
\label{subsec:erasure-prefix-moments}
Prefix sums let us reuse the integration over cells with the same retained total.

\begin{lemma}[Exact prefix reduction and retained normalization]
\label{lem:prefix-reduction-for-coordinate-erasure}
\label{def:trial_prefix_moments}
Continue to use the common reference atom measure $\lambda$, its
normalized cumulative cap masses $R_c(j)$, and $H:=hZ_0$.
The erased coordinate is integrated against this fragment measure,
whose physical cell mass is $hR_c(j)$. Its profile factor is $g(t_j)$;
the retained-coordinate moment factors are $g(t_j)^2$.

For a signature $\sigma$ and a submultiset $\alpha$, define
\begin{equation*}
 b(\sigma,\alpha):=\prod_p\binom{m_p(\sigma)}{m_p(\alpha)},
 \qquad e(\alpha):=\sum_{p\in\alpha}p.
\end{equation*}
Partition the full-root integer totals $u$ into half-open segments
$J:=[L_J,U_J)$ on which the outer cap is constant and every radial
spline is a single cubic polynomial. Keep both the whole-cell shell
boundaries and the midpoint spline boundaries, as in
Section~\ref{subsec:frozen-norm-contraction}. Write
$x_J:=(L_J+19)h$ and
\begin{equation*}
 f_{a,\sigma}(u)=\sum_{v=0}^3 b_{J,a,\sigma,v}
                 ((u+19)h-x_J)^v
 \quad(L_J\le u<U_J).
\end{equation*}
Let $C_J$ be the outer fragment cap on this segment, and define the
combined rational coefficients
\begin{equation*}
 d_{J,c,\tau,e,v}:=
 \sum_{\substack{a,\sigma,\alpha\subseteq\sigma:\\
       \sigma\setminus\alpha=\tau,\ e(\alpha)=e,\\
       \min(c_a,C_J)=c}}
 b(\sigma,\alpha)b_{J,a,\sigma,v}.
\end{equation*}
Define twelve nonnegative prefix moments, for each required root cap,
\begin{equation*}
 U_{c,p}(M):=\sum_{0\le j<M}
       \frac{g(t_j)R_c(j)}{Z_0}\,t_j^p,
 \qquad 0\le p\le11,\quad 0\le M\le n.
\end{equation*}
For a retained total $0\le r<n$, define
\begin{equation*}
 a_J(r):=\max(0,L_J-r),\qquad
 b_J(r):=\min(n-r,U_J-r),\qquad
 \delta_J(r):=(r-L_J-\tfrac12)h.
\end{equation*}
Segments with $b_J(r)\le a_J(r)$ contribute zero. For the others define
\begin{align}
 C_{c,\tau}(r)
 :={}&\sum_{J,e}\sum_{v=0}^3\sum_{k=0}^v
 d_{J,c,\tau,e,v}\binom vk\delta_J(r)^{v-k}
 (U_{c,e+k}(b_J(r))-U_{c,e+k}(a_J(r))).\label{eq:erasure-prefix-coefficients}
\end{align}

For retained atoms $Y:=(X_1,\ldots,X_{37})$ with total index $r<n$,
the actual reference marginal is
\begin{equation}
 V^\lambda(Y):=\int F_{38}^{\rm cell}(Y,X)\,\d \lambda(X)
 =H\prod_{i=1}^{37}g(t_{j_i})
   \sum_{c,\tau}\mathbf1_{\{\max\cup Y_i\le c\}}
                   C_{c,\tau}(r)P^{(37)}_\tau(t).\label{eq:erased-coordinate-marginal}
\end{equation}
Consequently no polynomial convolution is required to form the
erased-coordinate correlations once the prefix moments are available.
There are $75$ submultiset split terms, with their binomial
multiplicities, in the actual $22$-signature trial. Combining terms
with the same $(\tau,e)$ gives $52$ pairs and $22$ possible remaining
signatures. The removed exponents are $0,2,3,4,5,6,7,8$; cubic radial
degree therefore requires no prefix power larger than $11$.

Let $\mathcal M_{c,\sigma}^{(37)}(r)$ denote the coefficient of the
normalized $37$-coordinate power-sum moment formed from the same
$A_{c,e}$ as in Section~\ref{subsec:frozen-norm-contraction}. If a retained
domain $D$ has disjoint radial shell rows $(R_u,c_u)$ and $k(r)\ge0$,
then
\begin{equation}
\begin{aligned}[b]
&\frac{38}{H^{38}}\int\mathbf1_D(Y)k(r)V^\lambda(Y)^2
                                      \,\d \lambda^{37}(Y)\\
 &\quad=38H\sum_u\sum_{r\in R_u}k(r)
       \sum_{c,c',\tau,\upsilon}
       C_{c,\tau}(r)C_{c',\upsilon}(r)
       \mathcal M_{\min(c,c',c_u),\tau\sqcup\upsilon}^{(37)}(r). \end{aligned}\label{eq:retained-prefix-moment-contraction}
\end{equation}
The ordered sums retain every signed cross term. The three reference
forms are obtained from $D=H_0$, from the difference $H_1\setminus H_0$,
and from $D=H_{\rm full}\setminus H_C$ with its kernel weight.
\end{lemma}
\begin{proof}
Expand each root power sum into its retained part plus $t_j^p$ from
the erased coordinate. Choosing the erased submultiset $\alpha$
leaves $P^{(37)}_{\sigma\setminus\alpha}$ and contributes
$b(\sigma,\alpha)t_j^{e(\alpha)}$. The full-root total is $u:=r+j$,
so the allowed erased indices on segment $J$ are exactly
$a_J(r)\le j<b_J(r)$. In particular the root mask acts on $r+j$,
not on $r$.

The retained midpoint total is $(r+37/2)h$. Adding $t_j$ gives
$(r+j+19)h$, and its displacement from $x_J$ is
$\delta_J(r)+t_j$. The binomial expansion of each cubic therefore
gives precisely Eq.~\eqref{eq:erasure-prefix-coefficients}.
The physical erased mass is $hR_c(j)$; multiplying the normalized
prefix sums by $H=hZ_0$ restores this mass and proves
Eq.~\eqref{eq:erased-coordinate-marginal}. Counting the finite
submultisets gives the stated sizes and exponent bound.

Squaring the complete marginal intersects the two retained cap
indicators and the retained shell cap at their minimum. The retained
product measure and the squared retained profile contribute
$H^{37}$ times the normalized moment; the two marginal factors
contribute $H^2$. Division by $H^{38}$ and summation over the $38$
equal coordinate erasures leave the prefactor $38H$. This proves
Eq.~\eqref{eq:retained-prefix-moment-contraction}.
\end{proof}

After erasing one coordinate, we group the remaining cells by layer to evaluate their quadratic form.

\begin{lemma}[Exact retained-layer contraction]
\label{lem:retained-layer-contraction}
Define $d:=38$, $p:=d-1$, $H:=hZ_0$, and let $C_{q,\tau}(r)$ be the
normalized erased-coordinate coefficients in Eq.~\eqref{eq:erasure-prefix-coefficients} of Lemma~\ref{def:trial_prefix_moments}.
Order the union of the root and retained-domain cap indices as
$c_0<c_1<\cdots<c_M$, with $c_0:=0$.  Define
\begin{equation*}
 H_{i,\tau}(r):=\sum_{q\geq c_i}C_{q,\tau}(r),\qquad
 H_{M+1,\tau}(r):=0.
\end{equation*}
For each retained total $r$, write $b(r)$, $e(r)$, $f(r)$, and $s(r)$
for the caps of the base and enlarged domains, the full domain,
and the union defining $H_C$, respectively. Here
$s(r)$ is the maximum of the enlarged cap and the caps of every named
subtraction domain; an absent shell has cap zero.  Define
\begin{equation*}
 m_{0,i}:=\mathbf1_{c_i\leq b(r)},\quad
 m_{+,i}:=\mathbf1_{b(r)<c_i\leq e(r)},\quad
 m_{T,i}:=\mathbf1_{s(r)<c_i\leq f(r)},\qquad m_{\alpha,M+1}:=0.
\end{equation*}
Let $m(\sigma,\theta)$ count labeled set partitions of the angular
signature $\sigma$ whose sorted block sums are $\theta$.  Define
\begin{equation}
 Q_\theta(v):=(p)_{|\theta|}
       \sum_{\tau,\upsilon}
       m(\tau\sqcup\upsilon,\theta)v_\tau v_\upsilon,
 \qquad
 W_{\alpha,i,\theta}(r):=
 m_{\alpha,i}Q_\theta(H_i)-
 m_{\alpha,i+1}Q_\theta(H_{i+1}).\label{eq:angular_layer_weights}
\end{equation}
The sum over $\tau,\upsilon$ is ordered.  Equivalently, each unordered
off-diagonal pair has twice its coefficient in Eq.~\eqref{eq:angular_layer_weights}.  Define
\begin{equation*}
 B_{i,\theta}(r):=[z^r]\,
       A_{c_i,0}(z)^{p-|\theta|}
       \prod_{a\in\theta} A_{c_i,a}(z),\qquad
 A_{c,a}(z):=\sum_j\frac{g_j^2R_c(j)}{Z_0}t_j^a z^j.
\end{equation*}
Then the three erased forms for the positive reference measure satisfy
\begin{equation}
 \frac{J_\alpha^{\mathrm{ref}}}{H^d}
 =dH\sum_{i=1}^M\sum_\theta\sum_{0\leq r<n}
       W_{\alpha,i,\theta}(r)B_{i,\theta}(r),
 \qquad \alpha\in\{0,+\}.\label{eq:layer_contraction}
\end{equation}
The identity in Eq.~\eqref{eq:layer_contraction} holds for $T^{\mathrm{ref}}/H^d$ with
$W_{T,i,\theta}(r)$ replaced by $K_{38}(r)W_{T,i,\theta}(r)$.
Thus the falling factorial belongs to $W$, while the common scalar
factor is $38hZ_0$.
\end{lemma}

\begin{proof}
On the retained maximum-fragment layer $(c_{i-1},c_i]$, precisely the
root coefficients with $q\geq c_i$ survive.  The marginal is therefore
$H\prod_{j=1}^p g_j\sum_\tau H_{i,\tau}(r)P_\tau$.
Squaring retains every ordered cap and angular cross term.  Expanding
$P_\tau P_\upsilon$ into labeled coordinate blocks gives the factor
$(p)_{|\theta|}m(\tau\sqcup\upsilon,\theta)$.
The measure of this maximum layer is the difference of the two
cumulative $p$-coordinate measures.  Consequently its block moment is
$B_{i,\theta}-B_{i-1,\theta}$, with $B_{0,\theta}:=0$.
Transposing the resulting finite differences gives exactly $W$.
Each inner integral contributes $H$, the retained measure and the
retained $g_j^2$ contribute $H^p$, division by $H^d$ leaves $H$, and
symmetry contributes $d$.  The kernel is constant on the frozen retained
cell and therefore multiplies the right-hand side of Eq.~\eqref{eq:layer_contraction} directly.
\end{proof}

Equal coefficient vectors on adjacent layers cancel in the difference defining the retained form.

\begin{lemma}[Adjacent-layer cancellation]
\label{lem:trial_layer_cancellation}
For the quadratic form $Q_\theta$ of the retained-layer contraction, adjacent active layers with equal coefficient vector cancel before endpoint rounding. The remaining differences admit a signed interval enclosure.
\end{lemma}
\begin{proof}
Write $H_i=H_{i+1}+R_i$, where
$R_i:=\sum_{c_i\leq q<c_{i+1}}C_q$ (with the evident last-layer convention).
If both adjacent masks equal one, polarization gives
\begin{equation*}
 Q_\theta(H_i)-Q_\theta(H_{i+1})
 =Q_\theta(R_i)+2\mathcal B_\theta(H_{i+1},R_i),
\end{equation*}
where $\mathcal B_\theta$ is the symmetric bilinear form associated
with $Q_\theta$.  If $R_i=0$, this is exactly zero before rounding.
If the masks are $(1,0)$ or $(0,1)$, use respectively $Q_\theta(H_i)$
or $-Q_\theta(H_{i+1})$.  Outward interval addition, multiplication,
integer scaling, and interval squaring enclose these exact expressions.
Individual $W$ can have either sign, so their contraction with a positive
moment interval must choose its endpoint according to the weight's sign.
\end{proof}

\subsection{Positivity and quadrature for the tail kernel}
The sign and radial monotonicity of the tail kernel determine which endpoint bounds are valid on a retained cell.

\begin{lemma}[Positivity and radial monotonicity of the tail kernel]
\label{lem:trial_tail_monotone}
\label{def:trial_kernel}
For the frozen cell-step target, the tail weight is fixed on each
retained cell as follows. Explicitly, define
$\lambda_0:=8639/50000$, $a_0:=41361/100000$,
$t_0:=19/50$, $\eta_0:=1/10000$,
$\Delta:=(a_0-2\lambda_0)/1024$, and
$s_\ell:=2\lambda_0+\ell\Delta$. Its exact bin weights and kernel are
\begin{equation*}
 \beta_\ell:=\frac{12\Delta}{5}
   \frac{(s_\ell-t_0)_+}{2/5-t_0}
   \frac{\log((s_\ell-\lambda_0)/\lambda_0)}{s_\ell},
\end{equation*}
\begin{equation*}
 K_{38}(r):=\sum_{\ell=1}^{1024}
 \frac{\beta_\ell}
 {\min\{\lambda_0-\eta_0,\,
              (1-s_\ell)/2-\rho_*(r+37)h-\eta_0\}} .
\end{equation*}

For $q:=\rho_*(r+37)h\le\rho_*S$ all denominators in the present statement are at least $86101533/5000000000$. The largest kernel value on a radial block $R\le r<T$ occurs at $r=T-1$.
\end{lemma}
\begin{proof}
The logarithms here are not rounded point values. Directed rational
bounds for them give directed bin-weight bounds. Every bin weight
is nonnegative. Since $s_\ell\le a_0$ and $q\le\rho_*S$, the
denominators are at least
\begin{equation*}
 \min\{\lambda_0-\eta_0,(1-a_0)/2-\rho_*S-\eta_0\}
 =\frac{86101533}{5000000000}>0.
\end{equation*}
They are nonincreasing in the argument $q=\rho_*(r+37)h$.
Hence a radial block
$R\le r<T$ has a certified upper step value at $r=T-1$ when the
bin weights are also bounded upward.
\end{proof}

Convexity gives upper and lower quadrature bounds for the radial integral in the kernel.

\begin{lemma}[Convex kernel quadrature]
\label{lem:convex-kernel-quadrature}
Use the canonical parameters above, and define
\begin{equation*}
 f(s):=120(s-t_0)_+\frac{\log((s-\lambda_0)/\lambda_0)}s,
 \qquad d(s,q):=\min\{\lambda_0-\eta_0,(1-s)/2-q-\eta_0\}.
\end{equation*}
Under the same auxiliary-sieve hypotheses as
Lemma~\ref{scs:conditional-transfer}, for
$0\le q\le\rho_*S$ a valid limiting exceptional-square kernel is
\begin{equation*}
 \widetilde K(q):=\frac\Delta2\sum_{j=1}^{1024}
 (\frac{f(s_{j-1})}{d(s_{j-1},q)}
             +\frac{f(s_j)}{d(s_j,q)}).
\end{equation*}
For the canonical right-endpoint kernel
$K(q):=\Delta\sum_{j=1}^{1024}f(s_j)/d(s_j,q)$, it also satisfies
\begin{equation}
 \widetilde K(q)=K(q)-\frac{\Delta f(a_0)}{2d(a_0,q)}.\label{eq:kernel-quadrature-endpoint-correction}
\end{equation}
It is nonnegative and nondecreasing, and
\begin{equation*}
 \widetilde K(q)\le\widetilde K_*
       :=2.187439558730<2.194.
\end{equation*}
On the frozen retained cells define
$\widetilde K_{38}(r):=\widetilde K(\rho_*(r+37)h)$.
On the support of the original tail multiplier $1_{H_C^c}$,
\begin{equation*}
 \widetilde K_{38}(r)\le r_T K_{38}(r),\qquad
 r_T:=0.997508051832530206<1.
\end{equation*}
Consequently the old upper certificate $T_{\rm old}/I\le\tau_+$
implies $\widetilde T/I\le r_T\tau_+$ for the same profile,
tail mask and measure. This changes neither the exceptional mean
nor any prime/minorant distribution hypothesis.
\end{lemma}
\begin{proof}
Define $\lambda:=\lambda_0$, $a:=a_0$, $t:=t_0$ and
$L(s):=\log((s-\lambda)/\lambda)$.
For $t<s\le a$, direct differentiation gives
\begin{equation*}
 \frac{f'(s)}{120}=\frac{tL(s)}{s^2}
                  +\frac{1-t/s}{s-\lambda}\ge0,
\end{equation*}
\begin{equation}
 \frac{s^3(s-\lambda)^2}{120}f''(s)
 =-s^3+3ts^2-2ts\lambda-2t(s-\lambda)^2L(s).\label{eq:scaled_kernel_second_derivative}
\end{equation}
Since $0\le L(s)\le(a-2\lambda)/\lambda$, the right-hand side of Eq.~\eqref{eq:scaled_kernel_second_derivative} is at least
\begin{equation*}
 -a^3+3t^3-2ta\lambda
       -2t(a-\lambda)^2\frac{a-2\lambda}{\lambda}
 =\frac{191659028493575041}{8639000000000000000}>0.
\end{equation*}
Below $t$, $f=0$, and its derivative jumps upward at $t$.
Thus $f$ is nonnegative, nondecreasing and convex on $[2\lambda,a]$.
The same properties hold for $1/d(s,q)$ as a function of $s$:
it is the maximum of a positive constant and the reciprocal of a
positive decreasing affine function. Their product is convex.
Indeed its second derivative on each smooth piece is nonnegative,
and all derivative jumps are nonnegative. Hence the trapezoidal rule
is an upper bound on each bin for the integral of $f(s)/d(s,q)$.

To justify the use of this full integrand, first apply
Lemma~\ref{scs:conditional-transfer} on any fixed refinement
of the pair partition. Take the arithmetic limit with that partition
fixed, and only then let its mesh tend to zero. The denominators are
uniformly at least $d_*:=86101533/5000000000$.
Replacing a right-endpoint denominator by the running denominator
changes the sum by at most
\begin{equation*}
 \frac{\operatorname{mesh}}{2d_*^2}
       \int_{2\lambda}^{a}f(s)\,\d s,
\end{equation*}
uniformly in $q$. This tends to zero, so the limiting bound is
$\int f(s)/d(s,q)\,\d s\le\widetilde K(q)$.
The finite-endpoint padding is treated in the same fixed-parameter
order as Lemma~\ref{lem:hinge-majorant-for-pre-addback-error}.
Thus this argument applies to the original and capped-addback
exceptional functions, using their respective actual means.

The canonical subtraction shell includes every retained configuration
with $r\le352699$ up to the full fragment cap $246256$.
All erased fibers have this cap or a smaller one. Thus a nonzero
tail cell has $r\ge352700$, and its upper argument satisfies
\begin{equation*}
 q\ge q_{\min}:=\rho_*(352700+37)h
 =\frac{162185352876393}{655360000000000}.
\end{equation*}
On this range every $d(s,q)$ is its affine branch. Write
$\beta_j:=\Delta f(s_j)$ and $d_j(q):=d(s_j,q)$.
The interior nodes have their full right-rectangle weight in the
trapezoid sum. The last node has half that weight and $f(s_0)=0$,
which proves Eq.~\eqref{eq:kernel-quadrature-endpoint-correction}.
For $j<1024$, the ratio
\begin{equation*}
 \frac{d_{1024}(q)}{d_j(q)}
 =1-\frac{a_0-s_j}{2d_j(q)}
\end{equation*}
is nonincreasing in $q$. Consequently
\begin{equation*}
 \frac{\beta_{1024}/d_{1024}(q)}{K(q)}
 =\frac{\beta_{1024}}
 {\beta_{1024}+\sum_{j<1024}\beta_jd_{1024}(q)/d_j(q)}
\end{equation*}
is nondecreasing, and $\widetilde K(q)/K(q)$ is nonincreasing.
The maximum over the original tail is attained at $q_{\min}$.
An exact upper enclosure $U$ for $K(q_{\min})$ and a lower
enclosure $L$ for $\beta_{1024}/(2d_{1024}(q_{\min}))$ give
\begin{equation*}
 \frac{\widetilde K(q_{\min})}{K(q_{\min})}
 \le1-L/U<0.997508051832530206.
\end{equation*}
The alternating series gives $96$-term even lower and
$95$-term odd upper sums for $\log(1+v)$, rounded outward to
$160$ binary places. An independent $40$-term expansion of
$\log((1+y)/(1-y))$ uses $192$ binary places. These are bounds
for the canonical exact-log kernel; no upper approximation is
substituted for the comparison kernel itself.

For $0\le y<1$, use
\begin{equation*}
 2\sum_{m=0}^{23}\frac{y^{2m+1}}{2m+1}
 \le\log\frac{1+y}{1-y}
 \le2\sum_{m=0}^{23}\frac{y^{2m+1}}{2m+1}
       +\frac{2y^{49}}{49(1-y^2)}.
\end{equation*}
The identity follows by integrating the geometric series; bounding
each omitted denominator below by $49$ gives the displayed remainder.
For the global ceiling, new trapezoid terms are rounded upward
to $80$ binary places. Summing upper terms at
$q_{\max}:=\rho_*S=1379373467/5000000000$ gives an upper numerator
$2644452161395008589478101$ over $2^{80}$, less than
$\widetilde K_*$. Monotonicity proves the uniform ceiling.

For enclosures $K(q)\in[K_-,K_+]$ and
$\Delta f(a_0)/(2d(a_0,q))\in[c_-,c_+]$, the actual new kernel lies in
$[K_--c_+,K_+-c_-]$. Intersecting its lower endpoint with zero is
permitted. This evaluates the unchanged kernel by one directed
endpoint subtraction rather than a new $1024$-bin sum at every cell.

The actual retained total is at most its whole-cell upper argument.
Positivity therefore transfers the kernel comparison to the same
physical tail form, even though its computational expansion has
signed cross terms. No lower bound for a new tail is inferred by
scaling the old lower endpoint.
\end{proof}

\subsection{Continuous kernels and discretization error}
We compare the cell value of the kernel with its value at the actual retained total.

\begin{lemma}[From the canonical cell kernel to the continuous kernel]
\label{lem:cell-to-continuous-kernel-comparison}
Define
\begin{equation*}
 K(q):=\sum_\ell\frac{\beta_\ell}{d_\ell(q)},\qquad
 \beta_\ell\ge0,\qquad
 d_\ell(q):=\min\{b,a_\ell-q\}>0.
\end{equation*}
Suppose $q_-\le q\le q_+$, $q_+-q_-\le\Delta$, and
$d_\ell(q_+)\ge d_*>0$ for every $\ell$. Then
\begin{equation*}
 \frac{d_*}{d_*+\Delta}K(q_+)\le K(q)\le K(q_+).
\end{equation*}
For the frozen 38-coordinate trial the canonical kernel evaluates
$q_+:=\rho_*(r+37)h$, whereas the actual retained total has
$q\in[\rho_*rh,\rho_*(r+37)h]$. One may therefore take
\begin{equation*}
 d_*:=\frac{86101533}{5000000000},\qquad
 \Delta:=37\rho_*h=\frac{51036818279}{1966080000000000}.
\end{equation*}
\begin{equation*}
 \alpha:=\frac{d_*}{d_*+\Delta}
 =\frac{33856500400128}{33907537218407}.
\end{equation*}
Let $T_{\rm step}$ and $T_{\rm cont}$ be the summed physical erased
forms with the same frozen profile, tail mask, and measure, using
respectively the canonical whole-cell kernel and the continuous
retained-total kernel. Then
\begin{equation*}
 \alpha T_{\rm step}\le T_{\rm cont}\le T_{\rm step}.
\end{equation*}
In particular, a physical certificate
$L\le T_{\rm step}\le U$ with $L\ge0$ gives
$\alpha L\le T_{\rm cont}\le U$ without another moment contraction.
\end{lemma}
\begin{proof}
Each $d_\ell$ is decreasing and 1-Lipschitz, whence
\begin{equation*}
 d_\ell(q_+)\le d_\ell(q)
 \le d_\ell(q_+)+\Delta
 \le d_\ell(q_+)(1+\frac\Delta{d_*}).
\end{equation*}
Take reciprocals, multiply by $\beta_\ell\ge0$, and sum.
For the stated trial the positive denominator floor is the one
already proved for $0\le q\le\rho_*S$; the upper total of each
retained cell lies in this range. The exact values of $\Delta$ and
$\alpha$ follow by rational substitution. Multiplying the pointwise
kernel inequalities by the nonnegative quantity
$1_{H_C^c}|E_iF_{38}^{\rm cell}|^2$, integrating against the same
physical fragment measure, and summing over $i$ proves the form
comparison. Common positive normalizations preserve it.
\end{proof}

For a fixed hybrid parameter, the error in the tail form propagates directly into the cap score.

\begin{lemma}[Discretization error for a fixed parameter]
\label{lem:trial_discretization}
For $0<\ell<1$, define the normalized fixed-parameter cap score
\begin{equation*}
 q_\ell(T):=\frac{\rho_*}{I_{38}}
 (J_0+(1-\ell)J_+-\overline\kappa(\ell^{-1}-1)T).
\end{equation*}
For the two tail forms of Lemma~\ref{lem:cell-to-continuous-kernel-comparison}, the score has the explicit discretization error
\begin{equation*}
 0\le q_\ell(T_{\rm cont})-q_\ell(T_{\rm step})
 \le \frac{\rho_*\overline\kappa(\ell^{-1}-1)(1-\alpha)
                 T_{\rm step}}{I_{38}}.
\end{equation*}
\end{lemma}
\begin{proof}
Subtract the two affine expressions and apply $0\le T_{\rm step}-T_{\rm cont}\le(1-\alpha)T_{\rm step}$. The coefficient
of $T$ is nonpositive. It compares the two kernels for this fixed profile
and these retained domains, without asserting a restored sieve inequality.
\end{proof}

Subtracting two enclosed prefixes requires opposite endpoints to obtain a directed bound.

\begin{lemma}[Directed enclosure of a prefix difference]
\label{lem:trial_prefix_diff}
Let $U^-_{c,p}(a)\le U_{c,p}(a)\le U^+_{c,p}(a)$ enclose each prefix of Lemma~\ref{def:trial_prefix_moments}. For $a\le b$, the range sum $U_{c,p}(b)-U_{c,p}(a)$ lies in
\begin{equation*}
 [\max\{0,U^-_{c,p}(b)-U^+_{c,p}(a)\},
             U^+_{c,p}(b)-U^-_{c,p}(a)].
\end{equation*}
\end{lemma}
\begin{proof}
The lower endpoint follows both from nonnegativity of the summands and from subtracting an upper endpoint at $a$ from a lower endpoint at $b$. Reversing the endpoint choices gives the upper bound.
Multiply these intervals by the exact signed rational coefficients
in Eq.~\eqref{eq:erasure-prefix-coefficients}, reversing endpoint
order when the coefficient is negative. Interval multiplication of
two resulting signed marginal coefficients uses the minimum and
maximum of all four endpoint products. The subsequent nonnegative
moment intervals can then be contracted with directed signs. These
operations give containment without assuming independence between
prefix sums or between repeated marginal coefficients.
\end{proof}

\subsection{Uniform operator constants for the 38-coordinate trial}
\label{subsec:frozen-profile-operator-constants}
Uniform operator bounds control how errors in the frozen profile affect its erased forms.

\begin{lemma}[Uniform bounds for the frozen erasure and hybrid operators]
\label{lem:trial_op_constants}
For every profile supported on total at most $S$,
\begin{equation*}
 \sum_{i=1}^{38}\|E_i f\|^2\le R_{38}\|f\|^2,
 \qquad R_{38}:=\frac{3926265}{10^6}.
\end{equation*}
With $\overline\kappa:=46653544162031/500000000000000000$, define
\begin{equation*}
 \varepsilon_{38}:=\overline\kappa(1/\ell_{38}-1)K_\ast,
 \quad\gamma_{38}:=1-\rho_\ast R_{38}\varepsilon_{38},
 \quad\Gamma_{38}:=\rho_\ast R_{38}(1+\varepsilon_{38}).
\end{equation*}
For hybrid operators whose domain inclusions and multipliers have the same
stated pointwise properties as in Lemma~\ref{lem:unified-support-restoration}, with $K_*:=1097/500$, these constants give
$0\le D\le\Gamma_{38}\operatorname{Id}$ and
$T+\operatorname{Id}\ge\gamma_{38}\operatorname{Id}$.
\end{lemma}
\begin{proof}
By Lemma~\ref{lem:summed-coordinate-erasure-bound} it suffices to bound $S\,38\log(38)/37$.
Indeed, with $q:=363758616/10^8$, exact rational arithmetic verifies
\begin{equation*}
 \sum_{j=0}^{64}\frac{q^j}{j!}>38,
 \qquad S\frac{38}{37}q<R_{38},
\end{equation*}
which proves $S\,38\log38/37<R_{38}$ for every profile supported on total at
most $S$.

The present trial has the same $S$, $\rho_*$ and exceptional pair-bin
parameters as Subsection~\ref{subsec:selfcontained_kernel}.
Lemma~\ref{lem:exceptional-kernel-ceiling} therefore gives, for the entire required
continuous interval $0\le q\le\rho_*S$,
\begin{equation*}
 0\le\mathcal K(q)\le\frac{2193687666692684}{10^{15}}<\frac{1097}{500}.
\end{equation*}
Thus $K_\ast=1097/500$ is a uniform ceiling for this 38-coordinate trial.
The resulting approximate values are
\begin{equation*}
 \varepsilon_{38}\simeq0.01849570008244,\qquad
 \gamma_{38}\simeq0.98093758716133,\qquad
 \Gamma_{38}\simeq1.04970265644717.
\end{equation*}
The multiplier inequalities in Eq.~\eqref{eq:restoration-operator-bounds} applied with these values give the asserted quadratic-form bounds.
\end{proof}

\subsection{Energy bounds for the frozen profile}
\label{subsec:frozen-profile-energy-bounds}

Using the continuous retained total gives bounds for the optimized score with the physical tail kernel.

\begin{lemma}[Bounds using the continuous retained total]
\label{lem:trial_cont_score}
For the frozen profile, write $q_*^{\rm cont}$ for the optimized score with $T_{\rm cont}$. Then
\begin{align*}
 q_*^{\rm cont}&\in[0.994294504405,\ 0.994294620035],\\
 1-q_*^{\rm cont}&\in[0.005705379965,\ 0.005705495595].
\end{align*}
For the frozen parameter, replacing the step kernel by the continuous
kernel increases the cap score by at most $0.000000115201$.
\end{lemma}
\begin{proof}
Keep all retained configurations and erasure domains fixed. Lemma~\ref{lem:cell-to-continuous-kernel-comparison} bounds the normalized penalty between $\alpha T_{\rm step}/I_{38}$ and $T_{\rm step}/I_{38}$. Substitute these endpoints in the optimized formula of Lemma~\ref{thm:extension_face_gain}, using the smaller penalty and larger energy endpoints of Theorem~\ref{thm:frozen-profile-erased-forms} for the upper score, and reversing the choices for the lower score. Subtracting the endpoints from one gives the deficit interval. For the frozen parameter, insert the same upper tail endpoint in Lemma~\ref{lem:trial_discretization} to obtain the upper gain.
\end{proof}

Dropping the penalty gives a ceiling on the cap score and a necessary size for an added face.

\begin{lemma}[Penalty-free ceiling and required added-face energy]
\label{lem:trial_free_ceiling}
For the frozen cap profile define
\begin{equation*}
 a:=\rho_*J_0/I_{38},\qquad b:=\rho_*J_+/I_{38},\qquad
 e:=\rho_*\overline\kappa T_{\rm step}/I_{38}.
\end{equation*}
Let $q_{\rm free}$ be the penalty-free ceiling and let $\Delta_{\rm crit}$ be the infimum of the added energies $\Delta$ for which the optimized cap score at fixed $a,e$ exceeds one. Then
\begin{align*}
 q_{\rm free}&\in[0.994448424095,\ 0.994448424480],\\
 \Delta_{\rm crit}&\in[0.005759217945,\ 0.005759218333].
\end{align*}
\end{lemma}
\begin{proof}
Substitute the physical endpoints of Theorem~\ref{thm:frozen-profile-erased-forms} into $a+b$ to obtain
\begin{equation*}
 q_{\rm free}:=\frac{\rho_*(J_0+J_+)}{I_{38}}
 \in[0.994448424095,\ 0.994448424480]<1.
\end{equation*}
Lemma~\ref{thm:extension_face_gain} implies that tuning $\ell$ or
reducing the tail to any nonnegative value cannot make this fixed
cap certificate supercritical. In the present positive-gap branch,
the exact improvement ceiling is
\begin{equation*}
 q_{\rm free}-q_*^{\rm step}
 =\frac{\rho_*}{I_{38}}
   (2\sqrt{J_+\overline\kappa T_{\rm step}}
                                  -\overline\kappa T_{\rm step})
 \le 0.000153919690.
\end{equation*}
Parameter tuning alone changes the score by at most $0.000000000001$;
this follows from the exact identity
\begin{equation*}
 q_*^{\rm step}-q_{\ell_{38}}(T_{\rm step})
 =\frac{\rho_*}{I_{38}}
 (\sqrt{\ell_{38}J_+}
       -\sqrt{\overline\kappa T_{\rm step}/\ell_{38}})^2.
\end{equation*}

For a quantitative added-face target, keep $a$ and $e$ above fixed
and replace $b$ by $b+\Delta$ with $\Delta\ge0$. The zero-cost optimized threshold from
Lemma~\ref{thm:extension_face_gain} is
\begin{equation*}
 \Delta_{\rm crit}=(\sqrt{1-a}+\sqrt e)^2-b
 \in[0.005759217945,\ 0.005759218333].
\end{equation*}
Thus this augmented cap expression exceeds one exactly when
$\Delta>\Delta_{\rm crit}$. To use this threshold, one must establish analytic admissibility of the face, bound its normalized energy from below for these same coefficients, and include restoration losses and arithmetic errors as in Lemma~\ref{lem:fixed-profile-gain-and-error-budget}.
The latter conclusions concern the fixed cap expression; the outer projection is treated in Section~\ref{subsec:frozen-profile-outer-mass-obstruction}.
\end{proof}

\subsection{Consequences of a subcritical cap score}
\label{subsec:subcritical-cap-score}

The range of feasible removed mass limits what can be certified from the restoration bound alone.

\begin{lemma}[A necessary loss bound from the feasible removed mass]
\label{lem:necessary-loss-from-removed-mass}\label{lem:necessary-removed-mass-test}
Use the unspectral restoration certificate $\mu-\mathcal R_{\mathcal K}$
of Lemma~\ref{lem:unified-support-restoration}, and define
\begin{equation*}
 v_{\min}:=\min_{\mathbf v\in\mathcal K}\sum_jv_j.
\end{equation*}

\textup{(a)}\enspace Then
\begin{equation}
 \mathcal R_{\mathcal K}\ge H_\Gamma(v_{\min},b)-\gamma v_{\min},
 \qquad
 \mu-\mathcal R_{\mathcal K}
 \le\mu+\gamma v_{\min}-H_\Gamma(v_{\min},b).\label{eq:constrained_profile_floor}
\end{equation}

\textup{(b)}\enspace For the upper-only box $v_{\min}=0$, so
$\mathcal R\ge\min(b,\Gamma)\ge0$. Consequently, if
$q_-\le\langle F,CF\rangle/I\le q_+\le1$, this certificate cannot
have positive lower surplus $q_- -1-\mathcal R$.

\textup{(c)}\enspace For the two-sided mass box,
$v_{\min}=\max\{u_-,\sum_j a_j\}$. If $\mu=q_- -1<0$, positivity
of the same certificate requires the stronger scalar inequality
\begin{equation*}
 \gamma v_{\min}-H_\Gamma(v_{\min},b)>1-q_-.
\end{equation*}
In particular, when $\gamma>0$ it requires
$v_{\min}>(1-q_-)/\gamma$; when $\gamma\le0$ it is impossible.
These statements concern the unspectral sufficient certificate, not the
stronger spectral bound or necessary conditions for the actual restored score.
\end{lemma}
\begin{proof}
Compactness of the nonempty feasible set supplies a point with total
mass $v_{\min}$. Evaluating the restoration objective there and dropping
its nonnegative term $2W(\mathbf v)$ proves the first bound in Eq.~\eqref{eq:constrained_profile_floor}, and hence the second. For the upper-only box the zero vector is feasible and
$H_\Gamma(0,b)=\min(b,\Gamma)$.
For the two-sided box the attainable component sums fill
$[\sum_j a_j,\sum_j A_j]$; nonemptiness after imposing the total-mass
interval therefore gives the displayed formula for $v_{\min}$.
Finally $H_\Gamma(v,b)\ge0$: it is the maximum over
$0\le s\le\min(b,\Gamma)$ of the expression in the restoration proof,
and $s=0$ gives zero. Solving the second bound in Eq.~\eqref{eq:constrained_profile_floor} for a positive certificate
proves all the necessary inequalities and the $\gamma\le0$ case of part~\textup{(c)}.
\end{proof}

A restriction changes both numerator and denominator, so the restored quotient can exceed the original cap quotient.

\begin{lemma}[Restriction can improve a subcritical cap score]
\label{lem:restriction_positive_surplus}
In the setting of Lemma~\ref{lem:unified-support-restoration} a profile with
cap quotient $3/4$ can have normalized restored surplus $1/4$.
The exact removed mass can give restoration loss $-1/2$.
\end{lemma}
\begin{proof}
Take $F:=(1,1)$ in $\mathbb R^2$, $P:=\operatorname{diag}(1,0)$,
$C:=\operatorname{diag}(3/2,0)$, $T:=C$ and $D:=0$. Then $I=2$ and
$\langle F,CF\rangle/I=3/4$, while $PF=(1,0)$ gives
$\langle PF,(T-\operatorname{Id})PF\rangle/I=1/4$.
A certified lower mass bound restricts the feasible set in
Lemma~\ref{lem:unified-support-restoration} because the set still contains the
actual mass vector. For the single removed component take the exact mass $v:=1/2$ and
its exact $C$-energy $M_1=0$. With $b:=0$, $\Gamma:=1$ and $\gamma:=1$,
both $H_\Gamma(v,b)$ and $W$ vanish. On this singleton feasible set,
Eq.~\eqref{eq:restored-surplus-loss-bound} gives loss $-\gamma v=-1/2$
and lower surplus $(3/4-1)+1/2=1/4$.
\end{proof}

Signed mixed moments retain information about the interaction of the retained and removed parts of the profile.

\begin{lemma}[Signed mixed-moment criterion]
\label{lem:trial_signed_identity}
Define $f:=F/\sqrt I$ and $e:=(1-P)f$, with $T:=C-D$ as in Lemma~\ref{lem:unified-support-restoration}.  Define
\begin{equation*}
 q:=\langle f,Cf\rangle,\quad b_0:=\langle f,Df\rangle,\quad
 a:=\langle e,Cf\rangle,\quad d:=\langle e,Df\rangle,\quad
 h:=\langle e,(T+\operatorname{Id})e\rangle.
\end{equation*}
In this notation Eq.~\eqref{eq:projected_test_identity} reads
\begin{equation}
 \frac{\langle PF,(T-\operatorname{Id})PF\rangle}{I}
 =q-1-b_0-2a+2d+h.\label{eq:signed-projected-surplus}
\end{equation}
Thus certified bounds $q\geq q_-$, $b_0\leq b_+$,
$a\leq a_+$, $d\geq d_-$ and $h\geq h_-$ prove positivity whenever
\begin{equation*}
 q_- -1-b_+-2a_++2d_-+h_->0.
\end{equation*}
\end{lemma}
\begin{proof}
Expand $(P f)=(f-e)$ in $\langle Pf,(T-\operatorname{Id})Pf\rangle$, using $\langle e,f\rangle=\|e\|^2$ and $T=C-D$. This gives Eq.~\eqref{eq:signed-projected-surplus}. Inserting the five one-sided bounds in this identity proves the strict positivity criterion; positive surplus also forces $PF\ne0$.
\end{proof}

We compare the additional gain and all associated errors with a common denominator.

\begin{lemma}[A same-profile gain and error budget]
\label{lem:fixed-profile-gain-and-error-budget}
Fix one profile, its denominator $I$, and $0<\ell<1$.
Suppose its cap quotient has a certified lower bound $q_-$.
Let $g_-\geq0$ be a certified normalized energy lower bound for an
analytically allowed added face.  Suppose the augmented cap quotient
is at least $q_-+(1-\ell)g_- -\chi$, where $\chi\geq0$ bounds all
other adverse changes.  Let $\mathcal R'_+$ be a certified restoration
loss upper bound for the augmented operators and domains, and let
$\eta'\geq0$ bound the remaining arithmetic error in the same
normalization.  Then the restored arithmetic surplus is bounded below by
\begin{equation}
 q_- -1+(1-\ell)g_- -\chi-\mathcal R'_+-\eta'.\label{eq:restored-arithmetic-surplus-bound}
\end{equation}
In particular, a sufficient target is
\begin{equation*}
 g_->\frac{1+\chi+\mathcal R'_++\eta'-q_-}{1-\ell}.
\end{equation*}
\end{lemma}
\begin{proof}
Apply Lemma~\ref{lem:unified-support-restoration} to the augmented cap expression
and subtract the normalized arithmetic error. Here $q_-$,
$\mathcal R'_+$ and the arithmetic coverage must all refer to the stated
profile and support. Even when the removed sets are unchanged, their
energy bounds must apply to $C'F$, as in Lemma~\ref{lem:augmented_cap_energy}.
Since $1-\ell>0$, solving for strict positivity gives the displayed target.
If the right side of Eq.~\eqref{eq:restored-arithmetic-surplus-bound} is negative, its magnitude gives the shortfall in the lower bound and leaves the sign of the actual surplus undetermined.
\end{proof}

Upper bounds for the augmented operator limit the face energy that can be removed from each component.

\begin{lemma}[Energy ceilings for an augmented cap operator]
\label{lem:augmented_cap_energy}
For the profile of Lemma~\ref{lem:fixed-profile-gain-and-error-budget}, suppose
$C':=C+(1-\ell)B$. Let $p_j\ge0$ be a removed component and assume
$I^{-1}\int p_j|CF|^2\le M_j$ and $I^{-1}\int p_j|BF|^2\le N_j$.
A valid ceiling for $I^{-1}\int p_j|C'F|^2$ is
\begin{equation*}
 M'_j:=(\sqrt{M_j}+(1-\ell)\sqrt{N_j})^2.
\end{equation*}
\end{lemma}
\begin{proof}
Apply the triangle inequality in $L^2(p_j/I)$ to
$C'F=CF+(1-\ell)BF$. Since $1-\ell>0$, substitution of the two
energy bounds and squaring give the stated ceiling.
\end{proof}

Writing the deficit as a single expression keeps shared physical integrals coupled in the enclosure.

\begin{lemma}[A dependency-preserving enclosure for the restored deficit]
\label{lem:restored-deficit-enclosure}
Use the same fixed profile and operators throughout, and define $e:=(1-P)F$.
Write the unnormalized physical integrals as
\begin{equation*}
\begin{gathered}
 I:=\langle F,F\rangle,\quad Q:=\langle F,CF\rangle,\quad
 B:=\langle F,DF\rangle,\quad U:=\langle e,e\rangle,\\
 X:=\langle e,CF\rangle,\quad Y:=\langle e,DF\rangle,
 \quad Z:=\langle e,(T+\operatorname{Id})e\rangle.
\end{gathered}
\end{equation*}
Suppose rational physical enclosures $V^-\le V\le V^+$ are proved for
all seven quantities, with $I^->0$, $U^-\ge0$ and $I^- -U^+>0$. Define
\begin{equation*}
 A^-:=-Q^++B^-+2X^- -2Y^+-Z^+,\qquad
 A^+:=-Q^-+B^++2X^+ -2Y^- -Z^-.
\end{equation*}
Then the actual restored deficit
\begin{equation*}
 \delta_{38}:=1-\frac{\langle PF,TPF\rangle}{\|PF\|^2}
\end{equation*}
lies between the minimum and maximum of the eight rational values
\begin{equation*}
 \frac{i+a}{i-u},\qquad
 i\in\{I^-,I^+\},\quad a\in\{A^-,A^+\},\quad
 u\in\{U^-,U^+\}.
\end{equation*}
These endpoints give the exact range over the supplied interval box,
before imposing any additional relations between the physical integrals.
They are at least as sharp as treating the numerator interval
$[I^-+A^-,I^++A^+]$ and denominator interval
$[I^- -U^+,I^+-U^-]$ independently.
A strictly negative upper endpoint gives $\langle PF,TPF\rangle>\|PF\|^2$. Transferring this inequality to the sieve sum requires the analytic pairing hypotheses.
\end{lemma}
\begin{proof}
The identity in Eq.~\eqref{eq:signed-projected-surplus} gives
\begin{equation*}
 \delta_{38}=\frac{I+A}{I-U},\qquad A:=-Q+B+2X-2Y-Z.
\end{equation*}
The five intervals entering $A$ have exactly the interval
$[A^-,A^+]$ as their affine image. With $i-u>0$, the quotient increases
with $a$. For fixed values of the other variables its derivatives in
$i$ and $u$ have signs determined respectively by $-(a+u)$ and $i+a$,
independent of the variable being changed. Thus each coordinate can
be moved to an endpoint without decreasing a maximum or increasing a
minimum. This proves the eight-corner formula, also when a derivative
vanishes. Every such corner is attained in the original interval box.
The corresponding numerator-denominator pairs form a subset of the
independent rectangle, proving the comparison.
For $I\in[1,2]$, $Q=3/4$ and $B=X=Y=Z=U=0$, the deficit is $1-3/(4I)$. Its extrema are $1/4$ and $5/8$. Bounding the numerator $I-3/4$ and denominator $I$ separately gives $[1/8,5/4]$. Retaining the common $I$ therefore sharpens the interval, while each strict negative upper-bound test still requires $I^++A^+<0$.
\end{proof}

\subsection{A sharp five-input certificate using the common operator bounds}
For positive forms, one can bound the retained numerator using both its coupling to the removed part and the remaining norm.

\begin{lemma}[Coupled positive-form restoration]
\label{lem:coupled-positive-form-restoration}
Let $P$ be an orthogonal projection on a real Hilbert space, define
$G:=PF$, and write $I:=\|F\|^2$, $s:=\|G\|^2$, where $0<s<I$.
Suppose the bounded self-adjoint operators satisfy
\begin{equation*}
 L\operatorname{Id}\le T\le C\le U\operatorname{Id},\qquad L<U.
\end{equation*}
Define $D:=C-T$, $\Gamma:=U-L$, and define the five inputs
\begin{equation*}
 Q:=\langle F,CF\rangle,\quad B:=\langle F,DF\rangle,\quad
 X:=\langle F-G,CF\rangle,\quad I,\quad u:=I-s.
\end{equation*}
Define
\begin{equation*}
 a:=Q-LI,\quad b:=B,\quad h:=a-b,\quad
 k:=Q-X-Ls,\quad e_0:=\Gamma I-a.
\end{equation*}
These data have $a,b,h,e_0\ge0$. If $e_0>0$, define
\begin{equation*}
 W:=\Gamma s-\frac{(\Gamma s-k)^2}{e_0}.
\end{equation*}
If $e_0=0$, compatibility requires $k=\Gamma s$, and define
$W:=\Gamma s$. Necessarily $W\ge0$ and $k^2\le aW$.
For $a>0$ define
\begin{equation*}
 x_-:=
 (\frac{[\sqrt h\,|k|-\sqrt{b(aW-k^2)}]_+}{a})^2,
\end{equation*}
\begin{equation*}
 x_+:=\begin{cases}
 W,&k^2\le hW,\\
 \displaystyle(\frac{\sqrt h\,|k|+\sqrt{b(aW-k^2)}}{a})^2,
 &k^2>hW.
 \end{cases}
\end{equation*}
For $a=0$ one necessarily has $b=h=k=0$; define $x_-:=0$,
$x_+:=W$. Then
\begin{equation*}
 Ls+x_-\le\langle G,TG\rangle\le Ls+x_+.
\end{equation*}
Both endpoints are sharp using only the stated inputs and common
operator bounds. In particular $(L-1)s+x_->0$ is a sufficient
restoration certificate using neither $Y$ nor $Z$.
\end{lemma}
\begin{proof}
The three positive operators
\begin{equation*}
 H:=T-L\operatorname{Id},\quad D:=C-T,\quad
 E:=U\operatorname{Id}-C
\end{equation*}
add to $\Gamma\operatorname{Id}$. Define
$w:=\langle G,(C-L\operatorname{Id})G\rangle$ and
$x:=\langle G,HG\rangle$. On the pair of vectors $F,G$, their
matrices have respectively the form
\begin{equation*}
 \begin{pmatrix}h&r\\r&x\end{pmatrix},\qquad
 \begin{pmatrix}b&k-r\\k-r&w-x\end{pmatrix},\qquad
 \begin{pmatrix}e_0&\Gamma s-k\\\Gamma s-k&\Gamma s-w\end{pmatrix}.
\end{equation*}
The last matrix gives $w\le W$, with the stated compatibility
when $e_0=0$. The sum of the first two matrices is positive, so
$k^2\le aw\le aW$. Their individual positivity gives
\begin{equation}
 0\le x\le w\le W,\qquad
 |k|\le\sqrt{hx}+\sqrt{b(w-x)}
       \le\sqrt{hx}+\sqrt{b(W-x)}.\label{eq:feasible_interval_overlap}
\end{equation}
When $a>0$ and $W>0$, write $h/a=\cos^2\alpha$ and
$x/W=\cos^2\eta$, with $\alpha,\eta\in[0,\pi/2]$.
The inequality in Eq.~\eqref{eq:feasible_interval_overlap} is
\begin{equation*}
 \cos(\alpha-\eta)\ge |k|/\sqrt{aW}.
\end{equation*}
The smallest and largest permitted $\cos^2\eta$ give exactly
$x_-/W$ and $x_+/W$. If $W=0$, then $x=k=0$ and the same
formulas hold. If $a=0$, positivity forces $b=h=k=0$, leaving
$0\le x\le W$. Finally $\langle G,TG\rangle=Ls+x$.

For sharpness fix $w=W$ and any $x\in[x_-,x_+]$.
The inequality in Eq.~\eqref{eq:feasible_interval_overlap} is precisely the condition that the two intervals
\begin{equation*}
 [-\sqrt{hx},\sqrt{hx}],\qquad
 [k-\sqrt{b(W-x)},k+\sqrt{b(W-x)}]
\end{equation*}
intersect. Choose $r$ in their intersection. All three displayed
matrices are then positive semidefinite and their sum is
$\Gamma(\begin{smallmatrix}I&s\\s&s\end{smallmatrix})$.
Write $H_0:=(\begin{smallmatrix}I&s\\s&s\end{smallmatrix})$,
which is positive definite because $0<s<I$. Conjugating each of
the three form matrices by $H_0^{-1/2}$ realizes positive operators
$H,D,E$ on the two-dimensional span of $F,G$ whose sum is
$\Gamma\operatorname{Id}$. Define $T:=L\operatorname{Id}+H$ and
$C:=L\operatorname{Id}+H+D$. These realize the prescribed data
and the selected value $Ls+x$. Extension on an orthogonal
complement is immediate.
\end{proof}

\subsection{A sharp spectral test for support restoration}
Spectral endpoints constrain the Rayleigh quotient after an orthogonal restriction of known mass.

\begin{lemma}[Sharp spectral envelope after support projection]
\label{lem:projected-rayleigh-envelope}
Suppose $L\operatorname{Id}\le C\le U\operatorname{Id}$ with $L<U$.
For a unit vector $f$ and an orthogonal projection $P$, define
\begin{equation*}
 v:=\|(1-P)f\|^2<1,\quad t:=1-v,\quad
 q:=\langle f,Cf\rangle,\quad a:=\frac{q-L}{U-L}\in[0,1].
\end{equation*}

\textup{(a)}\enspace Then the exact sharp range, using only $q,v,L,U$, is
\begin{equation*}
 L+(U-L)b_{\min}\le
 \frac{\langle Pf,CPf\rangle}{\|Pf\|^2}
 \le L+(U-L)b_{\max},
\end{equation*}
where
\begin{equation*}
 b_{\min}:=\begin{cases}
 0,&a\le v,\\
 (\sqrt{ta}-\sqrt{v(1-a)})^2,&a>v,
 \end{cases}\qquad
 b_{\max}:=\begin{cases}
 (\sqrt{ta}+\sqrt{v(1-a)})^2,&a<t,\\
 1,&a\ge t.
 \end{cases}
\end{equation*}

\textup{(b)}\enspace An additional lower bound is available from a variance enclosure.
Suppose $q\ge q_->L$, $v\le\bar v<1$, and
$\|Cf\|^2-q^2\le V_+$ with $V_+\ge0$. Then
\begin{equation}
 \frac{\langle Pf,CPf\rangle}{\|Pf\|^2}
 \ge L+(
 \sqrt{(q_--L)(1-\bar v)}
 -\sqrt{\frac{V_+\bar v}{q_--L}}
 )_+^2.\label{eq:variance-bound-for-projected-score}
\end{equation}
Part~\textup{(b)} needs only the lower operator bound $C\ge L\operatorname{Id}$.
If $\|Cf\|^2\le B_+$ and $q_->0$, one may take
$V_+:=B_+-q_-^2$ whenever this quantity is nonnegative.
The original spectral envelope remains available and can be intersected
with this refinement.

\textup{(c)}\enspace Suppose in addition $T\le C$, $L<1<U$, and $q\le1$. Define
$\beta:=(1-L)/(U-L)$. A necessary condition for
$\langle Pf,TPf\rangle/\|Pf\|^2>1$ is
\begin{equation}
 v>
 (\sqrt{\beta(1-a)}-\sqrt{a(1-\beta)})^2.\label{eq:necessary-removed-mass-threshold}
\end{equation}
A certified upper bound $q\le q_+\le1$ may replace $q$ on the right,
provided $q_+\in[L,U]$. If $U\le1$, a restored score exceeding one
is impossible under these hypotheses.
\end{lemma}
\begin{proof}
Define $A:=(C-L\operatorname{Id})/(U-L)$ and $g:=Pf/\sqrt t$.
Then $0\le A\le\operatorname{Id}$ and $\langle f,g\rangle=\sqrt t$.
For $b:=\langle g,Ag\rangle$, Cauchy--Schwarz for $A$ and $\operatorname{Id}-A$ gives
\begin{equation*}
 \sqrt t\le\sqrt{ab}+\sqrt{(1-a)(1-b)}.
\end{equation*}
Define $\alpha:=\arccos\sqrt a$, $\eta:=\arccos\sqrt b$ and
$\theta:=\arccos\sqrt t$, all in $[0,\pi/2]$. The inequality
is $|\alpha-\eta|\le\theta$. Its extreme permitted values of
$\eta$ give exactly $b_{\min},b_{\max}$.

These extremes are attainable. When $0<v<1$ and $a<t$, write
$g=\sqrt t f+\sqrt v h$ with $h\perp f$, $\|h\|=1$;
the rank-one projection onto
$\sqrt a f+\sqrt{1-a}h$ attains $b_{\max}$.
When $a\ge t$, use the orthonormal basis $g,e$ in which
$f=\sqrt t g+\sqrt v e$, and take
$A:=|g\rangle\langle g|+((a-t)/v)|e\rangle\langle e|$.
This attains $b_{\max}=1$. Replacing $A$ by $\operatorname{Id}-A$ gives the lower
extreme. For $v=0$ both extremes equal $a$.

Since $T\le C$, supercriticality requires $b_{\max}>\beta$.
When $a\le\beta$, the angular form above makes this equivalent to
$\theta>\arccos\sqrt a-\arccos\sqrt\beta$.
Taking the squared sine gives~Eq.~\eqref{eq:necessary-removed-mass-threshold}.
At equality in~Eq.~\eqref{eq:necessary-removed-mass-threshold}, the sharp upper envelope equals exactly $1$, so the strict inequality is necessary for strict supercriticality. Conversely, above this threshold the envelope is strictly larger than $1$, and its sharpness permits an operator with a supercritical retained quotient; this is an existence assertion over operators, not a conclusion for a given $T$. The right side decreases with $a\in[0,\beta]$, proving the assertion
for $q_+$. The $U\le1$ case of part~\textup{(c)} is immediate from $T\le C\le U\operatorname{Id}$.

For the variance refinement, the case $v=0$ is immediate. Otherwise
write $g:=Pf/\|Pf\|=\sqrt{1-v}f+\sqrt v h$, with $h\perp f$ and
$\|h\|=1$. Define $a_0:=q-L>0$ and $z:=|\langle h,Cf\rangle|$.
Positivity of the compression of $C-L\operatorname{Id}$ gives
$\langle h,Ch\rangle-L\ge z^2/a_0$, while
$z^2\le\|Cf-qf\|^2$. Hence
\begin{equation*}
 \langle g,Cg\rangle-L
 \ge a_0(1-v)-2z\sqrt{v(1-v)}+vz^2/a_0.
\end{equation*}
Minimizing this square over $0\le z\le\sqrt{V_+}$ gives
$[\sqrt{a_0(1-v)}-\sqrt{V_+v/a_0}]_+^2$.
Its square-root positive part increases with $a_0>0$, decreases
with $V_+\ge0$, and decreases with $v\in[0,1)$.
Thus replacing $q$ by $q_-$ and $v$ by $\bar v$ proves
Eq.~\eqref{eq:variance-bound-for-projected-score}. Finally $q\ge q_->0$ implies
$\|Cf\|^2-q^2\le B_+-q_-^2$.
\end{proof}

We extend the projection estimate to two trial profiles by controlling the change in their directions.

\begin{lemma}[Spectral envelope for a change of profile]
\label{lem:trial_profile_angle}
Let $f,h$ be unit vectors in the same Hilbert space, retain the same
orthogonal projection $P$, and define
\begin{equation*}
 v:=\|(1-P)f\|^2,\qquad d:=1-|\langle f,h\rangle|^2,
 \qquad g:=Ph/\|Ph\| \quad(Ph\ne0).
\end{equation*}
Then
\begin{equation}
 1-|\langle f,g\rangle|^2\le v+d.\label{eq:joint-profile-projection-angle}
\end{equation}
Consequently the upper spectral envelope of Lemma~\ref{lem:projected-rayleigh-envelope}, evaluated using
$q:=\langle f,Cf\rangle$ and $v+d$ in place of $v$, bounds
$\langle g,Tg\rangle$ whenever $T\le C$ and $v+d<1$.
For $v+d\ge1$ use the upper bound $U$.
If $L<1<U$ and $q\le q_+\le1$, strict supercriticality requires
\begin{equation*}
 v+d>
 (\sqrt{\beta(1-a_+)}-
                   \sqrt{a_+(1-\beta)})^2,
 \qquad a_+:=\frac{q_+-L}{U-L},\quad
 \beta:=\frac{1-L}{U-L}.
\end{equation*}
Here $q_+\in[L,U]$ is required.
\end{lemma}
\begin{proof}
The orthogonal subspace
$\mathcal S:=\ker P\mathbin\oplus\operatorname{span}\{g\}$ contains $h$.
Bessel's inequality gives
\begin{equation*}
 1-d=|\langle f,h\rangle|^2
 \le\|\Pi_{\mathcal S}f\|^2=v+|\langle f,g\rangle|^2.
\end{equation*}
The proof of Lemma~\ref{lem:projected-rayleigh-envelope} used only the overlap of its two unit vectors;
it therefore applies to $f,g$ with their actual squared sine distance.
Its upper envelope is nondecreasing in that distance, including its
constant saturated branch. This proves the asserted bound and the
necessary threshold. When $v+d\ge1$ the necessary threshold is automatic.
The condition $v+d<1$ itself ensures $Ph\ne0$, since $Ph=0$ would give
$|\langle f,h\rangle|^2\le v$.

The overlap estimate is sharp using only $v,d$ when $v,d\ge0$ and
$v+d<1$. In an orthonormal triple $e_1,e_2,e_3$, choose
\begin{equation*}
 \begin{split}
 f&:=\sqrt{1-v}\,e_1+\sqrt v\,e_3,
 \qquad P:=\operatorname{proj}_{\operatorname{span}\{e_1,e_2\}},\\
 g&:=\sqrt{\frac{1-v-d}{1-v}}\,e_1
                +\sqrt{\frac d{1-v}}\,e_2,\\
 h&:=\frac{\sqrt{1-v-d}\,g+\sqrt v\,e_3}{\sqrt{1-d}}.
 \end{split}
\end{equation*}
Then $\|h\|=1$, its squared sine distance from $f$ is $d$,
$Ph/\|Ph\|=g$, and equality holds in
Eq.~\eqref{eq:joint-profile-projection-angle}.
The example attains equality in the class of Hilbert-space configurations. Sharpness for a prescribed spline family would require a separate argument within that family.
\end{proof}

For the frozen trial, the preceding bounds impose a minimum removed mass for the stated change in score.

\begin{lemma}[Necessary removed mass on the frozen profile]
\label{lem:trial_necessary_mass}
Use the same frozen profile, positive faces and operator hypotheses as in Theorems~\ref{thm:frozen-profile-erased-forms} and~\ref{lem:trial_op_constants}. A strictly supercritical restored score for the continuous kernel requires
\begin{equation*}
 \frac{\|(1-P)F\|^2}{\|F\|^2}>0.000239503166700522.
\end{equation*}
\end{lemma}
\begin{proof}
For the cap operator in Section~\ref{subsec:frozen-profile-operator-constants}, define
\begin{equation*}
 L:=-\rho_*R_{38}\varepsilon_{38}=\gamma_{38}-1,
 \qquad U:=\rho_*R_{38},\qquad U-L=\Gamma_{38}.
\end{equation*}
Here $C$ denotes the cap operator, including its negative tail term;
it is not assumed positive. Its quadratic form on the frozen profile
is the cap quotient certified in
Theorem~\ref{thm:frozen-profile-erased-forms}. The multiplier
bounds and erasure estimate give $L\operatorname{Id}\le C\le
U\operatorname{Id}$. For the hybrid operator with the stated domain
inclusions, $L\operatorname{Id}\le T\le C$ as above.
Thus the hypotheses of Lemma~\ref{lem:coupled-positive-form-restoration} and
Lemma~\ref{lem:projected-rayleigh-envelope} hold at the operator
level. For the original frozen profile, Lemmas~\ref{lem:trial_outer_failure} and~\ref{lem:retained-coordinate-failure-cover} give the outer and inner failure covers. The necessary mass bound below follows from the operator inequalities. To evaluate the seven arithmetic pairings on the original domains, Theorem~\ref{arc:seven} assumes coherent distribution on each full product of coefficient supports.

Define, for $L\le q\le1$,
\begin{equation*}
 \Theta(q):=
 \frac{(\sqrt{(1-L)(U-q)}-
                    \sqrt{(q-L)(U-1)})^2}{(U-L)^2}.
\end{equation*}
Using the already certified upper endpoints for the frozen $\ell_{38}$,
exact rational arithmetic gives
\begin{equation*}
\begin{gathered}
 q_+^{\rm step}:=0.994294504790,\\
 \Theta(q_+^{\rm step})\in
 [0.000239512455432633,\ 0.000239512455432634],\\[3pt]
 q_+^{\rm cont}:=0.994294619991,\\
 \Theta(q_+^{\rm cont})\in
 [0.000239503166700522,\ 0.000239503166700523].
\end{gathered}
\end{equation*}
In particular, a strictly supercritical continuous-kernel restored
score requires
\begin{equation*}
 \frac{\|(1-P)F\|^2}{\|F\|^2}>0.000239503166700522.
\end{equation*}
This is a necessary condition for the actual restored form under the
operator hypotheses. It is distinct from the necessary condition for
one sufficient certificate in Lemma~\ref{lem:necessary-removed-mass-test}.
Section~\ref{subsec:frozen-profile-outer-mass-obstruction} evaluates an upper bound for the whole outer
removed mass and shows that it is below this necessary threshold.
Exceeding a necessary threshold would not itself prove a positive score.
For completeness, the decimal comparisons can be checked without
square roots. For each displayed $q_+$ and candidate endpoint $r$ define
\begin{equation*}
 d(r):=1-q_+-(U+L-2q_+)r,\qquad
 p(r):=d(r)^2-4(q_+-L)(U-q_+)r(1-r).
\end{equation*}
Both endpoints lie in $0<r<(U-q_+)/(U-L)$ and have $d(r)>0$.
Exact integer comparisons give $p(r_-)>0$ and $p(r_+)<0$.
On this unsaturated branch the upper spectral envelope increases
strictly with $r$ and equals one at $r=\Theta(q_+)$.
These signs therefore prove the displayed brackets. A separate
192-bit dyadic square-root enclosure gives the same outward decimals.
\end{proof}

%% file: 70_proof.tex
\section{Loss under projection onto the arithmetic support}
\label{sec:arithmetic-support-projection-loss}

Sections~\ref{subsec:removed-outer-mass}--\ref{subsec:frozen-profile-outer-mass-obstruction} cover the part of the outer support removed by projection and bound its mass. We then estimate the energy of the two added faces and the losses from failed inner rows. Lemma~\ref{lem:original-and-capped-restoration-budgets} assembles the resulting budgets for the two minorants.

\subsection{Main result}
Restricting the frozen profile incurs two losses, one before coordinate erasure and one on the retained coordinates.

\begin{theorem}[Outer projection and inner deletion for the frozen profile]\label{thm:frozen_projection_bounds}
For the frozen physical profile $F$ and the original $98$-predicate outer support of Lemma~\ref{lem:frozen-profile-outer-loss}, let $P$ denote its indicator projection.
Then $\|(1-P)F\|^2/\|F\|^2<0.000016238421666689$.
For the same fixed profile and the original inner cover of Lemma~\ref{lem:combined_original_deletion}, the combined deletion quantity defined there satisfies $b_{\rm original}<0.000058023442527$.
\end{theorem}
\begin{proof}
Lemma~\ref{lem:frozen-profile-outer-loss} bounds the physical mass removed by the outer projection, in units of the original squared norm.
For the original inner cover, Lemma~\ref{lem:combined_original_deletion} gives the stated bound on its combined deletion quantity.
\end{proof}

\subsection{The removed outer mass}
\label{subsec:removed-outer-mass}

We first bound the fraction of the squared norm removed by the outer projection.

\begin{lemma}[Certified outer loss for the frozen trial]
\label{lem:frozen-profile-outer-loss}
Let $F:=F_{38}^{\rm cell}$ be the unchanged frozen physical trial,
$I:=\|F\|^2$, and $P:=1_{O_{38}}$, where $O_{38}$ is the original
$98$-predicate outer support in Section~\ref{subsec:outer-support-failure-cover}.
Then the actual removed mass satisfies
\begin{equation*}
 v:=\frac{\|(1-P)F\|^2}{I}
 <0.000016238421666689<0.00001630.
\end{equation*}
The same outer-loss bound applies after the minorant-mean and retained-kernel improvements because both preserve $F$, $I$, and the outer predicates.
\end{lemma}

\begin{proof}
The exact inherited-row cover in Section~\ref{subsec:outer-support-failure-cover} assigns
every failure to $G_1$ or $G_2$, including the whole cells crossing the
actual-total boundary. In either group an offending occurrence $q$ has
at least two occurrences at least $q$ and satisfies
$T(q)+(m-1)q>U$. If $q\le p$, it lies in the low cover.
For $G_1$, $q\le U_1-a_1$ cannot offend, since
$T(q)+q\le a_1+q\le U_1$; the first-group low partition starts
exactly at $U_1-a_1$. For $G_2$ the low interval is split exactly at
$21/500$. If $q>p$, either at least three marks exceed $p$, or exactly
two do. The former is the high branch. In the latter case the two
marks $v_0\ge w_0>p$ satisfy $v_0+mw_0>U$, and belong to the rank
cover. These cases exhaust every offender. Overlaps between positive
majorants are harmless.
On the two original $G_1$ pieces the whole-cell upper total is
$S_X<(376488+38)h=376526h<4p_1$, where $p_1:=98304h$.
Consequently the first-group high event has exactly three marks above
$p_1$; the two count-three bounds cover both pieces completely.

For the rank branch divide $(U/(m+1),z]$ into $16$ equal intervals for
$G_1$, or $64$ for $G_2$, and split additionally at every component cap.
This gives respectively $18$ and $66$ adjacent bins. In a bin $(a,b]$
containing $v_0$, the smaller mark obeys
$w_0>s$ with $s:=\max\{p,(U-b)/m\}$. The two positive insertion kernels are
\begin{equation*}
 K_1(\d t):=1_{(a,b]}(t)\frac{\d t}{t},\qquad
 K_2(\d t):=1_{(s,b]}(t)\frac{\d t}{t}.
\end{equation*}
Their ordered two-mark insertion covers both marks in one owner and
marks in distinct owners. After removing them, all remaining marks
are at most $p$, so their renewal density is bounded above by one.
The active component-root polynomial is constant across each bin:
inactive caps lie at most $a$, active caps at least $b$, and unmarked
fragments lie below $p<a$. Thus replacing the unmarked density by
Lebesgue measure integrates the square of the same signed polynomial
against a larger positive law. The terminal first-group shell cap is
dropped only after fixing this polynomial. This enlarges a nonnegative
integral; it does not remove the cap from the original trial.

To bound the high event in $G_2$, use unordered triples with at least one
mark in the current cap increment $(c_0,c]$. If $N$ and $N_0$ count
marks above $p$ up to $c$ and $c_0$, respectively, then
\begin{equation*}
 1_{\{N\ge3,\ \max X>c_0\}}
 \le \binom{N}{3}-\binom{N_0}{3}.
\end{equation*}
The insertion identity represents the right-hand side by the $y^3$
coefficient of the difference of products of
\begin{equation*}
 \d t*(\delta_0+yK_c+
             \frac{y^2K_c^{*2}}2+\frac{y^3K_c^{*3}}6).
\end{equation*}
The unmarked law is first kept common, and the difference is expanded
in the positive kernels $K_{c_0}$ and $K_c-K_{c_0}$ before replacing
that law by $\d t$. Thus every coefficient is positive; no subtraction
of independently rounded upper measures is used. Splitting at each
component cap keeps the signed trial polynomial fixed on each stratum.

For the low event in $G_2$ above $21/500$, write
$I_i:=(l_i,u_i]$ for the $53$ adjacent intervals covering
$(21/500,p_2]$. They are obtained by successive multiplication of the
left endpoint by $33/32$, clipped first at $2/25$ ($21$ bins) and then
at $p_2$ ($32$ bins). In a consecutive group define
$l_0:=\min_i l_i$, $u_* :=\max_i u_i$, and $\beta:=B/l_0>0$.
Let $L_{l_0}$ be the sum of marks at most $l_0$, let $N$ count marks
greater than $l_0$, and define
\begin{equation*}
 W:=\sum_i e^{\beta(m-1)(u_i-u_*)}N_{I_i}.
\end{equation*}
The following pointwise bound preserves the individual right endpoints:
\begin{equation}
 1_{\{\text{an offender in }\cup_i I_i\}}
 \le W1_{\{N\ge3\}}
       e^{\beta(S_X-L_{l_0}-U+(m-1)u_*)}.\label{eq:grouped-low-offender-indicator-bound}
\end{equation}
Indeed at most two marks at least the offending $q$ would imply
$T(q)+(m-1)q\le z+mq\le z+mp\le U$. Hence $N\ge3$.
If $q\in I_i$, then $T(q)\le S_X-L_{l_0}$ and $q\le u_i$.
The contribution of this one occurrence to the right-hand side of
Eq.~\eqref{eq:grouped-low-offender-indicator-bound} is greater than one. All other
contributions are nonnegative.

For one owner tilt the small-mark law by $e^{-\beta L_{l_0}}$ and
insert the positive marked kernel
\begin{equation*}
 \sum_i e^{\beta(m-1)(u_i-u_*)}
              1_{(l_i,u_i]}(t)\frac{\d t}{t}.
\end{equation*}
Form positive ordinary count sectors $\mu_j$ and marked sectors
$\eta_j$ on each cap increment before any moment rounding. Their exact
positive sums $T:=\sum_j\mu_j$ and $E:=\sum_j\eta_j$ are retained with
$(\mu_0,\mu_1,\mu_2,\eta_1,\eta_2)$.
Ordinary counts multiply by convolution, and a single marked occurrence
obeys the product rule. Thus after $38$ owners the observable
$E-\eta_1-\eta_2$ is precisely the positive marked mass with total
large count at least three. Directed subtraction is valid because all
seven states come from this one common positive count law.
The one-owner count is truncated only above
$\lfloor\lceil n/M\rceil Mh/l_0\rfloor$, beyond every possible
count in its integration range.

Here $M:=12$, the two radial source pieces are
$376451\le r<376470$ and $376470\le r<393178$, and the three cap
endpoints are $141720h,177528h,186253h$. For coarse index $k$ the full
fine-index hull is $[Mk,Mk+38(M-1)]$, intersected with its source piece.
If its right endpoint is $r_+$, then
$S_X<(r_++38)h$, giving the exterior factor
\begin{equation*}
 e^{\beta((r_++38)h-U+(m-1)u_*)}.
\end{equation*}
Every source spline is expanded exactly on its radial piece. A secant
and exact finite residual hull enclose its coefficients; the resulting
$44$ angular features are contracted through all $912$ merged moment
bases. The center-square integral and the nonnegative error-square
integral give the bound $C+E+2\sqrt{CE}$. Square roots and exterior
exponentials are rounded upward. Cap differences use the same current
signed polynomial on both sides and positive cap increments formed
before moment rounding.

The selected complete group endpoints are as follows. Every row covers
all three cap strata and $4,389$ scalar windows; bin indices start at zero.
The density scale is $2^{256}$ throughout, while the moment precision
is listed separately.
\begin{equation*}
\begin{array}{c|c|c|c|r}
\text{group}&\text{bins}&B&\text{moment bits}&\text{mass}/I\text{ upper}\\\hline
0&0:20&17&256&0.00000000224208340550908035\\
1&21:29&13&256&0.00000000010279588220777998\\
2&30:35&11&256&0.00000000107747863311451183\\
3&36:39&10&192&0.00000001163426300761647500\\
4&40:42&9&192&0.00000002062129670874126196\\
5&43:45&44/5&192&0.00000006560604498934095913\\
6&46:48&44/5&192&0.00000018882832860305984051\\
7&49:50&77/10&192&0.00000027262113629783314196\\
8&51:52&33/5&192&0.00000026824297936884609699
\end{array}
\end{equation*}
Rounding the nine group bounds upward to $26$ decimal places gives the entries in the table. Their sum is $0.00000083097640689626914771$, so
\begin{equation*}
 \frac1I\int_{G_2\text{ low},\ 21/500<q\le p_2}|F|^2
 <0.000000830976406896269148.
\end{equation*}
Each group contributes its final upper bound once.

All physical contractions here have $38$ owners. If $H$ is the common
one-owner normalizing mass and $D_-$ the certified reference norm lower
endpoint, then $I\ge H^{38}D_-$. Hence a normalized integral upper
endpoint is divided by $D_-$, with no extra factor $38$, $H$, or
$\rho_*$. This is distinct from an erased-owner form.

Rounding each of the eight event bounds upward to $24$ decimal places gives
\begin{equation*}
\begin{array}{l|r}
\text{complete original event}&\text{mass}/I\text{ upper}\\\hline
G_1\text{ rank, all }18\text{ bins}&0.000000126109755807613602\\
G_2\text{ rank, all }66\text{ bins}&0.000014341250845281609644\\
G_2\text{ high, all three cap increments}&0.000000528296626434587582\\
G_1\text{ low, all }58\text{ bins}&0.000000343466223699730079\\
G_{1a}\text{ high}&0.000000000130470969899475\\
G_{1b}\text{ high}&0.000000000176805412382655\\
G_2\text{ low through }21/500&0.000000068014532186504011\\
G_2\text{ remaining low, all }53\text{ bins}&0.000000830976406896269148
\end{array}
\end{equation*}
Their sum is $0.000016238421666688596196$, below $0.000016238421666689$.

An independent test for the same inequality uses the integral rule of Subsection~\ref{app:38-direct-integral}. In its $38$-owner product take $F:=F_{38}^{\rm cell}$ from Section~\ref{subsec:frozen-sieve-profile}. Use the test $F^2$ for $I$ and $F^2\mathbf1_{H_O\setminus O_{38}}$ for the numerator $N$, with the $98$ predicates of Section~\ref{subsec:outer-support-failure-cover}. Both integrals use the same coordinate cap and normalization. For $I^-$ a lower sum and $N^+$ an upper sum, the rational comparison
\begin{equation*}
 N^+ < 0.000016238421666689\, I^-
\end{equation*}
suffices. The product rule gives convergent enclosures for both integrals. The numerical event bounds in the table were obtained by the grouped contractions described above.

To deduce a sieve quotient greater than one by this route, one also needs the residual and omitted-face integrals and the arithmetic estimates for the chosen weight.
\end{proof}

\subsection{An outer support cover in dimension 38}
\label{subsec:outer-support-failure-cover}
A failure of any outer predicate forces the total into a specified radial range.

\begin{lemma}[Pointwise outer failure cover]
\label{lem:trial_outer_failure}
\label{def:trial_outer_groups}
Here $h:=S/393216$ is the frozen trial's step,
$j_i:=\lfloor |X_i|/h\rfloor$, $r:=\sum_{i=1}^{38}j_i$, and
$S_X:=\sum_i|X_i|$. Define $O_{38}$ to be the frozen cap domain
$H_O$ intersected with the passing sets of all 43 old and 55 new
outer predicates in Eq.~\eqref{eq:outer_row_failure} in Lemma~\ref{def:balanced_row_failure}, using
the exact inherited row constants. This specifies a geometric
candidate outer support; the arithmetic admissibility of that support
uses the corresponding distribution inputs separately.

Use the 43 old and 55 new rows of Subsection~\ref{app:38-source-rows} with the outer shells of Lemma~\ref{def:trial_grid_shells}. The interior masks enter the separate retained-dimension calculation below.

Define
\begin{equation*}
 a_0:=\frac{324809441462533}{344528493755500},\qquad
 a_1:=\frac{16262888471886818524688913778251703267}
 {16161921199408696007503616565983946000},
\end{equation*}
\begin{equation*}
 \begin{aligned}
 \xi_1&:=\frac{37274584946879088993915523243}
 {1172752030899844388101008936000},&\qquad
 U_1&:=\frac{362084286963483}{344528493755500},\\
 \xi_2&:=\frac2{262499},&
 U_2&:=\frac{181042110669379}{172264246877750}.
 \end{aligned}
\end{equation*}
The table gives the parameters of $G_1$ and $G_2$ and the number of active rows in each group.
\begin{equation*}
\begin{array}{c|c|c|c|c|c|c|c}
 &\text{actual-total interval}&m&\xi&U&z&p&\text{rows}\\\hline
 G_1&(a_0,a_1]&2&\xi_1&U_1&196608h&98304h&38\\
 G_2&(a_1,S]&5/2&\xi_2&U_2&186253h&78643h&98
\end{array}
\end{equation*}
Their dimension-38 integer piece covers are
\begin{equation*}
\begin{array}{c|r|r|r}
 &r_{\min}&r_{\max}&\text{fragment-cap index}\\\hline
 G_1&352699&376450&196608\\
 G_1&376451&376488&186253\\
 G_2&376451&393177&186253
\end{array}
\end{equation*}

For the outer support $O_{38}$ specified above, each failed row lies in one of the listed integer pieces of $G_1$ or $G_2$ and satisfies
\begin{equation*}
 a_G<S_X\le b_G,\qquad
 \exists q>\xi_G:\quad N_X([q,\infty))\ge2,\quad
 T_X(q)+(m_G-1)q>U_G .
\end{equation*}
Here $(a_G,b_G]$ is the actual-total interval of group $G$.
\end{lemma}
\begin{proof}
The inherited first-group list contains 48 entries, but ten old rows have
$a_R\ge a_1$ and cannot fail in $(a_0,a_1]$; these inactive entries may
be omitted. The 38 active rows are old indices $0$--$13$ and new indices
$0$--$23$. The second group retains all earlier rows, each with its own
order when a low-bin clipping condition is used.
A failed outer row has $S_X>a_R$. On every frozen outer shell
with $(r_{\max}+38)h>a_R$, the row and shell parameters satisfy
$2z\le A_R$ for orders one and two, and
\begin{equation*}
 z+\min(3z/2,L_R)\le A_R,\qquad
 3z-\min(3z/2,L_R)\le C_R
\end{equation*}
for order three. To see the inequalities, group the $136$ active pairs by source and order. For orders one and two define $D:=A_R-2z$. For order three define $D:=A_R-z-\min(3z/2,L_R)$ and $E:=C_R-3z+\min(3z/2,L_R)$. Substituting the row recurrence of Subsection~\ref{app:38-source-rows} at the shell cap $z=mh$ gives the following integer lower bounds, with each minimum rounded down:
\begin{equation*}
\begin{array}{c|r|r|r|r}
\text{source}&\text{order}&\text{pairs}&\lfloor10^6\min D\rfloor&
 \lfloor10^6\min E\rfloor\\\hline
\text{old}&1&24&0&-\\
\text{old}&2&14&0&-\\
\text{old}&3&19&2198&6594\\
\text{new}&1&24&0&-\\
\text{new}&2&24&0&-\\
\text{new}&3&31&1&21751
\end{array}
\end{equation*}
On the remaining pairs the whole-cell upper total is at most $a_R$. Thus the opposite
order-three violation is impossible, and a violating mark cannot be
the unique largest occurrence. The proof of
Lemma~\ref{scr:balanced} applies without a dimension-dependent step:
there is an occurrence $q>\xi_R$, with at least two occurrences
at least $q$, for which
\begin{equation*}
 T_X(q)+(m_R-1)q>A_R,
 \qquad m_R:=2\ (o_R\le2),\quad m_R:=5/2\ (o_R=3).
\end{equation*}
If $S_X\le a_1$, the failed row belongs to $G_1$; otherwise it
belongs to $G_2$. Substituting the group parameters and taking the extremum over the indicated row indices gives
$m_G\ge m_R$, $\xi_G\le\xi_R$, and $U_G\le A_R$.
Consequently every outer failure is in the union of the two events
\begin{equation*}
 E_G:=\{a_G<S_X\le b_G:\ \exists q>\xi_G,
 \ N_X([q,\infty))\ge2,\quad
 T_X(q)+(m_G-1)q>U_G\}
\end{equation*}
intersected with its listed piece mask.

A frozen shell with integer range $[f,t]$ can meet
$a_G<S_X\le b_G$ only if
\begin{equation*}
 \max\{f,\lfloor a_G/h\rfloor-38+1\}
 \le r\le
 \min\{t,\lfloor b_G/h\rfloor\},
\end{equation*}
since $rh\le S_X<(r+38)h$. Substitution of the shell endpoints gives precisely the three nonempty intervals in the piece table, each with the cap shown there. This proves the required pointwise inclusion,
including the cells that cross an actual-total boundary.

The group parameters also satisfy
$h<\xi_G<p_G<U_G/(m_G+1)$ and $z_G+m_Gp_G\le U_G$.
Therefore the dimension-free three-kernel argument in
Lemma~\ref{scr:kernel_cover} applies after choosing valid low and
rank partitions. This observation does not certify the old list of
60 numerical kernel records in dimension 38: those records and their
clipping and integration data require a fresh specification.
\end{proof}

The pointwise cover reduces the removed mass to a weighted tail of the total fragment size.

\begin{lemma}[Radial upper bound for the removed mass]
\label{lem:trial_radial_tail}
For $e:=\mathbf1_{H_O\setminus O_{38}}F$ one has
\begin{equation*}
 u:=\|e\|^2
 \le\int_{H_O}\mathbf1_{\{S_X>a_0\}}|F|^2\,\d \nu^{38}
 \le\int_{H_O}\mathbf1_{\{r\ge352699\}}|F|^2\,\d \nu^{38}.
\end{equation*}
\end{lemma}
\begin{proof}
By Lemma~\ref{lem:trial_outer_failure}, every failed configuration has $S_X>a_0$. The inequalities $rh\le S_X<(r+38)h$ give $r>a_0/h-38$, hence $r\ge352699$. Integrating the resulting indicator inequalities against $|F|^2\,\d \nu^{38}$ gives the claim. The upper integral is the norm contraction restricted to these indices with its original measure and normalization.
\end{proof}

\subsection{Exact total-mass disintegration for support evaluation}
\label{subsec:total-mass-disintegration}

A stick-breaking representation describes the fragment sizes conditional on a coordinate total.

\begin{lemma}[Uniform sticks and the physical fragment measure]
\label{lem:uniform-sticks-fragment-measure}
Let $V_1,V_2,\ldots$ be independent uniform variables on $(0,1)$, and define
$P_j:=V_j\prod_{i<j}(1-V_i)$. For $t>0$ write $tP$ for the configuration
of occurrences $\{tP_j:j\ge1\}$. For every nonnegative measurable
configuration functional $f$ and every $c>0$,
\begin{equation}
 \int f(X)\,\d \nu_c(X)
 =\int_0^\infty
    \E[f(tP)1_{\{t\sup_jP_j\le c\}}]\,\d t.\label{eq:total-mass-disintegration}
\end{equation}
Here $\nu_c:=e^{\gamma_E}c\operatorname{Law}(\Pi_c)$ is exactly the
normalization of Lemma~\ref{scp:law}. The configuration sigma-field is
generated by occurrence counts on intervals bounded away from zero;
total mass is measurable as a limit of truncated sums. Distinct coordinates
use independent stick sequences.
\end{lemma}
\begin{proof}
First construct a Poisson process $\Pi^\Gamma$ with intensity
$e^{-x}\d x/x$ on $(0,\infty)$, using independent counts on intervals bounded
away from zero, as in Lemma~\ref{def:scp_process}. Its total $T$ is finite
almost surely, since its mean is one, and is positive almost surely
because the intensity near zero is infinite.
The Poisson series gives
\begin{equation}
 \E[e^{-sT}]
 =\exp(\int_0^\infty
           \frac{e^{-(1+s)x}-e^{-x}}x\,\d x)=\frac1{1+s}
 \quad(s\ge0).\label{eq:gamma_total_transform}
\end{equation}
For example, differentiation of the integral in $s$, followed by its value
at zero, gives the last equality in Eq.~\eqref{eq:gamma_total_transform}. Uniqueness of Laplace transforms identifies
$T$ as an exponential variable with density $e^{-t}$.

Choose the occurrences sequentially with probability proportional to their
remaining mass. For the first $n$ chosen masses $q_1,\ldots,q_n$ and the
residual total $r>0$, the repeated occurrence-insertion argument of
Lemma~\ref{scp:insertion} gives their joint density
\begin{equation}
 \frac{e^{-(q_1+\cdots+q_n+r)}}
 {\prod_{i=1}^n(r+q_i+\cdots+q_n)}
 \,\d q_1\cdots \d q_n\,\d r.\label{eq:joint_gap_density}
\end{equation}
Indeed, the sampling probabilities contribute
$\prod_i q_i/(r+q_i+\cdots+q_n)$, the inserted intensities contribute
$\prod_i e^{-q_i}\d q_i/q_i$, and the unselected Poisson process has an
independent exponential total $r$. The insertion formula for this intensity
has the same finite Poisson-series proof as Lemma~\ref{scp:insertion};
iteration is justified by Tonelli's theorem.

Define $t:=r+\sum_iq_i$ and
$v_i:=q_i/(r+q_i+\cdots+q_n)$. The absolute Jacobian is
$t^n\prod_{i=1}^{n-1}(1-v_i)^{n-i}$, which equals the denominator in Eq.~\eqref{eq:joint_gap_density}. Thus the joint density in these variables is
$e^{-t}\d t\,\d v_1\cdots \d v_n$. For every $n$, the residual fractions are
independent uniforms and are independent of $T$.
Moreover $\E[\prod_{i=1}^n(1-V_i)]=2^{-n}$, so the decreasing
residual product tends to zero almost surely. Consequently the selected
occurrences exhaust the total mass and identify the entire configuration
as $TP$, with $T$ independent of $P$.

It remains to check the physical normalization and cap. For a nonnegative
test $\phi$ supported away from zero, let $S_\phi:=\sum_{x\in\Pi^\Gamma}\phi(x)$. The Poisson exponential formula gives
\begin{equation}
 \E[e^{T-S_\phi}1_{\{\max\Pi^\Gamma\le c\}}]
 =\exp(\int_0^c\frac{e^{-\phi(x)}-e^{-x}}x\,\d x-\int_c^\infty\frac{e^{-x}}x\,\d x)
 =e^{\gamma_E}c\exp(\int_0^c\frac{e^{-\phi(x)}-1}x\,\d x).
 \label{eq:gamma_process_exponent}
\end{equation}
The constant follows from Lemma~\ref{scp:mertens-constant}, splitting its
integrals at $c$. To justify the formula and integrability simultaneously,
take $\epsilon$ below the support of $\phi$ and replace $e^T$ by
$\exp(\sum_{\epsilon<x\le c}x)$ on the event of no point above $c$.
The finite Poisson series gives the exponent in Eq.~\eqref{eq:gamma_process_exponent} with lower
limit $\epsilon$ in its first integral. The test and cap factors are fixed,
and the exponential weight increases as $\epsilon\downarrow0$.
Monotone convergence gives the formula, whose finite value at $\phi=0$
proves integrability of $e^T1_{\{\max\Pi^\Gamma\le c\}}$.
These Laplace functionals determine all finite restrictions of the
configuration measures, and hence the measures themselves. Thus
$e^T1_{\{\max\Pi^\Gamma\le c\}}\d \operatorname{Law}(\Pi^\Gamma)=\d \nu_c$.
Finally, $e^t$ cancels the exponential density of $T$, giving
Eq.~\eqref{eq:total-mass-disintegration}. Extension from bounded functionals to
nonnegative measurable $f$ follows by monotone convergence.
\end{proof}

With the coordinate totals fixed, the outer predicates can be tested using finitely many stick lengths.

\begin{lemma}[Finite exact evaluation of the outer predicates]
\label{lem:finite-outer-predicate-evaluation}
Fix coordinate totals $t_i$ and a finite collection of outer predicates in
Eq.~\eqref{eq:outer_row_failure}, all with positive activations $\xi_R$. Let
$0<\eta\le\min_R\xi_R$ also be at most every fragment cap used in the
profile. In coordinate $i$, generate uniform sticks until the residual
mass is at most $\eta$. Then the generated occurrences, together with
the known totals $t_i$, determine every outer predicate and every cap
indicator exactly, outside the null sets of equality at endpoints.
For $t_i>\eta$ the number $N_i$ of generated sticks satisfies
\begin{equation*}
 N_i\ \stackrel{d}=\ 1+\operatorname{Poisson}(\log(t_i/\eta)),
 \qquad \E[N_i]=1+\log(t_i/\eta).
\end{equation*}
For $t_i\le\eta$, no stick is needed.
\end{lemma}
\begin{proof}
Every ungenerated occurrence is at most the residual mass and hence at
most $\eta$. It cannot be an offending occurrence $q>\xi_R$, or contribute
to the inclusive tail $T_X(q)$ of one. It also cannot violate any cap.
The known coordinate totals determine $S_X$ without approximating the
residual mass. Finally, $-\log(1-V_j)$ are independent exponential
variables of rate one. The number of partial sums below
$\log(t_i/\eta)>0$ has the Poisson distribution with this mean: integrating
the exponential densities over the ordered simplex gives
$e^{-a}a^m/m!$. The next partial sum crosses the level, proving the formula.
\end{proof}

Exponential tilting separates the coordinate factors in the integral for the removed mass.

\begin{lemma}[Tilted product formula for the frozen removed mass]
\label{lem:trial_tilted_mass}
Define $g_j:=g((j+1/2)h)$, and write the frozen trial as
$F(X)=\prod_i g_{j_i}\,A(X)$, where $A$ is the full signed spline sum
including its outer mask and all three component-cap indicators. For
any real $\beta$ define
\begin{equation*}
 \mathcal Z_\beta:=\sum_{j=0}^{n-1}g_j^2e^{-\beta hj},
 \qquad p_\beta(j):=g_j^2e^{-\beta hj}/\mathcal Z_\beta.
\end{equation*}
At $\beta=0$, $\mathcal Z_0=Z_{\rm plain}$. The earlier reference normalization $Z_0$ remains its certified rational upper bound. Independently draw $J_i$ with probabilities $p_\beta$, $Y_i$ uniformly
on $(0,1)$, and stick sequences $P^{(i)}$, and define
$X_i:=h(J_i+Y_i)P^{(i)}$, $r:=\sum_iJ_i$. The function $A$ is zero outside
the trial's cell support. If $\mathcal E$ is the union of the literal
outer-row failures and $u:=\int F^2 1_{\mathcal E}\,\d \nu_{246256h}^{38}$,
then
\begin{equation}
 \frac{u}{(hZ_{\rm plain})^{38}}
 =(\frac{\mathcal Z_\beta}{Z_{\rm plain}})^{38}
     \E[e^{\beta hr}A(X)^2 1_{\mathcal E}(X)].\label{eq:tilted-outer-event-mass}
\end{equation}
Removing $1_{\mathcal E}$ from Eq.~\eqref{eq:tilted-outer-event-mass} gives the corresponding formula for the already certified
norm $I$.
\end{lemma}
\begin{proof}
Apply Lemma~\ref{lem:uniform-sticks-fragment-measure} in each
coordinate and partition its total into cells; $\d t_i=h\,\d Y_i$ and
$g_{J_i}^2/p_\beta(J_i)=\mathcal Z_\beta e^{\beta hJ_i}$. The cap condition from
Eq.~\eqref{eq:total-mass-disintegration} is already included in $A$. This argument
adds the signed components before squaring.
The normalization is unchanged when the failure indicator is dropped. Finite sampling of the displayed expectation does not give a deterministic enclosure.
\end{proof}

\subsection{Event bounds for the outer projection}

The low-tilt range requires a density bound uniform over the possible coordinate totals.

\begin{lemma}[Combined low-tilt density envelope]
\label{lem:combined_low_tilt_density}
Fix $l>0$ and $\beta>0$, and write $B:=\beta l$.  Use the fragment-measure normalization in which the unweighted capped total density is $\rho_D(t/c)$, equal to one for $0<t<c$.  Weight every fragment $v<l$ by $e^{-Bv/l}$, and leave the other fragments unchanged.  The resulting total density $f_{c,l,\beta}(t)$, for any cap $c>0$, satisfies
\begin{equation*}
 f_{c,l,\beta}(t)\le K_B(t/l),
\end{equation*}
where $K_B$ is independent of $c$.  Define
\begin{equation*}
 P_B:=\frac{1-e^{-B}}B,\qquad
 M_B:=\max\{\sup_{1\le x\le2}K_B(x),\frac{P_B}{2-P_B}\}.
\end{equation*}
Define the elementary envelope by
\begin{equation*}
 E_{l,\beta}(t):=e^{-\beta t}+
       \frac{1-e^{-\beta(t-l)_+}}{\beta l}\qquad(t\ge0).
\end{equation*}
Then
\begin{equation}
 f_{c,l,\beta}(t)\le
 \begin{cases}
 E_{l,\beta}(t),&0\le t<l,\\
 \min\{E_{l,\beta}(t),M_B\},&t\ge l.
 \end{cases}\label{eq:truncated-density-envelope}
\end{equation}
For $t\ge l$, $E_{l,\beta}(t)\le 1/(\beta l)$. Any certified upper bound for $M_B$ can replace $M_B$ in~Eq.~\eqref{eq:truncated-density-envelope}.
\end{lemma}

\begin{proof}
Here is an explicit construction fixing the normalization.  Define
\begin{equation*}
 \kappa_B(\d v):=\mathbf1_{v\ge1}\frac{1-e^{-Bv}}v\,\d v,
 \qquad
 K_B(x)\,\d x:=(e^{-Bx}\,\d x)*
 \sum_{r\ge0}\frac{\kappa_B^{*r}}{r!}.
\end{equation*}
Every compact interval meets only finitely many nonzero convolution terms, so this defines a continuous, locally finite positive density.  Its Laplace transform, for $s>0$, is
\begin{equation}
 \int_0^\infty e^{-sx}K_B(x)\,\d x
 =\frac1{s+B}\exp(
  \int_1^\infty\frac{(1-e^{-Bv})e^{-sv}}v\,\d v).\label{eq:laplace_kernel_transform}
\end{equation}
To identify this construction directly with the physical law, start with
all fragments tilted by $e^{-Bv/l}$ at cap $C$. Its total density is
$e^{-Bt/l}\rho_D(t/C)$, which equals $e^{-Bt/l}$ whenever $C>t$.
Restoring the fragments above $l$ convolves this measure with
\begin{equation}
 \exp_*(\mathbf1_{l<v\le C}
                    \frac{1-e^{-Bv/l}}v\,\d v).\label{eq:truncated_convolution_exponential}
\end{equation}
For $C>t$ Eq.~\eqref{eq:truncated_convolution_exponential} is locally stable. Scaling every inserted
fragment by $v=lu$ gives exactly the displayed construction of
$K_B(t/l)$, with no factor $l$ in the density. Equivalently,
if $c<C$ in physical units, their capped tilted measures obey
\begin{equation*}
 \nu_C^{\rm tilt}=\nu_c^{\rm tilt}*
 \exp_*(\mathbf1_{c<v\le C}\frac{w(v)}v\,\d v),
 \qquad
 w(v):=\begin{cases}e^{-Bv/l},&v<l,\\1,&v\ge l.
 \end{cases}
\end{equation*}
The convolution exponential has a unit mass at zero and otherwise is positive.  Passing to the locally stable unlimited-cap limit therefore proves density domination.  The normalization contributes no factor $e^\gamma c$: those constants in the capped Laplace transforms cancel against
$\exp(-\int_c^C \d v/v)=c/C$ in the insertion identity.  After $t=lx$, the physical density is $K_B(t/l)$, with no extra factor $l$ in the density itself.

Logarithmic differentiation of the Laplace transform in Eq.~\eqref{eq:laplace_kernel_transform} gives the renewal identity
\begin{equation*}
 xK_B(x)=\int_0^x w_B(v)K_B(x-v)\,\d v,
 \qquad w_B(v):=e^{-Bv}\ (v<1),\quad w_B(v):=1\ (v\ge1).
\end{equation*}
The explicit convolution construction gives
\begin{equation*}
 K_B(x)=e^{-Bx}\quad(0\le x\le1),\qquad
 K_B(x)=e^{-Bx}[1+\int_1^x\frac{e^{Bv}-1}{v}\,\d v]
 \quad(1\le x\le2).                               
\end{equation*}
For any $X\ge2$, define $M:=\max_{1\le x\le X}K_B(x)$.  If $M>M_B$, its maximizer $x_0$ lies in $(2,X]$.  Splitting the renewal integral at $v=1$ and $v=x_0-1$ gives
\begin{equation*}
 x_0M\le P_BM+(x_0-2)M+P_B.
\end{equation*}
Consequently $M\le P_B/(2-P_B)$, a contradiction.  Thus $K_B(x)\le M_B$ for all $x\ge1$.

For completeness the other envelope in~Eq.~\eqref{eq:truncated-density-envelope} follows positively.  Since $\kappa_B(\d v)\le\mathbf1_{v\ge1}\d v/v$, write the convolution exponential of the latter measure as $\delta_0+g(x)\d x$.  Its renewal identity gives $g(x)=1/x$ on $[1,2]$ and
\begin{equation*}
 xg(x)=1+\int_1^{x-1}g(y)\,\d y\quad(x\ge2).
\end{equation*}
Induction over unit intervals yields $0\le g\le1$.  Convolution with $e^{-Bx}\d x$ now gives
$K_B(x)\le e^{-Bx}+(1-e^{-B(x-1)})/B$ for $x\ge1$.
At $x=t/l\ge1$ this last upper bound equals
$E_{l,\beta}(t)=1/B+(1-e^B/B)e^{-\beta t}\le 1/B$, since $e^B>B$.
Taking the smaller of the two upper bounds proves~Eq.~\eqref{eq:truncated-density-envelope}, which is also used for the retained events in Lemma~\ref{lem:group-six-low-offender-energy}.
\end{proof}

\subsection{Complete outer-mass bound and obstruction for the frozen trial}
\label{subsec:frozen-profile-outer-mass-obstruction}

Even with the tail penalty omitted, the frozen profile requires a minimum energy on the additional faces.

\begin{lemma}[A uniform obstruction for the frozen positive faces]
\label{lem:frozen-positive-face-obstruction}
Retain the frozen profile $F:=F_{38}^{\rm cell}$, its physical norm $I$,
and the fixed enlarged retained cap domain $H_1$.
On the Hilbert space of profiles supported on total at most $S$, define
\begin{equation*}
 C_{\rm free}:=\rho_*\sum_{i=1}^{38}E_i^*1_{H_1}E_i,
 \qquad U:=\rho_*R_{38}=1.0306402436085.
\end{equation*}

\textup{(a)}\enspace Then $0\le C_{\rm free}\le U\operatorname{Id}$.
For every $0<\ell<1$, every nonnegative tail multiplier, and every
hybrid retained domain with $L_0\subseteq L_1\subseteq H_1$,
the corresponding hybrid operator $T_\ell$ satisfies
$T_\ell\le C_{\rm free}$.
The completed erased-form certificate gives
\begin{equation*}
 \frac{\langle F,C_{\rm free}F\rangle}{I}
 =\frac{\rho_*(J_0+J_+)}I\le q_+:=0.994448424480.
\end{equation*}
The actual outer-support projection $P$ has, by Lemma~\ref{lem:frozen-profile-outer-loss},
\begin{equation*}
 v:=\frac{\|(1-P)F\|^2}{I}\le
 \bar v:=0.000188665107427017,
\end{equation*}
Consequently, uniformly over all these choices of $\ell$ and tail multiplier,
\begin{equation*}
 \frac{\langle PF,T_\ell PF\rangle}{\|PF\|^2}
 \le\frac{\langle PF,C_{\rm free}PF\rangle}{\|PF\|^2}
 <0.999478755874423<1.
\end{equation*}
In particular, a strictly supercritical quotient in this class would
require
\begin{equation*}
 v>0.000231593572945593.
\end{equation*}

\textup{(b)}\enspace More generally, let $B$ be a measurable added face disjoint from
$H_1$, and define
\begin{equation*}
 j_B:=I^{-1}\sum_{i=1}^{38}\|1_BE_iF\|^2.
\end{equation*}
For the same $F$ and $P$, any hybrid operator dominated by
$C_B:=\rho_*\sum_iE_i^*1_{H_1\cup B}E_i$ can have projected quotient
strictly greater than one only if
\begin{equation}
 j_B>
 \frac{(\sqrt{1-\bar v}-\sqrt{(U-1)\bar v})^2-q_+}
      {\rho_*}
 >0.002135280833775964.\label{eq:necessary-added-face-energy}
\end{equation}
This necessary condition allows arbitrary nonnegative tail penalties
and arbitrary retained multipliers bounded by $1_{H_1\cup B}$.
The obstruction applies to the stated class of hybrid operators for the fixed $F$ and $P$ whenever the added energy fails the strict inequality in Eq.~\eqref{eq:necessary-added-face-energy}.
\end{lemma}
\begin{proof}
The literal hybrid multiplier is
\begin{equation*}
 a_\ell:=\ell1_{L_0}+(1-\ell)1_{L_1}
               -d_\ell K1_{\mathcal C^c},\qquad
 d_\ell\ge0,\quad K\ge0.
\end{equation*}
Pointwise, $a_\ell\le1_{H_1}$. Multiplying by
$|E_i f|^2$, integrating, and summing proves the operator domination.
The same argument holds when the nonnegative penalty $d_\ell K$ is
reduced arbitrarily, including to zero. The uniform erasure estimate
$\sum_i\|E_i f\|^2\le R_{38}\|f\|^2$ proves the bounds for
$C_{\rm free}$. The exact cap masks satisfy $H_0\subseteq H_1$;
therefore $J_0+J_+$ is exactly the erased energy on $H_1$.
No inner-domain admissibility assertion is needed for this upper bound
beyond the displayed inclusions into the fixed enlarged cap domain.

The removed-mass bound for this fixed profile and projection is established in Lemma~\ref{lem:frozen-profile-outer-loss}. Apply Lemma~\ref{lem:projected-rayleigh-envelope} with lower
spectral endpoint zero and upper endpoint $U$. On the unsaturated
branch the upper envelope is
\begin{equation*}
 \Phi(q,v):=q+(U-2q)v+2\sqrt{q(U-q)v(1-v)}.
\end{equation*}
Here $q_+<U(1-\bar v)$. The envelope increases with $q$ and $v$
throughout $0\le q\le q_+$, $0\le v\le\bar v$; this follows
also from its angular representation in that lemma. Thus the
projected quotient is at most $\Phi(q_+,\bar v)$.
Exact rational arithmetic with an outward 256-bit dyadic square-root
enclosure proves
\begin{equation*}
 0.999478755874422<\Phi(q_+,\bar v)<0.999478755874423.
\end{equation*}
The necessary mass threshold from the same lemma is
\begin{equation*}
 \Theta_{\rm free}(q_+)=
 \frac{(\sqrt{U-q_+}-\sqrt{q_+(U-1)})^2}{U^2}
 \in[0.000231593572945593,\ 0.000231593572945594].
\end{equation*}
These endpoints can alternatively be checked without square roots:
for $r$ at the two endpoints, define
$d(r):=1-q_+-(U-2q_+)r$ and
$p(r):=d(r)^2-4q_+(U-q_+)r(1-r)$.
Both have $d(r)>0$ on the unsaturated branch, and the exact signs
are respectively $p(r)>0$ and $p(r)<0$.
The removed-mass hypothesis gives $PF\ne0$.

For part~\textup{(b)}, $0\le C_B\le U\operatorname{Id}$ by
the same erasure bound. Define $f:=F/\|F\|$, $g:=PF/\|PF\|$,
$b:=\langle g,C_Bg\rangle$, and $q_B:=\langle f,C_Bf\rangle$.
If the proposed hybrid quotient exceeds one, then $b>1$.
Applying the sharp lower spectral envelope with $f$ and $g$
interchanged gives
\begin{equation*}
 q_B\ge(\sqrt{b(1-v)}-\sqrt{(U-b)v})_+^2.
\end{equation*}
Here $v\le\bar v<1/U$. The positive expression increases with $b$
and decreases with $v$ on this range, so
\begin{equation*}
 q_B>q_{\rm crit}:=
 (\sqrt{1-\bar v}-\sqrt{(U-1)\bar v})^2.
\end{equation*}
But $q_B\le q_++\rho_*j_B$, proving the first strict inequality
in Eq.~\eqref{eq:necessary-added-face-energy}. For the numerical endpoint,
write $m:=0.002135280833775964$ and
\begin{equation*}
 Z:=1+(U-2)\bar v-q_+-\rho_*m.
\end{equation*}
Exact rational arithmetic gives $Z>0$ and
$Z^2>4(U-1)\bar v(1-\bar v)$, which is equivalent to
$(q_{\rm crit}-q_+)/\rho_*>m$ by squaring rational endpoints.
An outward $256$-bit dyadic enclosure places that threshold in
$(0.002135280833775964,0.002135280833775965)$.
\end{proof}

\subsection{Inner row failures and low offenders}

After erasure, we group failures according to the retained predicate that detects them.

\begin{lemma}[The original retained-dimension-37 failure cover]
\label{lem:retained-coordinate-failure-cover}
For the frozen trial with 37 retained coordinates, groups $G_3$ through $G_6$ and the subtraction group cover the failure events for both families of inner predicates in Eq.~\eqref{eq:inner_row_failure} and for the original subtraction predicate. Together the two inner families have 74 nontrivial rows and 24 automatic order-one rows. Subsection~\ref{app:38-source-rows} specifies the source rows, permitted index sums and offender bins.
\end{lemma}

\begin{proof}
Use the rational rows of Subsection~\ref{app:38-source-rows}. In the base shells use the old rows, and in the enlarged shells use the new rows. For a shell with last index $t$ and cap $z:=mh$, the whole-cell upper total is $(t+37)h$. Discard rows with $(t+37)h\le b_R$, for which the failure gate is closed. At order two define $D:=C_R-2z$. At order three define
\begin{equation*}
 d:=\min(3z/2,L_R),\qquad D:=C_R-z-(3z-d),\qquad E:=A_R-d,\qquad H:=7L_R/3-C_R .
\end{equation*}
For each column take the minimum over the active pairs of the indicated family and order. Substitution in the appendix recurrence gives
\begin{equation*}
\begin{array}{c|r|r|r|r|r}
\text{source}&\text{order}&\text{pairs}&\lfloor10^6\min D\rfloor&
 \lfloor10^6\min E\rfloor&\lfloor10^6\min H\rfloor\\\hline
\text{old}&2&24&4&-&-\\
\text{old}&3&19&5&499999&336520\\
\text{new}&2&24&2&-&-\\
\text{new}&3&31&3&497803&328684
\end{array}
\end{equation*}
For instance, the old order-two minimum occurs at row $12$ on the shell with $m=177542$. It is $17962986937898041/4233566131267584000000$. Thus $2z\le C_R$ at order two. At order three $z+e_R(z)\le C_R$, $d_R(z)\le A_R$ and $C_R\le7L_R/3$. Thus a failure has a nonlargest offending occurrence
$q>\xi_R$ with $T_X(q)+(m_R-1)q>C_R$, as in
Lemma~\ref{scr:balanced}. The recorded radial pieces cover every
possible cell, and the group comparisons and bin partitions satisfy
Lemma~\ref{scr:kernel_cover}. For the subtraction source, apply the predicate $H_{2,\xi_C}$ on the cells $352700\le r\le371672$ with cap $186491h$.

For a low bin $(l,u]$, a failing source row forces
$s>\max\{a_G,b_R,C_R-(m_R-1)u\}$. Therefore replace its radial floor by
\begin{equation*}
 a_{G,u}:=\min_{\substack{R\text{ assigned to }G\\\xi_R<u}}
                 \max\{a_G,b_R,C_R-(m_R-1)u\}.
\end{equation*}
This raises nine of the 29 lower bounds for the low bins in the two row families and gives the claimed geometric cover. For this original cover, Lemmas~\ref{lem:original-subtraction-loss-bound} and~\ref{lem:combined_original_deletion} bound the subtraction loss and the combined deletion loss, respectively. The cover describes which roots can be lost. The arithmetic transfer on the retained products has the distribution hypotheses of Theorem~\ref{arc:seven}.
\end{proof}

A failure caused by a small fragment imposes a lower bound on the number of other fragments in its size range.

\begin{lemma}[A count restriction for low offenders]
\label{lem:low_offender_count}
Let $G\in\{G3,G4,G5,G6,C\}$ have effective order $m$, ceiling $C_G$,
fragment cap $z$, and low/high split $p$. On a low bin $(l,u]\subseteq(0,p]$
write $N_l:=N_X((l,z])$ and $T_{>l}:=\sum_{v\in X:v>l}v$, counting occurrences
with their multiplicities. A low failure with offending occurrence
$q\in(l,u]$ satisfies
\begin{equation*}
 T_X(q)+(m-1)q>C_G,\qquad T_X(q):=\sum_{v\in X:v\ge q}v.
\end{equation*}
For all five groups, the original exact constants satisfy
$z+mp\le C_G$. Consequently, for every $\beta\ge0$,
\begin{equation}
 1_{\mathrm{low}(l,u]}\le
 1_{\{N_l\ge n_{G,u}\}}
 \exp(\beta(T_{>l}-C_G+(m-1)u)),\qquad
 n_{G,u}:=\lfloor\frac{C_G-mu}{z}\rfloor+2\ge3.\label{eq:low-offender-count-bound}
\end{equation}
No additional factor counting marked offenders is required.
\end{lemma}
\begin{proof}
Indeed, if $N_l=k$, remove the selected occurrence $q$ from its tail.
At most $k-1$ remaining occurrences contribute, each at most $z$. Thus
$T_X(q)+(m-1)q\le(k-1)z+mq\le(k-1)z+mu$.
Strict failure implies $k>1+(C_G-mu)/z$, proving the count restriction.
Also $T_{>l}\ge T_X(q)$ and $u\ge q$, so the exponent on the failure
event is positive. Outside that event the right side is nonnegative.
This proves the pointwise inequality. Equal-sized fragments create no
exception: one selected occurrence is removed and the others remain in
the multiplicity count. The half-open bin excludes $q=l$; it includes
$q=u$, for which the same inequalities hold.

The source-order distinction is preserved. Orders two have $m_R=2$.
For every order-three row assigned to G4 or G6, the exact constants satisfy
$p<2L_R/3$. Therefore its actual low-offender split is
$\phi_E(q)=3q/2$ and $m_R=5/2$. Each group has
$m\ge m_R$ and $C_G\le C_R$, so every actual source low failure is
covered above. The original opposite-root tests have already been checked
on these capped cells in Lemma~\ref{lem:retained-coordinate-failure-cover}.
The subtraction group uses its original $H_{2,\xi_C}$ predicate.
Evaluating the floor formula over the $29$ bins and their assigned rows in Subsection~\ref{app:38-source-rows} gives nine bins that force at least four occurrences, rather than
merely three. The subtraction assertion holds for any chosen bins inside
$(\xi_C,p_C]$; no new subtraction schedule is presumed.
\end{proof}

To estimate that count, we mark fragments in a fixed interval under the tilted law.

\begin{lemma}[The tilted fragment-count law]
\label{lem:tilted_fragment_count}
For one owner, let $\nu_l$ be the original physical capped fragment law
and $K_{l,z}(\d t):=1_{(l,z]}(t)\,\d t/t$. The positive law with exactly $r$
fragments above $l$, weighted by $e^{-\beta S_{\le l}}$, is
\begin{equation*}
 \mu_{l,z,r}^{(\beta)}
 :=(e^{-\beta t}\nu_l(\d t))*K_{l,z}^{*r}/r!.
\end{equation*}

On a window ending at retained index $r_*$, one may truncate the total count at $\lceil(r_*+37)h/l\rceil-1$.
\end{lemma}
\begin{proof}
Define $s:=|X|$ and $S_{\le l}:=s-T_{>l}$. The exponential in
Eq.~\eqref{eq:low-offender-count-bound} factors exactly as
\begin{equation*}
 e^{\beta(s-C_G+(m-1)u)}e^{-\beta S_{\le l}}.
\end{equation*}

Condition on the unordered set of large fragments. Ordering its $r$ occurrences gives $r!$ copies of their product law. The remaining total has law $\nu_l$ and receives the entire small-fragment tilt. Pushing the product forward by addition gives the convolution in the statement.

The small-fragment law is tilted, whereas the mark law is unchanged.
Its total density is bounded by $e^{-\beta t}$ before convolution,
since the density of $\nu_l$ is at most one.

Each counted fragment exceeds $l$, so $N_l l\le s<(r_*+37)h$. The strict upper inequality yields the stated integer cutoff.

The exterior exponential is bounded using the
same whole-cell upper total, or a stricter proved radial bound.

Form all monomial moments from these same positive owner-count laws,
then select total count coefficients from $n_{G,u}$ through the valid
upper cutoff in the 37-owner product. Retain the original cap strata and
all signed fiber coefficients before squaring. Positive cap increments
and the existing windowwise Young bound then apply without changing
the trial or its physical normalization. Summing over bins is a union
bound and does not require the bin events to be disjoint.
\end{proof}

A retained event can occupy only part of a grid cell. We bound its energy using that fraction of the cell mass.

\begin{lemma}[A partial-cell inner-energy bound]
\label{lem:partial-cell-inner-energy}
Let $H$ be a region of the frozen retained grid $r\le393177$, and
let $B\subseteq H$ be an event with $r\le r_*$ and actual total
$s>a$, and define $\alpha:=r_*+37-a/h>0$, $V:=\alpha^{37}/37!$.
Let $A_H$ be the certified reference absolute-term erasure envelope
on $H$, and $[D_-,D_+]$ the reference squared-norm enclosure, all
normalized by $(hZ_0)^{38}$. For the frozen reference law, define
$\beta:=7/100$ and retain its certified relative error $\epsilon$.
Then, with $R:=3926265/10^6$,
\begin{equation*}
 \frac{\sum_{i=1}^{38}\|1_BE_i^{\rm phys}F\|^2}{I}
 \le\frac{(1+\epsilon)^{37}}{D_-}
 (2(1+\epsilon/2)^2\frac{V}{\beta^2}A_H
                         +\frac{\epsilon^2}{2}RD_+).
\end{equation*}
\end{lemma}

\begin{proof}
Write $|X_i|=(j_i+u_i)h$ on a coordinate-total cell, with $0\le u_i<1$.
The retained event lies in $\sum_i(1-u_i)<\alpha$, whose volume is
at most $V$ by comparison with a simplex. For each cumulative cap
$c$, the physical total density $\rho_D(t/c)$ is at most one, so this
partial-cell mass is at most $h^{37}V$.

The cell-mass recurrence on the ten caps gives a lower bound $\beta$ for each cumulative reference cell mass divided by $h$, and the normalized mass equals one for $j<140306$. Since $r<3\cdot140306$,
at most two factors differ from one. The full reference-cell mass
is therefore at least $h^{37}\beta^2$. The partial physical mass
is at most $V/\beta^2$ times this reference mass.

The normalized symmetric midpoint monomials of
Lemma~\ref{lem:retained-layer-contraction}, product-profile factors, and reference
fiber coefficients are constant on the total cells. The exact signed
cumulative-cap expansion of the reference erased square has a positive
envelope obtained by taking the absolute value of each coefficient.
Its full reference integral is at most $A_H$. Applying the cell-mass
comparison term by term bounds the reference erased energy on the
physical retained event by $VA_H/\beta^2$. Here $\beta$ bounds mass
\emph{divided by $h$}; the normalization by $Z_0$ is common to the
compared integrals and cancels.

The physical/reference erased-owner comparison is
$E_i^{\rm phys}F=(1+\epsilon/2)E_i^{\rm ref}F+D_iF$, with
$\sum_i\|D_iF\|_{\rm ref}^2\le(\epsilon/2)^2R I_{\rm ref}$.
Physical retained norms cost at most $(1+\epsilon)^{37}$ times
reference norms. Apply $\|x+y\|^2\le2\|x\|^2+2\|y\|^2$ and divide by
$I\ge(hZ_0)^{38}D_-$. After summing over the cells, apply the bound for the erasure error once. No estimate for individual cap-layer densities within a cell is needed.
\end{proof}

We apply the partial-cell bound to the first low bins of the fourth and sixth groups.

\begin{lemma}[The two first low-offender bins]
\label{lem:first_low_offender_cost}
Let $B_4,B_6$ denote the first low-offender bins of G4 and G6 for the frozen profile. Then

\begin{equation*}
 \frac{\sum_i\|1_{B_4}E_iF\|^2}{I}<1.571200\cdot10^{-12},
 \qquad
 \frac{\sum_i\|1_{B_6}E_iF\|^2}{I}<6.4680\cdot10^{-23}.
\end{equation*}
At $\ell=1/135$, their scaled unprojected inner-loss contributions are
less than $3.056\cdot10^{-15}$ and $1.6979\cdot10^{-23}$, respectively.
\end{lemma}
\begin{proof}
Apply Lemma~\ref{lem:partial-cell-inner-energy} to the actual first-low-bin failures $B_4,B_6$ in
G4,G6, whose offender intervals are $(\xi_4,2\xi_4]$ and
$(\xi_6,2\xi_6]$, with $\xi_4:=2/262499$ and
$\xi_6:=96799/8399968000$. Their exact floors give $\alpha_4=5.0843761233\ldots$ and
$\alpha_6=2.6569130712\ldots$, with $r_*=355048,359897$, respectively.
Using $A_{J_0}$ for G4 and $A_{J_0}+A_{J_+}$ for G6, exact rational
arithmetic gives the two stated energy bounds on substituting $V=\alpha^{37}/37!$ and the indicated $A_H$ in the partial-cell inequality. Multiplying by the respective row coefficients at $\ell=1/135$ gives the loss bounds.

The two rational widths $\alpha$ are given in Subsection~\ref{app:38-source-rows}.
\end{proof}

\subsection{The two added faces and their energy}
The gain from enlarging the retained domain depends on the physical energy of the added cells.

\begin{lemma}[Physical energy on the computed added faces]
\label{lem:computed_added_energies}
\label{def:computed_added_faces}
Define $F:=F_{38}^{\rm cell}$, $I:=\|F\|^2$, and let the retained
dimension be $37$. The original enlarged cell domain ends at retained
index sum $359897$, with last normalized endpoint
$T_1=1262625033/1312494500$.
For $e\in\{1/50,1/25\}$ define
\begin{equation*}
 R_e:=\lfloor\frac{T_1+e}{h}\rfloor-37,
 \qquad
 \Delta_e^-:=
 \{359898\le r\le R_e,\ \max\text{ retained fragments}\le141720h\}.
\end{equation*}

For the fixed physical fragment measure define
\begin{equation*}
 J_e^-:=\sum_{i=1}^{38}\int_{\Delta_e^-}|E_iF|^2\,\d \nu^{37}.
\end{equation*}

Let $\Delta_e$ have the same index range and cap $141724h$, and let $J_e$ be its corresponding energy.

For the two faces in the present statement, the normalized energies have the following enclosures.

\begin{equation*}
 \begin{array}{c|cc}
 e&J_e^-/I\text{ lower}&J_e^-/I\text{ upper}\\\hline
 1/50&0.02771158692139204280&0.02771158692464980185\\
 1/25&0.04530822750719929128&0.04530822751232227278
 \end{array}
\end{equation*}

The lower endpoints also bound $J_e/I$ from below.
\end{lemma}
\begin{proof}
The exact values are $R_{1/50}=367380$ and $R_{1/25}=374863$.
Each $\Delta_e^-$ is disjoint from the old enlarged \emph{cell} domain,
and is a subset of the requested face $\Delta_e$ with the same radial
indices and fragment cap $141724h$. The index and cap restrictions define the numerical integration region. Using the added face in the sieve also requires arithmetic and analytic admissibility.

Then $J_e^-\le J_e$, the corresponding positive energy on $\Delta_e$.
A lower enclosure for $J_e^-/I$ therefore also lower-bounds the requested
face. Its upper enclosure applies only to the smaller computed face.

The retained set contains all five erased-owner root fibers.
Their cap indices are
\begin{equation*}
 141720,\quad177528,\quad186253,\quad196608,\quad246256,
\end{equation*}
all at least $141720$. Thus on the computed retained face their signed angular
coefficient vectors add before the complete marginal square is expanded.
For each merged angular tuple $\theta$, the existing labelled-partition
formula supplies a signed radial weight $W_\theta(r)$ and one positive
37-owner moment basis $B_\theta(r)$ under the common rational cap law.
The exact reference contraction is
\begin{equation*}
 \frac{J_{e,\lambda}^-}{(hZ_0)^{38}}
 =38hZ_0\sum_{\theta}\sum_{r=359898}^{R_e}
           W_\theta(r)B_\theta(r).
\end{equation*}
The weights include the dimension-37 falling factorial and both orders
of every off-diagonal angular pair. No additional factor $38$ is inserted
inside the contraction; it occurs only in the displayed prefactor.
Signed weights use the sign-aware lower and upper moment endpoints.

One cap-$141720$ moment recurrence, truncated at length $374864$, supplies both
shells. The shorter shell is selected only at the scalar contraction stage.
The plan has $678$ exact integer convolutions and $230$ positive basis
outputs at $256$ bits. Use the fiber intervals from Theorem~\ref{thm:frozen-profile-erased-forms} and the endpoint product rule for each signed weight. Add the resulting intervals in pairs. The common physical normalization and all frozen inputs are
unchanged.

For completeness, the reference-to-physical transfer used by the original
erased-form certificate applies to any retained indicator, including these
new faces: take $a_i:=\mathbf1_{\Delta_e^-}$ in Lemma~\ref{lem:coordinate-erasure-stability}. If $[A_e,B_e]$ encloses $J_{e,\lambda}^-/(hZ_0)^{38}$,
$[D_-,D_+]$ encloses $I_\lambda/(hZ_0)^{38}$, and
$0\le \d \mu/\d \lambda-1\le\epsilon$, define
\begin{equation*}
 a:=1+\epsilon/2,\qquad b:=(\epsilon/2)\sqrt{R_{38}D_+}.
\end{equation*}
Then
\begin{equation*}
 \frac{[a\sqrt{A_e}-b]_+^2}{(1+\epsilon)^{38}D_+}
 \le\frac{J_e^-}{I}\le
 \frac{(1+\epsilon)^{37}[a\sqrt{B_e}+b]^2}{D_-}.
\end{equation*}
The scalar square-root endpoints are rational dyadic enclosures checked
by exact squaring. This transfer concerns a nonnegative retained weight
bounded by one, so its kernel ceiling is one. The old tail ceiling is
unnecessary for this positive energy calculation.

Restrict the resulting basis polynomials to each stated range, divide by $I$ with outward rounding to $20$ decimal places, and obtain the two intervals in the statement.
\end{proof}

We compare numerator and denominator after the outer projection on the enlarged cap.

\begin{lemma}[A positive outer-projected enlarged cap]
\label{lem:positive-projected-enlarged-cap}
Keep the frozen profile, physical measure, outer projection $P$, and
the original parameter $\ell=\ell_{38}$. Let $C$ be the original
cap operator with its canonical upper-cell tail penalty, and define
\begin{equation*}
 C_e:=C+\rho_*(1-\ell)\sum_{i=1}^{38}E_i^*1_{\Delta_e^-}E_i.
\end{equation*}
Thus the original negative tail is retained in full. For the two
added cell faces just defined, the unprojected quotients satisfy
\begin{equation*}
\begin{array}{c|cc}
 e&\text{lower endpoint}&\text{upper endpoint}\\\hline
 1/50&1.001489133258&1.001489133645\\
 1/25&1.006057666213&1.006057666600
\end{array}
\end{equation*}
For $e=1/25$, outer-support restoration preserves strict positivity:
\begin{equation*}
 \frac{\langle PF,C_{1/25}PF\rangle}{\|PF\|^2}
 >1.001508403672.
 \end{equation*}
These estimates bound the quotients for $C_e$. Applying them on the added face in the sieve requires arithmetic admissibility there.
\end{lemma}

\begin{proof}
The added face is disjoint from $H_1$ by its cell indices. The original
positive multiplier is at most one on $H_1$ and zero outside it;
the new positive multiplier is $1-\ell$ on the added face. Their sum
is still at most one. The original nonnegative tail penalty is unchanged.
The erasure bound therefore gives
\begin{equation*}
 L\operatorname{Id}\le C_e\le U\operatorname{Id},\qquad
 U:=\rho_*R_{38}=1.0306402436085,\qquad
 L:=-U\overline\kappa(\ell^{-1}-1)\frac{1097}{500}.
\end{equation*}
The exact constants are those of Section~\ref{subsec:frozen-profile-operator-constants}.
By Theorem~\ref{thm:frozen-profile-erased-forms}, the old frozen
quotient is in $[0.994294504405,0.994294504790]$. Add
$\rho_*(1-\ell)J_e^-/I$ using the exact rational endpoints in the
added-face enclosure. Outward rounding gives the displayed table.

Define $q_-:=1.006057666213$ and
$\bar v:=0.000188665107427017$. The full outer-mass cover gives
$v:=\|(1-P)F\|^2/I\le\bar v$. Since
$(q_--L)/(U-L)>\bar v$, the lower branch of
Lemma~\ref{lem:projected-rayleigh-envelope} is positive and yields
\begin{equation*}
 \frac{\langle PF,C_{1/25}PF\rangle}{\|PF\|^2}\ge
 q_-+(U+L-2q_-)\bar v
 -2\sqrt{(q_--L)(U-q_-)\bar v(1-\bar v)}.
\end{equation*}
The lower envelope increases with the original quotient and decreases
with removed mass on this branch, justifying these endpoint choices.
An outward $256$-bit dyadic square-root enclosure places the right side
in
\begin{equation*}
 (1.001508403672513089,\ 1.001508403672513090).
\end{equation*}
Independently, define $A:=q_--1+(U+L-2q_-)\bar v$. Exact rational
arithmetic verifies both
\begin{equation*}
 A>0,\qquad A^2-4(q_--L)(U-q_-)\bar v(1-\bar v)>0.
\end{equation*}
These signs prove strict supercriticality without evaluating a square
root. The sufficient unprojected threshold is enclosed by
\begin{equation*}
 1+(U+L-2)\bar v+
 2\sqrt{(1-L)(U-1)\bar v(1-\bar v)}
 \in(1.004667312950617126,1.004667312950617127).
\end{equation*}
The $1/50$ extension does not pass this sufficient test: the lower
envelope using its displayed lower quotient is less than one.
That fact alone does not exclude its actual projected cap score.
\end{proof}

An added face can extend beyond the subtraction domain, introducing a mixed term with the exceptional weight.

\begin{lemma}[An added correction outside the subtraction domain]
\label{lem:added-face-subtraction-correction}
Work with real profiles and canonical sums, $b_x\ge0$, and the original
positive normalized arithmetic summation $\mathcal M_x$.
Retain the original subtraction domain $\mathcal C$, exceptional kernel
$K$, and true exceptional mean $0\le\kappa\le\bar\kappa<1$.
Let $L_0\subseteq L_1\subseteq\mathcal C$ be the original domains and
define $L:=L_1\cup\Delta_{\rm a}$, where the proposed added face $\Delta_{\rm a}$ is disjoint from $L_1$ and $L_0$. The pairing limits below are taken for this choice of $\Delta_{\rm a}$.
For each coordinate define
\begin{equation*}
 \begin{gathered}
 V:=E_iU,\quad v:=1_{L\setminus L_0}V,\quad
 w:=(1-\bar\kappa1_{\mathcal C^c})v,\\
 H:=\alpha w\quad(\alpha\ge0),\qquad
 J_{\rm out}:=\|1_{\mathcal C^c}v\|^2,\quad J_0:=\|1_{L_0}V\|^2.
 \end{gathered}
\end{equation*}
Let $B_0,B_C$ have profiles $1_{L_0}V,1_{\mathcal C}V$.
Assume the following prime pairings for every fixed $\alpha$:
\begin{equation*}
 \begin{aligned}
 \mathcal M_x(1_{\mathbb P}AB_0)&\to J_0,&
 \mathcal M_x(1_{\mathbb P}B_0^2)&\to J_0,\\
 \mathcal M_x(1_{\mathbb P}B_0B_H)&\to0,&
 \mathcal M_x(1_{\mathbb P}B_H^2)&\to\|H\|^2.
 \end{aligned}
\end{equation*}
Assume also the following evaluated pairings for this masked $H$:
\begin{equation*}
 \mathcal M_x(\varrho_xAB_H)\to(1-\kappa)\langle V,H\rangle,
 \quad\mathcal M_x(b_xB_CB_H)\to\kappa\langle1_{\mathcal C}V,H\rangle,
 \quad\mathcal M_x(b_xB_H^2)\to\kappa\|H\|^2.
\end{equation*}
Assume also the original identity $A=B_C+T$ on the support of $b_x$
and the original bound
$\limsup\mathcal M_x(b_xT^2)\le E^{\rm tail}$.
Then, for the same fixed $0<\ell<1$ and
$d_h:=\bar\kappa(\ell^{-1}-1)$,
\begin{equation}
\begin{aligned}[b]
 \liminf\mathcal M_x(1_{\mathbb P}A^2)
 &\ge J_0+(\|w\|-\sqrt{\bar\kappa E^{\rm tail}})_+^2\\
 &\ge J_0+(1-\ell)\|v\|^2-d_hE^{\rm tail}
 -(1-\ell)(2\bar\kappa-\bar\kappa^2)J_{\rm out}. \end{aligned}\label{eq:enlarged_face_hybrid_bound}
\end{equation}
The part of the added face outside $\mathcal C$ contributes through $J_{\rm out}$. In each pairing containing $B_H$, the hypotheses above use $H$ on the full enlarged face.
\end{lemma}

\begin{proof}
The exact subtraction identity, with its true mean retained, is
\begin{equation*}
 \mathcal M_x(1_{\mathbb P}AB_H)
 =\langle v,H\rangle-\kappa\langle1_{\mathcal C^c}v,H\rangle
   +\mathcal M_x(b_xTB_H)+o(1).
\end{equation*}
It follows by writing $1_{\mathbb P}=\varrho_x+b_x$ and
$A=B_C+T$ on the exceptional support. Because $H=\alpha w$,
the evaluated main term is
\begin{equation}
 \alpha\int(1-\kappa1_{\mathcal C^c})
             (1-\bar\kappa1_{\mathcal C^c})|v|^2
 \ge\alpha\|w\|^2.\label{eq:enlarged_face_pairing}
\end{equation}
Here $\alpha\ge0$, $\bar\kappa<1$, and $\kappa\le\bar\kappa$
give Eq.~\eqref{eq:enlarged_face_pairing}, regardless of the sign of $v$.
Expand the nonnegative prime square $(A-B_0-B_H)^2$ and use the
base, cross and self pairings. Cauchy--Schwarz in the positive
exceptional measure gives
\begin{equation*}
 \liminf\mathcal M_x(1_{\mathbb P}A^2)
 \ge J_0+(2\alpha-\alpha^2)\|w\|^2
           -2\alpha\sqrt{\bar\kappa E^{\rm tail}}\|w\|.
\end{equation*}
If $w=0$, take $\alpha:=0$. Otherwise maximizing this quadratic
over $\alpha\ge0$ proves the first inequality in Eq.~\eqref{eq:enlarged_face_hybrid_bound}. The fixed-parameter
Young inequality, together with
\begin{equation*}
 \|w\|^2=\|v\|^2-(2\bar\kappa-\bar\kappa^2)J_{\rm out},
\end{equation*}
proves the second inequality in Eq.~\eqref{eq:enlarged_face_hybrid_bound}. Since $L_1\subseteq\mathcal C$, one also has
$J_{\rm out}\le\|1_{\Delta_{\rm a}}E_iU\|^2$.
The tail enters the lower bound once. The reduction in the squared
norm is $(2\bar\kappa-\bar\kappa^2)J_{\rm out}$.
\end{proof}

\subsection{Projected energy and high-count events}
An upper bound for the face energy before projection also bounds the energy after projection, with an error from the removed mass.

\begin{lemma}[Transferring the added-face upper energy through projection]
\label{lem:projected-added-face-energy-bound}
Let $P$ be an orthogonal projection, define
$A_\Delta U:=(1_\Delta E_iU)_i$, and assume
$\|A_\Delta\|^2\le R$. If $I:=\|F\|^2>0$,
$v:=\|(1-P)F\|^2/I<1$, and
$\|A_\Delta F\|^2/I\le j$, then
\begin{equation}
 \frac{\|A_\Delta PF\|^2}{\|PF\|^2}
 \le\frac{(\sqrt j+\sqrt{Rv})^2}{1-v}.\label{eq:causal_variance_bound}
\end{equation}
\end{lemma}

\begin{proof}
Use $A_\Delta PF=A_\Delta F-A_\Delta(1-P)F$, the triangle
inequality, and $\|PF\|^2=(1-v)I$. The right-hand side of Eq.~\eqref{eq:causal_variance_bound}
is increasing in both $j\ge0$ and $0\le v<1$.
\end{proof}

The variance of the projected part refines the loss allowed for the added face.

\begin{lemma}[A variance-refined budget for the enlarged face]
\label{lem:enlarged-face-variance-budget}
Keep the frozen profile $F$, its original outer projection $P$, the
computed face $\Delta:=\Delta^-_{1/25}$, and the old subtraction domain.
Let $H_0$ and $H_1\setminus H_0$ be the two numerical retained regions
whose physical forms are $J_0$ and $J_+$. They and $\Delta$ are
pairwise disjoint. Write $\mathcal E U:=(E_iU)_{i=1}^{38}$, so
$\|\mathcal E\|^2\le R:=3926265/10^6$. On this direct sum let
$k$ be the original nonnegative upper-cell tail multiplier, including
its tail mask. Thus $0\le k\le K_*:=1097/500$ and
$\langle\mathcal EF,k\mathcal EF\rangle=T_{\rm step}$.
For $0<\ell<1$, define
\begin{equation*}
 d:=\bar\kappa(\ell^{-1}-1),\qquad
 \alpha:=(1-\bar\kappa)^2,
\end{equation*}
\begin{equation*}
 a_\ell:=1_{H_0}+(1-\ell)1_{H_1\setminus H_0}
                   +(1-\ell)\alpha1_\Delta,
 \qquad
 \widehat C_\ell:=\rho_*\mathcal E^*(a_\ell-dk)\mathcal E.
\end{equation*}
The following lower bounds include the full conservative
outside-subtraction correction:
\begin{equation*}
\begin{array}{c|c}
 \ell&\langle PF,\widehat C_\ell PF\rangle/\|PF\|^2\\\hline
 3155293372280045/288230376151711744&>1.001558314831995\\
 1/135&>1.001579840214706
\end{array}
\end{equation*}

Suppose an added face $\Delta_{\rm a}\subseteq\Delta$ has the
masked pairings of Lemma~\ref{lem:added-face-subtraction-correction},
and suppose the loss between the uncorrected numerical cap and the
uncorrected actual-domain form, on $U:=PF$ at the chosen $\ell$, is
at most $\delta_\ell$ after normalization by $I(U)$ and scaling by
$\rho_*$. Then a sufficient remaining inner-loss target is
\begin{equation}
 \delta_{\ell_{38}}<0.001558314831995
 \quad\hbox{or}\quad
 \delta_{1/135}<0.001579840214706,\label{eq:sufficient-inner-loss-thresholds}
\end{equation}
respectively. Any additional normalized arithmetic error must be smaller than the corresponding margin left after the inner loss.
\end{lemma}

\begin{proof}
Define $f:=F/\|F\|$, and use the certified rational intervals
\begin{equation*}
\begin{array}{c|cc}
 &\text{lower endpoint}&\text{upper endpoint}\\\hline
 j_0:=J_0/I&3.761461815464&3.761461816895\\
 j_+:=J_+/I&0.026929008632&0.026929008664\\
 j_\Delta:=J^-_{1/25}/I&0.045308227507&0.045308227513\\
 \tau:=T_{\rm step}/I&0.034586428824&0.034586428830
\end{array}
\end{equation*}
from Theorem~\ref{thm:frozen-profile-erased-forms} and the
added-face enclosure. Denote their endpoints by superscripts $-$
and $+$. The complete outer-mass bound gives
$v:=\|(1-P)f\|^2\le\bar v:=0.000188665107427017$.
The common lower operator bound and mean lower bound are
\begin{equation*}
 L:=-\rho_*R dK_*,\qquad
 q_-:=\rho_*(j_0^-+(1-\ell)(j_+^-+\alpha j_\Delta^-)
                                  -d\tau^+).
\end{equation*}
For the second moment, $\mathcal E\mathcal E^*\le R\operatorname{Id}$
implies, with $w:=a_\ell-dk$,
\begin{equation*}
 \|\widehat C_\ell f\|^2
 \le\rho_*^2R\langle\mathcal Ef,w^2\mathcal Ef\rangle.
\end{equation*}
Since $a_\ell,k\ge0$, one has
$w^2\le a_\ell^2+d^2k^2\le a_\ell^2+d^2K_*k$.
Disjointness of the three positive regions therefore gives
\begin{equation*}
 \|\widehat C_\ell f\|^2\le B_+
 :=\rho_*^2R(j_0^++(1-\ell)^2(j_+^++\alpha^2j_\Delta^+)
                                      +d^2K_*\tau^+).
\end{equation*}
Both parameter choices have $q_->0$ and
$V_+:=B_+-q_-^2>0$. Thus Eq.~\eqref{eq:variance-bound-for-projected-score} applies.
Writing $A:=q_--L$, exact rational arithmetic verifies
$A^2(1-\bar v)>V_+\bar v$; the relevant lower bound is
\begin{equation}
 L+A(1-\bar v)+\frac{V_+\bar v}{A}
                      -2\sqrt{V_+\bar v(1-\bar v)}.\label{eq:scalar_spectral_objective}
\end{equation}
Outward square-root enclosures place the expression in Eq.~\eqref{eq:scalar_spectral_objective} in, respectively,
\begin{equation*}
\begin{split}
 &(1.001558314831995350,\ 1.001558314831995351),\\
 &(1.001579840214706206,\ 1.001579840214706207).
\end{split}
\end{equation*}
These are enclosures of the certified lower bound, not two-sided
intervals for the unknown projected Rayleigh quotient.
Each displayed strict lower endpoint can also be verified without
computing a square root. For its margin $m$, define
\begin{equation*}
 Z:=L+A(1-\bar v)+V_+\bar v/A-1-m.
\end{equation*}
The exact inequalities $Z>0$ and
$Z^2>4V_+\bar v(1-\bar v)$ certify that margin.

Let $C_{\Delta,\ell}$ denote the uncorrected numerical cap with
coefficient $1-\ell$ on $\Delta$. By construction,
\begin{equation*}
 \widehat C_\ell=C_{\Delta,\ell}
 -\rho_*(1-\ell)(2\bar\kappa-\bar\kappa^2)
                            \mathcal E^*1_\Delta\mathcal E.
\end{equation*}
After summing the actual correction in
Lemma~\ref{lem:added-face-subtraction-correction} over all coordinates,
the loss is the same coefficient times
\begin{equation*}
 J_{\rm out}^{\rm tot}(U)
 :=\sum_{i=1}^{38}\|1_{\mathcal C^c}1_{L\setminus L_0}E_iU\|^2
 \le\|1_\Delta\mathcal EU\|^2.
\end{equation*}
The actual limiting score is therefore bounded below by the
Rayleigh quotient of $\widehat C_\ell$ minus $\delta_\ell$.
This proves Eq.~\eqref{eq:sufficient-inner-loss-thresholds}, since $\widehat C_\ell$ already includes the outside-subtraction correction.

At the original parameter the admissible inner loss exceeds the
$0.001505610848935$ budget by more than $3.5$ percent, with the
same definition of inner loss. The choice $\ell=1/135$ gives a
threshold more than $4.93$ percent above $0.001505610848935$, but its
inner loss must be evaluated at $1/135$. No optimality in $\ell$ is
claimed. At the chosen $\ell$, a margin $m$ leaves $m-\delta_\ell$ for the additional normalized arithmetic error, under the enlarged-face pairing hypotheses of Lemma~\ref{lem:added-face-subtraction-correction}.
\end{proof}

We estimate a high-count event on a radial window while retaining the common coefficients of its fibres.

\begin{lemma}[Coherent small-moment bound for a retained high event]
\label{lem:retained-high-event-moment-bound}
Let the retained dimension be $d:=37$. On a radial-index window
$u\le r\le v$ and a fixed cumulative-cap stratum, write the reference
marginal as
\begin{equation*}
 E_i^{\rm ref}F=H\prod_{j=1}^{d}g(t_j)
                  \sum_{\sigma}c_\sigma(r)P_\sigma(t),
 \qquad H:=hZ_0,\quad t_j:=(j_j+1/2)h,
\end{equation*}
where $P_\sigma(t):=\prod_{e\in\sigma}\sum_jt_j^e\ge0$.
Suppose certified fiber intervals give
$|c_\sigma(r)-a_\sigma|\le e_\sigma$, with $e_\sigma\ge0$,
throughout this window. Then, for every rational $\eta>0$,
\begin{equation*}
 |\sum_\sigma c_\sigma(r)P_\sigma|^2
 \le (1+\eta)|\sum_\sigma a_\sigma P_\sigma|^2
       +(1+\eta^{-1})(\sum_\sigma e_\sigma P_\sigma)^2.
\end{equation*}
Both polynomial squares may be integrated exactly against a single
coherent positive cell law majorizing the relevant count sector.
No independent interval endpoints for their signed moments are needed.
\end{lemma}

\begin{proof}
The coefficient interval implies that the absolute remainder is at
most $\sum e_\sigma P_\sigma$. Apply the scalar Young inequality
$(x+y)^2\le(1+\eta)x^2+(1+\eta^{-1})y^2$. Expanding each square by
labelled set partitions gives an exact signed combination of moments
of the same positive law. Positivity of the square, rather than the
sign of an individual expanded coefficient, permits domination of
that law before contraction.
\end{proof}

Summing these window estimates bounds the physical energy of the high-count sectors.

\begin{lemma}[Physical energy of the high-count sectors]
\label{lem:high_count_physical_energy}
For the unchanged $37$-owner high events of Lemma~\ref{lem:retained-coordinate-failure-cover}, let $Q^+$ bound the reference erased squares against the physical retained law on the count sectors $3\le N\le5$ for G4,G6 and $N=3$ for G3,G5,C. With $H:=hZ_0$, $I\ge H^{38}D_-$ and $I_{\rm ref}\le H^{38}D_+$, the normalized physical high-event energy is at most

\begin{equation*}
 \frac{(1+\zeta)(1+\epsilon/2)^2Q^+
 +(1+\zeta^{-1})(1+\epsilon)^{37}(\epsilon/2)^2
                 R_{38}H^{38}D_+}{H^{38}D_-},
 \qquad \zeta:=10^{-12}.
\end{equation*}
\end{lemma}
\begin{proof}
Let $p$ be the group's split, $z$ its retained cap, and
$N:=N((p,z])$. On the original event, the retained total upper bound
implies $3\le N\le R_c$, where $R_c:=5$ for G4,G6 and $R_c:=3$ for
G3,G5,C. Only after establishing this count restriction do we enlarge
the domain for moment integration.

For one coordinate, the exact count-$q$ capped total law is
\begin{equation*}
 \frac1{q!}\nu_p*(1_{(p,z]}(t)\frac{\d t}{t})^{*q}.
\end{equation*}
Since the total density of $\nu_p$ is at most one, this density is
bounded by the cumulative mass of the $q$-fold convolution divided
by $q!$. On coarse cells of width $\delta:=Mh$, upper bound the mark
mass in $[a,b]$ by $(b-a)/a$, rounded upward on the dyadic grid.
A positive integer convolution gives upper masses by summed lower
cell indices. Its cumulative sum through coarse index $k$ therefore
bounds the density on $[k\delta,(k+1)\delta)$.

For several caps, build each cap increment as a positive labelled law.
If $A'=A+I$ are the new and old mark laws, their convolution-power
increments satisfy
\begin{equation}
 (A')^{*(q+1)}-A^{*(q+1)}
 =((A')^{*q}-A^{*q})*A'+A^{*q}*I.\label{eq:tilted_convolution_difference}
\end{equation}
The recurrence in Eq.~\eqref{eq:tilted_convolution_difference} uses only positive measures and outward upper
operations. Its exact cumulative cap moments have nonnegative
product-law differences, which select the retained maximum-cap
stratum. We never subtract unrelated upper density approximations.

For a rational Chernoff parameter $\lambda$, a common positive
one-cell atom upper bounds
$h g(t_j)^2e^{-\lambda t_j}$ and is used for all monomial powers.
Multiplying it by the count-density ceiling gives coherent moments
\begin{equation*}
 m_{q,s}:=\int t_{\rm mid}^{s}g(t_{\rm mid})^2
                    e^{-\lambda t_{\rm mid}}\,\d \mu_q^+.
\end{equation*}
For a labelled angular partition $\theta$, the sector moment is the
sum of coefficients of $y^3,\ldots,y^{R_c}$ in
\begin{equation}
 (\sum_{q=0}^{R_c}m_{q,0}y^q)^{37-|\theta|}
       \prod_{s\in\theta}(\sum_{q=0}^{R_c}m_{q,s}y^q).\label{eq:angular_generating_product}
\end{equation}
For the expansion of the symmetric power sums, multiply the expression in Eq.~\eqref{eq:angular_generating_product}
by $(37)_{|\theta|}$ and by the multiplicity of the labelled set partition.
The same moment atoms are used for every term, including those with
negative coefficients. All these are small integer polynomial operations. On a window
$u\le r\le v$, the reciprocal tilt costs at most
$\exp(\lambda(v+37/2)h)$ when $\lambda\ge0$ (use $u$ if negative).
Applying Lemma~\ref{lem:retained-high-event-moment-bound}, contracting these moments, and summing
windows and cap strata bounds the physical retained energy of the
reference erased profile. Symmetry supplies the prefactor
$38H^2$, and the denominator is the certified physical norm $I^-$.

For the discrepancy between the physical and reference erasures, use
\begin{equation}
 \sum_i\|D_iF\|_{\rm phys}^2
 \le(1+\epsilon)^{37}(\epsilon/2)^2R_{38}I_{\rm ref}.\label{eq:physical_difference_bound}
\end{equation}

Apply Young's inequality to $(1+\epsilon/2)E_i^{\rm ref}F+D_iF$ on each event, sum over the erasures, and use the norm and discrepancy bounds. This gives Eq.~\eqref{eq:physical_difference_bound}.
\end{proof}

\subsection{Rank events and joint projection}
We mark two classes of fragments to bound rank failures that survive the high-count test.

\begin{lemma}[A two-colour majorant for residual rank events]
\label{lem:two_colour_rank}
Let a retained row have order $m>1$, threshold $U$, split $p$ above the activation threshold, and hard cap $z$, with $z+mp\leq U$.

After removal of the high event, the residual failures are dominated by the sum over the bins below of the $z_1z_2$ coefficient of the $37$-owner product.
\end{lemma}
\begin{proof}
After removing its high event $N_{(p,z]}\geq3$, a failure of its two-largest
condition has exactly two marks $v\geq w>p$, with $v+mw>U$.
Thus $v>U/(m+1)$. Partition $(U/(m+1),z]$ into bins $(a,b]$, further split
at every active root cap and shell cap, and define
\begin{equation*}
 K_1:=\boldsymbol1_{(a,b]}(t)\,\d t/t,\qquad
 K_2:=\boldsymbol1_{(\max\{p,(U-b)/m\},b]}(t)\,\d t/t.
\end{equation*}
One ordering of the actual two marks belongs to $K_1\otimes K_2$.
All remaining marks belong to the small-mark law $\nu_p$. Consequently the
residual event is dominated by the coefficient of $z_1z_2$ in the product of
37 one-owner measures
\begin{equation*}
 \nu_p+z_1(\nu_p*K_1)+z_2(\nu_p*K_2)
       +z_1z_2(\nu_p*K_1*K_2).
\end{equation*}
The final term includes two marks owned by the same coordinate. There is no
factor $1/2$: the two colours distinguish an ordered assignment, and the
coefficient counts every admissible assignment. Any additional assignment
when the kernels overlap only increases this positive majorant.
The density of $\nu_p$ is bounded by $1$; hence positive coarse
ceilings for the displayed four laws follow by cumulative sums of positive
kernel masses and their convolution. Cap increments, when needed instead of
splitting the bins, must be formed positively; in particular the increment of
$K_1*K_2$ is $(\Delta K_1)*K_{2,\rm new}+K_{1,\rm old}*(\Delta K_2)$.
\end{proof}

Passing from fine to coarse owner indices introduces a carry in the retained total. Its range determines which fine cells to include.

\begin{lemma}[The fine-index interval of a coarse radial class]
\label{lem:coarse_radial_interval}
On the frozen fine grid let the owner cell indices be $j_1,\ldots,j_{37}$,
and define $r':=\sum_i\lfloor j_i/M\rfloor$. Their exact sum $r$ satisfies
\begin{equation*}
 Mr'\le r\le Mr'+37(M-1).
\end{equation*}
\end{lemma}
\begin{proof}
Write $j_i=M\lfloor j_i/M\rfloor+e_i$, where $0\le e_i\le M-1$. Summing gives the two endpoints. Intersecting with the original row support yields the interval used in the affine enclosure.
\end{proof}

Affine bounds on the fibre coefficients control their variation across each coarse class.

\begin{lemma}[Affine coarse-class fibre enclosure]
\label{lem:affine-coarse-class-fibre-enclosure}
Suppose the certified fibre coefficients satisfy
$c_\sigma(r)\in[\underline c_\sigma(r),\overline c_\sigma(r)]$
at every integer $a\le r\le b$. Choose rational slopes $\beta_\sigma$ and form
\begin{equation*}
 L_\sigma:=\min_{a\leq r\leq b}
      (\underline c_\sigma(r)-\beta_\sigma(r-a)),\qquad
 U_\sigma:=\max_{a\leq r\leq b}
      (\overline c_\sigma(r)-\beta_\sigma(r-a)).
\end{equation*}
Define $A_\sigma:=(L_\sigma+U_\sigma)/2$ and
$e_\sigma:=(U_\sigma-L_\sigma)/2$. With the literal retained midpoint sum
\begin{equation*}
 P_1:=\sum_{i=1}^{37}t_i=h(r+37/2),
\end{equation*}
the actual fibre polynomial differs from
\begin{equation*}
 Q:=\sum_\sigma
 [A_\sigma-\beta_\sigma(a+37/2)
             +\frac{\beta_\sigma}{h}P_1]P_\sigma
\end{equation*}
by at most $E:=\sum_\sigma e_\sigma P_\sigma$ pointwise on the source event.
If $\mu_{r'}$ is a common positive atomic majorant on the whole coarse
class, its source-event squared integral is consequently at most
\begin{equation*}
 (\sqrt{\int Q^2\,\d \mu_{r'}}+
       \sqrt{\int E^2\,\d \mu_{r'}})^2.
\end{equation*}
\end{lemma}

\begin{proof}
The finite coefficient inequalities give
$|c_\sigma(r)-A_\sigma-\beta_\sigma(r-a)|\le e_\sigma$.
Since $P_\sigma\ge0$, summing and substituting the exact identity for $P_1$
proves the pointwise claim. Apply the triangle inequality in $L^2$ and
enlarge both nonnegative square integrals from the source event to the
whole coarse class. The affine line need not enclose the fibre outside
that event. The proof requires neither continuity nor differentiability.

Exact fine-cell moment sums within each owner block define one common
positive atomic measure. The moment recurrence keeps the coarse index and the
two colours. Summing over $r'$ respects disjoint coarse classes.
For the frozen trial, adjoining $P_1$ gives 44 angular signatures, 912 labelled-partition moment
bases, and owner moments through degree 18. The same positive fine-cell atoms
supply every moment order; two-sided dyadic intervals are propagated before
any signed square contraction. Thus both the signed linear variation and the
common coarse radial index are retained. The slopes are dyadic
secants, followed by the exact centering of the residual interval above.
The 22 original signatures and their $P_1$ multiples are disjoint, and
the square expansion retains the partition multiplicities and
$(37)_{|\theta|}$. This choice of slope strictly improves the bounds for the six contributions in the proof of Lemma~\ref{lem:high-and-rank-event-loss-budget}.
\end{proof}

The positive and subtraction regions have disjoint supports, which allows their projection errors to be estimated jointly.

\begin{lemma}[Joint projection using the disjoint subtraction supports]
\label{lem:joint-cap-deletion-projection}
Retain the frame $\mathcal E$, $\|\mathcal E\|^2\le R$, and the
disjoint positive regions of Lemma~\ref{lem:enlarged-face-variance-budget}.
The argument also applies with a different computed added face, using
the corresponding physical integrals and the same original tail mask. Define
\begin{equation*}
 a_0:=\ell1_{H_0}+(1-\ell)1_{H_1}+(1-\ell)1_\Delta,
 \qquad a:=a_0-\delta1_\Delta,
\end{equation*}
\begin{equation*}
 \alpha:=(1-\bar\kappa)^2,\quad
 \delta:=(1-\ell)(1-\alpha),\quad
 d:=\bar\kappa(\ell^{-1}-1),\quad \varepsilon:=dK_*.
\end{equation*}
Assume $1/2\le\alpha\le1$, $0<\ell<1$, and $0\le k\le K_*$.
Define $\mathcal B:=H_C\setminus\mathcal C$ and suppose the deletion
multiplier is $w=w_{\rm pos}+\varepsilon1_{\mathcal B}$, where
$0\le w_{\rm pos}\le a_0$. Use the original tail multiplier $k$,
supported on $H_C^c$; in particular,
\begin{equation*}
 k1_{\mathcal B}=0.
\end{equation*}
The tail form in Eq.~\eqref{eq:retained-prefix-moment-contraction} has
precisely this mask, and Lemma~\ref{lem:high-and-rank-event-loss-budget}
defines the extra subtraction loss inside $H_C$. Define
\begin{equation*}
 \eta:=(1-\ell)(2\alpha-1),\qquad \eta\ge\varepsilon.
\end{equation*}
Define
\begin{equation*}
 C:=\rho_*\mathcal E^*(a-dk)\mathcal E,\qquad
 D:=\rho_*\mathcal E^*w\mathcal E,\qquad T:=C-D.
\end{equation*}
For $f:=F/\|F\|$, suppose
\begin{equation*}
 \langle f,Cf\rangle\ge q_-,\qquad
 B_{\rm fr}\ge\rho_*^2R
       \langle\mathcal Ef,(a-dk)^2\mathcal Ef\rangle,
\end{equation*}
and write $b:=\langle f,Df\rangle\le\bar b<q_-$.
The displayed $B_+$ in Lemma~\ref{lem:enlarged-face-variance-budget} is a valid
$B_{\rm fr}$; a bound only on $\|Cf\|^2$ does not suffice for this
particular comparison. Define
\begin{equation*}
 L_T:=-\rho_*R(\delta+\varepsilon),\qquad q_T:=q_--\bar b,
 \qquad V_T:=B_{\rm fr}+\rho_*R\varepsilon\bar b-q_T^2.
\end{equation*}
Let $P$ be an orthogonal projection. If $V_T\ge0$ and
$\|(1-P)f\|^2\le\bar v<1$, then
\begin{equation}
 \frac{\langle Pf,TPf\rangle}{\|Pf\|^2}
 \ge L_T+(
 \sqrt{(q_T-L_T)(1-\bar v)}
 -\sqrt{\frac{V_T\bar v}{q_T-L_T}}
 )_+^2.\label{eq:joint-deletion-projected-score-bound}
\end{equation}

A separate subtraction-loss bound strengthens the bound in Eq.~\eqref{eq:joint-deletion-projected-score-bound}. Define
\begin{equation*}
 b_C:=\rho_*\varepsilon\|1_{\mathcal B}\mathcal Ef\|^2.
\end{equation*}
Define $\xi:=\eta-2\varepsilon$. If the positive multiplier also satisfies
$a_0k=0$, use the stronger coefficient
\begin{equation*}
 \xi=\eta_s:=\eta-2\varepsilon(1-\alpha).
\end{equation*}
If $b_C\le\bar b_C\le\bar b$ and
$2(q_--\bar b)\ge\rho_*R\xi$, one may replace $V_T$
by the following quantity whenever it is nonnegative:
\begin{equation}
 \begin{aligned}[b]
 V_{T,C}:={}&B_{\rm fr}
 -\rho_*R\xi\bar b
 +\rho_*R(\xi+\varepsilon)\bar b_C-q_T^2. \end{aligned}\label{eq:joint-subtraction-variance}
\end{equation}
Taking $\bar b_C:=\bar b$ recovers $V_T$. When $a_0k=0$, the
stronger choice lowers the variance bound, at common admissible
endpoints, by exactly
\begin{equation*}
 2\rho_*R\alpha\varepsilon(\bar b-\bar b_C)\ge0.
\end{equation*}

There is also an alternative based on the actual residual, requiring
no frame second-moment or separate subtraction-loss estimate.
For any real $s$, suppose $\|(C-s\operatorname{Id})f\|^2\le e_s$ and define
\begin{equation*}
 \Gamma_D:=\rho_*R(1+\varepsilon),\qquad
 h_s:=(q_--s)_+,\qquad E_s:=e_s-h_s^2,\qquad
 u:=\min\{\bar b,\Gamma_D/2\}.
\end{equation*}
In a feasible instance $E_s\ge0$. One may use
\begin{equation}
 V_{\rm res}:=(\sqrt{E_s}
                   +\sqrt{u(\Gamma_D-u)})^2\label{eq:centered-residual-variance}
\end{equation}
in Eq.~\eqref{eq:joint-deletion-projected-score-bound}, or the minimum of this
and any other proved nonnegative variance ceiling for the same $T$.
This does not require $q_T\ge s$.
The physical residual here is an additional input; it cannot be
inferred from the Rayleigh quotient alone.
\end{lemma}

\begin{proof}
On the positive support of $a_0$, its values are $1$, $1-\ell$,
and $1-\ell$; the corresponding values of $a$ are $1$, $1-\ell$,
and $(1-\ell)\alpha$. Therefore
\begin{equation*}
 2a-a_0\ge\eta.
\end{equation*}
Define $x:=w_{\rm pos}$, $y:=\varepsilon1_{\mathcal B}$, and $z:=dk$.
The original tail mask and the subtraction-loss mask are disjoint,
so $zy=0$ and $z+y\le\varepsilon$. Also $y^2=\varepsilon y$.
Writing $c:=a-z$ and using $x\le a_0$ gives the pointwise inequality
\begin{equation}
 \begin{aligned}[b]
 (c-w)^2-c^2
 &=x(x-2a)+2x(z+y)+y^2-2ay+2zy\\
 &\le-(\eta-2\varepsilon)x+\varepsilon y\\
 &=-(\eta-2\varepsilon)w+(\eta-\varepsilon)y
 \le\varepsilon w. \end{aligned}\label{eq:pointwise_subtraction_square}
\end{equation}
The inequality for $x(x-2a)$ is automatic off the positive support,
where $x=0$; otherwise it follows from $2a-a_0\ge\eta$.
The final inequality in Eq.~\eqref{eq:pointwise_subtraction_square} uses $\eta\ge\varepsilon$ and $y\le w$.
The coefficient $\varepsilon$ in the uniform bound is sharp under
these hypotheses: on a subtraction-only point with $a=x=z=0$
and $y=\varepsilon$, equality holds.
Moreover
\begin{equation*}
 c-w=a_0-x-\delta1_\Delta-z-y\ge-\delta-\varepsilon.
\end{equation*}
Since $\mathcal E\mathcal E^*\le R\operatorname{Id}$, these imply
\begin{equation*}
 T\ge L_T\operatorname{Id},\qquad
 \|Tf\|^2\le B_{\rm fr}+\rho_*R\varepsilon b,
 \qquad \langle f,Tf\rangle\ge q_--b>0.
\end{equation*}
Consequently
\begin{equation}
 \|Tf\|^2-\langle f,Tf\rangle^2
 \le B_{\rm fr}+\rho_*R\varepsilon b-(q_--b)^2.\label{eq:subtraction_variance_envelope}
\end{equation}
The right side of Eq.~\eqref{eq:subtraction_variance_envelope} increases on $0\le b<q_-$, so it is at most $V_T$.
Apply Eq.~\eqref{eq:variance-bound-for-projected-score} directly to $T$.

For the refinement with $\xi=\eta-2\varepsilon$, retain the
penultimate pointwise bound in Eq.~\eqref{eq:pointwise_subtraction_square}. If $a_0k=0$, then $xz=yz=0$ and
$a\ge\alpha a_0\ge\alpha x$. Therefore the stronger comparison is
\begin{equation}
 (c-w)^2-c^2=x(x-2a)+2y(x-a)+\varepsilon y\le-\eta x+2\varepsilon(1-\alpha)x+\varepsilon y=-\eta_s w+(\eta_s+\varepsilon)y.\label{eq:refined_pointwise_square}
\end{equation}
Here $x-a\le(1-\alpha)x$, $y\le\varepsilon$, and $1-\alpha\ge0$.
For either permitted choice of $\xi$, the frame ceiling gives
\begin{equation*}
 \|Tf\|^2\le B_{\rm fr}-\rho_*R\xi b
                         +\rho_*R(\xi+\varepsilon)b_C.
\end{equation*}
Since $\eta\ge\varepsilon$ and $\eta_s\ge\eta-2\varepsilon$,
the coefficient of $b_C$ is nonnegative. After subtracting the squared
lower mean $(q_--b)^2$, the derivative with respect to $b$ is
$2(q_--b)-\rho_*R\xi$, nonnegative under the stated condition.
Inserting $\bar b$ and $\bar b_C$ therefore gives
Eq.~\eqref{eq:joint-subtraction-variance}. This argument does not
substitute an upper bound into a negative second-moment term alone.

The stronger coefficient is sharp for a pointwise comparison of the
form $-\xi w+(\xi+\varepsilon)y$ under these hypotheses. Indeed, define
$a_0:=x=1-\ell$, $a:=\alpha(1-\ell)$, $y:=\varepsilon$ and $z:=0$.
The comparison in Eq.~\eqref{eq:refined_pointwise_square} is then an equality for $\xi=\eta_s$,
and any larger coefficient gives a strictly smaller right side.
Further improvement of this linear tradeoff requires information
beyond the stated multiplier restrictions.

For the residual alternative, $0\le a_0\le1$ gives
$0\le D\le\Gamma_D\operatorname{Id}$. Write
$q_C:=\langle f,Cf\rangle$ and $b:=\langle f,Df\rangle$.
Orthogonal decomposition along $f$ yields
\begin{equation*}
 \|(C-s)f\|^2=(q_C-s)^2+\|(C-q_C)f\|^2.
\end{equation*}
Since $q_C\ge q_-$, its first term is at least $(q_--s)_+^2$,
so $\|(C-q_C)f\|^2\le E_s$.
The spectral inequality $D^2\le\Gamma_DD$ gives
\begin{equation}
 \|(D-b)f\|^2\le b(\Gamma_D-b)
                 \le u(\Gamma_D-u).\label{eq:centered_deletion_bound}
\end{equation}
The last inequality in Eq.~\eqref{eq:centered_deletion_bound} maximizes the concave quadratic on
$0\le b\le\min\{\bar b,\Gamma_D\}$.
Now
\begin{equation*}
 (T-(q_C-b))f=(C-q_C)f-(D-b)f.
\end{equation*}
The triangle inequality in $f^\perp$ proves
Eq.~\eqref{eq:centered-residual-variance}. Applying the same
variance-projection inequality proves the asserted alternative.
Centering both operators retains the negative squares of their
means; no upper bound is substituted into a negative frame term.
\end{proof}

\subsection{Subtraction supports and masked pairings}
For the smaller enlargement, the position of the added face relative to the subtraction cap simplifies the mixed term.

\begin{lemma}[Subtraction-cap inclusion of the smaller face]
\label{lem:smaller_face_cap}
The computed face $\Delta^-_{1/50}$ lies in the numerical subtraction cap $H_C$ and satisfies $a_0k=0$.
\end{lemma}
\begin{proof}
For $\Delta^-_{1/50}$, the certified retained indices are
$359898\le r\le367380$ and its fragment cap is $141720h$.
The original named subtraction domain $H_C$ contains every cell with
$352700\le r\le371672$ and fragment cap $186491h$.
Thus $\Delta^-_{1/50}\subset H_C$. Together with $H_0,H_1\subset H_C$
and the original support of $k$, this proves $a_0k=0$ for this face.
For the original minorant at $\ell=1/135$, Lemma~\ref{lem:original-subtraction-loss-bound} bounds the subtraction loss on all of $H_C\setminus\mathcal C$ by $0.000004432632532275$. The same upper bound applies to the part on $\Delta^-_{1/50}\setminus\mathcal C$, since the loss is an integral of a nonnegative squared erasure. The index interval contains $367380-359898+1=7483$ cells, and $141720h<186491h$ throughout.
\end{proof}

Fixing the hybrid parameter gives an explicit allowance for the combined deletion losses.

\begin{lemma}[A joint deletion target at the fixed parameter]
\label{lem:joint_deletion_target}
Fix $\ell:=1/135$ and assume the enlarged-face pairing limits of Lemma~\ref{lem:added-face-subtraction-correction} for $\Delta_{\rm a}=\Delta^-_{1/25}$.

For the current face $\Delta^-_{1/25}$ and the proved outer bound
$\bar v=0.000188665107427017$, the choice
\begin{equation}
 \bar b:=0.001346799299530\label{eq:sufficient-total-deletion-bound}
\end{equation}
makes the lower bound in Eq.~\eqref{eq:joint-deletion-projected-score-bound}
strictly greater than one, using $\bar b_C=\bar b$. Thus $\bar b$ is a sufficient target for the total unprojected deletion loss. This target exceeds twice the sufficient value $0.000656366526083$ obtained by bounding the two projected forms separately. This calculation proves positivity
of the full conservative form when the target holds; it does not assert
that the isolated projected deletion loss satisfies the earlier bound.
\end{lemma}
\begin{proof}
Keep $\ell=1/135$. Exact rational substitution verifies
$\eta\ge\varepsilon$, and the frozen tail mask supplies the
disjointness hypothesis of Lemma~\ref{lem:joint-cap-deletion-projection}.

All square-root claims above have rational witnesses. With
$A:=q_T-L_T$, define
\begin{equation*}
 Z:=L_T+A(1-\bar v)+V_T\bar v/A-1.
\end{equation*}
The strict inequalities $Z>0$ and
$Z^2>4V_T\bar v(1-\bar v)$ prove positivity. Both comparisons use the stated integral endpoints and are rational.

The same lemma gives targets for the smaller face $\Delta^-_{1/50}$.
Here $1/50$ is the face enlargement, while $\ell$ remains $1/135$.
Lemma~\ref{lem:computed_added_energies} gives
\begin{equation*}
 0.02771158692139204280
 \le J^-_{1/50}/I
 \le0.02771158692464980185.
\end{equation*}
Define its cap and deletion operators with this smaller face from the
start. No region belonging only to $\Delta^-_{1/25}$ is included in
this cap or charged as a deletion. The complete separate subtraction-loss
certificate gives the stronger original-minorant targets in
Lemma~\ref{lem:original-and-capped-restoration-budgets} below. These use the
same original minorant; they do not use either altered deficit of
Lemma~\ref{lem:restricted-addback-deficit-costs}.
\end{proof}

\subsection{The original hinge for the pre-addback minorant}
We compare the original hinge with both ordered error terms before any eligible pairs are added back.

\begin{lemma}[The original hinge also dominates the full pre-addback error]
\label{lem:hinge-majorant-for-pre-addback-error}
Keep $a:=0.41361$, $\lambda:=1-2a=0.17278$, and $t:=0.38$.
Let $E_1,E_2$ be the original labeled five-prime errors, before their
eligible-pair addbacks, with the predicates in Eq.~\eqref{eq:ordered_five_prime_errors}. On squarefree $n\in[x,2x]$, define
$\tau_x:=\log_x2$. For $x$ sufficiently large that $\tau_x\le10^{-3}$,
\begin{equation*}
 E_1(n)+E_2(n)
 \le\sum_{\substack{p<q,\ pq\mid n\\p,q>x^\lambda\\
                    pq<x^{a+\tau_x}}}
       120(\log_x(pq)-t)_+.
\end{equation*}
Consequently the original limiting exceptional-square kernel remains
a valid upper bound after replacing $24\,1_{\mathcal S_5}$ by any
nonnegative partial-addback error bounded by $E_1+E_2$.
This does not preserve the old mean deficit or prove distribution of
the altered minorant.
\end{lemma}

\begin{proof}
Only integers with five distinct prime factors need consideration.
All factors in either error exceed $x^\lambda$. Write their ordered
exponents as $y_1<\cdots<y_5$ and $s:=\sum y_j\in[1,1+\tau_x]$.
Define $a':=a+\tau_x$, and call a pair short if its exponent sum is
strictly less than $a'$. Its complement is a long pair.

An $E_1$ labeling has
$p_4<p_3<p_2<p_1$, $p_5>p_4$, $\gamma_1+\gamma_2<a$, and
$\gamma_2+\gamma_3+\gamma_4>1-a$.
The last inequality gives $\gamma_1+\gamma_5<s-1+a\le a'$.
The largest pair is either $(p_1,p_2)$ or $(p_1,p_5)$, so every
pair is short. There are at most four such labelings: $p_4$ is
the smallest prime, $p_5$ can be chosen among the other four,
and the remaining three labels are ordered.

An $E_2$ labeling satisfies
\begin{equation*}
 p_2,p_4>p_3,\qquad p_6>p_5,\qquad
 \gamma_2+\gamma_4<a,\qquad
 \gamma_3+\gamma_4+\gamma_5>1-a.
\end{equation*}
Thus both $(p_2,p_4)$ and $(p_2,p_6)$ are short, since the latter
sum is $s-(\gamma_3+\gamma_4+\gamma_5)<a'$.
There are at most twenty order-compatible labelings.
If a long pair exists, the largest prime cannot have label $2$:
the second largest would then have label $4$ or $6$, making the
largest pair short. The largest also cannot have label $3$ or $5$
by the order inequalities. It therefore has label $4$ or $6$.
Since $p_2>p_3$, this proves $y_2+y_5<a'$. Hence all pairs involving
$y_1$ or $y_2$ are short, and the long pairs lie among the top three.

The possible nonempty long-pair sets are
\begin{equation*}
 \{45\},\qquad\{35,45\},\qquad\{34,35,45\}.
\end{equation*}
Enumerating the order-compatible labelings with both required edges
short gives respectively $8,3,3$ possible $E_2$ labelings. The enumeration
is finite: choose the three labels $2,3,4$, place their minimum at $3$,
choose the order of $2,4$, and place the other two increasingly at $5,6$;
retain only those for which $24$ and $26$ are short.

If all ten pairs are short, there are at most $4+20=24$ labels and
\begin{equation*}
 120\sum_{i<j}(y_i+y_j-t)_+\ge120(4s-10t)\ge24.
\end{equation*}
Otherwise $E_1=0$. For one long pair the sum of the nine short-pair
sizes is $4s-y_4-y_5\ge3+3\lambda$. For two long pairs it is
$3s+y_1+y_2-y_5>3+3\lambda-a'$, using $y_2+y_5<a'$.
For three long pairs it is $2s+2(y_1+y_2)\ge2+4\lambda$.
Dropping the positive-part truncation only lowers their hinge sums,
which are therefore at least
\begin{equation}
 \begin{array}[b]{c|c|c}
 \text{long pairs}&\text{hinge lower bound}&\text{label upper bound}\\\hline
 1&120(3+3\lambda-9t)=11.8008&8\\
 2&120(3+3\lambda-a'-8t)\ge7.6476&3\\
 3&120(2+4\lambda-7t)=3.7344&3 \end{array}\label{eq:grouped_cap_comparisons}
\end{equation}
Here $a'\le a+10^{-3}$ is used only in the middle row. The comparisons in Eq.~\eqref{eq:grouped_cap_comparisons}
prove the pointwise claim, including all finite-$x$ product endpoints.

For the kernel conclusion, use exactly the original positive marked-pair
Selberg argument, with the same fixed hinge and roughness threshold.
For any fixed $0<\varepsilon\le10^{-3}$ and sufficiently large $x$,
the padded pairs lie below $x^{a+\varepsilon}$. At retained root total
$q\le r_c:=\rho_*S$, the original auxiliary radius is positive even
with this padding, since
\begin{equation*}
 (1-a-10^{-3})/2-r_c-10^{-4}=0.0167203066>0.
\end{equation*}
The lower bound in Lemma~\ref{sch:harmonic-divisor} holds uniformly on any fixed compact interval of positive radii and hence also at the smaller auxiliary radius.
The extra pair interval $(a,a+\varepsilon]$ contributes $O(\varepsilon)$
uniformly to the kernel: its pair-density factor, fixed hinge, and
reciprocal auxiliary radius are all bounded on this compact interval.
The old finite pair-bin kernel still dominates the part through $a$.
Apply the upper-bound sieve with fixed $\varepsilon$, take the arithmetic
limit superior, and then let $\varepsilon\downarrow0$. The added
kernel term vanishes, giving the unchanged original kernel.
All root coefficients and auxiliary cutoffs stay inside the original
positive square, using the same erased-coefficient and pair-limit
identities~\ref{sch:erasure}, \ref{sch:pair-limit} and the transfer of
Lemma~\ref{scs:conditional-transfer}. Repeated-prime contributions, when present in the
source labeling convention, are negligible by the weighted
repeated-prime bound in Lemma~\ref{arc:repetitions}, since every repeated
prime exceeds $x^\lambda$.
This last step concerns weighted errors, not just their ordinary mean.

If only a selected subset of the eligible-pair addback is retained,
the new exceptional function is
$b'_x:=b_x+A_{\rm omitted}(x)\le E_1+E_2$ and remains nonnegative.
Its true mean deficit is
$\kappa'=\kappa+\kappa_{\rm omitted}$.
The latter term is the positive labeled prime-density integral for
the omitted regions, with their actual multiplicities; it is not
bounded by the old $\bar\kappa$. The kernel and rough-support identity still apply. Numerical bounds for the modified minorant must use its mean deficit $\kappa'$, and the distribution estimate must hold for its modified coefficients on the required moduli.
\end{proof}

\subsection{Deficit costs of the two addback rules}
Restricting which pairs are added back changes the mean deficit of the minorant.

\begin{lemma}[The deficit cost of two restricted addback choices]
\label{lem:restricted-addback-deficit-costs}
Let $\kappa_{\rm pre}$ be the limiting mean deficit of the full
ordered error $E_1+E_2$, with the frozen cutoff $a=0.41361$.

\textup{(a)}\enspace Then
\begin{equation}
 0.0006058521<\kappa_{\rm pre}<0.0006061165.\label{eq:grouped_perturbation_totals}
\end{equation}

\textup{(b)}\enspace Suppose instead that an eligible tuple is added back only when one
of its whole-prime pairs lies in the uniform incidence length band
at the actual mixed whole-cell level
\begin{equation*}
 \theta_g:=\frac{43716483289631}{81920000000000},\qquad
 \omega_g:=(\theta_g-1/2)/2,\qquad \delta:=10^{-8}.
\end{equation*}
The resulting total deficit $\kappa_{\rm band}$ satisfies
\begin{equation*}
 0.000377115138895444<\kappa_{\rm band}\le\kappa_{\rm pre}.
\end{equation*}
The estimate in part~\textup{(b)} already includes the original residual errors;
the old $\kappa$ must not be added to its lower bound again.
Neither assertion proves distribution of the altered minorant.
\end{lemma}

\begin{proof}
The mean deficit $\kappa_{\rm pre}$ is the sum of the two labeled
prime-density integrals for $E_1$ and $E_2$. Adding their certified lower
and upper endpoints, respectively, in the calculation following
Lemma~\ref{lem:convex-simplex-integration} gives
\begin{equation*}
 0.00060585210061085700\le\kappa_{\rm pre}
 \le0.00060611644291420519.
\end{equation*}
Rounding outward gives the bounds in Eq.~\eqref{eq:grouped_perturbation_totals}.

For the band estimate, define $u:=a-2/5=1361/10^5$ and write the five
prime exponents as $\gamma_i=1/5+uz_i$ with $\sum_i z_i=0$.
Write $P_1,P_2$ for the labeled $E_1,E_2$ regions given by the
halfspaces following Lemma~\ref{lem:convex-simplex-integration}.
The Jacobian in the four free coordinates is $u^4$, and $|P_1|=125/864$. Since the
five positive exponents sum to one, the arithmetic--geometric mean
inequality gives $\prod_i\gamma_i^{-1}\ge5^5$.

The uniform incidence band requires
\begin{equation*}
 \gamma>\gamma_L:=\frac3{10}+8\omega_g+\frac{16}5\delta
 =\frac{8900483944991}{20480000000000}.
\end{equation*}
At every vertex of $P_1$ we have $\gamma_i+\gamma_j\le a<\gamma_L$ for $i<j$. Linearity extends these bounds to $P_1$.
Also retain the portion of $P_2$ on which all ten pair sums are at
most $\gamma_L$. In the $z$ coordinates these extra constraints are
\begin{equation*}
 z_i+z_j\le c_L:=\frac{\gamma_L-2/5}{u}
 =\frac{708483944991}{278732800000}\quad(i<j).
\end{equation*}
This clipped polytope has $16$ vertices and face counts
$(16,32,24,8,1)$. Summing the absolute four-dimensional determinants
divided by $4!$ over its face-barycenter subdivision gives
\begin{equation*}
 |P_{2,L}|=
 \frac{11725300746813692548268910637027834184016850594739}
 {3476760648361049789568752025600000000000000000000}.
\end{equation*}
All of these tuples remain in the exceptional function under the
specified addback rule. Thus
\begin{equation*}
 \kappa_{\rm band}\ge5^5u^4(|P_1|+|P_{2,L}|)
 >0.000377115138895444.
\end{equation*}
The upper bound $\kappa_{\rm band}\le\kappa_{\rm pre}$ follows because
each permitted addback removes a nonnegative contribution from the full error.
To recover the vertices from the halfspaces, eliminate $z_5$ using $\sum_i z_i=0$, intersect every four independent bounding hyperplanes, and retain the feasible intersections without repetition. A face barycenter is the average of its vertices. Each maximal chain of nonempty faces gives one simplex in the volume sum.
\end{proof}

\subsection{The upper addback tail and low-offender losses}
We next retain the eligible pairs below a single upper cutoff and bound the cost of the omitted tail.

\begin{lemma}[Removing only the upper addback tail]
\label{lem:upper-addback-tail-removal}
Keep $a:=0.41361$, $\lambda:=1-2a$, and define $\Gamma:=0.466$.
In each squarefree labeled error $E_1,E_2$, retain an eligible-pair
addback precisely when some prime pair has logarithmic size in
$[a,\Gamma]$, assigning the tuple to its first such pair in a fixed
order. Let $E_{2,>\Gamma}$ count the omitted eligible $E_2$ tuples.
For all sufficiently large $x$, no eligible $E_1$ tuple is omitted,
and the resulting nonnegative exceptional function is
\begin{equation*}
 b_{x,\Gamma}:=24\,1_{\mathcal S_5(a;x)}+E_{2,>\Gamma}.
\end{equation*}
It is $x^\lambda$-rough and has limiting mean deficit
$\kappa_\Gamma=\kappa+\delta_\Gamma$, where
\begin{equation*}
 0.000000456645625452254
 <\delta_\Gamma
 <0.000000456904375468003.
\end{equation*}
The same limiting exceptional-square kernel as in
Lemma~\ref{lem:hinge-majorant-for-pre-addback-error} remains valid. Applying this kernel in the sieve requires distribution estimates for the retained addbacks and for the modified minorant $1_{\mathbb P}-b_{x,\Gamma}$.
\end{lemma}

\begin{proof}
Define $\tau_x:=\log_x2$. The $E_1$ argument in
Lemma~\ref{lem:hinge-majorant-for-pre-addback-error} shows that every pair has size
less than $a+\tau_x$. Once $\tau_x<\Gamma-a$, every eligible
$E_1$ tuple therefore has a retained pair.

Consider an omitted eligible $E_2$ tuple. Every pair size is either
strictly below $a$ or strictly above $\Gamma$. Its two required
short edges are $24$ and $26$: the first is below $a$ by definition,
and the second is below $a+\tau_x<\Gamma$ by the complementary
triple condition, hence must also be below $a$. Order the five
exponents as $y_1<\cdots<y_5$, and write their total as
$s=1+\sigma$, where $0\le\sigma\le\tau_x$. The largest exponent
cannot have label $2$, because the second largest would then have
label $4$ or $6$ and the largest pair would be short. The order
conditions exclude labels $3$ and $5$ as well. Thus the largest has
label $4$ or $6$, and $p_2>p_3$ implies
\begin{equation*}
 y_2+y_5<a.
\end{equation*}
If two pairs exceeded $\Gamma$, sorted order would give
$y_3+y_5>\Gamma$ and $y_4+y_5>\Gamma$. Then
\begin{equation*}
 s>\lambda+y_2+2\Gamma-y_5
   >3\lambda+2\Gamma-a=3-7a+2\Gamma.
\end{equation*}
This is impossible when
$\tau_x<2\Gamma-7a+2=0.03673$. Hence exactly one pair is
eligible, namely the largest pair, and the omitted region is
\begin{equation*}
 y_4+y_5>\Gamma,\qquad y_3+y_5<a,\qquad y_1>\lambda.
\end{equation*}
Conversely these conditions, together with strict increasing order,
give exactly eight $E_2$ labelings. Indeed the only forbidden
short edge is the largest pair; the eight order-compatible
assignments with both $24$ and $26$ short are the one-long-edge
case of Lemma~\ref{lem:hinge-majorant-for-pre-addback-error}. Their complementary
triple condition holds because $s\ge1$. Their individual upper
caps also hold, since
$y_5<a-y_3<a-\lambda=0.24083<8a-3$.

The following coordinates describe the region before taking the
arithmetic limit. Write
\begin{equation*}
 y_1:=\lambda+t_1,\quad y_2:=y_1+t_2,\quad
 y_3:=y_2+t_3,\quad y_5:=y_4+t_4,
\end{equation*}
and define
\begin{equation*}
 r_1:=t_1-t_3-t_4-\sigma,\quad r_2:=t_2,\quad
 r_3:=t_3,\quad r_4:=t_4,
 \qquad C:=6a-2-\Gamma=\frac{783}{50000}.
\end{equation*}
The two pair conditions are precisely
\begin{equation*}
 r_j>0,\qquad 3r_1+2r_2+4r_3+3r_4<C-2\sigma.
\end{equation*}
The remaining order inequality $y_4>y_3$ is automatic: its
equivalent inequality is
\begin{equation*}
 5t_1+4t_2+3t_3+t_4<1+\sigma-5\lambda,
\end{equation*}
whereas its left side is at most
$2(3r_1+2r_2+4r_3+3r_4)+5\sigma<2C+\sigma$,
and $2C<1-5\lambda$. The Jacobian of
$(r_1,r_2,r_3,r_4)\mapsto(y_1,y_2,y_3,y_4)$ has absolute
value $1/2$, independently of $\sigma$.

On the limiting section $s=1$, this is a four-simplex with
coordinate volume
\begin{equation*}
 \frac12\frac{C^4}{4!\,3\cdot2\cdot4\cdot3}
 =\frac{C^4}{3456}.
\end{equation*}
All prime exponents stay uniformly positive. Its finitely many
boundary equations are proper hyperplanes, and the displayed
finite-$\sigma$ description converges to this section. Applying
Lemma~\ref{mmc:product-mean}, with the eight labelings just
counted, gives the omitted deficit as eight times the integral of
$f(y):=\prod_{i=1}^5y_i^{-1}$ over this ordered region.

For an exact enclosure, $f$ is convex on the positive orthant, since
\begin{equation*}
 D^2f(y)[h,h]=f(y)[
 (\sum_i\frac{h_i}{y_i})^2+
 \sum_i\frac{h_i^2}{y_i^2}]\ge0.
\end{equation*}
Let $v_0,\ldots,v_4$ be the five exponent vectors at the simplex
vertices and $\bar v:=\frac15\sum_jv_j$. They are
\begin{equation*}
\begin{array}{c|ccccc}
0&.17278&.17278&.17278&.24083&.24083\\
1&.178&.178&.178&.233&.233\\
2&.17278&.18061&.18061&.233&.233\\
3&.176695&.176695&.18061&.233&.233\\
4&.178&.178&.178&.23039&.23561
\end{array}
\end{equation*}
Jensen's inequality at the centroid and the affine vertex
interpolant therefore give
\begin{equation*}
 \frac{C^4}{432}f(\bar v)
 \le\delta_\Gamma\le
 \frac{C^4}{2160}\sum_{j=0}^4f(v_j).
\end{equation*}
Substituting the five vertices and $C=783/50000$ gives
\begin{equation}
 \frac{1087610306484375}{2381738148498026369849}
 \le\delta_\Gamma<0.000000456904375468003 .\label{eq:low_shell_endpoints}
\end{equation}
Both bounds in Eq.~\eqref{eq:low_shell_endpoints} include the eight labelings.

The decomposition of the labeled errors into residual, retained,
and omitted tuples is disjoint within each labeling family.
Thus the old residual contributes its original $\kappa$, and the
omitted tail contributes exactly $\delta_\Gamma$. On squarefree
integers, $0\le b_{x,\Gamma}\le E_1+E_2$, so
Lemma~\ref{lem:hinge-majorant-for-pre-addback-error} supplies the unchanged kernel and
the source roughness supplies the same erased-coordinate identity.
Repeated-prime parts of the source decomposition have negligible
weighted contributions by Lemma~\ref{arc:repetitions} and do not
change these limits.

The retained addbacks have pair exponent $\gamma\in[a,\Gamma]$. To compare this interval with the Type~II distribution range, take
\begin{equation*}
 \theta_*:=\frac{70041253412661}{131249450000000},\qquad
 \omega_*:=(\theta_*-1/2)/2,\qquad \delta:=10^{-8},
\end{equation*}
the preliminary source tests hold throughout $[a,\Gamma]$:
\begin{equation*}
 \Gamma<\tfrac12-2\omega_*,\quad
 2\Gamma+4\omega_*+2\delta<1,\quad
 a>12\omega_*+6\delta,\quad a>16\omega_*+7\delta.
\end{equation*}
The central incidence inequality requires $\gamma>L_*:=(3/2+40\omega_*+16\delta)/5$, whereas $a=0.41361<L_*<\Gamma$. Thus $[a,L_*]$ lies outside this estimate. Lemmas~\ref{lem:type-ii-incidence-band} and~\ref{lem:five_prime_end_ranges} instead retain a smaller open band for $T_5$ and include the omitted end ranges in the exceptional term. For the capped-addback minorant of the present lemma, the scalar constants and deletion weights use its own deficit $\kappa_\Gamma$.
\end{proof}

Summing over all low bins gives the full contribution from the sixth retained group.

\begin{lemma}[Complete original $G_6$ low-offender energy]
\label{lem:group-six-low-offender-energy}
For the unchanged frozen $38$-coordinate profile, let $G_{6,\mathrm{low}}$
be the original retained-$37$ failure event with an offending occurrence
in $(\xi_6,p_6]$, where
\begin{equation*}
 \xi_6:=\frac{96799}{8399968000},\qquad
 p_6:=\frac{49647789197731}{258046918656000}.
\end{equation*}
Then
\begin{equation}
 \rho_*\frac{\sum_i\|\boldsymbol1_{G_{6,\mathrm{low}}}E_iF\|^2}{I(F)}
 <0.000013299308095601.\label{eq:group-six-low-offender-energy-bound}
\end{equation}
The event retains the original source predicates, source-clipped radial
support, and the two cap strata at $141720h$ and $141724h$.
\end{lemma}

\begin{proof}
Apply the low-offender count inequality in
Eq.~\eqref{eq:low-offender-count-bound}. The offender parameter is partitioned into the following exact
ranges; all displayed decimal bounds are rounded upward:
\begin{equation*}
\begin{array}{c|r|c}
 \text{offender range}&\text{number of bins}&
 \text{upper bound for the scaled energy}\\\hline
 (\xi_6,1/20]&51&0.0000000125993074673453\\
 (1/20,p_6]&12&0.0000132867087881329478
\end{array}
\end{equation*}
The first range uses one coherent renewal-envelope law and scalar
moments. Starting at $\xi_6$, take $49$ steps of ratio $59/50$, followed by the endpoints $4435453859151327/10^{17}$ and $1/20$. For the successive bins take $B:=20,16,12$ on runs of $43,6,2$ bins, respectively. Define
$\beta:=B/l$ on a bin $(l,u]$ and absorb
$e^{-\beta S_{\le l}}$ into the retained law. The combined unmarked
renewal majorant of Lemma~\ref{lem:combined_low_tilt_density} gives a
positive cell atom: on cells wholly above $l$, take the lesser of the
integrated elementary envelope and $hM_B$; on the crossing cell use
the integrated envelope, and below $l$ use its exponential form.
All seventeen scalar monomial moments come from this same positive
atom law, multiplied by the certified $g^2$ upper bound. Each original
cap stratum is separately enlarged to this cap-free law, a positive
overcount. No difference of unrelated cap ceilings is used.

The second range uses
coarse width $M:=16$, $192$-bit directed moment intervals, and exact
integer convolution in the count-sector state space. Its first four
bins force at least four large-fragment occurrences, and the other
eight force at least three. The original $43$ source rows determine
each bin's lower radial floor independently. Use the exact value of $p_6$ for the last endpoint.
For each cap, form the positive count-$r$ law
\begin{equation*}
 (e^{-\beta t}\nu_l(\d t))*
 (\boldsymbol1_{(l,c]}(t)\,\d t/t)^{*r}/r!.
\end{equation*}
The total atom is the exact sum of the common per-count atoms before
moment rounding. The state
$[\mathrm{total},c_0,\ldots,c_{n-1}]$ multiplies totals ordinarily and
counts by truncated count convolution. After the $37$-owner product,
the required tail is $\mathrm{total}-\sum_{j<n}c_j$, enclosed on both
sides. The two cumulative cap laws are built from positive cap
increments, so their selected difference is also nonnegative.

For a coarse index sum $k$, the full fine-index hull is
$[16k,16k+37\cdot15]$, intersected with the original source range.
Signed coefficient centers and nonnegative variations are contracted
against the same positive law; Cauchy's inequality combines the
center square and variation square. If $r_+$ is the final fine index
in a hull, the physical retained total is less than $(r_++37)h$.
Both upper bounds therefore contain the exterior factor
\begin{equation*}
 e^{\beta((r_++37)h-C_6+(m-1)u)}.
\end{equation*}
The scalar renewal calculation additionally inserts the midpoint tilt
$e^{-\lambda t_{\mathrm{mid}}}$ with $\lambda:=25$ in each owner atom.
Its compensation is $e^{\lambda(r_++37/2)h}$, because the sum of the
$37$ fine-cell midpoints is $(r+37/2)h$. The count recurrence calculation
uses $\lambda:=0$. The midpoint compensation must not be substituted
for the physical $37h$ compensation of the $\beta$ tilt.

All $63$ intervals are exactly adjacent. Their failure events may
overlap, so the sum is a union upper bound. Each calculation retains
every signed fiber coefficient and angular cross term before squaring.
The common enlarged law is formed before moment endpoints are rounded;
count tails and cap differences therefore refer to nonnegative measures.
Define $H:=hZ_0$. The erased fiber square contributes $H^2$ and the
retained law $H^{37}$; division by $I(F)\ge H^{38}D_-$ and summation
over $38$ erased coordinates give the factor $38H/D_-$. Apply the global physical-to-reference comparison to the failure indicator itself. Combine its error with the reference energy by Young's inequality with parameter $10^{-12}$, treating the exponential majorant separately.

For the $12$ bins above $1/20$, the two endpoints are $1/20$ and $p_6$. Their eleven interior cuts, in increasing order, are
\begin{equation*}
 10^{-17}(\lfloor 10^{17}(28/25)^j/20\rfloor+e_j),\qquad 1\le j\le11,
\end{equation*}
where $(e_1,\ldots,e_{11}):=(1,1,1,3,4,5,6,8,10,11,15)$. Take $B:=16,12,8,4$ on successive runs of $1,6,4,1$ bins. Summing the table gives Eq.~\eqref{eq:group-six-low-offender-energy-bound}.
\end{proof}

We make the corresponding sum for the fourth group at the fixed hybrid parameter.

\begin{lemma}[Complete original $G_4$ low-offender loss]
\label{lem:group-four-low-offender-loss}
For the unchanged frozen profile and $\ell=1/135$, let
$G_{4,\mathrm{low}}$ be the original retained-$37$ failure event with
an offending occurrence in $(\xi_4,p_4]$, where
\begin{equation*}
 \xi_4:=\frac{2}{262499},\qquad
 p_4:=\frac{97958965505939}{516093837312000}.
\end{equation*}
Its contribution to the original positive deletion integral satisfies
\begin{equation}
 \rho_*\ell\,
 \frac{\sum_i\|\boldsymbol1_{G_{4,\mathrm{low}}}E_iF\|^2}{I(F)}
 <0.000000074498543486.\label{eq:group-four-low-offender-loss-bound}
\end{equation}
\end{lemma}

\begin{proof}
Use Eq.~\eqref{eq:low-offender-count-bound} and the coherent renewal and
count-sector constructions of Lemma~\ref{lem:group-six-low-offender-energy}.
The original $G_4$ cover has one cap stratum, at $140306h$, and fine
retained index sums from $343165$ through $355048$. All five original
root fibers contribute to this cap stratum. For each offender bin,
its lower radial floor is recomputed from all active rows among the
original $31$ source rows. The order-three rows stay on their proved
linear low-offender branch. Thus no source predicate, root fiber,
signed coefficient, or angular cross term is omitted.

The $54$ rational bins in $(\xi_4,1/20]$ use the common unmarked renewal
envelope and scalar moments. The $12$ rational bins in $(1/20,p_4]$
use $M:=16$ and $192$-bit directed count-sector moments. The first four
of these larger bins force at least four large-fragment occurrences;
the other eight force at least three. The full coarse fiber hull is
$[16k,16k+37\cdot15]$ intersected with the source-clipped index range.
The positive total atom is formed by summing its common count atoms
before moment rounding, and the tail is selected only after the
$37$-owner product. There is one cap stratum, so no cap subtraction
is needed in the count recurrence calculation.

The scalar calculation uses $\lambda:=25$ and compensates its midpoint
tilt by $e^{\lambda(r_++37/2)h}$. The count recurrence calculation uses
$\lambda:=0$. Both bounds contain the physical low-tilt factor
$e^{\beta((r_++37)h-C_4+(m-1)u)}$ on a bin $(l,u]$ with
$\beta:=B/l$. The reference normalization is $38H/D_-$, and the
physical/reference error is charged on the actual event indicator
with the unchanged Young parameter $10^{-12}$.

For each group the unweighted integral is
$\rho_*\sum_i\|\boldsymbol1_G E_iF\|^2/I(F)$. Since $G_4$ is an
old-inner group, its deletion multiplier is $\ell$. This factor is
applied exactly once to every full physical energy bound, including
its reference-error term, in the aggregate. The resulting outward
endpoints are
\begin{equation*}
\begin{array}{c|r|c}
 \text{offender range}&\text{bins}&\text{weighted contribution upper}\\\hline
 (\xi_4,1/20]&54&0.0000000001079099449763\\
 (1/20,p_4]&12&0.0000000743906335401371
\end{array}
\end{equation*}
All $66$ offender intervals are exactly adjacent. Failure events may
overlap, and their energies are added by a union upper bound. The
two displayed contributions already include the factor $1/135$. Their sum is less than $37249271743/(5\cdot10^{17})$, giving Eq.~\eqref{eq:group-four-low-offender-loss-bound}.

In the first range start at $\xi_4$ and multiply the current endpoint by $59/50$, truncating the last bin at $1/20$. In the second range start at $1/20$, use ratio $28/25$, and truncate at $p_4$. For $\beta:=B/l$ the successive values of $B$ are $20,16,12$ on runs of $45,6,3$ bins in the first range and $16,12,8,4$ on runs of $1,6,4,1$ bins in the second.
\end{proof}

\subsection{High and rank losses and the remaining low offenders}
The high-count and rank estimates determine how much loss can still be charged to the remaining events.

\begin{lemma}[Certified high and rank losses with a sufficient residual budget]
\label{lem:high-and-rank-event-loss-budget}
For the original actual domains $L_0,L_1,\mathcal C$ and a proposed
added face $\Delta_{\rm a}\subseteq\Delta$, define
\begin{equation*}
 \varepsilon_\ell:=\bar\kappa(\ell^{-1}-1)K_*,\qquad K_*:=1097/500,
\end{equation*}
\begin{equation*}
 w_\ell:=\ell1_{H_0\setminus L_0}
 +(1-\ell)1_{H_1\setminus L_1}
 +(1-\ell)1_{\Delta\setminus\Delta_{\rm a}}
 +\varepsilon_\ell1_{H_C\setminus\mathcal C},
 \qquad
 b_\ell:=\frac{\rho_*}{I}\sum_i\int w_\ell|E_iF|^2.
\end{equation*}
This is a conservative positive deletion integral: the original
upper-cell tail is retained, and the extra tail inside $H_C$ is
bounded using $K_*$. It includes the loss of every omitted part of
$\Delta$. The previously charged outside-subtraction correction
is not charged again. Since $H_0\subseteq H_1$ and
$\Delta\cap H_1=\varnothing$,
\begin{equation*}
 0\le D_\ell:=\rho_*\mathcal E^*w_\ell\mathcal E
 \le\Gamma_\ell\operatorname{Id},\qquad
 \Gamma_\ell:=\rho_*R_{38}(1+\varepsilon_\ell).
\end{equation*}
Its Rayleigh quotient on $PF$ bounds the remaining normalized
cap-to-actual inner loss from above.

The preceding coherent count-sector calculation applies to all
five original high events. On each event at least three fragment
occurrences exceed the group's split. The count is at most three
for G3,G5,C and at most five for G4,G6; these restrictions are
proved on the original support before enlarging the integration law.
At $\ell=1/135$, the certified scaled unprojected contributions obey
\begin{equation*}
\begin{array}{c|c|c}
 \text{group}&\text{deletion multiplier}&\text{scaled contribution upper}\\\hline
 G3&\ell&0.000000001134642\\
 G4&\ell&0.000001823079606\\
 G5&1&0.000000085274201\\
 G6&1&0.000006533876105\\
 C&\varepsilon_\ell&0.000000016869643
\end{array}
\end{equation*}
New-row failures have coefficient one, since they may delete the base
term as well as the enlargement term. These bounds concern the binary
high events; they replace the larger third-factorial kernel estimates
in the union cover without asserting bounds for those weighted kernels.
The rational upper endpoints sum to less than $0.000008460234196$.
Including the two previously bounded first-low-bin contributions gives
less than
\begin{equation*}
 b_{\rm covered}:=0.000008460234199.
\end{equation*}
The complete residual rank events, after removing the high events,
have the following scaled upper bounds. They include both equal-owner
and distinct-owner pairs, with the same deletion multipliers as above.
\begin{equation*}
\begin{array}{c|r|r}
 \text{group}&\text{rank terms}&\text{scaled contribution upper}\\\hline
 G3&4&0.000000708892632\\
 G4&2&0.000006100355868\\
 G5&9&0.000007879338714\\
 G6&6&0.000016646529423\\
 C&4&0.000003788359458
\end{array}
\end{equation*}
The exact rational sum, before rounding the individual rows, is less
than $0.000035123476092$. The complete low-offender bounds in
Lemmas~\ref{lem:group-six-low-offender-energy}, \ref{lem:group-four-low-offender-loss}, and
\ref{lem:remaining-original-low-offender-losses} combine with these high
and rank fractions to give the complete original-cover ceiling
\begin{equation*}
 b_{\rm original}<0.000058023442527.
\end{equation*}
The sum includes each complete low-event group once, with the first bins for $G_4$ and $G_6$ included in their respective group bounds. No physical loss is inferred by subtracting one upper bound from another.
Only omitted energy on the chosen added face remains outside this
original inner-cover certificate.

\end{lemma}

\begin{proof}
The original uniform kernel and upper-cell construction give, for
every relevant $U$, not only for the frozen $F$,
\begin{equation*}
 0\le K\le K_*,\qquad E_{H_C^c}(U)\le T_{\rm step}(U).
\end{equation*}
Since $\mathcal C\subseteq H_C$, it follows that
\begin{equation*}
 E_{\mathcal C^c}(U)-T_{\rm step}(U)
 \le K_*\sum_i\|1_{H_C\setminus\mathcal C}E_iU\|^2.
\end{equation*}
The pointwise loss of the two positive original retained terms is
$\ell1_{H_0\setminus L_0}+(1-\ell)1_{H_1\setminus L_1}$.
Deleting the portion of the added face outside the arithmetically admissible subface gives the third term in the loss bound. Inside $H_C$, the additional tail is bounded by
$\bar\kappa(\ell^{-1}-1)K_*1_{H_C\setminus\mathcal C}$.
The outside-subtraction correction was already included in
Lemma~\ref{lem:enlarged-face-variance-budget}. These pointwise
comparisons prove the asserted domination by $D_\ell$.
More explicitly, the uncorrected cap minus the actual form has tail
term $\rho_*\bar\kappa(\ell^{-1}-1)
(E_{\mathcal C^c}-T_{\rm step})$, with the favorable upper bound just
proved. The additional outside-subtraction loss is at most
$\rho_*(1-\ell)(2\bar\kappa-\bar\kappa^2)J_\Delta(U)$.
Subtracting this once gives the corrected cap $\widehat C_\ell$;
the resulting limiting arithmetic score is bounded below by its
Rayleigh quotient minus that of $D_\ell$, assuming the required
masked pairings.

For G3,G4,G5,C apply Lemma~\ref{lem:retained-high-event-moment-bound} with
$\lambda:=55$, coarse density cells of width $128h$, and radial windows
of $512$ cells. For G6 use the sharper retained-index count method below. The original cap strata and count
cutoffs come from Lemma~\ref{lem:retained-coordinate-failure-cover}. The computation
uses all five certified root fibers, adding their signed coefficients
on each stratum before bounding their variation. Exact positive
count laws and labelled-partition contractions give the table.
The retained-index calculation below sharpens the $G_6$ bound using the same frozen fibers and positive atoms.

For G6 the original support has at most five fragments above its
split. Build the positive owner-count laws of orders zero through five
on the cap strata ending at $141720h$ and $141724h$, using the same
positive kernel and cap-increment construction. The law at the larger
cap is exactly the sum of the earlier law and a positive increment,
count by count. Every moment uses the same fine-cell atoms. In
particular, the total-count moment is formed by summing these atoms
before rounding; it is not an unrelated upper approximation.

Retain the coarse radial index with $M:=32$, $\lambda:=0$ and $192$-bit
directed arithmetic. For owner count polynomial $A_j(z)$, the
high-event mass is the positive tail
\begin{equation*}
 \prod_{j=1}^{37}A_j(1)
 -\sum_{r=0}^{2}[z^r]\prod_{j=1}^{37}A_j(z).
\end{equation*}
The recurrence therefore retains the total count and the counts for zero, one and two.
Subtract the two-sided low-count intervals only after the common
positive product is formed. The original global upper cutoff five is
used before extending the radial integration; any extra total counts
introduced by that extension only enlarge the nonnegative majorant.
For the thin cap stratum subtract the smaller cumulative product from
the larger one. This difference is positive because their owner laws
were coupled by positive increments. All signed coefficient
contractions select interval endpoints according to sign. Use the
full coarse-index fiber hull and the square-root bound described
above, with the roots active on each of the two cap strata.

The resulting $1116$ coefficient classes give the stated G6 bound,
including the thin cap remainder. After summing both strata, apply the physical-to-reference error bound once and use Young's inequality with parameter $10^{-12}$. This sharpens the whole-window bound for $G_6$. The count-sector lemma applies to the other groups.

For each rank term use the two-colour positive law and retained-index
contraction described above. The guards $z+mp\le U$ and $p$ above
activation hold by exact rational comparison for G3,G4,G5,G6 and C.
Split each first-colour bin at every root cap and shell cap. This gives
respectively $4,2,9,6,4$ terms, covering every actual residual pair.
Use coarse owner blocks of $128$ fine cells for G3, $64$ for G4,G5,C,
and $32$ for G6. No exponential tilt is used. All moment intervals use
$192$-bit directed precision and common positive fine-cell atoms.

For G6 apply Lemma~\ref{lem:affine-coarse-class-fibre-enclosure} with $128$-bit
dyadic coefficient endpoints and secant slopes. Retaining $P_1$ in
the signed center avoids replacing its linear radial variation by an
unsigned error. Exact finite residual extrema bound the remaining
variation on the full fine-index hull. The same six source events and
cap strata as before are retained, including the thin cap remainder.
The six upper endpoints lie strictly below their corresponding constant-hull
endpoints. Their exact scaled sum is less than
$0.000016646529423$, replacing $0.000099195417023$.

The other groups use their zero-slope upper bounds.
Every square uses the full signed root-fibre sum and the same
physical/reference transfer and final Young parameter $10^{-12}$.
No constant-sign hypothesis on $F$ is used. The $25$ bounds use $6460$ coarse classes and $9842$ moment-basis outputs.
Nineteen terms retain the constant enclosure. For the six affine terms of $G_6$, the following integers bound the scaled contributions from above in units of $10^{-20}$, in bin order:
\begin{equation*}
 \begin{array}{rrr}
 218083649474289&652927110376236&223437189732824\\
 357931459619527&212244607854574&28925209888
 \end{array}
\end{equation*}
Their sum times $10^{-20}$ is below $0.000016646529423$. These scalar comparisons use the degree-$18$ moment contractions as inputs.

The definition of $w_\ell$ gives $0\le w_{\rm pos}\le a_0$
term by term, so Lemma~\ref{lem:joint-cap-deletion-projection} applies to the
full conservative form $T:=\widehat C_\ell-D_\ell$. Use the same
corrected cap mean and frame ceiling from
Lemma~\ref{lem:enlarged-face-variance-budget}, the proved outer
mass bound, and $\bar b_C:=\bar b$. The stronger sufficient complete
unprojected target is now
\begin{equation*}
 b_{1/135}\le0.001346799299530.
\end{equation*}
The exact square comparison described in
Eq.~\eqref{eq:sufficient-total-deletion-bound} proves a projected quotient
strictly greater than one for $T$. The actual limiting arithmetic
score dominates this quotient under the required masked pairings.
The definition of $\widehat C_\ell$ includes the outside-subtraction correction in this quotient.

The completed original inner-cover ceiling in
Lemma~\ref{lem:remaining-original-low-offender-losses} below is
$0.000058023442527$. For the larger face, the same sufficient target
therefore leaves the added-face allowance
\begin{equation*}
 0.001346799299530-0.000058023442527=0.001288775857003.
\end{equation*}
For the smaller face use the original-minorant rows
in Lemma~\ref{lem:original-and-capped-restoration-budgets}. The difference $\bar b-u$ in each row is the maximum permitted loss from the omitted part of the face. The score bound in that row assumes this loss ceiling and the seven pairings for the same minorant.

\end{proof}

The third and fifth groups and the subtraction domain account for the remaining low-offender events.

\begin{lemma}[Complete remaining original low-offender losses]
\label{lem:remaining-original-low-offender-losses}
For the unchanged frozen profile and $\ell=1/135$, all original
low-offender events for $G_3,G_5,\mathcal C$ satisfy the following
upper bounds for their contributions to the conservative deletion
integral $b_\ell$:
\begin{equation*}
\begin{array}{c|c|r|r|c}
 \text{group}&\text{deletion multiplier}&\text{offender bins}
     &\text{source-piece tasks}&\text{contribution upper}\\\hline
 G_3&\ell&17&34&0.0000000166858779616196\\
 G_5&1&15&30&0.0000004218362890922274\\
 \mathcal C&\bar\kappa(\ell^{-1}-1)K_*&14&14&0.0000006274034324564578
\end{array}
\end{equation*}
The $G_5$ multiplier one is a conservative upper bound for its actual
positive deletion multiplier. The sum of the three rational upper
bounds is strictly below $0.000001065925599511$.
\end{lemma}

\begin{proof}
Apply Eq.~\eqref{eq:low-offender-count-bound} to every source cap piece
of the original retained-$37$ cover. The source-dependent radial floor
is recomputed from every active row on each offender bin; for
$\mathcal C$ it comes directly from the original $H_{2,\xi_C}$
predicate. The cover has two radial/cap pieces for each of $G_3,G_5$
and one for $\mathcal C$. Every actual contributing cap stratum of
all five original signed root fibers is retained.

There are three small renewal bins for $G_3$ and one for $G_5$, each
on both pieces, and fourteen count recurrence bins for each group and piece.
The resulting $78$ tasks cover the complete intervals
$(\xi_G,p_G]$ with exact rational adjacency. Each count bin forces
at least three large-fragment occurrences. Use $M:=64$ for $G_3$
and $\mathcal C$, and $M:=32$ for $G_5$, with $192$-bit directed
count moments. The same positive count atoms are summed to the common
total law before rounding, and positive cap increments are formed
before contraction. All signed coefficients and cross terms remain
in the marginal square.

The full coarse index hull is
$[Mk,Mk+37(M-1)]$ intersected with the source-clipped fine range.
The count recurrence uses $\lambda:=0$. The small renewal calculations
use $\lambda:=25$ and the midpoint compensation
$e^{\lambda(r_++37/2)h}$. Both use the physical exterior tilt
$e^{(B/l)((r_++37)h-C_G+(m-1)u)}$ on a bin $(l,u]$.
The reference prefactor is $38H/D_-$. Young's inequality with
parameter $10^{-12}$ bounds the error from comparing the two measures on the actual
event. Thus no midpoint total is substituted for the physical total.

Each integral is expressed as $\rho_*$ times erased energy
divided by $I(F)$. The table's multiplier is applied exactly once to
the entire upper bound, including its reference-error term. Failure events
and rounded cap pieces may overlap: their positive upper bounds are
summed, without any disjointness claim. The rational endpoints
give the displayed outward comparisons.

The intervals can be generated separately for each group. Where $\xi_G<1/20$, start at $\xi_G$, multiply the current endpoint by $59/50$, and truncate the last interval at $1/20$. For $G_3$ take $B:=16,12,12$ on these three intervals and for $G_5$ take $B:=12$ on its one interval. For the count bins start at $\max(\xi_G,1/20)$, use ratio $28/25$, and truncate at $p_G$. For $G_3$ and $G_5$ take $B:=16,12,8,4$ on runs of $1,6,4,3$ bins. For $\mathcal C$ take $B:=12,8,4$ on runs of $7,3,4$ bins. The three upper bounds in the table sum to less than $0.000001065925599511$.
\end{proof}

\subsection{Total deletion and restoration budgets}
The entire subtraction loss can also be bounded directly on its own support.

\begin{lemma}[A separate complete original subtraction-loss bound]
\label{lem:original-subtraction-loss-bound}
At the original minorant and $\ell=1/135$, the quantity
$b_C:=\rho_*\varepsilon\|1_{H_C\setminus\mathcal C}\mathcal E f\|^2$
in Lemma~\ref{lem:joint-cap-deletion-projection} satisfies
\begin{equation}
 b_C<0.000004432632532275.\label{eq:retained_root_comparison}
\end{equation}
\end{lemma}

\begin{proof}
The original subtraction failure is covered by its high, rank, and
low events. Add its already certified high and rank fractions to the
complete low fraction above, before rounding. The resulting upper bound is $0.000004432632532274631000$, which gives Eq.~\eqref{eq:retained_root_comparison} for the original fixed cover.
\end{proof}

Combining the group estimates gives one deletion bound on the original arithmetic domains.

\begin{lemma}[Combined original-domain deletion bound]
\label{lem:combined_original_deletion}
For the fixed profile and the original cover, $b_{\rm original}<0.000058023442527$.
\end{lemma}
\begin{proof}
Adding the low-event bounds for $G_3,G_5,\mathcal C$ to the
high, rank, and complete $G_4,G_6$ low contributions gives
\begin{equation*}
 b_{\rm original}<0.000058023442527.
\end{equation*}
For each of $G_4$ and $G_6$, the complete low-event term includes its first bin. Adding the group bounds gives the stated ceiling directly.
\end{proof}

We compare the restoration budgets for two minorants with the profile, outer projection, and added face held fixed.

\begin{lemma}[Restoration budgets for the original and capped-addback minorants]
\label{lem:original-and-capped-restoration-budgets}
\label{lem:capped-addback-restoration-budget}
Fix the frozen trial, its original outer projection $P$, the face
$\Delta^-_{1/50}$, and $\ell=1/135$. Use the exceptional kernel of
Lemma~\ref{lem:convex-kernel-quadrature}. Consider the original
minorant or the capped-addback minorant of
Lemma~\ref{lem:upper-addback-tail-removal} with $\Gamma=233/500$.
For the chosen minorant, let $k$ be its mean-deficit ceiling,
$u$ its certified original inner-cover loss ceiling, and $u_C$ its
separate subtraction-loss ceiling. In the order $(k,u,u_C)$ these are
\begin{equation*}
\begin{aligned}
 \text{Original}\quad &(0.000093307088324062,\ 0.000058010188185,\ 0.000004419378190707),\\
 \text{Capped}\quad &(0.000093763992699531,\ 0.000058031828912,\ 0.000004441018917778).
\end{aligned}
\end{equation*}
If the normalized additional loss from the omitted part of the face
is at most $\bar b-u$ in a row below, then the total deletion loss is
at most $\bar b$ and the conservative projected score exceeds the
last entry in that row.
\begin{center}
\begin{tabular}{|l|c|c|c|c|}
\hline
Minorant & $\bar v$ & $\bar b$ & $\bar b-u$ & Score lower bound \\ \hline
Original & 0.00001630 & 0.0001033 & 0.000045289811815 & 1.000000142400051033 \\ \hline
Original & 0.00001650 & 0.0000948 & 0.000036789811815 & 1.000000186460652668 \\ \hline
Capped & 0.00001630 & 0.0001027 & 0.000044668171088 & 1.000000165402005684 \\ \hline
Capped & 0.00001650 & 0.0000943 & 0.000036268171088 & 1.000000107026218247 \\ \hline
\end{tabular}
\end{center}
In each case the arithmetic conclusion also requires the seven masked
pairings for that minorant with its actual exceptional mean.
\end{lemma}

\begin{proof}
Lemma~\ref{lem:frozen-profile-outer-loss} gives
$v<0.000016238421666689$ for $P$, which meets every displayed
outer-mass ceiling $\bar v$. Let $k_0:=0.000093307088324062$ be the
original mean-deficit ceiling. Adding the omission cost from
Lemma~\ref{lem:upper-addback-tail-removal} to $k_0$ and rounding
upward gives the capped value of $k$.

Let $U_0$ and $U_C$ be the exact original-cover and subtraction sums
for $K_*=2.194$ from Lemma~\ref{lem:remaining-original-low-offender-losses}
and Lemma~\ref{lem:original-subtraction-loss-bound}.
Lemma~\ref{lem:convex-kernel-quadrature} gives
$\widetilde K_*:=2.187439558730$ and the refined tail bound
$r_T\tau_+$ with $r_T:=0.997508051832530206$.
Only the subtraction component scales with $k\widetilde K_*$.
Thus, for $c:=(k/k_0)(\widetilde K_*/K_*)$, rounding $cU_C$ and
$(U_0-U_C)+cU_C$ upward gives $u_C$ and $u$, respectively.

Define $\beta:=1-\ell$, $\alpha:=(1-k)^2$, $d:=k(\ell^{-1}-1)$,
$\epsilon:=d\widetilde K_*$, and $\delta:=\beta(1-\alpha)$.
Using the certified cap endpoints $j_{0,\pm},j_{+,\pm},j_{D,\pm}$,
the lower mean and upper frame bound are
\begin{equation*}
\begin{aligned}
 q_-&:=\rho_*(j_{0,-}+\beta j_{+,-}+\beta\alpha j_{D,-}-d r_T\tau_+),\\
 B&:=\rho_*^2R(j_{0,+}+\beta^2j_{+,+}
              +(\beta\alpha)^2j_{D,+}+d^2\widetilde K_* r_T\tau_+).
\end{aligned}
\end{equation*}
The inclusion $\Delta^-_{1/50}\subset H_C$ makes the positive
multiplier vanish on the tail mask. Hence
Lemma~\ref{lem:joint-cap-deletion-projection} applies with
$\eta_s:=\beta(2\alpha-1)-2\epsilon(1-\alpha)$.
For each row define
\begin{equation*}
\begin{aligned}
 L&:=-\rho_*R(\delta+\epsilon),\qquad q_T:=q_--\bar b,\qquad A:=q_T-L,\\
 V&:=B-\rho_*R\eta_s\bar b+\rho_*R(\eta_s+\epsilon)u_C-q_T^2 .
\end{aligned}
\end{equation*}
The exact inputs satisfy $\beta(2\alpha-1)\ge\epsilon$,
$u_C\le\bar b<q_-$, $2q_T\ge\rho_*R\eta_s$, and $V>0$.
By the lemma the score is at least
$L+(\sqrt{A(1-\bar v)}-\sqrt{V\bar v/A})_+^2$.
For a listed lower endpoint $s>L$, define $X:=A(1-\bar v)$, $Y:=V\bar v/A$, and $t:=s-L$. The rational inequalities $X>Y$, $X+Y-t>0$, and $(X+Y-t)^2>4XY$ give $(\sqrt X-\sqrt Y)^2>t$. Applying these comparisons to the four rows gives the displayed lower endpoints.
Since every endpoint exceeds one, the stipulated pairings transfer
the positive surplus to the arithmetic sieve.
\end{proof}

%% file: 80_proof.tex
\section{Distribution of the retained five-prime terms}
\label{sec:retained-five-prime-distribution}

We first identify the retained products of five primes, the moduli on which they occur, and the contribution of the omitted ranges to the minorant mean. Sections~\ref{sec:hereditary:primitive-trace}--\ref{app:hereditary:upper-bilinear} develop the trace, moment, and bilinear estimates. The remaining subsections check the factorization ranges on the hereditary support and apply the resulting distribution estimates to the joint prime test.

\subsection{Main result}
We first identify modulus families on which the retained five-prime terms have the required distribution.

\begin{theorem}[Retained-term distribution on witness and dense families]
\label{thm:retained-five-prime-distribution}
\label{thm:five-prime-distribution-on-dense-moduli}
Use the fixed $\theta_*,\delta,A,B$ of
Lemma~\ref{lem:type-ii-incidence-band}. Take $J$ and $\epsilon$ as in Lemma~\ref{lem:incidence-witnesses-with-presieving}, and let $\mathfrak Q_J(x)$ be the common modulus family of Lemma~\ref{lem:sharp_mask_family}. Let $\mathfrak S_\delta(x)$ contain the squarefree
$x^\delta$-smooth moduli at most $x^{\theta_*}$, and define
$\mathfrak A_J(x):=\mathfrak Q_J(x)\cup\mathfrak S_\delta(x)$.
If $F_x(n)$ counts the distinct prime tuples in the region $\mathcal D_x$ of Lemma~\ref{lem:five-prime-mask-boundary-envelope}, then,
for every fixed $H,D_0>0$,
\begin{equation}
 \sup_{(b_p)}\sum_{q\in\mathfrak A_J(x)}
   \tau(q)^{D_0}|\mathcal E_q(F_x;b(q))|
       \ll_{H,D_0,J,\epsilon}x(\log x)^{-H}.\label{eq:retained-five-prime-discrepancy}
\end{equation}
The supremum is over coherent primitive residue systems. The bound in Eq.~\eqref{eq:retained-five-prime-discrepancy} holds for every subfamily. In particular, for each fixed
$0<\delta'<\delta$, first choose $\epsilon$ small enough as in
Lemma~\ref{lem:incidence-witnesses-with-presieving}. The conclusion then
covers the stated strong triple dense moduli and their small
presieving extensions. The choice of $\epsilon$ may depend on
$\delta-\delta'$; no uniform choice as that gap tends to zero is claimed.
It also holds for the literal retained $T_5$ family after its
repeated-prime and fixed-roughness-endpoint conventions are restored.
\end{theorem}

\begin{proof}
First omit the factor $\tau(q)^{D_0}$. For a product box define
$a_i:=1_{\mathbb P\cap I_i}$ and group its count as
\begin{equation*}
 \alpha*\beta,
 \qquad\alpha:=a_2*a_3*a_4,\qquad\beta:=a_1*a_5.
\end{equation*}
The shorter factor is the original prime pair, not the triple.
Lemma~\ref{lem:prime-window-siegel-walfisz-bound} verifies every part of the
coefficient and auxiliary-coprimality hypothesis for $\beta$;
it also verifies the divisor bounds for $\alpha$.
Lemma~\ref{lem:five-prime-mask-boundary-envelope} verifies the scale hypotheses,
uniformly for both interior and boundary boxes. Their exponents lie
in $J$ for all sufficiently large $x$. On $\mathfrak Q_J(x)$ apply
Lemma~\ref{lem:incidence_type_ii_tool}\ref{itm:tools_incidence_witness}
to each box. It covers moduli below $x^{1/2-\epsilon}$, and the
defining witnesses for the remaining moduli satisfy
Eq.~\eqref{eq:tools_incidence_windows}. On $\mathfrak S_\delta(x)$
apply part~\ref{itm:tools_incidence_smooth} of the same lemma.
Summing the two estimates bounds the union.
Every application includes positive boundary envelopes and permits
any prescribed logarithmic saving. The compact interval $J$ and fixed
retreats give one uniform estimate for the entire logarithmic box family.
For the stated presieving extension, each box prime is at least
$x^{\lambda+o(1)}>W$ for large $x$, since the chosen
$\epsilon<\lambda$. Thus its coefficients are already coprime to
$W$; no extra coefficient loss is hidden in the witness construction.

Let $F_{\mathrm{int}}$ be the sum over boxes wholly contained in
$\mathcal D_x$. Then
$0\le R:=F_x-F_{\mathrm{int}}\le G_\partial$ pointwise.
For any primitive residue the positivity comparison gives
\begin{equation*}
 |\mathcal E_q(R;b)|
 \le |\mathcal E_q(G_\partial;b)|
             +\frac2{\varphi(q)}\sum_nG_\partial(n).
\end{equation*}
Indeed both the progression count and the coprime mean of $R$
are bounded by those of $G_\partial$; bound the former by the
discrepancy of $G_\partial$ plus its mean. This argument does
not assume that discrepancies are monotone under pointwise
majorization.

The elementary identity
$n/\varphi(n)=\sum_{d\mid n}\mu^2(d)/\varphi(d)$ gives
\begin{equation}
 \sum_{q\le Q}\frac1{\varphi(q)}
 \le(1+\log Q)\sum_{d\ge1}\frac{\mu^2(d)}{d\varphi(d)}
 \le e(1+\log Q).\label{eq:inverse_totient_sum}
\end{equation}
For the last inequality in Eq.~\eqref{eq:inverse_totient_sum} the Euler product is bounded by
$\exp(\sum_p1/[p(p-1)])\le e$.
Summing the positive comparison and applying the incidence
theorem to the interior and boundary boxes therefore gives
\begin{equation*}
 \sum_{q\in\mathfrak A_J(x)}
       |\mathcal E_q(F_x;b(q))|
 \ll (\log x)^{5(K+1)}x(\log x)^{-H_1}
       +\nu x(\log x)^5+x^{1-\lambda}(\log x)^5.
\end{equation*}
For a requested saving $H$, first choose $K>H+6$ and then
$H_1>H+5(K+1)+1$. This proves the unweighted assertion with
arbitrary saving. The fixed retreats are chosen before these
logarithmic subdivisions; the subdivision does not move to an
endpoint of the incidence range.

Here $0\le F_x(n)\le5!$ and $F_x$ is supported in $[x,2x]$.
Thus elementary lattice counting gives
\begin{equation*}
 |\mathcal E_q(F_x;b)|\ll x\tau(q)/q+1.
\end{equation*}
For each fixed integer $j$, the elementary divisor estimates
\begin{equation*}
 \sum_{q\le Q}\tau(q)^j\ll_j Q(1+\log Q)^{2^j-1},
 \qquad
 \sum_{q\le Q}\frac{\tau(q)^j}{q}
            \ll_j(1+\log Q)^{2^j}
\end{equation*}
follow from $\tau(q)^j\le d_{2^j}(q)$ and expansion of the
ordered $2^j$-fold divisor function. One way to see the
prime-power inequality is to send each $j$-tuple in
$\{0,\ldots,e\}^j$ to the multiplicities of the $2^j$ membership
patterns in its $e$ successive initial-segment indicator vectors;
the multiplicities recover the $j$ coordinates. These estimates
and $\theta_*<1$ bound
$\sum_{q\le x^{\theta_*}}\tau(q)^{2D_0}
 |\mathcal E_q(F_x;b)|$ by $x$ times a fixed power of $\log x$
(round $2D_0+1$ upward to an integer). Cauchy--Schwarz, applied
as
\begin{equation*}
 \sum_q\tau(q)^{D_0}|\mathcal E_q(F_x;b(q))|
 \le(\sum_q|\mathcal E_q(F_x;b(q))|)^{1/2}
      (\sum_q\tau(q)^{2D_0}
                  |\mathcal E_q(F_x;b(q))|)^{1/2},
\end{equation*}
now proves Eq.~\eqref{eq:retained-five-prime-discrepancy} after using a
sufficiently large saving in the unweighted assertion.

Finally the literal retained family and $F_x$ agree off repeated
primes and the possible endpoint $p_4=x^\lambda$, by
Lemma~\ref{lem:five-prime-remainder-and-pair-majorant}. Their difference has
bounded labeling multiplicity. Any repeated prime lies between
$x^\lambda$ and $x^a$; if it equals the cofactor $p_5$, it
also equals one of the four explicit primes. For $(p,q)=1$,
the number of $n\in[x,2x]$ with $p^2\mid n$ and $n\equiv b\pmod q$
is at most $x/(p^2q)+1$; for $p\mid q$ it is zero.
Summing over $p$ and $q$, with the same fixed divisor weights,
and bounding the coprime means separately gives
\begin{equation*}
 O((x^{1-\lambda}+x^{\theta_*+a})(\log x)^{C_{D_0}}).
\end{equation*}
There is at most one prime equal to $x^\lambda$. The analogous
CRT bound with $p$ in place of $p^2$ is
$O((x^{1-\lambda}+x^{\theta_*})(\log x)^{C_{D_0}})$.
For the mean terms use
$\sum_p x/p^2\ll x^{1-\lambda}$, respectively $x/p=x^{1-\lambda}$,
and
$\sum_{q\le Q}\tau(q)^{D_0}/\varphi(q)\ll(\log Q)^{C_{D_0}}$.
Since $\lambda>0$ and $\theta_*+a<1$, all these errors save a
fixed power of $x$, hence every required logarithmic power.
This proves the assertion with the literal conventions restored.

For an application to a face, Lemma~\ref{lem:sharp_mask_family} gives a sufficient condition for every modulus of the retained $T_5$ term to lie in $\mathfrak A_J(x)$. For a signed sum, linearity of $\mathcal E_q$ and the triangle inequality give the sum of the individual discrepancy bounds. The estimate just proved supplies the $T_5$ summand in that sum.
\end{proof}

\subsection{The base Type II remainder}
An ordered five-prime error can admit several eligible pairs. We bound the positive remainder by counting those pairs.

\begin{lemma}[A positive base Type II remainder and its pair majorant]
\label{lem:five-prime-remainder-and-pair-majorant}
Keep $a:=0.41361$, $\lambda:=1-2a$, $L:=1-a$, and the literal
$\Gamma_5,E_1,E_2$ of Lemma~\ref{lem:ordered_five_prime_inputs}(a),(b). On all integers
define $T_5:=\Gamma _5-E_1\ge0$. Away from repeated primes and the
fixed lower roughness endpoint, it is the labeled five-prime count
\begin{equation*}
 n=p_1p_2p_3p_4p_5,\quad
 \lambda<\alpha _4<\alpha _3<\alpha _2<\alpha _1<a,\quad
 \alpha _1+\alpha _2<a,\quad p_5>p_4,\quad
 \alpha _2+\alpha _3+\alpha _4\le L.
\end{equation*}
Thus $1_{\mathbb P}-\Gamma _5-E_2$ is a pointwise minorant: it removes
the positive Type II contribution $T_5$ from the full pre-addback
minorant. A distribution estimate for the full minorant also requires estimates for its remaining terms. Define $\tau_x:=\log_x2$. For sufficiently large
$x$ with $\tau_x\le10^{-3}$, the combined-error bound
\begin{equation}
 \Gamma _5(n)+E_2(n)\le
 \sum_{\substack{p<q,\ pq\mid n\\p,q>x^\lambda,\ pq<x^{a+\tau_x}}}
 \max\{120(\log_x(pq)-.38)_+,\,\frac16\}\label{baseII:T5-pairs}
\end{equation}
holds for the strict squarefree count on $[x,2x]$. On all integers
$n\in[x,2x]$, for sufficiently large $x$, it holds after adding the
nonnegative remainder $R_5$ defined below to
the right side. Thus the additional pair weight is only
$(1/6-120(s-.38)_+)_+$, supported on
$[2\lambda,19/50+1/720]$.
\end{lemma}

\begin{proof}
The cofactor of $\Gamma _5$ exceeds one because the four explicit
primes have product below $x^{2a}<x$. It is prime for large $x$: a composite
cofactor would give six primes greater than $x^\lambda$, whereas
$6\lambda>1$. The condition $\alpha _3<\zeta$ is automatic from
$\alpha _3<\alpha _2<a/2<\zeta$. The displayed triple cut partitions
$\Gamma _5$ into $T_5$ and $E_1$, with positive signs.

For a fixed five-prime configuration define $s:=\log_xn=1+\sigma$ and
use the \emph{actual} threshold $a':=a+\sigma$, where
$0\le\sigma\le\tau_x$. A pair is long if its exponent sum is at
least $a'$. In a $T_5$ labeling, every pair among
$p_1,p_2,p_3,p_4$ is short. The remaining
condition gives
\begin{equation*}
 \alpha _1+\alpha _5=s-(\alpha _2+\alpha _3+\alpha _4)
 \ge a+(s-1)=a'.
\end{equation*}
Consequently there is a long edge and every long edge meets $p_5$.
Once $p_5$ is chosen, the other four labels are forced by their order.
If there is one long edge there are at most two choices. If there
are two or more, a common endpoint is unique and there is at most
one labeling. If there is no common endpoint there is no labeling.

Write the ordered exponents as $y_1<\cdots<y_5$.
The proof of Lemma~\ref{lem:hinge-majorant-for-pre-addback-error}, applied at this exact
$a'$, gives the following facts. If all pairs are short, then
$E_1\le4$, $E_2\le20$ and the hinge sum is at least $24$;
here $T_5=0$. If a long pair exists, $E_1=0$. A nonzero $E_2$
then forces $y_2+y_5<a'$, and its possible long-edge sets are
$\{45\}$, $\{35,45\}$ and $\{34,35,45\}$, with at most
$8,3,3$ labels, respectively. Their hinge lower bounds are
$11.8008$, $7.6476$ and $3.7344$; the middle bound uses only
$a'\le a+10^{-3}$.

For the first two graphs, $E_2+T_5\le10,4$ respectively, so
the hinge already suffices. The triangle has no common vertex,
so $T_5=0$ there. The only further graphs allowing a $T_5$
label are the stars $\{25,35,45\}$ and $\{15,25,35,45\}$.
In each, $E_2=0$ because $y_2+y_5\ge a'$, while $T_5\le1$
and at least six pairs are short. Their contribution is bounded
by $1/6$ times the number of short pairs. Every other long-edge
graph has $E_1=E_2=T_5=0$. The maximum weight dominates
the hinge in the first cases and the constant in the star cases.
This proves the combined bound with
short pairs defined by $a'$. Enlarging their range to $a+\tau_x$
only increases the positive majorant. The classification must be
performed at $a+\sigma$, not at the uniform padded endpoint.

For sharpness use $ (.173,.174,.175,.176,.302)$: there is one
$T_5$ label, no $E_1$ or $E_2$ label, exactly six short pairs,
and every short pair is below $.38$. Thus the hinge is zero and
a uniform pair ceiling smaller than $1/6$ on these six pairs fails. All comparisons
have strict slack on a relative neighborhood of the total-one
hyperplane.

For literal all-integer accounting let $R_5$ be the $\Gamma _5+E_2$
count restricted to a repeated prime or to $p_4=x^\lambda$ in
the $\Gamma _5$ term.
The asserted bound with $R_5$ added is then pointwise on all integers.
It has a fixed labeling bound and the same rough support.
Lemma~\ref{arc:repetitions} applies to the repeated-prime part, since
the repeated prime lies between $x^\lambda$ and $x^{a+o(1)}$.
It bounds its divisor-weighted progression sum by
$x^{1-\lambda+\epsilon}+x^{\theta+a+\epsilon}$ and its absolute
canonical-pairing contribution by $x^{1-\lambda+\epsilon}$.
For the other part there is at most one prime $p=x^\lambda$.
The identical CRT argument with $p$ in place of $p^2$ gives
$x^{1-\lambda+\epsilon}+x^{\theta+\epsilon}$ for the progression
sum and $x^{1-\lambda+\epsilon}$ for the absolute weighted pairing.
Fixed bounded canonical profiles have the needed $x^{o(1)}$
divisor bounds. The current inequalities $\theta+a<1$ and
$\lambda>0$ make all these negligible on the normalized scales.
Thus the bound includes the nonsquarefree terms of the minorant and controls their weighted contribution.

Every $T_5$ labeling has $p_1p_5$ equal to the largest pair of the
configuration: all other pairs not meeting $p_5$ are short, while
$p_1$ is largest among them. Its exponent $\gamma$ lies, in the
limit, in $[a,1-3\lambda]$.
\end{proof}

\subsection{The incidence band and omitted end ranges}
The exponent of an eligible pair must lie inside the incidence range with room for a fixed retreat.

\begin{lemma}[The full scalar incidence band with a fixed retreat]
\label{lem:type-ii-incidence-band}
Fix
\begin{equation*}
 \theta_* :=\frac{70041253412661}{131249450000000},\qquad
 \omega_*:=(\theta_*-1/2)/2,\qquad
 \delta:=10^{-8}.
\end{equation*}
The five strict scalar inequalities in Eq.~\eqref{eq:tools_incidence_range}
hold exactly when
\begin{gather*}
 L_*<\gamma<U_*,\\
 L_*:=\frac{3/2+40\omega_*+16\delta}{5}
     =\frac{71301191063283}{164061812500000},\\
 U_*:=\frac{1-4\omega_*-2\delta}{2}
     =\frac{122416390549689}{262498900000000}.
\end{gather*}
In particular, set the fixed rational endpoints
\begin{equation*}
 A:=L_*+10^{-8}
   =\frac{570409541631209}{1312494500000000},\qquad
 B:=U_*-10^{-8}
   =\frac{1224163879247}{2624989000000}.
\end{equation*}
Every $\gamma\in[A,B]$ satisfies all five inequalities in Eq.~\eqref{eq:tools_incidence_range} with fixed
strict margins. One may therefore define a single minorant that retains
the $T_5$ labels with $A<\log_x(p_1p_5)<B$ and omits their complement.
This lemma checks the parameter inequalities. Theorem~
\ref{thm:retained-five-prime-distribution} verifies the coefficient,
auxiliary Siegel--Walfisz and sharp-mask hypotheses for the retained
positive $T_5$ family on the source's explicit witness classes,
including strong triple dense moduli with a strict density retreat.
For a fixed profile, Lemma~\ref{lem:common-factor-partition-for-pair-band} gives a sufficient factorization test for each full modulus $Wq$ throughout the retained $T_5$ band. For any further signed block, the applicable distribution estimate must cover the moduli generated by that block.
\end{lemma}

\begin{proof}
The three lower walls are
$12\omega_*+6\delta$, $16\omega_*+7\delta$, and $L_*$.
Direct rational subtraction gives
\begin{equation*}
 L_*-(12\omega_*+6\delta)
 =\frac{152708872498467}{656247250000000}>0,\qquad
 L_*-(16\omega_*+7\delta)
 =\frac{217087163618769}{1312494500000000}>0.
\end{equation*}
The two upper walls are $1/2-2\omega_*$ and $U_*$; the former
exceeds the latter by $\delta>0$. Thus their intersection is exactly
$(L_*,U_*)$. Its width is
$41672424242181/1312494500000000>2\cdot10^{-8}$, so $A<B$.
On the closed interval $[A,B]$, the principal lower condition has
margin at least $5\cdot10^{-8}$ and the condition
$2\gamma+4\omega_*+2\delta<1$ has margin at least $2\cdot10^{-8}$.
The preliminary upper condition has margin at least $2\cdot10^{-8}$;
the remaining two lower margins are the displayed positive differences
plus $10^{-8}$.

These endpoints are fixed independently of $x$. Lemma~\ref{lem:incidence_type_ii_tool}
is uniform on compact subsets of the strict range. Fix the endpoint
retreats before choosing the smaller dispersion and divisor-loss retreats. The limiting intervals
with zero retreat must not be substituted for this fixed minorant.
\end{proof}

Keeping only the interior pair exponents leaves two end ranges whose combined weight must be bounded.

\begin{lemma}[Omission of the end ranges of the five-prime family]
\label{lem:five_prime_end_ranges}
Retain the labels with $A<\gamma<B$, using the fixed $A,B$ in
Lemma~\ref{lem:type-ii-incidence-band}, and let $T_{5,\mathrm{out}}$ be
the complement.

The function $1_{\mathbb P}-E_1-E_2-T_{5,\mathrm{out}}$ is a pointwise minorant for $1_{\mathbb P}$ and the error satisfies Eq.~\eqref{baseII:T5-pairs}.
\end{lemma}
\begin{proof}
Each omitted label belongs to the original nonnegative five-prime sum. Thus $0\le T_{5,\mathrm{out}}\le T_5$. The first inequality preserves the pointwise minorant since $E_1,E_2$ are nonnegative, and the second preserves the positive pair majorant of Eq.~\eqref{baseII:T5-pairs}. The retained labels still consist of the original prime pair and complementary prime triple.
\end{proof}

\subsection{Coefficient bounds and divisor witnesses}
Applying distribution estimates after separation requires coefficient bounds for products of prime-window weights.

\begin{lemma}[Prime windows satisfy the full coefficient hypothesis]
\label{lem:prime-window-siegel-walfisz-bound}
Fix $k\ge1$, $\epsilon>0$, $C,D>0$, and fixed positive support
constants $c_0<C_0$. Let $x^\epsilon\le P_i\le x^C$ and let
$w_i$ be supported in $[c_0P_i,C_0P_i]$, with
\begin{equation*}
 \|w_i\|_\infty+\operatorname{Var}(w_i)\ll(\log x)^D.
\end{equation*}
Here total variation includes the jumps at the support endpoints.
Define $a_i(n):=1_{\mathbb P}(n)w_i(n)$, $f:=a_1*\cdots*a_k$ and
$N:=\prod_iP_i$. Then, uniformly in these weights, for every fixed $H>0$, all integers
$q,r\ge1$, and every primitive $b$ modulo $q$,
\begin{equation}
 |\mathcal E_q(f1_{(\cdot,r)=1};b)|
 \ll_{H,k,\epsilon,C,D,c_0,C_0}
       \tau(qr)N(\log x)^{-H}.\label{eq:prime-window-coprime-discrepancy}
\end{equation}
Moreover $f$ is supported at scale $N$ and
$|f(n)|\ll k!(\log x)^{kD}$. In particular it satisfies the
divisor and auxiliary-coprimality hypotheses of
Lemma~\ref{lem:incidence_type_ii_tool} with a fixed divisor exponent.
\end{lemma}

\begin{proof}
For every fixed $J,B_0>0$, Lemma~\ref{lem:tools_prime_progressions} gives, uniformly for intervals $I$ in
$[c_0P,C_0P]$ and $q\le(\log x)^{B_0}$,
\begin{equation}
 |\sum_{p\in I,\ p\equiv b\ (q)}1
 -\frac1{\varphi(q)}\sum_{p\in I,\ (p,q)=1}1|
 \ll_{J,B_0,\epsilon,c_0,C_0}P(\log x)^{-J}.\label{eq:prime_window_discrepancy}
\end{equation}
Indeed $\log P\asymp\log x$, and interval estimates follow by
subtracting uniform prefix estimates at the two endpoints. The
interval is allowed to be arbitrarily short: the error is measured
against the ambient scale $P$, not the length of $I$.
Stieltjes partial summation multiplies the bound in Eq.~\eqref{eq:prime_window_discrepancy} by at most a fixed
multiple of $\|w\|_\infty+\operatorname{Var}(w)$.
Imposing $(p,r)=1$ removes at most $\omega(r)\le\tau(r)$ primes.
Its effect on the discrepancy is at most
$2\tau(r)\|w\|_\infty$. Since $P\ge x^\epsilon$, this is
absorbed into $\tau(r)P(\log x)^{-J}$ after increasing the saving
used in the prime input. Thus the weighted single-prime assertion,
including arbitrary auxiliary $r$, holds with every saving.

For the convolution write $g:=a_1*\cdots*a_{k-1}$; when $k=1$
the identity in Eq.~\eqref{eq:coprime_discrepancy_convolution} means just the single-prime assertion. Exact
expansion of the two coprime sums gives
\begin{equation}
 \mathcal E_q(f1_{(\cdot,r)=1};b)
 =\sum_{(m,qr)=1}g(m)
       \mathcal E_q(a_k1_{(\cdot,r)=1};b\overline m).\label{eq:coprime_discrepancy_convolution}
\end{equation}
If $(m,q)>1$, no term can belong to a primitive progression or to
its coprime mean; if $(m,r)>1$, the auxiliary restriction removes
it. Hence no unwanted terms have been dropped from Eq.~\eqref{eq:coprime_discrepancy_convolution}.
Also
\begin{equation*}
 \sum_m|g(m)|\le\prod_{i<k}\sum_p|w_i(p)|
       \ll(\prod_{i<k}P_i)(\log x)^{(k-1)D}.
\end{equation*}
Using an appropriately stronger single-prime saving proves
Eq.~\eqref{eq:prime-window-coprime-discrepancy} for $q\le(\log x)^{B_0}$.

For the remaining $q$, use the fact that each integer has at most $k!$ ordered representations as a product of $k$ primes, including repetitions.
Consequently $|f(n)|\ll k!(\log x)^{kD}$ and elementary lattice
counting gives, uniformly in $r$,
\begin{equation*}
 |\mathcal E_q(f1_{(\cdot,r)=1};b)|
 \ll(\log x)^{kD}
          (\frac Nq+1+\frac N{\varphi(q)}).
\end{equation*}
The elementary inequality
$q/\varphi(q)=\prod_{p\mid q}p/(p-1)\le2^{\omega(q)}\le\tau(q)$
shows that, for $q>(\log x)^{B_0}$ with
$B_0>H+kD+1$, this is at most
$O(\tau(qr)N(\log x)^{-H})$. The isolated $1$ is absorbed because
$N\ge x^{k\epsilon}$. The divisor exponent is $1$ and does not
depend on $H$.

Indicators of arbitrary subintervals have bounded variation, so
the estimate just proved applies to the sharp windows used
below. It also permits weights $p^{it}$ on such windows when
$|t|$ is bounded by a fixed power of $\log x$: their variation
has the same type of bound. No assertion about arbitrary
arithmetic twists or arbitrary thinning of primes is being made. Indeed, extending a sharp interval by zero adds at most two jumps, and $|\d(x^{it})/\d x|=|t|/x$ has integral $|t|\log(b/a)$ on $[a,b]$.
\end{proof}

A positive envelope controls the sharp ordering and pair-selection conditions in the five-prime sum.

\begin{lemma}[A positive envelope for the exact five-prime masks]
\label{lem:five-prime-mask-boundary-envelope}
Fix the $a,\lambda,L,A,B$ of
Lemma~\ref{lem:five-prime-remainder-and-pair-majorant} and
Lemma~\ref{lem:type-ii-incidence-band}. Let $\mathcal D_x$ be the real
region whose prime points satisfy
\begin{gather*}
 x\le p_1p_2p_3p_4p_5\le2x,\qquad
 x^\lambda<p_4<p_3<p_2<p_1<x^a,\qquad p_5>p_4,\\
 p_1p_2<x^a,\qquad p_2p_3p_4\le x^L,\qquad
 x^A<p_1p_5<x^B,
\end{gather*}
and require all five coordinates to be distinct. Partition each
coordinate range $[x^\lambda,2x]$ into disjoint half-open
multiplicative intervals of ratio $1+\nu$, where
$\nu:=(\log x)^{-K}$ and $K>0$ is fixed. Take all product boxes
meeting $\mathcal D_x$, and call a box a boundary box if it is
not wholly contained in $\mathcal D_x$. Let $G_\partial(n)$ count
all prime tuples in these boundary boxes, without imposing any
of the masks again. Then
\begin{equation}
 \sum_nG_\partial(n)
 \ll_K \nu x(\log x)^4+x^{1-\lambda}(\log x)^4.\label{eq:five-prime-boundary-box-mass}
\end{equation}
There are $O_K((\log x)^{5(K+1)})$ boxes. In every box meeting
$\mathcal D_x$, the total scale is comparable to $x$ and the
scale of coordinates $1,5$ lies in a fixed compact subinterval
of the strict incidence band $(L_*,U_*)$ for sufficiently large
$x$.
\end{lemma}

\begin{proof}
Every boundary is a fixed monomial equality
$\prod_i t_i^{c_i}=C_x$, with bounded integer $c_i$, not all zero.
This includes the order and distinctness boundaries, for which
$C_x=1$ and two coefficients are $1,-1$. Any box crossing such
a boundary lies in its multiplicative $1+O(\nu)$ strip. There
are only finitely many boundary types.

For one strip choose an index with $c_i\ne0$ and fix the other
four integer coordinates, whose product is $R$. The strip restricts
the selected coordinate to one interval of length
$O(\nu x/R)$, since the whole product is comparable to $x$.
It therefore allows $O(\nu x/R+1)$ integers. All coordinates
are at least $x^\lambda$, up to an immaterial fixed factor, so
$R\ll x^{1-\lambda}$. Summing $1/R$ over the four coordinates
costs at most $O((\log x)^4)$. The number of four-tuples with
product at most $Y$ is $O(Y(1+\log Y)^3)$: fix three
coordinates and bound the fourth by $Y$ divided by their product.
This proves Eq.~\eqref{eq:five-prime-boundary-box-mass}, even with primes replaced
by all positive integers. Boundary intersections and exact equality
points are included in the bound in Eq.~\eqref{eq:five-prime-boundary-box-mass}; neither smoothness
nor a prime theorem in short intervals is used.

There are $O_K((\log x)^{K+1})$ intervals per coordinate. If $P_i$
denotes the lower endpoint of a box meeting $\mathcal D_x$, then
\begin{equation*}
 (1+\nu)^{-5}x\le\prod_iP_i\le2x,
 \qquad A-\frac{2\log(1+\nu)}{\log x}
       \le\log_x(P_1P_5)\le B.
\end{equation*}
Since $A=L_*+10^{-8}$ and $B=U_*-10^{-8}$ are fixed,
the pair exponent eventually belongs to
$[L_*+5\cdot10^{-9},U_*-5\cdot10^{-9}]$. All five strict
incidence inequalities hold uniformly on this fixed compact
interval, so Lemma~\ref{lem:incidence_type_ii_tool} applies uniformly once its coefficient and modulus hypotheses are verified.
\end{proof}

The divisor witnesses for the incidence estimate must survive insertion of the pre-sieving factor.

\begin{lemma}[Uniform divisor witnesses, including a small presieving factor]
\label{lem:incidence-witnesses-with-presieving}
Define $\omega:=(\theta_*-1/2)/2$, and let $J$ be a fixed closed interval
strictly inside the incidence band of Lemma~\ref{lem:type-ii-incidence-band}
and containing $[A,B]$ in its interior. Fix $0<\delta'<\delta$.
Write $D^{(r)}(y)$ for the strong recursive dense class: for every
allocation $j+k=r-1$ and target $1\le V\le yn$, a member $n$ admits
$n=ab$, with $V/y\le b\le V$, $a\in D^{(j)}(y)$ and
$b\in D^{(k)}(y)$; $D^{(0)}(y)$ contains all positive integers.

For sufficiently small fixed $\epsilon>0$, uniformly for
$\gamma\in J$, every squarefree $Q=Wq$ with
\begin{equation*}
 x^{1/2-\epsilon}\le Q\le x^{\theta_*},\qquad
 (W,q)=1,\quad 1\le W\le x^\epsilon,\quad
 q\in D^{(3)}(x^{\delta'})
\end{equation*}
has divisors $r\mid Q$, $u\mid Q/r$, $d\mid r$ satisfying
\begin{equation}
\begin{aligned}[b]
x^{\gamma-3\epsilon-\delta}&<r<x^{\gamma-3\epsilon},\\
 x^{1-\gamma-6\epsilon-\delta}/Q&<u<x^{1-\gamma-6\epsilon}/Q,\\
 r^2x^{2-\gamma-52\epsilon-\delta}/Q^4
 &<d<r^2x^{2-\gamma-52\epsilon}/Q^4. \end{aligned}\label{eq:uniform-divisor-witness-windows}
\end{equation}
Thus $Q$ belongs to the witness class of Definition~\ref{def:incidence_parameters}
for every $\gamma\in J$. In particular this includes every fixed
presieving family $W=x^{o(1)}$ once $x$ is sufficiently large.
\end{lemma}

\begin{proof}
The strict incidence inequalities give
\begin{equation*}
 \kappa:=\min_{\gamma\in J}
 \{\gamma,\tfrac12-\gamma-2\omega,
                  \gamma-8\omega-2\delta'\}>0.
\end{equation*}
Choose
\begin{equation*}
 0<\eta\le\min\{(\delta-\delta')/8,\kappa/16\},\qquad
 0<\epsilon\le\min\{(\delta-\delta')/128,\kappa/128\}.
\end{equation*}
They may be decreased to meet the source estimate's fixed strict
retreat conditions. Apply the allocation $(1,1)$ in the definition
of $D^{(3)}$ at target $x^{\gamma-3\epsilon-\eta}$.
This target lies between $1$ and $q$: indeed
$q=Q/W\ge x^{1/2-2\epsilon}$, whereas $\sup J<1/2$.
It produces $q=rq_1$, with $r,q_1\in D^{(1)}(x^{\delta'})$, and
\begin{equation*}
 x^{\gamma-3\epsilon-\eta-\delta'}
 \le r\le x^{\gamma-3\epsilon-\eta}.
\end{equation*}
The first strict window follows from $0<\eta<\delta-\delta'$.

In $q_1$ and $r$, respectively, use the singly dense targets
\begin{equation*}
 U:=x^{1-\gamma-6\epsilon-\eta}/Q,
 \qquad D:=r^2x^{2-\gamma-52\epsilon-\eta}/Q^4.
\end{equation*}
Their lower exponents are at least
$\kappa-6\epsilon-\eta$ and
$\kappa-58\epsilon-3\eta$, both positive. Their ratios to the
available factors obey
\begin{equation}
 U/q_1\le x^{-6\epsilon-2\eta},\qquad
 D/r\le x^{-51\epsilon-2\eta}.\label{eq:split_modulus_ratios}
\end{equation}
Here the first bound in Eq.~\eqref{eq:split_modulus_ratios} uses $W\le x^\epsilon$ and
$Q\ge x^{1/2-\epsilon}$; the second uses the latter inequality.
Hence both targets belong to the legal singly dense ranges.
Choose $u\mid q_1$ in $[Ux^{-\delta'},U]$ and
$d\mid r$ in $[Dx^{-\delta'},D]$.
Again $0<\eta<\delta-\delta'$ gives the two strict windows.
Every choice is uniform in $\gamma\in J$, and $u\mid Q/r$ because
$q_1\mid Q/r$. This construction does not assume that arbitrary
divisors preserve the same dense-divisibility parameter.
\end{proof}

\subsection{Admissible moduli and factor partitions}
A common family of moduli lets us pass from separated weights back to the sharp masks.

\begin{lemma}[A common modulus family for the sharp masks]
\label{lem:sharp_mask_family}
\label{def:retained_modulus_family}
Fix such a compact $J$ and a sufficiently small fixed $\epsilon$.
Let $\mathfrak Q_J(x)$ be the squarefree $Q\le x^{\theta_*}$ such
that either $Q<x^{1/2-\epsilon}$, or the three windows in
Eq.~\eqref{eq:uniform-divisor-witness-windows} have witnesses for
\emph{every} $\gamma\in J$. Witnesses may depend on $Q$ and
$\gamma$. This is an intersection of source classes; admitting
a modulus for only one box exponent would not cover the other boxes.

For the compact band $J$ specified above, $\mathfrak Q_J(x)$ contains the following subclass.

\begin{equation*}
 \{Wq\le x^{\theta_*}:Wq\text{ squarefree},\ (W,q)=1,
             W\le x^\epsilon,\ q\in D^{(3)}(x^{\delta'})\}.
\end{equation*}
\end{lemma}
\begin{proof}
Apply Lemma~\ref{lem:incidence-witnesses-with-presieving} for each $\gamma\in J$. Its uniform strict inequalities give all three required windows for each modulus in the displayed class.

All sufficiently fine logarithmic boxes from
Lemma~\ref{lem:five-prime-mask-boundary-envelope}, including its boundary boxes,
have their shorter-factor exponent in $J$. Thus the same modulus
family is available throughout the sharp-mask argument.
\end{proof}

We assign prime factors of the modulus to four bins to construct the required divisors.

\begin{lemma}[A four-bin criterion for the incidence witnesses]
\label{lem:four-bin-incidence-witnesses}
Let $x>1$, $\epsilon,\eta,\delta>0$, with $4\eta<\delta$,
and let $Q$ be squarefree. Define $t:=\log_x Q$ and fix $\gamma$.
Define
\begin{align*}
 c_1&:=\gamma+2-4t-58\epsilon-6\eta,&
 c_2&:=4t-2+55\epsilon+5\eta,\\
 c_3&:=1-\gamma-t-6\epsilon-\eta,&
 c_4&:=2t-1+9\epsilon+2\eta.
\end{align*}
Suppose that there is a factorization into pairwise coprime factors
\begin{equation*}
 Q=G B_1B_2B_3B_4,
 \qquad P^+(G)\le x^\eta,
 \qquad \log_x B_i\le c_i\quad(1\le i\le4).
\end{equation*}
The smoothness condition is vacuous for $G=1$.
Then $Q$ has divisors $r\mid Q$, $u\mid Q/r$, $d\mid r$ with
\begin{align*}
 x^{\gamma-3\epsilon-\delta}&<r<x^{\gamma-3\epsilon},\\
 x^{1-\gamma-6\epsilon-\delta}/Q&<u<x^{1-\gamma-6\epsilon}/Q,\\
 r^2x^{2-\gamma-52\epsilon-\delta}/Q^4
 &<d<r^2x^{2-\gamma-52\epsilon}/Q^4.
\end{align*}
Thus $Q$ satisfies the divisor conditions in Eq.~\eqref{eq:tools_incidence_windows}.
\end{lemma}

\begin{proof}
We use the following elementary smooth-divisor fact. If $H$ is
$Y$-smooth and $1\le Z\le H$, then $H$ has a divisor in
$[Z/Y,Z]$. List its prime factors with multiplicity and multiply
until the next prime would first exceed $Z$. The preceding product
is at least $Z/Y$; if the entire list is exhausted, use $H$.
The empty product handles $Z=1$ and $H=1$.

Write $b_i:=\log_x B_i$ and $a_i:=c_i-b_i\ge0$.
The displayed capacities satisfy $\sum_i c_i=t$, hence
$\sum_i a_i=\log_x G$. Apply the smooth-divisor fact successively
to the remaining part of $G$, with targets $x^{a_1}$,
$x^{a_2}$, and $x^{a_3}$. Every target is available: previous
choices have used no more than their target exponents, so the
remaining smooth mass is at least the sum of the remaining $a_i$.
We obtain pairwise coprime divisors $G_1,G_2,G_3$ such that
\begin{equation*}
 \log_x G_i=a_i-e_i,\qquad 0\le e_i\le\eta.
\end{equation*}
Define $A_i:=B_iG_i$ for $i=1,2,3$, and absorb the unused smooth
factor into $A_4$. Thus $Q=A_1A_2A_3A_4$ and
$\log_x A_i=c_i-e_i$ for $1\le i\le3$.
Choose $r:=A_1A_2$, $u:=A_3$, and $d:=A_1$.
All required divisibilities follow from this factorization.

Define $R_0:=\gamma-3\epsilon-\eta$. Since $c_1+c_2=R_0$,
the distance of $\log_x r$ below its required upper endpoint is
\begin{equation*}
 (\gamma-3\epsilon)-\log_x r=\eta+e_1+e_2\in[\eta,3\eta].
\end{equation*}
The corresponding distance for $u$ is $\eta+e_3\in[\eta,2\eta]$.
Finally $c_1=2R_0+2-\gamma-4t-52\epsilon-4\eta$, so
\begin{equation*}
 (2\log_x r+2-\gamma-4t-52\epsilon)-\log_x d
   =4\eta-e_1-2e_2\in[\eta,4\eta].
\end{equation*}
Every distance is strictly between $0$ and $\delta$.
Exponentiation proves all three strict windows.
\end{proof}

Endpoint capacity tests allow the same partition to serve every exponent in a compact pair interval.

\begin{lemma}[One factor partition covers a compact pair band]
\label{lem:common-factor-partition-for-pair-band}
Define $J:=[\gamma_-,\gamma_+]$. In Lemma~\ref{lem:four-bin-incidence-witnesses} it suffices
to impose the first capacity at $\gamma_-$, the third capacity
at $\gamma_+$, and the second and fourth capacities as written.
The same factors $G,B_1,B_2,B_3,B_4$ then provide witnesses for
every $\gamma\in J$; the allocated smooth divisors may depend on
$\gamma$. If $Q$ also satisfies the size and squarefreeness
conditions of $\mathfrak Q_J(x)$, then $Q\in\mathfrak Q_J(x)$.
\end{lemma}

\begin{proof}
Only $c_1$ and $c_3$ depend on $\gamma$. The former is increasing
and the latter decreasing, so their stated endpoint conditions
imply all four capacity conditions throughout $J$.
Apply the lemma separately at each $\gamma$.

The test must hold for every relevant least common multiple and retained coefficient pairing. Other signed minorant blocks retain their own distribution hypotheses.
\end{proof}

\subsection{Volumes and mean of the refined minorant}
We compute the volumes of the end ranges to quantify the cost of omitting them.

\begin{lemma}[The volumes of the omitted five-prime ranges]
\label{lem:omitted_pair_volumes}
In the coordinates $w:=3t_1+2t_2+t_3$, $u:=a-2/5$, $\lambda:=1-2a$, the cumulative coordinate volume of the five-prime polytope is

\begin{equation*}
 V(w)=\frac{5w^3}{36}-\frac{11w^4}{432}
             +\frac{(2w-5)_+^4}{384},\qquad 0\le w\le5,
\end{equation*}
and $V(5)=10625/3456$.

The omitted coordinate volumes are $V(5)-V((1-3\lambda-A)/u)$ and $V((1-3\lambda-B)/u)$.
\end{lemma}
\begin{proof}
Define $u:=a-2/5$ and define
\begin{equation*}
 \alpha _4:=\lambda+u t_1,\quad
 \alpha _3:=\lambda+u(t_1+t_2),\quad
 \alpha _2:=\lambda+u(t_1+t_2+t_3),\quad
 \alpha _1:=\lambda+u(t_1+t_2+t_3+t_4).
\end{equation*}
Eliminating $\alpha _5$ leaves the polytope
\begin{equation}
 t_j\ge0,\quad 5t_1+3t_2+2t_3+t_4\le10,\quad
 2t_1+2t_2+2t_3+t_4\le5,\quad 3t_1+2t_2+t_3\le5.\label{eq:omitted_pair_polytope}
\end{equation}
The coordinate Jacobian is $u^4$. For a direct volume computation define
$w:=3t_1+2t_2+t_3\in[0,5]$. The first upper bound in Eq.~\eqref{eq:omitted_pair_polytope} is redundant:
the second gives
$5t_1+3t_2+2t_3+t_4\le5+3t_1+t_2\le5+w\le10$.
At fixed $w$, $(t_1,t_2)$ lies in
$3t_1+2t_2\le w$, and the $t_4$ interval has length
$(5-2w+4t_1+2t_2)_+$. Integrating the untruncated affine function
over this triangle gives $5w^2/12-11w^3/108$.
When $w>5/2$, its negative corner is the triangle
$4t_1+2t_2<2w-5$, contained in the original triangle for $w\le5$;
the integral of its negative part in absolute value is $(2w-5)^3/48$.
Thus the cumulative coordinate volume is
\begin{equation*}
 V(w)=\frac{5w^3}{36}-\frac{11w^4}{432}
             +\frac{(2w-5)_+^4}{384},\qquad 0\le w\le5,
\end{equation*}
and $V(5)=10625/3456$.
Furthermore
$\gamma=1-3\lambda-u(3t_1+2t_2+t_3)$, so the omitted parts are
obtained by two additional rational half-spaces. Their exact volumes
are $V(5)-V(w_A)$ and $V(w_B)$, respectively, where
\begin{equation*}
 w_A:=(1-3\lambda-A)/u,\qquad w_B:=(1-3\lambda-B)/u.
\end{equation*}
There is no additional factorial or Euclidean hyperplane-area factor:
the coordinates already describe the actual labeled count.
The usual prime-density integral applies on this compact rough region.
\end{proof}

Simplex bounds for a reciprocal product turn these volumes into directed bounds for the prime densities.

\begin{lemma}[Convex simplex integration]
\label{lem:convex-simplex-integration}
Let $P$ be a bounded four-dimensional polytope, and let
$\alpha_1,\ldots,\alpha_5$ be positive affine functions on $P$.
Define $g(t):=\prod_{i=1}^5\alpha_i(t)^{-1}$.
For any four-simplex $S\subseteq P$ with vertices $v_0,\ldots,v_4$,
centroid $c_S$ and coordinate volume $|S|$,
\begin{equation}
 |S|g(c_S)\le\int_S g(t)\,\d t
 \le\frac{|S|}{5}\sum_{j=0}^4g(v_j).\label{eq:simplex_density_bounds}
\end{equation}
The bounds in Eq.~\eqref{eq:simplex_density_bounds} add over a simplex partition. They remain valid after
any finite sequence of midpoint edge bisections, with each child
assigned half its parent's volume.
\end{lemma}

\begin{proof}
For $G(\alpha):=\prod_i\alpha_i^{-1}$ and any real vector $z$,
\begin{equation*}
 z^{\top}\nabla^2G(\alpha)z
 =G(\alpha)[
   (\sum_i\frac{z_i}{\alpha_i})^2
       +\sum_i\frac{z_i^2}{\alpha_i^2}]\ge0.
\end{equation*}
Thus $G$, and hence its affine pullback $g$, is convex.
Its supporting tangent plane at $c_S$ integrates to $|S|g(c_S)$,
because the mean of $t-c_S$ on the simplex is zero. For the upper
bound, write each point in barycentric coordinates and use
$g(\sum_j\lambda_jv_j)\le\sum_j\lambda_jg(v_j)$.
Each barycentric coordinate has integral $|S|/5$.
Midpoint bisection divides a simplex into two with disjoint interiors;
linearity of its determinant in the bisected edge gives equal volumes.
\end{proof}

Applying the integration bounds to the retained and omitted regions encloses the mean deficit.

\begin{lemma}[Mean enclosures for the refined minorant]
\label{lem:refined_minorant_means}
The resulting mean enclosures are
\begin{equation*}
\begin{array}{c|c|c}
 \text{region}&\text{lower endpoint}&\text{upper endpoint}\\\hline
 E_1&0.00001555101263995211&0.00001555202526278739\\
 E_2&0.00059030108797090489&0.00059056441765141780\\
 T_{5,\mathrm{low}}&0.00010162295775786581&0.00010163577183943514\\
 T_{5,\mathrm{high}}&0.00001804887894920499&0.00001805208043266045
\end{array}
\end{equation*}
Thus the total mean deficit $\kappa_1$ of
$1_{\mathbb P}-E_1-E_2-T_{5,\mathrm{out}}$ satisfies
\begin{equation*}
 0.00072552393731792781\le\kappa_1
 \le0.00072580429518630076.
\end{equation*}
\end{lemma}
\begin{proof}
Define $u:=a-2/5$ and $\lambda:=1-2a$ as above.
For $E_1,E_2$ use coordinates
\begin{equation*}
 \alpha_i:=1/5+uz_i\quad(1\le i\le4),\qquad
 \alpha_5:=1/5-u\sum_{i=1}^4z_i.
\end{equation*}
For $E_2$, the five physical prime labels are $2,3,4,5,6$ rather
than $1,2,3,4,5$; this relabeling leaves the symmetric density unchanged.
Both domains have $z_i\ge-2$ and $\sum_i z_i\le2$.
The additional inequalities for $E_1$ are
\begin{equation*}
 z_1\ge z_2\ge z_3\ge z_4,\qquad
 z_1+z_2+z_3+2z_4\le0,\qquad
 z_1+z_2\le1,\qquad z_2+z_3+z_4\ge-1.
\end{equation*}
Those for $E_2$ are
\begin{equation*}
 z_1\ge z_2,\quad z_3\ge z_2,\quad
 z_1+z_2+z_3+2z_4\le0,\quad
 z_1+z_3\le1,\quad z_2+z_3+z_4\ge-1.
\end{equation*}
These are the literal labeled five-prime regions. Their coordinate
volumes are $125/864$ and $3125/576$, respectively.
For the two omitted $T_5$ ranges, use the $t$-coordinate polytope
above and intersect it with $w\ge w_A$ and $w\le w_B$, respectively,
where
\begin{equation*}
 w_A:=\frac{1-3\lambda-A}{u},\qquad
 w_B:=\frac{1-3\lambda-B}{u},\qquad
 w:=3t_1+2t_2+t_3.
\end{equation*}
Their volumes are $V(5)-V(w_A)$ and $V(w_B)$, with $V$ given above.
In every case the coordinate Jacobian is $u^4$. No additional
labeling factorial or hyperplane-area factor is inserted.

For completeness, the exact partition is obtained as follows.
Enumerate every intersection of four independent boundary planes
and retain precisely the feasible points. These exhaust the vertices
of the bounded full-dimensional polytope. Intersect the vertex sets
of its supporting walls to obtain its face lattice. For each maximal
flag $F_0\subset F_1\subset\cdots\subset F_4$, take the simplex
whose vertices are the barycenters of these five faces. Coning the
subdivided facets to the interior barycenter proves inductively that
these simplices partition the polytope. Their volumes are the absolute
four-dimensional determinants divided by $24$.

Perform six generations of midpoint edge bisection, each time choosing
an edge of greatest squared length in the five physical $\alpha$
coordinates. Ties are settled by the fixed vertex order. This length
rule affects efficiency only; Lemma~\ref{lem:convex-simplex-integration} proves validity for
every choice. There are respectively $11520$, $11520$, $16128$ and
$12288$ final simplices. All vertices, centroids, volumes and density
values are rational. Multiply each simplex bound by $u^4$, round its
lower endpoint down and its upper endpoint up to multiples of
$2^{-160}$, and then sum the resulting integers. This includes the
rounding error of every one of the $51456$ terms.

The upper bound used subsequently is the exact summed dyadic endpoint,
not a sum of the displayed rounded rows. This bounds all four actual
mean integrals; it is not obtained by rescaling a previous mean bound.
The pointwise repeated-prime and fixed-endpoint remainders retain
their previously proved weighted estimates. Fixed finite-$x$ shifts
have zero limiting volume on these compact rough regions, as in the
original prime-density calculation.
\end{proof}

\subsection{The sixth trace for the shared matrix}
\label{sec:hereditary:primitive-trace}\label{app:hereditary-proof}
We realize the shared-prime matrix column as a trace function to study its correlations.

\begin{lemma}[Fixed-column realization]\label{her:self:fixed-column}
We derive the two-term estimate for the matrix on the shared prime factors. All coefficient sheaves are taken with an embedding in $\mathbb C$ as in Lemma~\ref{def:correlation_inputs}.
For a finite field $E$ of order $q$ and $G=E^\times$, write $K_q(z)=q^{-1}\sum_{x,y\in G}\psi_E(x+y+z/(xy))$. The raw local kernel is $C_E(A,B,\allowbreak 1)$ of Lemma~\ref{def:physical_correlation_sum}. At nonzero additive frequency $c$, the substitution $h'=ch$ in that definition gives $C_E(A,B,c)=C_E(A/c,B/c,\allowbreak 1)$. Write $P=C_E+\kappa_q$ at frequency one, with $\kappa_q=1+q^{-1}+q^{-2}$.

We identify the group acting on a single column by two ordinary Fourier transforms.

For every nonzero $B$ there is a geometrically irreducible fixed-column sheaf $\mathcal E_B=\mathcal Q_B(1)$ of weight zero on $\mathbb G_m$. For $A\ne0$ its trace $t_B$ satisfies
\[
 P(A,B)=\epsilon_q\sqrt q\,t_B(A)+b_q(B),\qquad
 |\epsilon_q|=1,\qquad |b_q(B)|\ll1.
\]
The scalar $b_q(B)$ is independent of $A$. The conductor is bounded uniformly in $B$ and the characteristic $p\ge7$.
\end{lemma}
\begin{proof}
Write $G_p=\mathbb F_p^\times$ and $C(A,B)=C_{\mathbb F_p}(A,B,\allowbreak 1)$.
Write
\[
 J(z)=p^{-1/2}\sum_{v\in G_p}e_p(v+z/v),\qquad J(0)=-p^{-1/2}.
\]
Define $f(t):=J(B/(1+t))$ for $t\ne-1$ and $f(-1)=0$.
Opening the rank-three Kloosterman sum gives
\begin{equation}
 \sum_{h\in G_p}\overline{K_p(Bh)}e_p(vh)
 =\begin{cases}\sqrt p J(B/v)-p^{-1},&v\ne0,\\-p^{-1},&v=0.
 \end{cases}\label{eq:fixed_column_transform}
\end{equation}
For the first case, additive orthogonality imposes the product
condition on the two opened variables; the remaining sum is the
displayed rank-two sum. In the second case no such product
condition can hold. Substituting Eq.~\eqref{eq:fixed_column_transform} into the other
rank-three sum yields
\[
 C(A,B)=p^{-1/2}S(A)-p^{-2},\qquad
 S(A)=\sum_{x,y\in G_p}e_p(x+y)f(A/(xy)).
\]
The constant term is $-p^{-2}$ because
$\sum_{x,y\in G_p}e_p(x+y)=1$.

Define $g(z):=J(Bz/(1+z))$ for $z\ne-1$, with $g(-1)=0$,
and define the full additive transform
\[
 h(s)=-\sum_{z\in\mathbb F_p}g(z)e_p(sz).
\]
The change of variables $u=x/A$, $z=xy/A$ in $S(A)$ gives
\[
 S(A)=-\sum_{u\in G_p}e_p(Au)h(1/u)-p^{-1/2}.
\]
Indeed the inner restricted transform of $g$ is
$p^{-1/2}-h(1/u)$, and $\sum_{u\in G_p}e_p(Au)=-1$.

We next identify the geometric properties of these transforms,
including their extensions at zero. The normalized rank-two
Kloosterman sheaf is geometrically irreducible and pure of weight
zero, with one unipotent Jordan block at zero and slopes $1/2$
at infinity~Lemma~\ref{lem:her_fourier_inputs}.
Choose the arithmetic constant twist so that its prime-field
trace is $J$. Pull back by the automorphism
$z\mapsto Bz/(1+z)$ and take its middle extension $\mathcal G_B$
to the affine line. Its trace is exactly $g$: its stalk at $-1$
is zero, and its stalk at zero has trace $-p^{-1/2}$.
At infinity $\mathcal G_B$ is unramified, since $B\ne0$.

Use the unnormalized sheaf Fourier transform whose trace is the
negative of the full additive sum. By Fourier inversion and
preservation of irreducible middle extensions,
$\mathcal H_B=\operatorname{FT}(\mathcal G_B)$ is geometrically
irreducible~Lemma~\ref{lem:her_fourier_inputs}. It is lisse on $\mathbb G_m$ and
pure of weight one there. Its rank is four: after twisting by
$e_p(sz)$ with $s\ne0$, the rank-two Euler characteristic on
$\mathbb A^1\setminus\{0,\allowbreak -1\}$ is $-2-1-2=-5$;
the middle-extension stalk at zero contributes one, and
$H_c^0=H_c^2=0$. The three subtracted terms are respectively the
rank times the Euler characteristic of the open curve, the Swan
conductor at $-1$, and the Swan conductor at infinity.

The local representation of $\mathcal H_B$ at zero is
unipotent. To justify this for the middle extension, use the
four-term exact sequence in~Lemma~\ref{lem:her_fourier_inputs}: the global
cohomology terms have trivial geometric inertia, and the local
Fourier term from infinity is unipotent by
Lemma~\ref{lem:her_fourier_inputs}, since $\mathcal G_B$ is unramified
there. Thus every constituent in that exact sequence has
unipotent inertia. This argument does not replace a middle
extension by extension by zero.

Let $\mathcal J_B$ be the middle extension of
$[u\mapsto1/u]^*\mathcal H_B$ from $\mathbb G_m$ to the affine line,
and write $j_0$ for its trace at zero. It is geometrically
irreducible, pure of weight one on $\mathbb G_m$, and unipotent at infinity.
The weight bound on a middle-extension stalk gives $|j_0|\ll\sqrt p$.
Its Fourier transform $\mathcal Q_B=\operatorname{FT}(\mathcal J_B)$
is again geometrically irreducible, lisse on $\mathbb G_m$, and pure of
weight two there. There is no punctual Fourier transform at either
step: the input ranks are respectively two and four, not one.
By Lemma~\ref{lem:her_fourier_inputs}, the local Fourier functor is exact and takes each trivial geometric inertia constituent at infinity to a geometrically trivial constituent at zero. Apply it to a unipotent filtration of $\mathcal J_B$ at infinity. The outside terms of the four-term sequence are geometrically constant, so $\mathcal Q_B$ is unipotent at zero.

All ranks and conductors here are bounded by absolute constants,
uniformly in $B$ and $p$. For completeness, stationary phase gives
only slopes at most one for $\mathcal H_B$ at infinity: its finite
local contributions have slopes less than one before their
additive translations, and its tame input at infinity gives no
infinity-to-infinity contribution. Consequently $\mathcal J_B$
has rank four and Swan conductor at most four at zero, and is tame
at infinity. The Fourier rank formula bounds the rank of
$\mathcal Q_B$ by eight. Its only finite possible singularity is
zero, where it is tame; stationary phase bounds its slopes at
infinity by one. These are the rank and local-Fourier formulas
of~Lemma~\ref{lem:her_fourier_inputs}.
Fourier purity is used in its usual middle-extension form~Lemma~\ref{lem:her_fourier_inputs}.

Writing $q_B(A)$ for the trace of $\mathcal Q_B$, the full-sum
convention gives the exact identity
\[
 C(A,B)=p^{-1/2}q_B(A)+p^{-1/2}j_0-p^{-1}-p^{-2}.
\]
The identity and the bound on $j_0$ prove the assertion over the prime field. The same two full finite sums and Fourier construction over each extension give the equality there, with the common scalar unit accounting for the arithmetic normalization of the rank-two trace. The error still depends only on $B$. The construction, purity and conductor bounds commute with extension of the constants.
\end{proof}

The wild characters describe the local behavior needed to distinguish dilates of a column.

\begin{lemma}[The complete fixed-column wild characters]
\label{thm:dhl38_column_wild_characters}
Let $p\ge7$ and $B\in\overline{\mathbb F}_p^\times$. Let $\mathcal E_B:=\mathcal Q_B(1)$
be the weight-zero normalization of the fixed-column sheaf constructed
in the proof of Lemma~\ref{her:self:fixed-column}.
It has rank six. On the tame cover $A=-T^6$ at infinity, its
restriction to wild inertia is the direct sum of the six characters
\begin{equation}
 \mathcal L_\psi(-2\epsilon T^3+3\gamma T),
 \qquad \epsilon\in\{1,-1\},\qquad \gamma^3=-\epsilon B.\label{eq:dhl38_column_wild_characters}
\end{equation}
\end{lemma}
\begin{proof}
We retain the middle extensions and Fourier convention of
Lemma~\ref{her:self:fixed-column}. Start with
$\mathcal G_B$, whose trace is $J_p(Bz/(1+z))$ away from $z=-1$.
At $z=-1$, define $v:=z+1$. The rank-two Kloosterman local description
gives the two wild phases
$2\eta\sqrt{-B}v^{-1/2}+O(v^{1/2})$, where $\eta=\pm1$;
the omitted factors are tame. Stationary phase for its first Fourier
transform, with dual coordinate $s$, gives the critical phase
\[
 -s+3\beta s^{1/3}+O(s^{-1/3}),\qquad \beta^3=-B.
\]
Indeed the singular part before taking the critical value is
$-s+sv+2\eta\sqrt{-B}v^{-1/2}$. Its derivative gives
$sv=\eta\sqrt{-B}v^{-1/2}$, and substitution gives the displayed
three branches. The regular terms change only the negative powers
of $s^{1/3}$. This is the local Fourier formula of
Lemma~\ref{lem:her_fourier_inputs}, with $(r,s)=(2,\allowbreak 1)$, together with the
additive translation by $-1$.

These three branches account for the rank-three wild part of
$\mathcal H_B$ at infinity. We also account for its tame part.
At zero $\mathcal G_B$ has a single unipotent block of size two.
For extension by zero its local Fourier contribution is tame of
rank two, with trivial semisimplification
Lemma~\ref{lem:her_fourier_inputs}. Restoring the one-dimensional
middle-extension stalk at zero quotients the generic Fourier transform
by a geometrically constant rank-one subrepresentation. Thus the
remaining tame contribution has rank one and is unramified.
There is no infinity-to-infinity contribution, since
$\mathcal G_B$ is unramified at infinity. These statements also follow
by applying stationary phase to extension by zero and the Fourier
transform to its exact sequence with the middle extension
Lemma~\ref{lem:her_fourier_inputs}. They exhaust the already established rank four
of $\mathcal H_B$.

After inversion, $\mathcal J_B$ has at zero a rank-three part with
phases $-u^{-1}+3\beta u^{-1/3}+O(u^{1/3})$, and an unramified
line. Its Swan conductor there is three and its invariant stalk
has dimension one. It is tame at infinity. For $A\ne0$, twisting
by $\mathcal L_\psi(Au)$ has Swan conductor four at infinity.
The compactly supported Euler characteristic on $\mathbb G_m$ is
therefore $-3-4$; restoring the stalk at zero adds one.
There is no $H_c^0$ or $H_c^2$, by the geometric irreducibility
and rank four of $\mathcal J_B$. Hence $\mathcal Q_B$ has rank six.

Apply the same local Fourier formula with $(r,s)=(3,\allowbreak 3)$ to the
rank-three wild part. Define $A:=-T^6$. The critical equation for
$-u^{-1}+3\beta u^{-1/3}-T^6u$ has six branches. Its leading
solutions are $u=\epsilon T^{-3}(1+O(T^{-2}))$, with three choices
of the cube root on each. Their critical values have polar parts
$-2\epsilon T^3+3\gamma T$, with $\gamma^3=-\epsilon B$.
The correction in $u$ contributes only $O(T^{-1})$ to the critical
value, since the derivative of the leading phase vanishes; the
regular input term is also $O(T^{-1})$. The rank is six, so these
branches exhaust it. The unramified line at zero is removed by
restoring its invariant stalk and supplies no additional branch.
Fu's hypotheses hold because $p\ge7$, and all discarded Kummer and
unramified factors are trivial on wild inertia. This proves
Eq.~\eqref{eq:dhl38_column_wild_characters}.
\end{proof}

\subsection{Local monodromy and alternating self-duality}
At zero, the tame Jordan blocks give a second constraint on the column's monodromy.

\begin{lemma}[The zero Jordan blocks of the actual rank-six family]
\label{lem:rank-six-jordan-blocks-at-zero}
For the fixed-column family $\mathcal E_B$ of Lemma~\ref{her:self:fixed-column},
its geometric tame inertia at zero has Jordan form $J_3\oplus J_3$.
The intermediate Fourier transform $\mathcal H_B$ has Jordan form
$J_2\oplus J_2$ at zero. In particular the logarithm of zero monodromy
on $\mathcal E_B$ satisfies $N^3=0$.
\end{lemma}
\begin{proof}
We work geometrically, so arithmetic constant representations are trivial
for inertia. The four-term sequence in Lemma~\ref{lem:her_fourier_inputs} is
\[
 0\longrightarrow H_c^1(\mathbb A^1,\mathcal F)
 \longrightarrow \operatorname{NFT}(\mathcal F)(0)
 \longrightarrow \operatorname{FT}^{\rm loc}(\infty,0)
                         (\mathcal F(\infty))
 \longrightarrow H_c^2(\mathbb A^1,\mathcal F)\longrightarrow0.
\]
Here $(0)$ denotes the generic local inertia representation, not its
invariant stalk. The outside cohomology terms have trivial geometric
inertia. The local Fourier functor is exact. Lemma~\ref{lem:her_fourier_inputs} says it takes an
unramified representation to the same representation with a Tate twist;
in particular it takes a trivial geometric inertia representation to a
trivial one. Lemma~\ref{lem:her_fourier_inputs} preserves the rank of a tame representation.

The rank-two input $\mathcal G_B$ is unramified at infinity.
The sequence therefore gives a filtration of $\mathcal H_B(0)$ of
length at most two with trivial graded pieces. Hence its logarithm
satisfies $N_H^2=0$. The input is geometrically irreducible and
nonconstant, so $H_c^2(\mathbb A^1,\mathcal G_B)=0$.
The local Fourier term has rank two and $\mathcal H_B$ has rank four,
so $H_c^1(\mathbb A^1,\mathcal G_B)$ has dimension two.
Fourier base change identifies this cohomology with the stalk of
$\mathcal H_B$ at zero. Since $\mathcal H_B$ is an irreducible middle
extension, this stalk is precisely its inertia invariants.
Thus $\dim\ker N_H=2$; rank four and $N_H^2=0$ force $J_2\oplus J_2$.

The kernel filtration of a tame monodromy logarithm is stable under
the decomposition group, because that group conjugates the logarithm
by a scalar. Thus these are filtrations in the category on which the
exact local Fourier functor is defined.
Inversion makes $\mathcal J_B(\infty)$ isomorphic, as geometric inertia,
to $\mathcal H_B(0)$. Exactness of local Fourier and its action on
trivial representations preserve a filtration with two trivial graded
pieces. Applying the four-term sequence to $\mathcal J_B$ adds at most
one more trivial layer to $\mathcal Q_B(0)$. Thus $N_Q^3=0$.
For completeness the ranks determine its exact shape:
$\mathcal J_B$ is geometrically irreducible and nonconstant,
$H_c^2(\mathbb A^1,\mathcal J_B)=0$, the tame local Fourier term
has rank four, and $\mathcal Q_B$ has rank six.
Consequently $H_c^1(\mathbb A^1,\mathcal J_B)$, and therefore the
zero invariant stalk of its irreducible middle-extension Fourier
transform $\mathcal Q_B$, has dimension two.
Rank six, at most two size-three blocks and exactly two blocks give
$J_3\oplus J_3$. The weight-normalizing arithmetic twist passing from
$\mathcal Q_B$ to $\mathcal E_B$ does not change geometric inertia.
\end{proof}

The Euler characteristic restricts which low-slope constituents can occur in the local system.

\begin{lemma}[An Euler-characteristic exclusion of small-slope constituents]
\label{lem:euler-exclusion-of-small-slopes}
Let $\mathcal R$ be a geometrically irreducible nonconstant lisse sheaf
on $\mathbb G_m$, tame and unipotent at zero. Suppose its zero monodromy
has blocks of size at most $k$. If every infinity slope is at most
$\sigma<1/k$, then no such nonzero $\mathcal R$ exists.
\end{lemma}
\begin{proof}
For $j:\mathbb G_m\hookrightarrow\mathbb A^1$, Euler--Poincare and
the invariant stalk restored at zero give
\[
 \chi_c(\mathbb A^1,j_*\mathcal R)
  =\dim\mathcal R^{I(0)}-\operatorname{Swan}_\infty(\mathcal R).
\]
The degree-zero compactly supported group vanishes because a middle
extension has no punctual sections. Degree two vanishes because the
irreducible generic sheaf is nonconstant. Thus the left side is
$-\dim H_c^1\le0$. On the other hand, with $r=\operatorname{rank}\mathcal R$,
\[
 \frac r k\le\dim\mathcal R^{I(0)}
 \le\operatorname{Swan}_\infty(\mathcal R)\le\sigma r,
\]
a contradiction for $r>0$.
\end{proof}

An invariant alternating form places the geometric monodromy inside the symplectic group.

\begin{lemma}[Alternating self-duality of the actual rank-six family]
\label{lem:rank-six-alternating-self-duality}
Let $p\ge7$ and $B\in\overline{\mathbb F}_p^\times$. The geometric local system
$\mathcal E_B$ has a nondegenerate invariant alternating pairing,
unique up to scalar. In particular its geometric monodromy group
is contained in $\operatorname{Sp}_6$.
For $j:\mathbb G_m\hookrightarrow\mathbb A^1$, the geometric
compactly supported cohomology satisfies
\[
 H_c^1(\mathbb A^1,j_*\operatorname{Sym}^2\mathcal E_B)=0,
 \qquad
 H_c^1(\mathbb A^1,j_*\bigwedge^2\mathcal E_B)=0.
\]
The respective degree-two dimensions are $0$ and $1$.
Moreover $\mathcal E_B$ is cohomologically rigid:
\[
 H^1(\mathbb P^1,\iota_*\operatorname{End}(\mathcal E_B))=0,
 \qquad \iota:\mathbb G_m\hookrightarrow\mathbb P^1.
\]
These are geometric assertions; no arithmetic Frobenius multiplier
of the alternating form is being set equal to one.
\end{lemma}
\begin{proof}
All cohomology and inertia representations in this proof are taken
over the algebraic closure. The preceding fixed-column construction
gives geometric irreducibility and no finite singularity outside
zero, while Lemma~\ref{lem:rank-six-jordan-blocks-at-zero} gives
$\mathcal E_B(0)=J_3\oplus J_3$.
The following two tables retain all dimensions:
\[
\begin{array}{c|c|c|c}
 \text{sheaf}&\text{rank}&\text{Jordan blocks at zero}
       &\dim\text{ invariants at zero}\\\hline
 \bigwedge^2\mathcal E_B&15&J_5\oplus3J_3\oplus J_1&5\\
 \operatorname{Sym}^2\mathcal E_B&21&3J_5\oplus J_3\oplus3J_1&7
\end{array}
\]
Indeed $J_3\otimes J_3=J_5\oplus J_3\oplus J_1$,
$\operatorname{Sym}^2J_3=J_5\oplus J_1$, and
$\bigwedge^2J_3=J_3$, over the characteristic-zero coefficient field.
Applying the direct-sum symmetric and exterior square identities
gives the first table.

Choose $\beta^3=-B$ and a primitive cube root $\zeta$.
By Lemma~\ref{thm:dhl38_column_wild_characters}, the six wild polar characters on $A=-T^6$ are
\[
 \epsilon(-2T^3+3\beta\zeta^iT),
 \qquad \epsilon\in\{1,-1\},\quad 0\le i<3.
\]
Among the nine unordered opposite-sign pairs, three sums vanish
and the other six have nonzero linear polar part. These pairs
occur once in each square. The same-sign pairs contribute six
nonzero cubic parts to the exterior square, or twelve to the
symmetric square when repetitions are included. Thus
\[
\begin{array}{c|ccc|c}
 &\text{slope }0&\text{slope }1/6&\text{slope }1/2
       &\operatorname{Swan}_\infty\\\hline
 \bigwedge^2\mathcal E_B&3&6&6&4\\
 \operatorname{Sym}^2\mathcal E_B&3&6&12&7
\end{array}
\]
The slope-zero entries count the whole tame part, not necessarily
its invariant subspace. Since $p>3$, the sixth-root cover is tame,
the nonzero linear and cubic parts have the indicated slopes,
and no degree-$1$ or degree-$3$ polar polynomial is a nontrivial
Artin--Schreier coboundary.

For either square $\mathcal T$, the Euler characteristic on the
affine line, with the invariant stalk at zero restored, is
\[
 \chi_c(\mathbb A^1,j_*\mathcal T)
   =\dim\mathcal T^{I(0)}-\operatorname{Swan}_\infty(\mathcal T).
\]
There are no punctual sections, so $H_c^0=0$.
For the exterior square this characteristic is $5-4=1$.
Hence its $H_c^2$ is nonzero. By duality, this is an invariant
alternating form on $\mathcal E_B$ with geometrically constant
values. Its radical is an invariant subspace; irreducibility
therefore makes it nondegenerate. Schur's lemma says the invariant
bilinear form is unique up to scalar. Consequently the exterior
square has degree-two dimension exactly one, while the symmetric
square has degree-two dimension zero. The two Euler
characteristics, respectively $1$ and $7-7=0$, now force the
asserted vanishing of both first compactly supported groups.

Geometrically the alternating form identifies
$\operatorname{End}(\mathcal E_B)$ with
$\operatorname{Sym}^2\mathcal E_B\oplus\bigwedge^2\mathcal E_B$.
Its first compactly supported cohomology on the affine line
therefore vanishes. The exact sequence obtained by restoring
the invariant stalk at infinity maps that group surjectively
onto $H^1(\mathbb P^1,\iota_*\operatorname{End}(\mathcal E_B))$,
proving the final assertion.
\end{proof}

\subsection{Lie irreducibility and symplectic monodromy}
To identify its connected monodromy group, we establish irreducibility on the identity component.

\begin{lemma}[The actual rank-six family is Lie irreducible]
\label{lem:rank-six-lie-irreducibility}
Let $p\ge7$ and let $\mathcal E_B$ be the actual geometrically
irreducible rank-six family. Use the alternating pairing of Lemma~\ref{lem:rank-six-alternating-self-duality}
and zero monodromy $J_3\oplus J_3$. Its connected geometric
monodromy group acts irreducibly on its six-dimensional space.
\end{lemma}
\begin{proof}
Write $G\subseteq\operatorname{Sp}(V)$ for its geometric algebraic
monodromy group. It is reductive: the fixed space of its connected
normal unipotent radical is nonzero and $G$-stable, hence is all of $V$
by irreducibility, and the representation is faithful.

First $G$ preserves no nontrivial direct-sum system of imprimitivity.
Indeed such a system has $r\le6$ blocks and gives a finite permutation
quotient in $S_r$. The image of zero inertia is trivial because it is
unipotent and its Zariski closure is connected. The wild $p$-group at
infinity also has trivial image, since $p\ge7$ does not divide $r!$.
For any finite quotient unramified at zero and tame at infinity,
compactify its connected cover to a degree-$d$ cover of $\mathbb P^1$.
If $s\ge1$ points lie above infinity, tame Riemann--Hurwitz gives
$2g-2=-2d+(d-s)=-d-s$. Since $g\ge0$, this forces $d=s=1$.
Thus the permutation quotient is trivial, and each block would be
$G$-stable, contradicting irreducibility.

Since $G^\circ$ is normal and reductive, its isotypic components in $V$
are permuted transitively by $G$. The preceding paragraph leaves only
one isotypic component, so
$V=W\otimes M$ with $G^\circ$ irreducible on $W$ and trivial on the
multiplicity space $M$. Zero inertia lies in $G^\circ$.
Its two size-three Jordan blocks are repetitions, $\dim M$ times,
of the blocks on $W$. Thus either $\dim M=1$, as desired, or
$\dim W=3$, $\dim M=2$.

In the latter case, choosing the intertwiner on $W$ uniquely up to a
scalar defines a finite projective multiplicity action
$G/G^\circ\longrightarrow\operatorname{PGL}(M)=\operatorname{PGL}_2$.
Let its image be $H$. It has no invariant line and preserves no unordered
pair of lines: these would give, respectively, a proper $G$-stable
subspace or a two-block imprimitivity system in $V$.
The following elementary form of the finite $\operatorname{PGL}_2$
classification suffices. A finite subgroup without an invariant point
or two-point set has order $12,\allowbreak 24$, or $60$.
To see this, apply Riemann--Hurwitz to $\mathbb P^1\to\mathbb P^1/H$.
Stabilizers are cyclic. With two branch points the group preserves their
one-point fibers. With three, the ordered ramification indices have
reciprocal sum greater than one, hence are
$(2,\allowbreak 2,m),\allowbreak (2,\allowbreak 3,\allowbreak 3),\allowbreak (2,\allowbreak 3,\allowbreak 4),\allowbreak (2,\allowbreak 3,\allowbreak 5)$.
The first case has an orbit of size two; the others give the stated
orders from Riemann--Hurwitz. There can be no four branch points,
since each contributes at least $1/2$ to the ramification sum.

For $p\ge7$, therefore, the wild group at infinity has trivial image in
$H$. Zero inertia also maps trivially. The same Riemann--Hurwitz argument forces
$H=1$, contrary to irreducibility with multiplicity two. Thus $\dim M=1$.
\end{proof}

The classification in dimension six leaves a short list of connected symplectic groups to consider.

\begin{lemma}[The six-dimensional symplectic possibilities]
\label{lem:six-dimensional-symplectic-possibilities}
A connected semisimple subgroup of $\operatorname{Sp}_6$ acting
irreducibly is either $\operatorname{Sp}_6$, the image of
$\operatorname{SL}_2$ on $\operatorname{Sym}^5(\mathbf2)$, or the tensor
image of $\operatorname{SL}_2\times\operatorname{SO}_3$ on
$\mathbf2\otimes\mathbf3$.
\end{lemma}
\begin{proof}
We classify the possible highest weights in this dimension. The connected center acts by scalars;
inside $\operatorname{Sp}_6$ its connected image is trivial, so the group
is semisimple. For a simple factor use the Weyl dimension formula
$\dim V_\lambda=\prod_{\alpha>0}
\langle\lambda+\rho,\alpha^\vee\rangle/
\langle\rho,\alpha^\vee\rangle$.
Its complete list of simple irreducibles of dimension exactly six is
\[
\begin{array}{c|c|c}
 \text{type}&\text{representation}&\text{self-duality type}\\\hline
 A_1&\operatorname{Sym}^5(\mathbf2)&\text{alternating}\\
 A_2&\operatorname{Sym}^2(\mathbf3),\ \operatorname{Sym}^2(\mathbf3^*)
       &\text{not self-dual}\\
 A_3&\Lambda^2(\mathbf4)&\text{symmetric}\\
 A_5&\mathbf6,\mathbf6^*&\text{not self-dual}\\
 C_3&\mathbf6&\text{alternating}.
\end{array}
\]
For completeness the dimensions at most six that can be tensor factors
are $2$ only for $A_1$, and $3$ only for $A_1$ and $A_2$.
The formula for $A_2$ is
$(a+1)(b+1)(a+b+2)/2$; for $A_r$ the smallest fundamental dimensions
are binomial coefficients. Types $B_2=C_2$ have the small dimensions
$4,\allowbreak 5$ and next dimension at least $10$; $C_3$ has smallest dimensions
$6,\allowbreak 14,\allowbreak 14$; higher classical ranks and all exceptional types have minimum
nontrivial dimension at least seven.
An irreducible representation of a product is a tensor product. Since
$6=2\cdot3$, the only additional possibilities are
$\mathbf2\otimes\operatorname{Sym}^2(\mathbf2)$ and
$\mathbf2\otimes\mathbf3$ of $A_1\times A_2$ (and its dual).
The latter is not self-dual. A symmetric irreducible representation
cannot preserve an alternating form, by Schur's lemma.
This leaves exactly the three entries asserted.
\end{proof}

The local monodromy data distinguish the full symplectic group from the other possibilities on this list.

\begin{lemma}[Full geometric symplectic monodromy of the actual family]
\label{lem:full-symplectic-monodromy}
For every $p\ge7$ and $B\ne0$, the actual weight-normalized rank-six
sheaf $\mathcal E_B$ has geometric monodromy group $\operatorname{Sp}_6$.
\end{lemma}
\begin{proof}
Lemma~\ref{lem:rank-six-alternating-self-duality} gives $G\subseteq\operatorname{Sp}_6$.
Lemma~\ref{lem:rank-six-lie-irreducibility} makes $G^\circ$ irreducible, and
Lemma~\ref{lem:six-dimensional-symplectic-possibilities} lists its possibilities.
The $\operatorname{Sym}^5\operatorname{SL}_2$ possibility has either
trivial unipotent action or a single $J_6$; it cannot have $J_3\oplus J_3$.

It remains to exclude $H=\operatorname{SL}_2\times\operatorname{SO}_3$
on $\mathbf2\otimes\mathbf3$. Its normalizer in $\operatorname{Sp}_6$
is $H$ itself. Indeed automorphisms of the two $A_1$ factors are inner,
and swapping the factors changes the highest-weight pair $(1,\allowbreak 2)$ to
$(2,\allowbreak 1)$, which is inequivalent. The remaining centralizer consists of
scalar $\pm I$, already in $H$. Hence in this case $G=G^\circ=H$.

The tensor embedding is faithful: $A\otimes B=I$ forces
$A=aI_2$, $B=a^{-1}I_3$, with $a^2=a^3=1$, hence $a=1$.
The projection to $\operatorname{SL}_2$ therefore defines a global
rank-two local system $\mathcal L_2$, geometrically irreducible and
nonconstant because its geometric monodromy is $\operatorname{SL}_2$.
Its only possible singularities are zero and infinity.
At zero the two factor unipotents are either $I_2$ or $J_2$, and
$I_3$ or $J_3$, respectively. Their possible nontrivial tensor Jordan
forms are $3J_2$, $J_4\oplus J_2$, and $2J_3$. The observed $2J_3$
therefore forces the rank-two factor to be unramified at zero.

On the tame sixth-root cover at infinity the wild image is a finite
$p$-group. Since $p\ge7$, its rank-two and rank-three factor
representations split into characters (finite $p$-group irreducible
degrees are powers of $p$). The $\operatorname{SO}_3$ factor has
characters $0,\pm w$, and the $\operatorname{SL}_2$ factor has
characters $\pm u$. Thus $\pm u$ themselves occur among the six
actual wild characters of $\mathcal E_B$. All six have slope $1/2$
on the original base, so $\mathcal L_2$ has rank two, pure break
$1/2$, and Swan conductor one at infinity.
This contradicts Lemma~\ref{lem:euler-exclusion-of-small-slopes} with $k=1$;
explicitly its lisse extension to $\mathbb A^1$ satisfies
\[
 \chi_c(\mathbb A^1,\mathcal L_2)=2-1=1.
\]
But $H_c^0=0$ and $H_c^2=0$ for a nonconstant irreducible lisse sheaf
on the affine line. This is impossible, since the Euler characteristic
must be $-\dim H_c^1\le0$. The tensor possibility is excluded.
It follows that $G^\circ=\operatorname{Sp}_6$; since
$G\subseteq\operatorname{Sp}_6$, also $G=\operatorname{Sp}_6$.
\end{proof}

\subsection{Independent dilations and the primitive sixth trace}
To estimate products of columns, we also need independence for distinct dilations.

\begin{lemma}[Independence of the actual dilated rank-six family]
\label{lem:independence-of-rank-six-dilations}
Let $p\ge7$. Use the actual family of Lemma~\ref{lem:full-symplectic-monodromy}.
For every finite collection of distinct pairs $(B_i,v_i)\in(\overline{\mathbb F}_p^\times)^2$,
the geometric monodromy of
$\bigoplus_i[v_i]^*\mathcal E_{B_i}$ is the full product
$\prod_i\operatorname{Sp}_6$.
\end{lemma}
\begin{proof}
Choose a geometric alternating form on each factor. The joint group
is then a closed subdirect subgroup of the product of these symplectic
groups. Its identity component still projects onto each factor: the
image is a connected normal subgroup, and a zero-dimensional image
would make the entire projected group finite.

We spell out the only obstruction in the subdirect-product argument.
For simple Lie algebras, a subdirect subalgebra of a finite direct sum
is a sum of diagonals on disjoint sets of isomorphic factors. This
follows inductively from the fact that kernels of the projections are
ideals, followed by the two-factor Goursat argument. Thus failure of
the full product would identify two $\mathfrak{sp}_6$ factors.
Every automorphism of $\mathfrak{sp}_6$ is inner: the Dynkin diagram
$C_3$ has no automorphism. After conjugating one standard representation,
the identity component in those two factors is therefore the diagonal
$\operatorname{Sp}_6$.

Every element of the full joint group normalizes this diagonal.
If $(g_1,g_2)$ normalizes it, then $g_2^{-1}g_1$ commutes with every
standard symplectic matrix and hence is scalar. Because both matrices
are symplectic, this scalar is $\pm1$. It follows that the two
geometric local systems differ by a quadratic rank-one local system
$\mathcal L$ on $\mathbb G_m$.
Their zero inertia is unipotent, so $\mathcal L$ is unramified at zero.
It is tame at infinity since its order divides two and $p$ is odd.
It has no other ramification. A rank-one sheaf on $\mathbb G_m$
tame at both ends is Kummer; trivial zero inertia makes it trivial.
Equivalently its finite cover extends to $\mathbb A^1$ and is tame
at infinity, so Riemann--Hurwitz forces degree one.

We must therefore have a geometric isomorphism
$[v_i]^*\mathcal E_{B_i}\simeq[v_j]^*\mathcal E_{B_j}$.
Pull back by $[v_i^{-1}]$ and define $w:=v_j/v_i$.
On $A=-T^6$, the two cubic coefficients of the six wild phases are
$\pm2$ and $\pm2\lambda^3$, where $\lambda^6=w$.
Equality forces $w=1$. Choose $\lambda=1$; matching the linear
coefficients within one cubic sign then forces $B_i=B_j$ by cubing.
The polar degrees are $1,\allowbreak 3<p$, so no nonzero difference is an
Artin--Schreier coboundary. This contradicts distinctness of the pairs.
The diagonal obstruction is excluded for every pair, proving the
full product assertion.
\end{proof}

Restoring the origin stalk extends the correlation calculation over the two-parameter torus.

\begin{lemma}[Lissity on the two-parameter torus]
\label{lem:her_torus_lissity}
For the physical correlation of Lemma~\ref{scg:rank-purity}, restoration of the origin stalk on the parameter torus gives a lisse sheaf of rank six and weight one, with trace $-P(A,B)$ at $(B/A,1/A)$.
\end{lemma}
\begin{proof}
The complete sums use the same sheaf as the physical correlation in Lemma~\ref{scg:rank-purity}.
Write $S=\mathbb G_{m,\lambda}\times\mathbb G_{m,\xi}$ and on $\mathbb G_{m,x}\times S$ define $\mathcal L:=\mathcal K(x)\otimes\mathcal K(\lambda x)^\vee\otimes\mathcal L_\psi(\xi x)$, where $\mathcal K=\operatorname{Kl}_3(1)$. The projection from $\mathbb P^1_x\times S$ is smooth proper, the two boundary sections are disjoint and $\mathcal L$ has constant rank nine. At zero it is tame. At infinity its first two factors have slopes at most $1/3$, so twisting by $\xi x$ gives nine slopes one. The sum of the two Artin conductors for extension by zero is $27$ for every parameter. The conductor criterion in Lemma~\ref{lem:her_correlation_inputs} makes $R^1\pi_!\mathcal L$ lisse. Compact base change and Grothendieck--Ogg--Shafarevich give its rank nine. Restoring the origin stalk quotients it by a rank-three lisse subsheaf. Indeed the local tame inertia representation is a pair of regular unipotent blocks, and their intertwiners are $\langle I,N,N^2\rangle$ as in Lemma~\ref{scg:origin}. At finite coefficient level one can take the required prime-to-$p$ roots of the scale $\lambda$ etale locally on the base, so the tame base change at the smooth section commutes with taking this invariant stalk. Localization gives the assertion. The resulting sheaf is lisse everywhere on $S$. By Lemma~\ref{scg:rank-purity} it is pure of weight one with trace $-P(A,B)$ at $(\lambda,\xi)=(B/A,\allowbreak 1/A)$. Conjugation in a weight-one trace is represented by the dual twisted by $(-1)$. The six minus signs cancel in an alternating six-cycle.
\end{proof}

The dilation estimate distinguishes configurations with a geometric coincidence from those with cancellation.

\begin{lemma}[Independent dilations]\label{her:self:dilations}
For $m_i,n_i\in G$ and $m_4=m_1$, define
\[
 S_C(\mathbf m,\mathbf n):=\sum_{X,Y\in G}\prod_{i=1}^3 C_E(X/m_i,Y/n_i,1)\overline{C_E(X/m_{i+1},Y/n_i,1)}.
\]
Let $L$ be the union of the five codimension-two linear loci given by equality of all $m_i$, equality of all $n_i$, or by $m_{j+1}=m_{j+2}$ and $n_{j-1}=n_j$ for a cyclic index $j$. For every $p\ge7$ there is a nonzero polynomial $h_p$ of absolutely bounded degree in the six labels. The normalized $S_C/(q-1)^2$ is $O(q^2)$ outside $L\cup\{h_p=0\}$, $O(q^{5/2})$ outside $L$, and $O(q^3)$ everywhere. These estimates hold over every finite extension.
\end{lemma}
\begin{proof}
By Lemma~\ref{lem:her_torus_lissity} the six factors are traces of the restored family and its twisted dual. At fixed $Y$, the entry $P(X/m_i,Y/n_j)$ corresponds to the pair $(Y/n_j,\allowbreak 1/m_i)$. For a product with an odd multiplicity among these ordered pairs, the central element $-I$ of that symplectic factor rules out a constant constituent by Lemma~\ref{lem:independence-of-rank-six-dilations}. Deligne's square-root bound for the one-variable trace then saves $q^{1/2}$ before summation over $Y$. In applying the fixed-column identity expand the scalar parts first. Each five-factor product of $P$ has unnormalized sum over $X$ of order $O(q^3)$, since a product of five full traces always has an odd factor, and every term containing a scalar has at most four traces. Terms of smaller degree satisfy the same bound pointwise after summing over $X$. Thus the replacement of the six raw entries by pure entries costs $O(q^4)$ in the unnormalized double sum uniformly in the labels. All six ordered pairs can have even multiplicities only on $L$. Indeed, when the row labels are distinct, evenness forces the two columns incident on each row to agree, so all columns agree. With exactly two distinct rows the singleton row likewise forces its adjacent columns to agree. This proves the last two estimates of the lemma by the same trace bound.

Write $S_P$ for the sum defined with $P$ in place of $C_E$ and $n=q-1$. Define $H_{s,t}(A,B):=P(A,B)\overline{P(sA,tB)}$. Expanding the square, substituting $(X',Y')=(sX,tY)$ and changing all six label variables gives the exact identity
\begin{equation}
 \sum_{\mathbf m,\mathbf n}|S_P|^2=n^2\sum_{s,t\in G}\tr[(H_{s,t}H_{s,t}^*)^3].\label{eq:six_label_gram_trace}
\end{equation}
For $(s,t)\ne(1,\allowbreak 1)$, a column Gram entry uses $(B,\allowbreak 1)$, $(tB,s)$, $(D,\allowbreak 1)$ and $(tD,s)$. Except at $D=B$ or, when $s=1,t=-1$, at $D=-B$, they have a singleton. The exceptional entries are $O(q^3)$, and all remaining entries are $O(q^{5/2})$ by the fixed-column identity and the product monodromy theorem. Hence $\|H_{s,t}^*H_{s,t}\|_{\rm HS}^2\ll q^7$ and its third trace is $O(q^{21/2})$. At $(1,\allowbreak 1)$ each row sum of the nonnegative matrix $|P|^2$ is $O(q^2)$, as is each column sum by the pointwise bound $|P|\ll\sqrt q$. The squared Hilbert--Schmidt norm is $O(q^4)$. Its sixth trace is consequently $O(q^{12})$. Eq.~\eqref{eq:six_label_gram_trace} gives $n^{-6}\sum |S_P|^2\ll q^{17/2}$.

For the projection $f$ from the two dilation variables and six label variables to the six labels, let $\mathcal T$ be the sixfold tensor of the pure actual corner sheaves above with the indicated duals and twists. It is lisse of weight six. At fixed labels, duality identifies $H_c^4$ on the dilation torus with the geometric coinvariants of $\mathcal T$, twisted by $(-2)$. Such a quotient, when nonzero, is pure of weight ten, since at a rational point its Frobenius eigenvalues come from the pure tensor. On the complement of $L$ the odd-factor bound gives $S_P=O(q^{9/2})$ on every extension. All lower compact groups have weights at most nine. A nonempty list of eigenvalues of weight ten has a subsequence of extension degrees on which all its normalized eigenvalues tend to one. Thus $H_c^4$ vanishes there.

On a nonempty smooth label open outside $L$ where the direct images are lisse, define $\mathcal V:=\operatorname{Gr}_9^W R^3 f_!\mathcal T$. The lisse weight filtration, compact base change and the trace formula give $S_P=-\tr[\mathrm{Fr}\mid\mathcal V]+O(q^4)$ there. If $\mathcal V$ has positive rank, the degree-twelve compact cohomology of $\mathcal V\otimes\mathcal V^\vee$ has a nonzero class of the identity after the dimension-six twist: the equivariant trace sends the identity to its rank. All its normalized top eigenvalues have absolute value one. Along an extension subsequence they tend to one simultaneously. Lower cohomology is $O(q^{11/2})$ by weights. Multiplication by $q^9$ then gives $\sum|\tr[\mathcal V]|^2\gg q^{15}$ along that subsequence. The complete-label bound proved above instead gives $O(q^{29/2})$, a contradiction. Thus $\mathcal V=0$ there. This uses the weight filtration and duality in Lemma~\ref{lem:tools_sheaf_formalism} and Weil II~Lemma~\ref{lem:her_correlation_inputs}.

For uniformity the source sheaf $\mathcal K(x)\otimes\mathcal K(\lambda x)^\vee\otimes\mathcal L_\psi(\xi x)$ is obtained by fixed-degree pullbacks and tensor products of bounded-complexity sheaves. The primitive origin extension is ordinary degree-zero cohomology of the derived direct image at the open immersion. The dilation maps and $f$ have bounded-degree graphs. Lemma~\ref{lem:tools_sheaf_complexity} and Lemma~\ref{lem:her_correlation_inputs} bound the complexity, compact Betti numbers and degree of the non-lisse locus for these finitely many direct images. Choose their common regular open outside $L$. Their lisse weight filtration has constant ranks there, so the generic vanishing just proved holds on that open. The excluded proper locus lies in a hypersurface of bounded degree by the same complexity bounds. Taking a nonzero equation over $\mathbb F_p$ is possible by descent of the vector space of bounded-degree equations. Dividing $O(q^4)$ by $n^2$ and using the raw-to-pure comparison proves the assertion.
\end{proof}

We apply the local correlations prime by prime to the sixth trace on a squarefree shared modulus.

\begin{lemma}[Primitive shared sixth trace]\label{her:self:primitive-sixth}
Let $r$ be squarefree of polynomial size in $x$, and let each of the unit row and column labels belong to an integer interval of length $O(M)$, $M\ge1$. For a fixed coherent unit system, the average over physical unit dilations of the sixth trace of the raw matrix on these intervals is
\[
 O((r^3 M^4+r^2M^6)x^{o(1)}).
\]
Translations of the intervals and restrictions to any fixed subsets of their unit labels are allowed.
\end{lemma}
\begin{proof}
For a primitive frequency change variables at each prime to frequency one. The physical map from the two units to their two dilations is, up to unit scalings, $(i,j)\mapsto(j/i^2,i/j^2)$. Its exponent matrix has Smith invariants $1,\allowbreak 3$. Its fiber size at modulus $r$ is therefore at most $3^{\omega(r)}$. The trace $\tr[(AA^*)^3]$ is nonnegative for each matrix $A$, so its physical mean is at most $3^{\omega(r)}$ times its independent mean. Compression to fixed row and column subsets is a contraction in Schatten norm. Open the independent trace on the original intervals. By CRT and Lemma~\ref{her:self:dilations} the absolute normalized cycle is at most $r^2 d\sqrt k\,x^{o(1)}$ when $d$ is the product of primes on the five linear loci and $k$ is the product of other exceptional primes. Here $dk\mid r$ and $(d,k)=1$.

At each prime of $d$ choose one component and reduce its two independent linear equations to distinct pivots. At a prime of $k$ write $h_p$ successively as a polynomial in the first remaining variable. Where its leading coefficient is nonzero a pivot has at most $\deg h_p$ choices after later variables are set. Where it vanishes move to that leading coefficient in the later variables. This gives at most six covering branches. Let $Q_j$ be the product of primes assigned to pivot $j$. Then $\prod Q_j=d^2k$, and $d\mid\prod_{j\ne i}Q_j$ for every $i$. Selecting the six integer labels in reverse order and counting in residue classes bounds the number of tuples for any assignment by
\[
 x^{o(1)}\prod_{j=1}^6(1+M/Q_j)
 \ll (M^4+M^5/d+M^6/(d^2k))x^{o(1)}.
\]
Multiplication by the local bound costs $O((r^3M^4+r^{5/2}M^5+r^2M^6)x^{o(1)})$. The middle term is the geometric mean of the other two. The number of assignments is $x^{o(1)}$. Primes $2,\allowbreak 3,\allowbreak 5$ cost only an absolute factor. This proves the assertion for every $M\ge1$.
\end{proof}

\subsection{Moving rows in the three-factor estimate}\label{sec:hereditary:moving-rows}

A progression restricts the short labels appearing in the sixth moment.

\begin{lemma}[Sixth moment along a progression]
\label{lem:progression_sixth_moment}
Let $I$ be the full positive short interval of length and location $O(M)$. For squarefree $d$ write $t_d(z,m)$ for the product of the corrected rank-two columns $\mathrm{Kl}_{2,p}(z_p/m)-p^{-3/2}$ on the units, extended by zero at $p\mid m$. Unit dilations are absorbed in $z\in G_d=(\mathbb Z/d)^\times$. Let $k_d(\mathbf m)$ be its complete six-label correlation with three conjugations. It is multiplicative in the modulus with independent CRT parameters.

For a progression of $L\ge1$ consecutive indices with step invertible modulo $q$ and arbitrary translation, the complete sixth moment of its unweighted sum is
\[
 \sum_{z\in G_q}\lvert\sum_{m\text{ on progression}}t_q(z,m)\rvert^6
 \ll(q L^3+q^{7/2}+L^6q^{-14})x^{o(1)} .
\]
\end{lemma}
\begin{proof}
Here $L$ may be replaced by an upper bound on the progression length. We give the dual calculation. The normalized additive Fourier transform in the short label at a prime has zero coefficient $p^{-5/2}$ and nonzero coefficient $p^{-1/2}(\mathrm{Kl}_{3,p}(-hz)+p^{-2})$, by additive orthogonality after opening the two-variable Kloosterman sum. On a common-sign dual shell of length and location $O(B)$ at the active modulus $l$, with coefficients of size at most one, the sixth moment before the normalizing factor is $O((lB^3+\sqrt l B^6)x^{o(1)})$. To see this, a local exception for the uncorrected rank-three trace has no singleton among its six dilations modulo sign. This follows from Lemma~\ref{lem:her_correlation_inputs}. The scalar corrections contribute $O(p^{-1})$ at a prime. Assign an exceptional prime to a signed partition into at most three blocks, choosing three noninitial positions in the fixed slot order. The corresponding label at each pivot is a prescribed signed earlier label. For an assigned divisor $a\mid l$, its pivot moduli $D_i\mid a$ have $\prod_iD_i=a^3$. The number of tuples is at most $O(B^3(1+B/a)^3)$ by convexity of $s\mapsto\log(1+B e^{-s})$ on $[0,\log a]$ and successive interval counts. Multiplying by $\sqrt{la}$ gives $O((\sqrt l B^6+lB^3)x^{o(1)})$ for $a\le B$ or $a>B$. The number of assignments is subpower. The argument permits units and arbitrary unimodular shell coefficients, including the interval Fourier phase.

The sixth-root contribution on the active shell, after the $l^{-1/2}$ factor, is bounded by
\[
 l^{-1/2}\min(L,l/B)(l^{1/6}B^{1/2}+l^{1/12}B)x^{o(1)}
 \ll(l^{1/6}L^{1/2}+l^{7/12})x^{o(1)} .
\]
The inactive part $a=q/l$ contributes at most $a^{1/6-5/2}$ under lifting. Sum sixth-root norms by Minkowski and include the all-zero term $q(Lq^{-5/2})^6$. This proves the display, including $q=1$.
\end{proof}

We next sum the sixth-moment estimate over divisors with coefficients independent of those labels.

\begin{lemma}[Sixth moment over modulus divisors]\label{her:self:row-D}
For $1\le D\ll M$ and arbitrary coefficients $|b_d|\le1$ on selected squarefree $d\asymp D$, independent of the short labels,
\[
 \sum_{\mathbf m\in I^6}\lvert\sum_d b_d k_d(\mathbf m)\rvert^2
 \ll D^3M^6[D^{-1}+(D/M)^6]x^{o(1)} .
\]
\end{lemma}
\begin{proof}
The inner product belonging to two moduli $d,d'$ after summation over $I^6$ is a sum over independent $z,z'$ of a sixth power, so take absolute values of $b_d,b_{d'}$ at this stage. Write $j=(d,d')$, $q=dd'/j^2$. On each unit residue $r\bmod j$ let $B_r$ denote the unique-prime short sum on its progression for fixed unique-prime parameters. The sum before the sixth power is
\[
 \sum_{r\in G_j} B_r t_j(a,r)\overline{t_j(a',r)},\qquad a,a'\in G_j.
\]
The counting-space Gram of the vectors indexed by $r$ on $G_j^2$ has entries $|\sum_a t_j(a,r)\overline{t_j(a,s)}|^2$. Its maximum row sum is $O(j^2x^{o(1)})$. At a prime the unit Gram has diagonal $O(p)$ and off-diagonal $O(1)$ since opening the two normalized Kloosterman sums and summing first over the nonzero dilation gives $p1_{r=s}-(1+p^{-1}+p^{-2}+p^{-3})$. Tensoring gives the claim by the row-sum bound. The second moment on $a,a'$ is therefore $O(j^2\sum_r|B_r|^2x^{o(1)})$. Bound the remaining four factors by the fourth power of $\sum_r|B_r|x^{o(1)}$. H\"older on at most $j$ residues gives a total at most $j^6\sum_r|B_r|^6x^{o(1)}$. This step uses both shared variables and saves a factor $j$ over the direct sixth power of a sum of $j$ progressions.

The progression length is $O(M/j)$ because $j\ll M$. Its step is a unit on the unique modulus $q$. There are $O((D/j)^2)$ pairs for each $j$. After the $O(j)$ progressions and the preceding sixth-moment estimate, the bound is
\[
 x^{o(1)}\sum_{j\ll D}(D/j)^2 j^7
 [q(M/j)^3+q^{7/2}+(M/j)^6q^{-14}],\qquad q\asymp(D/j)^2.
\]
The first two sums cost $O(D^5 M^3x^{o(1)})$ and $O(D^9x^{o(1)})$. The last costs $O(D^2M^6x^{o(1)})$ by summing the twenty-eighth powers on dyadic intervals. Since $D\ll M$, the first term is at most a constant times $D^2M^6$. This proves the claim.
\end{proof}

Choosing one divisor for each modulus converts this average into a bound for the six-label correlation.

\begin{lemma}[Six-label correlation with a selected divisor]
\label{lem:selected_divisor_correlation}
If a family of squarefree $a\asymp X$ has one selected divisor $d\asymp D\ll M$ per member, then
\[
 \sum_{\mathbf m\in I^6}\lvert\sum_{a} k_a(\mathbf m)\rvert^2
 \ll [X^4 M^3+X^3M^6(D^{-1}+(D/M)^6)]x^{o(1)} .
\]
\end{lemma}
\begin{proof}
The tuples with every integer multiplicity even number $O(M^3)$ and each costs $O(X^4x^{o(1)})$. On every other tuple choose one odd-multiplicity label and let $T$ be its product of differences from the other distinct integers. Outside primes dividing $T$, the even-rank sixfold correlation has square-root cancellation by Corollary 3.3 cited above, including when the odd multiplicity is three or five. Expanding the scalar correction costs $O(p^{-1/2})$ per prime. At the other primes use the trivial bound. Hence $|k_n|^2\ll n(n,T)x^{o(1)}$ and $\sum_{n\asymp X/D}|k_n|^2\ll(X/D)^2x^{o(1)}$. Factor $a=nd$. Cauchy in $n$ uses this last estimate; the other squared sum can be enlarged to all label tuples and bounded by Lemma~\ref{her:self:row-D} for each fixed $n$, retaining its divisor selectors. The asserted estimate follows. Dyadic ranges of allowed $D$ cost logarithmic factors.
\end{proof}

\subsection{Density of pairs in the moving rows}

The dispersion estimate depends on how often two moving rows occur at the prescribed frequency.

\begin{lemma}[Density of pairs in the moving rows]
\label{lem:her_moving_density}
For the smoothed three-factor discrepancy on the original coherent residue classes, the central-frequency exponents are $(t+3\theta+\sigma)/2-1$ and $t+3\theta/2-1$. At a nonzero frequency the collision density obeys the bound for $d_e$ derived below.
\end{lemma}
\begin{proof}
Use the original coherent residue, Fourier divisors, modulus scales $Q,U,V,W$, and frequency weights $r_C$ of Lemma~\ref{lem:her_dispersion_input}. Its normalization gives the two bounds in Eq.~\eqref{eq:moving_row_dispersion_bounds} for $\Sigma_{\rm error}$ and $T(\mathbf b)$, with the local factors on $u,v,w$ displayed in its proof.
At $c=0$ define $D:=mu^3-nv^3$. The two outer factors then equal $\mu(u)/u$ and $\mu(v)/v$, and $|C_w|\ll (w,D)x^{o(1)}$ by the exact local diagonal mask. For $D\ne0$ the sum of this gcd is bounded by expanding in divisors of $D$. For $D=0$, coprimality implies $m=v^3k$, $n=u^3k$ for a positive integer $k$, giving at most $O(M/U^3)$ possibilities for each pair. The two estimates are explicitly summed in Eqs.~(14.5) and~(14.7) of the Kloosterman companion, with the result of Eq.~(14.8)
\begin{equation}
 T_{2,0}\ll x^{o(1)}(H_bMQ_0 S+H_b M^2 Q_0).\label{eq:zero_frequency_moment}
\end{equation}
Insert the bound in Eq.~\eqref{eq:zero_frequency_moment} in the two inequalities in Eq.~\eqref{eq:moving_row_dispersion_bounds} for $\Sigma_{\rm error}$ and $T(\mathbf b)$. After dividing by $x$, the powers of $x$ in the two terms are $(t+3\theta+\sigma)/2-1$ and $t+3\theta/2-1$, up to the arbitrarily small smooth retreat. The common remaining divisor weight is $A/(P b^{5/2})$, whose sum converges by an Euler product.

Fix $e=(c,w)$, write $c=ec_0$, $C_0=C/e$, and $e_s=e/(e,g)$. The unique unit $k$ that equals $c_0$ modulo $w/e$ and one modulo $e$ exists by squarefreeness. Collect samples with the same pair $(ku,kv)\bmod w$. Their shared matrix $L$ is fixed: the two primitive arguments are $v/(cu^2)$ and $u/(cv^2)$ up to fixed units, and the two unscaled residues are fixed at the primes of $e$. On each group let $X,Y$ be the two moving vectors including the original common short coefficient and the unit masks. Define $N:=C_0H^2$ and $F:=N^{-1}\sum XX^*$, with its sum taken over the original samples of that group. Give the groups and $s$ counting measure of weight $H^2/(VU^2)$ and write $d_e=\int\tr[F^2]$. The common diagonal coefficient and common label masks may be removed in this positive Hilbert--Schmidt bound by the ideal inequality. The masks at the individual outer moduli remain on the rows.

To estimate $d_e$ open the square. For each two samples, define $\gamma:=(u,u')$, $A_1:=u/\gamma$, $A_2:=u'/\gamma$, $t:=(|c_0|,|c'_0|)$, $a:=|c_0|/t$, $a':=|c'_0|/t$ and $D_0:=C_0/t$. Then $(a,a')=1$ and $a,a'\asymp D_0$. The two group congruences give integers
\[
 h=(aA_1-a'A_2)/(w/e),\qquad z=(A_2v-A_1v')/w.
\]
Indeed the second divisibility holds by taking the determinant of the two group congruences at every prime of $w$. Define $f:=(u,c)$, $f':=(u',c')$, $r_1:=(a,A_2)$, $r_2:=(a',A_1)$, $r_0:=r_1r_2$, $d:=(A_1A_2,taa')$, and $q:=A_1A_2/d$. Then $d/r_0\mid ff'$. On $hz\ne0$ the unit row parameter at each prime of $q$, apart from the inverse short label and a fixed unit, is
\begin{equation}
 \frac{(h/r_0)z}{(a/r_1)(a'/r_2)}\pmod q.\label{eq:reduced_row_parameter}
\end{equation}
For a prime $p\mid A_1$ this follows by substituting $v=wz/A_2$ and $1/w=-h/(ea'A_2)$ in $-v/(cw^2(u/p)^2)$ modulo $p$. For $p\mid A_2$ substitute $v'=-wz/A_1$ and $1/w=h/(eaA_1)$. The same fixed multiplier $1/(e^2t\gamma^2(A_1A_2/p)^2)$ results.

Fix the two outer moduli, $t$ and the indicated gcds. For given $a,a'$ there are divisor-many choices of $w/e$ dividing $aA_1-a'A_2\ne0$. Thus the count before the $O(\gamma)$ lifts of $v,v'$ is $O(D_0^2Z/(r_0\gamma)x^{o(1)})$. The numerator and denominator of the fraction in Eq.~\eqref{eq:reduced_row_parameter} before cancellation have absolute values $O(D_0eUZ/(\gamma^2Wr_0))$ and $O(D_0^2/r_0)$. In a fixed residue class their vectors lie in a determinant-$q$ lattice. Adjacent distinct reduced directions bound triangles with disjoint interiors of area at least $q/2$ inside that rectangle, separating signs first. The number of directions is therefore $O(1+D_0^3eUff'/(W^2r_0))$. A given reduced fraction can occur only through a common multiplier in its numerator and denominator. Since the denominator has size comparable to $D_0^2/r_0$, their number is at most a fixed multiple of $(z,\allowbreak (a/r_1)(a'/r_2))$ for each generating sample: $h/r_0$ is coprime to $(a/r_1)(a'/r_2)$. Each multiplier has divisor-many preimages by factoring the numerator and denominator and solving for $w$. The sum of this gcd over nonzero $|z|\ll Z/\gamma$ is $O((Z/\gamma)x^{o(1)})$ by divisor expansion. Cauchy over directions bounds the squared count by the original total-count bound times the bound for the number of directions. Interpolation of the first and second counts and inclusion of the $O(\gamma)$ lifts give the following norm of the multiplicity function in the complete residue variable:
\[
 \|N_{\rm mult}\|_{3/2}\ll(D_0^2Z)^{2/3}\gamma^{1/3}
 (1+D_0^3eUff'/W^2)^{1/3}x^{o(1)}.
\]
Refining the residue to the two actual row parameters decreases this norm.
\end{proof}

\subsection{Fourth and sixth moments in the dispersion estimate}

We translate the fourth- and sixth-moment bounds into exponents in the original dispersion sum.

\begin{lemma}[Fourth and sixth moments in the dispersion estimate]
\label{lem:her_moving_dispersion}
In the notation of Lemma~\ref{lem:her_moving_density}, a monomial $D$ in the moment bound at $e=1$, $C=K$ contributes at most $x^{-1/2+o(1)}QA b^{-7/2}P^{-1/2}V^{-1/4}D^{1/12}$ after division by $x$. The dyadic frequency and divisor sums preserve this bound.
\end{lemma}
\begin{proof}
The dual H\"older factor is a complete sixth moment on the two independent unit residues. The rows at primes dividing their own frequencies have scalar $-p^{-3/2}$ on unit labels. Their squared inner product contributes $(ff')^{-3}$, retaining a common mask $1_{(m,ff')=1}$. For fixed $f,f'$ this mask is independent of both reduced moduli, so the positive completed sixth moments can be summed over the enclosing product of the two modulus families before expanding the six integer labels. For a triply densely divisible owning modulus, choose the extraction so that its complementary outer factor is doubly densely divisible. Quotient inheritance gives $u/f$ a divisor of size $D$ between $M^{6/7}/(bgfx^\delta)$ and $M^{6/7}$ up to fixed factors, when $Q/V\gg M^{6/7}$, using the whole remaining factor when necessary. Hence $D^{-1}+(D/M)^6\ll bgfx^\delta M^{-6/7}$. Apply the preceding divisor-family bound in both variables and Cauchy on the six labels. The sum of complete moments over fixed $f,f'$ is at most
\[
 U^2[U^2M^3+UM^6bg\max(f,f')x^\delta M^{-6/7}]x^{o(1)}.
\]
Apply H\"older over ordered outer pairs, using $\sum_{u,u'\asymp U}(u,u')^{1/2}\ll U^2 x^{o(1)}$. The two extra powers of $f,f'$ are absorbed by $(ff')^{-3}$. Sum $D_0^{4/3}$ over $t$ and divide by the original $VU^2 C_0^2H^2$. Since $VH^2=Z/g$, the nondegenerate contribution to $d_e$ is at most
\begin{equation}
 g(W/C_0^2)^{1/3}[M+M^2(bgx^\delta M^{-6/7}/U)^{1/3}]
 [1+C_0^3eU/W^2]^{1/3}x^{o(1)}.\label{eq:moving_row_contribution}
\end{equation}
On the lower-order moduli use the fourth moment at the unique primes instead. For a length $l$ progression with step coprime to $q$, the complete four-label moment is $O((ql^2+\sqrt q\,l^4)x^{o(1)})$. Indeed, integer pairings give $O(ql^2)$. Assign every exceptional prime to one of its three pairings. If the greatest of their three divisor products exceeds the progression span, its two congruences force an integer pairing. Otherwise the two independent congruences save its square, which dominates the square roots of all three products. The good-prime correlation estimate of Lemma~\ref{lem:her_correlation_inputs} bounds all remaining tuples. Split the short interval modulo $\gamma d$ so the previously removed prime factors are scalar. Cauchy over progressions and the common residue gives the fourth-moment factor $O((\gamma d\sqrt q\,M+q^{1/4}M^2)x^{o(1)})$. Combine this with the square root of the squared-multiplicity bound and the $O(\gamma)$ lifts, and sum over $t,u,u'$ and $f,f'$. The bound replacing the bound in Eq.~\eqref{eq:moving_row_contribution} is $g(M+M^2/\sqrt U)(\sqrt W/C_0+\sqrt{CU/W})x^{o(1)}$.

If $z=0$ then the reduced pairs $(u,v)$ and $(u',v')$ are equal by coprimality. The second frequency has $O(1+C/W)$ choices since the frequencies coincide modulo $w$ on this sector. This charges $O(M^2(1+C/W)/(C_0H^2))$ in the density. When $h=0$ and $z\ne0$, coprimality gives $a=A_2$, $a'=A_1$. The two progressions are $v=v_0+A_1 l$ and $v'=v'_0+A_2 l$ for $O(\gamma)$ possible lifts $l$. At shared active primes $p\nmid z(m-n)$ the four affine transformations in $l$ have distinct roots or slopes. Their completed correlation is $O(\sqrt p)$ by Lemma~\ref{lem:her_correlation_inputs}. The scalar and zero-argument corrections cost $O(1)$ at that prime. Complete the positive square in $l$ before opening the two short labels, bounding inactive primes trivially. The equal labels cost $O(\gamma M)$ and unequal labels cost $O(\sqrt{\gamma(\gamma,z)(\gamma,m-n)}x^{o(1)})$ each. Divisor expansion on the nonzero differences and on $0<|z|\ll D_0 H$, the divisor-many possibilities for $(u',c'_0)$ at fixed $u c_0$, and $D_0\gamma\asymp U$ give $O((M+M^2\sqrt{C_0/U})/(C_0H)x^{o(1)})$. On the lower-order moduli the simpler count of $O(1+H)$ lifts for $v'$ at fixed $uc_0$ gives $O(M^2(1+H)/(C_0H^2)x^{o(1)})$.

At zero-frequency primes $p\mid e$ the multiplier in the shared matrix on unit labels is $p1_{n=t_pm}-\kappa_p$ by the complete unit Gram, with $t_p$ a cubed unit. The primitive-dilation mean is independent of the dilations at $e$ by CRT. For any fixed primitive matrix $B$ and $d\mid e$, split its rows and columns into residues $a,b'\bmod d$. Twice applying Schatten pinching gives $\sum_{a,b'}\|1_a B1_{b'}\|_6^6\le\|B\|_6^6$. In the mask $n=tm\bmod d$ the retained blocks have orthogonal domains and ranges, and each block is selected with probability at most $3^{\omega(d)}/\varphi(d)$ under a uniformly cubed unit. The triangle inequality in the averaged Schatten norm after expanding over $d\mid e$ bounds the sixth-power multiplier by
\[
 \prod_{p\mid e}[\kappa_p+p(\gcd(3,p-1)/(p-1))^{1/6}]^6\ll e^5x^{o(1)}.
\]
Lemma~\ref{her:self:primitive-sixth} and $O(V/e_s)$ eligible $s$ therefore give $\int\tr[(LL^*)^3]\ll (W^3e^2M^4+W^2e^3M^6)x^{o(1)}/e_s$. Here $H^2\varphi(w)^2/U^2\ll1$. Also $\int\tr[F]\ll Mx^{o(1)}/e_s$ by counting the original samples. The Schatten interpolation inequality
\[
 \tr[FLL^*]\le[\tr[(LL^*)^3]\tr[F]\tr[F^2]]^{1/3}
\]
follows from Schatten H\"older and interpolation of $\|F\|_{3/2}$. Apply scalar H\"older on the group measure and Cauchy on the original samples using $|X^*LY|^2\ll M\|L^*X\|^2x^{o(1)}$. Each frequency shell in the convention of Lemma~\ref{lem:her_dispersion_input} contributes to its $T_2$ at most
\[
 V^2U^3\sqrt W M r_C e^{-1/2} e_s^{-5/6}
 [M^2(1+eM^2/W)d_e]^{1/6}x^{o(1)}.
\]
This uses the weaker $e^6$ pinching cost, which already suffices. Restoring the original dyadic normalizations gives, for each resulting monomial $D$ inside the sixth root after setting $e=1$ and $C=K$, the final normalized bound
\[
 x^{-1/2} Q A b^{-7/2}P^{-1/2} V^{-1/4} D^{1/12}x^{o(1)}.
\]
The powers of $C$ after the sixth root lie strictly between $-1$ and $2$, so their dyadic sums against $r_C$ converge at both ends. In $d_e$ the power of $e$ is at most one with $C$ fixed. The remaining factor is at most $e^{-1/6}e_s^{-5/6}$, summable up to $x^{o(1)}$ by summing $e/(e_s)\mid g$ first. Substitution of $U=Q/(bVg)$, $W=Vg$, $K=xPU/(bQ^2M)$ into these monomials gives their contributions to the displayed normalized bound. Before taking the final square root each $g$-power is at most $-5/3$. At a prime occurring in $j=1,\allowbreak 2,\allowbreak 3$ of the removed divisors, charging its $p^j$ from $A$ and taking the worse endpoint of $S/(b x^\delta)\ll V\ll S$ give a prime exponent at most $-14/9$ for the improved density and $-37/24$ for the lower-level bound. Each $P$ exponent is negative, so higher valuations sum geometrically. These inequalities permit all removed divisors and the original shared gcd sectors in the stated discrepancy.
\end{proof}

\subsection{Bilinear discrepancy on the admitted cells}
\label{app:hereditary:upper-bilinear}

We check the bilinear discrepancy on the cells admitted by the modulus and factor-length restrictions.

\begin{lemma}[Bilinear discrepancy on the admitted cells]
\label{lem:her_upper_bilinear}
Let $f$ be a separated bilinear convolution satisfying the coefficient
hypotheses of Lemma~\ref{lem:her_bilinear_input}. On an admitted cell,
let $\mathcal Q$ consist of its original moduli and let $a$ be a
coherent primitive system. Then for all $A>0$ and fixed $K\ge0$,
\begin{equation}
 \sum_{d\in\mathcal Q}\tau(d)^K|\Delta_f(d,a(d))|
   \ll_{A,K}x(\log x)^{-A}.\label{eq:admitted_bilinear_discrepancy}
\end{equation}
The bound in Eq.~\eqref{eq:admitted_bilinear_discrepancy} holds with a sharp prime or prime-pair endpoint of
product scale $x^c$ on cells of modulus scale $x^t$ with $t+c<1$.
\end{lemma}
\begin{proof}
Apply Eq.~\eqref{eq:upper_bilinear_log_discrepancy} of Lemma~\ref{lem:her_bilinear_input}, using its elementary case or the divisor extraction specified for the cell.
For a sharp endpoint choose $D>A+C+1$ in the transition estimate of
Lemma~\ref{lem:her_bilinear_input}. The two errors are
$O(x(\log x)^{-A})$ since $t+c<1$ with fixed slack. Apply the smooth
comparison with this choice of $D$.
\end{proof}

\subsection{The marked ordinary exterior square}

Marking one or two primes in the exterior square leaves a cofactor whose size controls its contribution.

\begin{lemma}[The marked ordinary exterior square]
The enlarged positive exterior square with one or two prescribed prime marks is bounded by the cofactor calculation below, including equal prime bins and the original modulus.
\end{lemma}
\begin{proof}
Define $m:=n+h_i$. Prescribe one or two prime marks with product $b$.
On a band ending at $y$ augment the root weight by the
one-coordinate Selberg test of radius $z_y$ on $m/b$, where every
remaining prime factor on the specified family exceeds $x^{z_y}$.
The test equals one on that family. Summing the bands and taking the
unrestricted positive square therefore gives an upper bound, including
for signed root arrays. For two bands ending at $y,y'$, the retained
divisors yield $m\equiv a\bmod q$ with $(a,q)=1$ and
$q\le x^{y+y'+o(1)}$; the two cofactor divisors have least common
multiple $e_0\le x^{z_y+z_{y'}}$. Incompatible choices contribute zero.
Each $q$ has $x^{o(1)}$ assignments, and the coefficient of $e_0$ is
divisor-bounded. The density at zero frequency is $1/(qbe_0)$.
Each mark is above the retained prime cap and its own cofactor radius.
The shared-prime local Gram comparison in
Lemmas~\ref{scs:kernel} and~\ref{scs:tensor} apply on the unmarked primes. Disjoint
bands have zero diagonal cross term, and the harmonic normalization
of the one-coordinate Selberg test gives $1/z_y$ on each
diagonal. Relative to the original exterior norm the multiplier is
$(0.49999-y)/z_y$. Each prescribed prime contributes $d\alpha/\alpha$.
For ordinary counting it suffices that
$\log_x b+y+y'+z_y+z_{y'}<1$ with fixed slack, by summing the
unit errors over the selected divisors and marks.

For a one-mark square define $p:=b$ and $e:=e_0$. For a two-mark
square write $b=p_1p$ and define $e:=p_1e_0$. Fix the exponent cells of both
marks. After Mellin separation the bounded coefficient of $e$ is
independent of $p$ and may depend on the outer assignment. For a
nonnegative smooth majorant $\psi$ of the original interval, Poisson
summation on the quotient $m/(pe)$ gives
\[
 \frac{x}{qpe}\sum_{h\in\mathbb Z}
 \widehat\psi(\frac{hx}{qpe})e_q(ah\overline{pe}).
\]
On a nonzero dyadic block of sizes $H,Q,P,E$ respectively for
$|h|,q,p,e$, only $H\le x^\epsilon QPE/x$ is needed.
Under $H<P$ and $8HP<Q$, the reduced fractions $h/p$ with a
fixed sign are distinct modulo $q$. For $k\ge2$ the congruence
between sums of $k$ inverses on each side in the variable $e$ has
aggregate count $O(x^{o(1)}(QE^k+E^{2k}))$ over $q\asymp Q$.
A nonzero rational difference has a numerator with $x^{o(1)}$
divisors. In a rational equality each maximum prime valuation
of the denominators occurs twice. Their least common multiple
$L$ therefore satisfies $L\le(2E)^k$, and for fixed $L$ there
are at most $\tau(L)^{2k}$ denominator tuples.
H\"older in the distinct frequencies, additive orthogonality, and
H\"older in $q$ now give the following bound after division by $x$:
\begin{equation}
 x^{o(1)}
 ((\frac{H^{2k-1}Q}{PE^k})^{1/(2k)}
       +(\frac{H^{2k-1}}P)^{1/(2k)}).\label{eq:ordinary_marked_square}
\end{equation}
In the transposed orientation assume $H\ll E$ and $8HE<Q$.
On $(|h|,e)\asymp G$, each reduced $h/e$ has $O(G)$
representatives and there are $O(HE/G^2)$ reduced fractions.
Their contribution before completion is multiplied by
$G(HE/G^2)^{1-1/(2k)}$. Summing over $G$ is admissible since its
exponent is $-1+1/k$. The bound in Eq.~\eqref{eq:ordinary_marked_square} follows with $P,E$
interchanged.

For the coupled estimate let $1\le H\le E$. The number of rational
equalities $\sum_{j\le k}h_j/e_j=\sum_{j>k}h_j/e_j$ on the same
dyadic intervals is $O((HE)^kx^{o(1)})$. For reduced fractions
write $L_i=[e_1,\ldots,e_i]$, $L_0=1$ and $g_i=L_i/L_{i-1}$.
With the later numerators fixed the equality multiplied by $L_i$
places $h_i$ in one residue modulo $g_i$, since $L_i/e_i$ is a unit
there. Thus the numerator count is $O_k(\prod_i(1+H/g_i))$.
At fixed $L=L_{2k}\le(2E)^k$ the number of denominator choices is
$x^{o(1)}$. A term with $j$ factors $H/g_i$ is bounded by
$H^j\min(1,\allowbreak (2E)^{2k-j}/L)$. Sum the first alternative over
$L$ for $j\le k$ and the second for $j>k$, using $H\le E$.
For general fractions fix a dyadic divisor size $D\asymp(|h|,e)$.
The reduced denominators and numerators have sizes $E/D,H/D$ up
to absolute factors and have multiplicity $O(D)$. Embed the finitely
many rational values in a cyclic group by clearing a common
denominator and taking the group order larger than twice the maximum
absolute $2k$-term sum. The triangle inequality in the normalized
$L^{2k}$ Fourier norm combines the dyadic classes; each contributes
at most $O((HE)^{1/2}x^{o(1)})$ to this norm.
Clearing denominators for nonzero rational differences now gives the
modulus-averaged congruence count
$O(x^{o(1)}(Q(HE)^k+(HE)^{2k}))$. For $2P<Q$, take the distinct
samples $a/p$ and complete in the variable $h/e$. This bounds the
error divided by $x$ by
\[
 x^{o(1)}((\frac{QH^k}{PE^k})^{1/(2k)}
                           +\frac{H}{P^{1/(2k)}}).
\]
The same proof permits transposition under the interchanged guards.

For a one-mark cell $[l,u]$ and maximal band radius $Y$, define
$z_y:=(1-u+b')/2-y$. The first orientation permits
$b'<\min\{l/(2k-1),[k-(k+1)2Y]/(k-1)-u\}$.
The coupled orientation permits $b'<l/(2k)$ when
$(k+1)2Y+(k-1)u<k$, and its transpose permits
$b'<\min\{(1-2Y-u)/(2k-1),l+(1-4Y)/(k-1)\}$.
Retain only orientations satisfying their injectivity and roughness
conditions. Choose among $2\le k\le6$ and retreat by at least
$0.0004$ in the admissible gain. The two-mark fourth moment uses the
upper exponent of the mark product in place of $u$ in $z_y$ and one
third of the lower exponent of the sampled prime, less $0.0004$,
for the gain. Fine rectangular subdivisions of a clipped two-mark
triangle enlarge its upper exponent by at most twice the mesh.
The strict margins allow the mesh to tend to zero after the
arithmetic limit. In equal prime bins average the two ordered
orientations with weight $1/2$; repeated primes have harmonic
mass $O(\sum_{p\ge x^\eta}p^{-2})$. These comparisons evaluate
the enlarged positive squares with the original physical modulus and
the common fixed coefficients.
\end{proof}

\subsection{Switching the marked three-prime product}

Switching the three-prime product gives a second estimate on the rectangular tests.

\begin{lemma}[Switching the marked three-prime product]
\label{lem:her_marked_three_prime_switch}
On the rectangular tests through level $0.532$, the switched three-prime term has the mixed-price upper bound obtained below from the positive inner and exterior squares.
\end{lemma}
\begin{proof}
For the rectangular tests through $0.532$ the ordered three-colour
form differs from the forward Buchstab remainder. Define
$a:=0.4284$, $L:=1-a$, $\lambda:=1-2a$, $I:=0.3624$ and
$\zeta:=L-I=0.2092$. Denote the mixed form on separated roots by
$M(f)$. Remove any tuple having a subset of prime exponents in
$[a,L]$ using the first such subset and the bilinear bound.
On the remaining $\lambda$-rough products the mixed form of
$\sum_{d\mid n+h_i,\,d<x^a}\mu(d)$ vanishes. Every divisor
appearing here has at most two prime factors because $3\lambda>a$.
Use its marked primes as one group, expand cofactor roughness by
inclusion--exclusion over primes below $x^\lambda$, and stop on
first reaching $a$. A crossing lies in $[a,L]$, and an uncrossed
term has an unrestricted factor of exponent $>L$. Use the bilinear estimates of Lemmas~\ref{lem:prime_dense_distribution}, \ref{lem:incidence_type_ii_tool} and~\ref{lem:her_upper_bilinear} on their respective intervals, and the one-smooth-factor estimate of Lemma~\ref{lem:smooth_factor_distribution_inputs}(a). Their width and length conditions for the $L(\ell)$ rows are those in Lemma~\ref{lem:her_width_verification}. The coefficient on a grouped product counts its labelled primes and the squarefree product of the small primes selected before stopping, with the latter's M\"obius sign. At a first crossing record the last selected prime and the preceding product separately. With other factors fixed, the ordering test, the bound on that product before and after the crossing, and the upper bound on the small primes all impose intervals on the remaining prime. Fixing earlier eligible subsets imposes finitely many further interval comparisons on the labelled rough primes, of which there are at most $1/\lambda+1$. Assigning the factors of the cofactor to the original colours and the stopped product costs a fixed divisor power. Lemma~\ref{lem:ordered_stop_coefficients} therefore gives the required subsetwise Siegel--Walfisz property at polynomial scales. If the complementary coefficient of a long smooth factor is shorter than $x^\eta$, choose $\eta<1-\theta$ and sum the smooth factor directly in its progression; the accumulated endpoint error is $O(x^{\theta+\eta+o(1)})$. This argument uses the separate convolution estimates at the present parameters. The principal term vanishes on separated
roots. On an even number of primes the small and large complementary
subsets have equal signs and their alternating sum is zero. On an
odd number it suffices to consider one, three and five factors,
since $7\lambda>1$. The small-subset sum on a prime is one.
On three factors it is zero when one exceeds $L$ and $-2$ when
all are below $a$. On five factors every pair lies below $L$ because
$1-3\lambda<L$, hence below $a$ after the bilinear removal.
There the sum is $1-5+10=6$.

For an admitted cutoff $\ell$, split off the three-prime part whose
least exponent $A<\ell$. Replace each of its prime colours by a
$\lambda$-rough number of the same size on its separated box.
For the rough triple expand the small-prime divisors in each colour,
attach the initial divisor to the larger of the other two colours,
and stop when the grouped exponent reaches $a$. At a crossing the
group is in $[a,L]$. Otherwise each of the three short divisor
exponents is less than $a-L/2=0.1426<\lambda$ and the three
unrestricted factors have positive length exponents. In the absence
of a smooth or bilinear group their three pair sums exceed $L$:
from a pair below $a$ adding the three short factors crosses $a$,
since the complement of the third smooth factor exceeds $a$.
A further admitted bilinear interval $[a',a]$ raises each lower
pair threshold to $1-a'$. The two inequalities containing the
least-colour smooth factor give total short exponent
$T<\ell-1+2a'$. The dispersion estimate therefore evaluates this
rough product on the admitted cells.

The least rough colour is prime because $\ell<2\lambda$. In the
other two colours subtract their two-prime parts from their rough
indicators. In a one-split term take the least original colour and
the two split primes as marks. All their pairs are below $L$ since
$\ell+a-\lambda<L$. If a mark is below $\zeta$, group the largest
pair and keep the smallest prime as the other group. The uncrossed
free factor then exceeds $L-\zeta=I$. After the bilinear removal,
the remaining three marks are all at least $\zeta$. Write $E$ for
the four-prime products with three least exponents $r\le s\le t$,
$r\ge\zeta$, $s+t<a$; write $S$ for the five-prime products with
all pairs below $a$ and $j$ for the number of their exponents at
least $\zeta$. There are three one-split representations on $E$,
by the choice of the least colour. The unsplit prime is between
$1-3a/2$ and $1-3\zeta$, hence exceeds $\ell$. On $S$ each
individual exponent is at most $(4a-1)/3<\ell$, and each two-prime
colour is above $\ell$. The corresponding counts are
$3\binom{j}{3}$ one-split representations and
$5\cdot3=15$ two-split representations. Applying these signed
counts to the preceding alternating sum gives
\[
 M(\Pi)=2M(Q)-6M(1_E)+M((24-6\tbinom{j}{3})1_S),
\]
where $Q$ counts each three-prime product with exponents in
$[\ell,a)$ once. The second cutoff $c$ admits the bilinear band
$[c,a]$. It removes from $Q$ triples with largest exponent in that
band, from $E$ triples of small exponents with $s+t$ in that band,
and from $S$ tuples with any pair in that band. For the removals use the interval marks and piecewise smooth marks with the finitely many order and size cuts specified here. On a separated prime box the first eligible grouping is fixed and Lemma~\ref{lem:ordered_stop_coefficients} applies. First take the arithmetic limit for each fixed box. A box meeting a proper cut is bounded by its positive inner square and the full rough exterior square as in Subsection~\ref{subsec:rough_two_measure}. The inner square on such a boundary box is evaluated with the same bilinear grouping on the enlarged interval, using the fixed slack in the admitted cell. Its limiting mass tends to zero after summing the boundary boxes, by Lemma~\ref{lem:ordered_mark_density} and Cauchy--Schwarz on their union. Where a cut lies on an endpoint shared by two bilinear ranges, use their overlapping retreated ranges. This proves vanishing for the marked removals used here.

We describe the marked identity used to price the surviving $Q$.
Let $D$ be the semiprimes whose smaller exponent lies in
$[\ell,a)$, define $J:=\Pi+D+Q$, and let $Z_h$ sum the marker $h$
over prime factors. Choose $h$ supported in $[\ell,\allowbreak 1-3a/2)$.
Then $M(JZ_h)=0$. To see this on the surviving rough products,
multiply $Z_h$ by one minus the number of prime factors below
$\ell$. In a double mark, group the two primes if their sum is
below $a$ and use the bilinear estimate if it lies in $[a,L]$.
Above $L$, expand the larger mark as a rough colour minus its
two-prime part and apply the three-colour argument just given.
On $E$ the possible resulting arguments of $h$ are the unsplit
large exponent and the three small pairs. On $S$ they are pair
sums. Indeed a three-prime product cannot have two exponents below
$\ell$ since $a+2\ell<1$. On a four-prime product with least
exponent below $\zeta$, keep its three small primes and expand the
large prime as a rough group minus its two-prime part. The latter
belongs to $S$, while the former has the stopped evaluation.
The unsplit large exponent and all three small pairs on $E$ exceed
$1-3a/2$ (the small pairs are at least $2\zeta$). On $S$ each
pair exceeds $1-3a/2$ because its complementary three primes have
sum below $3a/2$. These terms vanish for the prescribed marker.
This identity survives the smaller bilinear cutoff by the same
interval-mark argument.

On any surviving triple let $h_j$ be the signed mark on prime
$j$ and let the positive mark weights be $v_j$. Allocate the
remaining coefficient $1-\sum_j h_j$ in proportion to $v_j$.
The mark identity puts the opposite $h_j$ on the semiprime
term. Cauchy--Schwarz for the common marked measure gives an inner
squared cost $(1-\sum_j h_j)^2/\sum_j v_j$ on triples and
$h_j^2/v_j$ on marked semiprimes. The exterior square has charge
$v_j(0.49999-y)/z_y$ against prime harmonic measure and is
bounded by the ordinary cofactor calculation above. This gives
the triple term in the mixed price. The two remaining terms in the
display use their own positive inner and marked exterior squares.
\end{proof}

\subsection{The two forward decompositions}

The two forward cutoffs require separate Buchstab decompositions before applying the distribution estimates.

\begin{lemma}[The two forward decompositions]
\label{lem:her_forward_transfer}
For $(a,I)=(0.4322,0.3657)$ and $(a,I)=(0.4346,0.3678)$, the forward Buchstab expansion admits the following decomposition into retained terms and complementary charges. For the positive triple inner square through $X=0.26248$, the moving-row errors have a power saving and the resulting progression comparison has arbitrary logarithmic saving.
\end{lemma}
\begin{proof}
Start from Buchstab's identity with the decreasing prime labels of Lemma~\ref{lem:ordered_five_prime_inputs}. In the two parameter choices below only the expansion identity is used from that lemma. The stopped and reversed terms are retained with the multiplicities computed here. On a separated box use Lemma~\ref{lem:ordered_stop_coefficients} on the selected shorter group, Lemmas~\ref{lem:prime_dense_distribution}, \ref{lem:incidence_type_ii_tool} and~\ref{lem:her_upper_bilinear} on the successive bilinear ranges, and Lemma~\ref{lem:smooth_factor_distribution_inputs}(a) for the long smooth singleton. The inequalities for $(a,I)$ are the $F,E$ tests of Lemma~\ref{lem:her_width_verification}. The ordering, one-step stopping and first-eligible restrictions give the same interval sections after the other labels are fixed as in Lemma~\ref{lem:her_marked_three_prime_switch}. For Heath--Brown groups use the smooth-factor or M\"obius coefficient at polynomial scale, with the same coprimality restriction. The small complementary scale is covered by direct progression counting as in that lemma. Write $\Pi$ for
the prime indicator and $\Theta=\Pi-b$ for the retained sequence.
The two choices $(a,I)$ are $(0.4322,\allowbreak 0.3657)$ and $(0.4346,\allowbreak 0.3678)$.
In both define $L:=1-a$, $\lambda:=1-2a$ and $\zeta:=L-I$.
Throughout the changes below, repeated rough prime factors occupy
$O(x^{1-\lambda+o(1)})$ integers. Assign each tuple with a
subproduct of exponent in $[a,L]$ to its first such subproduct,
keeping its original sign. Separate the labelled prime intervals
before applying the bilinear estimate. In the positive second
Buchstab term with $p_1>p_2$, $p_1p_2<x^a$, stop the expansion
when $p_2\ge x^\zeta$. In the first forward remainder retain a composite cofactor as
a separate positive term. There are two cofactor primes there since
$L+3\zeta>1$. For the stopped second term, the cofactor has one or
two primes when $5\zeta>1$; the five-factor alternative at the
second parameter choice is treated below. For
$\Delta=a/2-\zeta$, integrating the two stopped contributions over
$\zeta\le v\le a/2$, $v\le u\le a-v$, bounds their combined
normalized mass by
\begin{equation}
 \frac{\Delta^2}{\zeta^2}
 (\frac1L+\frac{1/2-2\zeta}{\zeta^2})
 +\frac{2\Delta^3}{3\zeta^3(L-a/2)} .\label{eq:stopped_pair_mass}
\end{equation}
For the first term integrate $1/(1-u-v)$ and the two-prime
cofactor density $\int_v^{(1-u-v)/2}dt/[t(1-u-v-t)]$ against
$du\,dv/(uv)$. In the second term the lesser cofactor prime lies
in an interval of length $(a-2v)/2$, and the four reciprocal prime
factors are at most $1/[\zeta^3(L-a/2)]$.

The cofactor in \(\Gamma_4\) can now be composite. The product then has five factors, because \(L+4\lambda>1\), and it enters the signed five-prime sum below. For the part with prime cofactor, replace the distinguished prime \(p_1<x^a\) by an unrestricted prime with the other three factors fixed, keeping \(p_3p_4<x^a\), \(p_3\le p_4\), \(p_3<p_2<x^\zeta\). The complement forces \(\alpha_1+\alpha_2>L\) and \(\alpha_1>\alpha_2\). The part added with \(\alpha_1\in[a,L]\) is bilinear. The part with \(\alpha_1>L\) returns with positive sign and has multiplicity two, because \(p_3\) is the smallest of the three small primes. Their sum is below \(a\), so their ordered volume is at most \((7a-3)^3/(3!)^2\). This gives the mass bound \(m_4=2(7a-3)^3/((3!)^2\lambda^3 L)\).

Write the unrestricted distinguished prime as the indicator of a
$\lambda$-rough cofactor minus its composite part. The first contribution is
the sixth sifted family, since the two shorter groups satisfy
$p_3p_4<x^a$, $p_2<x^\zeta$. The composite part returns positively.
Each triple of marked primes has at most two labelings, since $p_3$
is least. For $k=6,\allowbreak 7$ the total multiplicity is at most
$\binom{k-1}{3}+2\binom{k}{3}$, equal to $50,\allowbreak 90$. For five
primes the composite reversal contributes eight assignments in each
of the following two configurations. With one large prime, choose
three of the four small primes and order the last two marks. With
two large primes, take the three small primes and either order, or
choose two small primes and either large prime as $p_4$.
Define $d:=7a-3$. In a five-prime product with no eligible subset, every
pair exceeding $L$ contains the largest exponent $v$. Otherwise the
complement forces $v<a-2\lambda<1/5$. Also $v<a$, since
$4\lambda>a$. If all four pairs containing $v$ exceed $L$, the
three small forward labels give one choice in $\Gamma_5$ and the
subtracted $\Gamma_4$ has three choices, for signed multiplicity
$-2$. If only one pair exceeds $L$, the transition between sums
below $a$ and above $L$ gives a gap of at least $\lambda$ between
adjacent small exponents. Only the largest of these can be above
that gap, since $8\lambda>1$. The two admissible large labels in
$\Gamma_5$ now give sign $+2$, and the second-prime test excludes
$\Gamma_4$. The eight reversed labels give total multiplicities
$6,\allowbreak 10$, respectively.

Lemma~\ref{lem:her_unassigned_volumes} bounds the six- and seven-factor terms. In both cases it supplies an inner bilinear group in $[3/7,1-4\lambda]$, the corresponding ordered volume, and the outer marked-square price. For the remaining five-factor cases define $d:=7a-3$.

For the first case order the four small exponents and take their minimum \(t\) and successive gaps \(g_1,g_2,g_3\). The conditions \(v<a\) and \(u_2+u_3+u_4<a\) give \(t\)-interval length at most \((d-3g_1-2g_2-g_3)_+/12\). The volume is at most \(d^4/(12\cdot4!\cdot6)\). Moreover \(v>1-4a/3>0.4184\), so the singleton supplies the inner bilinear evaluation. In the second case use the minimum \(t\) and gaps \(g_1,g_2\) of the three small exponents and the gap \(g_3\) between the two largest exponents. The largest small plus the largest large is below \(a\), giving \(t>\lambda+g_2+g_3\). The small triple gives \(3t+2g_1+g_2<a\). The coordinate determinant is \(1/2\), and hence the ordered volume is at most \(d^4/(6\cdot4!\cdot24)\). The larger of the small triple and the sum of the largest large and largest small is at least \(3/7\). Indeed, for small mean \(m\) and large mean \((1-3m)/2\), their respective lower bounds are \(3m\) and \((1-m)/2\). Both subset sums are below \(a\), so the inner evaluation applies here too.

The unusual five-prime inner densities follow by multiplying the
last two ordered-volume bounds by the signed-label multiplicities
and dividing respectively by $\lambda^4(1-4a/3)$ and $4\lambda^5$.
Mark any three small primes of sum below $a$ on the exterior leg.
There are four choices in the first configuration and one in the
second. Their unordered harmonic mass is at most
$d^3/[(3!)^2\lambda^3]$. The cofactor bound above applies. For all
five-prime tuples with largest pair below $a$ the multiplicity is
at most 24. The nested set with cutoff $0.4165$ has the previous
self evaluation; every tuple of the difference has a pair in
$[0.4165,a]$ and hence an inner bilinear grouping.

At the second parameter choice, \(5\zeta<1<6\zeta\). A stopped small-pair term can have five prime factors, all at least \(x^\zeta\). The largest pair has exponent at most \(1-3\zeta<a\). Its least prime serves as the second mark, giving at most four choices of the first mark. Every old forward or reversed five-prime labeling has its second mark below \(x^\zeta\). Thus for \(k\) exponents below \(\zeta\), the first five multiplicity ceilings for \(k=0,1,2,3,4\) are \(4,0,3,10,18\). The case \(k=5\) is empty. Since \(4\le10\), the ordered-simplex first- and second-moment ceilings above continue to apply with zero volume for five exponents below \(\zeta\).

Second, the three small primes in the additional reversed four-prime term can have total exponent as low as \(3\lambda=0.3924\). For total at least \(0.4015\), their product gives the bilinear self evaluation on every inner cell. Bound its first moment by that of the entire reversed term. Below \(0.4015\) mark the three primes on the inner leg using the shell-dependent radius \(\min(\lambda,(1-\sum u_j)/2-0.26248)-0.0001>0\). Apply the same marked-square calculation on the outer leg through radius \(0.275875\) to the entire family. Cauchy--Schwarz with the sum of the two inner charges now bounds the full reversed four-prime pairing. The unusual five-, six- and seven-prime cases have the bilinear groups established above, using \(1-4a/3>0.4184\) and \(3/7<1-4\lambda<1/2\).

For the pure-triple part write $s\le t\le u$, $s+t+u=1$ and
retain $u\le a$, $t-s<\lambda-10^{-5}$, and $0.2021\le s\le b$,
where $b$ is $0.2431$ or $0.23669$, respectively. After the
three-colour Heath--Brown expansion each factor exceeding $\lambda$
is a smooth singleton of size below $I$, since the smooth and
bilinear alternatives were removed. Let $T$ be the sum of the
smaller exponents. Any subset of singletons of sum $<a$ still has
sum $<a$ after adding all of $T$, since the increments are at most
$L-a$ and crossing gives a bilinear grouping. Hence there are at
least three singletons. For exactly three, all pairs exceed $L$,
$T<1-3L/2<s$, and every colour contains one. Their two pair
inequalities give $T<s-\lambda\le 0.1075,\allowbreak 0.10589$ respectively.
The three-factor bound from Lemmas~\ref{her:self:primitive-sixth} and~\ref{lem:her_moving_dispersion} therefore applies.

For four or more singletons, use the two parameter pairs separately in the following argument. The two least singletons have
sum at most $1/2<L$, so $T<a-2\lambda<s$. Attach the small
factors of each colour to one singleton of that colour. The $s$-colour
contains exactly one entry because $s<2\lambda$. Neither other
colour can have four, since $4\lambda>a$. If a colour has three,
its two least entries have sum between $2\lambda>a-s$ and
$2a/3<L-s$, contradicting the absence of a bilinear subset.
In a two-entry colour each entry is below $a-s$, since an entry
above $L-s$ and a second above $\lambda$ would exceed $a$.
As $u+2s=1-(t-s)>2a$, the $u$-colour has one entry. With at
least four we are left with exactly two entries in the $t$-colour.
Pair the $u$-entry with each of the three other entries. Their
sums exceed $a$ since $1/3+\lambda>a$. The corresponding original
singleton pairs therefore already exceed $L$. The other three
singletons each exceed $L-I=\zeta$. The $t$-colour would then
have exponent $t>2\zeta$. The respective bounds $t<0.37869<0.4042$ and $t<0.36748<0.3952$ contradict this. This excludes the last case.

The balanced composite comparison only uses bilinear products whose
shorter group has exponent between $0.49$ and $1/2$. Its two-,
three- and four-prime indicators have a prime or a product of two
primes on that side, so each has Siegel--Walfisz on separated
prime boxes. Each prime exceeds the retained fragment cap. For
inner prefix $X$, write $m_C$ for the lower augmented-square mass
of these disjoint composite events. Projecting away the complementary
augmented vector gives squared price
$1-(1/(0.49999-X)-m_C)^{-1}$. The calculation on the largest outer
rectangle and the inner square includes all smaller prefixes by
restriction.

Choose a constant auxiliary exponent \(s<2\lambda\) with \(s\le0.2241\). At constant radius, the auxiliary expansion in Lemma~\ref{scs:auxiliary-identity} gives \(T_s f(n)=W_s(n+h_i)B_f(n)\) with the same scalar \(W_s\) for every retained root. For \(Z=x^s\) define \(G(Z):=\sum_{b\le Z,(b,W)=1}\mu^2(b)/\varphi(b)\). At a rough integer \(m\) no auxiliary index up to \(Z\) can contain two of its primes. Replacing the contrast \(1/(p-1)\) by \(-1\) at each prime dividing \(m\) gives the exact identity
\begin{equation}
 W_s(m)=1-\sum_{\substack{p\mid m\\p\le Z}}
       \frac{p}{p-1}\frac{G^{(p)}(Z/p)}{G(Z)} ,\label{eq:rough_augmentation_multiplier}
\end{equation}
where the superscript omits auxiliary indices divisible by \(p\). The ordinary harmonic asymptotic gives \(G(x^t)/G(x^s)\to t/s\) for each fixed \(0<t\le s\). Monotonicity between points of a fixed mesh, followed by mesh refinement, makes the upper estimate uniform down to \(t=0\). Since \(p>x^{\lambda-o(1)}\), it follows that \(W_s(m)\ge1-\sum_j(1-u_j/s)_+-o(1)\). The sum is convex in the exponents and hence its maximum on the ordered five-prime simplex occurs at a vertex. Write \(w_s\) for the resulting lower bound without the vanishing error.

Write the positive exceptional weight retained in the projection as \(h+b_5\), where \(h\) is supported on integers rough at \(s\) and \(b_5\) lies on the all-small-pair five-prime set. For \(w_s>0\), use the inner vector \(B_f[(1-t)\Pi+th+tb_5/W_s]\) against \(T_s g\). Its scalar product with \(T_s f\) is exactly the original inner form with weight \((1-t)\Pi+t(h+b_5)\). Its squared norm is bounded by \((1-t)^2+t^2(S_h+24M_5/w_s^2)+o(1)\) per unit inner norm, using disjoint supports and the inner bound on \(b_5\). This preserves the original signed mixed form without replacing \(W_s\) by one on the five-prime integers. Project off \((1-C_a)T_s f\) and charge the other exceptional terms separately. This bound also applies to the earlier levels 0.531 and 0.532.

When $s>\zeta$ a pure triple has at most one prime below $s$,
since $2s+a<1$; integrate its inverse-multiplier surcharge over
the corresponding ordered simplex. The stopped narrow terms use
$W_s\ge 1-3(1-\zeta/s)_++o(1)$; the choice of $s$ retains a
positive right-hand side. Separate measures on disjoint supports
before taking the upper square. For forward faces the 489, 520,
660 admitted cells of orders one, two and three through $0.533$
have largest normalized powers $-0.0124394,\allowbreak -0.010892025$ and
$-448187/120000000$. The corresponding counts through $0.5336$
are 498, 527, 672 and the maxima are $-369857/30000000$,
$-652939/60000000$ and $-434587/120000000$. For the positive
triple inner square through $X=0.26248$, the three upper powers
are $-0.0192234,\allowbreak -0.0163764,\allowbreak -0.0127759$. All use extraction
$0.26926$ in the fourth moving-row estimate above.
\end{proof}

\subsection{The unassigned six- and seven-prime terms}
Subset sums of the ordered exponents distinguish the regions of the rough simplex in those decompositions.

\begin{lemma}[Subset sums and volumes on the rough simplex]
\label{lem:her_unassigned_volumes}
Let $a\in\{0.4322,0.4346\}$, $L:=1-a$, $\lambda:=1-2a$ and $d:=7a-3$. Consider an ordered tuple of $k$ prime exponents at least $\lambda$, with sum one and no subset sum in $[a,L]$, in the forward decomposition. For $k=6,7$ a subset sum belongs to $[3/7,1-4\lambda]$. The ordered volumes in the first $k-1$ coordinates satisfy
\[
 V_6\le\frac{d^5}{12\cdot5!\cdot3\cdot6\cdot5\cdot4},
 \qquad V_7\le\frac{d^6}{7\cdot6!\prod_{j=1}^6\min(3j,4(7-j))}.
\]
For the $\Gamma_5$ labels on the stated inner cells and $0.26414<y\le0.275875$ on the exterior leg, the normalized inner constants and outer squared-norm constants obey the bounds $m_k$ and $K_k$ computed below.
\end{lemma}
\begin{proof}
Define \(L:=1-a\), \(\lambda:=1-2a\) and \(d:=7a-3\), so \(1/8<\lambda<1/7\). All prime exponents are at least \(\lambda\) and have limiting sum one. Assign tuples with a subset sum in \([a,L]\) to their first such subset. The remaining tuples satisfy the following restrictions.

For six ordered exponents some adjacent gap is at least \(\lambda\). The smallest triple sums to at most one half and the largest to at least one half. One can pass between them by replacing one index by the next free adjacent index. Crossing \([a,L]\) requires a step of size at least \(L-a=\lambda\). A gap anywhere except between the fifth and sixth exponents would give two exponents of size at least \(2\lambda\) and total at least \(8\lambda>1\). Write \(u_1\le\cdots\le u_5\) for the five small exponents and \(v\) for the sixth, so \(v\ge2\lambda\). Both \(u_3+u_4+u_5\) and \(v+u_5\) are at most \(1-4\lambda<L\), so both are below \(a\). Their maximum is at least \(3/7\). Indeed, if the first is below \(3/7\), the five small exponents sum to less than \(5/7\), giving \(v>2/7\) and \(v+u_5\ge v+(1-v)/5>3/7\).
For seven ordered exponents the largest triple is at most \(1-4\lambda<L\), so it is below \(a\). Its sum is at least \(3/7\) by averaging. Eight factors would have total at least \(8\lambda>1\).

Let \(V_k\) denote ordered exponent volume in the first \(k-1\) coordinates, with the last eliminated by their sum. For six primes define \(t:=u_1\), \(g_j:=u_{j+1}-u_j\). The restrictions on the two subset sums confine \(t\) to an interval of length at most
\[
 (d-3g_1-6g_2-5g_3-4g_4)_+/12 .
\]
The coordinate determinant is one. Integration over the nonnegative gaps gives \(V_6\le d^5/(12\cdot5!\cdot3\cdot6\cdot5\cdot4)\). For seven primes take all six gaps. The largest triple exceeds \(3/7\) by \(\sum_{j=1}^6\min(3j,4(7-j))g_j/7\). The determinant is \(1/7\), since the total varies by seven times the first exponent at fixed gaps. Integration gives
\[
 V_7\le\frac{d^6}{7\cdot6!\prod_{j=1}^6\min(3j,4(7-j))}.
\]
Prime partial summation gives density $1/\prod_i u_i$ on this simplex. The boundary strips have vanishing measure. Repeated prime factors contribute $O(x^{1-\lambda+o(1)})$ with the divisor weights.

The fourth explicit prime of \(\Gamma_5\) is the smallest. Choosing three others bounds its multiplicity by \(w_k=\binom{k-1}{3}\). Every unassigned tuple has the subset in \([3/7,1-4\lambda]\) exhibited above. This interval lies inside the previously evaluated inner bilinear band starting at \(0.4184\). Assign the first usable group and separate its original order and size restrictions on the prime variables. The inner square is therefore evaluated with its actual multiplicity. Its normalized constant is at most \(m_6=w_6V_6/(2\lambda^6)\) or \(m_7=w_7V_7/\lambda^7\).

For \(0.26414<y\le Y=0.275875\) the physical fragment caps on both legs are smaller than \(\lambda\). At least \(n_6=3\) or \(n_7=5\) exponents lie in \([\lambda,a/3]\), by the upper bound for the three largest small exponents in each case. For each \(j=1,2,3\), mark \(j\) distinct primes in this interval and divide by \(\binom{n_k}{j}\). The ordinary marked square uses the radius \(z_j=\min(\lambda,(1-ja/3)/2-Y)-0.0001>0\). All prime factors exceed this cutoff and the expanded ordinary modulus satisfies \(2Y+ja/3+2z_j<1\). The harmonic mass of unordered marked primes is at most \(((a/3-\lambda)/\lambda)^j/j!\). Thus the outer squared-norm constant is at most
\begin{equation}
 K_k=\min_{1\le j\le3}
 \frac{w_k((a/3-\lambda)/\lambda)^j}{\binom{n_k}{j} j!z_j}.\label{eq:marked_outer_cost}
\end{equation}
\end{proof}

\subsection{Root-cell divisor restrictions}
\label{her:finite-geometry}

The prime assigned to a root restricts the possible cofactor sizes on each grid cell.

\begin{lemma}[Root-cell divisor restrictions]
\label{lem:her_root_cells}
For each stated grid cell, the tail and ownership ceilings below bound its divisor sums for either assignment of the common prime. One successful width test suffices for the cell.
\end{lemma}
\begin{proof}
We describe the integer tests that compare each permitted root rectangle with its arithmetic range. In this subsection an exponent in the cell calculation is measured in millionths. Define $U:=10^6$, $Y:=0.2758746934$ and $\Delta:=1379373467/1966080000000000$. In tables of outer radii the symbol $*$ denotes $Y$, and an integer $n$ denotes $n/U$.

Use the retained old and new rows of Lemma~\ref{def:trial_support_row_parameters}. Multiply their parameters $(a,A,\xi,C,L)$ by $U\rho_*$, and use the same scaling for the second activation $b$ on a new row. A leg of maximum integer size $R$ has size bins with lower edges $z=0,\allowbreak 125,\ldots,\allowbreak 125\lceil R/125\rceil$. Its mandatory size is $m=\max(z,z_{\min})$. The prime-factor grid consists of $0,\allowbreak 99429,\allowbreak 137938,\lceil8\Delta U\rceil$, the nonnegative multiples of $125$ below $137938$, all $\lceil\xi\rceil$, and the cap indices of the enlarged root shells multiplied by $\Delta U$ and rounded up. If the maximum of these entries is $M$, also insert the integers $137938+125j<M$, $j\ge0$. Sort and remove repetitions.

Let $(t,u]$ be a prime grid interval. Begin the tail bound $T$ at $\min(z+125,R)$. For each retained row with $m>\lceil a\rceil$ and $t\ge \lceil\xi\rceil$, decrease $T$ to its minimum with $[\lceil A\rceil-P]_+$. For orders one and two use $P=t$. For order three use
\[
 P=\min(\lfloor3t/2\rfloor,\lfloor L\rfloor),\qquad
 P'=\max(\lfloor3t/2\rfloor,3t-\lceil L\rceil).
\]
If $P'>\lceil C\rceil$ set the order-three ceiling to zero. For an inherited enlarged leg, also impose the cap of every applicable new row of order at least two with $m>\lceil b\rceil$ and $t\ge\lceil\xi\rceil$. Its ceiling is $[\lceil C\rceil-t]_+$ for order two and $[\lceil C\rceil-P']_+$ for order three, with zero in the latter case if $P>\lceil A\rceil$.

On an ordinary inner test, $z_{\min}=252498$ and the individual fragment cap is $c=99429$. Define $g:=[R-m]_+$. For $t\ge\lceil8\Delta U\rceil$ also impose the nonnegative part of
\[
 \begin{cases}
 R-\lfloor5t/6\rfloor, &5t\le6g,\\
 R+\lceil g/5\rceil-
 \max(3t-145000,\min(\lfloor46t/25\rfloor,154300)),&5t>6g .
 \end{cases}
\]
On a leg from the original outer root the individual cap is the largest value $\lceil c_s\Delta U\rceil$ of a shell with $m\le\lceil(j_s+38)\Delta U\rceil$, with value zero if no shell qualifies. Here $j_s,c_s$ are the last index sum and fragment cap of the shell. On an inherited enlarged leg use the enlarged shells and $j_s+37$ instead.

If $t\ge c$, assign $T:=0$; otherwise, for $t>0$ reduce $T$ to $\min(T,c\lfloor T/t\rfloor)$. Define $T^+$ to require that this leg contains a prime in $(t,u]$. Its ceiling is $T$ at $t=0$ and
\[
 \min(T, u+c\lfloor[T-t]_+/t\rfloor)
\]
at $t>0$. Use $-2U$ for an impossible $T^+$ when $t\ge c$ or $t\ge T$.

A fragment test is specified by the increasing index list
\[
 8,40,88,175,350,550,880,1250,1750,2500,3300,4400,6000,
 8000,11000,15000,20000,26000 .
\]
For the first twelve, next three and last three indices, respectively, multiply by $(2,\allowbreak 2,\allowbreak 1)$ for the weak test and $(5,\allowbreak 4,\allowbreak 5/2)$ for the strong test, rounding each product down. For an index $k$ and its product $a_k$, define
\[
 B(t):=\max_{k:\,\lceil k\Delta U\rceil\le t}\lfloor a_k\Delta U\rfloor,
\]
using $-U$ for an empty maximum, including the unrestricted test. On a leg of radius $R$ further truncate $T,T^+$ at $R-B(t)$. If $t\ge R-B(t)$ assign $T:=0$ and $T^+:=-2U$.

Given inner and outer radii $X,Z$, define $R:=\lceil UX\rceil$, $S:=\lceil UZ\rceil$. For $l=499998,\allowbreak 500048,\ldots<R+S+2$, take an outer size edge $j$ if $j+125\ge l-1-R$ and $j\le\min(l+50,S)$. For each prime-grid interval maximize each inner ceiling over the size bins with indices
\[
 \max(0,\lfloor(l-1-j-125)/125\rfloor)
 \ \le i\le\min(\lfloor R/125\rfloor,\lfloor(l+50-j)/125\rfloor).
\]
Write $T_I,T_I^+$ for these maxima and $T_O,T_O^+$ for the outer ceilings at $j$. Define $M:=\max(T_I+T_O^+,T_I^++T_O)$. For order $k=1,\allowbreak 2,\allowbreak 3$ the required integer width is
\[
 N_k=2+\max(0,\max_{(t,u]}\min(u,ku+M-l+1)).
\]
For $k=1$ one may reduce $N_1$ using an individual order-one support row. Define $g:=\max(j,\lfloor(l-1)/2\rfloor,l-1-j-125)$. If $g>\lceil a\rceil+2$, the candidate is $\max(\lceil\xi\rceil+2,\lceil A\rceil+2-g)$. Take the minimum over the applicable candidates and $N_1$. The cell is covered when at least one inequality $N_k\le W_k(l+50)$ holds. This test includes the wheel allowance of one unit. It compares the same nonwheel prime against its two possible owning legs.
\end{proof}

\subsection{Admitted inner and exterior endpoints}

We apply those restrictions at the inner radii and exterior endpoints used in the comparison.

\begin{lemma}[Admitted inner and exterior endpoints]
The tabulated endpoints satisfy the root-cell tests of Lemma~\ref{lem:her_root_cells} for the $26$ inner radii and the specified restrictions.
\end{lemma}
\begin{proof}
For the $26$ radii $X_j$ of Lemma~\ref{lem:her_nested_credit_endpoints}, take the strong inner test. The next table gives the endpoints $P_j,Q_j$ of the prime and sharp extensions and the exterior endpoints satisfying the width and level tests at the seven largest-pair cutoffs. A dash omits the test. The cutoff $0.41361$ covers the low band up to $Q_j$. The outer floor for checking these low rectangles is $247899/U$.

{\footnotesize\setlength{\tabcolsep}{3pt}
\begin{longtable}{r|rrrrrrrrr}
$j$ & $P_j$ & $Q_j$ & $.39999$ & $.4015$ & $.404$ & $.406$ & $.408$ & $.410$ & $.412$ \\ \hline\endfirsthead
$j$ & $P_j$ & $Q_j$ & $.39999$ & $.4015$ & $.404$ & $.406$ & $.408$ & $.410$ & $.412$ \\ \hline\endhead
1 & 269874 & 275246 & -- & -- & 272624 & 273296 & 273796 & 274296 & 274796 \\
2 & 268499 & 275016 & -- & -- & 269124 & 271249 & 273624 & 274124 & 274624 \\
3 & 267946 & 274796 & -- & 268196 & 268546 & 268796 & 269749 & 272249 & 274396 \\
4 & 267749 & 274567 & -- & 267967 & 268317 & 268567 & 268874 & 270374 & 272874 \\
5 & 267446 & 274296 & -- & 267696 & 268046 & 268296 & 268624 & 269796 & 272296 \\
6 & 267268 & 274118 & -- & 267499 & 267868 & 268124 & 268418 & 269618 & 272118 \\
7 & 267146 & 273996 & -- & 267374 & 267746 & 267999 & 268296 & 269496 & 271996 \\
8 & 266819 & 273669 & -- & 267069 & 267419 & 267669 & 267969 & 269169 & 271669 \\
9 & 266639 & 273489 & -- & 266874 & 267239 & 267499 & 267789 & 268989 & 271489 \\
10 & 266374 & 273196 & -- & 266596 & 266946 & 267246 & 267499 & 268696 & 271196 \\
11 & 266124 & 272950 & -- & 266350 & 266700 & 266999 & 267250 & 268450 & 270950 \\
12 & 265831 & 272681 & -- & 266081 & 266431 & 266681 & 266999 & 268181 & 270681 \\
13 & 265561 & 272411 & -- & 265811 & 266161 & 266411 & 266711 & 267911 & 270411 \\
14 & 265374 & 272196 & -- & 265596 & 265946 & 266246 & 266499 & 267696 & 270196 \\
15 & 265124 & 271962 & -- & 265362 & 265712 & 265999 & 266262 & 267462 & 269962 \\
16 & 264874 & 271693 & -- & 265093 & 265443 & 265693 & 265999 & 267193 & 269693 \\
17 & 264574 & 271424 & -- & 264824 & 265174 & 265424 & 265749 & 266924 & 269424 \\
18 & 264374 & 271196 & -- & 264596 & 264946 & 265246 & 265499 & 266696 & 269196 \\
19 & 264125 & 270975 & -- & 264374 & 264725 & 264999 & 265275 & 266475 & 268975 \\
20 & 263874 & 270705 & -- & 264105 & 264455 & 264749 & 265005 & 266205 & 268705 \\
21 & 263624 & 270436 & -- & 263836 & 264186 & 264436 & 264749 & 265936 & 268436 \\
22 & 263374 & 270196 & -- & 263596 & 263946 & 264246 & 264499 & 265696 & 268196 \\
23 & 263137 & 269987 & -- & 263374 & 263737 & 263999 & 264287 & 265487 & 267987 \\
24 & 262874 & 269717 & -- & 263117 & 263467 & 263749 & 264017 & 265217 & 267717 \\
25 & 262624 & 269448 & -- & 262848 & 263198 & 263498 & 263749 & 264048 & 267448 \\
26 & 262374 & 269196 & -- & 262596 & 262946 & 263246 & 263499 & 263796 & 264096 \\
\end{longtable}}

For the upper band use outer floor $Q_j$. The ordered cutoff lists are
\[
 \begin{aligned}(L_1,\ldots,L_4)&=(0.26742,0.272,0.275,0.27779),\\
 (C_1,\ldots,C_5)&=(0.420,0.424,0.4265,0.4275,0.4284).\end{aligned}
\] For each of the unrestricted, weak and strong exterior tests, the endpoint for $(L_a,C_b)$ is the smaller of the two corresponding entries in that row of the next table. Thus the nine entries per row specify all $20$ intersections. Check the two source laws independently. An equal endpoint adds no new roots.

{\footnotesize\setlength{\tabcolsep}{3pt}
\begin{longtable}{r|rrrrrrrrrr}
$j$ & test & $L_1$ & $L_2$ & $L_3$ & $L_4$ & $C_1$ & $C_2$ & $C_3$ & $C_4$ & $C_5$ \\ \hline\endfirsthead
$j$ & test & $L_1$ & $L_2$ & $L_3$ & $L_4$ & $C_1$ & $C_2$ & $C_3$ & $C_4$ & $C_5$ \\ \hline\endhead
1 & full & $*$ & $*$ & $*$ & $*$ & $*$ & $*$ & $*$ & $*$ & $*$ \\
1 & weak & $*$ & $*$ & $*$ & $*$ & $*$ & $*$ & $*$ & $*$ & $*$ \\
1 & strong & $*$ & $*$ & $*$ & $*$ & $*$ & $*$ & $*$ & $*$ & $*$ \\
2 & full & $*$ & $*$ & $*$ & $*$ & $*$ & $*$ & $*$ & $*$ & $*$ \\
2 & weak & $*$ & $*$ & $*$ & $*$ & $*$ & $*$ & $*$ & $*$ & $*$ \\
2 & strong & $*$ & $*$ & $*$ & $*$ & $*$ & $*$ & $*$ & $*$ & $*$ \\
3 & full & $*$ & $*$ & $*$ & $*$ & $*$ & $*$ & $*$ & $*$ & $*$ \\
3 & weak & $*$ & $*$ & $*$ & $*$ & $*$ & $*$ & $*$ & $*$ & $*$ \\
3 & strong & $*$ & $*$ & $*$ & $*$ & $*$ & $*$ & $*$ & $*$ & $*$ \\
4 & full & $*$ & $*$ & $*$ & $*$ & $*$ & $*$ & $*$ & $*$ & $*$ \\
4 & weak & $*$ & $*$ & $*$ & $*$ & $*$ & $*$ & $*$ & $*$ & $*$ \\
4 & strong & $*$ & $*$ & $*$ & $*$ & $*$ & $*$ & $*$ & $*$ & $*$ \\
5 & full & $*$ & $*$ & $*$ & $*$ & $*$ & $*$ & $*$ & $*$ & $*$ \\
5 & weak & $*$ & $*$ & $*$ & $*$ & $*$ & $*$ & $*$ & $*$ & $*$ \\
5 & strong & $*$ & $*$ & $*$ & $*$ & $*$ & $*$ & $*$ & $*$ & $*$ \\
6 & full & $*$ & $*$ & $*$ & $*$ & 275818 & $*$ & $*$ & $*$ & $*$ \\
6 & weak & $*$ & $*$ & $*$ & $*$ & 275852 & $*$ & $*$ & $*$ & $*$ \\
6 & strong & $*$ & $*$ & $*$ & $*$ & 275868 & $*$ & $*$ & $*$ & $*$ \\
7 & full & $*$ & $*$ & $*$ & $*$ & 275624 & $*$ & $*$ & $*$ & $*$ \\
7 & weak & $*$ & $*$ & $*$ & $*$ & 275730 & $*$ & $*$ & $*$ & $*$ \\
7 & strong & $*$ & $*$ & $*$ & $*$ & 275746 & $*$ & $*$ & $*$ & $*$ \\
8 & full & $*$ & $*$ & $*$ & $*$ & 275269 & $*$ & $*$ & $*$ & $*$ \\
8 & weak & $*$ & $*$ & $*$ & $*$ & 275403 & $*$ & $*$ & $*$ & $*$ \\
8 & strong & $*$ & $*$ & $*$ & $*$ & 275419 & $*$ & $*$ & $*$ & $*$ \\
9 & full & $*$ & $*$ & $*$ & $*$ & 275124 & $*$ & $*$ & $*$ & $*$ \\
9 & weak & $*$ & $*$ & $*$ & $*$ & 275223 & $*$ & $*$ & $*$ & $*$ \\
9 & strong & $*$ & $*$ & $*$ & $*$ & 275239 & $*$ & $*$ & $*$ & $*$ \\
10 & full & $*$ & $*$ & $*$ & $*$ & 274796 & $*$ & $*$ & $*$ & $*$ \\
10 & weak & $*$ & $*$ & $*$ & $*$ & 274930 & $*$ & $*$ & $*$ & $*$ \\
10 & strong & $*$ & $*$ & $*$ & $*$ & 274946 & $*$ & $*$ & $*$ & $*$ \\
11 & full & $*$ & $*$ & $*$ & 275650 & 274550 & 275550 & $*$ & $*$ & $*$ \\
11 & weak & $*$ & $*$ & $*$ & 275787 & 274684 & 275684 & $*$ & $*$ & $*$ \\
11 & strong & $*$ & $*$ & $*$ & 275800 & 274700 & 275700 & $*$ & $*$ & $*$ \\
12 & full & $*$ & $*$ & 275631 & 275381 & 274281 & 275281 & $*$ & $*$ & $*$ \\
12 & weak & $*$ & $*$ & 275781 & 275518 & 274415 & 275415 & $*$ & $*$ & $*$ \\
12 & strong & $*$ & $*$ & 275781 & 275531 & 274431 & 275431 & $*$ & $*$ & $*$ \\
13 & full & $*$ & 275711 & 275374 & 275124 & 274011 & 275011 & 275624 & $*$ & $*$ \\
13 & weak & $*$ & 275798 & 275511 & 275248 & 274145 & 275145 & 275761 & $*$ & $*$ \\
13 & strong & $*$ & 275811 & 275511 & 275261 & 274161 & 275161 & 275761 & $*$ & $*$ \\
14 & full & $*$ & 275499 & 275196 & 274896 & 273796 & 274796 & 275396 & 275646 & $*$ \\
14 & weak & $*$ & 275583 & 275296 & 275033 & 273930 & 274930 & 275546 & 275796 & $*$ \\
14 & strong & $*$ & 275596 & 275296 & 275046 & 273946 & 274946 & 275546 & 275796 & $*$ \\
15 & full & 275662 & 275249 & 274962 & 274712 & 273562 & 274562 & 275162 & 275412 & 275662 \\
15 & weak & 275762 & 275349 & 275062 & 274799 & 273696 & 274696 & 275312 & 275562 & 275762 \\
15 & strong & 275762 & 275362 & 275062 & 274812 & 273712 & 274712 & 275312 & 275562 & 275762 \\
16 & full & 275393 & 274999 & 274693 & 274393 & 273293 & 274293 & 274893 & 275143 & 275393 \\
16 & weak & 275493 & 275080 & 274793 & 274530 & 273427 & 274427 & 275043 & 275293 & 275493 \\
16 & strong & 275493 & 275093 & 274793 & 274543 & 273443 & 274443 & 275043 & 275293 & 275493 \\
17 & full & 275124 & 274724 & 274374 & 274124 & 273024 & 274024 & 274624 & 274874 & 275124 \\
17 & weak & 275224 & 274811 & 274524 & 274261 & 273158 & 274158 & 274774 & 275024 & 275224 \\
17 & strong & 275224 & 274824 & 274524 & 274274 & 273174 & 274174 & 274774 & 275024 & 275224 \\
18 & full & 274896 & 274499 & 274196 & 273896 & 272796 & 273796 & 274396 & 274646 & 274896 \\
18 & weak & 274996 & 274583 & 274296 & 274033 & 272930 & 273930 & 274546 & 274796 & 274996 \\
18 & strong & 274996 & 274596 & 274296 & 274046 & 272946 & 273946 & 274546 & 274796 & 274996 \\
19 & full & 274675 & 274249 & 273999 & 273725 & 272624 & 273624 & 274225 & 274475 & 274675 \\
19 & weak & 274775 & 274362 & 274075 & 273812 & 272709 & 273709 & 274325 & 274575 & 274775 \\
19 & strong & 274775 & 274375 & 274075 & 273825 & 272725 & 273725 & 274325 & 274575 & 274775 \\
20 & full & 274405 & 273999 & 273705 & 273405 & 272305 & 273305 & 273905 & 274155 & 274405 \\
20 & weak & 274505 & 274092 & 273805 & 273542 & 272439 & 273439 & 274055 & 274305 & 274505 \\
20 & strong & 274505 & 274105 & 273805 & 273555 & 272455 & 273455 & 274055 & 274305 & 274505 \\
21 & full & 274136 & 273736 & 273386 & 273136 & 272036 & 273036 & 273636 & 273886 & 274136 \\
21 & weak & 274236 & 273823 & 273536 & 273273 & 272170 & 273170 & 273786 & 274036 & 274236 \\
21 & strong & 274236 & 273836 & 273536 & 273286 & 272186 & 273186 & 273786 & 274036 & 274236 \\
22 & full & 273896 & 273499 & 273196 & 272896 & 271796 & 272796 & 273396 & 273646 & 273896 \\
22 & weak & 273996 & 273583 & 273296 & 273033 & 271930 & 272930 & 273546 & 273796 & 273996 \\
22 & strong & 273996 & 273596 & 273296 & 273046 & 271946 & 272946 & 273546 & 273796 & 273996 \\
23 & full & 273687 & 273249 & 272999 & 272737 & 271624 & 272624 & 273249 & 273499 & 273687 \\
23 & weak & 273787 & 273374 & 273087 & 272824 & 271721 & 272721 & 273337 & 273587 & 273787 \\
23 & strong & 273787 & 273387 & 273087 & 272837 & 271737 & 272737 & 273337 & 273587 & 273787 \\
24 & full & 273417 & 272999 & 272749 & 272467 & 271317 & 272317 & 272967 & 273217 & 273417 \\
24 & weak & 273517 & 273104 & 272817 & 272554 & 271451 & 272451 & 273067 & 273317 & 273517 \\
24 & strong & 273517 & 273117 & 272817 & 272567 & 271467 & 272467 & 273067 & 273317 & 273517 \\
25 & full & 273148 & 272749 & 272448 & 272148 & 271048 & 272048 & 272648 & 272898 & 273148 \\
25 & weak & 273248 & 272835 & 272548 & 272285 & 271182 & 272182 & 272798 & 273048 & 273248 \\
25 & strong & 273248 & 272848 & 272548 & 272298 & 271198 & 272198 & 272798 & 273048 & 273248 \\
26 & full & 272896 & 272499 & 272196 & 271896 & 270796 & 271796 & 272396 & 272646 & 272896 \\
26 & weak & 272996 & 272583 & 272296 & 272033 & 270930 & 271930 & 272546 & 272796 & 272996 \\
26 & strong & 272996 & 272596 & 272296 & 272046 & 270946 & 271946 & 272546 & 272796 & 272996 \\
\end{longtable}}
\end{proof}

\subsection{Forward and excluded-root intervals}

The forward and excluded-root tests require different endpoints according to the available factorization.

\begin{lemma}[Forward and excluded-root intervals]
The forward and excluded-root tests have the tabulated admissible endpoints for their unrestricted, weak and strong choices.
\end{lemma}
\begin{proof}
For the two forward estimates use the same outer floor and the following additional triples of endpoints in unrestricted, weak and strong order. The levels for $F$ and $E$ are $0.533$ and $0.5336$, respectively. The balanced restriction $B$ applies on the whole upper band at the six indices indicated below. It follows by testing $X=0.259$, $Z=Y$ with outer floor $0.26414$ and the strong inner predicate.

{\footnotesize\setlength{\tabcolsep}{3pt}
\begin{longtable}{r|rrrr}
$j$ & law & full & weak & strong \\ \hline\endfirsthead
$j$ & law & full & weak & strong \\ \hline\endhead
14 & F & $*$ & $*$ & $*$ \\
15 & F & $*$ & $*$ & $*$ \\
16 & F & $*$ & $*$ & $*$ \\
17 & F & $*$ & $*$ & $*$ \\
18 & F & $*$ & $*$ & $*$ \\
19 & F & 275625 & 275759 & 275775 \\
19 & E & $*$ & $*$ & $*$ \\
20 & F & 275374 & 275489 & 275505 \\
20 & E & $*$ & $*$ & $*$ \\
21 & F & 275124 & 275220 & 275236 \\
21 & E & 275686 & 275820 & 275836 \\
22 & F & 274874 & 274980 & 274996 \\
22 & E & 275446 & 275580 & 275596 \\
23 & F & 274637 & 274771 & 274787 \\
23 & E & 275249 & 275371 & 275387 \\
24 & F & 274374 & 274501 & 274517 \\
24 & E & 274999 & 275101 & 275117 \\
25 & F & 274124 & 274232 & 274248 \\
25 & E & 274698 & 274832 & 274848 \\
26 & F & 273874 & 273980 & 273996 \\
26 & E & 274446 & 274580 & 274596 \\
\end{longtable}}

The indices for $B$ are $21,\allowbreak 22,\allowbreak 23,\allowbreak 24,\allowbreak 25,\allowbreak 26$.

For the inherited annulus use the nine radii in Lemma~\ref{def:trial_hereditary_inputs} in increasing order. The inner leg is an enlarged inherited leg with mandatory lower size zero and without either additional fragment test. The next table gives its prime floor $P$ and the three endpoints for each indicated law. The symbol $G$ means the prime estimate. The other labels give the largest-pair cutoff.

{\footnotesize\setlength{\tabcolsep}{3pt}
\renewcommand{\theHtable}{hereditary.\arabic{table}}
\begin{longtable}{r|rrrrr}
$j$ & $P$ & law & full & weak & strong \\ \hline\endfirsthead
$j$ & $P$ & law & full & weak & strong \\ \hline\endhead
1 & 268296 & $G$ & 268296 & 271258 & 272388 \\
1 & 268296 & .39999 & 268296 & 271256 & 272385 \\
1 & 268296 & .4015 & 268296 & 271499 & 272596 \\
1 & 268296 & .404 & 268696 & 271874 & 272946 \\
1 & 268296 & .406 & 268996 & 272124 & 273246 \\
1 & 268296 & .408 & 270646 & 272396 & 273525 \\
1 & 268296 & .41 & 273146 & 273146 & 273796 \\
1 & 268296 & .412 & 275249 & 275249 & 275646 \\
2 & 267796 & $G$ & 267796 & 270953 & 271888 \\
2 & 267796 & .39999 & 267796 & 270950 & 271885 \\
2 & 267796 & .4015 & 267874 & 271178 & 272096 \\
2 & 267796 & .404 & 268249 & 271540 & 272446 \\
2 & 267796 & .406 & 268749 & 271815 & 272746 \\
2 & 267796 & .408 & 270146 & 272096 & 273025 \\
2 & 267796 & .41 & 272646 & 272646 & 273296 \\
2 & 267796 & .412 & 275146 & 275146 & 275146 \\
3 & 267396 & $G$ & 267396 & 270529 & 271388 \\
3 & 267396 & .39999 & 267396 & 270527 & 271385 \\
3 & 267396 & .4015 & 267624 & 270746 & 271596 \\
3 & 267396 & .404 & 267999 & 271096 & 271946 \\
3 & 267396 & .406 & 268296 & 271392 & 272246 \\
3 & 267396 & .408 & 269646 & 271667 & 272525 \\
3 & 267396 & .41 & 272146 & 272146 & 272796 \\
3 & 267396 & .412 & 274646 & 274646 & 274646 \\
4 & 266873 & $G$ & 266874 & 270146 & 270888 \\
4 & 266873 & .39999 & 266874 & 270146 & 270885 \\
4 & 266873 & .4015 & 267396 & 270353 & 271096 \\
4 & 266873 & .404 & 267796 & 270715 & 271446 \\
4 & 266873 & .406 & 268096 & 270996 & 271746 \\
4 & 266873 & .408 & 269146 & 271296 & 272025 \\
4 & 266873 & .41 & 271646 & 271646 & 272296 \\
4 & 266873 & .412 & 274146 & 274146 & 274146 \\
5 & 266396 & $G$ & 266696 & 269646 & 270388 \\
5 & 266396 & .39999 & 266696 & 269646 & 270385 \\
5 & 266396 & .4015 & 266874 & 269853 & 270596 \\
5 & 266396 & .404 & 267596 & 270215 & 270946 \\
5 & 266396 & .406 & 267874 & 270496 & 271246 \\
5 & 266396 & .408 & 268646 & 270796 & 271525 \\
5 & 266396 & .41 & 271146 & 271146 & 271796 \\
5 & 266396 & .412 & 273646 & 273646 & 273646 \\
6 & 266248 & $G$ & 266249 & 269446 & 269888 \\
6 & 266248 & .39999 & 266249 & 269446 & 269885 \\
6 & 266248 & .4015 & 266696 & 269661 & 270096 \\
6 & 266248 & .404 & 267146 & 270023 & 270446 \\
6 & 266248 & .406 & 267624 & 270298 & 270746 \\
6 & 266248 & .408 & 268146 & 270596 & 271025 \\
6 & 266248 & .41 & 270646 & 270886 & 271296 \\
6 & 266248 & .412 & 273146 & 273146 & 273146 \\
7 & 266046 & $G$ & 266046 & 269106 & 269388 \\
7 & 266046 & .39999 & 266046 & 269104 & 269385 \\
7 & 266046 & .4015 & 266346 & 269331 & 269596 \\
7 & 266046 & .404 & 266846 & 269694 & 269946 \\
7 & 266046 & .406 & 267396 & 269969 & 270246 \\
7 & 266046 & .408 & 267749 & 270246 & 270525 \\
7 & 266046 & .41 & 269446 & 270546 & 270796 \\
7 & 266046 & .412 & 272646 & 272646 & 272646 \\
8 & 265996 & $G$ & 265996 & 268947 & 269138 \\
8 & 265996 & .39999 & 265996 & 268946 & 269135 \\
8 & 265996 & .4015 & 266249 & 269169 & 269346 \\
8 & 265996 & .404 & 266749 & 269499 & 269696 \\
8 & 265996 & .406 & 267124 & 269806 & 269996 \\
8 & 265996 & .408 & 267624 & 270096 & 270275 \\
8 & 265996 & .41 & 269196 & 270374 & 270546 \\
8 & 265996 & .412 & 269696 & 272396 & 272396 \\
9 & 265873 & $G$ & 265874 & 268820 & 268870 \\
9 & 265873 & .39999 & 265874 & 268820 & 268870 \\
9 & 265873 & .4015 & 266124 & 269020 & 269070 \\
9 & 265873 & .404 & 266624 & 269374 & 269420 \\
9 & 265873 & .406 & 266970 & 269670 & 269720 \\
9 & 265873 & .408 & 267499 & 269970 & 270020 \\
9 & 265873 & .41 & 268270 & 270223 & 270270 \\
9 & 265873 & .412 & 269420 & 272120 & 272120 \\
\end{longtable}}

For the $16$ excluded-root radii of Lemma~\ref{lem:her_nested_credit_endpoints}, use the listed endpoints $p_j,s'_j,e_j$. The inner leg is an original outer leg with floor $302082789273/1280000000000$ and the weak fragment test. Both legs use this floor for the first two laws. For the third law replace the floor of the outer leg by $s'_j$ and truncate the endpoint at $Y$. The respective counts of accepted modulus and size pairs are $440366$, $560447$ and $372380$.

The widths for the preceding cell comparisons are specified in integer units below. Index the high modulus endpoints by $h=500048+50n$, $0\le n\le702$. Each number in a law row selects one sequence for order $1$, $2$ or $3$. Here $G$ denotes the prime law, $S$ the sharp law, $A$ the three-source extension on the excluded roots, and $F,E,B$ the two forward laws and the balanced law. A cutoff indexed by $C$ is an upper or largest-pair cutoff and one indexed by $L$ is a least-prime cutoff.
\end{proof}

\subsection{Integer width schedules}

Integer widths specify the interpolation ranges on which each distribution estimate will be used.

\begin{lemma}[Integer width schedules]
The following integer schedules specify the widths for the prime, sharp, excluded-root and forward laws under the interpolation conventions immediately preceding the schedules.
\end{lemma}
\begin{proof}
{\footnotesize\setlength{\tabcolsep}{3pt}
\begin{longtable}{r|rrrrrrr}
law & $1$ & $2$ & $3$ & law & $1$ & $2$ & $3$ \\ \hline\endfirsthead
law & $1$ & $2$ & $3$ & law & $1$ & $2$ & $3$ \\ \hline\endhead
$C(.39999)$ & 1 & 2 & 3 & $C(.4284)$ & 34 & 35 & 36 \\
$C(.4015)$ & 4 & 5 & 6 & $L(.26742)$ & 34 & 35 & 37 \\
$C(.404)$ & 7 & 8 & 9 & $L(.272)$ & 34 & 35 & 38 \\
$C(.406)$ & 10 & 11 & 12 & $L(.275)$ & 34 & 35 & 39 \\
$C(.408)$ & 13 & 14 & 15 & $L(.27779)$ & 34 & 35 & 40 \\
$C(.41)$ & 16 & 17 & 18 & $G$ & 41 & 42 & 43 \\
$C(.412)$ & 19 & 20 & 21 & $S$ & 44 & 45 & 46 \\
$C(.42)$ & 22 & 23 & 24 & $A$ & 47 & 48 & 49 \\
$C(.424)$ & 25 & 26 & 27 & $F$ & 50 & 51 & 52 \\
$C(.4265)$ & 28 & 29 & 30 & $E$ & 53 & 54 & 55 \\
$C(.4275)$ & 31 & 32 & 33 & $B$ & 56 & 56 & 57 \\
\end{longtable}}

For each sequence $s$, use the last line with $j\le n$. Its width is $W(h)=v+\lfloor(p(n-j)+e)/d\rfloor$. The interval ends at the next listed index or at $n=703$. Read each half of the table downwards. Substitute these integers in the three inequalities $N_k\le W_k$.

{\footnotesize\setlength{\tabcolsep}{3pt}
\begin{longtable}{r|rrrrrrrrrrr}
$s$ & $j$ & $v$ & $p$ & $d$ & $e$ & $s$ & $j$ & $v$ & $p$ & $d$ & $e$ \\ \hline\endfirsthead
$s$ & $j$ & $v$ & $p$ & $d$ & $e$ & $s$ & $j$ & $v$ & $p$ & $d$ & $e$ \\ \hline\endhead
1 & 0 & 33243 & -90 & 1 & 0 & 34 & 0 & 42713 & -90 & 1 & 0 \\
1 & 370 & 0 & 0 & 1 & 0 & 34 & 475 & 0 & 0 & 1 & 0 \\
2 & 0 & 37413 & -175 & 2 & 0 & 35 & 0 & 44515 & -175 & 2 & 1 \\
2 & 428 & 0 & 0 & 1 & 0 & 35 & 509 & 0 & 0 & 1 & 0 \\
3 & 0 & 37413 & -175 & 2 & 0 & 36 & 0 & 44515 & -175 & 2 & 1 \\
3 & 250 & 15561 & -125 & 2 & 1 & 36 & 179 & 28877 & -125 & 2 & 0 \\
3 & 499 & 0 & 0 & 1 & 0 & 36 & 642 & 0 & 0 & 1 & 0 \\
4 & 0 & 33746 & -90 & 1 & 0 & 37 & 0 & 32251 & -50 & 1 & 0 \\
4 & 375 & 0 & 0 & 1 & 0 & 37 & 606 & 2000 & 0 & 1 & 0 \\
5 & 0 & 37790 & -175 & 2 & 1 & 37 & 610 & 1939 & -125 & 2 & 1 \\
5 & 432 & 0 & 0 & 1 & 0 & 37 & 639 & 111 & -111 & 1 & 0 \\
6 & 0 & 37790 & -175 & 2 & 1 & 37 & 641 & 0 & 0 & 1 & 0 \\
6 & 246 & 16283 & -125 & 2 & 1 & 38 & 0 & 32251 & -50 & 1 & 0 \\
6 & 507 & 0 & 0 & 1 & 0 & 38 & 606 & 2000 & -30 & 1 & 0 \\
7 & 0 & 34580 & -90 & 1 & 0 & 38 & 608 & 1891 & -317 & 4 & 1 \\
7 & 385 & 0 & 0 & 1 & 0 & 38 & 631 & 67 & -67 & 1 & 0 \\
8 & 0 & 38415 & -175 & 2 & 1 & 38 & 633 & 0 & 0 & 1 & 0 \\
8 & 440 & 0 & 0 & 1 & 0 & 39 & 0 & 32251 & -50 & 1 & 0 \\
9 & 0 & 38415 & -175 & 2 & 1 & 39 & 594 & 2548 & -317 & 4 & 2 \\
9 & 240 & 17439 & -125 & 2 & 1 & 39 & 627 & 0 & 0 & 1 & 0 \\
9 & 520 & 0 & 0 & 1 & 0 & 40 & 0 & 32251 & -50 & 1 & 0 \\
10 & 0 & 35246 & -90 & 1 & 0 & 40 & 579 & 3289 & -76 & 1 & 0 \\
10 & 392 & 0 & 0 & 1 & 0 & 40 & 588 & 2603 & -317 & 4 & 2 \\
11 & 0 & 38915 & -175 & 2 & 1 & 40 & 621 & 0 & 0 & 1 & 0 \\
11 & 445 & 0 & 0 & 1 & 0 & 41 & 0 & 33246 & -90 & 1 & 0 \\
12 & 0 & 38915 & -175 & 2 & 1 & 41 & 370 & 0 & 0 & 1 & 0 \\
12 & 235 & 18377 & -125 & 2 & 0 & 42 & 0 & 37415 & -175 & 2 & 1 \\
12 & 530 & 0 & 0 & 1 & 0 & 42 & 428 & 0 & 0 & 1 & 0 \\
13 & 0 & 35913 & -90 & 1 & 0 & 43 & 0 & 37427 & -75 & 1 & 0 \\
13 & 400 & 0 & 0 & 1 & 0 & 43 & 500 & 0 & 0 & 1 & 0 \\
14 & 0 & 39415 & -175 & 2 & 1 & 44 & 0 & 37783 & -90 & 1 & 0 \\
14 & 451 & 0 & 0 & 1 & 0 & 44 & 420 & 0 & 0 & 1 & 0 \\
15 & 0 & 39415 & -175 & 2 & 1 & 45 & 0 & 40818 & -175 & 2 & 0 \\
15 & 230 & 19314 & -125 & 2 & 1 & 45 & 467 & 0 & 0 & 1 & 0 \\
15 & 540 & 0 & 0 & 1 & 0 & 46 & 0 & 35442 & -125 & 2 & 1 \\
16 & 0 & 36580 & -90 & 1 & 0 & 46 & 568 & 0 & 0 & 1 & 0 \\
16 & 407 & 0 & 0 & 1 & 0 & 47 & 0 & 38746 & -90 & 1 & 0 \\
17 & 0 & 39915 & -175 & 2 & 1 & 47 & 431 & 0 & 0 & 1 & 0 \\
17 & 457 & 0 & 0 & 1 & 0 & 48 & 0 & 41540 & -175 & 2 & 1 \\
18 & 0 & 39915 & -175 & 2 & 1 & 48 & 475 & 0 & 0 & 1 & 0 \\
18 & 225 & 20252 & -125 & 2 & 0 & 49 & 0 & 36346 & -125 & 2 & 0 \\
18 & 550 & 0 & 0 & 1 & 0 & 49 & 527 & 3338 & -305 & 1 & 0 \\
19 & 0 & 37246 & -90 & 1 & 0 & 49 & 529 & 2971 & -125 & 2 & 0 \\
19 & 414 & 0 & 0 & 1 & 0 & 49 & 541 & 2188 & -342 & 1 & 0 \\
20 & 0 & 40415 & -175 & 2 & 1 & 49 & 543 & 1783 & -125 & 2 & 1 \\
20 & 462 & 0 & 0 & 1 & 0 & 49 & 556 & 692 & -125 & 2 & 1 \\
21 & 0 & 40415 & -175 & 2 & 1 & 49 & 568 & 0 & 0 & 1 & 0 \\
21 & 220 & 21189 & -125 & 2 & 1 & 50 & 0 & 43980 & -90 & 1 & 0 \\
21 & 560 & 0 & 0 & 1 & 0 & 50 & 489 & 0 & 0 & 1 & 0 \\
22 & 0 & 39913 & -90 & 1 & 0 & 51 & 0 & 45465 & -175 & 2 & 1 \\
22 & 444 & 0 & 0 & 1 & 0 & 51 & 520 & 0 & 0 & 1 & 0 \\
23 & 0 & 42415 & -175 & 2 & 1 & 52 & 0 & 40922 & -152 & 7 & 6 \\
23 & 485 & 0 & 0 & 1 & 0 & 52 & 9 & 40689 & -125 & 2 & 1 \\
24 & 0 & 42415 & -175 & 2 & 1 & 52 & 485 & 10930 & -3229 & 45 & 43 \\
24 & 200 & 24939 & -125 & 2 & 1 & 52 & 610 & 2000 & 0 & 1 & 0 \\
24 & 600 & 0 & 0 & 1 & 0 & 52 & 629 & 1939 & -125 & 2 & 1 \\
25 & 0 & 41246 & -90 & 1 & 0 & 52 & 660 & 0 & 0 & 1 & 0 \\
25 & 459 & 0 & 0 & 1 & 0 & 53 & 0 & 44780 & -90 & 1 & 0 \\
26 & 0 & 43415 & -175 & 2 & 1 & 53 & 498 & 0 & 0 & 1 & 0 \\
26 & 497 & 0 & 0 & 1 & 0 & 54 & 0 & 46065 & -175 & 2 & 1 \\
27 & 0 & 43415 & -175 & 2 & 1 & 54 & 527 & 0 & 0 & 1 & 0 \\
27 & 190 & 26814 & -125 & 2 & 1 & 55 & 0 & 40922 & -391 & 18 & 16 \\
27 & 620 & 0 & 0 & 1 & 0 & 55 & 27 & 40314 & -125 & 2 & 1 \\
28 & 0 & 42080 & -90 & 1 & 0 & 55 & 404 & 16743 & -9400 & 131 & 24 \\
28 & 468 & 0 & 0 & 1 & 0 & 55 & 610 & 2000 & 0 & 1 & 0 \\
29 & 0 & 44040 & -175 & 2 & 1 & 55 & 641 & 1939 & -125 & 2 & 1 \\
29 & 504 & 0 & 0 & 1 & 0 & 55 & 670 & 116 & -52 & 1 & 0 \\
30 & 0 & 44040 & -175 & 2 & 1 & 55 & 672 & 0 & 0 & 1 & 0 \\
30 & 183 & 28033 & -125 & 2 & 1 & 56 & 0 & 49999 & 0 & 1 & 0 \\
30 & 632 & 0 & 0 & 1 & 0 & 56 & 148 & 49926 & -90 & 1 & 0 \\
31 & 0 & 42413 & -90 & 1 & 0 & 56 & 257 & 40104 & -850 & 7 & 4 \\
31 & 472 & 0 & 0 & 1 & 0 & 56 & 588 & 0 & 0 & 1 & 0 \\
32 & 0 & 44290 & -175 & 2 & 1 & 57 & 0 & 49999 & 0 & 1 & 0 \\
32 & 507 & 0 & 0 & 1 & 0 & 57 & 148 & 49926 & -90 & 1 & 0 \\
33 & 0 & 44290 & -175 & 2 & 1 & 57 & 257 & 40104 & -850 & 7 & 4 \\
33 & 181 & 28471 & -125 & 2 & 0 & 57 & 505 & 9999 & 0 & 1 & 0 \\
33 & 637 & 0 & 0 & 1 & 0 & 57 & 651 & 9952 & -2400 & 29 & 16 \\
\end{longtable}}
\end{proof}

\subsection{Arithmetic verification of the widths}

We check that each chosen width is compatible with the factor lengths and the original modulus.

\begin{lemma}[Arithmetic verification of the widths]
\label{lem:her_width_verification}
On the stated cells the schedules satisfy the corresponding bilinear, smooth and three-factor tests for the original moduli, subject to their respective coefficient hypotheses.
\end{lemma}
\begin{proof}
The following inequalities let one check a width before using it in a
divisor comparison. Define $t:=\max(.500001,h/10^6)+10^{-7}$,
$w:=(t-.5)/2$, $d:=W_k(h)/10^6$, $e:=10^{-10}$, and $r:=3\cdot10^{-8}$.
A zero width contributes no positive fragment. For a positive width
require each indicated margin to be positive. Write
\[
 B_1(a)=(1-54w-5(.5-a))/15,\qquad
 B_2(a)=(1-56w-4(.5-a))/16,\qquad J=(1-68w)/14 .
\]
Write $B_{\le k}(a)=B_1(a)$ for $k=1$ and
$B_{\le k}(a)=\max(B_1(a),B_2(a))$ for $k=2,\allowbreak 3$.
For the prime row $G$ test $108w+30d<1$, $280w+80d<3$,
or $240w+80d<3$ according to the order.

For later use let $U(a,H)$ be the minimum of
\[\begin{gathered}
 (a-12w)/6,\ (1-2H-4w)/2,\ (a-16w)/7,\\
 (5a-1.5-40w)/16,\ a-.25-4w,\ (a-8w)/2,\ (2a-.5-16w)/6 .
\end{gathered}\]
For a row $C(a)$ take $H=.4284$. Test
$d+r<\min(J,B_{\le k}(a-r))$. At order three one may instead
test $.5-2w>H+r$ and $d+r<U(a-r,H)$. These alternatives are the
lower-order bilinear inequalities and the order-three incidence
inequalities on the interval $[a,H]$, respectively.

For the sharp row $S$ define $a:=.41361$, $c:=.41364$, $I:=.34941$,
$s:=.5-c-e$, and $b:=\max(w,.01)$. Test
\[\begin{gathered}
 d<J,\quad d<.25+w,\quad w<1/12,\quad
 s>1/30+56b/15+4d/15,\quad 108b+2d>1,\quad\\
 2d<I-e-.25-7w,\quad t<1-a .
\end{gathered}\]
For $k=1,\allowbreak 2$ require also $d<B_k(a-e)$. For $k=3$ require
$.5-2w>.45$ and $d$ smaller than all eight entries
\[
\begin{gathered}
 (a-e-12w)/6,\ (1-.90-4w)/2,\ (a-e-16w)/7,\
 (5(a-e)-1.5-40w)/16,\\
 (.45-.25-14w)/4,\ (1-64w)/16,\ (2-112w)/41,\ (a-e-8w)/2 .
\end{gathered}
\]
For the three-source row $A$ require $t\le .529$. The sharp test
licenses this row. As an alternative take $a$ successively equal to
$.405,.408,.411,.4125,.41361,.4145,.4155,.4165$, take $I=.359$,
$M=1-3(1-a)/2$ and $t'=\max(.52,t)$. Test
\[
 d<\min\{J,.25+w,(I-e-.25-7w)/2,(8-5M-14t')/2\}.
\]
For $k=1,\allowbreak 2$ require $d<B_k(a-e)$. For $k=3$ require
\[
\begin{gathered}
 d<\min\{(a-e-12w)/6,(a-e-16w)/7,(5(a-e)-1.5-40w)/16,\\
 (1-64w)/16,(2-112w)/41,(a-e-8w)/2,(.25-16w)/5,.5-2w-a-e\}.
\end{gathered}
\]
One further test uses $a=.4165$, $I=.353$, the same four common
bounds, and for $k=3$ the eight sharp bounds with $.457$ replacing
$.45$, $.914$ replacing $.90$, and $.5-2w>.457$.

Define
\[
 V(s):=\min\{-4(36t-14-11s)/87,(s+2-4t)/3,(24s-20t)/22\}.
\]
For the balanced row take $a=.49$ and require $t\le.5384$.
Use $d<\min(J,B_{\le k}(a))$. The order-three alternatives are
$d<\min(.01,V(a))$, or $d<.0001$ when $t\le.5335$.
For $F,E$ take $(a,I,t_{\max})=(.4322,.3657,.533)$ and
$(.4346,.3678,.5336)$, respectively. Require $t\le t_{\max}$ and
$2d<I-.25-7w-e$. At order $1,\allowbreak 2$ use $d<\min(J,B_k(a-e))$.
At order three first try
\[
\begin{aligned}
 d < \min\{ &(a-e-12w)/6,(a-e-16w)/7,
 (5(a-e)-1.5-40w)/16,\\
 &a-e-.25-4w,(a-e-8w)/2,1-t-H-e,V_H\}.
\end{aligned}
\]
Here $H$ ranges over $.4661,.4665,.4677,.469,\allowbreak (31+57t)/131$,
also $.4658,.4659$ for $E$. Use $V_H=V(H-e)$, or
$\max(.0001,V(H-e))$ when $H>e+.466$ for $F$, $H>e+.46575$
for $E$. The $.0001$ floor follows from the same bilinear
proof with the following choices. For levels up to $.529$ use the
elementary alternative at $a=.46575$. From $.529$ through $.534$,
on $[.46575,.469]$, $[.469,.4765]$, $[.4765,.5]$, take respectively
a shared divisor of exponent $.056$, one of exponent $.045$, and
the ordinary extraction. At widths $0,.0001$ the endpoint tests of
Section~\ref{app:hereditary:upper-bilinear} apply. At width
$.0001$ their largest oscillatory powers are $-71/56000$,
$-181/56000$ and $-613/280000$. These ranges also give the floor
in the balanced row. For example, the last positive order-three
forward entries have $(t,d)=(.5329981,.000064)$ for $F$ and
$(.5335981,.000064)$ for $E$. Taking $H=.4661$ and $.4658$,
respectively, satisfies the lower interval tests. Since both $H-e$
exceed $.46575$, the preceding three extractions cover the upper
interval for both entries. On the last balanced entry,
$(t,d)=(.5351481,.005731)$, the ordinary extraction at $a=.49$
has oscillatory exponent
$(36t-14-11a)/7+87d/28=-383/140000000$.
For an ordinary extraction in $V(H-e)$,
check at $z=.5,t$, $\gamma=H-e,.5$ the preliminary bound
$2z-\gamma+d<1$ and the two extraction lengths
$t_2,t_3>d$ of Section~\ref{app:hereditary:upper-bilinear}.
The space constraint is the third entry of $V(H-e)$.
Whenever the elementary bilinear alternative
$d<\min(J,B_{\le3}(a-10^{-8}))$ fails, the omitted lower-end
row margin $2(a-10^{-8})-.5-16w-6d$ is at least
$5001559/50000000$ on the positive forward widths.
The second order-three test, available for $t\ge .5289$,
takes $H=.4635$. Test the three extraction intervals in
Section~\ref{app:hereditary:upper-bilinear}, with margin $10^{-8}$,
and require
\[
 d+r\le\min\{(I-.25-7w)/2,1-t-H,U(a-r,H)\}.
\]

For $L(\ell)$ define $(a,I):=(.4284,.3624)$, $M:=2a-1+.2535$,
and require $t\le.532$. The initial test uses
$d<\min((I-.25-7w-e)/2,\allowbreak (8-5M-14\max(t,.52))/2)$.
At orders $1,\allowbreak 2$ add $d<\min(J,B_k(a-e))$.
At order three use the first order-three forward test, with
$H=.4677$ and $V_H=\max(V(H-e),.0001)$.
At orders one and two, define $s_0:=.5-.4284$. The initial
width satisfies $16d\le 1-56w-4s_0$ and $t\le2299/4375$.
For order one this follows from $1-24w-20s_0<0$.
The fourth-moment bound in Section~\ref{sec:hereditary:moving-rows}
with splitting exponent $.2633$ gives error exponent at most
$-991/840000$ up to short exponent $.1346=.2778-1+2(.4284)$.
The two endpoints for this check are $(.5,\allowbreak (1-4s_0)/16)$
and $(2299/4375,\allowbreak 0)$.

At order three the table gives the level interval, largest least-prime
exponent, lower bilinear endpoint $g$, splitting exponent $v$,
and upper bound $P$ on the moving-row powers. In the first five rows
the original width is at most $.5323-z$ at level $z$, and in the last
row it is at most $.0001$. With $m=\ell-1+2g$, substitute the
endpoint levels and widths into the powers below. Affineness bounds
the whole interval. For $g<.4284$ apply the incidence inequalities
on $[g,.4284]$. The lower bounds on their margins are
$.0001,.00015,.0001,.0001$ in the first four rows and $.000025$ in
the last. Any smaller $\ell$ gives a smaller short exponent.
\[
\begin{array}{c|r|r|r|r}
 z &\ell&g&v&P\\\hline
{}[.5,.5289]     &.2778  &.42650 &.2636 &-3/40000\\
{}[.5,.5295]     &.27570 &.42699 &.2631 &-3/40000\\
{}[.5,.5304]     &.27220 &.42770 &.2632 &-97/1260000\\
{}[.5,.53105]    &.26972 &.42822 &.2634 &-1783/25200000\\
{}[.5295,.53185] &.26742 &.4284  &.2635 &-79/1800000\\
{}[.53185,.532]  &.26742 &.428325&.2636 &-23/3600000
\end{array}
\]
The second, fifth and sixth rows cover the entire initial law for
$\ell=.26742$.
For the other cells retain the initial width only after the following
local test. At order three, for $.5289\le t\le.532$, one may instead
apply the second forward test with $(a,I,H)=(.4284,.3624,.4635)$,
adding $d+r\le(8-5M-14t)/2$ and the same local test.

In the local test define $t_0:=\max(.5,\allowbreak (h-51)/10^6-10^{-7})$,
$t_1:=\min(.532,h/10^6+10^{-7})$. Take either $g=.4284$ or
$g=(1.5+40(t_1-.5)/2)/5+.0000003+16d/5$ below $.4284$.
Define $m:=\ell-1+2g$. Seek $v\in[.25,.275]$.
At both ends $z=t_0,t_1$ and both $d'=0,d$, test
$z-v>6m/7$ and the two zero-frequency powers and all the
nonzero-frequency powers of the moving-row calculation
in Section~\ref{sec:hereditary:moving-rows}. Use short exponent $m$,
level $z$, splitting exponent $v$ or $v-d'$, and original
divisor width $d'$. Require each power to be below $-10^{-6}$.
When $g<.4284$, require the seven Type~II incidence margins in
$U(g,.4284)$, as well as $.5-(z-.5)-.4284$, to exceed $10^{-6}$
in their unnormalized linear inequalities. These are affine tests in
$v$ at a fixed width. Intersecting their half-intervals with
$[.25,.275]$ gives an exact rational test.

More explicitly, at $z=t_0,t_1$, test the powers
$A+B m+Cz+Dv+E d'$ in the following table.
The rows include the substitutions of both split endpoints.
The two zero-frequency rows are included. Each group of six integers
gives the positive denominator and the five numerators in order.
\[
\begin{array}{r|rrrrr@{\qquad}r|rrrrr}
 n & nA&nB&nC&nD&nE & n&nA&nB&nC&nD&nE\\\hline
2 & -2 & 1 & 3 & 1 & 0 & 252 & -140 & 134 & 259 & -56 & 7 \\
2 & -2 & 2 & 3 & 0 & 0 & 252 & -119 & 113 & 245 & -98 & 7 \\
12 & -7 & 5 & 11 & 2 & 0 & 12 & -7 & 5 & 11 & 2 & -2 \\
6 & -3 & 2 & 5 & 0 & 0 & 36 & -20 & 11 & 38 & -6 & 6 \\
12 & -7 & 4 & 12 & 0 & 0 & 36 & -17 & 8 & 36 & -12 & 12 \\
24 & -13 & 9 & 22 & 0 & 0 & 252 & -140 & 92 & 259 & -35 & 42 \\
36 & -20 & 11 & 38 & -6 & 0 & 252 & -119 & 71 & 245 & -77 & 84 \\
36 & -17 & 8 & 36 & -12 & 0 & 12 & -7 & 7 & 11 & 1 & -1 \\
252 & -140 & 92 & 259 & -35 & 7 & 12 & -6 & 6 & 10 & -1 & 1 \\
252 & -119 & 71 & 245 & -77 & 7 & 12 & -7 & 6 & 12 & -1 & 1 \\
12 & -7 & 7 & 11 & 1 & 0 & 24 & -13 & 13 & 22 & -2 & 2 \\
12 & -6 & 6 & 10 & -1 & 0 & 36 & -20 & 17 & 38 & -9 & 9 \\
12 & -7 & 6 & 12 & -1 & 0 & 36 & -17 & 14 & 36 & -15 & 15 \\
24 & -13 & 13 & 22 & -2 & 0 & 252 & -140 & 134 & 259 & -56 & 63 \\
36 & -20 & 17 & 38 & -9 & 0 & 252 & -119 & 113 & 245 & -98 & 105 \\
36 & -17 & 14 & 36 & -15 & 0 \\
\end{array}
\]
\end{proof}

\subsection{Transfer on the actual hereditary support products}
We now compare the prime-weighted products for the same hereditary weight used in the denominator.

\begin{lemma}[Prime comparison on the hereditary support products]
\label{lem:her_actual_product_transfer}
Fix an admissible $38$-tuple and take $U_h:=PF+(93/100)G_h$ with the frozen profile and hereditary perturbation of Subsection~\ref{app:38-band-weights}, with both forms normalized by $I(F)$. On each of the five outer-deletion intervals let $p_{0,j}$ be the prime lower estimate before splitting the inherited charge $2\rho_*X_jT_j$ of Lemma~\ref{lem:her_base_square}, and let $K_j$ bound the restricted product after the split. Let $J_j$ and $H_j$ be the two nested-square lower contributions from the inner and excluded-root tests. On the retained original modulus cells the covered mixed products transfer to their physical pairings, and
\begin{equation*}
 p\ge p_{0,j}+2\rho_*(X_jT_j-K_j)+J_j+H_j .
\end{equation*}
\end{lemma}
\begin{proof}
Fix a detected coordinate $i$ and define $t:=n+h_i$. For compatible
retained divisor tuples $\mathbf e,\mathbf e'$, define
\[
 q:=\prod_{j\ne i}[e_j,e'_j],\qquad Q:=Wq.
\]
Primes in different coordinate least common multiples are disjoint:
any common prime would divide a nonzero shift difference and hence
would already belong to the wheel. The progression for $t$ is
$b_0+h_i$ modulo $W$ and $h_i-h_j$ modulo $[e_j,e'_j]$.
Its residue $a$ is primitive modulo $Q$. For an arithmetic weight
$f_x$ the quantity to bound is therefore
\[
 \Delta_{f_x}(Q,a):=
 \sum_{t\equiv a\pmod Q} f_x(t)
 -\frac{1}{\varphi(Q)}\sum_{(t,Q)=1}f_x(t),
\]
where $f_x$ includes the shifted summation interval.
Lemma~\ref{arc:full-W} sums these discrepancies with the original
divisor coefficients and their multiplicities. On the marked
three-prime rectangles every prime of $q$ has exponent at most
$0.130673$, whereas each prime of $t$ has exponent at least $0.1432$.
The coprime sum is thus $\sum_t f_x(t)$ throughout such a rectangle for sufficiently large $x$, since the wheel primes are smaller than $x^{0.1432}$. More generally, suppose that $|f_x(t)|\le x^{o(1)}$ uniformly and that every prime divisor of a point in its support exceeds $x^\eta$ for some fixed $\eta>0$. For $Q\le x^\theta$, removing points with $(t,Q)>1$ changes $\sum_t f_x(t)$ by at most $x^{o(1)}\sum_{p\mid Q,\ p>x^\eta}(2x/p+1)\ll x^{1-\eta+o(1)}$ for $0<\eta<1$. Each coprime mean has the factor $1/\varphi(Q)$. The absolute coefficient multiplicity at each $Q$ is at most a fixed divisor power times $x^{o(1)}$ by Lemma~\ref{arc:full-W}, and $\sum_{Q\le x^\theta}\tau(Q)^{O(1)}/\varphi(Q)\le x^{o(1)}$. Thus replacing the coprime sums by unrestricted sums for these rough weights costs at most $x^{1-\eta+o(1)}$ in total, uniformly over the retained divisor pairs.
Sum the discrepancies on all modulus cells before applying
Lemma~\ref{arc:prime-Gram} to the complete product of the two root
supports. For a mark of ordinary prime-normalized density $c_f$,
Lemma~\ref{arc:bilinear} now gives $c_f\langle y,z\rangle$ for the
two retained root arrays $y,z$. Their inner product is zero on the
separated mixed rectangles. For a positive inner square the same
argument requires coverage of the square and gives $c_f\|y\|^2$.
The sorted prime marks in these estimates are piecewise continuous on a compact portion of the ordered simplex; their proper cuts are order and affine size boundaries. Lemma~\ref{lem:ordered_mark_density} evaluates their prime-normalized means, with each ordering and its assigned multiplicity retained.
For a mixed product the physical boundary error tends to zero by
Cauchy--Schwarz, the localized inner square, and the auxiliary exterior
square of radius $0.1$. In the last square the elementary progression
error is $O(x^{2(0.275875+0.1)+o(1)})$.

On the original prime base each leg has exponent at most
$0.2491228441011$. Its square has full modulus at most
$Wx^{0.4982456882022}$, inside the Bombieri--Vinogradov range.
The base mixed product has raw modulus exponent at most
$10321851653561/19660800000000$. Writing
$\theta=1/2+2\omega$ for the level and $\delta$ for the
width, the $12$, $12$, and $19$ rows of orders one, two, and three
use respectively $108\omega+30\delta<1$,
$280\omega+80\delta<3$, and $240\omega+80\delta<3$.
The lower slack $1/25000$ refers to these original rows. On the extended prime schedules use the strict rowwise inequalities in Lemma~\ref{lem:her_width_verification}.
The adjacent annulus uses the $55$ sharp-minorant rows. The residual
weight there is $24$ times the indicator of the exceptional five-prime
products. If $c$ is the largest-pair cutoff, the region removed by
decreasing $c$ is a product of its two largest primes against the
remaining three and has this bilinear grouping on its admitted modulus
cells. For $c<2/5$ the limiting exceptional region is empty, since the
two largest of five exponents with sum one have sum at least $2/5$.
Splitting at the nine inner radii therefore replaces the old mixed
charge $2\rho_*X_jT_j$ by $2\rho_*K_j$ in deletion interval $j$.

For the higher exterior band use the $26$ inner radii and the $20$
pairs of least-prime and upper cutoffs on each radius. Both restrictions
must hold on the retained exterior roots. To obtain the short exponent
in the three-factor estimate, localize the three original colours and apply the
stopped small-divisor expansion of the marked rough product in
Lemma~\ref{lem:her_marked_three_prime_switch}. Write $\kappa_i$
for the three long exponents, $t:=1-\sum_i\kappa_i$ for the short
exponent and $a'$ for the lower bilinear cutoff. In a remaining
three-factor box, every pair satisfies $\kappa_i+\kappa_j>1-a'$.
Adding the two inequalities containing $\kappa_i$ and using the
inequality omitting $\kappa_i$ give
\[
 1-2a'+t<\kappa_i<a'-t.
\]
The singleton in the least prime colour has exponent at most its
cutoff $b$. Hence $t<b-1+2a'$. For example $b=0.26742$ and
$a'\le0.4284$ give $t<0.12422$.

Here is the exponent comparison for the triply densely divisible
cells with padded level in $[0.5289,0.532]$. Write $\sigma$ for
the extraction exponent and $v$ for the actual divisor exponent,
$\sigma-\delta\le v\le\sigma$. After the summable divisor factors
in the moving-row and primitive shared-matrix estimates are removed,
define $u:=\theta-v$, $w:=v$, $h:=u-w$, $k:=1+u-2\theta-t$ and
\[
 \mathcal J:=\{t,\;2t-u/3+(\delta-6t/7)/3\}.
\]
The density exponents in the dispersion bound are
\[
 \begin{split}
 \mathcal D:={}&\{2t-k-2h,\;2t-w-2h,\;t-k-h,\;
          2t-k-h+(k-u)/2\}\\
 &{}\cup\{j+(w-2k)/3,\;j+(k+u-w)/3:j\in\mathcal J\}.
 \end{split}
\]
For each $d'\in\mathcal D$ and $z\in\{0,2t-w\}$ the power of
$x$ after division by $x$ is
$\theta-1/2-v/4+(2t+z+d')/12$. The two central terms have powers
$(t+3\theta+\sigma)/2-1$ and $t+3\theta/2-1$.
Use a separate lower cutoff $g$ for each cell. Write $d$ for its scheduled width and $z_0,z_1$ for the padded level endpoints of Lemma~\ref{lem:her_width_verification}. Try $g:=.4284$ first, then $g:=(1.5+40(z_1-.5)/2+16d)/5+.0000003$ if it is smaller. For the latter choice verify the seven incidence inequalities there with slack $10^{-6}$ and $.5-(z_1-.5)-.4284>10^{-6}$. This covers the whole interval from $g$ to $.4284$. In each trial define $m:=b-1+2g$. For a row $(A,B,C,D,E)$ in the affine table of that lemma define
\begin{equation*}
 h:=A+Bm+\max(Cz_0,Cz_1)+\max(0,Ed).
\end{equation*}
Intersect $[.25,.275]$ with $\sigma<z_0-6m/7$ and $h+D\sigma<-10^{-6}$ for every row. Use the midpoint of the first interval of positive length. Both possible divisor endpoints are already included in the rows. In the order-three schedules with padded upper endpoint in $[.5289,.532]$ the counts and greatest powers are
\begin{equation*}
\begin{array}{c|r|r}
 b&\text{Cells}&\text{Greatest power}\\ \hline
 0.26742&62&-509/80000000\\
 0.272&54&-59179/10080000000\\
 0.275&49&-23/3840000\\
 0.27779&43&-1697/288000000
\end{array}
\end{equation*}
For example the top level $.532$ with $b=.26742$, $d=.0001$ also has the explicit choice $g=.428325$, $\sigma=.2636$ in Lemma~\ref{lem:her_width_verification}, with $m=.12407$ and largest power $-23/3600000$.
The dispersion bound uses the primitive
sixth trace $O((r^3M^4+r^2M^6)x^{o(1)})$ for the shared matrix on
squarefree modulus $r$, including $r<M$, and the moving-row bound
with the same short coefficient and the prescribed frequencies.
The lower-level cells and the two forward restrictions retain their
own width tests. The latter use extraction exponent $0.26926$.
The $13$ forward restrictions through level $0.533$, the $8$ through
level $0.5336$, and the $6$ balanced composite restrictions each
use the complementary mass of their own exterior region.

The $16$ positive tests on the excluded base roots have mixed modulus
exponent below $0.522685$. For the restored three-prime term, addition
of the three pair-size inequalities gives $2(1-t)>3(1-a')$.
The admitted $a'\le0.4165$ gives $t\le0.12475$. With extraction
exponent $0.26926$ the largest power in the all-orders comparison
is at most $-3523/800000$. Use the common prime Gram calculation of Lemma~\ref{lem:joint_prime_test_products} and the residual-square identity of Lemma~\ref{lem:two_prime_credits} below. In Eq.~\eqref{eq:prime_residual_square_identity} the inherited linear term less its test square is bounded below by $p_{0,j}+2\rho_*(X_jT_j-K_j)$: indeed, for the inherited test $B$, write this term as $\|B\|_{\mathbb P}^2+2\langle A-B,B\rangle_{\mathbb P}$. In the normalization summed over the detected shifts, the first term is the retained erased square of the projected profile. Expanding it about the frozen and hereditary profiles gives the $N_0$ of Lemma~\ref{lem:her_base_square} before the row failures and the projection charges in that lemma. In the second term the full prime rectangles have zero diagonal on the disjoint supports. On the remaining inherited annulus the absolute exterior pairing costs at most $2\rho_*K_j$ by Lemma~\ref{lem:her_signed_annulus}, replacing the charge $2\rho_*X_jT_j$ used in $p_{0,j}$. These estimates bound the linear term less the test square without using any part of $\|A-B\|_{\mathbb P}^2$. The two tables of prefix signal and exterior norm bounds in Lemma~\ref{lem:her_nested_credit_endpoints} then yield
\begin{equation*}
 p\ge p_{0,j}+2\rho_*(X_jT_j-K_j)+J_j+H_j .
\end{equation*}

The primitive shared trace is bounded in Lemma~\ref{her:self:primitive-sixth}. Lemmas~\ref{lem:her_moving_dispersion} and~\ref{lem:her_upper_bilinear} give the moving-row and bilinear estimates under their stated hypotheses. Lemma~\ref{lem:her_width_verification} checks the admissible widths for the root cells of Lemma~\ref{lem:her_root_cells}; the forward restrictions use Lemma~\ref{lem:her_forward_transfer}. For each upper bilinear cell, Lemma~\ref{lem:her_upper_bilinear} gives
the divisor-weighted logarithmic discrepancy required by
Lemma~\ref{arc:full-W} at the modulus $Q=Wq$. Fix the marked arithmetic weight $f_x$ on the cell. For any subset of the compatible divisor pairs, the
indicator of the subset has absolute value at most one. The multiplicity bound in Lemma~\ref{arc:full-W} therefore controls the restricted error by the same sum of absolute discrepancies. The coprime means retain the indicator. We sum the modulus cells for each complete product of retained root arrays before applying Lemma~\ref{arc:prime-Gram}. The finitely
many support cells and the fixed logarithmic losses from separation
are absorbed by taking the exponent $A$ in that lemma sufficiently large.
\end{proof}

\subsection{The joint prime test and its residual square}

To combine the inner and excluded-root tests, we need their cross products in the prime-weighted Gram matrix.

\begin{lemma}[Prime Gram products for the joint test]
\label{lem:joint_prime_test_products}
Fix a detected coordinate. Use the inherited base and annulus through radius $.252526$, the 26 inner tests, and the 16 excluded-root tests of Lemma~\ref{lem:her_nested_credit_endpoints}. Every Cartesian pair containing an inner or excluded-root test and another of these tests admits genuine-prime distribution on its full modulus. On each such pair the limiting normalized prime Gram form is the harmonic inner product, also after restricting either root array to a subset of its support.
\end{lemma}
\begin{proof}
A root in the largest inner test has physical size $y\le X:=.259$ and belongs to $K'_X$: increasing $X$ enlarges the activation threshold and the right side of the defining tail inequalities. Every other leg considered here has radius $Z\le.259$ and individual fragments smaller than $.18$, by the caps in Lemma~\ref{lem:her_root_cells}. Assign common primes to either of their owners to count them only once. For a compatible nonwheel modulus of size $x^s$, define $D:=X+Z-s\ge X-y$. We have $s\le.518$. It suffices to treat $s\ge.49999$, since smaller exponents, with the wheel, lie a fixed distance inside the range in Lemma~\ref{lem:prime_dense_distribution}(a).

For a prime of exponent $u$ in this modulus let $T(u)$ be the sum of its prime exponents at least $u$. We claim
\begin{equation}
 u+T(u)-s\le\max(8\Delta,6D/5).\label{eq:joint_tail_width}
\end{equation}
For $u\le\max(8\Delta,6D/5)$ use $T(u)\le s$. Otherwise, if the inner root contains a fragment at least $u$, take its least such exponent $v$. The defining inequality for $K_X$ in Eq.~\eqref{eq:hereditary-inner-region} gives
\begin{equation*}
 T_{\rm inner}(v)\le X+(X-y)/5-
 \max(3v-.145,\min(1.84v,.1543)).
\end{equation*}
The maximum subtracted is at least $v$: for $v\le.1543$ use the second entry, and for $v>.1543$ use the first. Thus $T(u)\le X+D/5-u+Z$. If the inner root has no such fragment then $T(u)\le Z$ and $u+Z-s<.18+.259-.49999<0$. Deleting primes or assigning a shared prime to just one owner preserves these upper bounds.

Define $d(s):=\max(8\Delta,6(.518-s)/5)$. The bound in Eq.~\eqref{eq:joint_tail_width} is exactly the sufficient order-one prime-factor test of Lemma~\ref{lem:squarefree_dense_tool}. To allow the wheel and a fixed level retreat, partition $[.49999,.518]$ into intervals of length at most $10^{-5}$. For endpoints $l,h$ take $\delta:=d(l)+10^{-5}$ and $2\omega:=\max(0,h-.5)+3\cdot10^{-5}$. Then $108\omega+30\delta<.976$. Indeed at a common argument the function $54\max(0,s-.5)+30d(s)$ is convex and its endpoint values are below $.649$ and $.973$, respectively. Moving to the two endpoints and adding the padding increases the bound by at most $54\cdot10^{-5}+54\cdot3\cdot10^{-5}+30\cdot10^{-5}$. Lemmas~\ref{lem:squarefree_dense_tool} and~\ref{lem:prime_dense_distribution}(a) now cover $Wq$ including a fixed retreat, since $W=x^{o(1)}$.

For a strong inner root and an original outer leg below the outer floor $.247899$ used in Subsection~\ref{her:finite-geometry}, use the preceding argument with $Z:=.247899$. The outer cap is at most $246256\Delta<.18$, and $s\le.506899$. The convex function
\begin{equation*}
 54\max(0,s-.5)+30\max(8\Delta,6(.506899-s)/5)
\end{equation*}
is less than $.374$ at both endpoints of $[.49999,.506899]$. The same padding therefore gives an order-one prime estimate on this entire Cartesian product. This covers the smaller outer roots for each of the $26$ strong inner prefixes before imposing the tabulated floor. Above this floor the mixed terms carry prime-factor weights. For the ordered prime marks, Lemma~\ref{lem:ordered_mark_density} gives the mean. On a covered marked rectangle, Lemma~\ref{arc:full-W} transfers its discrepancy bound and Lemma~\ref{arc:bilinear} identifies its limiting pairing. The bilinear bound in Lemma~\ref{lem:her_upper_bilinear} applies to a separated coefficient satisfying Lemma~\ref{lem:her_bilinear_input} on an admitted cell. The genuine-prime Gram identity proved here uses the unmarked prime indicator.

For an excluded root the largest radius is $(347940+15\cdot256)\Delta<.24681$. Its product with an inherited test, or with another excluded root, has exponent at most $.24681+.252526<.49934$ before the wheel. Apply the square-root range of the same prime lemma. Products with an inner test were covered above. Lemmas~\ref{arc:full-W} and~\ref{arc:bilinear} now apply to every compatible divisor pair of each full Cartesian product. Restricting a root array before taking its transform leaves each of its divisor pairs in this same covered family.
\end{proof}

We evaluate both credits against the residual from the same linear test.

\begin{lemma}[Two credits in the same prime square]
\label{lem:two_prime_credits}
In the setting of Lemma~\ref{lem:joint_prime_test_products}, the squared residual remaining after the inherited linear test contributes at least the sum of the two nested credits whenever the prefix signal and restricted exterior norm bounds of Lemma~\ref{lem:her_nested_credit_endpoints} hold for the corresponding mixed functionals.
\end{lemma}
\begin{proof}
Use the prime normalization for one detected coordinate first. Let $A$ be its arithmetic sieve vector and $B$ the divisor transform of its inherited erasure on the base and its accepted annulus, with coefficient one on both. Write $R:=A-B$. At every finite scale,
\begin{equation}
 \|A\|_{\mathbb P}^2=2\langle A,B\rangle_{\mathbb P}-\|B\|_{\mathbb P}^2+\|R\|_{\mathbb P}^2 .\label{eq:prime_residual_square_identity}
\end{equation}
The inner tests start at retained index $359898$, beyond the inherited last index $359897$. The excluded tests use fragments exceeding the largest cap of every intersecting inherited shell; their radii are below the least inner radius of a contributing root ($359898\Delta$). Thus each family is disjoint from the inherited test and the two families are mutually disjoint. Within each family take successive differences of its nested sets. Lemma~\ref{lem:joint_prime_test_products} identifies all cross products on these layers, so the limiting transforms are mutually orthogonal, isometric to their harmonic profiles and orthogonal to $B$. A layer pairing of $R$ therefore equals the pairing of $A$ on that layer.

For clarity, pass to any subsequence realizing the lower bound, taking further subsequences for the bounded pairings on a countable dense class. A divergent residual square already gives the required lower bound. For a finite sum $v$ of test profiles on the layers, positivity gives
\begin{equation*}
 \liminf\|R\|_{\mathbb P}^2\ge 2L(v)-\sum_l\|v_l\|^2 ,
 \qquad L(v):=\lim\langle R,B_v\rangle_{\mathbb P}.
\end{equation*}
On a subsequence with bounded residual norm, Cauchy--Schwarz gives a bounded $L$ in this direct sum. Its layer representatives are $f_l+e_l$, with $f_l$ the restriction of the signal erasure and $e_l$ the residual mixed functional. The supremum over the dense class is $\sum_l\|f_l+e_l\|^2$. On each layer and for its own weight $w_l\ge0$ use
\begin{equation*}
 \|f_l+e_l\|^2\ge \frac{w_l}{1+w_l}\|f_l\|^2-w_l\|e_l\|^2 .
\end{equation*}
For each prefix $j$ in either list, the required signal and error bounds are a lower bound on $\sum_{l\le j}\|f_l\|^2$ and an upper bound on $\sum_{l\le j}\|e_l\|^2$, with norms summed over detected coordinates in units of $I(F)$. Equivalently, the latter bounds the squared norm of the error functional on all unit tests supported on that prefix. For $U_h=PF+(93/100)G_h$, these are the quantities denoted by $S_j,C_{ij}^2$ on the inner list and $S_{ij}^{\mathrm h},(C_{ij}^{\mathrm h})^2$ on the excluded-root list in Lemma~\ref{lem:her_nested_credit_endpoints}, where $i$ indexes the deletion interval. Apply Abel summation separately to the decreasing weights on each list, using its own prefix bounds as in Lemma~\ref{lem:trial_mixed_layers}. Multiplication by $\rho_*$ restores the numerator normalization and gives both credits from this single squared residual.
\end{proof}

%% file: _3_app.tex
\input{91_proof_a}

\input{92_proof_b}

\input{93_proof_c}

\input{94_proof_d}

%% file: 91_proof_a.tex
\clearpage
\section{Finite-field correlations and Fourier bounds for the four-cycle}
\label{sec:typeiii_expanded}
\label{sec:scf}
\label{scg:section}
\label{spw:section}

Theorem~\ref{thm:app_c_raw_four_cycle} states the Fourier bounds for the four-cycle under the local hypotheses. We first estimate the correlations from interval completion, including terms with repeated indices. We then analyze the local Fourier transforms to identify the exceptional frequencies and bound the contribution of the boundary terms.

\subsection{Main result}

The Fourier estimate for a four-cycle depends on whether its row and column labels remain distinct modulo the prime.

\begin{theorem}[Fourier bounds for the raw four-cycle]
\label{thm:app_c_raw_four_cycle}
Use the four-cycle of Lemma~\ref{def:app_c_corners} and the foundational inputs of Definition~\ref{def:app_c_foundations}. Assume the pure-core realization on a common open $U$, its local identifications on nondegenerate rays, a bounded-degree complement, and the raw entry bound $|K_{ij}|=O(p^{1/2})$ on the omitted torus points. For sufficiently large $p$, the unnormalized Fourier sum of the four-cycle satisfies
\begin{equation*}
 O(p^3)+O(p^{7/2})1_Z
\end{equation*}
when rows and columns are distinct, for a Frobenius-stable set $Z$ of bounded cardinality. With a repeated row or column, it satisfies $O(p^3)+O(p^{7/2})1_E+O(p^4)1_{\xi=0}$ for a set $E$ of bounded degree. The constants are uniform in the nonzero residue parameters.
\end{theorem}
\begin{proof}
For distinct rows and columns, expand $C_p=\mathcal C_p-\kappa_p$ at every corner. Lemma~\ref{prop:expanded_finite_exception} bounds each nonempty core subproduct away from a finite exceptional set; there are at most fifteen such sets. Lemma~\ref{lem:app_c_raw_boundary} bounds the total boundary correction, the constant term and the omitted torus points, and gives the repeated-index estimate using the same weight convention. Adding the sixteen terms proves both bounds.
\end{proof}

\subsection{Interval completion and Fourier inversion}

A finite exceptional set can be charged separately when Fourier inversion is restricted to intervals.

\begin{lemma}[Cost of a finite exceptional Fourier set]
\label{prop:scf:exceptional}
Let $p$ be prime, and let $W$ be a function on $\mathbb F_p^2$ satisfying
\begin{equation*}
|\widehat W(h,k)|\le C p^3(1+\sqrt p\,1_Z(h,k)),\qquad |Z|\le D.
\end{equation*}
For intervals $I,J$ of lengths $L_1,L_2\le p$,
\begin{equation*}
|\sum_{r\in I,\ s\in J}W(r,s)|
\le Cp^3(2+\log p)^2+CDp^{3/2}L_1L_2.
\end{equation*}
\end{lemma}
\begin{proof}
The transform of $1_I\otimes1_J$ factors. Apply
Eq.~\eqref{eq:scf:completion} with $d=2$ and then take absolute values.
The constant part of the Fourier bound contributes at most
$Cp\|\widehat{1_I}\|_1\|\widehat{1_J}\|_1$.
Lemma~\ref{lem:scf:interval} gives the first term. Each frequency in
$Z$ contributes at most $Cp^{3/2}L_1L_2$, and there are at most $D$.
\end{proof}

We fix the normalization for inversion, convolution, and Parseval on the residue groups.

\begin{lemma}[Finite Fourier identities]
\label{lem:scf_fourier_identities}
Let $q\ge2$, $e_q(a):=\exp(2\pi ia/q)$, and
$\widehat f(h):=\sum_x f(x)e_q(h\cdot x)$ on $(\mathbb Z/q\mathbb Z)^d$.
Then
\begin{equation}
\sum_{x\bmod q}e_q(ax)=q1_{q\mid a}.\label{eq:scf:orthogonality}
\end{equation}
\begin{equation}
f(x)=q^{-d}\sum_h\widehat f(h)e_q(-h\cdot x),\qquad
\sum_x|f(x)|^2=q^{-d}\sum_h|\widehat f(h)|^2.\label{eq:scf:inversion}
\end{equation}
\begin{equation}
\sum_x f(x)w(x)=q^{-d}\sum_h\widehat f(h)\widehat w(-h).\label{eq:scf:completion}
\end{equation}
\end{lemma}

\begin{proof}
The sum in Eq.~\eqref{eq:scf:orthogonality} is $q$ if $q\mid a$. Otherwise its geometric ratio differs from one and its $q$th power equals one, so the sum vanishes.
After expanding the right side of the inversion formula, the product of the $d$ character sums equals $q^d$ on the diagonal and zero off it. The same diagonal calculation in the expanded square gives the second identity of Eq.~\eqref{eq:scf:inversion}. Multiplying the inversion formula by $w(x)$ and summing over $x$ gives Eq.~\eqref{eq:scf:completion}.
\end{proof}

Completing an interval introduces Fourier coefficients whose total size depends on its length.

\begin{lemma}[Fourier mass of an interval]
\label{lem:scf:interval}
If $I$ consists of $L\le q$ consecutive residues, then
\begin{equation*}
|\widehat{1_I}(0)|=L,\quad
|\widehat{1_I}(h)|\le\min\{L,q/(2r)\}\quad(h\ne0),
\qquad
\sum_h|\widehat{1_I}(h)|\le q(2+\log q),
\end{equation*}
where $r:=\min(h,q-h)$ for $1\le h\le q-1$.
\end{lemma}
\begin{proof}
Translation multiplies the transform by a unit complex number, so take
$I=\{0,\ldots,L-1\}$. Its geometric-series expression is bounded by
$1/|\sin(\pi h/q)|$. Concavity of sine on $[0,\pi/2]$ gives
$\sin(\pi r/q)\ge2r/q$, proving the pointwise bound; the bound by $L$
also follows by the triangle inequality. Pair $h$ with $q-h$, allowing
the midpoint to be counted twice for an upper bound. The nonzero
frequencies contribute at most $q\sum_{r\le q/2}1/r$. Finally
$\sum_{r=1}^m1/r\le1+\log m$, obtained by comparison with the integral
of $1/t$, and $L\le q$ give the asserted ceiling.
\end{proof}

For a larger exceptional set, a bound on each fibre gives a substitute for a bound on its cardinality.

\begin{lemma}[Exceptional frequencies with bounded fibers]
\label{lem:scf_fibers}
Under the Fourier bound of Lemma~\ref{prop:scf:exceptional}, replace $Z$ by a set $E$ with at most $D$ points in each vertical fiber and omit the cardinality restriction on $Z$. Then the exceptional contribution to the interval completion is at most $CDL_2p^{5/2}(2+\log p)$.
\end{lemma}

\begin{proof}
For each $h$, there are at most $D$ terms in the sum over $k$, and $|\widehat{1_J}(k)|\le L_2$. By Lemma~\ref{lem:scf:interval},
\begin{equation*}
\sum_{(h,k)\in E}|\widehat{1_I}(h)\widehat{1_J}(k)|
\le DL_2\sum_h|\widehat{1_I}(h)|
\le DL_2p(2+\log p).
\end{equation*}
Multiplication by the exceptional Fourier coefficient bound $Cp^{7/2}$ and the completion factor $p^{-2}$ gives the claim.
\end{proof}

\subsection{Exact rank-three correlations}

At frequency zero the correlation detects equality of the two parameters.

\begin{lemma}[Zero-frequency correlation]
\label{lem:scf:zero}
\label{def:scf_correlations}
Define $\mathbb F_p^*:=\mathbb F_p\setminus\{0\}$ and define, for
$t\in\mathbb F_p$,
\begin{equation*}
K_3(t;p):=p^{-1}\sum_{u,v\in\mathbb F_p^*}
e_p(u+v+t/(uv)).
\end{equation*}
For $A,B\ne0$ define
\begin{equation*}
\mathcal C_p(A,B,c):=\sum_{h\ne0}K_3(Ah;p)
\overline{K_3(Bh;p)}e_p(ch),\qquad
\kappa_p:=1+p^{-1}+p^{-2}.
\end{equation*}

Let $E$ be a finite field of order $q$, and let $\psi$ be a nontrivial
additive character of $E$. Define $K_{3,E}$ and $C_E$ by the preceding
sums with $E,q,\psi$ in place of $\mathbb F_p,p,e_p$.
For $A,B\in E^\times$,
\begin{equation*}
 C_E(A,B,0)=q1_{A=B}-(1+q^{-1}+q^{-2}).
\end{equation*}
\end{lemma}
\begin{proof}
Define $\beta:=B/A$. Expand the two rank-three sums. Orthogonality gives
\begin{equation*}
 \sum_{h\ne0}\psi(h(A/(uv)-B/(xy)))
 =q1_{A/(uv)=B/(xy)}-1.
\end{equation*}
Since
each nontrivial additive-character sum over the nonzero elements is $-1$,
the term from $-1$ is $-q^{-2}$. In the remaining term $xy=\beta uv$, so
\begin{equation*}
C_E(A,B,0)
=q^{-1}\sum_{u,v,x\ne0}\psi(u+v-x-\beta uv/x)-q^{-2}.
\end{equation*}
For fixed $u,x$, the sum over $v$ is $q1_{x=\beta u}-1$.
The triple sum is consequently
\begin{equation*}
q\sum_{u\ne0}\psi((1-\beta)u)
-\sum_{u,x\ne0}\psi(u-x)
=q(q1_{\beta=1}-1)-1.
\end{equation*}
Substitution gives the stated formula.
\end{proof}

At a single frequency, a transform identity relates the rank-three sum to a rank-two sum and gives its mean square.

\begin{lemma}[Single transform and mean square]
\label{lem:scf_single_transform}
Define the raw rank-two sum
$S_2(t;p):=\sum_{u\ne0}e_p(u+t/u)$. For $A\ne0$ and $d\in\mathbb F_p$, one has
\begin{equation}
\sum_{h\ne0}K_3(Ah;p)e_p(dh)
=\begin{cases}S_2(-A/d;p)-p^{-1},&d\ne0,\\-p^{-1},&d=0.
\end{cases}\label{eq:scf:one-transform}
\end{equation}
The mean square is given by
\begin{equation*}
\sum_{t\ne0}|K_3(t;p)|^2=p-1-p^{-1}-p^{-2}.
\end{equation*}
\end{lemma}

\begin{proof}
Indeed the $h$ sum after opening $K_3$ is
$p1_{A/(uv)+d=0}-1$. For $d=0$ the first term is absent. For $d\ne0$
it sets $uv=-A/d$, yielding $S_2(-A/d;p)$. The remaining double sum
equals $1$, before multiplication by $-p^{-1}$. For the mean square take $A=B=1$ in Lemma~\ref{lem:scf:zero}.
\end{proof}

\subsection{Chinese remainder factors and inverse cubes}

For coprime modulus factors the sum separates, with the additive characters rescaled on each factor.

\begin{lemma}[Chinese remainder factorization]
\label{lem:scf_crt_factor}
For general $q\ge2$, define $K_3(t;q)$ by the same double sum over
units, with factor $q^{-1}$. Suppose $q=q_1q_2$ and $(q_1,q_2)=1$.
Then
\begin{equation}
K_3(t;q_1q_2)=K_3(tq_2^{-3};q_1)K_3(tq_1^{-3};q_2).\label{eq:scf:crt}
\end{equation}
Every inverse in Eq.~\eqref{eq:scf:crt} is taken in its own residue ring. For squarefree $q$ the local argument at $p\mid q$ is $t(q/p)^{-3}\bmod p$.
\end{lemma}

\begin{proof}
Define $c_1:=q_2^{-1}\bmod q_1$ and $c_2:=q_1^{-1}\bmod q_2$.
The equality
$c_1q_2+c_2q_1\equiv1\pmod q$
proves
\begin{equation*}
e_q(a)=e_{q_1}(c_1a)e_{q_2}(c_2a).
\end{equation*}
The Chinese remainder map is a bijection on units. In the first local
double sum substitute $u=q_2u'$, $v=q_2v'$; the coefficient $c_1$
then cancels both linear scalings and gives $tq_2^{-3}/(u'v')$
in the reciprocal term. The same substitution in the other factor proves the stated product after factoring $q^{-1}$. Iteration gives the squarefree case. For units $u,v$, equality of the two local arguments $m/u^3,n/v^3$ is equivalent to $mv^3=nu^3$ by multiplication by $u^3v^3$.
\end{proof}

\subsection{Repeated labels and matrix fourth moments}

When row and column labels must agree, imposing that restriction preserves an operator-norm bound.

\begin{lemma}[Matching masks are contractions]
\label{lem:scf:mask}
Let $M:=(M_{ij})$ be a finite complex matrix. Give each row a label
$a_i$ and each column a label $b_j$ from a common finite set. Then
the matrix $M'$ with entries $M'_{ij}:=1_{a_i=b_j}M_{ij}$ satisfies
$\|M'\|_{\mathrm{op}}\le\|M\|_{\mathrm{op}}$, even when labels repeat.
\end{lemma}
\begin{proof}
Let $P_c$ and $Q_c$ be the orthogonal projections onto rows and columns
with label $c$. The output vectors $P_cMQ_cv$ have disjoint supports,
so
\begin{equation*}
\|M'v\|^2=\sum_c\|P_cMQ_cv\|^2
\le\|M\|_{\mathrm{op}}^2\sum_c\|Q_cv\|^2
\le\|M\|_{\mathrm{op}}^2\|v\|^2.
\end{equation*}
This proves the norm estimate. No injectivity of either labeling was used.
\end{proof}

We use the fourth trace to bound the norm of the matrix after the matching restriction is imposed.

\begin{lemma}[Masked operator norm and fourth moment]
\label{lem:scf_fourth_moment}
For a finite complex matrix $M$ with the labels of Lemma~\ref{lem:scf:mask}, the matrix with entries $(p1_{a_i=b_j}-\kappa_p)M_{ij}$ has operator norm at most $(p+\kappa_p)\|M\|_{\mathrm{op}}$. Moreover,
\begin{equation}
 \|M\|_{\mathrm{op}}^4\le\tr[(MM^*)^2]
 =\sum_{i,i',j,j'} M_{ij}\overline{M_{i'j}}M_{i'j'}\overline{M_{ij'}}.\label{eq:masked_matrix_fourth_moment}
\end{equation}
\end{lemma}

\begin{proof}
The first assertion follows by writing the matrix as $pM'-\kappa_p M$ and applying Lemma~\ref{lem:scf:mask} and the triangle inequality. For the second, the largest fourth power of a singular value is at most their sum. This sum is $\tr[(MM^*)^2]$. Expanding $\sum_{i,i'}|(MM^*)_{ii'}|^2$ gives Eq.~\eqref{eq:masked_matrix_fourth_moment}. Thus one may enlarge a family before summing these nonnegative traces. Individual four-cycle terms may have either sign or a nonzero imaginary part.
\end{proof}

\subsection{Pointwise bounds for the raw sums}

Pointwise bounds for the raw sums control individual factors in the Fourier expansion.

\begin{lemma}[Pointwise estimates for the raw Kloosterman sums]
\label{thm:raw_prime_field_estimates}
Use the nontrivial prime-field additive character and sums of Lemma~\ref{def:raw_exponential_sums}, with the inputs in Lemma~\ref{lem:tools_local_fourier}\ref{itm:tool_kl_three} and Lemma~\ref{lem:tools_sheaf_formalism}\ref{itm:tool_curve_cohomology}. For every prime $p$, nonzero $A,B,d,c\in\mathbb F_p$, the shifted sum in Eq.~\eqref{spw:rank-two-eight} has absolute value at most $8p^{3/2}$, the raw rank-three Kloosterman sum in Eq.~\eqref{spw:raw-three} has absolute value at most $3p$, and the raw rank-four Kloosterman sum in Eq.~\eqref{spw:raw-four} has absolute value at most $4p^{3/2}$. For $p>3$ the shifted sum plus $p+1$ has absolute value at most $6p^{3/2}$. All the shifted bounds include $A=B$.
\end{lemma}
\begin{proof}
Lemma~\ref{spw:rank-two-bound} proves both shifted estimates, including the two initial primes in the uncentered estimate. Lemma~\ref{spw:kloosterman-bounds} gives the other two bounds by applying the rank-three sheaf and curve-theoretic inputs to their respective sums.
\end{proof}

\subsection{An exact identity for the shifted raw rank-two correlation}

A finite Fourier calculation expresses the shifted correlation in terms of the underlying exponential sums.

\begin{lemma}[Exact shifted-correlation identity]
\label{spw:exact-correlation}
\label{def:raw_exponential_sums}
Let $E$ be a finite field of cardinality $q$, and let $\psi_E$ be a
nontrivial additive character with values in the complex unit circle.
For $a\in E$, define
\begin{equation*}
 S_{2,E}(a):=\sum_{u\in E^\times}\psi_E(u+a/u),\qquad
 K_{3,E}(a):=q^{-1}\sum_{u,v\in E^\times}
                  \psi_E(u+v+a/(uv)).
\end{equation*}
For $A,B\in E^\times$ and $d\in E$, define the raw correlation
\begin{equation*}
 C_E(A,B,d):=\sum_{h\in E^\times}
 K_{3,E}(Ah)\overline{K_{3,E}(Bh)}\psi_E(dh).
\end{equation*}
These definitions agree with the prime-field conventions in
Lemma~\ref{def:physical_correlation_sum}.  The algebra below applies in every
characteristic, including two.

For every $A,B\ne0$ and every $d\in E$,
\begin{equation}
 \sum_{t\in E\setminus\{0,-d\}}
 S_{2,E}(A/t)S_{2,E}(B/(t+d))
       =qC_E(A,B,d)+q^{-1}.\label{spw:exact-identity}
\end{equation}
For $d\ne0$ one has
$C_E(A,B,d)=C_E(A/d,B/d,1)$.  For $d=0$, the left side of
Eq.~\eqref{spw:exact-identity} is exactly
\begin{equation}
 q^2 1_{A=B}-q-1.\label{spw:zero-shift}
\end{equation}
\end{lemma}
\begin{proof}
The substitution $(u,v)\mapsto(-u,-v)$ gives
\begin{equation*}
 K_{3,E}(-a)=\overline{K_{3,E}(a)}.
\end{equation*}
Orthogonality of the nontrivial additive character, by the same finite
calculation as Eq.~\eqref{eq:scf:one-transform}, gives
\begin{equation*}
 \sum_{h\ne0}K_{3,E}(-Ah)\psi_E(th)
 =\begin{cases}S_{2,E}(A/t)-q^{-1},&t\ne0,\\
                 -q^{-1},&t=0.
   \end{cases}
\end{equation*}
Thus the function $G_A$ equal to $S_{2,E}(A/t)$ for $t\ne0$ and
zero for $t=0$ has the exact expansion
\begin{equation*}
 G_A(t)=q^{-1}+\sum_{h\ne0}K_{3,E}(-Ah)\psi_E(th).
\end{equation*}
Multiply the expansions of $G_A(t)$ and $G_B(t+d)$ and sum over
all $t\in E$.  Each term containing exactly one nonzero frequency
vanishes.  The constant terms sum to $q^{-1}$, while the two-frequency
terms force the frequencies to be $h$ and $-h$.  The result is
\begin{equation*}
 q^{-1}+q\sum_{h\ne0}
 K_{3,E}(-Ah)K_{3,E}(Bh)\psi_E(-dh).
\end{equation*}
Replace $h$ by $-h$ and apply the reflection identity.  This is
Eq.~\eqref{spw:exact-identity}; the zeros in $G_A$ and $G_B$ implement
exactly the exclusions $t=0,-d$.

When $d\ne0$, the substitution $h\mapsto h/d$ in $C_E$ proves
the rescaling statement. For $d=0$, substituting Lemma~\ref{lem:scf:zero}
in Eq.~\eqref{spw:exact-identity} gives
$q(q1_{A=B}-1-q^{-1}-q^{-2})+q^{-1}=q^2 1_{A=B}-q-1$,
as claimed in Eq.~\eqref{spw:zero-shift}.
\end{proof}

For a nonzero shift, the rank-two correlation bound must also cover coincident parameters.

\begin{lemma}[The raw rank-two bound, including equal parameters]
\label{spw:rank-two-bound}
For every prime $p$, all $A,B\in\mathbb F_p^\times$, and every
$d\in\mathbb F_p^\times$,
\begin{equation}
 |\sum_{t\ne0,-d}S_2(A/t;p)S_2(B/(t+d);p)|
             \le 8p^{3/2}.\label{spw:rank-two-eight}
\end{equation}
For $p>3$ the stronger estimate is
\begin{equation*}
 |\sum_{t\ne0,-d}S_2(A/t;p)S_2(B/(t+d);p)+p+1|
             \le 6p^{3/2}.
\end{equation*}
Neither estimate requires $A\ne B$.
\end{lemma}
\begin{proof}
In the cohomological applications below, $\psi_E(x):=\psi(\tr_{E/\mathbb F_p}[x])$
for $x\in E$, where $\psi$ is the fixed nontrivial prime-field character of Lemma~\ref{def:physical_correlation_sum}.
First let $E$ have characteristic greater than three.  Define
$A':=A/d$, $B':=B/d$, and use the specific cohomology space
$H_{B'/A',1/A'}$ of Lemma~\ref{scg:rank-purity}.
That lemma gives six arithmetic Frobenius eigenvalues of
absolute value $\sqrt q$ and
\begin{equation*}
 C_E(A',B',1)+1+q^{-1}+q^{-2}
       =-\tr[\operatorname{Fr}_E\mid H_{B'/A',1/A'}].
\end{equation*}
Consequently Eq.~\eqref{spw:exact-identity} becomes
\begin{equation}
 \sum_{t\ne0,-d}S_{2,E}(A/t)S_{2,E}(B/(t+d))
 =-q\tr[\operatorname{Fr}_E\mid H_{B'/A',1/A'}]-q-1.\label{eq:shifted_frobenius_sum}
\end{equation}
Eq.~\eqref{eq:shifted_frobenius_sum} retains the actual arithmetic Frobenius and the
cohomological minus sign over every finite extension.  It does not
replace an extension-field trace by a prime-field sign normalization.
The centered bound follows.  Since $q+1\le2q^{3/2}$, it also implies
the bound with constant eight.  Lemma~\ref{scg:rank-purity}
applies when $A'=B'$ as well.

For the remaining prime fields, the elementary bound
$|S_2(a;p)|\le p-1$ gives
\begin{equation*}
 |\sum_{t\ne0,-d}S_2(A/t;p)S_2(B/(t+d);p)|
 \le(p-2)(p-1)^2.
\end{equation*}
This is zero for $p=2$ and at most four for $p=3$, proving
Eq.~\eqref{spw:rank-two-eight} in both cases.
\end{proof}

\subsection{The rank-four estimate from the existing rank-three input}

We record the unnormalized bounds for the two higher-rank sums in the expansion.

\begin{lemma}[The two raw Kloosterman bounds]
\label{spw:kloosterman-bounds}
For every prime $p$ and every $c\in\mathbb F_p^\times$,
\begin{align}
 |\sum_{u,v\ne0}e_p(u+v+c/(uv))|&\le3p,\label{spw:raw-three}\\
 |\sum_{u,v,w\ne0}e_p(u+v+w+c/(uvw))|&\le4p^{3/2}.\label{spw:raw-four}
\end{align}
\end{lemma}
\begin{proof}
Suppose first that the characteristic of $E$ is greater than three,
and use the normalized rank-three sheaf $\mathcal K$ in Lemma~\ref{lem:tools_local_fourier}\ref{itm:tool_kl_three}.
Its three arithmetic Frobenius eigenvalues at $c\ne0$ have absolute
value one, and its trace is the literal $K_{3,E}(c)$.  Multiplying
the trace inequality by $q$ proves Eq.~\eqref{spw:raw-three} over $E$.

For the second estimate, on $\mathbb G_{m,E}$ with coordinate $w$
consider the actual rank-three lisse sheaf
\begin{equation*}
 L_c:=(w\mapsto c/w)^*\mathcal K\otimes\mathcal L_{\psi_E}(w).
\end{equation*}
It is pure of weight zero.  At $w=0$, the first factor is the
infinity representation of $\mathcal K$, with three slopes $1/3$;
the additive factor is unramified.  Thus
\begin{equation*}
 \operatorname{Swan}_0(L_c)=1,\qquad L_c^{I_0}=0.
\end{equation*}
At $w=\infty$, the first factor is tame, being pulled back from
the zero representation of $\mathcal K$, while the additive factor
has slope one.  Every upper ramification group of index strictly
between zero and one therefore acts through a nontrivial scalar on
the additive factor and trivially on the first factor.  Above one
both actions are trivial.  All three slopes are consequently one:
\begin{equation*}
 \operatorname{Swan}_\infty(L_c)=3,\qquad L_c^{I_\infty}=0.
\end{equation*}
Applying Lemma~\ref{lem:tools_sheaf_formalism}\ref{itm:tool_curve_cohomology} and $\chi_c(\mathbb G_m,\overline{\mathbb Q}_\ell)=0$
gives $\chi_c(\mathbb G_m,L_c)=-4$.  Compactly supported degree-zero
cohomology vanishes because a lisse sheaf has no nonzero section
supported on finitely many points of this affine curve.  Duality
identifies degree-two cohomology with the dual of a global-invariant
space for $L_c^\vee(1)$; the absence of infinity invariants makes
that space zero.  Hence
\begin{equation*}
 V_c:=H_c^1(\mathbb G_{m,\overline E},L_c),\qquad \dim V_c=4.
\end{equation*}

Let $\bar j:\mathbb G_m\hookrightarrow\mathbb P^1$.
The two vanished invariant stalks imply equality of the ordinary
sheaves $\bar j_!L_c=\bar j_*L_c$.  Therefore
\begin{equation*}
 V_c=H^1(\mathbb P^1_{\overline E},\bar j_*L_c),
\end{equation*}
which is pure of weight one by the projective-curve assertion in
Lemma~\ref{lem:tools_sheaf_formalism}\ref{itm:tool_curve_cohomology}.  The trace formula in Lemma~\ref{lem:tools_sheaf_formalism}\ref{itm:tool_sheaf_operations} and the defining trace in Lemma~\ref{lem:tools_local_fourier}\ref{itm:tool_kl_three} now give
\begin{align*}
 \sum_{u,v,w\in E^\times}\psi_E(u+v+w+c/(uvw))
 &=q\sum_{w\ne0}K_{3,E}(c/w)\psi_E(w)\\
 &=-q\tr[\operatorname{Fr}_E\mid V_c].
\end{align*}
All four eigenvalues on $V_c$ have absolute value $\sqrt q$.
This proves Eq.~\eqref{spw:raw-four}.  In particular the rank four
and weight required here have been obtained for the cohomology
of the displayed raw sum, without postulating a rank-four model.

For $p=2,3$, the numbers of summands give respectively
$(p-1)^2\le3p$ and $(p-1)^3\le4p^{3/2}$.  These elementary
estimates prove both assertions for the excluded small primes.
\end{proof}

\subsection{Initial primes and repeated residues in local completion}

At finitely many small primes, enlarging the constant suffices for the Fourier bounds.

\begin{lemma}[Absorption of a fixed initial set of primes]
\label{spw:small-primes}
Suppose the raw Fourier estimates deduced from
Lemma~\ref{prop:expanded_finite_exception} hold for $p>p_0$,
where $p_0\ge2$ is fixed independently of the residue parameters.
Then those estimates hold for every prime after increasing their
uniform implied constant.  For $p\le p_0$ their exceptional sets
may be taken empty.  The entry estimate $|C_p(A,B,1)|\ll\sqrt p$
also holds for every prime.
\end{lemma}
\begin{proof}
The elementary mean-square identity in Lemma~\ref{lem:scf:zero} and
Cauchy--Schwarz give, for all primes and nonzero $A,B$,
\begin{equation*}
 |C_p(A,B,d)|\le
 (\sum_{h\ne0}|K_3(Ah;p)|^2)^{1/2}
 (\sum_{h\ne0}|K_3(Bh;p)|^2)^{1/2}
 =p-1-p^{-1}-p^{-2}<p.
\end{equation*}
Thus a raw four-product, extended by zero off the parameter torus,
has absolute value at most $p^4$.  Every unnormalized two-dimensional
Fourier coefficient has absolute value at most $p^6$.  When
$p\le p_0$, this is at most $p_0^3p^3$, which fits the ordinary
$O(p^3)$ term in either branch of the estimate.  Empty exceptional
sets satisfy all the required degree, cardinality and Frobenius
stability conditions.  Also $p\le\sqrt{p_0}\sqrt p$ on this finite
range.  Above it, the entry bound follows from
Lemma~\ref{scg:rank-purity}, or from that lemma above
three and the same elementary estimate at two and three.
All constants added here depend only on the already fixed $p_0$.
\end{proof}

The growing pre-sieve eventually removes any fixed set of primes from the arithmetic moduli.

\begin{lemma}[The growing pre-sieve absorbs fixed restrictions]
\label{spw:presieve}
Define $W(x):=\prod_{p\le w(x)}p$, where $w(x)\to\infty$ and
$2\le w(x)\le\log\log x$, as in
Lemma~\ref{sch:mertens}.  For every fixed finite set of primes
$\mathcal P_0$, eventually every prime in $\mathcal P_0$ divides
$W(x)$.  In particular this applies to $p\le p_0$ and to the
prime divisors of the nonzero differences of a fixed shift tuple.
Furthermore $W(x)=x^{o(1)}$.  If the tuple is admissible, there is a
residue class $b_0\pmod {W(x)}$ with $(b_0+h_i,W(x))=1$ for every $i$.
\end{lemma}
\begin{proof}
For the first assertion choose a fixed number exceeding every prime
in $\mathcal P_0$.  The definition of $w(x)\to\infty$ puts $w(x)$
above that number for all sufficiently large $x$, even when $w$ is not monotone.  Consequently replacing $W$ by
$\operatorname{lcm}(W,\prod_{p\in\mathcal P_0}p)$ eventually does
not change it. Lemma~\ref{sch:product-bound} gives $W=x^{o(1)}$.
For each $p\mid W$, admissibility provides a residue $b_p$ such
that none of $b_p+h_i$ is zero modulo $p$.  Chinese remainder
combines these choices into $b_0\pmod W$, with
$(b_0+h_i,W)=1$ for every $i$.
\end{proof}

A squarefree modulus can be split according to which row or column labels coincide locally.

\begin{lemma}[Exact separation of repeated residue indices]
\label{spw:repeated}
Let $q$ be squarefree and suppose the four integer labels
$m_1,m_2,n_1,n_2$ are units modulo $q$.  Define
\begin{equation*}
 D:=(m_1-m_2)(n_1-n_2),\qquad
 q_{\mathrm{rep}}:=(q,D),\qquad
 q_{\mathrm{dist}}:=q/q_{\mathrm{rep}},
\end{equation*}
with $(q,0)=q$.  For each $p\mid q_{\mathrm{dist}}$ both row
and column pairs are distinct modulo $p$; for each
$p\mid q_{\mathrm{rep}}$ at least one pair repeats.  This is an
exhaustive disjoint separation.  When $D\ne0$,
$q_{\mathrm{rep}}\mid |D|$.

More explicitly, suppose $W_p$ are local raw four-products and
$W_q(r)=\prod_{p\mid q}W_p(r\bmod p)$ for
$r\in(\mathbb Z/q\mathbb Z)^2$.  For
$c_p:=(q/p)^{-1}\pmod p$, their unnormalized transforms satisfy
\begin{equation*}
 \widehat W_q(\xi)=\prod_{p\mid q}\widehat W_p(c_p\xi).
\end{equation*}
Consequently the two local Fourier envelopes give the valid bound
\begin{align*}
 |\widehat W_q(\xi)|
 \le C^{\omega(q)}q^3
 &\prod_{p\mid q_{\mathrm{dist}}}
       (1+\sqrt p\,1_{Z_p}(c_p\xi))\\
 {}\times&\prod_{p\mid q_{\mathrm{rep}}}
       (1+\sqrt p\,1_{E_p}(c_p\xi)
                    +p\,1_{c_p\xi=0}),
\end{align*}
where $Z_p$ is finite of uniformly bounded size and $E_p$ has
uniformly bounded degree.  The uniform local constant produces
only a fixed divisor power:
$C^{\omega(q)}\le\tau(q)^{\lceil\log_2 C\rceil}$ when $C\ge1$.
\end{lemma}
\begin{proof}
A prime divides $D$ if and only if one of the two differences is
zero modulo that prime.  Squarefreeness then proves the first
assertions.  The Chinese remainder bijection and
$e_q(a)=\prod_{p\mid q}e_p(c_pa)$ factor the transform as stated.
Apply the distinct or repeated local estimate to each corresponding
prime.  Finally $\tau(q)=2^{\omega(q)}$ for squarefree $q$.
When the differences involve variable labels, their prime divisors can vary with the labels and must enter the repeated-residue branch. This gives the bound at fixed frequencies and divisors. An application that averages over either must also bound the corresponding sum.
\end{proof}

\subsection{The physical correlation and its Fourier coordinate}

To use the geometry of the column, we identify the trace and local phases of the physical correlation.

\begin{lemma}[Trace and local phases of the physical correlation]
\label{thm:physical_core_phases}
Assume the sheaf-theoretic inputs in Lemma~\ref{def:correlation_inputs}. For $p>3$, the correlation $C_E(A,B,1)$ of Lemma~\ref{def:physical_correlation_sum} satisfies
\begin{equation*}
 |C_E(A,B,1)|\le 6\sqrt q+1+q^{-1}+q^{-2}
\end{equation*}
for every finite extension $E/\mathbb F_p$ of cardinality $q$ and nonzero $A,B\in E$. On a common dense open of the four physical corner maps, the signed correlations have a lisse rank-six representative, pure of weight one, with bounded-degree exceptional locus. For a corner $(m,n)$ with $\alpha,m,n\ne0$, define $r_1:=t$, $r_2:=zt$ with $z$ transcendental over $\overline{\mathbb F}_p$. After $t=T^2$, the six wild local characters have phases $c/T$, where
\begin{equation*}
 c=\pm\frac{2\sqrt{\alpha/m}}{z}(\gamma-z)^{3/2},
 \qquad \gamma^3=m/n.
\end{equation*}
\end{lemma}
\begin{proof}
Lemma~\ref{scg:rank-purity} identifies the physical sum, including its origin correction, with a Frobenius trace and bounds that trace by $6\sqrt q$. Lemma~\ref{lem:physical_corner_family} constructs the common dense open, and Lemma~\ref{lem:physical_core_sign} gives its signed trace. Lemma~\ref{lem:physical_core_phases} calculates the six characters of this same family and proves that they exhaust its wild representation.
\end{proof}

A change of parameters identifies the Fourier variable in that correlation.

\begin{lemma}[Fourier coordinate of the physical correlation]
\label{lem:physical_fourier_coordinate}
\label{def:correlation_inputs}
\label{def:physical_correlation_sum}
Fix $p>3$, a prime $\ell\ne p$, a nontrivial additive character $\psi$ of $\mathbb F_p$, and an embedding of the coefficient field into $\mathbb C$ for weights. Work in the sheaf theory of Lemmas~\ref{lem:tools_sheaf_formalism} and~\ref{lem:tools_sheaf_complexity}, with the following data.
\begin{enumerate}[label=(\alph*),ref=(\alph*)]
\item\label{itm:kloosterman_sheaf} Take $\mathcal K:=\operatorname{Kl}_3(\psi)(1)$ with the finite-extension traces, invariant line at zero, and cubic-cover description at infinity of Lemma~\ref{lem:tools_local_fourier}\ref{itm:tool_kl_three}.
\item\label{itm:curve_cohomology} On a smooth affine curve use the Euler characteristic, duality, and projective-curve purity of Lemma~\ref{lem:tools_sheaf_formalism}\ref{itm:tool_curve_cohomology}.
\item\label{itm:vanishing_cycles} At a finite Fourier point take the exact sequence in Eq.~\eqref{scg:vanishing-sequence}. Use the canonical comparison at zero in Lemma~\ref{lem:tools_local_fourier}\ref{itm:tool_finite_fourier}.
\item\label{itm:fu_transform} For $d\ne0$ use the rank-two local transform in Lemma~\ref{lem:tools_local_fourier}\ref{itm:tool_cubic_transform}. Keep its quadratic Kummer and unramified Gauss factors until restricting the representation to wild inertia.
\end{enumerate}

For $\lambda\ne0$, define on the punctured $x$-line
\begin{equation*}
 \mathcal F_\lambda:=
 \mathcal K(x)\otimes\mathcal K(\lambda x)^\vee,
 \qquad j:\mathbb G_m\hookrightarrow\mathbb A^1.
\end{equation*}
For nonzero $A,B$ in a finite field $E$ of cardinality $q$, define
\begin{equation*}
 C_E(A,B,1):=\sum_{h\in E^\times}
 K_{3,E}(Ah)\overline{K_{3,E}(Bh)}\psi_E(h),
 \qquad \psi_E(x):=\psi(\tr_{E/\mathbb F_p}[x]).
\end{equation*}

For $A,B\in E^\times$ in the present statement, the Fourier coordinate is $\xi=1/A$ and
\begin{equation}
 C_E(A,B,1)=\sum_{x\in E^\times}
 t_{\mathcal F_{B/A}}(x)\psi_E(x/A).\label{scg:literal-finite-sum}
\end{equation}
\end{lemma}
\begin{proof}
Purity of weight zero identifies the trace of the dual with the complex conjugate trace. Substituting $x:=Ah$ in the definition replaces $Bh$ by $(B/A)x$ and the additive character by $\psi_E(x/A)$, proving the identity.
\end{proof}

\subsection{The origin stalk, rank and purity}

The inertia invariants at zero determine the term contributed by the origin stalk.

\begin{lemma}
\label{scg:origin}
For every $\lambda\in E^\times$, the invariant space
$(\mathcal F_\lambda)^{I_0}$ has dimension three and its geometric
Frobenius trace is
\begin{equation}
 \kappa_q:=1+q^{-1}+q^{-2}.\label{scg:origin-trace}
\end{equation}
\end{lemma}
\begin{proof}
Multiplication of the local coordinate by the nonzero constant
$\lambda$ preserves the tame unipotent inertia block. Identify
the two geometric blocks with a common space $V$, and choose a
regular nilpotent matrix $N$ with $N^3=0$, $N^2\ne0$.
Inertia intertwiners from the second block to the first are the
endomorphisms commuting with $N$.

Here is a direct centralizer calculation. Choose a cyclic vector $v$
so that $v,Nv,N^2v$ is a basis. A commuting operator $X$ is
determined by $Xv$, and every choice
$Xv=a_0v+a_1Nv+a_2N^2v$ gives
$X=a_0I+a_1N+a_2N^2$. The invariant space is consequently
\begin{equation}
 \langle I,N,N^2\rangle.\label{eq:invariant_centralizer_basis}
\end{equation}

In a Jordan basis with $N$ upper triangular, define
$D:=\operatorname{diag}(q^{-1},1,q)$. The tame inertia relation
for geometric Frobenius is $F_iNF_i^{-1}=q^{-1}N$, as is
$DND^{-1}=q^{-1}N$. Hence $F_i=U_iD$ where $U_i$ commutes
with $N$. The preceding calculation makes $U_i$ a polynomial
in $N$. Its constant coefficient is one: $D$ already has the
required eigenvalue $q^{-1}$ on $\ker N$, by the Kloosterman invariant-line normalization in Lemma~\ref{lem:tools_local_fourier}\ref{itm:tool_kl_three}. This does not claim
that the two matrices $F_i$ coincide after the coordinate scaling.

On the intertwiner space Frobenius acts by
\begin{equation}
 X\longmapsto F_1XF_2^{-1}
       =(DXD^{-1})(U_1U_2^{-1}).\label{eq:frobenius_intertwiner_action}
\end{equation}
The last polynomial factor has constant coefficient one. In the
ordered basis $I,N,N^2$, this operator is triangular with diagonal
$1,q^{-1},q^{-2}$. This proves both assertions.
\end{proof}

Including the origin in the affine Fourier sum adds this explicit trace to the physical correlation.

\begin{lemma}[Origin correction to the affine Fourier sum]
\label{lem:physical_affine_origin}
At $(\lambda,\xi)=(B/A,1/A)$ the full affine Fourier sum for $j_*\mathcal F_\lambda$ has trace $C_E(A,B,1)+\kappa_q$, with $\kappa_q$ as in Lemma~\ref{scg:origin}.
\end{lemma}
\begin{proof}
Use the exact sequence of
ordinary sheaves
\begin{equation}
 0\longrightarrow j_!\mathcal F_\lambda
 \longrightarrow j_*\mathcal F_\lambda
 \longrightarrow i_*(\mathcal F_\lambda^{I_0})
 \longrightarrow0,
 \qquad i:\{0\}\hookrightarrow\mathbb A^1.\label{scg:ordinary-localization}
\end{equation}
Tensoring with $\mathcal L_\psi(\xi x)$ changes no origin
stalk. At the physical parameters
\begin{equation*}
 (\lambda,\xi)=(B/A,1/A),
\end{equation*}
Lemmas~\ref{scg:origin} and~\ref{lem:physical_fourier_coordinate} give the full affine Fourier sum $C_E(A,B,1)+\kappa_q$.
\end{proof}

The dimension and weight of the compactly supported cohomology bound the corrected trace.

\begin{lemma}
\label{scg:rank-purity}
For every $\lambda\ne0$ and $\xi\ne0$, define
\begin{equation}
 H_{\lambda,\xi}:=
 H_c^1(\mathbb A^1_{\overline E},
 j_*\mathcal F_\lambda\otimes\mathcal L_\psi(\xi x)).\label{scg:actual-cohomology}
\end{equation}
All other compactly supported cohomology groups vanish. The space
$H_{\lambda,\xi}$ has dimension six. When the parameters are
defined over a finite field $E$, it is pure of weight one and
\begin{equation}
 \tr[\operatorname{Fr}_E\mid H_{B/A,1/A}]
       =-(C_E(A,B,1)+\kappa_q).\label{scg:actual-trace}
\end{equation}
In particular, including when $A=B$,
\begin{equation}
 |C_E(A,B,1)|\le6\sqrt q+\kappa_q.\label{scg:pointwise}
\end{equation}
\end{lemma}
\begin{proof}
By Lemma~\ref{lem:tools_local_fourier}\ref{itm:tool_kl_three}, the rank-nine sheaf $\mathcal F_\lambda$ is tame at zero.
At infinity both rank-three factors have slopes $1/3$; their
tensor product has slopes at most $1/3$, including at $\lambda=1$.
Define $L:=\mathcal F_\lambda\otimes\mathcal L_\psi(\xi x)$.
The second factor has slope one at infinity. To check the slope
of the tensor, consider every upper
ramification group with index strictly between $1/3$ and $1$.
It acts trivially on $\mathcal F_\lambda$ and through a nontrivial
scalar character on the additive factor. Above index one both
actions are trivial. The break decomposition therefore has only
slope one. Consequently
\begin{equation*}
 \operatorname{Swan}_\infty(L)=9,\qquad L^{I_\infty}=0.
\end{equation*}
At zero the additive factor is unramified and trivial on the
closed stalk, so $\operatorname{Swan}_0(L)=0$ and
$\dim L^{I_0}=3$.

The Euler characteristic of $\mathbb G_m$ is zero. Applying Lemma~\ref{lem:tools_sheaf_formalism}\ref{itm:tool_curve_cohomology}
there and then adding the three-dimensional origin stalk in
Eq.~\eqref{scg:ordinary-localization} gives
\begin{equation}
 \chi_c(\mathbb G_m,L)=-9,\qquad
 \chi_c(\mathbb A^1,j_*L)=-9+3=-6.\label{scg:euler}
\end{equation}
An ordinary middle-extension sheaf has no nonzero section supported
on finitely many points, and a proper closed subset of an affine
curve is finite. Hence $H_c^0(\mathbb A^1,j_*L)=0$.
Duality makes $H_c^2(\mathbb G_m,L)$ dual to
$H^0(\mathbb G_m,L^\vee(1))$. A nonzero invariant vector in the
latter would be invariant at infinity, which its slope-one
representation forbids. The localization sequence then also
gives $H_c^2(\mathbb A^1,j_*L)=0$. Eq.~\eqref{scg:euler}
now gives $\dim H_{\lambda,\xi}=6$.

This calculation distinguishes two cohomologies that must not be
identified. On the punctured line, $\dim H_c^1(\mathbb G_m,L)=9$.
The same localization sequence is
\begin{equation*}
 0\longrightarrow L^{I_0}
 \longrightarrow H_c^1(\mathbb G_m,L)
 \longrightarrow H_{\lambda,\xi}\longrightarrow0.
\end{equation*}
Thus the desired core is a specific quotient by the origin
contribution, not the rank-nine group with three dimensions ignored.

Let $\bar j:\mathbb G_m\hookrightarrow\mathbb P^1$ be the
projective inclusion. Since $L^{I_\infty}=0$, the ordinary
$\bar j_*L$ is the extension by zero at infinity of $j_*L$.
It follows that
\begin{equation*}
 H_{\lambda,\xi}=H^1(\mathbb P^1,\bar j_*L).
\end{equation*}
The sheaf $L$ is pure of weight zero. Projective-curve purity
in Lemma~\ref{lem:tools_sheaf_formalism}\ref{itm:tool_curve_cohomology} therefore makes this group pure of weight one.
The trace formula in Lemma~\ref{lem:tools_sheaf_formalism}\ref{itm:tool_sheaf_operations}, the vanishing in degrees zero and two, and
Eq.~\eqref{scg:literal-finite-sum}, Eq.~\eqref{scg:origin-trace}, Eq.~\eqref{eq:invariant_centralizer_basis}, Eq.~\eqref{eq:frobenius_intertwiner_action}, and Eq.~\eqref{scg:ordinary-localization}
give Eq.~\eqref{scg:actual-trace}. Its six eigenvalues have complex
absolute value $q^{1/2}$, yielding Eq.~\eqref{scg:pointwise}.
\end{proof}

\subsection{Canonical comparison with the local transform}

Varying the Fourier coordinate places these cohomology groups in a single sheaf.

\begin{lemma}[The Fourier sheaf of the physical cohomology]
\label{lem:physical_fourier_fiber}
For fixed $\lambda\ne0$, the Fourier transform of $(j_*\mathcal F_\lambda)[1]$ agrees on a dense open in $\xi\ne0$ with $\mathcal H_\lambda[1]$, where $\mathcal H_\lambda$ is lisse with fibers $H_{\lambda,\xi}$ of Lemma~\ref{scg:rank-purity}.
\end{lemma}
\begin{proof}
The input $P_\lambda:=(j_*\mathcal F_\lambda)[1]$ is perverse.
Write $P'_\lambda:=\operatorname{FT}_\psi(P_\lambda)$.
Compact base change in Lemma~\ref{lem:tools_sheaf_formalism}\ref{itm:tool_sheaf_operations} identifies
its fiber at $\xi$ with
\begin{equation*}
 R\Gamma_c(\mathbb A^1,
 j_*\mathcal F_\lambda\otimes\mathcal L_\psi(\xi x))[2].
\end{equation*}
By Lemma~\ref{scg:rank-purity}, on a dense open of
$\xi\ne0$ it is $\mathcal H_\lambda[1]$, where the fibers
of the lisse sheaf $\mathcal H_\lambda$ are precisely
Eq.~\eqref{scg:actual-cohomology}. This proves the global-object
identification before any local phase calculation is used.
\end{proof}

At infinity the local representation splits according to the cube roots of the parameter.

\begin{lemma}
\label{scg:mackey}
For $\lambda\ne0$, the geometric infinity representation is
\begin{equation}
 \mathcal F_\lambda|_{I_\infty}
 \simeq\bigoplus_{\rho^3=\lambda}
       [3]_*\mathcal L_\psi(3(1-\rho)u).\label{scg:mackey-equation}
\end{equation}
\end{lemma}
\begin{proof}
By Lemma~\ref{lem:tools_local_fourier}\ref{itm:tool_kl_three}, on $x=u^3$ the first Kloosterman representation has the three
characters $\mathcal L_\psi(3\zeta u)$, $\zeta^3=1$.
Choose a cube root $\rho_0$ of $\lambda$. The dual of the
second factor has the three characters
$\mathcal L_\psi(-3\zeta'\rho_0u)$.
The nine products are indexed by $(\zeta,\zeta')$.
The deck group acts simultaneously on the two indices. Its three
orbits are determined by $\rho:=(\zeta'/\zeta)\rho_0$.
The orbit with this ratio is exactly the induced representation
$[3]_*\mathcal L_\psi(3(1-\rho)u)$. The disjoint orbit
decomposition gives the asserted direct sum. The unramified
normalizations are invisible on the geometric inertia used here.
\end{proof}

For distinct parameters we check that these local Fourier transforms account for the entire core.

\begin{lemma}[Exhaustiveness for the actual core]
\label{scg:canonical-core}
For $\lambda\ne0,1$, the canonical map furnished by vanishing
cycles is an isomorphism of geometric inertia representations
\begin{equation*}
 \mathcal H_\lambda|_{I_{\xi=0}}
 \simeq\operatorname{FT}^{(\infty,0)}_\psi
       (\mathcal F_\lambda|_{I_{x=\infty}}).
\end{equation*}
The right side is the sum of the three rank-two transforms in
Lemma~\ref{lem:tools_local_fourier}\ref{itm:tool_cubic_transform}, and it has no tame subquotient. In particular no additional
tame summand occurs in the actual rank-six core.
\end{lemma}
\begin{proof}
Apply the canonical exact sequence
Eq.~\eqref{scg:vanishing-sequence} to $P'_\lambda$ at $\xi=0$.
Its middle nearby term is the generic fiber of the specific
$\mathcal H_\lambda$ of Lemma~\ref{lem:physical_fourier_fiber}. By Lemma~\ref{lem:tools_local_fourier}\ref{itm:tool_finite_fourier}, the next term
is canonically the local Fourier transform of
$\mathcal F_\lambda|_{I_\infty}$.

For $\lambda\ne1$, none of the three cube roots $\rho$ equals
one. For its block in Eq.~\eqref{scg:mackey-equation} define
$d:=1-\rho\ne0$. Lemma~\ref{lem:tools_local_fourier}\ref{itm:tool_cubic_transform} gives the degree-two derivative
cover $\xi=-d/u^2$ with phase $2du$. In a square-root
uniformizer at $\xi=0$, each branch has a nonzero simple pole.
Its Artin--Schreier character is nontrivial on wild inertia:
a Laurent series of the form $g^p-g$ cannot have a pole of
order one, since a pole of $g$ produces order divisible by $p$.
Each rank-two block is therefore entirely wild of slope $1/2$.
The three blocks give a six-dimensional representation $W$
with no trivial wild-inertia quotient.

The last term of Eq.~\eqref{scg:vanishing-sequence} has trivial
geometric inertia. Hence the map from $W$ to that term is zero.
One can see the absence of such a map directly: after the tame
quadratic cover, wild inertia acts as a direct sum of nontrivial
finite characters; an equivariant linear map to a trivial
representation vanishes on each character space. Exactness now
makes the canonical map $\mathcal H_{\lambda,\bar\eta_0}\to W$
surjective. Its source and target both have dimension six,
by Lemma~\ref{scg:rank-purity} and the three degree-two
covers. The map is an isomorphism, and the first and last terms
of Eq.~\eqref{scg:vanishing-sequence} vanish.

The rank comparison is used only after the canonical map has
been constructed and its surjectivity proved. At $\lambda=1$
one Mackey block is tame, so this all-wild argument is not
asserted there. Lemma~\ref{scg:rank-purity} remains valid
at that value.
\end{proof}

\subsection{One family, the physical parameters, and the sign twist}

We pull the same cohomological family back to all four corners of the rectangle.

\begin{lemma}[One cohomological family on the four physical corners]
\label{lem:physical_corner_family}
For the family of Lemma~\ref{def:physical_correlation_sum}, the substitution $(\lambda,\xi)=(B/A,1/A)$ and the four corner maps in Eq.~\eqref{scg:corner-map} give rank-six lisse sheaves pure of weight one on a common dense open. Under Lemma~\ref{lem:tools_sheaf_complexity}, its complement has bounded degree. At generic $\lambda$, the fiberwise Fourier object is that of Lemma~\ref{lem:physical_fourier_fiber}.
\end{lemma}
\begin{proof}
Construct $\mathcal F^{\mathrm{fam}}$ on the $(x,\lambda)$-torus by pulling
back $\mathcal K$ through $(x,\lambda)\mapsto x$ and
$(x,\lambda)\mapsto\lambda x$, dualizing the second factor,
and tensoring. Apply ordinary extension across $x=0$, tensor
with $\mathcal L_\psi(\xi x)$, and take the first ordinary
cohomology sheaf of compact pushforward in $x$.
Generic base change gives a dense open parameter set on which
this construction has exactly the fibers in
Eq.~\eqref{scg:actual-cohomology}; in particular ordinary $j_*$
is allowed to commute with the fibers only on that open.
Constructibility gives a further dense open on which the family
is lisse. The rank computation makes its rank six there, and
Lemma~\ref{scg:rank-purity} over finite extensions makes
it pure of weight one there.

In particular, first apply generic base change for ordinary $j_*$
in the $\lambda$-parameter, and then compact base change for the
Fourier pushforward. This gives the fixed-$\lambda$ local Fourier
object at a generic $\lambda$, rather than merely matching traces
on a two-dimensional open.

The quantitative generic base-change and complexity assertions
in Lemma~\ref{lem:tools_sheaf_complexity} bound the degree of the excluded locus for this fixed
list of operations. This use of Lemma~\ref{lem:tools_sheaf_complexity} is required for uniformity;
ordinary constructibility alone would not give a uniform degree
bound. Substitute
\begin{equation*}
 (\lambda,\xi):=(B/A,1/A).
\end{equation*}
This is an isomorphism between two parameter tori, with inverse
$A=1/\xi$, $B=\lambda/\xi$.
The resulting sheaf is the same cohomological family that gave
the literal trace in Eq.~\eqref{scg:actual-trace}.

For a fixed corner $(m,n)$ with $\alpha,m,n\ne0$, its pullback through
\begin{equation}
 (r_1,r_2)\longmapsto
 (A,B):=(\frac{\alpha r_2}{mr_1^2},
             \frac{\alpha r_1}{nr_2^2})\label{scg:corner-map}
\end{equation}
has exponent matrix $(\begin{smallmatrix}-2&1\\1&-2\end{smallmatrix})$,
of determinant three. Hence it is a dominant finite torus map,
and is generically separable for $p>3$. The preimage of the
generic lisse locus is therefore dense. Intersecting the four
preimages gives a common dense open with bounded-degree
complement, on which all four physical core sheaves are lisse.
\end{proof}

A constant twist fixes the sign relating the sheaf trace to the arithmetic correlation.

\begin{lemma}[Arithmetic sign and conjugation]
\label{lem:physical_core_sign}
For the family of Lemma~\ref{lem:physical_corner_family}, there is a constant sign twist with prime-field trace $C_p(A,B,1)+\kappa_p$ and extension-field trace $(-1)^{e+1}(C_E(A,B,1)+\kappa_{p^e})$ for $[E:\mathbb F_p]=e$. Its geometric inertia and weight are unchanged, and its dual twisted by $(-1)$ represents the conjugated prime-field trace.
\end{lemma}
\begin{proof}
Tensor the family with the constant rank-one arithmetic sheaf
whose geometric Frobenius at $\mathbb F_p$ is $-1$.
At prime-field points the resulting core has trace
\begin{equation*}
 \mathcal C_p(A,B):=C_p(A,B,1)+\kappa_p.
\end{equation*}
For an extension of degree $e$, its trace is instead
$(-1)^{e+1}(C_E(A,B,1)+\kappa_{p^e})$.
Thus the sign normalization is an actual arithmetic twist, not
a claim that multiplication of every extension-field trace by
the same minus sign defines a sheaf. It changes neither purity
nor geometric inertia. A conjugated prime-field factor is
represented by the dual core twisted by $(-1)$ in the Tate
notation: a weight-one eigenvalue $a$ becomes $p/a=\overline a$.
\end{proof}

Restriction to a generic radial line makes the wild phases of the pulled-back corners explicit.

\begin{lemma}[Wild phases after the physical pullback]
\label{lem:physical_core_phases}
Fix a nonzero corner as in Lemma~\ref{lem:physical_corner_family}. On the generic radial line $(r_1,r_2)=(t,zt)$, with $z$ transcendental over $\overline{\mathbb F}_p$, the family has, after $t=T^2$, precisely the six wild characters with coefficients in Eq.~\eqref{scg:physical-phases}.
\end{lemma}
\begin{proof}
Define $r_1:=t$, $r_2:=zt$, where $z$ is transcendental over
$\overline{\mathbb F}_p$, and define $\mathfrak a:=\alpha z/m$.
Then
\begin{equation*}
 A(t)=\mathfrak a/t,\quad
 \lambda=m/(nz^3),\quad \xi=t/\mathfrak a.
\end{equation*}
The parameter $\lambda$ is generic and is not one. With
$\rho^3=\lambda$, the derivative formula of Lemma~\ref{lem:tools_local_fourier}\ref{itm:tool_cubic_transform} reads
$\xi=(\rho-1)/u^2$ and its phase is $2(1-\rho)u$.
After $t=T^2$, choose $\theta^2=\mathfrak a(\rho-1)$.
The two branches $u=\pm\theta/T$ give coefficients
$\pm2(1-\rho)\theta$ whose square is
$4\mathfrak a(\rho-1)^3$. Writing $\rho=\gamma/z$ yields
exactly
\begin{equation}
 \pm\frac{2\sqrt{\alpha/m}}{z}(\gamma-z)^{3/2},
 \qquad\gamma^3=m/n.\label{scg:physical-phases}
\end{equation}
Lemma~\ref{scg:canonical-core} proves that these six
characters exhaust the actual physical core on wild inertia.
This establishes the actual-source phase list recalled in
Eq.~\eqref{eq:expanded_corner_phase}; the subsequent
noncancellation argument can consequently use Eq.~\eqref{scg:physical-phases} for the actual correlation.
\end{proof}

\subsection{Local Fourier transforms of the four-cycle}

We isolate the zero-frequency value before analyzing the support of the remaining Fourier transform.

\begin{lemma}[The zero-frequency raw correlation]
\label{lem:app_c_zero_correlation}
\label{def:app_c_corners}
Let $p>3$, define $k:=\overline{\mathbb F}_p$, choose a prime
$\ell\ne p$, and fix a nontrivial additive character
$\psi:\mathbb F_p\longrightarrow\overline{\mathbb Q}_\ell^{\times}$.
For a regular function $f$, write $\mathcal L_\psi(f)$ for its
rank-one Artin--Schreier sheaf. A \emph{lisse}
$\overline{\mathbb Q}_\ell$-sheaf means a continuous finite-dimensional
$\ell$-adic local system of locally constant rank. After choosing a
finite coefficient extension $E/\mathbb Q_\ell$ and a stable
$\mathcal O_E$-lattice, it is represented by compatible locally
constant constructible $\mathcal O_E/\varpi_E^n$-sheaves, followed
by extension of coefficients to $\overline{\mathbb Q}_\ell$.
This permits infinite $\ell$-adic monodromy.
The local representation at a missing
point is the representation of its inertia group on a nearby fiber.
It is \emph{tame} if wild inertia acts trivially. At $T=0$, the
character $\mathcal L_\psi(a/T)$ with $a\ne0$ has slope one.
Pullback through $t=T^2$ converts slope $1/2$ in $t$ to slope one in $T$.

For the finite sums, define $e_p(y):=\exp(2\pi i y/p)$ and define
\begin{equation*}
 K_3(a):=\frac1p\sum_{u,v\in\mathbb F_p^\times}
 e_p(u+v+\frac a{uv}),\qquad
 C_p(A,B,c):=\sum_{h\in\mathbb F_p^\times}
 K_3(Ah)\overline{K_3(Bh)}e_p(ch).
\end{equation*}
Here $A,B$ are nonzero. The corner function used below is
\begin{equation*}
 K_{ij}(r_1,r_2):=C_p(
 \frac{\alpha r_2}{m_i r_1^2},
 \frac{\alpha r_1}{n_j r_2^2},1).
\end{equation*}
Its four-cycle is $K_{11}\overline{K_{21}}K_{22}\overline{K_{12}}$,
extended by zero off $r_1r_2\ne0$.
The corrected core trace is
$\mathcal C_p(A,B):=C_p(A,B,1)+\kappa_p$, with
$\kappa_p:=1+p^{-1}+p^{-2}$.

With cohomological shifts, a lisse sheaf on a smooth variety of
dimension $d$, shifted by $[d]$, is perverse. The intermediate extension
of $L[d]$ from a smooth dense open subset is denoted
$\operatorname{IC}(L)$. A perverse sheaf has \emph{full support}
when its support is the whole ambient variety. A geometric simple
constituent means a simple constituent after extending the constant
field to $k$.

For nonzero $A,B$ in the present statement,

\begin{equation}
 C_p(A,B,0)=p1_{A=B}-\kappa_p.\label{eq:expanded_zero_correlation}
\end{equation}
\end{lemma}
\begin{proof}
The raw sum $C_p$ here is $\mathcal C_p$ in
Lemma~\ref{lem:scf:zero}, with the same conjugation and $p^{-1}$
normalization. Substitution of the common normalization gives Eq.~\eqref{eq:expanded_zero_correlation}.
\end{proof}

Restriction to a ray translates the two-variable support question into a one-variable transform.

\begin{lemma}[Compatibility with a ray]
\label{lem:expanded_ray_compatibility}
\label{def:app_c_ray}
Let $z$ be transcendental over $k$, and work after extension to
$K:=\overline{k(z)}$. Define
\begin{equation*}
 i_z(t):=(t,zt),\qquad
 \pi_z(h,j):=h+zj.
\end{equation*}

For a constructible complex $A$ on $\mathbb A^2_K$, the formalism
in Lemma~\ref{lem:tools_sheaf_formalism}\ref{itm:tool_sheaf_operations} and Eq.~\eqref{eq:expanded_fourier_definition} give
\begin{equation}
 i_z^*\operatorname{FT}_2(A)
 \simeq
 \operatorname{FT}_1(R\pi_{z!}A)[1].\label{eq:expanded_ray_compatibility}
\end{equation}
\end{lemma}
\begin{proof}
Base change for the compact pushforward in the transform restricts
the Fourier coordinate to $(t,zt)$. The kernel becomes
\begin{equation*}
 \mathcal L_\psi(ht+jzt)=\mathcal L_\psi(t\pi_z(h,j)).
\end{equation*}
First push forward in $(h,j)$ through $\pi_z$, retaining $t$ as a
parameter. The projection formula moves the displayed kernel outside
that pushforward. Composition of compact pushforwards now identifies
the resulting complex with the one-variable Fourier formula applied
to $R\pi_{z!}A$. The plane formula has shift $[2]$, whereas the
line formula has shift $[1]$. Their difference is the additional
$[1]$ in~Eq.~\eqref{eq:expanded_ray_compatibility}.
The base change and projection formula used here are those of Lemma~\ref{lem:tools_sheaf_formalism}\ref{itm:tool_sheaf_operations}.
\end{proof}

Translation and inclusion of a line give explicit operations on the Fourier side.

\begin{lemma}[Translation and line inclusion for the Fourier transform]
\label{lem:app_c_linear_fourier}
With $\tau_u(x):=x+u$ and $\iota_v(s):=sv$ for $v\ne0$, the transforms satisfy

\begin{equation}
 \operatorname{FT}_d(\tau_{u*}A)
 \simeq\mathcal L_\psi(u\cdot\xi)
 \otimes\operatorname{FT}_d(A).\label{eq:expanded_translation}
\end{equation}

\begin{equation}
 \operatorname{FT}_2(\iota_{v*}B)
 \simeq (v\cdot\xi)^*\operatorname{FT}_1(B)[1].\label{eq:expanded_line_compatibility}
\end{equation}
\end{lemma}
\begin{proof}
For Eq.~\eqref{eq:expanded_translation}, substitute $x=y+u$ in Eq.~\eqref{eq:expanded_fourier_definition}. The character splits as the product of the original kernel with $\mathcal L_\psi(u\cdot\xi)$, which pulls out of the compact pushforward. For Eq.~\eqref{eq:expanded_line_compatibility}, restrict the kernel to $sv$. It becomes $\mathcal L_\psi(s(v\cdot\xi))$. Base change gives the pullback along $\xi\mapsto v\cdot\xi$, and the difference between the ambient shifts $[2]$ and $[1]$ supplies the indicated shift.
\end{proof}

\subsection{Generic projection and radial tameness}

A nonlinear curve of bounded degree has a projection with a nonzero tame critical value.

\begin{lemma}[A nonzero tame critical value]
\label{lem:expanded_projection}
Let $Z\subset\mathbb A^2_k$ be an irreducible curve of degree
$2\le D<p$. Let $U$ be any nonempty smooth open of $Z$.
After extension to $K=\overline{k(z)}$, the map
$\pi_z:Z_K\to\mathbb A^1_K$ is finite and separable of degree $D$.
It has a ramification point in $U_K$ with nonzero image and
ramification index $e$ satisfying $2\le e\le D<p$.
\end{lemma}
\begin{proof}
Choose an irreducible equation $f(h,j)=0$ of total degree $D$.
After putting $h:=y-zj$, the coefficient of $j^D$ is
$f_D(-z,1)$, where $f_D$ is the highest homogeneous part of $f$.
It is nonzero because $z$ is transcendental and $f_D\ne0$.
Dividing by this constant makes the equation monic in $j$.
Consequently $j$ is integral over $k(z)[y]$, and the projection is
finite. Irreducibility and the linear coordinate change show that
the function-field degree is $D$. Its inseparable degree is a power
of $p$ dividing $D$, so it is one. Every ramification index is at
most $D$ and is therefore prime to $p$.

On the smooth locus, the Gauss map records the gradient direction
$[f_h:f_j]$. It is nonconstant. Indeed, if it were constant, some
fixed nonzero directional derivative of $f$ would vanish on $Z$.
Its degree is at most $D-1$, so divisibility by the irreducible
$f$ forces the derivative to vanish as a polynomial. Make a linear
coordinate change so that this derivative is $\partial/\partial y$.
Since all polynomial degrees are below $p$, its vanishing says that
the transformed $f$ is independent of $y$. An irreducible polynomial
in one variable over the algebraically closed field $k$ is linear,
contrary to $D\ge2$. A nonconstant map from a curve to the line of
directions is dominant.

Define $H:=hf_h+jf_j$. This polynomial does not vanish identically on
$Z$. Otherwise $f\mid H$ and the degree bound gives $H=cf$ for
some $c\in k$. Writing $f=\sum_{d=0}^D f_d$ in homogeneous parts
gives $(d-c)f_d=0$ for each $d$. The integers $0,\ldots,D$ are
distinct in $k$, so at most one homogeneous part survives.
An irreducible homogeneous polynomial in two variables over $k$
has degree one, again a contradiction. Also $f_h$ is not identically
zero on $Z$: otherwise the same derivative argument would make
$f$ an irreducible polynomial in $j$ alone.

Remove from $U$ the finitely many zeros of $H$ and $f_h$.
Dominance of the Gauss map is unchanged. Over $K$ choose a point
in this remaining open with $f_j/f_h=z$. Along the curve,
$\d h=-(f_j/f_h)\,\d j$, so the differential of $h+zj$ vanishes at
that point. The separable projection is therefore ramified there.
Its value is
\begin{equation*}
 h+zj=\frac{hf_h+jf_j}{f_h}=\frac H{f_h}\ne0.
\end{equation*}
Its index $e\ge2$ is prime to $p$ by the first paragraph.
\end{proof}

At a tame ramification point we identify which local characters survive the finite pushforward.

\begin{lemma}[The surviving local block]
\label{lem:expanded_local_block}
Let $\pi:Z\to\mathbb A^1_K$ be finite and separable, and let
$L$ be a nonzero lisse sheaf near a smooth point $P\in Z$.
Suppose $P$ lies above $a$ with tame ramification index $e\ge2$.
The generic local representation of $R\pi_*\operatorname{IC}_Z(L)$
at $a$ contains every nontrivial character of the cyclic tame
quotient of order $e$, with multiplicity $\operatorname{rank}L$.
Those characters are actual local blocks of the middle extension;
their presence is not an alternating-cohomology cancellation.
\end{lemma}
\begin{proof}
Use the normalization of $Z$, which changes nothing near $P$.
In a strictly henselian neighborhood the residue field is algebraically
closed. The lisse sheaf at $P$ has trivial local inertia. The finite
tame extension of local traits at $P$ thus induces the trivial
representation from the index-$e$ inertia subgroup. This is the
permutation representation on $e$ cosets, repeated
$\operatorname{rank}L$ times. Over the characteristic-zero algebraic
coefficient field, it is the sum of the $e$ distinct characters of
that cyclic quotient. Fibers above the other points over $a$ give
direct summands, so they cannot subtract these characters.

For completeness, the middle-extension description is compatible
with this finite pushforward. By Lemma~\ref{lem:tools_sheaf_formalism}\ref{itm:tool_sheaf_operations}, on a normalized curve the
intersection complex is an ordinary middle-extension sheaf shifted
by $[1]$. Finite pushforward has no higher ordinary direct image.
Its stalk over $a$ is the sum of the source stalks, hence the sum
of the invariant spaces at all points over $a$. Taking invariants
in the induced generic representation gives the same space.
It follows that the pushforward is the middle extension of its
generic representation, shifted by $[1]$. A nontrivial character
in the permutation representation has zero invariant space.
For that character the middle-extension stalk and the zero-extension
stalk are both zero. Thus its nonzero local Fourier contribution
in Lemma~\ref{lem:tools_local_fourier}\ref{itm:tool_stationary_phase} survives in the actual object.
\end{proof}

These local restrictions force a possible curve support into a line through the origin.

\begin{lemma}[Reduction of a curve support to an origin line]
\label{prop:expanded_curve_line}
Work under Lemma~\ref{lem:tools_sheaf_formalism}\ref{itm:tool_sheaf_operations}--\ref{itm:tool_perverse_fourier} and Lemma~\ref{lem:tools_local_fourier}\ref{itm:tool_stationary_phase}. Let $Q$ be a geometrically simple full-support
perverse sheaf on $\mathbb A^2_k$. Suppose its generic lisse sheaf
is tame at infinity on $(t,zt)$ after extension to $K$.
If $\operatorname{FT}_2(Q)$ is supported on a curve of degree
less than $p$, its support is a line through the origin.
On a dense open the generic lisse sheaf of $Q$ then has the form
$J(ar_1+br_2)$, for $(a,b)\ne(0,0)$ and a nonzero one-variable
lisse sheaf $J$ over $k$.
\end{lemma}
\begin{proof}
Fourier equivalence preserves simplicity, so the transform is
$i_{Z*}\operatorname{IC}_Z(L)$ for an irreducible curve $Z$ and
a nonzero irreducible local system on a smooth open of $Z$.
If $Z$ is nonlinear, apply Lemma~\ref{lem:expanded_projection}
with that lisse open. Lemma~\ref{lem:expanded_local_block} gives
a nontrivial tame block at a nonzero critical value $a$ of
$R\pi_{z!}\operatorname{IC}_Z(L)$; the map is finite, so
$R\pi_{z!}=R\pi_{z*}$.

By Lemma~\ref{lem:tools_local_fourier}\ref{itm:tool_stationary_phase}, its Fourier transform has a nonzero local block at infinity
of the form $V\otimes\mathcal L_\psi(\pm at)$ with $V$ tame.
It has slope one since $a\ne0$. The stationary-phase decomposition
is a direct sum, so other critical values do not cancel it.
Lemma~\ref{lem:expanded_ray_compatibility} identifies this with a
block in the radial restriction of the plane double transform.
By~Eq.~\eqref{eq:expanded_fourier_inversion}, that double transform
recovers $Q$ up to reflection and Tate twist. Neither operation
removes a nonzero slope. This contradicts the assumed radial
tameness of $Q$.

It remains to consider an affine line $Z=u+kv$, $v\ne0$.
Eq.~\eqref{eq:expanded_translation} and Eq.~\eqref{eq:expanded_line_compatibility}
and Fourier inversion in Lemma~\ref{lem:tools_sheaf_formalism}\ref{itm:tool_perverse_fourier} show that on a dense open the sheaf of $Q$
is
\begin{equation}
 \mathcal L_\psi(\varepsilon u\cdot r)\otimes J(v\cdot r),
 \qquad \varepsilon\in\{1,-1\},\label{eq:expanded_affine_line}
\end{equation}
up to a Tate twist. Here $J$ is defined over $k$ and has nonzero
generic rank: if the one-variable inverse transform had only
punctual support, its pullback would not give full support on the
plane.

On the ray, change coordinate from $t$ to $X:=(v_1+zv_2)t$.
Radial tameness says that
\begin{equation*}
 J(X)\otimes\mathcal L_\psi(c(z)X)\text{ is tame at infinity},
 \qquad c(z):=\varepsilon\frac{u_1+zu_2}{v_1+zv_2}.
\end{equation*}
A nonzero local representation can be made tame by at most one
linear additive twist. Indeed, if two distinct coefficients worked,
their quotient would tensor a nonzero tame representation with a
nontrivial slope-one character, producing slope one.
Apply the automorphism $z\mapsto z+1$ of $k(z)$, extended to $K$.
It fixes $J$, which is defined over $k$. Uniqueness gives
$c(z+1)=c(z)$. Multiplying denominators shows
$u_2v_1-u_1v_2=0$. Thus $u$ is parallel to $v$, and $Z$ passes
through zero. Its translation factor in~Eq.~\eqref{eq:expanded_affine_line}
can then be absorbed into $J$, proving the assertion.

The inequality $\deg Z<p$ is used twice: to prevent inseparability
of the projection and to prevent derivative-zero phenomena in the
Gauss and Euler arguments. The lemma makes no assertion for
curves of arbitrary degree in characteristic $p$.

\end{proof}

\subsection{The angular calculation and why no phase cancels}

Along a generic ray we can compare the characters attached to individual rectangle corners.

\begin{lemma}[The characters on a generic ray]
\label{lem:app_c_ray_characters}
Take nonzero $\alpha,m_1,m_2,n_1,n_2\in k$, with
$m_1\ne m_2$ and $n_1\ne n_2$. A rectangle corner is a pair
$(i,j)\in\{1,2\}^2$. On the ray $r_1=t,r_2=zt$, its
correlation parameters are
\begin{equation*}
 A(t)=\frac{\alpha z}{m_i t},\qquad
 B(t)=\frac{\alpha}{n_j z^2t},\qquad
 \lambda=\frac{m_i}{n_jz^3}.
\end{equation*}

After $t=T^2$ the complete wild-character list for this corner has phases $\mathcal L_\psi(\beta/T)$ with coefficients

\begin{equation}
 \pm\frac{2\sqrt{\alpha/m_i}}z(\gamma-z)^{3/2},
 \qquad\gamma^3=m_i/n_j.\label{eq:expanded_corner_phase}
\end{equation}
\end{lemma}
\begin{proof}
Apply the actual local identification in Eq.~\eqref{eq:expanded_actual_core_identification} to the corner parameters just displayed. Eq.~\eqref{scg:physical-phases} gives one sign pair for each of the three cube roots of $m_i/n_j$. These six characters exhaust the rank-six core by Lemma~\ref{scg:rank-purity}. The additional tame and unramified factors are trivial on wild inertia.
\end{proof}

Distinct squareclasses prevent the leading angular phases of the chosen corners from cancelling.

\begin{lemma}[Squareclasses and angular noncancellation]
\label{lem:expanded_noncancellation}
Choose a nonempty subset of rectangle corners and one character
from~Eq.~\eqref{eq:expanded_corner_phase} at each chosen corner.
Allow either sign at each corner, also covering conjugate-dual
factors. Their sum has the form
\begin{equation}
 \beta(z)=\frac1z\sum_{\gamma\in\Gamma}
 c_\gamma(\gamma-z)^{3/2},
 \qquad \Gamma\ne\varnothing,\quad c_\gamma\in k^\times,\label{eq:expanded_grouped_phase}
\end{equation}
where the elements of $\Gamma$ are distinct and nonzero.
It never vanishes. Moreover, for all $(a,b)\ne(0,0)$ and
$c\in k^\times$,
\begin{equation}
 \beta(z)^2\ne\frac{c^2}{a+bz}.\label{eq:expanded_angular_obstruction}
\end{equation}
\end{lemma}
\begin{proof}
A branch $\gamma$ shared by two corners satisfies equality of
their ratios $m_i/n_j$. Two corners in the same row or column
therefore cannot share a branch. A shared branch can occur only
at two opposite corners. The squares of their signed amplitudes
are $4\alpha/m_1$ and $4\alpha/m_2$. If these amplitudes canceled,
their squares would agree, forcing $m_1=m_2$. Consequently every
grouped coefficient in~Eq.~\eqref{eq:expanded_grouped_phase} is nonzero.

In $k(z)^\times/k(z)^{\times2}$, the squareclasses of the distinct
linear polynomials $\gamma-z$ are independent: valuation at
$z=\gamma$ is odd for that factor and zero for every other factor.
Adjoining their square roots thus gives a multiquadratic extension
whose Galois group changes their signs independently. The summands
in~Eq.~\eqref{eq:expanded_grouped_phase} lie in distinct character
spaces over $k(z)$, so their nonzero sum cannot vanish.

If $|\Gamma|\ge2$, expanding $\beta^2$ gives, for each unordered
pair $\gamma\ne\gamma'$, the nonzero cross term
\begin{equation*}
 \frac{2c_\gamma c_{\gamma'}}{z^2}
 (\gamma-z)(\gamma'-z)
 \sqrt{(\gamma-z)(\gamma'-z)}.
\end{equation*}
Independence of the squareclasses makes these pair-character spaces
distinct from one another and from the trivial space. No cross
term can cancel another. Hence $\beta^2\notin k(z)$, whereas the
right side of~Eq.~\eqref{eq:expanded_angular_obstruction} is rational.
If $|\Gamma|=1$, then
\begin{equation*}
 \beta^2=c_\gamma^2(\gamma-z)^3/z^2.
\end{equation*}
It has a zero of order three at the nonzero finite point
$z=\gamma$. A nonzero constant divided by a linear polynomial
has no finite zero. This also proves the inequality.
\end{proof}

\subsection{From the origin line to the finite exceptional set}

We use the angular phases to exclude dependence on a single linear form.

\begin{lemma}[No pullback from one linear form]
\label{prop:expanded_no_origin_line}

Assume the core sheaves and all their nonempty
rectangle subproducts are realized on a common dense open of the
plane, and that the local identifications giving
Eq.~\eqref{eq:expanded_corner_phase} hold on every constant ray
outside the finite degeneracy set as well as on the generic ray.

No nonzero lisse constituent of a nonempty rectangle core subproduct
is, on a dense open, a pullback $J(ar_1+br_2)$ for
$(a,b)\ne(0,0)$ and a one-variable sheaf $J$ over $k$.
Consequently no full-support simple constituent of its intermediate
extension can have Fourier support on an origin line.
\end{lemma}
\begin{proof}

This last assertion follows by applying Lemma~\ref{lem:tools_local_fourier}\ref{itm:tool_cubic_transform} through the actual-family comparison in Lemma~\ref{scg:canonical-core} to each fixed
nondegenerate ratio; it is not a conclusion obtained from a generic
slope alone.

Suppose such a pullback exists. A lisse constituent is a subquotient;
inverse image of local systems is exact, so its local wild characters
are a nonempty sublist of those in the full representation.
By Lemma~\ref{lem:expanded_noncancellation}, all members of the
full list are nonzero pole-one characters after $t=T^2$.

Choose $z_0\in k$ with $a+bz_0\ne0$, avoiding zero, the cubic
branch directions, directions whose entire line misses the dense
open of the claimed identification, and zeros or poles of the
finitely many algebraic phase functions. There are only finitely
many excluded values. For the last assertion, each nonzero algebraic
function lives on a finite cover of the direction line; its zeros
and poles are finite sets, whose images are finite. The field $k$
is infinite, so this choice is possible.

On this constant ray the constituent has nonzero rank. Pick
$u_0\in k^\times$ with $u_0^2=a+bz_0$ and define $Y:=u_0T$.
The pulled-back sheaf is $J(Y^2)$. Its wild characters are therefore
\begin{equation*}
 \mathcal L_\psi(c_j/Y),\qquad
 c_j:=u_0\beta_j(z_0)\in k^\times,
\end{equation*}
for a nonempty sublist. This identifies actual coefficients of the
fixed one-variable local representation of $J(Y^2)$.

Return to the generic direction and choose $u(z)$ in
$\overline{k(z)}$ with $u(z)^2=a+bz$. The same fixed
representation, after constant-field extension and $Y=u(z)T$,
has coefficients $c_j/u(z)$ in front of $T^{-1}$.
Matching any one of these with the nonempty generic sublist gives
$\beta(z)=c_j/u(z)$, hence
$\beta(z)^2=c_j^2/(a+bz)$.

There is no coefficient ambiguity from Artin--Schreier equivalence.
If $g\in\overline{k(z)}((T))$ has a pole of order $r>0$,
then $g^p-g$ has pole order $pr$; it cannot equal a nonzero
multiple of $T^{-1}$. Equality on wild inertia gives the same
conclusion: an Artin--Schreier character has $p$-power order,
whereas tame inertia has no nontrivial quotient of order $p$.
Thus the coefficient equality is necessary. It contradicts
Eq.~\eqref{eq:expanded_angular_obstruction}.

If a simple full-support constituent had origin-line Fourier
support, Lemma~\ref{prop:expanded_curve_line}, or directly
Eq.~\eqref{eq:expanded_line_compatibility} and inversion, would give
exactly such a pullback. This proves the final assertion.
\end{proof}

Excluding curve support leaves only finitely many exceptional Fourier frequencies for each subproduct.

\begin{lemma}[Finite Fourier exceptional set]
\label{prop:expanded_finite_exception}

Suppose $\mathcal G$ is a pure lisse nonempty subproduct
of $w\in\{1,2,3,4\}$ weight-one corner cores on a common
affine open $U\subset\mathbb A^2_{\mathbb F_p}$. Define
$P:=j_{!*}(\mathcal G[2])$. Assume the local phase realization above,
and assume the cores are tame at infinity on the generic ray.

Assume the hypotheses of Definition~\ref{def:app_c_foundations} and the stated core realization.
There are constants $C,D_0,p_0$, independent of the nonzero
residue parameters, such that when rows and columns are distinct
and $p>p_0$, a Frobenius-stable geometric set $Z$ of at most
$D_0$ points satisfies
\begin{equation}
 |t_{\operatorname{FT}_2(P)}(\xi)|
 \le C p^{(w+2)/2}
   +C p^{(w+3)/2}1_Z(\xi).\label{eq:expanded_finite_trace_bound}
\end{equation}
\end{lemma}
\begin{proof}

Generic radial tameness follows from Lemma~\ref{lem:tools_local_fourier}\ref{itm:tool_stationary_phase} for the actual one-variable correlation:
its pre-Fourier sheaf is tame at zero, lisse elsewhere on the finite
punctured line, and has infinity slopes at most $1/3$.
There is no infinity-to-infinity contribution, and the sole finite
contribution occurs at zero and is tame. Tensor products, duals and
subquotients preserve tameness.

First use Lemma~\ref{lem:tools_sheaf_complexity} to bound the degrees of supports of all simple
Fourier constituents by a constant $D_1$, uniformly in the parameters
and characteristic. Choose $p_0>\max\{3,D_1\}$.
This order of quantifiers is essential.

A punctual Fourier constituent would, by Lemma~\ref{lem:tools_sheaf_formalism}\ref{itm:tool_perverse_fourier}, give a linear
Artin--Schreier constituent of the original sheaf. Such a sheaf
restricts to $\mathcal L_\psi((a+bz)t)$ on the generic ray and
is unramified at $t=0$, including when $(a,b)=(0,0)$.
The exhaustive list in~Eq.~\eqref{eq:expanded_grouped_phase} has no
trivial wild character, so this is impossible. A curve-supported
constituent is reduced by Lemma~\ref{prop:expanded_curve_line}
to an origin line, and Lemma~\ref{prop:expanded_no_origin_line}
rules that out. All Fourier constituents therefore have full support.

By Lemma~\ref{lem:tools_sheaf_formalism}\ref{itm:tool_perverse_fourier} and~\ref{itm:tool_perverse_weights}, $P$ is pure perverse of weight $w+2$, its transform is
pure perverse of weight $w+4$, and geometric semisimplicity expresses
the latter as a sum of full-support intermediate extensions.
Eq.~\eqref{eq:expanded_strict_support} leaves ordinary
cohomology only in degrees $-2,-1$, with degree $-1$ supported
on a finite set. The corresponding stalk weights are at most
$w+2$ and $w+3$. Uniform stalk-dimension bounds give the two
powers of $p$ in~Eq.~\eqref{eq:expanded_finite_trace_bound}.
Apply Lemma~\ref{lem:tools_sheaf_complexity} to the ordinary degree-$-1$ cohomology to bound its
support degree; for a reduced zero-dimensional geometric set this
degree is its cardinality. Its support is Frobenius-stable because
the entire cohomology sheaf is arithmetic. No individual geometric
constituent requires its own Frobenius lift.
\end{proof}

We restore the boundary terms and distinguish repeated indices to recover the raw four-cycle bound.

\begin{lemma}[Boundary terms and repeated indices in the raw four-cycle]
\label{lem:app_c_raw_boundary}
Under the hypotheses of Theorem~\ref{thm:app_c_raw_four_cycle}, the boundary correction for a subproduct of $w$ cores has Fourier sum $O(p^{(w+2)/2})$. For distinct indices, the empty term and restoring the omitted torus points each cost $O(p^3)$. With a repeated index the raw sum satisfies $O(p^3)+O(p^{7/2})1_E+O(p^4)1_{\xi=0}$ for an algebraic set $E$ of bounded degree.
\end{lemma}
\begin{proof}
The
complement of $U$ has bounded degree, hence $O(p)$ rational points.
The weight bound in Lemma~\ref{lem:tools_sheaf_formalism}\ref{itm:tool_perverse_weights} applied to $P$ gives boundary size
$O(p^{w/2})$ at ordinary degree $-2$ and size
$O(p^{(w+1)/2})$ at the uniformly finitely many possible
degree-$-1$ points. Therefore
\begin{equation}
 \sum_{x\notin U(\mathbb F_p)}|t_P(x)|
 =O(p^{(w+2)/2}).\label{eq:expanded_boundary_total}
\end{equation}
A Fourier transform of this boundary correction is bounded by the
same absolute sum. For the raw correlation write
$C_p=\mathcal C_p-\kappa_p$, where
$\kappa_p=1+p^{-1}+p^{-2}$ and $\mathcal C_p$ is the pure core
trace. Expanding the four factors gives fifteen nonempty core
subproducts and one empty term. Applying
Eq.~\eqref{eq:expanded_finite_trace_bound} and Eq.~\eqref{eq:expanded_boundary_total}
to each nonempty term yields $O(p^3)$ away from a bounded union
of finite exceptional sets and $O(p^{7/2})$ on that union.
The empty term is a bounded multiple of $1_U$; its transform is
$p^2 1_{\xi=0}+O(p)$ and fits the $O(p^3)$ allowance.
Finally, restoring the omitted torus points costs $O(p^3)$ because
each raw four-product is $O(p^2)$ there and there are $O(p)$
such points. This proves the finite-exception branch for the actual
raw product, assuming the stated pure-core trace and entry bound.

If rows or columns coincide, the angular noncancellation lemma need
not apply. Radial tameness still excludes nonconstant linear
Artin--Schreier constituents, so a punctual Fourier constituent may
occur only at zero. Curve constituents must then be retained.
The weight and complexity arguments give the separate envelope
$O(p^3)+O(p^{7/2})1_E+O(p^4)1_{\xi=0}$ with $E$ of bounded
degree. Replacing this branch by the distinct-index branch would
be an error.
\end{proof}

%% file: 92_proof_b.tex
\section{Harmonic measure and arithmetic transfer for the sieve pairings}
\label{arc:section}
\label{scp:section}
\label{sch:section}
\label{mmc:section}
\label{scs:section}

Theorem~\ref{arc:seven} gives the limits of the seven sieve pairings under the stated arithmetic hypotheses. We construct the harmonic measure and its erased-coordinate arrays, then evaluate the mean deficit of the five-prime minorant in Section~\ref{mmc:rational-section}. The final subsections treat the exceptional square and justify the passage from finite bands to the hereditary support.

\subsection{Main result}

We identify the arithmetic inputs needed for each of the seven limits after the detected coordinate is erased.

\begin{theorem}[All seven pairings from the precise arithmetic inputs]
\label{arc:seven}
Use the normalization and fixed sieve parameters of Lemma~\ref{def:canonical_transfer_data}. Fix one permitted bounded outer profile $U$, one detected coordinate,
and the retained profiles $V:=E_iU$, $V_0:=1_{L_0}V$,
$H:=\alpha1_{L_1\setminus L_0}V$, and $V_C:=1_CV$, with fixed
$\alpha\ge0$ and $L_0\subseteq L_1\subseteq C$.
Assume the prime and minorant means have coefficients $1$ and
$1-\kappa$, respectively, and both sequences are supported on
integers with no prime factor at most $Y$.  Assume coherent
distribution, with the full $W$, for every compatible coefficient
pair of the actual products required below: prime distribution for
$AB_0$, $B_0^2$, $B_0B_H$, $B_H^2$, and both prime and minorant
distribution for $B_CB_H$, $B_H^2$; assume minorant distribution for
$AB_H$.  Each distribution estimate must cover the full Cartesian product
after exact deletion of the detected coordinate.  Then all seven limits in Definition~\ref{def:retained-sieve-pairings} hold.
\end{theorem}
\begin{proof}
On either rough support the detected coefficient divisor is exactly
one, so $A$ equals the retained sum of the exact erased outer array.
Its harmonic profile is $V$ by Lemma~\ref{sch:closure}; its uniform bound follows
from Lemma~\ref{arc:coefficients}.  Write $b_x:=1_{\mathbb P}-\varrho_x$.
Where both input distribution estimates hold, the discrepancy for
$b_x$ is their difference and its mean coefficient is $\kappa$.
For each of these discrepancies, Lemma~\ref{arc:full-W} permits a joint
mask. To identify the main term, apply Lemma~\ref{arc:prime-Gram} to
the full Cartesian product for that pairing, as required by the coverage
hypothesis. With the stated means, Lemma~\ref{arc:bilinear} therefore
gives, in the order of Definition~\ref{def:retained-sieve-pairings},
\begin{equation*}
 \langle V,V_0\rangle,\quad \|V_0\|^2,\quad
 \langle V_0,H\rangle,\quad \|H\|^2,\quad
 (1-\kappa)\langle V,H\rangle,\quad
 \kappa\langle V_C,H\rangle,\quad \kappa\|H\|^2.
\end{equation*}
The first inner product is $\|V_0\|^2$, the third is zero, and
$\langle V_C,H\rangle=\langle V,H\rangle$ because
$\operatorname{supp}H\subseteq L_1\subseteq C$.
This gives the seven limits with the same $\kappa$. Only the listed
products enter, so the argument requires no $C\times C$ distribution
estimate. Applying the theorem to the proposed Buchstab/Harman decomposition of the literal minorant requires the decomposition identity, Type~II estimates for the eligible pairs, and coverage of the source domains.
\end{proof}

\subsection{Canonical coefficients and coherent transfer}

Passing from the ordinary square to the prime square changes the scale of the harmonic normalization.

\begin{lemma}[Relation between the two normalizations]
\label{lem:canonical_transfer_normalization}
\label{def:canonical_transfer_data}
Fix $k\ge2$ distinct shifts $h_1,\ldots,h_k$, a detected index $i$, and define
$d:=k-1$.  Fix $\rho,\zeta,S>0$, define $R:=x^\rho$, and use
\begin{equation*}
 W:=\prod_{p\le w}p,\qquad w\longrightarrow\infty,
 \qquad 2\le w\le\log\log x,
 \qquad B_R:=\frac{\varphi(W)}W\log R.
\end{equation*}
Choose $b_0$ with $(b_0+h_j,W)=1$ for every $j$.
Define $Y:=R^\zeta$ and
$\mathcal P:=\{p:w<p\le Y\}$.  A root has squarefree product,
all of whose primes belong to $\mathcal P$.  All arrays below are zero
outside such roots and have total root product at most $R^S$.
All constants, profiles, and linear combinations are fixed before
$x\to\infty$.  There is no assertion uniform over a varying profile.
For the fixed trial take $\rho:=\rho_*$; its two normalizations are
\begin{equation*}
 \mathfrak C_x:=\frac{x}{W}B_R^{-k},\qquad
 \mathfrak P_x:=\frac{x}{\varphi(W)\log x}B_R^{-(k-1)}.
\end{equation*}

For an $m$-coordinate array $y$, write
\begin{equation*}
 \lambda_{\mathbf e}(y)
 :=B_R^{-m}(\prod_{j=1}^m\mu(e_j)e_j)
   \sum_{e_j\mid r_j\ (1\le j\le m)}
   \frac{y_{\mathbf r}}{\prod_j\varphi(r_j)}.
\end{equation*}
For retained arrays $m=d$, the associated sum is denoted $B_y(n)$,
with divisor conditions $e_j\mid n+h_j$ for $j\ne i$.

In the present statement, every prime dividing a nonzero shift difference belongs to $W$ for all sufficiently large $x$, and $\mathfrak P_x=\rho\mathfrak C_x$.
\end{lemma}
\begin{proof}
The first assertion follows from Lemma~\ref{spw:presieve} applied to the finitely many prime divisors of the fixed nonzero differences. Substituting $B_R=(\varphi(W)/W)\log R$ gives
\begin{equation*}
 \frac{\mathfrak P_x}{\mathfrak C_x}=\frac{WB_R}{\varphi(W)\log x}
 =\frac{\log R}{\log x}=\rho .
\end{equation*}
\end{proof}

The divisor expansion requires uniform coefficient bounds for the actual retained arrays.

\begin{lemma}[Bounds for the actual canonical coefficients]
\label{arc:coefficients}
If $\sup_{\mathbf r}|y_{\mathbf r}|\le C_y$ uniformly in $x$, then
\begin{equation*}
 |\lambda_{\mathbf e}(y)|
 \ll_{m,\rho,\zeta,S} C_y\frac{E}{\varphi(E)}
 \ll C_y\log x,\qquad E:=\prod_j e_j,
\end{equation*}
whenever the coefficient is nonzero.  An exact erasure of a uniformly
bounded outer array is again uniformly bounded.  Consequently these
bounds apply to every fixed finite combination of sampled bounded
profiles and their exact erased arrays used in the retained pairings.
For fixed shifts, the corresponding sieve sums obey
$|B_y(n)|\ll_\epsilon x^\epsilon$ uniformly for $n\asymp x$.
\end{lemma}
\begin{proof}
The elementary Mertens product in Lemma~\ref{sch:mertens} gives
\begin{equation*}
 A_R:=\prod_{p\in\mathcal P}(1-1/p)^{-1}\ll_{\rho,\zeta} B_R.
\end{equation*}
For a nonzero coefficient, $E$ is squarefree.  The primes of $E$
are forced into their prescribed root coordinates.  Every other prime
may be absent or assigned to one of the $m$ coordinates.  Dropping
the total-support restriction and taking absolute values therefore gives
\begin{equation*}
 |\lambda_{\mathbf e}(y)|
 \le C_y B_R^{-m}\frac{E}{\varphi(E)}
       \prod_{\substack{p\in\mathcal P\\p\nmid E}}
       (1+\frac m{p-1})
 \le C_y B_R^{-m}\frac{E}{\varphi(E)} A_R^m.
\end{equation*}
Here $1+m/(p-1)\le(1-1/p)^{-m}$.  Since $E\le R^S$,
the elementary Mertens bound also gives
$E/\varphi(E)\le\prod_{p\le E}(1-1/p)^{-1}\ll\log(2E)\ll\log x$;
the case $E=1$ is immediate.

The exact erasure is
$y^{(i)}_{\widehat{\mathbf r}_i}
=B_R^{-1}\sum_a y_{\mathbf r}/\varphi(a)$, with all original
coprimality and support restrictions included in the zero extension.
Thus $|y^{(i)}|\le C_y A_R/B_R\ll C_y$.
Finally the number of divisor tuples contributing to $B_y(n)$ is at most
$\prod_{j\ne i}\tau(|n+h_j|)$.  Each shift is fixed, so its arguments
are positive and $O(x)$ for large $x$.  The elementary divisor bound
$\tau(N)^C\ll_{C,\epsilon}N^\epsilon$ absorbs this fixed product
and the logarithmic coefficient bound.  For completeness, this divisor
bound follows by writing $N=\prod p^a$: for all sufficiently large
primes, $(a+1)^C\le 2^{Ca}\le p^{\epsilon a}$, while for each of
the finitely many remaining primes
$\sup_{a\ge0}(a+1)^Cp^{-\epsilon a}<\infty$.
\end{proof}

The congruence selected by the growing pre-sieve must be included when transferring coherent discrepancies.

\begin{lemma}[Coherent transfer including the growing pre-sieve]
\label{arc:full-W}
Let $f_x$ be supported in a fixed dilation of $[x,2x]$ and divisor
bounded.  Let $\mathcal Q_x$ be a family of squarefree moduli
$Q\le x^\theta$, for one fixed $\theta<1$, and assume that for every
fixed $A,K>0$,
\begin{equation*}
 \sup_{(a_p)}\sum_{Q\in\mathcal Q_x}
 \tau(Q)^K|\Delta_{f_x}(Q,a(Q))|
 \ll_{A,K}x(\log x)^{-A}.
\end{equation*}
It suffices to assume the unweighted version for every $A$, by Lemma~\ref{thm:logarithmic_pairing_transfer}.
Take two retained coefficient arrays with polynomial logarithmic
supremum bounds.  Suppose every compatible pair in their full
Cartesian product generates a modulus
\begin{equation*}
 Q:=Wq\in\mathcal Q_x,
 \qquad q:=\prod_{j\ne i}[e_j,e'_j].
\end{equation*}
Replacing each expanded progression sum by its coprime mean gives total
error $O_A(x(\log x)^{-A})$ for every fixed $A$.
This remains true after multiplying each summand by a joint mask $\chi$
satisfying
\begin{equation*}
 |\chi(\mathbf e,\mathbf e')|\le1.
\end{equation*}
No factorization of this mask is assumed.
\end{lemma}
\begin{proof}
A compatible pair has pairwise coprime coordinate least common
multiples.  Indeed, a prime in two such coordinates would divide a
nonzero shift difference, hence would belong to $W$, whereas all
coefficient divisors are coprime to $W$.  For an incompatible pair the congruences have no common solution, so its contribution is zero.

In the variable $t:=n+h_i$, the primitive class modulo $Q=Wq$ is
\begin{equation*}
 t\equiv b_0+h_i\pmod W,
 \qquad t\equiv h_i-h_j\pmod{[e_j,e'_j]}\quad(j\ne i).
\end{equation*}
All these classes are primitive.  At primes of $W$ the local alphabet
is the single prescribed class; at a prime outside $W$ it is contained
in $\{h_i-h_j:j\ne i\}$ and has at most $d$ members.

Apply the multiplicity-weighted argument of
Lemma~\ref{lem:multiplicity-weighted-coherent-transfer} to the retained
coordinates. At each prime of $q$, choose a coordinate uniformly from
the $d$ possibilities, then use its residue $h_i-h_j$; repeated
residues receive their coordinate multiplicities. At primes of $W$
the prescribed residue is deterministic. A fixed pair has one of
three membership patterns at each prime of $q$, so grouping by
$(Q,a)$ bounds its total absolute coefficient by
$LN(3d)^{\omega(Q/W)}\pi_Q(a)$, where $\pi_Q$ is this product
probability. The permitted supports and joint mask can only reduce
that bound. Averaging over the coherent residue family gives
\begin{equation*}
 LN\sup_{(a_p)}\sum_{Q\in\mathcal Q_x}
 (3d)^{\omega(Q/W)}|\Delta_{f_x}(Q,a(Q))|.
\end{equation*}
Here $L,N$ bound the two coefficient arrays. A fixed
$K\geq\log_2(3d)$ absorbs the factor into $\tau(Q)^K$.
The arbitrarily strong logarithmic saving absorbs $LN$. Throughout,
$W$ remains part of the analytic modulus $Q$, with its prescribed
primitive residues; no estimate for a stripped modulus is substituted.
\end{proof}

\subsection{The Gram kernel and repeated prime factors}

Expanding the prime-class bilinear form produces a local Gram kernel whose diagonal supplies the limit.

\begin{lemma}[The prime-class Gram kernel and its diagonal limit]
\label{arc:prime-Gram}
For two real uniformly bounded retained arrays $y,z$, define
\begin{equation*}
 \mathcal S_R(y,z):=
 \sum_{\substack{\mathbf e,\mathbf e'\ \mathrm{compatible}}}
 \frac{\lambda_{\mathbf e}(y)\lambda_{\mathbf e'}(z)}
      {\varphi(\prod_{j\ne i}[e_j,e'_j])}.
\end{equation*}
Then
\begin{equation}
 \mathcal S_R(y,z)
 =B_R^{-2d}\sum_{\mathbf r}
   \frac{y_{\mathbf r}z_{\mathbf r}}{\prod_{j\ne i}\varphi(r_j)}
  +O_{d,\rho,\zeta}(\frac{\|y\|_\infty\|z\|_\infty}{w B_R^d}).\label{eq:cartesian_pairing_main_term}
\end{equation}
Eq.~\eqref{eq:cartesian_pairing_main_term} concerns the full Cartesian coefficient pairing.  It
does not replace an arbitrarily masked main term by the same diagonal.
\end{lemma}
\begin{proof}
At a prime $p\in\mathcal P$, a root state is either $0$ (absent)
or one of the $d$ retained coordinates.  Let $t$ be uniform in
$\mathbb F_p^\times$ and define
\begin{equation*}
 U_{p,j}(t):=\frac{1-p1_{t=h_i-h_j}}{p-1},\qquad U_{p,0}:=1.
\end{equation*}
The nonzero residues $h_i-h_j$ are distinct modulo $p$.
The exact local matrix $K_p(j,l):=\E[U_{p,j}U_{p,l}]$ is
\begin{equation*}
 K_p(0,0)=1,\quad K_p(j,0)=K_p(0,j)=-\frac1{(p-1)^2},
\end{equation*}
\begin{equation*}
 K_p(j,j)=\frac{p^2-p-1}{(p-1)^3},\qquad
 K_p(j,l)=-\frac{p+1}{(p-1)^3}\quad(j\ne l,\ j,l\ne0).
\end{equation*}
These formulas follow by expanding the products; in the last case
the two residue indicators cannot both be one.  Thus shared primes
in distinct root coordinates are included with their correct kernel.

The finite contrast expansion of the canonical coefficients, or direct
expansion of these expectations, gives exactly
\begin{equation*}
 \mathcal S_R(y,z)=B_R^{-2d}
 \sum_{\mathbf r,\mathbf s}y_{\mathbf r}z_{\mathbf s}
 \prod_{p\in\mathcal P}K_p(r(p),s(p)).
\end{equation*}
Here a compatible divisor assignment has expectation
$1/\varphi(q)$ and an incompatible assignment has expectation zero.
Define the diagonal matrix $D_p$ by
$D_p(0,0):=1$, $D_p(j,j):=1/(p-1)$, and zero elsewhere.
Its tensor product gives exactly the diagonal sum in the statement.
For the entrywise absolute norm, direct subtraction yields
\begin{equation*}
 \|K_p-D_p\|_1\ll_d p^{-2},\qquad
 \|D_p\|_1=1+\frac d{p-1}.
\end{equation*}
Finite tensor telescoping and $\sum_{p>w}p^{-2}\ll1/w$ give
\begin{equation}
 \|\bigotimes_{p\in\mathcal P}K_p-
             \bigotimes_{p\in\mathcal P}D_p\|_1
 \ll_d \frac1w\prod_{p\in\mathcal P}(1+\frac d{p-1})
 \ll_{d,\rho,\zeta} \frac{B_R^d}{w}.\label{eq:tensor_diagonal_error}
\end{equation}
For the first inequality in Eq.~\eqref{eq:tensor_diagonal_error}, bound each intervening tensor norm by the
product of $\|D_p\|_1+\|K_p-D_p\|_1$; the additional product of
$1+O_d(p^{-2})$ is bounded uniformly.  The last inequality in Eq.~\eqref{eq:tensor_diagonal_error} follows
from $1+d/(p-1)\le(1-1/p)^{-d}$ and $A_R\ll B_R$.
Multiply by $\|y\|_\infty\|z\|_\infty B_R^{-2d}$.
No positivity of either array is used.
\end{proof}

We connect the arithmetic progression sums for two retained arrays to their harmonic bilinear form.

\begin{lemma}[Arithmetic realization of the retained bilinear form]
\label{arc:bilinear}
Define $I_x:=[x,2x)$, and let $f_x$ be a real divisor-bounded sequence
supported in $I_x+h_i$ such that every integer in its support is
coprime to $\prod_{p\le Y}p$.  Suppose
\begin{equation*}
 \sum_t f_x(t)=(c_f+o(1))\frac{x}{\log x}.
\end{equation*}
Let $y,z$ be retained arrays as in Lemma~\ref{arc:prime-Gram}, and
assume the full-modulus coverage and coherent distribution hypotheses
of Lemma~\ref{arc:full-W} for their Cartesian coefficient pairs.
If their harmonic inner product tends to $\langle U,V\rangle$, then
\begin{equation*}
 \frac1{\mathfrak P_x}
 \sum_{\substack{n\in I_x\\n\equiv b_0\ ({\rm mod}\ W)}}
 f_x(n+h_i)B_y(n)B_z(n)
 \longrightarrow c_f\langle U,V\rangle,
 \qquad
 \mathfrak P_x:=\frac{x}{\varphi(W)\log x}B_R^{-d}.
\end{equation*}
The harmonic hypothesis holds for the fixed sampled profiles and
exact erased arrays covered by Lemma~\ref{sch:closure}, by polarization of its
quadratic realization statements.
\end{lemma}
\begin{proof}
Expand the two finite divisor sums.  Incompatible pairs give zero.
For each compatible pair, every support integer of $f_x$ is coprime
to the full modulus $Wq$, since every prime dividing $Wq$ is at most $Y$.
The coprime mean therefore equals the full mean exactly.  Lemma
\ref{arc:full-W} gives
\begin{equation*}
 \sum_{n\in I_x,\ n\equiv b_0\ ({\rm mod}\ W)}
 f_x(n+h_i)B_y(n)B_z(n)
 =\frac{\sum_t f_x(t)}{\varphi(W)}\mathcal S_R(y,z)
   +O_A(x(\log x)^{-A}).
\end{equation*}
The coefficient bounds required there follow from Lemma
\ref{arc:coefficients}.  Substitution of Lemma~\ref{arc:prime-Gram}
and division by $\mathfrak P_x$ gives
\begin{equation*}
 (c_f+o(1))(
 B_R^{-d}\sum_{\mathbf r}
 \frac{y_{\mathbf r}z_{\mathbf r}}{\prod_j\varphi(r_j)}
 +O(1/w))+o(1).
\end{equation*}
To justify the last error, an elementary binomial-coefficient argument
gives $\sum_{p\le u}\log p\le4u$: on dyadic intervals use
$\prod_{n<p\le2n}p\le\binom{2n}{n}\le4^n$ and sum.
Consequently $W\le\exp(4w)\le(\log x)^4$.
Also $B_R\le\rho\log x$, so
$\mathfrak P_x\gg x(\log x)^{-d-5}$.
The arbitrary logarithmic saving is therefore $o(\mathfrak P_x)$.
The claimed limit follows.
\end{proof}

Repeated prime factors must still be negligible after divisor weights and progression sums are included.

\begin{lemma}[Repeated-prime errors with weights and progression sums]
\label{arc:repetitions}
Fix $0<\lambda\le a$ and $\theta>0$.  Let $r_x$ be supported in a
fixed dilation of $[x,2x]$, satisfy
$|r_x(n)|\ll\tau(n)^D(\log x)^D$ for fixed $D$, and vanish unless
$p^2\mid n$ for some prime $x^\lambda<p\le x^a$.
For every fixed $K,\epsilon>0$,
\begin{equation*}
 \sum_{q\le x^\theta}\tau(q)^K
 \max_{(b,q)=1}|\Delta_{r_x}(q,b)|
 \ll_{K,D,\epsilon}x^{1-\lambda+\epsilon}
                         +x^{\theta+a+\epsilon}.
\end{equation*}
This includes every subfamily of moduli containing a growing factor
$W$; no factor is stripped from the modulus.
For any two actual canonical sieve sums with fixed bounded profiles,
including exact erasures, and every fixed $\epsilon>0$, one also has
\begin{equation*}
 \sum_{\substack{n\asymp x\\ n\equiv b_0\ ({\rm mod}\ W)}}
 |r_x(n+h_i)B_y(n)B_z(n)|
 \ll_\epsilon x^{1-\lambda+\epsilon}.
\end{equation*}
The second conclusion does not require $\theta+a<1$.

For the two labelled five-prime errors of Lemma~\ref{lem:hinge-majorant-for-pre-addback-error},
take $a:=41361/100000$ and $\lambda:=8639/50000$. Their repeated-prime
parts, including the eligible-pair and residual restrictions, have
a power-saving progression error whenever $\theta+a<1$. Their contribution
to each retained or outer sieve pairing is $o(\mathfrak P_x)$.
\end{lemma}
\begin{proof}
By the elementary divisor bound, the coefficient majorant is at most
$x^\eta$ for any fixed $\eta>0$ and sufficiently large $x$.
For a fixed $p$, if $p\mid q$, integers divisible by $p^2$ contribute
neither to a primitive progression nor to its coprime main term.
Otherwise CRT gives at most $O(x/(p^2q)+1)$ such integers in a
fixed primitive progression, while their contribution to the coprime
mean is at most $O(x/(p^2\varphi(q)))$.
The same divisor bound, $1/\varphi(q)\le\tau(q)/q$, and
$\sum_{q\le x^\theta}1/q\ll\log x$ show that summing these
estimates costs only $x^{O(\eta)}$ in addition to
\begin{equation*}
 x\sum_{p>x^\lambda}p^{-2}+x^\theta\#\{p\le x^a\}
 \ll x^{1-\lambda}+x^{\theta+a}.
\end{equation*}
Choose $\eta$ sufficiently small in terms of $\epsilon$.
This argument permits signs and arbitrary restrictions of the
repeated-prime family by taking absolute values of its majorant.

For the second assertion, the number of integers $t\asymp x$
divisible by some $p^2$ with $p>x^\lambda$ is at most
$O(x\sum_{m>x^\lambda}m^{-2})=O(x^{1-\lambda})$;
only $p\le O(\sqrt{x})$ can contribute.  The coefficient bound for
$r_x$ and Lemma~\ref{arc:coefficients} make the absolute value of
each weighted summand $O(x^\eta)$ for any fixed $\eta>0$.
Restricting to the pre-sieved residue can only decrease this positive
sum.  Choose $\eta<\epsilon$.

For this application, every prime factor in either five-prime error
exceeds $x^\lambda$, and the number of labellings per integer is bounded.
In the first error the four strictly ordered labels are distinct, so a
repetition involves the fifth label and one of those four primes below
$x^a$. In the second error each prime is at most $x^{8a-3}<x^a$.
Thus each restricted repeated-prime part satisfies the stated support
and coefficient hypotheses. When $\theta+a<1$, choose
$0<\epsilon<\min(\lambda,1-\theta-a)$ in the progression bound.
For the pairings, take $0<\epsilon<\lambda$ in the weighted bound and
use $\mathfrak P_x\gg x(\log x)^{-d-5}$ from the proof of
Lemma~\ref{arc:bilinear}. For outer sums the same estimate uses the
$k$-coordinate bound of Lemma~\ref{arc:coefficients}.
\end{proof}

\subsection{The total mass and its Dickman density}

The Poisson representation gives the density of the total fragment size, including its normalizing constant.

\begin{lemma}[Poisson--Dickman identity with its normalization]
\label{scp:law}
For the process in Lemma~\ref{def:scp_process} and the function in Lemma~\ref{def:scp_dickman}, for every $c>0$ one has
\begin{equation*}
 \operatorname{Law}(T_c)(\d t)
       =\frac{e^{-\gamma_E}}c\rho_D(t/c)\,\d t.
\end{equation*}
In particular the pushforward of the finite configuration measure
$\nu_c:=e^{\gamma_E}c\operatorname{Law}(\Pi_c)$ under total mass
is exactly $\rho_D(t/c)\,\d t$. Moreover
\begin{equation*}
 0\le\rho_D(u)\le1,\qquad
 \int_0^\infty\rho_D(u)\,\d u=e^{\gamma_E}.
\end{equation*}
\end{lemma}
\begin{proof}
By Lemma~\ref{scp:insertion}, the total has a continuous density $f_c$ on $(0,\infty)$. Define $F(t):=\int_0^t f_c(v)\,\d v$. For $0<t<c$,
Eq.~\eqref{scp:renewal} says $tF'(t)=F(t)$; consequently $F(t)/t$
is constant. Thus $f_c=A$ on $(0,c)$ for some $A\ge0$.
For $t>c$, differentiate Eq.~\eqref{scp:renewal} to obtain
$t f_c'(t)=-f_c(t-c)$. Continuity at $c$ and the successive
integral recursion therefore give $f_c(t)=A\rho_D(t/c)$ for
all $t>0$.

For $s>0$, the finite Poisson series and then dominated convergence
give the Laplace transform
\begin{equation*}
 L(s):=\E[e^{-sT_c}]
   =\exp(\int_0^c\frac{e^{-su}-1}{u}\,\d u).
\end{equation*}
Indeed, on $(\varepsilon,c]$ the Poisson count formula yields
the same exponential with lower limit $\varepsilon$, and
$|e^{-su}-1|/u\le s$ near zero. With $y:=sc$,
Lemma~\ref{scp:mertens-constant} implies
\begin{equation*}
 \lim_{s\to\infty}sL(s)=\frac{e^{-\gamma_E}}c.
\end{equation*}
On the other hand, $f_c=A$ on $(0,c)$ implies
\begin{equation*}
 sL(s)=A(1-e^{-sc})+s\int_c^\infty e^{-st}\,\mu_c(\d t),
\end{equation*}
and the final term lies between zero and $s e^{-sc}$. Hence
$A=e^{-\gamma_E}/c>0$, establishing the density and its exact
constant.

Since $f_c$ is a nonnegative density and $A>0$, the function
$\rho_D$ is nonnegative. Its defining differential equation makes
it nonincreasing for $u>1$, so it is at most one. Integrating the
probability density and substituting $u=t/c$ gives the stated
total integral.
\end{proof}

The construction uses infinitely many small fragments, so we first check that their total exists and is positive.

\begin{lemma}[Finiteness and positivity of the total]
\label{lem:scp_total_positive}
\label{def:scp_process}
Fix $c>0$. On each of the disjoint intervals
$(c2^{-m-1},c2^{-m}]$, independently choose a Poisson random number
of points with mean $\log2$, with conditional point density
$1/(u\log2)$. Their union is the Poisson process $\Pi_c$ of
intensity $\d u/u$ on $(0,c]$. Write $T_c:=\sum_{u\in\Pi_c}u$.

The restrictions of $\Pi_c$ to disjoint subintervals of $(0,c]$ are independent Poisson processes and $0<T_c<\infty$ almost surely, with $\E[T_c]=c$.
\end{lemma}

\begin{proof}
On a dyadic interval, conditioning on the Poisson count assigns each point independently to the subintervals with probabilities proportional to their $\d u/u$ masses. Summing the multinomial probabilities over the Poisson count gives independent Poisson counts with these means. Multiply their generating functions over the dyadic intervals and pass to the limit for subintervals reaching zero. For the sum of the fragment sizes, monotone convergence gives $\E[T_c]=\int_0^c u\,\d u/u=c$, which proves finiteness. The probability of no point in $(\varepsilon,c]$ equals $\exp(-\int_\varepsilon^c\d u/u)=\varepsilon/c$. Letting $\varepsilon\downarrow0$ rules out an atom of $T_c$ at zero.
\end{proof}

Inserting one distinguished fragment gives a renewal equation for the distribution of the total.

\begin{lemma}[Occurrence insertion and the renewal identity]
\label{scp:insertion}
For every nonnegative measurable function $G(u,X)$ of a marked size
$u\in(0,c]$ and a residual configuration $X$,
\begin{equation}
 \E[\sum_{u\in\Pi_c}G(u,\Pi_c\setminus\{u\})]
 =\int_0^c\E[G(u,\Pi_c)]\,\frac{\d u}{u}.\label{scp:configuration-insertion}
\end{equation}
The sum counts occurrences; both sides may be infinite.
For every bounded continuous function $g$ on $[0,\infty)$,
\begin{equation*}
 \E[T_c g(T_c)]=\int_0^c\E[g(T_c+u)]\,\d u.
\end{equation*}
Consequently the law $\mu_c$ of $T_c$ is absolutely continuous and
has a density $f_c$ satisfying, for $t>0$,
\begin{equation}
 t f_c(t)=\int_{\max(0,t-c)}^t f_c(v)\,\d v.\label{scp:renewal}
\end{equation}
The density has a continuous representative on $(0,\infty)$.
\end{lemma}
\begin{proof}
Fix $0<\varepsilon<c$ and condition on all points in $(0,\varepsilon]$.
This background is independent of the finite Poisson process in
$(\varepsilon,c]$, whose intensity has mass $\eta:=\log(c/\varepsilon)$.
Its Poisson expansion has terms $e^{-\eta}/n!$ times the product intensity
measure. Designating one of its $n$ occurrences replaces $n/n!$ by
$1/(n-1)!$. After averaging over the unchanged background, the remaining
occurrences form a fresh copy of $\Pi_c$. Thus
\begin{equation*}
 \E[\sum_{\substack{u\in\Pi_c\\u>\varepsilon}}
 G(u,\Pi_c\setminus\{u\})]
 =\int_\varepsilon^c\E[G(u,\Pi_c)]\,\frac{\d u}{u}.
\end{equation*}
Tonelli's theorem justifies the nonnegative Poisson expansion and the
averaging over the background. Letting $\varepsilon\downarrow0$, monotone
convergence proves Eq.~\eqref{scp:configuration-insertion}. Apply this identity
with $G(u,X)=u g(|X|+u)$, where $|X|$ is the sum of the marks in $X$,
to obtain the scalar identity for $g\ge0$.
For general bounded continuous $g$, apply it to the positive and negative
parts of its real and imaginary parts; integrability follows from
$\E[T_c]=c$.

Fubini's theorem now identifies the finite measure $t\mu_c(\d t)$
with the convolution of $\mu_c$ and Lebesgue measure on $(0,c)$:
its density is $\mu_c((\max(0,t-c),t))$ up to irrelevant endpoints.
Equality for bounded continuous tests identifies the measures.
Dividing by $t$ on each interval bounded away from zero proves
absolute continuity there. There is no atom at zero, by Lemma~\ref{lem:scp_total_positive},
so the whole probability law is absolutely continuous. Substitution
of this fact into the convolution gives Eq.~\eqref{scp:renewal} almost
everywhere. Its right side is continuous; division by $t>0$
selects a continuous representative and makes the identity hold
everywhere on $(0,\infty)$.
\end{proof}

The constant in the exponential integral fixes the normalization in the Dickman density.

\begin{lemma}[The exponential integral constant]
\label{scp:mertens-constant}
\label{def:scp_dickman}
Define $\rho_D(u):=1$ for $0\le u\le1$, and extend it successively
to each interval $[n,n+1]$ by
\begin{equation*}
 \rho_D(u):=\rho_D(n)-\int_n^u\frac{\rho_D(v-1)}v\,\d v
 \qquad(n\ge1).
\end{equation*}

Define $H_n:=\sum_{j=1}^n1/j$ and
$\gamma_E:=\lim_{n\to\infty}(H_n-\log n)$. Then
\begin{equation*}
 \lim_{y\to\infty}(\log y+
       \int_0^y\frac{e^{-v}-1}{v}\,\d v)=-\gamma_E.
\end{equation*}
\end{lemma}
\begin{proof}
Integral comparison shows that $H_n-\log n$ is bounded below.
It decreases because $\log(1+1/n)>1/(n+1)$, so its limit exists.
Expanding $[1-(1-t)^n]/t$ as a finite geometric series and
integrating gives
\begin{equation*}
 H_n=\int_0^1\frac{1-(1-t)^n}{t}\,\d t.
\end{equation*}
For $n\ge1$, substitute $v=nt$ and separate at $v=1$:
\begin{equation*}
 \log n-H_n
 =\int_0^1\frac{(1-v/n)^n-1}{v}\,\d v
  +\int_1^n\frac{(1-v/n)^n}{v}\,\d v.
\end{equation*}
The absolute value of the first integrand is at most one, by
Bernoulli's inequality. Extend the second integrand by zero for
$v>n$; it is bounded by $e^{-v}/v$, which is integrable on
$[1,\infty)$. Pointwise convergence and dominated convergence yield
\begin{equation*}
 -\gamma_E=\int_0^1\frac{e^{-v}-1}{v}\,\d v
                  +\int_1^\infty\frac{e^{-v}}v\,\d v.
\end{equation*}
For $y\ge1$, the expression in the lemma equals the first integral
on this last line plus its second integral truncated at $y$.
\end{proof}

Restriction to a smaller cap and integration over one coordinate give the masses needed for cell erasure.

\begin{lemma}[Caps, cells and erasure]
\label{scp:applications}
If $0<a<c$, restriction of $\nu_c$ to configurations with no
fragment above $a$ is exactly $\nu_a$. If
$D(u):=\int_0^u\rho_D(v)\,\d v$, the exact total-mass cell measure is
\begin{equation*}
 \nu_c\{jh\le |X|<(j+1)h\}
 =c(D((j+1)h/c)-D(jh/c)).
\end{equation*}
The total density is at most one, as required in
Lemma~\ref{lem:summed-coordinate-erasure-bound}.
\end{lemma}
\begin{proof}
The chance of no point in $(a,c]$ is
$\exp(-\int_a^c \d u/u)=a/c$; the remaining process has law
$\Pi_a$ independently. Multiplication by $e^{\gamma_E}c$ gives
the first assertion. The second is direct integration of
Lemma~\ref{scp:law}; cell endpoints have measure zero. The
last assertion is the same theorem's bound $\rho_D\le1$.
\end{proof}

\subsection{Realization of the four harmonic prerequisites}

We assemble the harmonic limits needed for transfer on the bounded trial profiles.

\begin{lemma}[Closure of the four harmonic prerequisites]
\label{sch:closure}
Use Eq.~\eqref{sch:W}, $R:=x^{\rho_*}$, and fixed bounded trial profiles
with the prime cap $R^\zeta$, the prescribed total-radius support,
and null discontinuity sets.  Construct the retained arrays by
fixed finite signed combinations of the direct profiles and their
exact erasures.  Then all four prerequisites of Lemma~\ref{def:scs_limiting_inputs} hold.  In particular Lemma~\ref{scs:conditional-transfer} needs no additional prime harmonic theorem
or divisor harmonic theorem for this class of arrays.
\end{lemma}
\begin{proof}
Lemmas~\ref{sch:harmonic-divisor} and~\ref{sch:product-bound} prove Lemma~\ref{def:scs_limiting_inputs}\ref{itm:harmonic_radius} and~\ref{itm:mertens_product}, respectively. Lemma~\ref{sch:pair-limit} proves part~\ref{itm:harmonic_pairs}. For part~\ref{itm:harmonic_arrays}, take
\begin{equation*}
 q(Y):=\rho_*\sum_{j=1}^d|Y_j|,\qquad f(Y):=1/z_j(q(Y))
\end{equation*}
on the supported region $q\le r_c$.  Total mass is a continuous
function in the $\ell^1$ topology.  The safe-radius lemma gives
$z_j(q)\ge z_{min}>0$ there, so this weight has a bounded continuous
extension (replace $q$ by $\min(q,r_c)$ outside that region).
Lemma~\ref{sch:erasure} gives exactly the required weighted
limit and also supplies the fixed array bound in Lemma~\ref{scs:conditional-transfer}.

The band and spline profiles in Section~\ref{scs:approximation}
have the required almost-everywhere continuity.  There are almost
surely no fragments at any fixed positive band endpoint: its
Poisson intensity is zero.  With such endpoints avoided, membership
of the finitely many fragments above the lower band cutoff is
locally stable in the $\ell^1$ topology.  The remaining total is
continuous.  On every fixed zero-band stratum the only remaining
boundaries are the null nonconstant affine boundaries proved in
Lemma~\ref{scs:stratum-density}; satisfied constant constraints
create no discontinuity on that stratum.  This proves the required regularity.  The profiles, their bands, and their smoothing must
still be fixed in the order specified in Lemma~\ref{scs:approximation-proposition}.
\end{proof}

\subsection{The precise pre-sieve and elementary Mertens estimates}
\label{sch:mertens-section}

The harmonic factors at primes beyond the pre-sieve are evaluated using Mertens estimates.

\begin{lemma}[Elementary Mertens estimates]
\label{sch:mertens}
\label{def:sch_primorial}
Fix the shifts once and for all.  For the harmonic estimates here and their application in Section~\ref{scs:limit-inputs}, choose
\begin{equation}
 W(x):=\prod_{p\le w(x)}p,\qquad
 w(x)\longrightarrow\infty,\qquad
 2\le w(x)\le\log\log x,\qquad W:=W(x).\label{sch:W}
\end{equation}
All logarithms are natural. Write $\Lambda(p^a):=\log p$ for $a\ge1$ and $\Lambda(n):=0$ otherwise, and define $\gamma_E:=\lim_{N\to\infty}(\sum_{j=1}^N j^{-1}-\log N)$.

There is a real constant $M$ such that, for $T\ge2$,
\begin{align}
 \sum_{p\le T}\frac{\log p}{p}&=\log T+O(1),\label{sch:log-prime}\\
 \sum_{p\le T}\frac1p&=\log\log T+M+O(1/\log T),\label{sch:prime-harmonic}\\
 \prod_{p\le T}(1-1/p)^{-1}
 &=e^{\gamma_E}\log T(1+O(1/\log T)).\label{sch:mertens-product}
\end{align}
These conclusions require no prime number theorem.
\end{lemma}
\begin{proof}
Define $\psi(T):=\sum_{n\le T}\Lambda(n)$.  Counting the multiples of each
prime power in a factorial gives
\begin{equation*}
 v_p(N!)=\sum_{a\ge1}\lfloor N/p^a\rfloor.
\end{equation*}
Every prime power in $(n,2n]$ contributes one to the corresponding
floor difference for $\binom{2n}{n}$, and all other floor differences
are nonnegative.  Hence
\begin{equation}
 \psi(2n)-\psi(n)\le\log\binom{2n}{n}\le2n\log2.\label{eq:dyadic_chebyshev_bound}
\end{equation}
Sum Eq.~\eqref{eq:dyadic_chebyshev_bound} on powers of two and use monotonicity to obtain
$\psi(T)=O(T)$ for every real $T\ge2$.
The identity $\log m=\sum_{a\mid m}\Lambda(a)$, proved directly by
prime factorization, now gives
\begin{equation*}
 \log(N!)=\sum_{a\le N}\Lambda(a)\lfloor N/a\rfloor
 =N\sum_{a\le N}\frac{\Lambda(a)}a+O(\psi(N)).
\end{equation*}
Integral comparison for $\log t$ gives
$\log(N!)=N\log N-N+O(\log N)$, so
$\sum_{a\le T}\Lambda(a)/a=\log T+O(1)$.
The prime-power terms with exponent at least two have bounded total:
\begin{equation*}
 \sum_p\sum_{j\ge2}\frac{\log p}{p^j}
 \le\sum_{n\ge2}\frac{\log n}{n(n-1)}<\infty.
\end{equation*}
This proves Eq.~\eqref{sch:log-prime}.

Define $A(T):=\sum_{p\le T}(\log p)/p$ and $E(T):=A(T)-\log T$. The first estimate gives $E(T)=O(1)$.
Partial summation, with the distribution function zero below $2$,
gives
\begin{equation*}
 \sum_{p\le T}\frac1p
 =\frac{A(T)}{\log T}+\int_2^T\frac{A(u)}{u\log^2u}\,\d u.
\end{equation*}
The integral of $E(u)/(u\log^2u)$ converges absolutely at infinity,
and its tail and $E(T)/\log T$ are $O(1/\log T)$.  This proves
Eq.~\eqref{sch:prime-harmonic} for a constant $M$.
Consequently
\begin{equation*}
 \log\prod_{p\le T}(1-1/p)^{-1}
 =\log\log T+C+O(1/\log T),
 \quad C:=M+\sum_p\sum_{j\ge2}\frac1{jp^j}.
\end{equation*}
The double sum is absolutely convergent.  We identify $C$ to fix the
normalization used for the fragment law.

For $\epsilon>0$, absolute convergence and unique prime factorization
prove the Euler product
\begin{equation*}
 \log\zeta(1+\epsilon)
 =\sum_p p^{-1-\epsilon}
   +\sum_p\sum_{j\ge2}\frac{p^{-j(1+\epsilon)}}j.
\end{equation*}
Indeed, expand a finite product into its nonnegative geometric series,
then increase the finite prime set; every integer eventually appears.
The logarithmic series is absolutely convergent, so it may also be
summed termwise.  Integral comparison gives
$\epsilon\zeta(1+\epsilon)\to1$.
Writing $H(v):=\sum_{p\le e^v}1/p$ and taking $H(v):=0$ for
$v<\log2$, partial summation yields
\begin{equation}
 \sum_p p^{-1-\epsilon}
 =\epsilon\int_0^\infty e^{-\epsilon v}H(v)\,\d v
 =\log(1/\epsilon)+M+
   \int_0^\infty e^{-u}\log u\,\d u+o(1).\label{eq:prime_laplace_expansion}
\end{equation}
For the last equality in Eq.~\eqref{eq:prime_laplace_expansion} the bounded initial interval contributes $o(1)$,
and the $O(1/v)$ remainder contributes
$O(\epsilon\log(1/\epsilon))+O(\epsilon)$.

Integration by parts on $[\varepsilon,R]$, followed by
$\varepsilon\downarrow0$ and $R\to\infty$, gives
\begin{equation}
 \int_0^\infty e^{-u}\log u\,\d u
 =\int_0^1\frac{e^{-u}-1}{u}\,\d u
   +\int_1^\infty\frac{e^{-u}}u\,\d u
 =-\gamma_E.\label{eq:gamma_log_integral}
\end{equation}
The boundary terms $e^{-R}\log R$ and
$(e^{-\varepsilon}-1)\log\varepsilon$ tend to zero;
the two displayed integrals converge absolutely.
The last equality in Eq.~\eqref{eq:gamma_log_integral} is the split-integral identity proved in
Lemma~\ref{scp:mertens-constant}, with the same normalization
$\gamma_E=\lim_N(H_N-\log N)$.
Finally the prime-power series above converges to its value at
$\epsilon=0$ by domination.  Comparison with
$\log\zeta(1+\epsilon)=\log(1/\epsilon)+o(1)$ gives $C=\gamma_E$.
Exponentiating proves Eq.~\eqref{sch:mertens-product}.
\end{proof}

The pre-sieving factor sets the normalization for the local products over the remaining primes.

\begin{lemma}[The pre-sieve normalization and local product bound]
\label{sch:product-bound}
With Eq.~\eqref{sch:W}, define $B_x:=(\varphi(W)/W)\log x$.
Then $W=x^{o(1)}$, $B_x\to\infty$, $B_x=x^{o(1)}$, and
\begin{equation*}
 B_x\sim e^{-\gamma_E}\frac{\log x}{\log w}.
\end{equation*}
For each fixed integer $d\ge0$ and fixed $\lambda>0$,
\begin{equation*}
 \prod_{w<p\le x^\lambda}
 (1+\frac d{p-1})(1+\frac1{p-1})
 \ll_{d,\lambda}B_x^{d+1}.
\end{equation*}
\end{lemma}
\begin{proof}
The bound for $\psi$ in Lemma~\ref{sch:mertens} gives
$\log W\le\psi(w)=O(w)=O(\log\log x)$.
The asserted asymptotic for $B_x$ follows from
Eq.~\eqref{sch:mertens-product}.  It implies both growth statements.
For $p>w$ tending to infinity, Taylor's formula gives
\begin{equation*}
 \log((1+\frac d{p-1})
                 (1+\frac1{p-1}))
 =\frac{d+1}p+O_d(p^{-2}).
\end{equation*}
The sum of the remainders is bounded (and tends to zero as $w\to\infty$).
Eq.~\eqref{sch:prime-harmonic} gives
\begin{equation*}
 \sum_{w<p\le x^\lambda}\frac1p
 =\log\frac{\lambda\log x}{\log w}+O(1/\log w).
\end{equation*}
Exponentiation and the formula for $B_x$ prove the bound.
\end{proof}

\subsection{A uniform harmonic divisor sum}
\label{sch:divisor-section}

The denominator of the auxiliary sieve must be controlled uniformly as its cutoff varies.

\begin{lemma}[Uniform auxiliary-sieve denominator]
\label{sch:harmonic-divisor}
Fix $0<z_0<z_1<\infty$ and use Eq.~\eqref{sch:W}.  Uniformly for
$z\in[z_0,z_1]$,
\begin{equation*}
 \frac1{B_x}\sum_{\substack{n\le x^z\\(n,W)=1}}
           \frac{\mu^2(n)}{\varphi(n)}=z+o(1).
\end{equation*}
In particular this proves Lemma~\ref{def:scs_limiting_inputs}\ref{itm:harmonic_radius} on its stated closed radius interval.
\end{lemma}
\begin{proof}
Write $f_W(n):=1_{(n,W)=1}\mu^2(n)/\varphi(n)$ and
$g(n):=1/n$.  Define the multiplicative function $h_W$ by
$h_W:=g^{-1}*f_W$, where $*$ denotes divisor convolution and $g^{-1}$ denotes the convolution inverse, which exists since $g(1)=1$.
Its local values are obtained by multiplying the power series for
$f_W$ by $1-t/p$:
\begin{equation*}
 \begin{array}{c|ccc}
 &h_W(p)&h_W(p^2)&h_W(p^j),\ j\ge3\\ \hline
 p\nmid W&1/[p(p-1)]&-1/[p(p-1)]&0\\
 p\mid W&-1/p&0&0.
 \end{array}
\end{equation*}
Absolute convergence of the Euler products gives
\begin{align*}
 \sum_n h_W(n)&=\prod_{p\mid W}(1-1/p)=\varphi(W)/W,\\
 A_0:=\sum_n|h_W(n)|
 &\le C\prod_{p\le w}(1+1/p)=O(\log w),\\
 A_1:=\sum_n|h_W(n)|\log n&=O((\log w)^2),\\
 A_{1/4}:=\sum_n|h_W(n)|n^{1/4}
 &\le C\exp(4w^{1/4}).
\end{align*}
Here and below absolute constants may be enlarged for bounded $w$.
To justify all four statements, the unrestricted prime factors for
$A_0$ are $1+2/[p(p-1)]$, whose product converges.
For $A_1$, expand $\log n$ additively over prime powers in the
absolutely convergent nonnegative series.  Dividing by the local
factor shows that it is at most $A_0$ times
\begin{equation*}
 \sum_{p\le w}\frac{\log p}{p+1}
 +\sum_{p>w}\frac{3\log p}{p(p-1)}=O(\log w),
\end{equation*}
by Eq.~\eqref{sch:log-prime} and a convergent integer comparison.
For $A_{1/4}$, the prime factors outside $W$ are
$1+O(p^{-3/2})$; those in $W$ are $1+p^{-3/4}$.
Use $\sum_{n\le w}n^{-3/4}\le4w^{1/4}$.
Finally the signed Euler factors outside $W$ have sum exactly one,
which proves the formula for $\sum h_W$.

For $T\ge2$, convolution and the elementary harmonic-sum estimate
$\sum_{a\le U}1/a=\log U+O(1)$ give
\begin{align*}
 \sum_{n\le T}f_W(n)
 &=\sum_{m\le T}h_W(m)\sum_{a\le T/m}\frac1a\\
 &=\frac{\varphi(W)}W\log T
   +O(A_0+A_1+(\log T)T^{-1/4}A_{1/4}).
\end{align*}
The last error includes the missing tail of $\sum h_W$; its absolute
value is at most $T^{-1/4}A_{1/4}$.
Take $T=x^z$.  Uniformly on the stated interval, the last term is
$O((\log x)x^{-z_0/4}\exp(4(\log\log x)^{1/4}))=o(1)$.
The remaining error divided by $B_x$ is
$O((\log w)^3/\log x)=o(1)$ by
Lemma~\ref{sch:product-bound}.  This proves the result.
\end{proof}

\subsection{The unordered prime-pair limit}
\label{sch:pair-section}

For two marked primes, reciprocal-prime summation gives a density in their exponent variables.

\begin{lemma}[Prime-pair harmonic density]
\label{sch:pair-limit}
Fix $\lambda>0$, $b_0<b_1<\infty$, and a bounded Riemann-integrable
function $f$ on $[b_0,b_1]$.  Then
\begin{equation*}
 \sum_{\substack{p<q,\ p,q>x^\lambda\\
 b_0<\log_x(pq)\le b_1}}\frac{f(\log_x(pq))}{pq}
 \longrightarrow
 \int_{\max(b_0,2\lambda)}^{b_1}
 \frac{f(s)}s\log\frac{s-\lambda}{\lambda}\,\d s,
\end{equation*}
where the integral is zero if its lower endpoint exceeds its upper
endpoint.  In particular the bounded piecewise continuous bin weights
satisfy Lemma~\ref{def:scs_limiting_inputs}\ref{itm:harmonic_pairs}.
\end{lemma}
\begin{proof}
If $b_1\le2\lambda$ both sides vanish.  Otherwise restrict individual
prime exponents to the compact interval $[\lambda,b_1-\lambda]$.
For every fixed $\lambda\le u<v\le b_1-\lambda$,
Eq.~\eqref{sch:prime-harmonic} gives
\begin{equation*}
 \sum_{x^u<p\le x^v}\frac1p\longrightarrow\log(v/u).
\end{equation*}
Thus the finite measures $\sum_p p^{-1}\delta_{\log_xp}$ on this
interval converge weakly to $\d u/u$.  This assertion can be checked
directly for continuous functions by upper and lower step functions
on finite partitions; it then holds for bounded functions whose
discontinuities have zero limiting measure.  The same partition
argument for rectangles proves convergence of the product measures.
The discontinuities of $f(u+v)1_{b_0<u+v\le b_1}$ form a null set
for the absolutely continuous limiting product measure: the null
set of discontinuities of $f$ pulls back to a null set by Fubini.
The diagonal prime contribution is bounded by
$\|f\|_\infty\sum_{n>x^\lambda}n^{-2}=o(1)$.
Consequently the unordered sum tends to
\begin{equation*}
 \frac12\int_{u,v\ge\lambda}
       \frac{f(u+v)1_{b_0<u+v\le b_1}}{uv}\,\d u\,\d v.
\end{equation*}
Define $s:=u+v$ and use
\begin{equation*}
 \frac12\int_\lambda^{s-\lambda}\frac{\d u}{u(s-u)}
 =\frac1s\log\frac{s-\lambda}{\lambda}\qquad(s\ge2\lambda).
\end{equation*}
This proves the asserted formula, including its normalization.
\end{proof}

\subsection{Prime fragments and exact erased arrays}
\label{sch:realization-section}

We identify the limiting harmonic distribution of the fragments of a squarefree root.

\begin{lemma}[Harmonic fragment realization]
\label{sch:realization}
\label{def:sch_fragment_measure}
Fix $\rho>0$ and $\zeta>0$, define $R:=x^\rho$, and define
$B_R:=(\varphi(W)/W)\log R=\rho B_x$.
Let $\mathcal X_\zeta$ be the space of nonincreasing sequences
$u_1\ge u_2\ge\cdots\ge0$ with $u_j\le\zeta$ and
$\sum_j u_j<\infty$, with the $\ell^1$ distance.
The zero entries do not represent fragments.  Associate to a
squarefree integer $r$ the fragment list
\begin{equation*}
 X_R(r):=\{\log p/\log R:p\mid r\}.
\end{equation*}
Only primes $w<p\le R^\zeta$ are allowed.  Define the finite measure
\begin{equation}
 \mathfrak m_R:=\frac1{B_R}
 \sum_{\substack{r\ {\rm squarefree}\\p\mid r\Rightarrow w<p\le R^\zeta}}
 \frac{\delta_{X_R(r)}}{\varphi(r)}.\label{sch:harmonic-measure}
\end{equation}
There is no product cutoff in this definition; the prime set is
finite, so the sum has finitely many terms.  A compact total-radius
restriction may be imposed by setting a profile equal to zero
outside its permitted domain.
Let $\Pi_\zeta$ be the Poisson fragment process with intensity
$\d u/u$ on $(0,\zeta]$, and define
$\nu_\zeta:=e^{\gamma_E}\zeta\,\operatorname{Law}(\Pi_\zeta)$.
This is the fragment measure whose total-density formula is derived
in Lemma~\ref{scp:law}.

As $x\to\infty$ subject to Eq.~\eqref{sch:W}, the measures
$\mathfrak m_R$ converge weakly on $\mathcal X_\zeta$ to $\nu_\zeta$.
For each fixed $m$, products converge on $\mathcal X_\zeta^m$.
Requiring the $m$ underlying integers to be pairwise coprime changes
any uniformly bounded integral by $o(1)$.
In particular, if $F$ is bounded and its set of discontinuities has
$\nu_\zeta^m$-measure zero, then
\begin{equation}
 B_R^{-m}\sum_{\substack{\mathbf r\ {\rm squarefree\ product}\\
             p\mid\prod r_j\Rightarrow w<p\le R^\zeta}}
 \frac{F(X_R(r_1),\ldots,X_R(r_m))}{\prod_j\varphi(r_j)}
 \longrightarrow\int F\,\d \nu_\zeta^m.\label{sch:realized-integral}
\end{equation}
\end{lemma}
\begin{proof}
The total unnormalized mass in Eq.~\eqref{sch:harmonic-measure} is
\begin{equation*}
 A_R:=\prod_{w<p\le R^\zeta}(1+\frac1{p-1})
 =\prod_{w<p\le R^\zeta}(1-1/p)^{-1}.
\end{equation*}
By Eq.~\eqref{sch:mertens-product}, $A_R/B_R\to e^{\gamma_E}\zeta$.
After dividing by $A_R$, the measure is exactly the law of
independent choices of each prime with probability $1/p$:
the ratio of its included weight $1/(p-1)$ to its total local
weight $p/(p-1)$ is $1/p$.

Fix $0<\delta<\zeta$.  For a nonnegative continuous function $g$
on $[\delta,\zeta]$, the Laplace functional of the selected primes
in that interval is
\begin{equation*}
 \prod_{R^\delta<p\le R^\zeta}
 (1+\frac{e^{-g(\log_Rp)}-1}{p}).
\end{equation*}
Taking logarithms, the sum of Taylor remainders is
$O(\sum_{p>R^\delta}p^{-2})=o(1)$, uniformly for fixed bounded $g$.
Eq.~\eqref{sch:prime-harmonic}, followed by continuous step
approximation as above, makes the main term tend to
\begin{equation*}
 \int_\delta^\zeta(e^{-g(u)}-1)\frac{\d u}{u}.
\end{equation*}
This is the Laplace functional of the finite-intensity Poisson
process.  Here is also a direct justification of the resulting
weak convergence.  Partition the interval into finitely many
subintervals.  A Bernoulli variable of parameter $a\le1$ and a
Poisson variable of mean $a$ have total variation distance at most
$a^2$: compare their masses at zero and one, using
$0\le e^{-a}-(1-a)\le a^2/2$ and $a(1-e^{-a})\le a^2$,
and bound the remaining Poisson mass by
$\E[N(N-1)]/2=a^2/2$.
The distance of finite product laws is at most the sum of the
coordinate distances, by expanding their difference one factor
at a time.  Hence replacing all selected-prime indicators in
$[\delta,\zeta]$ by independent Poisson variables changes the
law of their counts by at most $\sum_{p>R^\delta}p^{-2}=o(1)$.
Sums on distinct subintervals are now independent Poisson variables,
whose means tend to the corresponding integrals of $\d u/u$.
Their probabilities converge termwise, and bounded expectations
control their tails, proving joint convergence of the counts.
Replacing each point by a fixed point of its partition interval
changes the sorted $\ell^1$ list by at most the mesh times the
count.  Refining the partition proves convergence of the truncated
fragment lists without invoking a point-process limit theorem.

The omitted small fragments have uniformly small expected total.
By Eq.~\eqref{sch:log-prime},
\begin{equation*}
 \E[\sum_{w<p\le R^\delta}
 1_{\{p\ \mathrm{selected}\}}\log_Rp]
 \le\frac1{\log R}\sum_{p\le R^\delta}\frac{\log p}{p}
 =\delta+O(1/\log R).
\end{equation*}
The Poisson small-fragment total has expectation $\delta$, by
integrating $u$ against $\d u/u$.
Deleting fragments at most $\delta$ changes the sorted list in
$\ell^1$ distance by precisely their total.  For every bounded
Lipschitz test function, the difference between its full and
truncated expectations is therefore $O(\delta)+o(1)$.
First let $R\to\infty$ for fixed $\delta$, and then let
$\delta\downarrow0$.  This proves weak convergence on the
separable metric space $\mathcal X_\zeta$; equivalently it proves
the bounded-Lipschitz characterization of weak convergence.
The same argument for finitely many independent lists proves the
product assertion.

For the coprimality assertion, under the normalized product law
any fixed prime is selected in two given coordinates with
probability $1/p^2$.  A union bound gives
\begin{equation*}
 \Pr(\text{some shared prime})
 \le\binom m2\sum_{p>w}p^{-2}\longrightarrow0.
\end{equation*}
The total masses $(A_R/B_R)^m$ are bounded.  This proves the claimed
$o(1)$ change for uniformly bounded functions, even if those
functions depend on $R$.
Finally bounded functions continuous almost everywhere with respect
to the limiting measure are valid test functions for weak
convergence.  This follows, for example, by approximating their
upper and lower level sets whose boundaries have zero measure;
only countably many levels can have a level set of positive measure.
Combining this fact with the coprimality estimate proves
Eq.~\eqref{sch:realized-integral}.
The profile and band resolution are fixed throughout this limit. Subsequent approximation uses Lemma~\ref{lem:scs_positive_approximant}.
\end{proof}

Exact coordinate erasure must give the same limit when it is integrated against the remaining weights.

\begin{lemma}[Weighted realization of exact erasures]
\label{sch:erasure}
Let $d\ge1$.  Let $G$ be a bounded real-valued function on $\mathcal X_\zeta^d$
and $F_1,\ldots,F_l$ bounded real-valued functions on
$\mathcal X_\zeta^{d+1}$, each continuous outside a set of zero
measure for the appropriate product of $\nu_\zeta$.
Fix real constants $c_1,\ldots,c_l$.
For a pairwise coprime retained tuple $\mathbf r$, define the exact
erasure
\begin{equation*}
 E_RF_a(\mathbf r):=\frac1{B_R}
 \sum_{\substack{b\ {\rm squarefree}\\
 p\mid b\Rightarrow w<p\le R^\zeta\\(b,\prod r_j)=1}}
 \frac{F_a(X_R(\mathbf r),X_R(b))}{\varphi(b)},
\end{equation*}
and define
\begin{equation*}
 y_{\mathbf r}:=G(X_R(\mathbf r))+\sum_{a=1}^lc_aE_RF_a(\mathbf r),
 \qquad
 H(Y):=G(Y)+\sum_{a=1}^lc_a\int F_a(Y,Z)\,\d \nu_\zeta(Z).
\end{equation*}
Extend $y$ by zero on tuples with a nonsquarefree product.
For every bounded real-valued function $f$ on $\mathcal X_\zeta^d$ that is
continuous almost everywhere for $\nu_\zeta^d$,
\begin{equation}
 B_R^{-d}\sum_{\substack{\mathbf r\ {\rm squarefree\ product}\\
 p\mid\prod r_j\Rightarrow w<p\le R^\zeta}}
 \frac{f(X_R(\mathbf r))y_{\mathbf r}^2}{\prod_j\varphi(r_j)}
 \longrightarrow\int f(Y)|H(Y)|^2\,\d \nu_\zeta^d(Y).\label{sch:erasure-limit}
\end{equation}
The arrays are bounded by a constant independent of $x$.
The same statement holds for fixed finite signed combinations of
direct arrays and exact erased arrays, after permuting coordinates.
\end{lemma}
\begin{proof}
The uniform bound follows immediately from
\begin{equation*}
 |y_{\mathbf r}|\le\|G\|_\infty+
       (A_R/B_R)\sum_a|c_a|\|F_a\|_\infty
\end{equation*}
and boundedness of $A_R/B_R$.
Expand the square on the left of Eq.~\eqref{sch:erasure-limit}, retaining
all signs.  The direct term is a $d$-coordinate harmonic integral
of $fG^2$.  Each direct--erased term is a $(d+1)$-coordinate
harmonic integral of $f(Y)G(Y)F_a(Y,Z)$.  Each erased--erased term
is a $(d+2)$-coordinate integral of
\begin{equation}
 f(Y)F_a(Y,Z)F_b(Y,Z').\label{eq:erased_cross_integrand}
\end{equation}
In Eq.~\eqref{eq:erased_cross_integrand} $Z$ and $Z'$ are independent auxiliary
summation coordinates.  The original sums require each to be
coprime to the retained tuple, but do not require the two auxiliary
integers to be coprime to one another.  Adding this latter
requirement changes a bounded integral by $o(1)$ by
Lemma~\ref{sch:realization}.  All the remaining coprimality
restrictions are covered by the same lemma.

Every displayed integrand is bounded and is continuous almost
everywhere for its limiting product measure.  The exceptional sets
pull back from the exceptional sets of $f,G,F_a,F_b$ and remain null
by Fubini and finiteness of $\nu_\zeta$.
Apply Eq.~\eqref{sch:realized-integral} to the finitely many terms.
Fubini then combines their limits into the right side of
Eq.~\eqref{sch:erasure-limit}.  This also proves the signed-combination
assertion; no positivity of the component coefficients is used.
\end{proof}

\subsection{Prime-product counting and the mean of the literal minorant}

We evaluate the ordinary mean of the five-prime error to determine the deficit of the minorant.

\begin{lemma}[The ordinary mean and its rational enclosure]
\label{mmc:rational}
Define $a:=41361/100000$, $\lambda:=1-2a=8639/50000$, and
let $S_5(n)$ indicate the squarefree product of five primes, every
pair product strictly below $x^a$, on $x\le n<2x$.
Define $\varrho_x:=1_{\mathbb P}-24S_5$ on this interval. Then
\begin{equation*}
 \sum_{x\le n<2x}\varrho_x(n)=(1-\kappa+o(1))\frac{x}{\log x},
 \qquad
 \frac{93307088324061}{10^{18}}<\kappa<\overline\kappa,\qquad
 \overline\kappa:=\frac{46653544162031}{5\cdot10^{17}} .
\end{equation*}
The same $\kappa$ applies for all source rows and distribution parameters.
\end{lemma}
\begin{proof}
Lemma~\ref{scs:multiplicity} gives the coefficient $24$ for the literal five-prime residual. Lemma~\ref{mmc:deficit} identifies its ordinary mean deficit with a single integral over $\mathcal P_a$. Lemma~\ref{lem:literal_mean_enclosure} encloses that integral between the stated rationals. Applying the seven-pairing transfer additionally requires the large-modulus distribution hypotheses of Theorem~\ref{arc:seven}.
\end{proof}

For a fixed number of prime factors the exponent restrictions convert the mean into a polytope integral.

\begin{lemma}[Polytope mean for a fixed number of prime factors]
\label{mmc:product-mean}
Fix an integer $r\ge2$ and $\eta>0$. Let $D$ be a bounded set
in $[\eta,1]^r$ cut out by finitely many strict linear inequalities.
Suppose every nontrivial boundary equation, after substituting
$\alpha_r=1-\sum_{j<r}\alpha_j$, defines a proper affine
hyperplane in $\mathbb R^{r-1}$ or has no solution there.
In particular, no boundary functional may vanish identically on
$\sum_j\alpha_j=1$. A nonzero constant restriction is harmless
because its sign is stable near that section. Then the number $N_D(x)$ of
ordered prime tuples satisfying
\begin{equation*}
 x\le p_1\cdots p_r<2x,\qquad
 (\log_xp_1,\ldots,\log_xp_r)\in D
\end{equation*}
obeys
\begin{equation*}
 N_D(x)=(
 \int_{D^\flat}\frac{\d \alpha_1\cdots \d \alpha_{r-1}}
 {\alpha_1\cdots\alpha_{r-1}
 (1-\alpha_1-\cdots-\alpha_{r-1})}+o(1))
 \frac{x}{\log x},
\end{equation*}
where $D^\flat$ is the section of $D$ on $\sum_j\alpha_j=1$,
expressed in its first $r-1$ coordinates. The conclusion is unchanged
by requiring the primes to be distinct.
\end{lemma}
\begin{proof}
By Lemma~\ref{lem:tools_prime_progressions}, 
$\pi(t)=(1+o(1))t/\log t$ as $t\to\infty$.
Write $s:=\sum_{j<r}\log_xp_j$ and $P:=\prod_{j<r}p_j$.
The possible last prime lies in $[x/P,2x/P)$, so its exponent
differs from $1-s$ by at most $\log2/\log x$.
First discard tuples whose first $r-1$ exponents lie within
distance $\delta$ of any of the finitely many boundary hyperplanes
of $D^\flat$, including $1-s=\eta$ and $1-s=1$.
Away from these strips, for $x$ sufficiently large depending on
$\delta$, either the whole interval for the last prime satisfies
the inequalities, or none does.

On the remaining admissible tuples $1-s\ge\eta/2$. Apply
Lemma~\ref{lem:tools_prime_progressions}. Uniformly for $T:=x/P\ge x^{\eta/2}$, this gives
\begin{equation*}
 \pi(2T)-\pi(T)
 =\frac{T}{\log T}(1+o(1))
 =\frac{x}{P\log x}\frac{1+o(1)}{1-s}.
\end{equation*}
Uniformity follows directly from the definition of the $o(1)$
error in the prime number theorem, since its argument is bounded
below by a quantity tending to infinity. The same theorem gives
the upper bound $O_\eta(x/(P\log x))$ for every tuple which can
contribute, even in the discarded strips; an interval cut by
$p_r\ge x^\eta$ has length at most the full dyadic interval and
has $T\ge x^\eta/2$.

It remains to sum $1/P$ over the first $r-1$ primes. The elementary
Mertens estimate of Lemma~\ref{sch:mertens} proves, for fixed
$\eta\le u<v\le1$,
\begin{equation*}
 \sum_{x^u<p\le x^v}\frac1p\longrightarrow\log(v/u).
\end{equation*}
Thus the product harmonic prime measures on $[\eta,1]^{r-1}$
converge on boxes to the measure with density
$1/(\alpha_1\cdots\alpha_{r-1})$.
Finite box approximation proves convergence against bounded
Riemann-integrable functions: enclose the discontinuity sets in
finite unions of boxes of arbitrarily small limiting volume and
approximate the continuous part by upper and lower step functions.
The finitely many proper hyperplanes have measure zero for this
bounded density. In particular their $\delta$-neighborhoods have
limiting measure $O_D(\delta)$.

The discarded tuples therefore contribute at most
$O_{D,\eta}(\delta x/\log x)+o(x/\log x)$, while the interior
sum converges to the claimed integral off those strips. Let
$x\to\infty$ and then $\delta\downarrow0$.

Finally, a tuple with repeated primes has product divisible by
$p^2$ for some $p\ge x^\eta$. The number of integers $n<2x$
with this property is at most
$2x\sum_{m\ge x^\eta}m^{-2}=O(x^{1-\eta})$.
Each such integer has at most $r!$ ordered factorizations into
exactly $r$ primes, by unique factorization. This is $o(x/\log x)$.
\end{proof}

Applying the prime-product density to the ordered five-prime region identifies the deficit shared by all rows.

\begin{lemma}[The actual mean deficit]
\label{mmc:deficit}
Define
\begin{equation*}
 \mathcal P_a:=\{\alpha_1>\cdots>\alpha_5>0:
 \alpha_5=1-\textstyle\sum_{j=1}^4\alpha_j,
 \ \alpha_1+\alpha_2<a\}.
\end{equation*}
Then the minorant $\varrho_x:=1_{\mathbb P}-24S_5$ for the squarefree five-prime products satisfying $p_ip_j<x^a$ for all distinct factors, with $a:=41361/100000$, has mean
\begin{equation*}
 \sum_{x\le n<2x}\varrho_x(n)
 =(1-\kappa+o(1))\frac{x}{\log x},\qquad
 \kappa:=24\int_{\mathcal P_a}
 \frac{\d \alpha_1\d \alpha_2\d \alpha_3\d \alpha_4}
 {\alpha_1\alpha_2\alpha_3\alpha_4\alpha_5}.
\end{equation*}
This is the same fixed $\kappa$ for all source rows and all
distribution parameters.
\end{lemma}
\begin{proof}
On the section $\sum_j\alpha_j=1$, every pair sum is below $a$.
Pairing the other four exponents gives $\alpha_i>1-2a=\lambda$.
The literal roughness argument in Lemma~\ref{scs:multiplicity} gives
the same strict lower bound before taking the section. Apply
Lemma~\ref{mmc:product-mean} with $r=5$, any fixed
$0<\eta<\lambda$, the decreasing-order conditions, and the
top-pair condition. Every boundary equation on the section is a
proper hyperplane. Each squarefree integer is counted once in
decreasing order. Subtract $24$ times this count from
$\pi(2x)-\pi(x)=(1+o(1))x/\log x$ by Lemma~\ref{lem:tools_prime_progressions}.
\end{proof}

\subsection{An exact rational enclosure of the mean deficit}
\label{mmc:rational-section}

We triangulate the deficit region so that the reciprocal product can be integrated on individual simplices.

\begin{lemma}[A triangulation for the literal deficit]
\label{lem:literal_mean_triangulation}
With $\mathcal P_a$ and $\kappa$ as in Lemma~\ref{mmc:deficit}, define $u:=a-2/5$. There is a triangulation of the rescaled first labelled residual region into four-simplices $\Sigma_1,\Sigma_2,\Sigma_3$ for which
\begin{equation*}
 \kappa=6u^4\sum_{j=1}^3\int_{\Sigma_j}
       \prod_{i=1}^5(1/5+uz_i)^{-1}\,\d z_1\d z_2\d z_3\d z_4,
 \qquad z_5:=-\sum_{i=1}^4 z_i .
\end{equation*}
Their respective volumes are $125/5184$, $625/20736$, and $625/6912$.
\end{lemma}
\begin{proof}
On the limiting section $\sum_i\alpha_i=1$, the first labelled
residual error of Lemma~\ref{scs:multiplicity} is four labelled
copies of the ordered region $\mathcal P_a$.
Permuting the five coordinates on this section has absolute
Jacobian one in the first four coordinates: transpositions among
the first four do, and swapping $\alpha_5$ with one of them
has determinant $-1$. Transpositions generate all permutations.
The density is symmetric. Hence $\kappa$ is six times the
integral of the first labelled region.

Define $u:=a-2/5=1361/100000$ and
$\alpha_i:=1/5+uz_i$, $z_5:=-\sum_{i=1}^4z_i$.
The closure of that region is the following bounded polytope $P$:
\begin{equation}
 z_i\ge-2\ (1\le i\le5),\quad
 z_1\ge z_2\ge z_3\ge z_4,\quad
 z_1+z_2+z_3+2z_4\le0,\label{eq:ordered_five_simplex}
\end{equation}
\begin{equation}
 z_1+z_2\le1,\qquad z_2+z_3+z_4\ge-1.\label{eq:ordered_pair_triple_cutoffs}
\end{equation}
Indeed the last inequality in Eq.~\eqref{eq:ordered_five_simplex} and the two inequalities in Eq.~\eqref{eq:ordered_pair_triple_cutoffs} express respectively
$\alpha_5\ge\alpha_4$, the first pair cutoff, and the triple
cutoff; the lower bounds express roughness. The original cap on
$\alpha_1$ is redundant, as the vertex list in Eq.~\eqref{eq:ordered_five_vertices} also verifies.
Boundary hyperplanes have measure zero and do not change the integral.
Thus
\begin{equation*}
 \kappa=6u^4\int_P
 \prod_{i=1}^5(1/5+uz_i)^{-1}\,\d z_1\d z_2\d z_3\d z_4.
\end{equation*}

The vertices in the first four coordinates are
\begin{equation}
\begin{array}[b]{c|rrrr}
0&-1/3&-1/3&-1/3&-1/3\\
1&0&0&0&0\\
2&1/2&1/2&-3/4&-3/4\\
3&1/2&1/2&-1/3&-1/3\\
4&1/2&1/2&1/2&-2\\
5&1/2&1/2&1/2&-3/4\\
6&4/3&-1/3&-1/3&-1/3 \end{array}\label{eq:ordered_five_vertices}
\end{equation}
Cut $P$ into the three regions
\begin{equation*}
 z_3+2z_4\ge-1,\qquad
 z_3+2z_4\le-1\le z_2+2z_4,\qquad
 z_2+2z_4\le-1.
\end{equation*}
They cover $P$ because $z_2\ge z_3$, and their interiors are
disjoint. Their respective vertex sets are
\begin{equation*}
 \Sigma_1:=(0,1,3,5,6),\quad
 \Sigma_2:=(0,2,3,5,6),\quad
 \Sigma_3:=(0,2,4,5,6).
\end{equation*}
Their volumes, obtained from the absolute determinants divided by
$4!$, are
\begin{equation*}
 V_1=125/5184,\qquad V_2=625/20736,\qquad V_3=625/6912.
\end{equation*}
All of these finite geometric claims are checked by exhaustive
rational linear algebra: enumerate every four boundary equations,
solve each nonsingular system, and retain a solution exactly when
it satisfies every inequality. Do this both for $P$ and for each
cut region. The listed sets are the resulting vertex sets.
This is exhaustive because an extreme point must have four
independent active normals; otherwise it can move slightly in
both directions along a nonzero vector annihilating those normals.
Each polytope is bounded since $z_i\ge-2$ and $\sum_i z_i=0$.
A bounded polytope is the convex hull of its extreme points:
intersect a line through any nonextreme point with its face and
decompose into the two endpoints, then repeat on the lower-dimensional
faces. Hence the verified five-vertex regions are precisely the
three simplices. This proves the triangulation and the stated integral formula.
\end{proof}

Directed bounds on those integrals give rational endpoints for the deficit.

\begin{lemma}[Rational enclosure of the deficit integral]
\label{lem:literal_mean_enclosure}
The coefficient in Lemma~\ref{mmc:deficit} satisfies
\begin{equation*}
 \frac{93307088324061}{10^{18}}<\kappa
 <\frac{46653544162031}{5\cdot10^{17}}=\overline\kappa.
\end{equation*}
\end{lemma}
\begin{proof}
Use the triangulation, vertices and volumes of Lemma~\ref{lem:literal_mean_triangulation}.
On one simplex write $t_0,\ldots,t_4$ for barycentric coordinates,
and $B_i(t):=-12z_i(t)$. All coefficients of these five linear
forms are integers, including the form for $z_5$.
With $v:=5u/12$ the integrand is
\begin{equation*}
 5^5\prod_{i=1}^5(1-vB_i)^{-1}
 =5^5\sum_{n\ge0}v^n h_n(B_1,\ldots,B_5).
\end{equation*}
The complete homogeneous polynomials here are constructed by
\begin{equation}
 H_{i,n}:=H_{i-1,n}+B_iH_{i,n-1},\quad
 H_{i,0}:=1,\quad H_{0,n}:=0\ (n>0),\quad h_n:=H_{5,n}.\label{eq:homogeneous_moment_recurrence}
\end{equation}
For the uniform probability measure on a four-simplex,
\begin{equation*}
 \E[t_0^{b_0}\cdots t_4^{b_4}]
 =\frac{4!\prod_j b_j!}{(n+4)!},\qquad \sum_jb_j=n.
\end{equation*}
One proves this by successively integrating the simplex coordinates;
at each step use
$\int_0^1 t^a(1-t)^b\,\d t=a!b!/(a+b+1)!$, which follows
by integration by parts. Thus every integrated coefficient is an
explicit rational number computed by the recurrence in Eq.~\eqref{eq:homogeneous_moment_recurrence}.

The respective uniform bounds for $|vB_i|=|5uz_i|$, obtained at
vertices because the forms are linear, are
\begin{equation*}
 r_1=r_2=1361/15000,\qquad r_3=1361/10000.
\end{equation*}
They are less than one. The degree-$n$ terms of the product of
five geometric series have absolute sum at most
$\binom{n+4}{4}r_j^n$. Therefore, with $D:=22$,
\begin{equation*}
 A_j:=\sum_{n=0}^{22}v^n\E_{\Sigma_j}[h_n],\qquad
 T_j:=(1-r_j)^{-5}-\sum_{n=0}^{22}\binom{n+4}{4}r_j^n,
\end{equation*}
give the rigorous enclosure
\begin{equation*}
 \kappa\in6\cdot5^5u^4
 \sum_{j=1}^3 V_j[A_j-T_j,A_j+T_j].
\end{equation*}
Uniform absolute convergence justifies integrating term by term;
the tail formula is the exact sum of the nonnegative majorizing
series. To give the endpoint comparisons explicitly, define $K_j^\pm:=6\cdot5^5u^4 V_j(A_j\pm T_j)$. Evaluating $H_{i,n}$ for $0\le n\le22$ and applying the barycentric moment formula gives
\begin{equation*}
\begin{array}{c|rr}
 j & \lfloor10^{22}K_j^-\rfloor & \lceil10^{22}K_j^+\rceil\\\hline
 1&155297245268365564&155297245268365565\\
 2&194262491518329864&194262491518329865\\
 3&583511146453916416&583511146453916708
\end{array}
\end{equation*}
Summing the lower column and the upper column bounds $10^{22}\kappa$ between $933070883240611844$ and $933070883240612138$. The difference is $294$, so the enclosure has width below $3/10^{20}$. Comparing these integers to $933070883240610000$ and $933070883240620000$ gives both strict inequalities.
\end{proof}

\subsection{An explicit small-modulus convolution interface}

Separating a convolution can leave an interval for one factor whose endpoints depend on the other.

\begin{lemma}[Intervals depending on the other convolution factor]
\label{mmc:SW-convolution}
\label{def:minorant_class_discrepancy}
For a finitely supported sequence $g$, define
\begin{equation*}
 \Delta_g(q,a):=\sum_{n\equiv a\ (q)}g(n)
  -\frac1{\varphi(q)}\sum_{(n,q)=1}g(n),\qquad(a,q)=1.
\end{equation*}

Let $M,N\ge1$, $MN\asymp x$, and let $\alpha$ be supported in
$[M,cM]$, $\beta$ in $[N,cN]$, with fixed $c$ and
$\sum_n|\beta(n)|\ll N(\log x)^C$.
For each $n$, let $J_n$ be a union of at most $(\log x)^C$
intervals. Define
\begin{equation*}
 g(t):=\sum_{mn=t}\alpha(m)\beta(n)1_{m\in J_n}.
\end{equation*}
Suppose that for every $A,B>0$, uniformly in intervals
$J\subseteq[M,cM]$, primitive residues $u$, and
$q\le(\log x)^B$,
\begin{equation*}
 |\sum_{m\in J,\ m\equiv u\ (q)}\alpha(m)
  -\frac1{\varphi(q)}\sum_{m\in J,\ (m,q)=1}\alpha(m)|
 \ll_{A,B}M(\log x)^{-A}.
\end{equation*}
Then $\Delta_g(q,a)\ll_{A,B}x(\log x)^{-A}$ uniformly in
the same small moduli and primitive residues. The intervals may
encode any fixed finite collection of order, ratio, and product
inequalities which become intervals when all other variables are fixed.
\end{lemma}
\begin{proof}
For $(a,q)=1$, any contributing factorization has $(n,q)=1$.
Its class for $m$ is the primitive class $a\overline n$.
Expanding the coprime main term of $g$ gives the exact identity
\begin{equation*}
 \Delta_g(q,a)=\sum_{(n,q)=1}\beta(n)
 (\sum_{m\in J_n,\ m\equiv a\overline n\ (q)}\alpha(m)
 -\frac1{\varphi(q)}\sum_{m\in J_n,\ (m,q)=1}\alpha(m)).
\end{equation*}
Apply the interval bound separately to the components of $J_n$,
then sum absolute values. The result is
$O(MN(\log x)^{2C-A'})$. Choose $A'>A+2C$.
Only the interval bounds on the first factor and the stated bound on the sum of the absolute values of the second factor enter this deduction.
\end{proof}

For a long prime factor the required interval estimate follows from prime distribution in small progressions.

\begin{lemma}[The prime factor at a long scale]
\label{mmc:prime-SW}
In Lemma~\ref{mmc:SW-convolution}, take
$\alpha:=1_{\mathbb P}$ and $M\ge\exp(\sqrt{\log x})$.
Then its interval hypothesis holds for every $A,B$ and the
conclusion applies. It also holds for fixed smooth logarithmic
weights of polylogarithmic total variation, by partial summation. For each fixed $B>0$ the modulus range here is $q\le(\log x)^B$. For larger moduli, Theorem~\ref{thm:retained-five-prime-distribution} treats the retained $T_5$ convolution on its witness and smooth families. For three smooth factors, Lemma~\ref{lem:smooth_factor_distribution_inputs}(b) gives the Type~III estimate under its length and dense-divisibility hypotheses.
\end{lemma}
\begin{proof}
Apply Lemma~\ref{lem:tools_prime_progressions} at scale $M$. Here $(\log x)^B\le(\log M)^{2B}$, and its error $M(\log M)^{-A'}$ is at most
$M(\log x)^{-A'/2}$. Choose $A'$ sufficiently large for the
desired saving and any total-variation factor. Uniform prefix
estimates imply interval estimates by subtraction. Partial
summation preserves them with the stated total-variation cost.
\end{proof}

\subsection{The exceptional-square bound and its five-prime support}
\label{scs:five-primes}

We specify how the four analytic inputs enter the transfer to the retained arithmetic products.

\begin{lemma}[Transfer under the four stated analytic prerequisites]
\label{scs:conditional-transfer}
Assume the four prerequisites of Lemma~\ref{def:scs_limiting_inputs}, the hypotheses of
Lemma~\ref{scs:crt-error}, and $W=x^{o(1)}$.
The arrays may depend on $x$, but their bound $Y$ is fixed independently
of $x$.
For any fixed finite bin partition of $[2\lambda,a]$,
\begin{equation*}
 \limsup_{x\to\infty}\frac1{\mathfrak P_x}
 \sum_{\substack{x\le n+h_i<2x\\n\equiv b_0\ ({\rm mod}\ W)}}
 b_x(n+h_i)B_y(n)^2
 \le\int K^{\rm bin}(q(Y))|H(Y)|^2\,\d \nu^d(Y),
\end{equation*}
where
\begin{equation*}
 K^{\rm bin}(q):=\sum_j\frac1{z_j(q)}
 \int_{s_{j-1}}^{s_j}\frac{w(s)}s
                        \log\frac{s-\lambda}{\lambda}\,\d s.
\end{equation*}
Fixed endpoint translations of the interval do not change the
counting-remainder proof.
\end{lemma}
\begin{proof}
Multiply Eq.~\eqref{scs:hinge-majorant} by $B_y(n)^2$.
On the support of $b_x$, Lemma~\ref{scs:auxiliary-identity} allows
replacement by $T_j(n)^2$ for each bin.  Outside that support the
resulting sum is nonnegative.  Apply Lemma~\ref{scs:crt-error}.
Its error is $o(\mathfrak P_x)$ because every remaining normalization
factor and $W$ is $x^{o(1)}$.

For the complete mean, use Lemma~\ref{scs:tensor} with
$M\ll Y/B_x$, which follows from Lemma~\ref{def:scs_limiting_inputs}\ref{itm:harmonic_radius}.
Lemma~\ref{def:scs_limiting_inputs}\ref{itm:mertens_product} and $\sum_{p>w}p^{-2}\to0$ bound the error in the
unscaled local quadratic form by $o(Y^2B_x^{d-1})$.
After multiplication by $B_R^{-2d}x/W$, this is
$o(\mathfrak P_x)$, since
$(x/W)B_R^{-d}/B_x=\mathfrak P_x$.
The harmonic pair sums are bounded by Lemma~\ref{def:scs_limiting_inputs}\ref{itm:harmonic_pairs}, so this
remains true after summing the marked pairs with their bounded weights.

The independent main term is Eq.~\eqref{scs:independent-energy}.
Uniformly, $B_x/G_{\mathbf r}\to1/z_j(q_{\mathbf r})$;
Lemma~\ref{def:scs_limiting_inputs}\ref{itm:harmonic_arrays} therefore gives its normalized limit.  Lemma~\ref{def:scs_limiting_inputs}\ref{itm:harmonic_pairs}
gives the bin coefficient.  There are only finitely many bins, so
their limits may be summed.  This gives the claimed kernel.
\end{proof}

The five-prime error imposes lower and upper cutoffs on each of its factors.

\begin{lemma}[Roughness and individual upper bounds]
\label{scs:roughness}
\label{def:scs_five_weight}
For the five-prime exceptional weight define
\begin{equation*}
 a:=\frac{41361}{100000},\qquad
 \lambda:=1-2a=\frac{8639}{50000},\qquad
 t:=\frac{19}{50},\qquad \varepsilon_0:=\frac1{10000}.
\end{equation*}
For $x>1$, let $\mathcal E_x$ consist of the integers $m\in[x,2x)$
which are products of five distinct primes and for which the product of
any two of these primes is less than $x^a$.  Define
\begin{equation*}
 b_x(m):=24\,1_{\mathcal E_x}(m),\qquad
 \varrho_x(m):=1_{\mathbb P}(m)-b_x(m)
 \quad (x\le m<2x).
\end{equation*}

If $m=p_1\cdots p_5\in\mathcal E_x$, then each prime factor satisfies
\begin{equation*}
 x^\lambda<p_i<x^{(4a-1)/3}.
\end{equation*}
Every product of three of the factors exceeds $x^{1-a}$.
\end{lemma}
\begin{proof}
Fix $i$ and split the other four factors into two pairs.  Both pair
products are less than $x^a$, so $p_i=m/\prod_{j\ne i}p_j>x^{1-2a}$.
Also
\begin{equation*}
 \prod_{j\ne i}(p_ip_j)=m p_i^3<x^{4a}.
\end{equation*}
Since $m\ge x$, this gives the upper bound.  Finally, divide $m\ge x$
by the product of the complementary two primes, which is less than
$x^a$.
\end{proof}

A single squarefree product can occur with several residual labellings, whose multiplicities enter its weight.

\begin{lemma}[Residual multiplicity]
\label{scs:multiplicity}
\label{def:scs_labellings}
For a fixed squarefree product of five primes, define two residual
labelling families.  In the first family the labels are $1,2,3,4,5$,
with $p_1>p_2>p_3>p_4$ and $p_5>p_4$.  In the second they are
$2,3,4,5,6$, with $p_2>p_3$, $p_4>p_3$ and $p_6>p_5$.
In each family impose the condition that all pair products are less
than $x^a$.

For every $m\in\mathcal E_x$, the two residual families have,
respectively, $4$ and $20$ labellings.  Their combined counting
function is $b_x$.
\end{lemma}
\begin{proof}
In the first family $p_4$ must be the smallest of the five primes.
There are four choices for $p_5$; after that choice, the remaining
three labels are forced by their decreasing order.  In the second
family choose the three primes assigned to labels $2,3,4$ in
$\binom53$ ways.  Their minimum must have label $3$, and the two
remaining labels may be assigned in two ways.  The two unused primes
have a unique assignment to labels $5,6$.  This gives
$\binom53\cdot2=20$.

Outside $\mathcal E_x$, a squarefree five-prime product with the
all-pairs restriction has no such labelling.  Therefore the sum of
the two counts is $24\,1_{\mathcal E_x}$.
\end{proof}

The ordering and lower bounds on the exponents already imply several of the individual upper cutoffs.

\begin{lemma}[Redundant upper cutoffs]
\label{lem:scs_redundant_cutoffs}
With $I_0:=34941/100000$, the three upper cutoffs $a$, $8a-3$ and $1-I_0-a$ on individual prime exponents leave the residual counts of Lemma~\ref{scs:multiplicity} unchanged.
\end{lemma}

\begin{proof}
Lemma~\ref{scs:roughness} bounds each individual exponent by $(4a-1)/3$. Subtracting this upper bound from the three cutoffs gives
\begin{equation*}
 a-\frac{4a-1}{3}=\frac{1-a}{3}>0,\qquad
 (8a-3)-\frac{4a-1}{3}=\frac{20a-8}{3}>0.
\end{equation*}
and
\begin{equation*}
 (1-I_0-a)-\frac{4a-1}{3}
 =\frac{4-3I_0-7a}{3}=\frac{113}{6000}>0.
\end{equation*}
The complementary-triple restrictions also follow from the same lemma.
\end{proof}

A sum of hinges on pairs of prime exponents bounds the residual weight pointwise.

\begin{lemma}[A pointwise pair majorant]
\label{scs:hinge}
For $s\in\mathbb R$, define
\begin{equation*}
 w(s):=\frac{12}{5}\frac{(s-t)_+}{2/5-t}.
\end{equation*}
For every integer $m\in[x,2x)$,
\begin{equation}
 b_x(m)\le
 \sum_{\substack{p<q,\ pq\mid m\\p,q>x^\lambda,\ pq<x^a}}
 w(\log_x(pq)).\label{scs:hinge-majorant}
\end{equation}
The sum is over primes.
\end{lemma}
\begin{proof}
The right side is nonnegative, so it is enough to consider
$m\in\mathcal E_x$.  The ten pairs of its five prime factors all
occur in the sum, by Lemma~\ref{scs:roughness}.  Writing their
logarithmic sizes as $s_{uv}$, each prime is used in four pairs and
therefore $\sum_{u<v}s_{uv}=4\log_xm\ge4$.
The inequality $(z-t)_+\ge z-t$ gives
\begin{equation*}
 \sum_{u<v}w(s_{uv})
 \ge\frac{12}{5(2/5-t)}(4-10t)=24.
\end{equation*}
\end{proof}

\subsection{Canonical arrays and the exact auxiliary identity}
\label{scs:auxiliary}

Local divisibility contrasts give an exact expansion of the retained sieve sum for a signed array.

\begin{lemma}[Finite contrast expansion]
\label{scs:canonical}
\label{def:scs_retained}
Fix distinct integer shifts $h_1,\ldots,h_k$, a detected index $i$,
and define $d:=k-1$.  Let $W$ be divisible by every prime dividing a
nonzero difference $h_j-h_l$, and by every prime at most $w$.
Choose a residue $b_0$ with $(b_0+h_j,W)=1$ for every $j$.
Let $B_R>0$.  A retained root is a tuple
$\mathbf r:=(r_l)_{l\ne i}$ whose product is squarefree and coprime
to $W$.  Let $y_{\mathbf r}$ be a real array with finite support.
For a prime $p\nmid W$ define
\begin{equation*}
 U_{p,l}(n):=\frac{1-p1_{p\mid n+h_l}}{p-1}.
\end{equation*}
Define the canonical coefficients and their sum by
\begin{equation*}
 \beta_{\mathbf e}
 :=B_R^{-d}(\prod_{l\ne i}\mu(e_l)e_l)
 \sum_{\substack{\mathbf r\\e_l\mid r_l\ (l\ne i)}}
 \frac{y_{\mathbf r}}{\prod_{l\ne i}\varphi(r_l)},
 \qquad
 B_y(n):=\sum_{\substack{\mathbf e\\e_l\mid n+h_l\ (l\ne i)}}
 \beta_{\mathbf e}.
\end{equation*}

One has the exact identity
\begin{equation*}
 B_y(n)=B_R^{-d}\sum_{\mathbf r}y_{\mathbf r}
 \prod_{l\ne i}\prod_{p\mid r_l}U_{p,l}(n).
\end{equation*}
No sign restriction on the array is needed.
\end{lemma}
\begin{proof}
Interchange the two finite sums.  For each coordinate,
\begin{equation*}
 \sum_{\substack{e\mid r_l\\e\mid n+h_l}}\mu(e)e
 =\prod_{p\mid r_l}(1-p1_{p\mid n+h_l}).
\end{equation*}
Divide by $\varphi(r_l)=\prod_{p\mid r_l}(p-1)$ and multiply over
the coordinates.
\end{proof}

We record the divisor-sum identity obtained by removing the detected coordinate.

\begin{lemma}[Exact erasure of a detected coordinate]
\label{lem:scs_exact_erasure}
For a squarefree outer array extended by zero outside its coprimality and support restrictions, setting the detected divisor equal to one gives the retained array
\begin{equation*}
 y^{(i)}_{\widehat{\mathbf r}_i}
 =\frac1{B_R}\sum_{a\ge1}
 \frac{y_{r_1,\ldots,r_{i-1},a,r_{i+1},\ldots,r_k}}{\varphi(a)}.
\end{equation*} If the coefficient primes are below $x^\lambda$ and $n+h_i$ is $x^\lambda$-rough, the resulting retained sum equals the outer canonical sum.
\end{lemma}

\begin{proof}
Separate the $i$th coordinate in the definition of the canonical coefficient. With its divisor equal to one, its factor $\mu(1)1$ equals one and its only dependence on the root is the factor $1/\varphi(a)$ and the array entry. Summation over $a$ absorbs one of the $k$ normalization factors $B_R^{-1}$ and gives the displayed array. Under the roughness hypothesis, each nontrivial detected divisor contains a coefficient prime below $x^\lambda$, so it cannot divide $n+h_i$. This leaves exactly the retained sum.
\end{proof}

The auxiliary sieve radii must leave room for all moduli produced by the retained roots.

\begin{lemma}[Safe radii]
\label{scs:radii}
\label{def:scs_root_radii}
For the radius bounds used by the 38-coordinate trial, define
\begin{equation*}
 \rho_* :=\frac{2624989}{10000000},\quad
 S:=\frac{1379373467}{1312494500},\quad
 r_c:=\rho_*S=\frac{1379373467}{5000000000}.
\end{equation*}
Suppose $q_{\mathbf r}:=\log_x\prod_{l\ne i}r_l\le r_c$.
For a pair bin with upper endpoint $s_j\le a$, define
\begin{equation*}
 z_j(q):=\min\{\lambda-\varepsilon_0,
                (1-s_j)/2-q-\varepsilon_0\},\quad
 Z_{\mathbf r}:=x^{z_j(q_{\mathbf r})},\quad
 G_{\mathbf r}:=\sum_{\substack{b\le Z_{\mathbf r}\\(b,W)=1}}
                    \frac{\mu^2(b)}{\varphi(b)}.
\end{equation*}

For $0\le q\le r_c$ and $s_j\le a$,
\begin{equation*}
 \frac{86101533}{5000000000}\le z_j(q)
 \le\lambda-\varepsilon_0<\lambda,
 \qquad
 s_j+2(q+z_j(q))\le1-2\varepsilon_0.
\end{equation*}
\end{lemma}
\begin{proof}
Both entries in the minimum defining $z_j$ are at least
$(1-a)/2-r_c-\varepsilon_0$; for the first entry this follows by
direct comparison with $\lambda-\varepsilon_0$.
The former number is exactly $86101533/5000000000=.0172203066$.
The upper bounds are in the definition.  Its second entry gives
$q+z_j(q)\le(1-s_j)/2-\varepsilon_0$.
\end{proof}

Allowing the auxiliary cutoff to depend on the root gives an identity adapted to this radius restriction.

\begin{lemma}[Root-dependent auxiliary identity]
\label{scs:auxiliary-identity}
Define
\begin{equation*}
 T_j(n):=B_R^{-d}\sum_{\mathbf r}\frac{y_{\mathbf r}}{G_{\mathbf r}}
 \sum_{\substack{b\le Z_{\mathbf r}\\(b,W)=1}}\mu^2(b)
 \prod_{l\ne i}\prod_{p\mid r_l}U_{p,l}(n)
 \prod_{p\mid b}U_{p,i}(n).
\end{equation*}
If $n+h_i$ is $x^\lambda$-rough, then $T_j(n)=B_y(n)$.
\end{lemma}
\begin{proof}
Each prime dividing $b$ is at most $Z_{\mathbf r}<x^\lambda$,
so $U_{p,i}(n)=1/(p-1)$ there.  For squarefree $b$, the product of
these factors is $1/\varphi(b)$.  The inner sum is consequently
$G_{\mathbf r}$ for each individual root.  Cancelling it and using
Lemma~\ref{scs:canonical} proves the identity.  A prime may divide
both $b$ and a retained root; the argument never removes those terms.
\end{proof}

\subsection{The shared-prime calculation and ordinary counting}
\label{scs:local-kernel}

We compute the local inner products for all retained and auxiliary states at a prime.

\begin{lemma}[The exact local Gram kernel]
\label{scs:kernel}
\label{def:scs_states}
At a prime $p\nmid W$, a retained-plus-auxiliary index has one of the
states
\begin{equation*}
 \mathcal S:=\{\varnothing,\{i\}\}
       \cup\{\{l\},\{i,l\}:l\ne i\}.
\end{equation*}
There are $2k$ states.  For $S\in\mathcal S$ write
$V_S(n):=\prod_{l\in S}U_{p,l}(n)$.  The $h_l$ are distinct modulo
$p$ by the definition of $W$.

Define $A:=p-1$.  Uniform averaging over $n$ modulo $p$ gives
\begin{equation*}
 K_p(S,T):=\frac1p\sum_{n\bmod p}V_S(n)V_T(n)
 =\frac{1-|S\cup T|+A|S\cap T|}{A^{|S|+|T|}}.
\end{equation*}
If instead the divisibility indicators at the different coordinates
are independent Bernoulli variables of mean $1/p$, their kernel is
\begin{equation*}
 D_p(S,T)=1_{S=T}A^{-|S|}.
\end{equation*}
Moreover, with $\delta_p:=\sum_{S,T}|K_p(S,T)-D_p(S,T)|$ and
$d_p:=\sum_{S,T}|D_p(S,T)|$,
\begin{equation*}
 \delta_p\le\frac{128k^2}{p^2},\qquad
 d_p=(1+d/(p-1))(1+1/(p-1)).
\end{equation*}
\end{lemma}
\begin{proof}
Define $m:=|S|+|T|$, $u:=|S\cup T|$, $c:=|S\cap T|$.
On the $p-u$ residues outside the indicated roots the product equals
$A^{-m}$.  At each of the $u-c$ roots occurring once it equals
$-A^{-(m-1)}$, and at each of the $c$ roots occurring twice it equals
$A^{-(m-2)}$.  Thus its average is
\begin{equation*}
 \frac{p-u-(u-c)A+cA^2}{pA^m}
 =\frac{1-u+cA}{A^m}.
\end{equation*}
In the independent model a coordinate occurring only once has mean
zero.  When $S=T$, each coordinate has second moment $1/A$, which
proves the formula for $D_p$.

For completeness, the entrywise bound can be checked by total degree.
For $m=0,1$ the two kernels agree.  For $m=2$ they agree when
$S=T$ is a singleton, and the other differences have absolute value
at most $A^{-2}$.  For $m=3$, one has $c\le1$ and $u\le3$, so the
absolute difference is at most $(2+A)/A^3\le3/A^2$.
For $m=4$, both states have size two; the bound
$A^{-2}+(3+2A)/A^4\le6/A^2$ suffices.  Thus every entry is at most
$8/A^2$.  There are $4k^2$ entries and $A\ge p/2$, giving the stated
bound.  Finally the diagonal entries of $D_p$ sum to
$1+k/A+d/A^2=(1+d/A)(1+1/A)$.
\end{proof}

Tensoring the local comparisons controls the quadratic form over a finite set of primes.

\begin{lemma}[A finite tensor comparison]
\label{scs:tensor}
Let $\mathcal P$ be a finite set of primes not dividing $W$.
For a real coefficient array $(c_{\boldsymbol S})$ indexed by
$\mathcal S^{\mathcal P}$, assume $|c_{\boldsymbol S}|\le M$.
If $Q_K$ and $Q_D$ are its quadratic forms with kernels
$\bigotimes_{p\in\mathcal P}K_p$ and
$\bigotimes_{p\in\mathcal P}D_p$, then
\begin{equation*}
 |Q_K-Q_D|
 \le M^2(\prod_{p\in\mathcal P}d_p)
       (\exp(\sum_{p\in\mathcal P}\delta_p)-1).
\end{equation*}
\end{lemma}
\begin{proof}
Write $K_p=D_p+(K_p-D_p)$ and expand the finite tensor product.
The sum of absolute values of all terms containing at least one
difference is at most
$\prod_p(d_p+\delta_p)-\prod_pd_p$.
Multiplication by $M^2$ bounds the quadratic form against any array,
including arrays with coupled cutoffs.  Since $d_p\ge1$ and
$1+v\le e^v$ for $v\ge0$, this is bounded as asserted.
\end{proof}

For the chosen coefficients, the diagonal contribution can be expressed in terms of the auxiliary denominator.

\begin{lemma}[The diagonal auxiliary energy]
\label{lem:scs_aux_energy}
For $c_{\mathbf r,b}:=y_{\mathbf r}\mu^2(b)1_{b\le Z_{\mathbf r},(b,W)=1}/G_{\mathbf r}$, extended by zero to the other states, the independent quadratic form with normalization $B_R^{-2d}$ equals
\begin{equation}
 B_R^{-2d}\sum_{\mathbf r}
 \frac{y_{\mathbf r}^{2}}{\prod_{l\ne i}\varphi(r_l)}
 \frac1{G_{\mathbf r}}.\label{scs:independent-energy}
\end{equation}
\end{lemma}

\begin{proof}
Each diagonal entry in the product kernel forces the two retained roots and the two auxiliary divisors to agree. The retained weight is $1/\prod_{l\ne i}\varphi(r_l)$, while summing the auxiliary weight gives $\sum_{b\le Z_{\mathbf r},(b,W)=1}\mu^2(b)/(\varphi(b)G_{\mathbf r}^2)=1/G_{\mathbf r}$ by Lemma~\ref{def:scs_root_radii}.
\end{proof}

The elementary counting error must remain small after the root and auxiliary variables are summed.

\begin{lemma}[An elementary bound for the counting remainder]
\label{scs:crt-error}
Suppose $|y_{\mathbf r}|\le Y$, every prime factor of a retained
root in the array support is below $x^\lambda$, and $w\to\infty$
with $W=x^{o(1)}$.
For a fixed pair bin with upper endpoint $s_j$, sum $T_j(n)^2$
over $n\in[x,2x)$, $n\equiv b_0\pmod W$, with a marked prime
pair $p<q$, $p,q>x^\lambda$, $pq\le x^{s_j}$ and $pq\mid n+h_i$.
Replacing every elementary progression count by its length divided
by its modulus incurs total error at most
\begin{equation*}
 B_R^{-2d}Y^2x^{1-2\varepsilon_0+o(1)}.
\end{equation*}
The same assertion holds with any uniformly bounded nonnegative
weight on the marked pairs.
\end{lemma}
\begin{proof}
The product of a retained root and its auxiliary index is at most
$x^{q_{\mathbf r}+z_j(q_{\mathbf r})}
\le L:=x^{(1-s_j)/2-\varepsilon_0}$.
The number of ordered $(d+1)$-tuples of positive integers with
product at most $L$ is at most $L(1+\log L)^d$.
This follows by summing $L/(a_1\cdots a_d)$ over
$1\le a_1,\ldots,a_d\le L$; it also bounds our restricted indices.
The number of ordered pairs of positive integers with product at
most $x^{s_j}$ is at most $x^{s_j}(1+s_j\log x)$.

Expand each contrast into its constant term and its divisibility
term.  The sum of absolute coefficients in a single contrast is
$(1+p)/(p-1)\le3$.  If the four index products in a squared term
have total product $M_0\le L^2$, all their primes exceed $w$,
and the number of prime appearances is at most
$\log M_0/\log(w+1)$.  The sum of absolute expansion coefficients
is therefore at most $M_0^{\log3/\log(w+1)}=x^{o(1)}$.
Also $G_{\mathbf r}\ge1$.

Every expanded term specifies congruences modulo $W$, the marked
pair and squarefree coefficient primes.  If compatible, they give
one residue class modulo the least common multiple, whose interval
count differs from its main term by at most one.  If incompatible,
both the count and its local-density main term are zero.  The marked
primes divide no coefficient index, because of the strict prime
caps.  Thus the complete local density factors as
$1/(Wpq)$ times the kernels in Lemma~\ref{scs:kernel}.
Taking absolute values of the counting errors and using the three
preceding bounds gives
\begin{equation*}
 B_R^{-2d}Y^2x^{s_j}L^2x^{o(1)}
 =B_R^{-2d}Y^2x^{1-2\varepsilon_0+o(1)}.
\end{equation*}
\end{proof}

\subsection{The four limiting inputs and their internal realization}
\label{scs:limit-inputs}

Upper weights for the prime bins give a kernel that bounds the exceptional contribution.

\begin{lemma}[Upper bin weights]
\label{lem:scs_upper_bin_weights}
\label{def:scs_limiting_inputs}
Define
\begin{equation*}
 B_x:=\frac{\varphi(W)}W\log x,\quad B_R:=\rho_*B_x,
 \quad \mathfrak P_x:=\frac{x}{\varphi(W)\log x}B_R^{-d}.
\end{equation*}
The four prerequisites for the retained arrays and their profiles are the following.
\begin{enumerate}[label=(\alph*),ref=(\alph*)]
\item\label{itm:harmonic_radius} Uniform harmonic asymptotics on the fixed radius interval:
\begin{equation*}
 \sup_{z\in[z_{min},\lambda-\varepsilon_0]}
 |\frac1{B_x}
 \sum_{\substack{b\le x^z\\(b,W)=1}}\frac{\mu^2(b)}{\varphi(b)}-z|
 \longrightarrow0,
 \qquad z_{min}:=\frac{86101533}{5000000000}.
\end{equation*}
\item\label{itm:mertens_product} A Mertens product bound:
$\prod_{w<p\le x^\lambda}(1+d/(p-1))(1+1/(p-1))\ll B_x^{d+1}$,
with $B_x\to\infty$ and $B_x=x^{o(1)}$.
\item\label{itm:harmonic_arrays} Weighted harmonic realization of the retained arrays, including
the fixed signed combinations with exact erased arrays: for the
bounded weight $f(\mathbf r):=1/z_j(q_{\mathbf r})$,
\begin{equation*}
 B_R^{-d}\sum_{\mathbf r}
 \frac{y_{\mathbf r}^2f(\mathbf r)}{\prod_{l\ne i}\varphi(r_l)}
 \longrightarrow
 \int \frac{|H(Y)|^2}{z_j(q(Y))}\,\d \nu^d(Y).
\end{equation*}
Here $H$ is the limiting retained profile and
$q(Y):=\rho_*\sum_{l\ne i}|Y_l|$.
\item\label{itm:harmonic_pairs} Prime-pair limit. For a fixed bin $(s_{j-1},s_j]$ and a
bounded piecewise continuous function $f$, one requires
\begin{equation*}
 \sum_{\substack{p<q,\ p,q>x^\lambda\\
       s_{j-1}<\log_x(pq)\le s_j}}\frac{f(\log_x(pq))}{pq}
 \longrightarrow
 \int_{s_{j-1}}^{s_j}\frac{f(s)}s
                 \log\frac{s-\lambda}{\lambda}\,\d s.
\end{equation*}
The integral is taken only over $s\ge2\lambda$.
\end{enumerate}

In the transfer theorem, replacing each bin integral by an upper bound $W_j^+$ and $q$ by an upper bound $q^+$ with $z_j(q^+)>0$ gives the upper kernel $\sum_jW_j^+/z_j(q^+)$.
\end{lemma}

\begin{proof}
For an unordered pair the smaller exponent ranges over $\lambda<u<s/2$. Integrating $[u(s-u)]^{-1}=s^{-1}(u^{-1}+(s-u)^{-1})$ on this range gives
\begin{equation*}
 \int_\lambda^{s/2}\frac{\d u}{u(s-u)}
 =\frac1s\log\frac{s-\lambda}{\lambda}.
\end{equation*} The integral weights are nonnegative and $z_j$ is nonincreasing, so both replacements increase or preserve each quotient.
\end{proof}

\subsection{Finite bands, hereditary support and the order of limits}
\label{scs:approximation}

For fine fragment bands, the mass of cells with a repeated band can be controlled by their intensities.

\begin{lemma}[The collision estimate]
\label{scs:collision}
\label{def:scs_bands}
Let the finite measure $\nu$ be
$c_\zeta$ times the law of a Poisson process of intensity $\d u/u$ on
$(0,\zeta]$, where $c_\zeta:=e^{\gamma_E}\zeta$.
Fix a positive cutoff $\xi_{\min}$ below every active fragment
threshold.  Fragments below this cutoff are retained through their
total; they are not discarded.  Above it, bounded total support
implies a uniform finite bound on the number of fragments.

Let a band partition of $[\xi_{\min},\zeta]$ contain every fixed
activation threshold, cap, and breakpoint used in the support tests.
In each coordinate replace the fragments in a band by their summed
logarithmic mass, with an empty band represented by zero.

Let $\mathcal B$ denote the event that some coordinate contains two
or more fragments in one band.  If the band intensities are
$\eta_v:=\int_{\alpha_v}^{\beta_v}\d u/u$, then
\begin{equation*}
 \nu^k(\mathcal B)\le c_\zeta^k\frac{k}{2}\sum_v\eta_v^2.
\end{equation*}
Consequently this measure tends to zero as the largest band
intensity tends to zero.
\end{lemma}
\begin{proof}
For a Poisson variable $N$ of mean $\eta$, its probability mass
formula gives
\begin{equation*}
 \E[N(N-1)]
 =e^{-\eta}\sum_{n\ge2}\frac{n(n-1)\eta^n}{n!}=\eta^2.
\end{equation*}
Since $1_{N\ge2}\le N(N-1)/2$, a union bound over coordinates
and bands proves the first assertion after multiplying by the total
mass $c_\zeta^k$.  Finally
$\sum_v\eta_v^2\le(\max_v\eta_v)\log(\zeta/\xi_{\min})$.
\end{proof}

Endpoint tests select bands on which the fragment restrictions hold throughout the cell.

\begin{lemma}[Conservative band tests]
\label{scs:band-support}
\label{def:scs_tests}
For a nonnegative nondecreasing function $\phi$ with $\phi(0)=0$,
the activated prime-fragment test has the form
\begin{equation*}
 H_{\phi,\xi}(X)
 :=\max_{u\in X,\ u>\xi}
       (\sum_{v\in X,\ v\ge u}v+\phi(u)),
\end{equation*}
with empty maximum zero.  In the band version only bands above
$\xi$ are witnesses.  Order their positive block masses as
$z_1\le\cdots\le z_m$, retaining multiplicity, and use
\begin{equation*}
 H^{\rm band}_{\phi,\xi}
 :=\max_{1\le j\le m}(\sum_{v=j}^mz_v+\phi(z_j)).
\end{equation*}

A band-tail bound $H^{\rm band}_{\phi,\xi}\le A$ implies the
prime-fragment bound $H_{\phi,\xi}\le A$.  A bound on the largest
band mass implies the same bound on every individual activated
fragment, also after applying a nondecreasing function.
The band restrictions formed from these bounds and a total-radius
bound are preserved when prime factors are deleted.
Outside $\mathcal B$, the band and individual-fragment tests agree.
\end{lemma}
\begin{proof}
Fix an activated fragment $u$ and let $j$ be the first block, in
the order by block mass, which contains a fragment at least $u$.
Then $z_j\ge u$, while every fragment in a preceding block is
less than $u$.  Hence
\begin{equation*}
 \sum_{v\in X,\ v\ge u}v+\phi(u)
 \le\sum_{v=j}^mz_v+\phi(z_j)\le A.
\end{equation*}
The assertion about the largest mass follows because each fragment
is no larger than its block.

Deletion decreases the affected block mass and the radial total.
Every ordered block mass, and thus each corresponding tail sum,
can only decrease.  Pad the list with zeros when a block disappears;
such zeros do not increase its maximum.  This proves heredity.
Unions of a smaller-radius core with these restrictions, as well as
intersections of finitely many such predicates, are hereditary too.
When there is no collision, every nonzero block is one fragment,
which gives equality of the tests.
\end{proof}

Absolute continuity of the small-fragment total controls boundaries on strata with empty bands.

\begin{lemma}[Absolute continuity on the zero-band strata]
\label{scs:stratum-density}
The total mass of the Poisson fragments in $(0,\xi]$ is finite
almost surely and has an absolutely continuous distribution.
At every fixed positive band resolution, the joint law of the
small-fragment total and all positive band masses, conditional on
which bands are empty, is absolutely continuous in those coordinates.
The same statement holds for finitely many independent coordinates.
\end{lemma}
\begin{proof}
On a band $(\alpha,\beta]$ with $0<\alpha<\beta$, the count has
mean $\eta:=\log(\beta/\alpha)$.  Conditional on count $n\ge1$,
its points are independent with density $1/(\eta u)$ on the band;
these are the finite-intensity defining properties of the Poisson
process.  Their sum has the $n$-fold convolution density.  Mixing
over the positive counts proves absolute continuity conditional
on the band being nonempty.

The small-fragment total is finite almost surely and has density
$(e^{-\gamma_E}/\xi)\rho_D(t/\xi)$ by the Poisson construction and
Lemma~\ref{scp:law}. That proof uses the insertion and renewal
identities of the proof of Lemma~\ref{scp:law}, independently of the present
band approximation.

The seed interval and the fixed positive bands are disjoint, so
their Poisson restrictions are independent.  Conditioning on the
specified empty and nonempty bands therefore yields a product of
the absolutely continuous laws just established.  Products across
the original coordinates have the same property.  Restricting to
bounded total support preserves absolute continuity.
\end{proof}

We check that the boundaries of the finite-grid trial have zero mass under the fragment measure.

\begin{lemma}[Regularity of finite-grid trials]
\label{lem:scs_grid_regularity}
Consider a bounded finite-grid trial depending on coordinate totals, finitely many largest-fragment caps, activated tail tests with finitely piecewise affine boundaries, and continuous or fixed piecewise polynomial factors with finitely many knots. At fixed band resolution and on bounded total support its discontinuity set has measure zero on each zero-band stratum.
\end{lemma}

\begin{proof}
At a fixed
band resolution and on bounded total support, there are finitely
many grid cells, orderings of the block masses and affine pieces of
the functions in its support tests.  On each piece the total, tail,
activation and cap boundaries are affine level sets.  A nonconstant
one lies in a hyperplane, hence is null by
Lemma~\ref{scs:stratum-density}.  Spline jumps likewise lie on their
finitely many knot hyperplanes.  Constraints constant on a plateau
are kept when satisfied and discarded when violated; no
positive-measure plateau is removed as a purported null boundary.
\end{proof}

Approximation from inside the hereditary domain preserves the required support conditions.

\begin{lemma}[Approximation with fixed supports]
\label{scs:approximation-proposition}
For a trial in the class of Lemma~\ref{lem:scs_grid_regularity}, its restriction to
its hereditary permitted domain is an $L^2(\nu^k)$ limit of bounded
profiles obtained from fixed bands and inward smooth approximation.
Their permitted domains satisfy the same primewise fragment tests.
If the coordinate integration operators $E_i$ are bounded on this
support, every quadratic form
\begin{equation*}
 \|U\|^2,\qquad \|1_D E_iU\|^2,
 \qquad\|K^{1/2}1_D E_iU\|^2
\end{equation*}
converges along the approximations, for every fixed measurable
$D$ and fixed bounded nonnegative $K$.
\end{lemma}
\begin{proof}
Apply the same bounded trial rules using the band tests.  This gives
a profile agreeing with the original restricted profile off
$\mathcal B$ and lying in the conservative band domain.  If the
common supremum bound is $M$, its squared $L^2$ error is at most
$4M^2\nu^k(\mathcal B)$, which tends to zero by
Lemma~\ref{scs:collision}.

At a fixed band resolution, work on one zero-band stratum at a time.
Remove a neighborhood of width $\delta$ of each nonconstant
boundary.  Its measure tends to zero as $\delta\downarrow0$:
the neighborhoods decrease to a null set and the measure is finite.
The remaining sets lie inside the permitted domain.  Trim also a
set of arbitrarily small measure so that the remaining set is
compact in its stratum.  On each continuity piece the bounded trial
may now be multiplied by a smooth cutoff supported inside that
piece and then convolved with a smooth function of sufficiently
small compact support.  Uniform continuity on the compact
remainder gives uniform convergence there.  The discarded parts
have arbitrarily small $L^2$ contribution because of the bound $M$.
There are finitely many strata and pieces, so the errors can be
summed.  This construction does not remove zero-band atoms: each
zero-band stratum is treated in its own nonzero coordinates.

Choose a band resolution making the first error less than $1/j$,
then a fixed smoothing making the second error less than $1/j$.
The resulting $U_j$ converges in $L^2$ and retains a hereditary
permitted domain by Lemma~\ref{scs:band-support}.  The nonzero set
of $U_j$ itself need not be hereditary.

Boundedness gives $E_iU_j\to E_iU$ in $L^2$.  Multiplication by
$1_D$ has norm at most one, and by $K^{1/2}$ has norm at most
$\|K\|_\infty^{1/2}$.  For any convergent vectors $f_j\to f$,
\begin{equation*}
 |\|f_j\|^2-\|f\|^2|
 \le\|f_j-f\|(\|f_j\|+\|f\|)\longrightarrow0.
\end{equation*}
Applying this to the three bounded maps proves convergence of the
displayed forms.
\end{proof}

Continuity of the erased forms allows us to choose one fixed admissible approximant once the excess is positive.

\begin{lemma}[A fixed admissible approximant with positive excess]
\label{lem:scs_positive_approximant}
In Lemma~\ref{scs:approximation-proposition} the erasure maps satisfy $\|E_iU\|^2\le c_\zeta\|U\|^2$. If $\rho_*\mathcal J(U)-I(U)=\eta>0$ and the arithmetic pairings hold for every fixed admissible approximant, there is one such approximant with excess greater than $\eta/2$ to which those pairings apply.
\end{lemma}

\begin{proof}
Cauchy--Schwarz on the erased coordinate gives $|E_iU|^2\le c_\zeta\int|U|^2\,\d \nu$ since $\nu$ has mass $c_\zeta$. Integrate over the retained coordinates. Convergence of the quadratic forms in Lemma~\ref{scs:approximation-proposition} now gives a fixed index $j_0$ with excess greater than $\eta/2$. Keeping this profile, its bands and smoothing fixed, take $x\to\infty$ in the assumed arithmetic pairings.
\end{proof}

%% file: 93_proof_c.tex
\section{Kernel bounds, support covers and the three trial weights}
\label{app:38-trial-data}
\label{sec:selfcontained_numerics}
\label{sec:numerical_repair}

We first bound the cap kernel and cover the rows where the support conditions fail. Sections~\ref{app:38-dyadics}--\ref{app:38-band-weights} specify the frozen coefficients and the two perturbations. The remaining subsections use these data to estimate the inner and exterior contributions of the trial weights.

\subsection{The cap kernel and the capped fragment law}

We need a uniform bound for the exceptional kernel and a finite way to evaluate the associated cap integrals.

\begin{lemma}[Uniform kernel and rational finite cap contractions]
\label{thm:app_d_kernel_cells}
For the kernel of Lemma~\ref{def:app_d_kernel} and $0\le q\le\rho_*S$, one has $0\le\mathcal K(q)<1097/500$. For the scaled capped fragment law and any grid with $n_0h\le3c$, each cell mass through index $n_0-1$ admits rational enclosures of arbitrarily small width. For rationally enclosable values of the cell weight, the square integral of any finite rational linear combination of the power sums in Lemma~\ref{lem:app_d_power_contraction}, multiplied by the product of the cell weights, admits arbitrarily precise rational enclosures on every retained index sum and nested cap stratum whose caps satisfy this grid condition.
\end{lemma}
\begin{proof}
Lemma~\ref{lem:exceptional-kernel-ceiling} gives the kernel bound throughout the indicated interval. Lemmas~\ref{lem:app_d_cell_mass} and~\ref{lem:app_d_rational_series} give convergent rational bounds on each cell mass. Expand the square using its original signed coefficients; a product of two power sums is another product of the same form with concatenated signatures. Apply Lemma~\ref{lem:app_d_power_contraction} to every term, then subtract the integrals at consecutive caps using Eq.~\eqref{eq:selfcontained_cap_restriction}. These are finite sums and products of enclosable numbers, so refining all input intervals makes the final width arbitrarily small.
\end{proof}

A smaller largest-fragment cap can be imposed by restricting the original fragment measure.

\begin{lemma}[Restriction to a smaller fragment cap]
\label{lem:app_d_cap_restriction}
\label{def:app_d_capped_law}
A fragment configuration is a multiset of positive numbers with finite sum.
Write $|X|:=\sum_{u\in X}u$ and let $N_X(B)$ count occurrences belonging to
$B$. For $c>0$, let $\Pi_c$ be the Poisson process with intensity $\d u/u$ on
$(0,c]$, and define $\nu_c:=e^{\gamma_E}c\,\operatorname{Law}(\Pi_c)$.

Let $h>0$ be the grid spacing for the trial under consideration. We use the cutoff $S$ and normalization $\rho_*$ of Definition~\ref{def:fixed-sieve-parameters}.

The measure $\nu_c$ is supported on finite-total configurations with finitely many fragments above each positive threshold. For $0<a<c$,

\begin{equation}
 \nu_c|_{\{\max X\le a\}}=\nu_a.\label{eq:selfcontained_cap_restriction}
\end{equation}
\end{lemma}
\begin{proof}
The number above any positive threshold has finite Poisson mean. The expected total is $\int_0^c u\,\d u/u=c$, so it is finite almost surely. Independence on $(0,a]$ and $(a,c]$ makes the latter interval empty with probability $\exp(-\log(c/a))=a/c$. Restriction of $e^{\gamma_E}c\,\operatorname{Law}(\Pi_c)$ therefore leaves $e^{\gamma_E}a\,\operatorname{Law}(\Pi_a)=\nu_a$.
\end{proof}

\subsection{A completely rational proof of the exceptional-kernel ceiling}
\label{subsec:selfcontained_kernel}

Each approximation in the kernel calculation must preserve the direction of the upper bound.

\begin{lemma}[Uniform kernel ceiling and direction of every replacement]
\label{lem:exceptional-kernel-ceiling}
\label{def:app_d_kernel}
Write $\lambda:=8639/50000$, $a:=41361/100000$, $t:=19/50$ and
$\varepsilon_0:=1/10000$. Define $\Delta:=(a-2\lambda)/1024$,
$s_j:=2\lambda+j\Delta$ and
\begin{equation*}
 L_{21}(v):=\sum_{m=1}^{21}\frac{(-1)^{m+1}v^m}{m},\quad
 W_j:=10^{-25}\lceil10^{25}\Delta\frac{12}{5}
 \frac{(s_j-t)_+}{2/5-t}\frac{L_{21}((s_j-2\lambda)/\lambda)}{s_j}\rceil.
\end{equation*}
For the same rational parameters, define on the full continuous interval
$0\le q\le\rho_*S$
\begin{equation*}
 z_j(q):=\min\{\lambda-\varepsilon_0,(1-s_j)/2-q-\varepsilon_0\},
 \qquad \mathcal K(q):=\sum_{j=1}^{1024}\frac{W_j}{z_j(q)}.
\end{equation*}

The weights $W_j$ majorize the corresponding continuous pair-bin masses.
For every $0\le q\le\rho_*S$ and every bin $j$,
\begin{equation*}
 z_j(q)\ge\frac{86101533}{5000000000}>0,
 \qquad 0\le\mathcal K(q)
 \le\frac{2193687666692684}{10^{15}}<\frac{1097}{500}.
\end{equation*}
\end{lemma}
\begin{proof}
For $0\le v<1$, integration of the finite geometric identity gives
\begin{equation*}
 L_{21}(v)-\log(1+v)=\int_0^v\frac{z^{21}}{1+z}\,\d z\ge0.
\end{equation*}
Here $a<3\lambda$, so the required $v$ is less than one.
The function $\log((s-\lambda)/\lambda)/s$ is increasing on
$[2\lambda,3\lambda]$: its derivative has numerator
$s/(s-\lambda)-\log((s-\lambda)/\lambda)>0$, since
$\log x\le x-1\le1$ for $1\le x\le2$ and
$s/(s-\lambda)\ge3/2$. The hinge $(s-t)_+$ is nondecreasing and
nonnegative. Thus its product with that density is bounded by the
upper-endpoint value throughout each bin, including the bin containing
$t$. The ceiling defining $W_j$ rounds in the upper direction.

Since $s_j\le a$ and $q\le\rho_*S$, both entries in the minimum
are at least
\begin{equation*}
 z_{\min}:=\frac{1-a}{2}-\rho_*S-\varepsilon_0
 =\frac{86101533}{5000000000};
 \qquad \lambda-\varepsilon_0>z_{\min}.
\end{equation*}
Every $W_j$ is nonnegative and every $z_j(q)$ is nonincreasing in $q$.
Consequently $\mathcal K$ is nondecreasing throughout this entire interval.
At its endpoint the exact rational calculation gives
\begin{equation*}
 \mathcal K(\rho_*S)
 =\sum_{j=1}^{1024}\frac{W_j}
 {\min\{\lambda-\varepsilon_0,(1-s_j)/2-\rho_*S-\varepsilon_0\}}
 \le\frac{2193687666692684}{10^{15}}<\frac{1097}{500}.
\end{equation*}
The displayed comparison follows by forming the $21$-term polynomials and the $1024$ upward-rounded weights as rationals, summing the quotients, and cross-multiplying. Monotonicity gives the bound on the entire interval.
\end{proof}

\subsection{Positive recurrences and omitted-count tails}
\label{subsec:selfcontained_recurrence}

The harmonic coefficients can be enclosed recursively using integer indices and directed arithmetic.

\begin{lemma}[Directed harmonic recurrence]
Let $1\le f<c$ be integers and, as formal power series, define
\begin{equation*}
 H(z):=\sum_{j=f}^{c-1}\frac{z^j}{j},\quad E(z):=e^{H(z)},\quad
 T_r(z):=H(z)^r/r!.
\end{equation*}
Writing negative-index coefficients as zero, for $n\ge1$ one has
\begin{equation*}
 nE_n=\sum_{j=f}^{c-1}E_{n-j},\qquad
 n(T_r)_n=\sum_{j=f}^{c-1}(T_{r-1})_{n-j}.
\end{equation*}
The support of $T_r$ is contained in $[rf,r(c-1)]$.
At any fixed dyadic scale $Q:=2^b$, exact integer summation followed by
floor division for lower endpoints and ceiling division for upper endpoints
gives valid enclosing coefficients, starting with $(T_0)_0=E_0=1$.
\end{lemma}
\begin{proof}
The identities follow by differentiating $E'=H'E$ and
$T_r'=H'T_{r-1}$ and comparing the coefficient of $z^{n-1}$.
Differentiation already changes $r/r!$ to $1/(r-1)!$; there is no further
factor $1/r$. Every term is nonnegative. Induction in $n$ for $E$ and
in $r$ for $T_r$ therefore preserves coefficientwise lower and upper
inequalities after division by the positive integer $n$. The support
statement follows because every exponent in a product of $r$ factors of
$H$ lies between the stated extremes.
\end{proof}

Positivity bounds the total contribution from fragment counts beyond the truncation.

\begin{lemma}[The positive omitted-count majorant]
Suppose $C_r(z)$ has coefficients in $[0,1]$. Then, coefficientwise,
\begin{equation*}
 \sum_{r>R}T_r(z)C_r(z)
 \le \frac{E(z)-\sum_{r=0}^RT_r(z)}{1-z}.
\end{equation*}
An upper enclosure for $E$ minus a lower enclosure for the unreplicated
prefix $\sum_{r=0}^RT_r$ is an upper enclosure for the numerator.
\end{lemma}
\begin{proof}
For each $r$, $0\le C_r(z)\le(1-z)^{-1}$ coefficientwise. Multiplication
by $T_r\ge0$ preserves this order, as does summation. For any given
coefficient, only finitely many $r$ contribute because $rf$ is its
minimum possible degree; hence the rearrangements require no analytic
convergence argument. If $E\le E^+$ and $P^-\le P$, then
$E-P\le E^+-P^-$. Subtracting an upper prefix would reverse the needed
inequality. The prefix here is $\sum T_r$, before multiplication by carry
polynomials or tilting; using a differently weighted prefix is not justified.
\end{proof}

\subsection{Rational cell primitives and exact finite contractions}
\label{subsec:selfcontained_primitives}

The frozen grid requires Dickman cell masses up to the third unit interval.

\begin{lemma}[Dickman cell masses through the third unit interval]
\label{lem:app_d_cell_mass}
The Dickman function is characterized by $\rho_D(u)=1$ on $[0,1]$ and
$u\rho_D'(u)=-\rho_D(u-1)$ for $u>1$. Define
$\operatorname{Li}_2(z):=\sum_{n\ge1}z^n/n^2$ for $0\le z<1$.
For $2\le u\le3$, one has

\begin{equation}
\begin{aligned}[b]
\rho_D(u)={}&1-\log u+\log(u-1)\log u-\tfrac12(\log u)^2
 -\operatorname{Li}_2(1-1/u)\\
 &+\operatorname{Li}_2(1/2)+\tfrac12(\log2)^2. \end{aligned}\label{eq:selfcontained_dickman}
\end{equation}
On $[1,2]$ it is $1-\log u$. A primitive vanishing at zero is
\begin{equation}
 D(u):=\begin{cases}
 u,&0\le u\le1,\\
 2u-u\log u-1,&1\le u\le2,\\
 u\rho_D(u)+2(u-1)-(u-1)\log(u-1)-1,&2\le u\le3.
 \end{cases}\label{eq:dickman_primitive}
\end{equation}

For a cell with $(j+1)h\le3c$, its capped mass is

\begin{equation}
 w_c(j)=c[D((j+1)h/c)-D(jh/c)].\label{eq:selfcontained_cell_mass}
\end{equation}
\end{lemma}
\begin{proof}
Integrating $u\rho_D^\prime(u)=-1$ on $[1,2]$ gives $1-\log u$. On $[2,3]$, differentiation of the series gives $\frac{\d}{\d u}\operatorname{Li}_2(1-1/u)=\log u/(u(u-1))$. Hence the derivative of the right side of Eq.~\eqref{eq:selfcontained_dickman} is $-(1-\log(u-1))/u$ and its value at $2$ is $1-\log 2$. Uniqueness for this differential equation gives the stated branch.

Indeed the three branches agree at their endpoints and their derivatives
are respectively $1$, $1-\log u$, and $\rho_D(u)$; for the last branch
use $u\rho_D'(u)=-(1-\log(u-1))$.

Lemma~\ref{scp:law} proves the Dickman-law identity for $\nu_c$
and Lemma~\ref{scp:applications} identifies this cell mass with the
scaled Poisson total law, including its normalization.

Integrating its density $\rho_D(s/c)$ over the cell gives the difference of the two primitive values times $c$.
\end{proof}

We bound the truncation error in the series used to evaluate the cell primitive at rational arguments.

\begin{lemma}[Rational enclosures for the primitive]
\label{lem:app_d_rational_series}
Every transcendental value just displayed has rational enclosures with
explicit remainders. For rational $x>0$, define $y:=(x-1)/(x+1)$. Then
\begin{align}
 |\log x-2\sum_{n=0}^{M-1}\frac{y^{2n+1}}{2n+1}|
 &\le\frac{2|y|^{2M+1}}{(2M+1)(1-y^2)},\label{eq:log_series_remainder}\\
 0\le\operatorname{Li}_2(z)-\sum_{n=1}^M\frac{z^n}{n^2}
 &\le\frac{z^{M+1}}{(M+1)^2(1-z)}\qquad(0\le z<1).\label{eq:dilogarithm_series_remainder}
\end{align}
\end{lemma}
\begin{proof}
Eq.~\eqref{eq:log_series_remainder} follows by integrating the geometric series for $2/(1-y^2)$;
for Eq.~\eqref{eq:dilogarithm_series_remainder}, bound $1/n^2$ in its tail by $1/(M+1)^2$ and sum a geometric
series. Rational interval addition and multiplication now enclose
Eq.~\eqref{eq:selfcontained_dickman}, Eq.~\eqref{eq:dickman_primitive}, and Eq.~\eqref{eq:selfcontained_cell_mass}
by rational endpoints. A difference of primitive intervals is
formed as $[a_-,a_+]-[b_-,b_+]=[a_--b_+,a_+-b_-]$; subtracting matching
endpoints would not be valid.
\end{proof}

At a fixed sum of the retained indices, coefficient extraction combines all compatible coordinate cells.

\begin{lemma}[Contraction on a fixed retained index sum]
\label{lem:app_d_power_contraction}
Fix a real cell weight $g$, a positive integer cutoff $n_0$, and a nonnegative integer $e$. Define
\begin{equation*}
 A_{c,e}(z):=\sum_{j=0}^{n_0-1}
 g((j+1/2)h)^2((j+1/2)h)^e w_c(j)z^j.
\end{equation*}
For $d$ coordinates write
$P^{(d)}_\sigma(t):=\prod_{p\in\sigma}\sum_{i=1}^d t_i^p$.
For a signature $\sigma:=(p_1,\ldots,p_m)$ and $0\le r<n_0$, the integral of
$\prod_{i=1}^d g(t_i)^2P^{(d)}_\sigma(t)$ over $d$ coordinates, with their
index sum $r$ and every fragment capped by $c$, equals
\begin{equation*}
 \sum_{\pi}(d)_{|\pi|}[z^r]
 A_{c,0}(z)^{d-|\pi|}
 \prod_{B\in\pi}A_{c,\sum_{j\in B}p_j}(z),
\end{equation*}
where $\pi$ ranges over partitions of $\{1,\ldots,m\}$ with at most $d$
blocks and $(d)_b:=d(d-1)\cdots(d-b+1)$.
\end{lemma}
\begin{proof}
To prove this, expand each power sum and group the coordinate assignments
according to which indices have the same owner. A partition with $b$
blocks has exactly $(d)_b$ injections of its distinct blocks into the
coordinates. Fubini and coefficient extraction impose the total-index
condition. This proves the formula, including diagonal assignments and
all their multiplicities. The empty signature gives $[z^r]A_{c,0}^d$.

Nested cap strata are obtained by subtracting the same positive moment
at consecutive cap levels. On each stratum, form the complete signed coefficient vector and then square it. For a marginal with $d$ retained coordinates, define $P_p(Y):=\sum_{i=1}^d t_i^p$ and expand
\begin{equation*}
 \prod_{p\in\sigma}(P_p(Y)+t^p)
 =\sum_{J\subseteq\{1,\ldots,m\}}
    t^{\sum_{j\in J}p_j}\prod_{j\notin J}P_{p_j}(Y)
\end{equation*}
and integrate the erased coordinate with $g(t)w_c(j)$ rather than
$g(t)^2w_c(j)$. Its coefficients are added with their signs before the
remaining square and contraction. These are finite identities; using
interval versions requires directed arithmetic at every operation.
They provide a rigorous reduction of the cap forms but do not certify
the claimed endpoints until the full contractions and their error bounds
have actually been evaluated.
\end{proof}

Changes in the fibre vectors across adjacent indices enter the Gram estimate through their jumps.

\begin{lemma}[A Gram enclosure retaining every jump]
Let $v_r$ be any finite sequence of real vectors, $a\le r\le b$, and fix
$r_0\in[a,b]$. With $L:=\max(r_0-a,b-r_0)$,
\begin{equation}
 (v_r-v_{r_0})(v_r-v_{r_0})^{\top}
 \preceq L\sum_{j=a}^{b-1}(v_{j+1}-v_j)(v_{j+1}-v_j)^{\top}.\label{eq:vector_increment_bound}
\end{equation}
For every $\eta>0$, $v_rv_r^{\top}$ is consequently bounded above by
$(1+\eta)v_{r_0}v_{r_0}^{\top}$ plus $(1+1/\eta)$ times the right-hand side of Eq.~\eqref{eq:vector_increment_bound}.
\end{lemma}
\begin{proof}
Test against a vector $z$. Telescoping expresses
$z^{\top}(v_r-v_{r_0})$ as a signed sum of at most $L$ consecutive increments.
Cauchy--Schwarz bounds its square by $L$ times the sum of their squares;
adding the remaining nonnegative squares gives Eq.~\eqref{eq:vector_increment_bound}.
The second assertion is $(a+b)^2\le(1+\eta)a^2+(1+1/\eta)b^2$ after
another test against $z$. Each jump contributes its increment to this sum.

For blocks of $48$ fine cells, write every index as $48q_i+e_i$ with $0\le e_i\le47$. Summation gives the interval $[48q,48q+47d]$ for $q=\sum_iq_i$. Intersecting it with each original window and spline span therefore permits the stated Gram bound on the complete signed marginal.

\end{proof}

\subsection{Balanced offenders and the cover of failed rows}

To bound the mass lost when a row fails, we identify fragment occurrences that witness the failure.

\begin{lemma}[A kernel witness for every capped row failure]
\label{thm:row_failure_witness}
Let a configuration fail an outer or inner row of Lemma~\ref{def:balanced_row_failure}. Choose its radial group as in Lemma~\ref{def:cover_parameters}, and suppose all its marks are at most the group cap $z$. At least one low, rank, or high kernel of Lemma~\ref{def:cover_kernels} is at least one on the configuration, within its assigned radial interval. A rank witness has two distinct occurrences of joint mass at least $(U+(m-1)l)/m$, and a high witness has three of joint mass greater than $3p$.
\end{lemma}
\begin{proof}
By Lemma~\ref{scr:balanced}, some occurrence $q>\xi_R$ has at least two occurrences at least $q$ and satisfies Eq.~\eqref{eq:balanced_row_failure}. Since $m\ge m_R$, $\xi\le\xi_R$ and $U\le\operatorname{threshold}(R)$, this occurrence satisfies Eq.~\eqref{eq:group_failure_threshold}. Lemma~\ref{scr:kernel_cover} supplies the asserted kernel and its mass bound. For rank and high records, the assigned radial interval is that of the group. In the low case $q\le u_c$ and Eq.~\eqref{eq:balanced_row_failure} gives
\begin{equation*}
 S_X\ge T_X(q)>\operatorname{threshold}(R)-(m_R-1)u_c.
\end{equation*}
The row failure and its radial-group assignment also give $S_X>\operatorname{core}(R)$ and $S_X>a_G$. Thus Eq.~\eqref{eq:low_record_threshold} gives $S_X>a_c$, and the shared upper bound holds by the radial assignment.
\end{proof}

A witness in a low bin forces the total fragment size into a narrower radial interval.

\begin{lemma}[Radial restriction for a low witness]
\label{lem:reorg_low_radius}
\label{def:balanced_row_failure}
\label{def:cover_kernels}
\label{def:cover_parameters}
For a configuration $X:=(X_1,\ldots,X_d)$, count fragment occurrences with multiplicity and define
\begin{equation*}
 S_X:=\sum_i|X_i|,\qquad
 T_X(q):=\sum_i\sum_{v\in X_i,\ v\ge q}v,
 \qquad N_X(B):=\sum_i N_{X_i}(B).
\end{equation*}
For each row $R$, write $o_R$ for its order, $\xi_R$ for its activation, $L_R$ for its plateau, $(a_R,b_R)$ for its outer and inner core radii, and $(A_R,C_R)$ for its outer and inner thresholds.
Define $m_R:=2$ if $o_R\le2$ and $m_R:=5/2$ otherwise. For order three define
\begin{equation*}
 d_R(q):=\min\{3q/2,L_R\},\qquad e_R(q):=3q-d_R(q).
\end{equation*}
An outer row fails if $S_X>a_R$ and some occurrence $q>\xi_R$
satisfies
\begin{equation}
 \begin{cases}
 T_X(q)+q>A_R,&o_R\le2,\\
 T_X(q)+d_R(q)>A_R\ \hbox{or}\ e_R(q)>C_R,&o_R=3.
 \end{cases}\label{eq:outer_row_failure}
\end{equation}
An inner row of order at least two fails if $S_X>b_R$ and some
occurrence $q>\xi_R$ satisfies
\begin{equation}
 \begin{cases}
 T_X(q)+q>C_R,&o_R=2,\\
 T_X(q)+e_R(q)>C_R\ \hbox{or}\ d_R(q)>A_R,&o_R=3.
 \end{cases}\label{eq:inner_row_failure}
\end{equation}
Order-one inner rows impose no condition. These tests use the actual marks.

For a group of rows, let $m,\xi,U,p,z$ denote its order parameter, activation, threshold, split point, and hard cap. Let $(a,b]$ be its radial interval. A low or rank record $c$ has an interval $(l,u]$; a low record also has a witness upper bound $\widehat u$ and slope $\beta$. Write $L_l(X):=\sum_i\sum_{v\in X_i,\,v\le l}v$. The three kernels are
\begin{align*}
 W_c^{\rm low}(X)&:=N_X((l,u])\exp(\beta[S_X+(m-1)\widehat u-U-L_l(X)]),\\
 W_c^{\rm rank}(X)&:=\int_{(l,u]}\mathbf1_{\{N_X((q,\infty))=0\}}\mathbf1_{\{N_X(((U-q)/m,q])\ge2\}}\,\d N_X(q),\\
 W_c^{\rm high}(X)&:=\binom{N_X((p,\infty))}{3}.
\end{align*}

The following are conditions on the assigned rows and intervals. The grid spacing is $h>0$.
\begin{enumerate}[label=(\alph*),ref=(\alph*)]
\item\label{itm:group_intervals} Every group has
\begin{equation}
 h<\xi<p,\qquad m\ge1,\qquad z+mp\le U,
 \qquad p<U/(m+1).\label{eq:group_split_conditions}
\end{equation}
Its low intervals $(l,u]$ form a contiguous cover of $(\xi,p]$;
its rank intervals form a contiguous cover of $(U/(m+1),z]$.
For every low record $h<l<u\le\widehat u$, $u\le p$,
and $\beta\ge0$. Every rank record has $h<l<u\le z$.
\item\label{itm:group_row_assignment} The group has $m\ge m_R$, $\xi\le\xi_R$ and
$U\le A_R$ (outer), or $U\le C_R$ (inner), for every row assigned
to it. When two radial groups $G_0,G_1$ cover a role, assume that they assign each failed row at total $S_X$ to a group with $a<S_X\le b$. The corresponding endpoint conditions are
\begin{equation*}
 a_1=b_0,\qquad a_0\le\operatorname{core}(R),\qquad
 R\in G_0\ \hbox{or}\ b_0\le\operatorname{core}(R),
 \qquad R\in G_1.                                      
\end{equation*}
The relevant shell upper endpoint is at most $b_1$.
\item\label{itm:group_owner_caps} For every assigned row the group cap $z$ obeys the owner
inequalities below. When $o_R\le2$ these are $2z\le A_R$ for an
outer group and $2z\le C_R$ for an inner group. When $o_R=3$ they are
\begin{equation}
\begin{array}{ll}
 z+d_R(z)\le A_R,\quad e_R(z)\le C_R,&\text{outer},\\
 z+e_R(z)\le C_R,\quad d_R(z)\le A_R,&\text{inner},
\end{array}
\qquad 0<C_R\le 7L_R/3.\label{eq:plateau_cap_conditions}
\end{equation}
Assume $\xi_R>h$ for every row.
\item\label{itm:group_low_records} For a low record $c$ in group $G$, let $a_c$ and $a_G$ be the record and group lower radii. Each assigned row with $\xi_R<u_c$ must be listed in that record and satisfy
\begin{equation}
 a_c\le\max\{a_G,\operatorname{core}(R),
         \operatorname{threshold}(R)-(m_R-1)u_c\}.\label{eq:low_record_threshold}
\end{equation}
Here the row threshold is $A_R$ or $C_R$ according to the role.
Rank and high records have the unmodified lower radius $a_G$.
All records in one group share its upper radius.
\end{enumerate}

If $q\le u_c$ and $T_X(q)+(m_R-1)q>\operatorname{threshold}(R)$, then $S_X>\operatorname{threshold}(R)-(m_R-1)u_c$.
\end{lemma}
\begin{proof}
Each fragment is nonnegative, hence $T_X(q)\le S_X$. Also $m_R-1\ge0$, so $(m_R-1)q\le(m_R-1)u_c$. The strict witness inequality now gives the claim.
\end{proof}

For a failed row within its cap, the ordered marks identify an occurrence that violates the tail threshold.

\begin{lemma}\label{scr:balanced}
Under the assigned-row conditions of Lemma~\ref{def:cover_parameters}, suppose every mark is at most the assigned group cap $z$ and a row
fails as in Eq.~\eqref{eq:outer_row_failure} or Eq.~\eqref{eq:inner_row_failure}. There is an occurrence $q>\xi_R$ such that
at least two occurrences are at least $q$, and
\begin{equation}
 T_X(q)+(m_R-1)q>\operatorname{threshold}(R).\label{eq:balanced_row_failure}
\end{equation}
\end{lemma}
\begin{proof}
Use the assigned-row conditions of Lemma~\ref{def:cover_parameters}. Both $d_R(q)$ and $e_R(q)=\max\{3q/2,3q-L_R\}$ are nondecreasing.
Thus Eq.~\eqref{eq:plateau_cap_conditions}, evaluated at $z$, also holds at the offending $q\le z$.
The cross inequality in Eq.~\eqref{eq:outer_row_failure} or Eq.~\eqref{eq:inner_row_failure} is therefore impossible.
If there were just one occurrence at least $q$, its inclusive tail
would equal $q$ and the remaining violation would contradict the
owner inequality. Hence there are at least two, and $T_X(q)\ge2q$.

For orders one and two Eq.~\eqref{eq:balanced_row_failure} is the violation itself. For an outer
order-three row use $d_R(q)\le3q/2$. For an inner order-three row,
if $3q/2\le L_R$ then $e_R(q)=3q/2$. If $3q/2>L_R$, then
\begin{equation*}
 T_X(q)+3q/2\ge7q/2>7L_R/3\ge C_R.
\end{equation*}
This proves Eq.~\eqref{eq:balanced_row_failure} also in the saturated part of the plateau.
The argument allows repeated mark values.
\end{proof}

We classify these occurrences into three events that can be bounded by explicit kernels.

\begin{lemma}[Three-kernel cover]\label{scr:kernel_cover}
Suppose a group has Eq.~\eqref{eq:group_split_conditions}, all marks are at most $z$, and an occurrence
$q>\xi$ has at least two occurrences at least $q$ and satisfies
\begin{equation}
 T_X(q)+(m-1)q>U.\label{eq:group_failure_threshold}
\end{equation}
Then either one of its low kernels, one of its rank kernels, or its
high kernel is at least one. For a rank kernel, two distinct occurrences
have combined mass at least $(U+(m-1)l)/m$. For the high kernel, three
distinct occurrences have combined mass greater than $3p$.
\end{lemma}
\begin{proof}
If $q\le p$, choose the low interval $(l,u]$ containing $q$.
It contains at least one occurrence. Since $q>l$, the inclusive tail
is at most $S_X-L_l(X)$, and $q\le u\le\widehat u$. Consequently
\begin{equation*}
 S_X-L_l(X)+(m-1)\widehat u-U>0.
\end{equation*}
Its exponential with nonnegative exponent coefficient $\beta$ is at
least one, proving the low-kernel assertion.

Suppose $q>p$. If there are at least three occurrences above $p$,
the high kernel $\binom{N_X((p,\infty))}{3}$ is at least one and
the mass assertion is immediate. Otherwise there are exactly two
occurrences above $p$. The at-least-two hypothesis on $q$ forces
them both into its inclusive tail. Call their values $v\ge q$ and
$w=q$, retaining occurrence identities when $v=w$. They are the
two largest marks, and Eq.~\eqref{eq:group_failure_threshold} says $v+mw>U$. It follows that
\begin{equation*}
 v>U/(m+1),\qquad w>(U-v)/m\ge (U-z)/m\ge p.
\end{equation*}
Choose the rank interval $(l,u]$ containing $v$. There is no mark
greater than $v$, and the count in $((U-v)/m,v]$ is at least two,
including the marked largest occurrence. That occurrence contributes
one to the rank integral defining the kernel. Finally, since $m\ge1$,
\begin{equation*}
 v+w>\frac{U+(m-1)v}{m}\ge\frac{U+(m-1)l}{m}.
\end{equation*}
These arguments allow both marked occurrences to belong to one
coordinate, as required.
\end{proof}

\subsection{Grid, shells and knots}

We fix the conversion from grid indices to physical prime exponents for evaluating all three trial weights.

\begin{lemma}[Evaluation on the grid]
\label{lem:reorg_grid}
\label{def:trial_grid_shells}
\label{def:trial_spline_knots}
Let $h:=S/393216$ denote the normalized grid step and let $\Delta:=\rho_*h$ denote one grid step in physical prime-exponent units. For $D$ coordinates write $r:=\sum_i j_i$, where $j_i$ is the index of coordinate $i$. In the table, both index endpoints are included. An entry $m$ caps each fragment at $mh$ in normalized units, or $m\Delta$ in physical units. The outer shell mask is intersected with each component cap in the formula for $F_{38}^{\rm cell}$.

\begin{longtable}{@{}lrrrr@{}}
\toprule Shell & $D$ & $r_{\min}$ & $r_{\max}$ & $m$ \\
\midrule\endfirsthead
\toprule Shell & $D$ & $r_{\min}$ & $r_{\max}$ & $m$ \\
\midrule\endhead
\bottomrule\endfoot
Outer & 38 & 0 & 352698 & 246256 \\
Outer & 38 & 352699 & 376450 & 196608 \\
Outer & 38 & 376451 & 393177 & 186253 \\
Base & 37 & 0 & 334254 & 246256 \\
Base & 37 & 334255 & 343164 & 177542 \\
Base & 37 & 343165 & 355048 & 140306 \\
Enlarged & 37 & 0 & 336275 & 246256 \\
Enlarged & 37 & 336276 & 343170 & 179967 \\
Enlarged & 37 & 343171 & 359897 & 141724 \\
Full & 37 & 0 & 393177 & 246256 \\
Subtraction & 37 & 0 & 352699 & 246256 \\
Subtraction & 37 & 352700 & 371672 & 186491 \\
\end{longtable}

The following knots are in increasing order. Each entry occurs with its indicated multiplicity. For the cubic B-splines use zero-based indices $j=0,\ldots,21$.

\begin{longtable}{@{}cr@{}}
\toprule Knot & Multiplicity \\
\midrule\endfirsthead
\toprule Knot & Multiplicity \\
\midrule\endhead
\bottomrule\endfoot
$\frac{3}{20}$ & 4 \\
$\frac{1}{4}$ & 1 \\
$\frac{7}{20}$ & 1 \\
$\frac{9}{20}$ & 1 \\
$\frac{11}{20}$ & 1 \\
$\frac{13}{20}$ & 1 \\
$\frac{3}{4}$ & 1 \\
$\frac{33}{40}$ & 1 \\
$\frac{7}{8}$ & 1 \\
$\frac{37}{40}$ & 1 \\
$\frac{324809441462533}{344528493755500}$ & 4 \\
$\frac{49}{50}$ & 1 \\
$\frac{16262888471886818524688913778251703267}{16161921199408696007503616565983946000}$ & 4 \\
$\frac{1379373467}{1312494500}$ & 4 \\
\end{longtable}

For consecutive knots $s_i$, start with $B_{i,0}(u):=\mathbf 1_{[s_i,s_{i+1})}(u)$ and use
\begin{equation}
 B_{i,p}(u):=\frac{u-s_i}{s_{i+p}-s_i}B_{i,p-1}(u)
 +\frac{s_{i+p+1}-u}{s_{i+p+1}-s_{i+1}}B_{i+1,p-1}(u)
 \qquad(1\le p\le3),\label{eq:spline_basis_recurrence}
\end{equation}
with a zero summand for a zero denominator. The right endpoint is excluded, as in the degree-zero convention.

The shell tests and the cubic basis values are uniquely determined at each grid point, including every repeated knot.
\end{lemma}
\begin{proof}
The integer sum $r$ determines each shell test by comparison with its inclusive endpoints. For the basis functions the half-open interval convention gives unique values in degree zero, including at the knots. At each of the next three degrees the recurrence in Eq.~\eqref{eq:spline_basis_recurrence} uses only the preceding degree. Its zero-denominator convention determines both summands even at a repeated knot.
\end{proof}

\subsection{The frozen coefficients}
\label{app:38-dyadics}

The frozen spline is specified by three dyadic coefficients at each knot for every signature, starting with signatures zero through six.

\begin{lemma}[Dyadic data for signatures 0 through 6]
\label{lem:reorg_dyadics_0}
\label{def:trial_signature_indices}
\label{def:trial_dyadics}
Index the signatures $\sigma$ by $s$ in the order below. The three column pairs in the coefficient table correspond, in order, to cap indices $141720$, $177528$ and $246256$. The entries are $v_{a,\sigma,j}$ before multiplication by $38^{\sum_{e\in\sigma}e-|\sigma|}$.

\begin{longtable}{@{}rlrl@{}}
\toprule $s$ & $\sigma$ & $s$ & $\sigma$ \\
\midrule\endfirsthead
\toprule $s$ & $\sigma$ & $s$ & $\sigma$ \\
\midrule\endhead
\bottomrule\endfoot
0 & $\varnothing$ & 11 & $(7)$ \\
1 & $(2)$ & 12 & $(2,5)$ \\
2 & $(3)$ & 13 & $(3,4)$ \\
3 & $(4)$ & 14 & $(2,2,3)$ \\
4 & $(2,2)$ & 15 & $(8)$ \\
5 & $(5)$ & 16 & $(2,6)$ \\
6 & $(2,3)$ & 17 & $(3,5)$ \\
7 & $(6)$ & 18 & $(4,4)$ \\
8 & $(2,4)$ & 19 & $(2,2,4)$ \\
9 & $(3,3)$ & 20 & $(2,3,3)$ \\
10 & $(2,2,2)$ & 21 & $(2,2,2,2)$ \\
\end{longtable}

Each coefficient is an exact dyadic rational. In the table an entry $(m,e)$ means $m\,2^e$, with the sign included in $m$; zero is written $(0,0)$. For example, the first entry gives $-1206650870225987\,2^{-45}$.

\begingroup\footnotesize\setlength{\tabcolsep}{3pt}

\begin{longtable}{@{}rrrrrrrr@{}}
\toprule $s$ & $j$ & $m_1$ & $e_1$ & $m_2$ & $e_2$ & $m_3$ & $e_3$ \\
\midrule\endfirsthead
\toprule $s$ & $j$ & $m_1$ & $e_1$ & $m_2$ & $e_2$ & $m_3$ & $e_3$ \\
\midrule\endhead
\bottomrule\endfoot
0 & 0 & -1206650870225987 & -45 & -2413062584987635 & -46 & -603121253483115 & -44 \\
0 & 1 & -2853531773085265 & -42 & -2853531602058693 & -42 & -5707061988656333 & -43 \\
0 & 2 & -522873216244183 & -39 & -8365971589314421 & -43 & -8365971586451571 & -43 \\
0 & 3 & -306378314509081 & -39 & -612756921786607 & -40 & -1225513837310791 & -41 \\
0 & 4 & -3255519316278827 & -44 & -6513345273321195 & -45 & -6513260975353517 & -45 \\
0 & 5 & 5972349869526355 & -48 & 2866220692730817 & -47 & 5740243849045915 & -48 \\
0 & 6 & 630406425226361 & -43 & 2360680522099445 & -45 & 4712996884219811 & -46 \\
0 & 7 & 6319200191352099 & -47 & 5256296067675667 & -47 & 5194735825138205 & -47 \\
0 & 8 & 680965065791645 & -45 & 2131382456688567 & -47 & 6911532933391371 & -49 \\
0 & 9 & 5422012269256347 & -53 & 6585728351141817 & -49 & 6553716539170469 & -50 \\
0 & 10 & -670268973559581 & -46 & 8055937725017309 & -50 & 1169040338442987 & -48 \\
0 & 11 & 1037513167142375 & -51 & -997286762390449 & -50 & -3076214294187979 & -50 \\
0 & 12 & -1148318312965813 & -47 & 3082535868830045 & -50 & 1839659138286037 & -50 \\
0 & 13 & -7325135264083181 & -50 & 41771937143401 & -44 & 6422671001134811 & -53 \\
0 & 14 & -223341476354649 & -45 & 4973592107414153 & -52 & 6326546450103233 & -59 \\
0 & 15 & -8698103539320541 & -50 & -6726792806578637 & -54 & -6415146010299571 & -52 \\
0 & 16 & -4053670247359781 & -49 & 8629593264092995 & -55 & -4640575579106813 & -54 \\
0 & 17 & -1718711591978501 & -48 & -2620847949542817 & -50 & -3168681953063111 & -50 \\
0 & 18 & -35675206230679 & -42 & -4087112116425695 & -53 & -3435086876119761 & -52 \\
0 & 19 & -1285014700424607 & -47 & -8254872382159751 & -52 & -311157312444005 & -47 \\
0 & 20 & -534321205064333 & -46 & -2678013761645195 & -50 & -806566937422941 & -48 \\
0 & 21 & -1029352337583309 & -47 & -581919034764551 & -48 & -5293493483000487 & -51 \\
1 & 0 & -8530452609031643 & -38 & -66634249290641 & -31 & -8529276667894407 & -38 \\
1 & 1 & -5307388695411505 & -41 & -2653682007310087 & -40 & -5307363126053181 & -41 \\
1 & 2 & 8250602468935053 & -42 & 4125301032640019 & -41 & 4125301047030797 & -41 \\
1 & 3 & 2770503213934763 & -45 & 692583871404905 & -43 & 5540671183147125 & -46 \\
1 & 4 & -1283848242619285 & -42 & -2571611745320601 & -43 & -5142681228772601 & -44 \\
1 & 5 & -4727898522304971 & -44 & -4764313808295533 & -44 & -4762084510432185 & -44 \\
1 & 6 & -4856858440840559 & -45 & -5050428861120039 & -45 & -5062926100159989 & -45 \\
1 & 7 & -2825254072350679 & -46 & -3176461476832039 & -46 & -1612666346855951 & -45 \\
1 & 8 & -6697164582076633 & -50 & -4708229780638587 & -49 & -6099441290242109 & -49 \\
1 & 9 & 2598374214407959 & -52 & 6680401974852283 & -51 & -1209085495128899 & -50 \\
1 & 10 & 1730682282668597 & -49 & 6880718211762845 & -50 & 308389567862739 & -46 \\
1 & 11 & 6007898846186811 & -50 & 5986670334680385 & -50 & 4790377538764667 & -50 \\
1 & 12 & 2261701091960957 & -49 & 6438072332778989 & -50 & 5709108917613865 & -50 \\
1 & 13 & 1178148780021805 & -48 & 1588347351402689 & -48 & 5266412339758695 & -50 \\
1 & 14 & 2676546045980629 & -49 & 1571034595977509 & -48 & 2659518666070297 & -49 \\
1 & 15 & 4722145017786593 & -50 & 5740782141740821 & -50 & 4634627327070619 & -50 \\
1 & 16 & 3212214594248231 & -50 & 4798461985566021 & -50 & 1978473445769183 & -49 \\
1 & 17 & 8544575312401375 & -51 & 5375991415839901 & -50 & 2278188808719109 & -49 \\
1 & 18 & 915117647672475 & -48 & 2353682189357015 & -49 & 4319860399937585 & -50 \\
1 & 19 & 545346958091597 & -47 & 331533066698335 & -46 & 2365741595948499 & -49 \\
1 & 20 & 7999777702276593 & -51 & 4544069333897725 & -50 & 7819696259304505 & -51 \\
1 & 21 & 6874518650825563 & -51 & 7737791262649515 & -51 & 6905505485383071 & -51 \\
2 & 0 & 5107750346185663 & -37 & 1275355881503601 & -35 & 319280256776883 & -33 \\
2 & 1 & 729135095304949 & -37 & 1458256872486703 & -38 & 729136337847637 & -37 \\
2 & 2 & -2756718272792497 & -43 & -689179606199845 & -41 & -5513435989862441 & -44 \\
2 & 3 & -810220314185163 & -43 & -1620580175245389 & -44 & -6482320698180133 & -46 \\
2 & 4 & -6026017863627873 & -48 & -6143384611184483 & -48 & -6131484133049359 & -48 \\
2 & 5 & 8009165217849527 & -49 & 3702354838261109 & -48 & 7460471733676337 & -49 \\
2 & 6 & 710099949351439 & -45 & 5199423703261795 & -48 & 5148612300939747 & -48 \\
2 & 7 & 6456179248257563 & -49 & 2935235383903181 & -48 & 1437768520888815 & -47 \\
2 & 8 & 5376863487223315 & -50 & 2713739953743311 & -49 & 4640672994114761 & -50 \\
2 & 9 & 5039245446589319 & -51 & 6522706054523341 & -51 & 4508791890266447 & -51 \\
2 & 10 & 5384737948784645 & -52 & 3406268022163961 & -51 & 5152057937709779 & -52 \\
2 & 11 & 7277251903817007 & -53 & 7929913578907749 & -53 & 1548963389163735 & -51 \\
2 & 12 & 385896351742533 & -49 & 4110732204671201 & -52 & 7108170910002831 & -53 \\
2 & 13 & 566524040758537 & -49 & 5332105464563533 & -52 & 4670606209747069 & -52 \\
2 & 14 & 8796633725128711 & -55 & 157309759350493 & -48 & 8842139131618481 & -54 \\
2 & 15 & -3311750297656475 & -56 & 1636598621757557 & -53 & 629512321855613 & -52 \\
2 & 16 & 8323893624195085 & -56 & 3367057934143029 & -54 & 6644964780199427 & -55 \\
2 & 17 & -4594244939765933 & -55 & -3487606841040341 & -55 & -222035929114981 & -51 \\
2 & 18 & 663511201708237 & -53 & 1003694417277227 & -56 & 8140025772826061 & -62 \\
2 & 19 & -2344490390169135 & -53 & -1023922151734203 & -51 & -4010940040801405 & -53 \\
2 & 20 & -3541566297003945 & -53 & -5485835527277491 & -53 & -5337690065280077 & -53 \\
2 & 21 & -618983335744813 & -51 & -6945753330818401 & -54 & -6694567820128443 & -54 \\
3 & 0 & -6023062796825717 & -37 & -757600355038287 & -34 & -6024780437277729 & -37 \\
3 & 1 & -892451903679877 & -38 & -7139849359159841 & -41 & -7139622269849639 & -41 \\
3 & 2 & 8511205252753011 & -45 & 8511203762705237 & -45 & 132987580503767 & -39 \\
3 & 3 & 8519850869046819 & -49 & 4258570432706715 & -48 & 8517140910271393 & -49 \\
3 & 4 & 4975262237205059 & -50 & 2405515566260767 & -49 & 302245273438209 & -46 \\
3 & 5 & 2531377656186465 & -51 & 4161413885803317 & -52 & 4290196565812113 & -52 \\
3 & 6 & -685964498577997 & -52 & -5774765603342825 & -54 & -3224556413888283 & -53 \\
3 & 7 & -8910440807874087 & -55 & -5509894027269563 & -54 & -1492205872407435 & -52 \\
3 & 8 & -946323564928363 & -53 & -8299937263024713 & -57 & -2347070773270385 & -54 \\
3 & 9 & -6156613964001281 & -56 & -7455942889450389 & -58 & -3441993010076315 & -55 \\
3 & 10 & -3062603505912641 & -56 & -8396659694864485 & -58 & -1017319417930357 & -54 \\
3 & 11 & -6699283858465671 & -58 & -4581503506910737 & -58 & -7745139147351885 & -58 \\
3 & 12 & -8408174056796539 & -58 & -6889303085738551 & -58 & -4554952236589385 & -57 \\
3 & 13 & -5984121939847051 & -57 & -2904804501026301 & -56 & -1574747291925227 & -55 \\
3 & 14 & -5282930857126437 & -60 & 6450314379977177 & -60 & 534725621478559 & -55 \\
3 & 15 & -5236685808395931 & -57 & -525481872877249 & -54 & -794716403603361 & -56 \\
3 & 16 & -5248763960041169 & -57 & -5160534836776995 & -57 & -4536931213736741 & -58 \\
3 & 17 & -1368599540541055 & -56 & -815600016329185 & -55 & -1286469439926261 & -58 \\
3 & 18 & -7287169727891993 & -58 & -4378660215452039 & -58 & -6041426107176037 & -59 \\
3 & 19 & -7463432004641587 & -61 & 8287204717327427 & -60 & 5362777732397009 & -58 \\
3 & 20 & 5242498716870055 & -58 & 3661705742558117 & -57 & 5570945514610679 & -57 \\
3 & 21 & 2801980441373121 & -57 & 6760552905634645 & -58 & 2336273363335919 & -56 \\
4 & 0 & 1550078759445775 & -32 & 6174197065875477 & -34 & 6194830207823761 & -34 \\
4 & 1 & 3087527201857397 & -37 & 6174831663911905 & -38 & 3087500216330877 & -37 \\
4 & 2 & -1539584519221611 & -39 & -6158339044026591 & -41 & -6158338291649909 & -41 \\
4 & 3 & 6793929085072545 & -44 & 3396550734892523 & -43 & 6793101489603833 & -44 \\
4 & 4 & 3542658410577573 & -44 & 439326700456669 & -41 & 219917608903439 & -40 \\
4 & 5 & 730891647139683 & -44 & 5552582330513925 & -47 & 5593852234702159 & -47 \\
4 & 6 & -4695710139068309 & -48 & -5409913677938721 & -48 & -5578733672178919 & -48 \\
4 & 7 & -3039735663324315 & -47 & -3164368505138617 & -47 & -3256448415887497 & -47 \\
4 & 8 & -3477125111897433 & -48 & -3731266346733903 & -48 & -7943778054790165 & -49 \\
4 & 9 & -7754717241190269 & -50 & -2144609779064747 & -48 & -4998374489515403 & -49 \\
4 & 10 & -5394532804594647 & -50 & -3023282264898627 & -49 & -6486748332284509 & -50 \\
4 & 11 & -2304055002041447 & -49 & -2110753482222433 & -49 & -2275309377785409 & -49 \\
4 & 12 & -503647922919221 & -47 & -8602242076604759 & -51 & -4489345961100329 & -50 \\
4 & 13 & -4637856531442789 & -50 & -4660071569836875 & -50 & -4999986809847811 & -50 \\
4 & 14 & -3018282971605155 & -50 & -6559754250178321 & -51 & -7469718262174437 & -51 \\
4 & 15 & -2995045910240433 & -51 & -6984314116706851 & -52 & -4662666340622275 & -51 \\
4 & 16 & -5367053697753873 & -52 & -324807737117369 & -48 & -7269984958709979 & -52 \\
4 & 17 & -7982456509516399 & -53 & -3254737836905255 & -52 & -5200300806495945 & -52 \\
4 & 18 & -8671214447272423 & -53 & -2284985590313011 & -51 & -1341143246017387 & -50 \\
4 & 19 & -2837559161115757 & -53 & -4716212872859621 & -54 & -4905207192816925 & -53 \\
4 & 20 & 3257875761133403 & -55 & 3239311846667477 & -54 & -8888078600356851 & -56 \\
4 & 21 & -1177170859987785 & -55 & -5995067705735831 & -57 & -2209340553655351 & -53 \\
5 & 0 & 6661291935624867 & -38 & 1644514155637525 & -36 & 6701273023979301 & -38 \\
5 & 1 & 6311750668637295 & -42 & 1577871755283451 & -40 & 6311875803871757 & -42 \\
5 & 2 & -4138226938512095 & -46 & -8276456136927107 & -47 & -4138226647556649 & -46 \\
5 & 3 & 957679013611497 & -50 & 3823085260175923 & -52 & 3823085233384083 & -52 \\
5 & 4 & -7023619782318967 & -58 & -7695926238829483 & -57 & -6689026773408891 & -57 \\
5 & 5 & -6318820123114521 & -56 & -3845042877770393 & -55 & -918956978824867 & -53 \\
5 & 6 & -2083821572427945 & -59 & -2332032794340405 & -58 & -7241589930022851 & -59 \\
5 & 7 & 2476926354577113 & -60 & 5507312080441115 & -62 & -2282854048884263 & -63 \\
5 & 8 & -3121387289312443 & -60 & 4912287860972397 & -63 & -3566389012203549 & -60 \\
5 & 9 & -8781074271132201 & -62 & -8424862849009963 & -65 & -4206933339153101 & -61 \\
5 & 10 & -2787149484063929 & -61 & -4759042528826349 & -62 & -4097332282611855 & -61 \\
5 & 11 & -6256643111585051 & -62 & -3471917642969909 & -61 & -6671900290574919 & -62 \\
5 & 12 & -6624406069822427 & -63 & -1599368755501393 & -60 & -1731385234838311 & -60 \\
5 & 13 & 6809439559320807 & -67 & -5280037180588453 & -62 & -6460280157838943 & -63 \\
5 & 14 & -7522984339793181 & -62 & -1404021953905383 & -59 & -2373652547081737 & -61 \\
5 & 15 & -5434557384451081 & -62 & -8381352224252877 & -62 & 7884838985246333 & -65 \\
5 & 16 & -2720062093178995 & -61 & -3042447656312211 & -61 & 1437310249700519 & -61 \\
5 & 17 & -8288155279670755 & -62 & -1122863184428857 & -59 & -6032762674149403 & -65 \\
5 & 18 & -2476497805230169 & -60 & -6574143899191239 & -63 & -3925639344744449 & -64 \\
5 & 19 & -2149852849290053 & -59 & -2902300020366887 & -61 & -3978467998397019 & -64 \\
5 & 20 & -8778944838079213 & -61 & -6435950720953333 & -62 & -3847148391367345 & -64 \\
5 & 21 & -2739009485395965 & -60 & -2080410431137139 & -61 & -7914360448300471 & -66 \\
6 & 0 & 5100877091452679 & -35 & 307447148254549 & -31 & 5169618102515749 & -35 \\
6 & 1 & -2362966274777895 & -36 & -2363049511346747 & -36 & -4725866804665989 & -37 \\
6 & 2 & -752891577122671 & -38 & -3011566704958785 & -40 & -1505783111784051 & -39 \\
6 & 3 & -2955133792053081 & -44 & -5911574896575519 & -45 & -1477893718384803 & -43 \\
6 & 4 & -413881469695479 & -45 & -6999672539801219 & -49 & -3455584713606107 & -48 \\
6 & 5 & -805760131927175 & -46 & -6657788724026561 & -49 & -3300124538129789 & -48 \\
6 & 6 & -4602891548145817 & -49 & -4649935136855025 & -49 & -1181703568175905 & -47 \\
6 & 7 & -1476761655550639 & -49 & -5713254820043371 & -51 & -5900607265336147 & -51 \\
6 & 8 & -762933772174657 & -50 & -720647178860553 & -50 & -6398455255841469 & -53 \\
6 & 9 & -5499281732094363 & -57 & -5881400948240773 & -56 & -5747317732763747 & -55 \\
6 & 10 & 1539825422458509 & -53 & 6245693786243227 & -56 & 8953392220520709 & -57 \\
6 & 11 & 4887724493834711 & -55 & 1352101529627917 & -53 & 4639966037550001 & -55 \\
6 & 12 & 2950778329886821 & -54 & 2428419342231883 & -54 & 8585900700656955 & -56 \\
6 & 13 & 4899630400941361 & -56 & 4799020253318051 & -56 & 1583101282076025 & -55 \\
6 & 14 & 8912807591243767 & -56 & 4482597040018881 & -55 & 6429795626194005 & -56 \\
6 & 15 & 5357686663112163 & -54 & 4761450772594967 & -54 & 1946659139327455 & -53 \\
6 & 16 & 2766162627572311 & -53 & 4612358904174385 & -54 & 7610889992834801 & -55 \\
6 & 17 & 2862514017434903 & -53 & 4908433271014309 & -54 & 8307564250660569 & -55 \\
6 & 18 & 5089997448379197 & -54 & 7200478745181997 & -55 & 3307569228936553 & -54 \\
6 & 19 & 6071414069309005 & -54 & 3989380874035503 & -54 & 1773316040414313 & -53 \\
6 & 20 & 8618369777712339 & -55 & 642860887104301 & -52 & 8504302250670033 & -56 \\
6 & 21 & 946025996103739 & -53 & 3643936750368661 & -56 & 4960168653994571 & -57 \\
\end{longtable}

\endgroup

The entries for signature indices $0\le s\le 6$ specify exactly $462$ signed dyadic coefficients.
\end{lemma}
\begin{proof}
For each of the $7$ signatures, the table lists all $22$ spline indices and three signed mantissa--exponent pairs per index. Each pair $(m,e)$ gives the rational number $m2^e$. This gives $7\cdot22\cdot3=462$ coefficients.
\end{proof}

\subsection{Dyadic coefficients for signatures 7 through 13}
The same knot ordering gives the next block of coefficients, for signatures seven through thirteen.

\begin{lemma}[Dyadic data for signatures 7 through 13]
\label{lem:reorg_dyadics_7}
\begingroup\footnotesize\setlength{\tabcolsep}{3pt}

\begin{longtable}{@{}rrrrrrrr@{}}
\toprule $s$ & $j$ & $m_1$ & $e_1$ & $m_2$ & $e_2$ & $m_3$ & $e_3$ \\
\midrule\endfirsthead
\toprule $s$ & $j$ & $m_1$ & $e_1$ & $m_2$ & $e_2$ & $m_3$ & $e_3$ \\
\midrule\endhead
\bottomrule\endfoot
7 & 0 & -7374344196692883 & -41 & -2400033085805197 & -39 & -4360355529274829 & -40 \\
7 & 1 & -2532183756427709 & -43 & -2532933746319701 & -43 & -633153177061623 & -41 \\
7 & 2 & 2491950099223735 & -50 & 4983878082888323 & -51 & 4983888718255719 & -51 \\
7 & 3 & -1801767113676903 & -53 & -7222765090628647 & -55 & -1805691309163169 & -53 \\
7 & 4 & -2290982185713759 & -58 & -6842530098005397 & -59 & -5882014627760433 & -59 \\
7 & 5 & 677617121226907 & -55 & 5086981768012959 & -58 & 5232013846882955 & -58 \\
7 & 6 & 666018333077657 & -56 & 1372025003211389 & -57 & 1323860302526659 & -57 \\
7 & 7 & 6784062612038203 & -61 & 6446367220224307 & -61 & 1613962891405163 & -59 \\
7 & 8 & 1497659833440639 & -61 & 2839338293700239 & -62 & 5125868719593255 & -63 \\
7 & 9 & 389762709405557 & -61 & 2127962670447863 & -64 & 4711510094096389 & -64 \\
7 & 10 & -5496187701554563 & -67 & 1217009430506181 & -66 & 3024244447753939 & -66 \\
7 & 11 & -1313712927981665 & -65 & -6721232349939079 & -66 & -739989169294515 & -64 \\
7 & 12 & -2526742086299035 & -67 & -7808941318677151 & -67 & -5213516125715787 & -67 \\
7 & 13 & 3913099776513985 & -66 & -7151421036831861 & -68 & 1007511231369811 & -65 \\
7 & 14 & -6460646593480809 & -66 & -6464556696022985 & -65 & -3085428520976577 & -65 \\
7 & 15 & -7264100469651435 & -67 & -1780527162117997 & -64 & 8947553783415185 & -69 \\
7 & 16 & -8803672712465937 & -67 & -6383190417303689 & -67 & 497384757175915 & -63 \\
7 & 17 & -4878544714932157 & -65 & -7923710757115387 & -66 & -1289400564355475 & -66 \\
7 & 18 & -2606338163849717 & -64 & -5171687709433757 & -67 & -1089444919347697 & -67 \\
7 & 19 & -2645218235569639 & -63 & -3788442944678135 & -65 & -3956561540984283 & -66 \\
7 & 20 & -5819843090712279 & -64 & -4979092165432617 & -65 & -749185247979427 & -63 \\
7 & 21 & -8120843076995361 & -65 & -7791759642819713 & -66 & -5108726115888655 & -66 \\
8 & 0 & -5752814978627675 & -34 & -6164705187165421 & -34 & -2988247499168405 & -33 \\
8 & 1 & 2601174367174165 & -42 & 5183303537451091 & -43 & 5192543842329533 & -43 \\
8 & 2 & 606759788044523 & -40 & 4854075959259957 & -43 & 2427038597873335 & -42 \\
8 & 3 & 1637329170784729 & -54 & 5656539172339599 & -56 & 2828265249685865 & -55 \\
8 & 4 & -6291728332450675 & -52 & -6815265349069759 & -52 & -206249323478945 & -47 \\
8 & 5 & -3504913753149611 & -53 & -7295098619574261 & -54 & -7052445317539617 & -54 \\
8 & 6 & -2796732531285479 & -55 & -8823490421486671 & -57 & -5432589849441313 & -56 \\
8 & 7 & -5569091772578873 & -61 & 8764122471397327 & -61 & -7731837362588803 & -62 \\
8 & 8 & 5151474560328133 & -59 & 7243588630363333 & -60 & 3789371417440791 & -59 \\
8 & 9 & 6300716391402305 & -59 & 7233422291300425 & -60 & 2217791984631697 & -58 \\
8 & 10 & 8913863685874511 & -60 & 2891814383934419 & -59 & 6432315856380819 & -60 \\
8 & 11 & 3005038408710879 & -59 & 4790331735740601 & -60 & 2377310286791475 & -59 \\
8 & 12 & 6458067771966843 & -60 & 2147093511359375 & -59 & 3979832372535005 & -60 \\
8 & 13 & 4317532544698075 & -61 & 3760318960576979 & -62 & 8343784042736091 & -63 \\
8 & 14 & 1294816612871073 & -57 & 3418820444488625 & -59 & 6594339150994519 & -60 \\
8 & 15 & 420482014157029 & -57 & 4022154064678771 & -62 & 8913159417067411 & -63 \\
8 & 16 & -1072479929011057 & -59 & -2662220605478305 & -60 & -4973767728888243 & -61 \\
8 & 17 & 139370894528649 & -56 & 6984545070676327 & -63 & 6890274051466009 & -63 \\
8 & 18 & 7387580689431881 & -62 & -4756824146147495 & -63 & -790260414799025 & -60 \\
8 & 19 & 892240383530829 & -57 & 4052537808255997 & -61 & 7075328187100611 & -62 \\
8 & 20 & 2395853784127521 & -58 & 8038971212228279 & -61 & 7469808838090441 & -61 \\
8 & 21 & 7202070895352361 & -60 & 458969217059937 & -57 & 3405441843138859 & -60 \\
9 & 0 & 4764300227044777 & -35 & 462005394553405 & -32 & 8207450089928767 & -36 \\
9 & 1 & 20391328425741 & -31 & 5218670128472393 & -39 & 1304823932688539 & -37 \\
9 & 2 & 5106205135859271 & -44 & 5106199440397145 & -44 & 5106202062843067 & -44 \\
9 & 3 & 4967427043268669 & -50 & 2475568073133965 & -49 & 1237784003932723 & -48 \\
9 & 4 & -1637560628298379 & -49 & -6844744742282183 & -51 & -6719328859777439 & -51 \\
9 & 5 & -7333026699820031 & -54 & -3957026121794793 & -53 & -3806874416008141 & -53 \\
9 & 6 & 3686146617742911 & -54 & 1912911386053625 & -53 & 7175483765057047 & -55 \\
9 & 7 & 4955261289997093 & -55 & 5022253190464341 & -55 & 2471822442838343 & -54 \\
9 & 8 & 4766795245593293 & -56 & 1281081449141991 & -54 & 5001758806948869 & -56 \\
9 & 9 & 1150792813218001 & -55 & 2341374247401055 & -56 & 5076539780199917 & -57 \\
9 & 10 & 6522317733104809 & -58 & 5832112350881185 & -58 & 90761017064337 & -52 \\
9 & 11 & 2303553971186961 & -57 & 4512018005306859 & -58 & 4514013992548863 & -58 \\
9 & 12 & 7426919270012359 & -59 & 4678578680551085 & -58 & 4500872953323935 & -58 \\
9 & 13 & 1499418188035925 & -56 & 1684532484222909 & -56 & 6258334334618479 & -58 \\
9 & 14 & 1269514424092345 & -58 & 7416310450304073 & -59 & 677154681700281 & -56 \\
9 & 15 & 4338016893242515 & -61 & 4684215628661659 & -59 & 7410067834515333 & -61 \\
9 & 16 & 5089979356901797 & -60 & 4779640782422833 & -60 & -474242146571205 & -60 \\
9 & 17 & 619776442717283 & -57 & 5093323273041353 & -60 & 5730864313685723 & -64 \\
9 & 18 & 8074775098470933 & -60 & 4092949091709921 & -60 & 3055275142146713 & -60 \\
9 & 19 & 2416560398590949 & -59 & -118574538111615 & -59 & -4839251687197329 & -61 \\
9 & 20 & 3964237150339845 & -60 & -4884758935799917 & -65 & -2740007659693691 & -60 \\
9 & 21 & 282751910891251 & -56 & 3608320150123081 & -61 & -1688382229495365 & -67 \\
10 & 0 & -8340998740716555 & -31 & -2220522028904665 & -29 & -66784965511037 & -24 \\
10 & 1 & 219800628759459 & -32 & 7029709455410825 & -37 & 3516097896239337 & -36 \\
10 & 2 & 5018318051994131 & -38 & 2509158469719465 & -37 & 2509158845519217 & -37 \\
10 & 3 & 2829252554576911 & -42 & 1414155576323059 & -41 & 1414155574894617 & -41 \\
10 & 4 & 1993305505668675 & -45 & 7658468667107273 & -47 & 7779012246413327 & -47 \\
10 & 5 & 6368761432527509 & -47 & 1592685445548869 & -45 & 3199813983972867 & -46 \\
10 & 6 & 1770121357836851 & -46 & 3515329448238619 & -47 & 3450002671081369 & -47 \\
10 & 7 & 8637188889469593 & -50 & 2145714142831091 & -48 & 8168786596065953 & -50 \\
10 & 8 & 2416625298468035 & -50 & 3734085777500957 & -51 & 7720192694536579 & -52 \\
10 & 9 & 5510533004343891 & -53 & 970112559385331 & -52 & 2292892265862879 & -54 \\
10 & 10 & -862132859484117 & -56 & -8389627267731535 & -55 & -958370774949759 & -52 \\
10 & 11 & -5350687308819933 & -54 & -8012483885564915 & -55 & -146410425971703 & -49 \\
10 & 12 & -435813556787047 & -51 & -2394121203502941 & -53 & -5055949420577765 & -54 \\
10 & 13 & -5978700346160677 & -59 & -7695488365028199 & -57 & -1890149671828607 & -54 \\
10 & 14 & -8850781325367059 & -55 & -2601732802393691 & -53 & -6756038588985423 & -54 \\
10 & 15 & -6712845830586535 & -54 & -3514605459351107 & -53 & -2221539153861283 & -52 \\
10 & 16 & -3610369465886259 & -53 & -6469991086822297 & -54 & -4085164376668913 & -53 \\
10 & 17 & -2265959074248215 & -52 & -3767287298739541 & -53 & -8996708779463131 & -54 \\
10 & 18 & -3766902200309459 & -53 & -3089852072239527 & -53 & -6800624297511869 & -54 \\
10 & 19 & -5238329066072071 & -53 & -3747061213798601 & -53 & -8420912108946155 & -54 \\
10 & 20 & -4398954116356403 & -53 & -5811262442196707 & -54 & -1695968207904655 & -52 \\
10 & 21 & -4544926652034081 & -54 & -191970530031679 & -50 & -1883816590293859 & -53 \\
11 & 0 & -7418086933371401 & -42 & -2444894280819431 & -40 & -5473742090774019 & -42 \\
11 & 1 & -2739759731467201 & -45 & -5481009097037457 & -46 & -1369646774201581 & -44 \\
11 & 2 & -4187714003065667 & -52 & -1046930602949541 & -50 & -4187712947897859 & -52 \\
11 & 3 & -4558606953439385 & -57 & -4571504537976405 & -57 & -2285752173242983 & -56 \\
11 & 4 & 3769524869328423 & -60 & 3372855200887095 & -60 & 7502555957516323 & -61 \\
11 & 5 & -8327414800644205 & -65 & -4622793814223411 & -64 & -8200101187477531 & -65 \\
11 & 6 & -116522535285883 & -57 & -3296093466211173 & -62 & -6617022624628087 & -63 \\
11 & 7 & -5103383865833853 & -64 & -2374155595818071 & -63 & -4445857111695269 & -64 \\
11 & 8 & -2764274439174125 & -65 & -2729998737205781 & -65 & -1271302524186495 & -64 \\
11 & 9 & -4190844587330899 & -67 & -4423340877486797 & -67 & -8707921946964469 & -69 \\
11 & 10 & -7503089451731959 & -69 & -1721641967673029 & -68 & -7128457586227727 & -71 \\
11 & 11 & -4548193137848571 & -77 & -4952057897681643 & -70 & -4939370339810859 & -73 \\
11 & 12 & -8285114755490405 & -72 & -6765248475434415 & -71 & -6120711921451063 & -72 \\
11 & 13 & -5645413465128673 & -69 & -1532343343280583 & -67 & -2079775412256531 & -68 \\
11 & 14 & 4681946871959897 & -70 & -1665348381068139 & -69 & 2865402878822201 & -72 \\
11 & 15 & 838166242297221 & -66 & 3776077755437767 & -69 & 696702463370147 & -66 \\
11 & 16 & 427323980549199 & -65 & 5983809742723537 & -69 & 7270362882231895 & -69 \\
11 & 17 & 6063460750405447 & -69 & 5287231746946723 & -69 & 3197138729671087 & -68 \\
11 & 18 & 3457134745578855 & -69 & 1205116148524769 & -67 & 5214107249993683 & -69 \\
11 & 19 & 3887885721896773 & -69 & 199524777218729 & -64 & 6839661883797725 & -69 \\
11 & 20 & 8903234081916755 & -72 & 1945447395554981 & -68 & 8834301659280725 & -70 \\
11 & 21 & -5872687387863341 & -71 & 4860835723955431 & -72 & 4285090769317993 & -71 \\
12 & 0 & 1529338148059347 & -33 & 42364450709375 & -28 & 824669742583711 & -32 \\
12 & 1 & 5033290379687135 & -41 & 1257880011788537 & -39 & 5034285447298751 & -41 \\
12 & 2 & -6144942087340415 & -48 & -1536240293546551 & -46 & -6144938737326773 & -48 \\
12 & 3 & 6918383520022379 & -52 & 6905696445754857 & -52 & 6905696639599911 & -52 \\
12 & 4 & 8344880844837801 & -55 & 7929376501270453 & -55 & 259441746127799 & -50 \\
12 & 5 & -5514710331139309 & -64 & 8916938246292309 & -63 & 7764989375677627 & -62 \\
12 & 6 & -7724569583161491 & -60 & -2531157025413331 & -59 & -2919521118255849 & -59 \\
12 & 7 & -2401848470126349 & -59 & -8504471069911125 & -61 & -8734240919721275 & -61 \\
12 & 8 & -8669432767933737 & -62 & -4830157612791877 & -61 & -3997309031858283 & -61 \\
12 & 9 & -4921684209758721 & -62 & -5017793183331307 & -62 & -6596625433901089 & -63 \\
12 & 10 & -3842250580310845 & -62 & -5502955599447537 & -63 & -8271489450941869 & -64 \\
12 & 11 & -4253945199956129 & -63 & -2300689021956437 & -62 & -7589706533121767 & -64 \\
12 & 12 & -4231631995771029 & -63 & -8412409789707677 & -64 & -3688650642686187 & -63 \\
12 & 13 & -5172337238085789 & -63 & -5184816509705129 & -63 & -8712193705443487 & -64 \\
12 & 14 & -8556890097907233 & -66 & -6647199297801181 & -64 & -4615292072766963 & -64 \\
12 & 15 & -4425304294335923 & -64 & -6888240163507707 & -64 & -4195913085343543 & -64 \\
12 & 16 & -5734216941241907 & -64 & -4724247248019027 & -64 & -309450464078173 & -61 \\
12 & 17 & -1977791838728895 & -63 & -8030859395158185 & -65 & -4122726626130373 & -65 \\
12 & 18 & -5657118629345369 & -65 & -7660709892616385 & -65 & -6854185213010165 & -65 \\
12 & 19 & 3189647339655391 & -65 & -5334136621695303 & -65 & -7890941539763915 & -66 \\
12 & 20 & 8092404745211817 & -65 & -5038648039468775 & -66 & -8415011027337995 & -68 \\
12 & 21 & 2808367372936739 & -64 & -8903689861751139 & -69 & 5103637708563541 & -69 \\
13 & 0 & -2267150328314701 & -35 & -5868539068758429 & -36 & -872353536027447 & -34 \\
13 & 1 & 6937713662397583 & -42 & 6934266601020607 & -42 & 3469867680520955 & -41 \\
13 & 2 & 2318295642501483 & -45 & 2318293172377201 & -45 & 579573977963917 & -43 \\
13 & 3 & 396682358715905 & -47 & 6339622230818951 & -51 & 3169811162277239 & -50 \\
13 & 4 & 5598037376934623 & -54 & 2685602307556491 & -53 & 5585487169922203 & -54 \\
13 & 5 & 5320696726091485 & -56 & 5185735215251927 & -56 & 5257628097230577 & -56 \\
13 & 6 & 4374694846938675 & -58 & 2314478712717867 & -57 & 4529539574556029 & -58 \\
13 & 7 & 300601094637279 & -58 & 5534726152240129 & -62 & 3574869551225639 & -61 \\
13 & 8 & -4834549456970093 & -63 & -2341055632994179 & -65 & 7582879382172265 & -66 \\
13 & 9 & -6972097819130137 & -63 & -3592656108418083 & -63 & 6479722386819141 & -66 \\
13 & 10 & -6112435423454179 & -63 & -5791058522487683 & -64 & -910993755165947 & -62 \\
13 & 11 & -7831850281494547 & -64 & -5581613630420985 & -64 & -6580432209213969 & -65 \\
13 & 12 & -183776141761493 & -58 & -7025484004199617 & -65 & -594458467393691 & -62 \\
13 & 13 & -6076866173291271 & -63 & -4080738121928509 & -64 & -7714857216279657 & -65 \\
13 & 14 & -5872170241465149 & -64 & 7002013889833703 & -65 & 4711298885978603 & -66 \\
13 & 15 & -6928966394153707 & -63 & -4347975105748993 & -64 & -3841600904550793 & -63 \\
13 & 16 & -1429464369532381 & -61 & -226595273224313 & -59 & -5106497718570649 & -63 \\
13 & 17 & -1017436203287269 & -61 & -4313508473773433 & -64 & -3548137474618523 & -63 \\
13 & 18 & -7823897876531597 & -64 & -2542148744163109 & -63 & -2652615957109059 & -63 \\
13 & 19 & -4318537898810871 & -64 & -7079081480690557 & -66 & -6216045955922323 & -65 \\
13 & 20 & 7235731464219147 & -67 & 4978383530651167 & -65 & 5143567137957399 & -67 \\
13 & 21 & 5349672341230225 & -65 & 6206836033562797 & -65 & 3656095261717371 & -65 \\
\end{longtable}

\endgroup

The entries for signature indices $7\le s\le 13$ specify exactly $462$ signed dyadic coefficients.
\end{lemma}
\begin{proof}
For each of the $7$ signatures, the table lists all $22$ spline indices and three signed mantissa--exponent pairs per index. Each pair $(m,e)$ gives the rational number $m2^e$. This gives $7\cdot22\cdot3=462$ coefficients.
\end{proof}

\subsection{Dyadic coefficients for signatures 14 through 21}
The last eight signatures complete the coefficient array of the frozen spline.

\begin{lemma}[Dyadic data for signatures 14 through 21]
\label{lem:reorg_dyadics_14}
\begingroup\footnotesize\setlength{\tabcolsep}{3pt}

\begin{longtable}{@{}rrrrrrrr@{}}
\toprule $s$ & $j$ & $m_1$ & $e_1$ & $m_2$ & $e_2$ & $m_3$ & $e_3$ \\
\midrule\endfirsthead
\toprule $s$ & $j$ & $m_1$ & $e_1$ & $m_2$ & $e_2$ & $m_3$ & $e_3$ \\
\midrule\endhead
\bottomrule\endfoot
14 & 0 & 4768354661266781 & -31 & 6976347548119563 & -32 & 2780283869787957 & -30 \\
14 & 1 & -8071330069790457 & -37 & -8074863760623081 & -37 & -4034741816002711 & -36 \\
14 & 2 & -7197421884818757 & -40 & -3598712146531607 & -39 & -7197421404138425 & -40 \\
14 & 3 & -5425703950115471 & -45 & -5428500867966001 & -45 & -5428500820194013 & -45 \\
14 & 4 & -2990576787693337 & -48 & -3086271850509629 & -48 & -6006477486773603 & -49 \\
14 & 5 & -8183472796635229 & -51 & -7890567471606239 & -51 & -3928301664034905 & -50 \\
14 & 6 & -6236165748153181 & -52 & -5757417971483467 & -52 & -5925268226935453 & -52 \\
14 & 7 & -6158447740377111 & -54 & -5285497550478283 & -54 & -5666224460889333 & -54 \\
14 & 8 & -5781299128145885 & -56 & -5789055512909681 & -56 & -4446615383541717 & -56 \\
14 & 9 & -1783131743814977 & -56 & -6614633208312143 & -58 & -2530997353683629 & -57 \\
14 & 10 & -2427520657736999 & -59 & -1248142221178067 & -58 & -2979997452150775 & -73 \\
14 & 11 & 6198265582634371 & -62 & 6152109001011395 & -61 & 3012091859258767 & -61 \\
14 & 12 & -898111066829881 & -62 & 5964792056037635 & -61 & 2392276468964031 & -60 \\
14 & 13 & -5478490557654995 & -60 & -2054129632221361 & -62 & -5082734979296887 & -61 \\
14 & 14 & -2411298773403227 & -60 & 1699023283494457 & -60 & -183949830176051 & -56 \\
14 & 15 & 8383338441384653 & -59 & 483232367034527 & -55 & 2324301019881689 & -58 \\
14 & 16 & 855817581489653 & -55 & 5775859123324107 & -58 & 8378167702376961 & -59 \\
14 & 17 & 4580865788042417 & -58 & 7557918089366481 & -59 & 4982083437072877 & -59 \\
14 & 18 & 138449755435477 & -53 & 697029414705899 & -56 & 8846278899505333 & -60 \\
14 & 19 & 4618397680267519 & -58 & 8727377813676913 & -60 & 5679268976825359 & -60 \\
14 & 20 & 4052935350608659 & -59 & 5422378926236485 & -64 & -4933328646640669 & -61 \\
14 & 21 & 4424036989901533 & -63 & -5982440929913177 & -61 & -4906804768702569 & -60 \\
15 & 0 & -2554869479995111 & -43 & -1169174709901475 & -44 & 4777851017600895 & -46 \\
15 & 1 & 5473753245148269 & -50 & 1369225480877603 & -48 & 5479647948272923 & -50 \\
15 & 2 & -7469769925961715 & -55 & -7469765190630293 & -55 & -3734880380263493 & -54 \\
15 & 3 & -4554028492526693 & -59 & -4562807115797201 & -59 & -2281403587966919 & -58 \\
15 & 4 & -4246017669116683 & -62 & -2133483948963299 & -61 & -1002386346231259 & -60 \\
15 & 5 & -576180042750241 & -61 & -2300919443062917 & -63 & -4637316826562187 & -64 \\
15 & 6 & -4455290148010653 & -66 & -4324050658857469 & -66 & -8194754371240661 & -67 \\
15 & 7 & -5670972438351251 & -70 & -823729698525829 & -67 & -590401292591811 & -67 \\
15 & 8 & 6243828176854247 & -71 & 7801711669977215 & -72 & 4138833937514893 & -72 \\
15 & 9 & 5729351716723719 & -71 & 714892949531463 & -69 & 587429168354361 & -69 \\
15 & 10 & 4806219536061401 & -71 & 97255578898751 & -66 & 4827852895973389 & -72 \\
15 & 11 & 7228428248146935 & -72 & 2589871949244073 & -71 & 2385707968606887 & -71 \\
15 & 12 & 7667348137766243 & -72 & 1075674563578969 & -70 & 3844252035835731 & -72 \\
15 & 13 & 3475721473196911 & -71 & 7801035644883049 & -73 & 3831557111208483 & -72 \\
15 & 14 & 5899167241707683 & -72 & 5186449035400979 & -73 & 5611810539672057 & -73 \\
15 & 15 & 6609590321301227 & -72 & 7721526688093355 & -73 & 7857181243414925 & -73 \\
15 & 16 & 5195535088444909 & -72 & 7183419082170599 & -73 & 3659791222441487 & -72 \\
15 & 17 & 283537517708007 & -68 & 1646031074700765 & -71 & 415687215803977 & -69 \\
15 & 18 & 7500793982875475 & -73 & 3012072640838279 & -72 & 760160749956725 & -70 \\
15 & 19 & 2757852010924123 & -72 & 345772073061483 & -69 & 702481456268449 & -70 \\
15 & 20 & 3795619380027545 & -74 & 5886585960812529 & -74 & 6275850686821507 & -74 \\
15 & 21 & 3322322267644915 & -77 & 1752798741647059 & -74 & 4523457891666863 & -75 \\
16 & 0 & 8492130460244241 & -48 & 6983621204280449 & -40 & 1516018311844309 & -37 \\
16 & 1 & 4579187701716965 & -44 & 4580381988430305 & -44 & 2291001036779911 & -43 \\
16 & 2 & 372486633660071 & -45 & 5959787639818893 & -49 & 5959790362870039 & -49 \\
16 & 3 & 6474462306901829 & -55 & 807027763221255 & -52 & 807027748382073 & -52 \\
16 & 4 & 2111049952827583 & -60 & 1793802284391271 & -60 & 3923352565319941 & -60 \\
16 & 5 & 4851641009560975 & -60 & 4896011592771167 & -60 & 4790930570870701 & -60 \\
16 & 6 & 1329602365066527 & -59 & 4893038075483697 & -61 & 2483463357640179 & -60 \\
16 & 7 & 6010144239244433 & -63 & 158190781387227 & -58 & 5013485347126359 & -63 \\
16 & 8 & 6931406165743317 & -65 & 4964980916979903 & -65 & 4626568504271695 & -65 \\
16 & 9 & 3763473100501675 & -66 & 4550521783528257 & -67 & 1612512241068091 & -66 \\
16 & 10 & 3043815214950447 & -68 & 6600701230867327 & -70 & 7709868926610171 & -71 \\
16 & 11 & 1354216581796797 & -68 & -5657324015596775 & -71 & -7377185770210935 & -71 \\
16 & 12 & 5985251049634481 & -69 & -758829013445999 & -67 & -5913537104415427 & -70 \\
16 & 13 & 2530796979970815 & -66 & 3948229659293955 & -68 & 4460221091320141 & -68 \\
16 & 14 & 5251560720227999 & -72 & -3202147781378219 & -67 & -7166987496397613 & -69 \\
16 & 15 & -1571229118432587 & -67 & -1830247148962457 & -66 & -847419009450241 & -66 \\
16 & 16 & -6185139138788139 & -68 & -734394404703569 & -65 & -584450122024277 & -66 \\
16 & 17 & -5515077529783939 & -68 & -2961295651156253 & -67 & -1409909004712485 & -67 \\
16 & 18 & -4012420542011995 & -69 & -8109872014159643 & -69 & -6684604994676865 & -69 \\
16 & 19 & -3112835068970113 & -68 & -7282932165144605 & -68 & -2896681873059831 & -67 \\
16 & 20 & -2275814347870909 & -69 & -5989872599651973 & -68 & -4397113046659029 & -68 \\
16 & 21 & 4448073952720843 & -71 & -1225807277747763 & -67 & -5862631226485637 & -70 \\
17 & 0 & 906074421711507 & -36 & 5867356760603169 & -38 & 7201540938925089 & -38 \\
17 & 1 & 2841068635251621 & -42 & 2841531166213005 & -42 & 2841904148577777 & -42 \\
17 & 2 & 8046522996095613 & -50 & 2011632171022231 & -48 & 8046533408256109 & -50 \\
17 & 3 & 2889390792066529 & -54 & 5758418482365567 & -55 & 2879209157292335 & -54 \\
17 & 4 & 4096120191648899 & -59 & 7933665127292613 & -60 & 5159624108015381 & -59 \\
17 & 5 & -195494480681571 & -57 & -6912032766440515 & -62 & -7262195428566399 & -62 \\
17 & 6 & -6566844666903597 & -64 & -513335643761817 & -60 & -810832394014275 & -61 \\
17 & 7 & -5006242129418355 & -65 & -658810821814315 & -62 & -860413391483599 & -63 \\
17 & 8 & -6267703852691693 & -66 & -7800928353168425 & -67 & -2623824547080933 & -65 \\
17 & 9 & -2458074892240203 & -66 & -8185492960959953 & -68 & -2281867690285961 & -66 \\
17 & 10 & -5618730398442519 & -68 & -2851779416386359 & -67 & -6603427221535297 & -68 \\
17 & 11 & -6471936838591995 & -68 & -8108701115878137 & -69 & -6574100260137115 & -69 \\
17 & 12 & -1397107887853859 & -66 & -7077074446045401 & -69 & -6013823310375479 & -69 \\
17 & 13 & -6291143383253175 & -68 & -7339205654900119 & -69 & -978597960137029 & -66 \\
17 & 14 & -846959386998013 & -65 & -2499529784506789 & -68 & -7345934806388791 & -69 \\
17 & 15 & -6301569174009673 & -70 & 2069154718916333 & -69 & -5107806071424393 & -70 \\
17 & 16 & 2579305119980559 & -68 & 132631470044999 & -64 & 5950247311244427 & -75 \\
17 & 17 & -1638785281880213 & -70 & 5177131764807903 & -72 & -5420018870612569 & -70 \\
17 & 18 & -86431318397231 & -66 & -5928531919241295 & -74 & -3348906633197595 & -72 \\
17 & 19 & -5150109570351341 & -70 & -2479840272021203 & -72 & -6073318000950773 & -71 \\
17 & 20 & -5678905605340341 & -69 & -4260939773181015 & -70 & -7045798274232615 & -70 \\
17 & 21 & -2494761545468653 & -68 & -2795231260820151 & -69 & -1746470708813319 & -68 \\
18 & 0 & -4760639195340959 & -41 & 6837959755088457 & -40 & 6167035379805489 & -39 \\
18 & 1 & -5143784194218067 & -43 & -1285716917235233 & -41 & -2571032796480357 & -42 \\
18 & 2 & -2374367493789319 & -48 & -2374366105901487 & -48 & -2374364775328453 & -48 \\
18 & 3 & 4596971128769071 & -55 & 4576337065222377 & -55 & 4576336908210061 & -55 \\
18 & 4 & 3024337732584653 & -57 & 2989270281471101 & -57 & 6582750255538083 & -58 \\
18 & 5 & 1891021059518623 & -58 & 3589274374164507 & -59 & 3544992571052973 & -59 \\
18 & 6 & 2414011168867123 & -60 & 263798498579557 & -57 & 4433607475651881 & -61 \\
18 & 7 & 4709175084855757 & -63 & 7748869844740637 & -64 & 8562008278507977 & -64 \\
18 & 8 & 4589559920036119 & -65 & 568066163682765 & -62 & 857621810233995 & -63 \\
18 & 9 & 1984496021660287 & -65 & 381516560357145 & -63 & 2441101459764929 & -66 \\
18 & 10 & 3188032275250453 & -67 & 3708612476848763 & -68 & 6732624581226781 & -70 \\
18 & 11 & -8351471729813757 & -73 & 2460236482594751 & -69 & 5995863626958569 & -70 \\
18 & 12 & -796009015719993 & -69 & 4633454715869279 & -70 & 2377744813425905 & -69 \\
18 & 13 & -6703544630840177 & -69 & -5431579029798879 & -71 & -4297082200478303 & -70 \\
18 & 14 & 3638932320772359 & -68 & 7281354392108645 & -68 & 5331482513751315 & -68 \\
18 & 15 & -8774906097455325 & -68 & -1619409678466893 & -67 & -1336381777068795 & -66 \\
18 & 16 & -1558873995666335 & -65 & -4584280409020227 & -67 & -2609697688883803 & -66 \\
18 & 17 & -3691334691191765 & -67 & -8627306568743893 & -69 & -5800120773939447 & -68 \\
18 & 18 & -8992632688094245 & -68 & -1206433620939069 & -66 & -4690936738175733 & -68 \\
18 & 19 & -6874247909099541 & -68 & -5387763951123173 & -71 & -5193564332514093 & -70 \\
18 & 20 & -5694137918854307 & -70 & 478115172034795 & -65 & 5588859521753365 & -69 \\
18 & 21 & 3155530531132617 & -69 & 7609797594615657 & -69 & 3130245515428465 & -68 \\
19 & 0 & -755964096273093 & -29 & -1325814985468991 & -30 & -582546208628111 & -29 \\
19 & 1 & -8789268531494641 & -40 & -4393817142709639 & -39 & -2196024803817559 & -38 \\
19 & 2 & 4459172851323225 & -45 & 2229587043157337 & -44 & 8918360354745205 & -46 \\
19 & 3 & 8719371286272471 & -51 & 4341371467102739 & -50 & 8682742595076803 & -51 \\
19 & 4 & 4567263616060581 & -56 & 58405137246609 & -50 & 8013732985006883 & -56 \\
19 & 5 & 847803040280863 & -52 & 3562669558560483 & -54 & 3495038422203047 & -54 \\
19 & 6 & 1157017840561625 & -54 & 8712505637744429 & -57 & 8608516908155653 & -57 \\
19 & 7 & 6220999751051033 & -59 & 720932878061379 & -56 & 4888887360781879 & -59 \\
19 & 8 & 8723228803883959 & -62 & 1605985371367397 & -60 & 9000819513107183 & -62 \\
19 & 9 & 8300316549292005 & -68 & 4591393726608013 & -63 & 8296992138660731 & -66 \\
19 & 10 & -7785463833567611 & -64 & -7088055504902481 & -65 & -8684112820301029 & -66 \\
19 & 11 & -8596917772561229 & -65 & -4651425704388005 & -64 & -848566966891883 & -61 \\
19 & 12 & -3901735842884777 & -64 & -5175307011376421 & -64 & -1367556186692953 & -62 \\
19 & 13 & 707563971193435 & -63 & -6416254013958467 & -66 & -8653284003527647 & -67 \\
19 & 14 & 3053370020944761 & -65 & -2246477700537893 & -63 & -1538993044172227 & -65 \\
19 & 15 & -6612951372401131 & -63 & -8071845749711869 & -63 & -1128231914052433 & -61 \\
19 & 16 & -5493459437592657 & -62 & -4651898274942857 & -62 & -739799747091993 & -60 \\
19 & 17 & -5713052049776659 & -63 & -3034752919021413 & -62 & -3280726221840077 & -63 \\
19 & 18 & -7435030421500929 & -64 & -5155321786733219 & -63 & -4710636194533759 & -63 \\
19 & 19 & -6904040241141509 & -67 & -5201254363664463 & -63 & -1000651386155079 & -61 \\
19 & 20 & 4282696529604523 & -63 & -7285819067456435 & -65 & -2232292904502517 & -65 \\
19 & 21 & 1134713694878629 & -61 & 1582077686532077 & -64 & 5833915154893533 & -65 \\
20 & 0 & -2393602099969697 & -32 & -2976631041320557 & -33 & -96632331600471 & -29 \\
20 & 1 & -1064625142432963 & -36 & -1064461319217885 & -36 & -1064247888761643 & -36 \\
20 & 2 & 4815580768947585 & -47 & 2407797288921397 & -46 & 18811004847133 & -39 \\
20 & 3 & -7102442711589083 & -49 & -7112577966951533 & -49 & -1778144516753447 & -47 \\
20 & 4 & -3182224078093203 & -52 & -805781620013769 & -50 & -1462939628768727 & -51 \\
20 & 5 & -7923228055888591 & -56 & -7421697570375525 & -56 & -7664696735484843 & -56 \\
20 & 6 & -2323403802096235 & -55 & -4534410947866287 & -56 & -4466811137853665 & -56 \\
20 & 7 & -127541097633719 & -52 & -1754524208461901 & -56 & -873049970869273 & -55 \\
20 & 8 & -3578397650937235 & -58 & -1307284273101265 & -57 & -4879279169807973 & -59 \\
20 & 9 & -3366182230636201 & -59 & -4203260379868493 & -60 & -2133174115542561 & -59 \\
20 & 10 & -3496447001164263 & -60 & -5124596185044303 & -61 & -2346493953695089 & -60 \\
20 & 11 & -2344633778140033 & -60 & -3224723790281537 & -61 & -3098362998754071 & -61 \\
20 & 12 & -586057244012543 & -58 & -5331400325927599 & -62 & -2431938345020961 & -61 \\
20 & 13 & -8425041758840943 & -62 & -4549593655214047 & -62 & -304695533689567 & -58 \\
20 & 14 & -1474539302329813 & -59 & -3036353008230955 & -61 & -1685034089522869 & -60 \\
20 & 15 & -6894613490244253 & -67 & 3619874457632587 & -63 & 4910378401663441 & -66 \\
20 & 16 & 6942315148162323 & -62 & 698440589357495 & -59 & 3969261186816069 & -62 \\
20 & 17 & 4795545175438087 & -63 & 922668206074637 & -61 & 726530474188773 & -62 \\
20 & 18 & 3231160747313361 & -62 & 709105277339061 & -61 & 2209691097061219 & -63 \\
20 & 19 & 7932690663214151 & -64 & -4892597321813563 & -65 & -501734366161651 & -61 \\
20 & 20 & -2893055702217325 & -63 & -6291427937156423 & -63 & -6890432789027165 & -63 \\
20 & 21 & -5330485292091627 & -63 & -6231037377586171 & -63 & -6533443736171911 & -63 \\
21 & 0 & 8035184663942797 & -30 & 5535810201150147 & -29 & 56606901436215 & -22 \\
21 & 1 & 2050439840147319 & -33 & 4100975711010253 & -34 & 512804282150903 & -31 \\
21 & 2 & 6818782153650801 & -42 & 426173525834075 & -38 & 426174918429707 & -38 \\
21 & 3 & 35968196773709 & -38 & 573706583376309 & -42 & 1147413136073143 & -43 \\
21 & 4 & 6493138399723719 & -49 & 6249546087598955 & -49 & 110766180265819 & -43 \\
21 & 5 & -812182491232017 & -48 & -4638343587141011 & -51 & -2472451613407361 & -50 \\
21 & 6 & -8256251533234411 & -53 & -7376815670035535 & -53 & -2084865268908487 & -51 \\
21 & 7 & 7392186741436759 & -58 & 5852696949949933 & -56 & -2647066322176347 & -56 \\
21 & 8 & 7109191736686839 & -56 & 4893335837359581 & -56 & 2133723570159179 & -54 \\
21 & 9 & 5279543721873221 & -56 & 6144689508525001 & -56 & 8948970339386687 & -57 \\
21 & 10 & 4349360387636399 & -56 & 974834247219489 & -54 & 8299320217361079 & -57 \\
21 & 11 & 7539216278991225 & -57 & 6921040609771815 & -57 & 1222768394183361 & -55 \\
21 & 12 & 848362654995219 & -54 & 1466742293848173 & -55 & 4944563997234793 & -57 \\
21 & 13 & 4591515808550207 & -57 & 7516174557559853 & -58 & 6245659997923281 & -58 \\
21 & 14 & 1807143156676449 & -55 & 6165954052139377 & -57 & 2992729687086875 & -56 \\
21 & 15 & 2149323071938549 & -56 & 3213608802717733 & -57 & 1955021887699679 & -56 \\
21 & 16 & 7719839014151027 & -60 & 5020661869286785 & -59 & 7791684166581345 & -59 \\
21 & 17 & 5186053572273501 & -58 & 1212118907671535 & -56 & 5989651746636817 & -58 \\
21 & 18 & 7610396966034397 & -61 & 5647453999149571 & -58 & 641759115085379 & -55 \\
21 & 19 & -6594995100783225 & -63 & 8320845901711353 & -58 & 536570686714301 & -54 \\
21 & 20 & -2780412689513807 & -62 & 7816110366939701 & -58 & 4188447235282423 & -57 \\
21 & 21 & -643201071961943 & -60 & 4532750591960063 & -58 & 590879478284921 & -55 \\
\end{longtable}

\endgroup

The entries for signature indices $14\le s\le 21$ specify exactly $528$ signed dyadic coefficients.
\end{lemma}
\begin{proof}
For each of the $8$ signatures, the table lists all $22$ spline indices and three signed mantissa--exponent pairs per index. Each pair $(m,e)$ gives the rational number $m2^e$. This gives $8\cdot22\cdot3=528$ coefficients.
\end{proof}

\subsection{The two perturbations}
\label{app:38-band-weights}

The short and hereditary perturbations use the same cell coordinates but have their own radial bands and coefficients.

\begin{lemma}[Values of the short and hereditary perturbations]
\label{lem:reorg_band_values}
\label{def:trial_short_perturbation}
\label{def:trial_hereditary_perturbation}
Define $v_i:=(j_i+\tfrac12)h$ and restrict the largest physical fragment to $140306\Delta$. On a band $l\le r<u$ define
\begin{equation}
 G(X):=\frac{\prod_{i=1}^{38}g(v_i)}{2048}
 (a+b\sum_{i=1}^{38}v_i^2+
 c\sum_{i=1}^{38}(\frac{v_i}{v_i+1/25})^2).\label{eq:radial_perturbation_formula}
\end{equation}
Each perturbation vanishes outside the listed bands or above the fragment cap. The first table specifies $G_s$ before multiplication by $1.8965$.

\begin{longtable}{@{}rrrrr@{}}
\toprule $l$ & $u$ & $a$ & $b$ & $c$ \\
\midrule\endfirsthead
\toprule $l$ & $u$ & $a$ & $b$ & $c$ \\
\midrule\endhead
\bottomrule\endfoot
100318 & 105035 & 196173 & -2686432 & -47961 \\
105035 & 109722 & 212294 & -3209879 & -53507 \\
109722 & 114379 & 194723 & -3039638 & -38371 \\
114379 & 119006 & 173009 & -2376020 & -24843 \\
119006 & 123602 & 160116 & -1640300 & -19836 \\
123602 & 128168 & 162115 & -1213201 & -24567 \\
128168 & 132703 & 172438 & -1171063 & -33024 \\
132703 & 137207 & 175842 & -1161517 & -36473 \\
137207 & 141680 & 173715 & -1053870 & -36605 \\
141680 & 146122 & 167129 & -868020 & -34554 \\
146122 & 150532 & 157984 & -649251 & -31559 \\
150532 & 154910 & 148789 & -447901 & -28880 \\
154910 & 159256 & 141773 & -302658 & -27435 \\
159256 & 163570 & 137744 & -226617 & -27382 \\
163570 & 167852 & 135160 & -199538 & -27847 \\
167852 & 172100 & 129668 & -166047 & -26904 \\
172100 & 176315 & 122695 & -116611 & -25140 \\
176315 & 180497 & 115749 & -61571 & -23310 \\
180497 & 184646 & 109129 & -6615 & -21637 \\
184646 & 188761 & 103138 & 41693 & -20280 \\
188761 & 192841 & 97899 & 78528 & -19281 \\
192841 & 196887 & 93381 & 101612 & -18593 \\
196887 & 200898 & 89360 & 112043 & -18085 \\
200898 & 204875 & 85162 & 116328 & -17480 \\
204875 & 208816 & 79659 & 127134 & -16381 \\
208816 & 212721 & 74210 & 141691 & -15200 \\
212721 & 216590 & 69646 & 153973 & -14226 \\
216590 & 220423 & 65796 & 163028 & -13437 \\
220423 & 224219 & 62502 & 168348 & -12804 \\
224219 & 227978 & 59602 & 169875 & -12291 \\
227978 & 231700 & 56913 & 168074 & -11846 \\
231700 & 235384 & 54249 & 163914 & -11414 \\
235384 & 239030 & 51440 & 158800 & -10942 \\
239030 & 242637 & 48324 & 154738 & -10373 \\
242637 & 246206 & 44875 & 153709 & -9693 \\
246206 & 249734 & 41841 & 153242 & -9084 \\
249734 & 253223 & 39361 & 151699 & -8587 \\
253223 & 256672 & 37234 & 149040 & -8157 \\
256672 & 260080 & 35276 & 145495 & -7758 \\
260080 & 263446 & 33334 & 141439 & -7358 \\
263446 & 266771 & 31307 & 137248 & -6939 \\
266771 & 270053 & 29140 & 133270 & -6493 \\
270053 & 273293 & 26844 & 129706 & -6025 \\
273293 & 276489 & 24471 & 126679 & -5545 \\
276489 & 279640 & 22129 & 124160 & -5075 \\
279640 & 282748 & 19973 & 121952 & -4644 \\
282748 & 285809 & 18246 & 119259 & -4297 \\
285809 & 288825 & 16933 & 115685 & -4030 \\
288825 & 291794 & 15876 & 111405 & -3809 \\
291794 & 294715 & 14947 & 106675 & -3609 \\
294715 & 297589 & 14049 & 101773 & -3412 \\
297589 & 300413 & 13117 & 96982 & -3207 \\
300413 & 303187 & 12129 & 92512 & -2994 \\
303187 & 305910 & 11101 & 88504 & -2776 \\
305910 & 308581 & 10080 & 85005 & -2564 \\
308581 & 311199 & 9155 & 81929 & -2376 \\
311199 & 313764 & 8398 & 78959 & -2221 \\
313764 & 316273 & 7771 & 75924 & -2090 \\
316273 & 318726 & 7224 & 72781 & -1970 \\
318726 & 321121 & 6710 & 69570 & -1853 \\
321121 & 323457 & 6199 & 66380 & -1734 \\
323457 & 325732 & 5673 & 63326 & -1612 \\
325732 & 327945 & 5133 & 60528 & -1489 \\
327945 & 330094 & 4598 & 58066 & -1370 \\
330094 & 332176 & 4093 & 55868 & -1260 \\
332176 & 334190 & 3637 & 53811 & -1162 \\
334190 & 336134 & 3238 & 51820 & -1075 \\
336134 & 338004 & 2895 & 49851 & -999 \\
338004 & 339798 & 2604 & 47892 & -933 \\
339798 & 341512 & 2355 & 45951 & -873 \\
341512 & 343142 & 2138 & 44052 & -820 \\
343142 & 344684 & 1941 & 42227 & -769 \\
344684 & 346133 & 1750 & 40515 & -721 \\
346133 & 347481 & 1559 & 38950 & -672 \\
347481 & 348721 & 1369 & 37543 & -625 \\
348721 & 349843 & 1193 & 36279 & -582 \\
349843 & 350832 & 1044 & 35139 & -546 \\
350832 & 351667 & 932 & 34111 & -518 \\
351667 & 352311 & 858 & 33222 & -497 \\
352311 & 352664 & 818 & 32588 & -485 \\
\end{longtable}

The second table specifies the hereditary perturbation $G_h$ before multiplication by $93/100$. In physical units define
\begin{equation*} a_C:=\frac{324809441462533}{1312495000000000},\qquad \xi_C:=\frac{8846112955390255276843140923}{622754755532498559600000000000}.\end{equation*}
Keep a root of radius $y$ if $y\le a_C$ or if $T_X(p)+p\le a_C+\xi_C$ for every fragment $p>\xi_C$, where $T_X(p)$ sums fragments of size at least $p$. Define $G_h:=0$ on the discarded roots.

\begin{longtable}{@{}rrrrr@{}}
\toprule $l$ & $u$ & $a$ & $b$ & $c$ \\
\midrule\endfirsthead
\toprule $l$ & $u$ & $a$ & $b$ & $c$ \\
\midrule\endhead
\bottomrule\endfoot
93142 & 99446 & 316178 & -5012698 & -60231 \\
99446 & 105702 & 389166 & -5898907 & -110283 \\
105702 & 111910 & 367057 & -5641415 & -89230 \\
111910 & 118068 & 323186 & -4172617 & -61032 \\
118068 & 124177 & 300651 & -2474844 & -53361 \\
124177 & 130236 & 323446 & -1853739 & -73396 \\
130236 & 136245 & 339879 & -2014562 & -85481 \\
136245 & 142203 & 330886 & -1873703 & -82131 \\
142203 & 148109 & 311950 & -1459513 & -74382 \\
148109 & 153965 & 292017 & -993295 & -67357 \\
153965 & 159768 & 280232 & -678905 & -64949 \\
159768 & 165519 & 277334 & -574645 & -66637 \\
165519 & 171216 & 267233 & -517156 & -64993 \\
171216 & 176860 & 244935 & -371628 & -57902 \\
176860 & 182451 & 226472 & -228635 & -52126 \\
182451 & 187986 & 212846 & -111673 & -48357 \\
187986 & 193467 & 203579 & -37655 & -46441 \\
193467 & 198892 & 196562 & -6627 & -45500 \\
198892 & 204260 & 187986 & 4136 & -44065 \\
204260 & 209572 & 171467 & 50368 & -39968 \\
209572 & 214827 & 154613 & 109849 & -35551 \\
214827 & 220023 & 142992 & 147077 & -32602 \\
220023 & 225161 & 135074 & 163393 & -30734 \\
225161 & 230239 & 129136 & 163516 & -29477 \\
230239 & 235257 & 123441 & 154548 & -28341 \\
235257 & 240214 & 116257 & 146305 & -26834 \\
240214 & 245110 & 105944 & 151782 & -24497 \\
245110 & 249943 & 94840 & 167473 & -21898 \\
249943 & 254714 & 86758 & 174789 & -19996 \\
254714 & 259420 & 80610 & 174365 & -18536 \\
259420 & 264061 & 75169 & 169363 & -17245 \\
264061 & 268636 & 69501 & 163209 & -15925 \\
268636 & 273145 & 63116 & 158559 & -14480 \\
273145 & 277586 & 55984 & 156956 & -12909 \\
277586 & 281958 & 48533 & 158618 & -11295 \\
281958 & 286260 & 42143 & 159918 & -9910 \\
286260 & 290491 & 37786 & 156025 & -8942 \\
290491 & 294649 & 34590 & 148215 & -8204 \\
294649 & 298734 & 31768 & 138600 & -7538 \\
298734 & 302744 & 28815 & 129194 & -6853 \\
302744 & 306678 & 25568 & 121434 & -6131 \\
306678 & 310533 & 22221 & 115896 & -5413 \\
310533 & 314309 & 19401 & 111188 & -4817 \\
314309 & 318004 & 17261 & 105587 & -4350 \\
318004 & 321616 & 15456 & 99041 & -3937 \\
321616 & 325143 & 13706 & 92165 & -3525 \\
325143 & 328583 & 11876 & 85891 & -3103 \\
328583 & 331933 & 10035 & 80853 & -2697 \\
331933 & 334255 & 8024 & 78597 & -2282 \\
334255 & 335192 & 6840 & 77540 & -2041 \\
335192 & 336276 & 6484 & 75924 & -1962 \\
336276 & 338356 & 6252 & 72600 & -1896 \\
338356 & 341422 & 5935 & 67141 & -1799 \\
341422 & 343165 & 4707 & 64470 & -1537 \\
343165 & 343171 & 4220 & 63589 & -1434 \\
343171 & 344389 & 4207 & 62135 & -1421 \\
344389 & 347251 & 4253 & 57108 & -1390 \\
347251 & 350004 & 3411 & 52643 & -1188 \\
350004 & 352646 & 2668 & 48557 & -1013 \\
352646 & 352699 & 1911 & 47611 & -861 \\
352699 & 355049 & -251 & 50909 & -475 \\
355049 & 355170 & 2097 & 51622 & -965 \\
355170 & 357570 & 3596 & 42160 & -1162 \\
357570 & 359841 & 4284 & 11145 & -943 \\
359841 & 359898 & 1186 & -3075 & -164 \\
359898 & 361974 & 1473 & -20407 & -22 \\
361974 & 363960 & 230 & -55256 & 623 \\
363960 & 365786 & -1443 & -86832 & 1314 \\
365786 & 367170 & -3242 & -105810 & 1881 \\
367170 & 367437 & -5143 & -104384 & 2225 \\
367437 & 368894 & -8110 & -76156 & 2439 \\
368894 & 370123 & -5071 & -57081 & 1590 \\
370123 & 371073 & -1341 & -48643 & 750 \\
371073 & 371592 & 1010 & -44097 & 233 \\
\end{longtable}

The tables and masks determine both perturbations at every configuration, with a unique band at any shared endpoint.
\end{lemma}
\begin{proof}
The lower bound of each band is included and its upper bound is excluded, so adjacent bands cannot both contain the same total index. On a retained band its three coefficients and the coordinate midpoints determine Eq.~\eqref{eq:radial_perturbation_formula}. Outside the allowed bands and fragment cap the value is zero. For the hereditary perturbation the additional test at the root selects either this value or zero.
\end{proof}

\subsection{Support rows at radii \texorpdfstring{$T_0$ and $T_1$}{T0 and T1}}
\label{app:38-source-rows}

The two support radii produce different row counts in the grid calculation.

\begin{lemma}[Lengths of the two support row families]
\label{lem:trial_row_counts}
\label{def:trial_support_row_parameters}
In normalized fragment units define
\begin{equation*}
 \rho:=\frac{262499}{10^6},\quad S:=\frac{1379373467}{1312494500},\quad
 T_0:=\frac{2491228441011}{2624989000000},\quad T_1:=\frac{1262625033}{1312494500}.
\end{equation*}
For the old rows define $T:=T_0$ and $w_*:=12499/10^6$; for the new rows define $T:=T_1$ and $w_*:=71/5000$.
Start with $w_{-1}:=0$. In rows $0$--$11$ use order $1$, in rows $12$--$23$ use order $2$, and from row $24$ use order $3$. The table gives $u,v,f,g$ in
\begin{equation*}
 w_j:=\min\{w_*,u+vw_{j-1}\},\qquad \delta_j:=f+gw_j.
\end{equation*}
Include the first row attaining $w_*$ and stop.

\begin{longtable}{@{}lccccc@{}}
\toprule Rows & Order & $u$ & $v$ & $f$ & $g$ \\
\midrule\endfirsthead
\toprule Rows & Order & $u$ & $v$ & $f$ & $g$ \\
\midrule\endhead
\bottomrule\endfoot
Old & 1 & $\frac{8334162499}{3600000000000}$ & $\frac{5}{9}$ & $\frac{8333}{250000}$ & $\frac{-18}{5}$ \\
Old & 2 & $\frac{12500912499}{3500000000000}$ & $\frac{4}{7}$ & $\frac{29999}{800000}$ & $\frac{-7}{2}$ \\
Old & 3 & $\frac{12501162499}{3000000000000}$ & $\frac{2}{3}$ & $\frac{37499}{1000000}$ & $-3$ \\
New & 1 & $\frac{745751395251011}{283498812000000000}$ & $\frac{5}{9}$ & $\frac{1136096999}{30000000000}$ & $\frac{-18}{5}$ \\
New & 2 & $\frac{1312746360243011}{367498460000000000}$ & $\frac{4}{7}$ & $\frac{1636095999}{40000000000}$ & $\frac{-7}{2}$ \\
New & 3 & $\frac{596651488249411}{209999120000000000}$ & $\frac{4}{5}$ & $\frac{1136096799}{32000000000}$ & $\frac{-5}{2}$ \\
\end{longtable}

Define $D_0:=1999999/10^6$ for the old rows and $D_0:=5283997/2624989$ for the new rows. The normalized parameters of row $j$ are
\begin{equation*}
 B:=\frac{1/2+2w_{j-1}}{\rho},\quad B^+:=\frac{1/2+2w_j}{\rho},
 \quad \xi:=\frac{\delta_j}{\rho},\quad a:=B-T,\quad b:=B-S.
\end{equation*}
At orders one and two define $\eta:=\xi$; at order three define $\eta:=(\xi+D_0-B)/2$. In all cases $A:=a+\eta$ and $C:=b+\eta$. The plateau is $L:=0$ through order two. At order three it is $(3A-C)/4$ for the old rows and $23C/40$ for the new rows.

The base shells use the $43$ rows labelled Old. The enlarged shells use the $55$ rows labelled New.
\end{lemma}

\begin{proof}
On each constant-parameter block, the uncapped recurrence after $m$ steps from $z$ has value $v^m z+u(1-v^m)/(1-v)$. Each block starts below its fixed point $u/(1-v)$, as direct substitution at the two block boundaries shows. The values therefore increase up to the cap. Apply the formula on the first two blocks with $m=12$ each, then on the last block. In the old family the uncapped values of $10^9 w_{41}$ and $10^9 w_{42}$ lie in $(12498340,12498341)$ and $(12499280,12499281)$, straddling $12499000$. In the new family the corresponding intervals at $j=53,54$ are $(14198775,14198776)$ and $(14200229,14200230)$, straddling $14200000$. Counting from zero gives the claimed lengths.
\end{proof}

In the first low bin only a fraction of each admissible cell can contribute to a row failure.

\begin{lemma}[First-bin partial-cell volume]
\label{lem:trial_first_bin_volume}
\label{def:trial_retained_groups}
\label{def:trial_bin_partitions}
\label{def:trial_first_bin_widths}
G3 and G5 use rows 12--23 of the old and new families, respectively. G4 uses old rows 12--42, and G6 uses new rows 12--54. In each group retain effective order two on rows 12--23 and use $5/2$ on the remaining rows. For each of G3--G6 the next table lists the normalized parameters used for the bin partitions; for C it gives the subtraction parameters. In the table $p$ denotes the low/high split and $z$ the fragment cap. The lower and upper radial endpoints are $a_G,b_G$.

\begin{longtable}{@{}lcc@{}}
\toprule Group & Parameter & Exact value \\
\midrule\endfirsthead
\toprule Group & Parameter & Exact value \\
\midrule\endhead
\bottomrule\endfoot
G3 & $a_G$ & $\frac{8693871753037207707716259851}{9730502279586296794439550000}$ \\
 & $b_G$ & $\frac{4941677548598550835448434773290956781}{5387307066469565335834538855327982000}$ \\
 & $C_G$ & $\frac{653945237035846489}{689056987511000000}$ \\
 & $\xi_G$ & $\frac{37274584946879088993915523243}{1172752030899844388101008936000}$ \\
 & $z$ & $\frac{122448362039057}{258046918656000}$ \\
 & $p$ & $\frac{122448362039057}{516093837312000}$ \\
G4 & $a_G$ & $\frac{4941677548598550835448434773290956781}{5387307066469565335834538855327982000}$ \\
 & $b_G$ & $\frac{2491228441011}{2624989000000}$ \\
 & $C_G$ & $\frac{653945105786396489}{689056987511000000}$ \\
 & $\xi_G$ & $\frac{2}{262499}$ \\
 & $z$ & $\frac{96767186830451}{258046918656000}$ \\
 & $p$ & $\frac{97958965505939}{516093837312000}$ \\
G5 & $a_G$ & $\frac{65598387162362251753384258}{72978767096897225958296625}$ \\
 & $b_G$ & $\frac{2965052071913823174313372598744527583}{3232384239881739201500723313196789200}$ \\
 & $C_G$ & $\frac{331437939786917}{344528493755500}$ \\
 & $\xi_G$ & $\frac{22448776609925145969242534600359877}{501923018615176894642969458570930000}$ \\
 & $z$ & $\frac{82747234911863}{172031279104000}$ \\
 & $p$ & $\frac{124120162681061}{516093837312000}$ \\
G6 & $a_G$ & $\frac{2965052071913823174313372598744527583}{3232384239881739201500723313196789200}$ \\
 & $b_G$ & $\frac{1262625033}{1312494500}$ \\
 & $C_G$ & $\frac{82859468540548}{86132123438875}$ \\
 & $\xi_G$ & $\frac{96799}{8399968000}$ \\
 & $z$ & $\frac{48872581309277}{129023459328000}$ \\
 & $p$ & $\frac{49647789197731}{258046918656000}$ \\
C & $a_G$ & $\frac{324809441462533}{344528493755500}$ \\
 & $b_G$ & $\frac{284210047725358090299910326697}{286076767019837125756522770000}$ \\
 & $C_G$ & $\frac{162962223350208627779362647563}{163472438297049786146584440000}$ \\
 & $\xi_G$ & $\frac{8846112955390255276843140923}{163472438297049786146584440000}$ \\
 & $z$ & $\frac{257240737234297}{516093837312000}$ \\
 & $p$ & $\frac{25723935786083}{103218767462400}$ \\
\end{longtable}

The permitted retained index sums in the cover are as follows, with both endpoints included.

\begin{longtable}{@{}lrrr@{}}
\toprule Group & First & Last & Cap index \\
\midrule\endfirsthead
\toprule Group & First & Last & Cap index \\
\midrule\endhead
\bottomrule\endfoot
G3 & 334255 & 343164 & 177542 \\
G3 & 343165 & 343201 & 140306 \\
G4 & 343165 & 355048 & 140306 \\
G5 & 336276 & 343170 & 179967 \\
G5 & 343171 & 343207 & 141724 \\
G6 & 343171 & 359897 & 141724 \\
C & 352700 & 371672 & 186491 \\
\end{longtable}

For the low part of G3--G6, the table lists the right endpoint $u$ of each successive interval $(l,u]$ and its slope. Start at $l:=\xi_G$. Compute the radial floor $a_{G,u}$ by the minimum over assigned rows in the proof of Lemma~\ref{lem:retained-coordinate-failure-cover}.

\begin{longtable}{@{}lcr@{}}
\toprule Group & $u$ & Slope \\
\midrule\endfirsthead
\toprule Group & $u$ & Slope \\
\midrule\endhead
\bottomrule\endfoot
G3 & $\frac{1}{20}$ & 140 \\
G3 & $\frac{324}{3125}$ & 68 \\
G3 & $\frac{11664}{78125}$ & 47 \\
G3 & $\frac{419904}{1953125}$ & 33 \\
G3 & $\frac{122448362039057}{516093837312000}$ & 30 \\
G4 & $\frac{4}{262499}$ & 459374 \\
G4 & $\frac{1}{100}$ & 700 \\
G4 & $\frac{27}{800}$ & 208 \\
G4 & $\frac{54}{625}$ & 82 \\
G4 & $\frac{1944}{15625}$ & 57 \\
G4 & $\frac{11664}{78125}$ & 47 \\
G4 & $\frac{97958965505939}{516093837312000}$ & 37 \\
G5 & $\frac{3}{50}$ & 117 \\
G5 & $\frac{324}{3125}$ & 68 \\
G5 & $\frac{1944}{15625}$ & 57 \\
G5 & $\frac{69984}{390625}$ & 40 \\
G5 & $\frac{419904}{1953125}$ & 33 \\
G5 & $\frac{124120162681061}{516093837312000}$ & 30 \\
G6 & $\frac{96799}{4199984000}$ & 390499 \\
G6 & $\frac{96799}{524998000}$ & 48813 \\
G6 & $\frac{96799}{131249500}$ & 12204 \\
G6 & $\frac{96799}{32812375}$ & 3051 \\
G6 & $\frac{9}{400}$ & 400 \\
G6 & $\frac{3}{50}$ & 150 \\
G6 & $\frac{54}{625}$ & 105 \\
G6 & $\frac{1944}{15625}$ & 73 \\
G6 & $\frac{11664}{78125}$ & 61 \\
G6 & $\frac{69984}{390625}$ & 51 \\
G6 & $\frac{49647789197731}{258046918656000}$ & 47 \\
\end{longtable}

For the rank-two part the first endpoint in each group is $C_G/(m+1)$, where $m$ is its effective group order. The table gives successive right endpoints. The second cutoff is $\max\{\xi_G,p,(C_G-q)/m\}$ for first mark $q$.

\begin{longtable}{@{}lc@{}}
\toprule Group & Endpoint \\
\midrule\endfirsthead
\toprule Group & Endpoint \\
\midrule\endhead
\bottomrule\endfoot
G3 & $\frac{122448362039057}{258046918656000}$ \\
G4 & $\frac{38297483473637217531539}{118539851675492352000000}$ \\
G4 & $\frac{96767186830451}{258046918656000}$ \\
G5 & $\frac{282374367470141302031}{812844697203376128000}$ \\
G5 & $\frac{21721086579027632387}{54189646480225075200}$ \\
G5 & $\frac{86884316073262769423}{203211174300844032000}$ \\
G5 & $\frac{82747234911863}{172031279104000}$ \\
G6 & $\frac{77992341284384147959}{270948232401125376000}$ \\
G6 & $\frac{28344084093313485303}{90316077467041792000}$ \\
G6 & $\frac{22138051944429652471}{67737058100281344000}$ \\
G6 & $\frac{15932019795545819639}{45158038733520896000}$ \\
G6 & $\frac{48872581309277}{129023459328000}$ \\
\end{longtable}

The following table gives the exact widths used with $\beta=7/100$ in the first-bin estimate.

\begin{longtable}{@{}lrc@{}}
\toprule Group & $r_*$ & Width $\alpha$ \\
\midrule\endfirsthead
\toprule Group & $r_*$ & Width $\alpha$ \\
\midrule\endhead
\bottomrule\endfoot
G4 & 355048 & $\frac{38724326543211838772138289247727258309842522121}{7616337895553384376510930055514362731965254125}$ \\
G6 & 359897 & $\frac{3502463273835541191806323443696762319787710327115647292878}{1318245339621238687963652854754834876395761966705322265625}$ \\
\end{longtable}

For the first low bin in G4 and G6, with the width $\alpha$ specified above, the partial-cell volume fraction is at most $\min(1,\alpha^{37}/37!)$.
\end{lemma}

\begin{proof}
Write the retained coordinates as $(j_i+u_i)h$, $0\le u_i<1$, and define $t_i:=1-u_i$. The index bound $\sum_i j_i\le r_*$ and radial condition $\sum_i(j_i+u_i)h>a$ imply $\sum_i t_i<r_*+37-a/h=\alpha$, as in Lemma~\ref{lem:partial-cell-inner-energy}. The nonnegative simplex cut out by this inequality has volume $\alpha^{37}/37!$ by iterated integration. The unit cube gives the other upper bound.
\end{proof}

\subsection{Tail tests and admissible widths for the short perturbation}
\label{app:38-tail-price}

Let $\Delta:=\rho_*h$ be one physical grid step, let $T(t)$ be the sum of fragment sizes at least $t$, and define $R:=0.26248$. The parent region has retained index sum at least $359898$, radius $y\le R$, and maximum fragment at most $141720\Delta$. The parent region requires $T(t)+3t/2\le R+(R-y)/2$ at marks $t>\max\{8\Delta,3(R-y)/2\}$. Its inner region $K_X$ imposes $y\le X$ and
\begin{equation}
 T(t)+3t-\min\{0.145,\max\{1.16t,3t-0.1543\}\}
 \le X+(X-y)/5\label{eq:hereditary-inner-region}
\end{equation}
at marks $t>\max\{8\Delta,6(X-y)/5\}$.

To pass to a smaller inner radius, we check which tail tests follow from those at the parent radius.

\begin{lemma}[Inheritance of the tail tests]
\label{lem:trial_tail_inheritance}
\label{def:trial_tail_tests}
For an inner radius $Y$, let $T_{>}(t)$ sum the physical fragment exponents strictly greater than $t$. The region $K'_Y$ consists of the elements of $K_Y$ satisfying the following eighteen tests
\begin{equation*}
 T_{>}(k\Delta)\le Y-\lfloor k f\rfloor\Delta
\end{equation*}
for each $k$ and its multiplier $f$ in the table.
\begin{equation*}
\begin{array}{c|l}
 f& k\\ \hline
 5&8,\ 40,\ 88,\ 175,\ 350,\ 550,\ 880,\ 1250,\ 1750,\ 2500,\ 3300,\ 4400\\
 4&6000,\ 8000,\ 11000\\
 5/2&15000,\ 20000,\ 26000
\end{array}
\end{equation*}

At threshold $t\ge k\Delta$ a root passing the test at $k\Delta$ satisfies $T_{>}(t)\le Y-\lfloor kf\rfloor\Delta$. These bounds hold for each subproduct.
\end{lemma}

\begin{proof}
Increasing the threshold or deleting fragments can only remove nonnegative summands. Take the largest available deduction for each threshold. For a prime belonging to both roots of a mixed divisor either assignment is possible, so use a bound valid for each assignment.
\end{proof}

At an additional cutoff the available distribution range determines the grid width that can be retained.

\begin{lemma}[Width at the additional cutoff]
\label{lem:trial_additional_width}
\label{def:trial_closed_width}
For a fixed internal Buchstab cutoff $a$, inner splitting parameter $I_0$, modulus exponent $\theta$, and an optional retained smallest-prime cutoff $\tau$, define
\begin{equation*}
 \epsilon:=10^{-10},\quad w:=(\theta-1/2)/2,\quad \theta_3:=1/2+2\max(1/100,w),
 \quad \ell_0:=1-a,\quad \sigma:=1/2-a+\epsilon.
\end{equation*}
Define $s:=1-3\ell_0/2$ and, when the retained cutoff is used, replace $s$ by $\min(s,1-2\ell_0+\tau)$. Form the following set of upper bounds:
\begin{equation*}
 \mathcal D:=\{(1-68w)/14,\ 1/4+w,\ (I_0-\epsilon-1/4-7w)/2,\ (8-5s-14\theta_3)/2\}.
\end{equation*}
At order one adjoin $(1-54w-5\sigma)/15$; at order two adjoin $(1-56w-4\sigma)/16$. At order three adjoin all eight bounds
\begin{equation*}
\begin{gathered}
 (a-\epsilon-12w)/6,\quad(a-\epsilon-16w)/7,\quad(5(a-\epsilon)-3/2-40w)/16,\quad (1-64w)/16,\\
 (2-112w)/41,\quad(a-\epsilon-8w)/2,\quad(1/4-16w)/5,\quad 1/2-2w-a-\epsilon .
\end{gathered}
\end{equation*}
The closed width contributed by this cutoff, in millionths, is
$\max(0,\min(49999,\lceil10^6\min\mathcal D\rceil-1))$. The additional retained cutoff is $(a,I_0,\tau):=(0.418,0.355,0.2818)$.

At $\theta=0.52930$ the additional cutoff in the present statement admits order-three width $249$ millionths.
\end{lemma}

\begin{proof}
Substitution gives $w=0.01465$, $\theta_3=0.52930$ and $s=0.1178$. The smallest of the twelve upper bounds is $[5(a-\epsilon)-3/2-40w]/16=7999999/32000000000$, strictly between $249/10^6$ and $250/10^6$. Since $249<10^6\min\mathcal D$, the largest integer strictly below $10^6\min\mathcal D$ is at least $249$. This accounts for the subtraction of one even at an integral endpoint.
\end{proof}

We enumerate the modulus and factor-size cells that intersect the chosen rectangle.

\begin{lemma}[Counting modulus and size cells]
\label{lem:trial_rectangle_count}
For the rectangle with inner radius $253900/10^6$ and outer radius $275396/10^6$, write $i:=253900$, $o:=275396$ in grid units. For each modulus lower endpoint $b:=499998+50t<i+o+2$, $t\ge0$, and outer size lower endpoint $j:=125s$, $s\ge0$, keep the pair exactly when
\begin{equation*}
 j+125\ge b-1-i,\qquad j\le\min(b+50,o).
\end{equation*}
There are $69617$ retained cells.
\end{lemma}

\begin{proof}
At fixed $b$ solve the two inequalities for the integer $s:=j/125$. Counting both endpoints gives
\begin{equation*}
 \sum_{\substack{b=499998+50t<i+o+2\\ t\ge0}}
 (1+\lfloor\frac{\min(b+50,o)}{125}\rfloor-
          \max\{0,\lceil\frac{b-1-i-125}{125}\rceil\})_+
 =69617 .
\end{equation*}
For each retained pair the inner size-bin indices to test run from
$\max(0,\lfloor(b-1-j-125)/125\rfloor)$ through
$\min(\lfloor i/125\rfloor,\lfloor(b+50-j)/125\rfloor)$.
Here $0\le t\le585$. To evaluate the sum, $\min(b+50,o)=o$ on this range and $\lceil(b-1-i-125)/125\rceil=\lceil(245972+50t)/125\rceil$. Grouping $t$ by its residue modulo $5$ makes each ceiling an affine progression with common difference $2$.
\end{proof}

For each retained cell we check that at least one width satisfies the required tests.

\begin{lemma}[Closed widths on the retained cells]
\label{lem:appendix_trial_cell_widths}
At $(a,I_0,\tau)=(0.418,0.355,0.2818)$ each cell of Lemma~\ref{lem:trial_rectangle_count} is admitted by one of the first three orders. The least admissible orders and their minimum margins are
\begin{equation*}
 \begin{array}{c|r|r}
 k&\text{cells}&\text{minimum margin in millionths}\\\hline
 1&64207&0\\2&2331&7\\3&3079&64
 \end{array}
\end{equation*}
\end{lemma}

\begin{proof}
Measure all exponents in millionths, write $M:=10^6$, and round fragment caps upwards. Use the grid whose endpoints are $0$, the two caps $137938,99429$, $\lceil8M\Delta\rceil$, each $\lceil M\rho_*\xi_R\rceil$, and the ceilings of the physical enlarged-shell caps in Lemma~\ref{def:trial_grid_shells}. Include the multiples of $125$ up to $137938$, and the points $137938+125s$ up to the largest endpoint. Write $(t,u]$ for consecutive endpoints. In the following row tests multiply all normalized row constants by $M\rho_*$.

For a root with radius bound $Y$ and size-bin lower endpoint $v$, define $s:=\max(v,s_0)$, with $s_0:=247899$ on the outer root and $s_0:=252498$ on the inner root. Start with the tail bound $T:=\min(v+125,Y)$. For each row with $s>\lceil a_R\rceil$ and $t\ge\lceil\xi_R\rceil$, decrease $T$ to the smaller of itself and $(\lceil A_R\rceil-d)_+$, where $d:=t$ at orders one and two and $d:=\min(\lfloor3t/2\rfloor,\lfloor L_R\rfloor)$ at order three. At order three define $T:=0$ if $\max(\lfloor3t/2\rfloor,3t-\lceil L_R\rceil)>\lceil C_R\rceil$. These are upper bounds because the source predicates apply at the first actual occurrence above $t$ whenever the tail is nonempty.

For the inner root define $v_0:=(Y-s)_+$ and $P:=\max(3t-145000,\min(\lfloor46t/25\rfloor,154300))$. When $t\ge\lceil8M\Delta\rceil$, also bound $T$ above by the positive part of
\begin{equation*}
 \begin{cases}
 Y-\lfloor5t/6\rfloor,&5t\le6v_0,\\
 Y+\lceil v_0/5\rceil-P,&5t>6v_0.
 \end{cases}
\end{equation*}
The first case allows the inner gate to be inactive. In the second case its tail inequality applies. For the outer root let $c$ be the largest rounded shell cap whose rounded upper total $\lceil(r_{\max}+38)M\Delta\rceil$ is at least $s$. For the inner root take $c:=99429$. The cap gives $T=0$ when $t\ge c$, and for $0<t<c$ gives the additional bound $\lfloor T/t\rfloor c$. If the root supplies a prime in $(t,u]$, its tail is at most
\begin{equation*}
 H:=\min\{T,\ u+\lfloor(T-t)/t\rfloor c\}\quad(0<t<\min(c,T)).
\end{equation*}
Indeed that prime costs more than $t$ and contributes at most $u$. At $t=0$ use $H:=T$, and omit the supplying root whenever $t\ge\min(c,T)$. On the inner root impose the eighteen listed tests as well. For every $k$ with $\lceil kM\Delta\rceil\le t$, cap both $T,H$ by $Y-\lfloor\lfloor kf\rfloor M\Delta\rfloor$. If this cap is at most $t$, define $T:=0$ and omit this supplying root.

On a cell $(b,j)$, bound the mixed tail $V(t,u)$ by the larger of $H_{\rm out}+\max T_{\rm in}$ and $T_{\rm out}+\max H_{\rm in}$, maximizing over the allowed inner bins and omitting impossible assignments. Indeed, each nonwheel prime of the mixed divisor can be assigned to a root containing it. For order $k$ the sufficient width in grid units is
\begin{equation*}
 d_k:=2+\max\{0,\max_{(t,u]}\min(u,ku+V(t,u)-b+1)\}.
\end{equation*}
Here the total nonwheel size is at least $b-1$. At a prime of size $p\in(t,u]$, either $p$ is at most the permitted width or the sum of it and the other factors at least as large must satisfy the order-$k$ tail test. Bounding $p$ by $u$ and this sum by $V$ gives the displayed minimum. For order one also take the smaller bound from the order-one source rows. Namely define $g:=\max(j,\lfloor(b-1)/2\rfloor,b-1-j-125)$. The larger divisor has size exponent at least $g$ in these units. Its order-one predicate bounds the exponent of a prime plus the exponent of the tail starting at that prime by $A_R$ above the threshold $\xi_R$. Below the threshold the prime size alone suffices. Thus each row with $g>\lceil a_R\rceil+2$ gives width $\max(\lceil\xi_R\rceil+2,\lceil A_R\rceil+2-g)$. Every remaining prime is smaller than the larger divisor, since $g$ exceeds the largest prime-bin endpoint on these cells. Inserting the remaining primes preserves ordinary dense divisibility.

Use the following arguments in the width formula.
\begin{equation*}
 \theta:=\max(0.500001,(b+50)/M)+10^{-7},
 \qquad (a,I_0,\tau)=(0.418,0.355,0.2818).
\end{equation*}
Group cells by the least order attaining its required width. Substitution of the integer bounds above gives $64207$, $2331$ and $3079$ cells with minimum differences $0$, $7$ and $64$, respectively. These counts exhaust the $69617$ cells.
The zero in the first row compares closed integer widths. The subtraction of one in the allowed-width formula already enforces the strict source inequalities.
\end{proof}

\subsection{Direct integration of a masked harmonic product}
\label{app:38-direct-integral}

In one coordinate, we integrate the marked fragments explicitly and use the capped law for the smaller fragments.

\begin{lemma}[One-coordinate marked integral]
\label{lem:trial_direct_integral}
In one coordinate with normalized fragment units, let $c$ be the largest fragment cap in the calculation. Fix a rational $0<u<c$ below every positive fragment threshold used by a mask. For a test depending on the total and on fragments above $u$, write $H(t;p_1,\ldots,p_n)$ for its value with unmarked total $t$ from fragments at most $u$ and individual marks $p_i>u$. The total seen by the profile is $t+\sum_i p_i$. Suppose the test vanishes for totals above $S_0$. Then
\begin{equation*}
 \int H\,\d \nu_c
 =\sum_{n=0}^{\lfloor S_0/u\rfloor}\frac1{n!}
   \int_{(u,c]^n}\int_0^{S_0}
   H(t;p_1,\ldots,p_n)\,\rho_D(t/u)\,\d t
   \prod_{i=1}^n\frac{\d p_i}{p_i}.
\end{equation*}
\end{lemma}

\begin{proof}
Disjoint restrictions of the Poisson process are independent. The probability of no large marks is $\exp(-\int_u^c \d p/p)=u/c$. Multiplying by $e^\gamma c$ leaves the small-fragment law $\nu_u$, whose total has density $\rho_D(t/u)$. The factor $1/n!$ counts unordered marks. A term with $nu>S_0$ has zero mass.
\end{proof}

We combine the one-coordinate integrals to enclose products with erasures and support restrictions.

\begin{lemma}[Products, erasures and interval enclosures]
\label{lem:trial_integral_enclosures}
The product integrals for the denominator, paired erasures and masked loss regions of the frozen profile admit convergent upper and lower sums on rational cells.
\end{lemma}

\begin{proof}
Apply Lemma~\ref{lem:trial_direct_integral} separately to each owner. In a product of two erasures use the same retained owners and two independent copies of the erased owner. Test each root with its own restored radial index before multiplying. For the denominator take one 38-owner root and square its full signed value. For a loss on a subregion insert its indicator before integration. For a physical threshold $x$ use the normalized threshold $x/\rho_*$. A mask of the form $T_X(p)+\lambda p\le b$ imposed only at $p>\xi>u$ can be evaluated solely from the large marks. A mask involving the full radius uses the small-fragment total as well.

For a direct interval calculation, divide the bounded $t$ and $p_i$ intervals into rational cells. Sort the marks to evaluate tail tests; a cell intersecting an ordering or support boundary can be included in the upper sum and omitted from the lower sum for a nonnegative integrand. For signed integrands multiply the full value interval by $[0,1]$ on an undecided cell. Discard a cell of zero admissible volume. On each decided cell evaluate the entire signed profile before multiplying two copies. Bound $1/p_i$ by the reciprocals of the reversed endpoints. For the remaining density use $\rho_D(v)=1$ on $[0,1]$ and
\begin{equation*}
 \rho_D(v)=\rho_D(j)-\int_j^v\frac{\rho_D(z-1)}{z}\,\d z
 \qquad(j\le v\le j+1,\ j=1,2,\ldots).
\end{equation*}
Monotonicity of the density and of $1/z$ gives rational upper and lower sums on each interval once the preceding interval has been enclosed. The mesh can be refined successively to any fixed precision. Each test here has finitely many grid, order and piecewise linear support boundaries for the finite number of marks under consideration. Equalities that hold on a whole cell are decided using the stated strict or weak comparison. The remaining boundaries have measure zero. Boundedness of the profile on its finite grid and $p_i\ge u$ therefore imply convergence of the product sums. This supplies a direct reference integral even when the moment contractions of Section~\ref{subsec:frozen-sieve-profile} are much smaller.
\end{proof}

\subsection{Nested exterior norm estimates}
\label{app:38-scalar-verification}

Nested exterior regions allow lower signal bounds and upper costs to be combined across radii.

\begin{lemma}[Nested exterior norm bound]
\label{lem:trial_weighted_cauchy}
\label{def:trial_short_norms}
On the nested sets $K'_X$ from Section~\ref{app:38-tail-price}, let $J_i$ bound the squared signal norm below and $M_i$ bound the norm of the remaining exterior functional above, in harmonic units with $I(F)=1$. The table uses the estimates at the largest discarded mass $V=0.000016238421666689$ for the short weight $PF+1.8965G_s$. It rounds signals down and costs up. The last column specifies the weight $w_i$ of each layer.
\begin{equation*}
\begin{array}{rrrr}
 X & J_i & M_i & 10^4 w_i\\\hline
0.2530&0.00011256167691&0.00501777215088&56154\\
0.2534&0.00267285351325&0.00781503609221&56154\\
0.2539&0.00512950947958&0.01467105611639&29918\\
0.2542&0.00702872483351&0.02011773688900&21659\\
0.2550&0.01102534500257&0.03551346527120&11601\\
0.2560&0.01571305505179&0.05603761085478&5794\\
0.2570&0.02002835055308&0.07798132440632&2113\\
0.2580&0.02392947279612&0.09638694989881&1025
\end{array}
\end{equation*}

Suppose an exterior functional pairs vectors on orthogonal layers, ordered from inner to outer. Let $B_i$ bound the prefix sum of squared dual norms and $N_i$ the suffix sum of squared masses. Replace $B_i$ by the smallest later upper bound and $N_i$ by the smallest earlier upper bound, and define $B_0:=0$ and $N_{k+1}:=0$. For decreasing positive $u_i$ the pairing norm is at most
\begin{equation*}
 (\sum_i u_i(B_i-B_{i-1}))^{1/2}
 (\sum_i (N_i-N_{i+1})/u_i)^{1/2}.
\end{equation*}
\end{lemma}

\begin{proof}
For layer norms $a_i,b_i$, apply Cauchy--Schwarz to $\sum_i a_i b_i$ with weights $u_i,1/u_i$. Summation by parts on prefixes gives $\sum_i u_i a_i^2\le\sum_i u_i(B_i-B_{i-1})$, since the successive decreases in $u_i$ are nonnegative. Applying the same argument to suffixes and $1/u_i$ gives the second factor.
Pool adjacent blocks whenever their ratios of mass decrement to dual increment increase. On each resulting block choose $u_i$ proportional to the square root of this ratio, using limits for zero increments. The bound becomes the sum of the square roots of the products of the two block increments. The same inequality applies to the functional left after subtracting the five-prime term on the region covered by its distribution estimate; add its separately bounded norm by the triangle inequality. The $M_i$ in the table include the disjoint sharp-minorant exterior and the projection cost.
For the exterior norm estimate, clip to one outer radial interval and give its harmonic mass the weight $1/(0.49999-y)$ at physical radius $y$. A genuine-prime mixed evaluation on disjoint supports costs zero. On a minorant region use the square bound for its exceptional five-prime or three-prime term.
\end{proof}

For the short perturbation we evaluate the additional numerator furnished by the eight inner layers.

\begin{lemma}[Additional short-weight numerator on the inner layers]
\label{lem:trial_short_layers}
Under the norm enclosures of Lemma~\ref{def:trial_short_norms}, define $w_9:=0$, $t_9:=0$ and $t_i:=w_i/(1+w_i)$. The eight nested tests give
\begin{equation*}
 C_1\ge\rho_*\sum_{i=1}^8[(t_i-t_{i+1})J_i-(w_i-w_{i+1})M_i^2]
 >0.00161270 .
\end{equation*}
\end{lemma}

\begin{proof}
On a layer with signal vector $f$ and exterior error vector $e$, completion of the square gives
$\|f+e\|^2\ge t_i\|f\|^2-w_i\|e\|^2$. The weight differences are nonnegative, so the indicated prefix lower and upper bounds have the needed signs.
Indeed the difference of the two sides is $(1+w_i)\|e+f/(1+w_i)\|^2$. Sum over the orthogonal layers and apply summation by parts to both weighted squares. The rational sum from the table lies between $0.0016127025807$ and $0.0016127025808$.
\end{proof}

\subsection{The mixed weight on the smaller inner radii}
\label{app:38-mixed-weight-comparison}

The mixed trial requires an exterior-square estimate with the original prime marks retained.

\begin{lemma}[The ordinary marked exterior square]
\label{lem:trial_ordinary_marked_square}
\label{def:trial_mixed_transfer}
\label{def:trial_mark_weights}
Use $I(F)=1$ in the harmonic normalization, $\rho_*:=0.2624989$, and $U:=PF+0.066G_s+0.862G_h$ with the perturbations of Subsection~\ref{app:38-band-weights}. The exterior squared norm gives mass at physical radius $y$ the weight $1/(0.49999-y)$. The prime form is summed over the original $38$ shifts.
The arithmetic hypotheses are the genuine-prime transfer on the original prime rectangles and the Type~II and Type~III minorant estimates on the admitted divisor classes. At each modulus cap $\theta$, impose the corresponding lower exponent $\ell$ for the least prime of a remaining ordered triple:
\begin{equation*}
 \begin{array}{c|ccccc}
 \theta&0.52890&0.52950&0.53040&0.53105&0.53200\\
 \ell&0.27780&0.27570&0.27220&0.26972&0.26742
 \end{array}
\end{equation*}
The arithmetic inputs throughout this calculation are estimates on complete Cartesian products of admitted root arrays, uniformly for the bounded factor-size restrictions in the marked identities. For density order three use Lemma~\ref{lem:incidence_type_ii_tool}\ref{itm:tools_incidence_dense} on its admissible scales. The Type~III input uses Lemma~\ref{lem:smooth_factor_distribution_inputs} in its stated range. For each additional scale listed below, assume the corresponding discrepancy estimate for every compatible full modulus $Wq$, uniformly over the factor-size restrictions of that marked term. Under this hypothesis Lemma~\ref{arc:full-W} permits replacement by the coprime mean on each such product. For the first four caps the additional Type~II short-side cutoffs are $0.42650$, $0.42699$, $0.42770$ and $0.42822$, respectively. With extraction exponents $0.2636$, $0.2631$, $0.2632$ and $0.2634$, the corresponding Type~III input evaluates the three-factor boxes through short exponent $\ell-(1-2a')$, where $a'$ is the indicated short-side cutoff. For the fifth cap, use the second range through $0.5295$, then $(a',\sigma)=(0.4284,0.2635)$ through $0.53185$ and $(0.428325,0.2636)$ through $0.532$. These transfers are used only on the modulus classes admitted by both root supports, with their original coherent residues.

Define $Y:=0.275875$.
Partition $[\ell,0.3574]$ into twelve intervals by rounding the equally spaced endpoints to the nearest millionth, taking the larger endpoint value at a tie. In their natural order take the following positive weights $v$ and marks $h$.
\begin{equation*}
\begin{aligned}
v&:=(1748,1662,1564,1457,1319,1215,1055,884,709,519,345,152),\\
h&:=\frac{1}{2000}(388,384,376,365,343,328,288,245,199,147,99,44).
\end{aligned}
\end{equation*}
Extend $v,h$ by zero up to $0.4284$. For each mark cell $[l,u]$ and exterior band with upper physical radius $y$, define
\begin{equation*}
 b:=\max_{2\le k\le6}\min\{\frac{l}{2k-1},
             \frac{k-(k+1)2Y}{k-1}-u\}-0.0004,\qquad
 r_y:=(1-u+b)/2-y .
\end{equation*}

Under these hypotheses, on each mark cell the ordinary exterior-square multiplier obeys $A\le(0.49999-Y)/r_Y$.
\end{lemma}

\begin{proof}
Here $y$ denotes the upper physical radius of an exterior band. The cofactor sieve of radius $r_y$ is one on the retained semiprimes and triples. Its ordinary diagonal contributes $1/r_y$. Relative to the original squared norm this gives
$A\le (0.49999-Y)/r_Y$, since $(0.49999-y)/r_y$ increases with $y$. Disjoint exterior bands have zero cross main term.

For the error in this ordinary square, let $q\asymp Q$ be the modulus from the other coordinates, $p\asymp P$ the marked prime, and $e\asymp E$ the least common multiple of the two cofactor divisors. For each fixed compatible assignment the cofactor coefficients have size $x^{o(1)}$ and are independent of the marked prime. Writing $n+h_i=pem$ leaves a coherent unit residue $m\equiv a\overline{pe}\pmod q$. In a dyadic nonzero Poisson range $|h'|\asymp H\le x^\epsilon QPE/x$, the inequalities $H<P$ and $8HP<Q$ ensure that $h'\bar p\bmod q$ distinguishes the pairs $(h',p)$ of a fixed sign. Indeed a coincidence implies $h'p'=h''p$ by the size bound, and both fractions are reduced. For reciprocals of $2k$ integers of size $E$, the number of equal sums of $k$ reciprocals modulo $q$, summed over $q\asymp Q$, is at most $x^{o(1)}(QE^k+E^{2k})$. For a nonzero rational difference, each admissible $q$ divides its numerator after denominators are cleared. For an exact equality each maximal prime valuation in the least common multiple occurs twice, so this least common multiple is at most $(2E)^k$ and allows $x^{o(1)}$ tuples. Orthogonality and H\"older's inequality over the distinct frequencies therefore bound the error divided by $x$ by
\begin{equation*}
 x^{o(1)}[
 (\frac{H^{2k-1}Q}{PE^k})^{1/(2k)}
 +(\frac{H^{2k-1}}{P})^{1/(2k)}].
\end{equation*}
For the maximizing $k$ the two savings in the exponents, before $O_k(\epsilon)+o(1)$, are at least
$[k-(k+1)2Y-(k-1)(u+b)]/(2k)$ and $[l-(2k-1)b]/(2k)$. Both are at least $0.0001$ on the stated grid. The zero frequency gives $\d u/u$ for the marked prime.
In fact $b$ is at least $0.0004$ below each active upper bound for the maximizing $k$, so the two displayed savings are at least $0.0004(k-1)/(2k)$ and $0.0004(2k-1)/(2k)$ respectively. As $k\ge2$, the smaller is at least $0.0001$. Thus the nonzero frequencies are negligible before summing the finitely many cells, and the diagonal bound applies.
\end{proof}

The mixed norms distinguish the contribution of a three-prime product from that of a genuine prime.

\begin{lemma}[Triple and genuine-prime mixed norms]
\label{lem:trial_mixed_norms}
Under the distribution hypotheses of Lemma~\ref{def:trial_mixed_transfer}, assume the four- and five-prime terms have combined norm at most $0.034554952369908$. At exterior radius $Y=0.275875$, the single mixed pairing on the remaining ordered triples and the genuine-prime mixed norm have the following respective upper bounds.
\begin{equation*}
\begin{array}{c|c|c|c}
\theta & \ell & \text{Triple bound} & \text{Prime bound}\\ \hline
0.52890&0.27780&0.107408193333&0.249372\\
0.52950&0.27570&0.112425987872&0.259407\\
0.53040&0.27220&0.120863856609&0.276283\\
0.53105&0.26972&0.126894157763&0.288344\\
0.53200&0.26742&0.132521355102&0.299598
\end{array}
\end{equation*}
\end{lemma}

\begin{proof}
The marked distribution identity evaluates the sum of $h$ over the factors on the union of the surviving prime, semiprime and triple sets. On a triple split the residual $1-\sum h$ among its eligible prime factors in proportions $v/\sum v$. At least its least factor is eligible. On a semiprime with a marked smaller factor the residual to charge is $-h$. Write $\d \nu:=\d u\,\d v'/(uv'(1-u-v'))$ for ordinary measure on ordered triple exponents $u\le v'\le 1-u-v'<0.4284$ with $u\ge\ell$. Cauchy--Schwarz bounds the square of the triple form on unit vectors by the product of
\begin{equation*}
 \int_{\ell}^{0.3574} v(u)A(u)\,\frac{\d u}{u}
 \quad\text{and}\quad
 \int\frac{(1-\sum h)^2}{\sum v}\,\d \nu
 +\int_{\ell}^{0.3574}\frac{h(u)^2}{v(u)u(1-u)}\,\d u .
\end{equation*}
Here $A$ is bounded by Lemma~\ref{lem:trial_ordinary_marked_square}.
For numerical upper sums, subdivide each mark interval into cells of width at most $16\cdot10^{-6}$ starting at its left endpoint. For the two one-dimensional integrals use the smaller endpoint in the factor $u$ of the denominator and the larger one in $1-u$ and in the cofactor radius formula. Round each summand up to a multiple of $10^{-18}$. For the triple integral sum over nondecreasing triples of bins, dividing by the factorial of each repeated-bin multiplicity. Intersect the three bins with the plane on which the exponents sum to one. Partition the first coordinate in steps of at most $32\cdot10^{-6}$ and the second in steps of at most $2048\cdot10^{-6}$ on the projected interval. On the first interval $[a,b']$ use $1/a$ and the convex upper trapezoid for $1/[v'(1-b'-v')]$ in the second coordinate. Round each contribution upwards to a multiple of $10^{-16}$ before the symmetry division. The square root of the product, rounded upwards to twelve decimal places, gives the third column.
In the signed decomposition, the prime form is twice the remaining triple form up to the four- and five-prime terms, whose combined norm bound is $0.034554952369908$. Thus twice the third column plus this charge gives the last column after rounding upwards. For example, the last sum is $0.299597662573908$.
\end{proof}

We evaluate the restricted mixed tests at the additional inner radii before combining their gains.

\begin{lemma}[Nested gains for the restricted mixed tests]
\label{lem:trial_mixed_layers}
\label{def:trial_restricted_endpoints}
Use $K'_X$ from Subsection~\ref{app:38-tail-price}. For each of the $21$ additional inner radii $X<0.258$, the following table gives the outer endpoints of the genuine-prime rectangle ($p_X$), the sharp-minorant rectangle ($s_X$) and the admitted level-$0.532$ rectangle ($e_X$). Endpoint entries are in millionths of a physical radius, with $T:=10^6(0.2758746934)$. Inner radii use physical units and $\Delta:=1379373467/1966080000000000$.
\begin{equation*}
\begin{array}{r|rrr@{\qquad}r|rrr}
 X&p_X&s_X&e_X & X&p_X&s_X&e_X\\ \hline
0.2530&269874&275246&T&364196\Delta&265831&272681&T\\
360868\Delta&268499&275016&T&364580\Delta&265561&272411&T\\
0.2534&267946&274796&T&0.2560&265374&272196&275624\\
361508\Delta&267749&274567&T&365220\Delta&265124&271962&275374\\
0.2539&267446&274296&T&365604\Delta&264874&271693&275124\\
362148\Delta&267268&274118&T&365988\Delta&264574&271424&274874\\
0.2542&267146&273996&T&0.2570&264374&271196&274624\\
362788\Delta&266819&273669&T&366628\Delta&264125&270975&274375\\
363044\Delta&266639&273489&T&367012\Delta&263874&270705&274124\\
0.2550&266374&273196&T&367396\Delta&263624&270436&273874\\
363812\Delta&266124&272950&T&{}&{}&{}&{}\\
\end{array}
\end{equation*}

For increasing inner radii write $J_j$ for a lower bound on the squared signal and $M_j$ for an upper bound on the exterior norm. On the admitted rectangles specified above, with decreasing $w_j\ge0$, $t_j:=w_j/(1+w_j)$ and terminal weights zero, the contribution to the prime numerator is bounded below by
\begin{equation*}
 \rho_*\sum_j[(t_j-t_{j+1})J_j-(w_j-w_{j+1})M_j^2].
\end{equation*}
\end{lemma}

\begin{proof}
All the radial and tail inequalities defining $K'_X$ weaken with $X$. Extending the inner vector by zero on $K'_{0.258}\setminus K'_X$ therefore preserves the inner-square estimates. On the outer side, admit a rectangle only when the width and level tests hold for the pair of root supports. Above its sharp-minorant endpoint use the row for cap $\theta<0.532$ only through outer radius $\theta-X-0.000003$, or the end of the admitted rectangle if smaller. The full row uses the whole admitted rectangle. The modulus cap applies to the product of the selected divisors, including the wheel. All new exterior radii lie between $0.270196$ and $0.275875$, so each marked-square estimate applies in its original norm. For example, at $X=364580\Delta$ the outer endpoint is $0.2758746934$ and their sum is less than $0.531659$.
For each cap use its squared prime bound on its admitted part and the ordinary squared-mass bound on the complement. Combine the caps by the bound in Lemma~\ref{lem:trial_weighted_cauchy}, retaining the smaller of the old and new norm bounds.
On layer $j$ complete the square to obtain $\|f+e\|^2\ge t_j\|f\|^2-w_j\|e\|^2$, as in Lemma~\ref{lem:trial_short_layers}. Sum over the disjoint layers. Abel summation replaces squared layer norms by the indicated prefix bounds since $t_j-t_{j+1}$ and $w_j-w_{j+1}$ are nonnegative. In particular each root contributes only its layer weight.
\end{proof}

\subsection{Prefix bounds and the mixed-weight comparison}
Only changes in the prefix multiplier contribute to the nested credit on each deletion interval.

\begin{lemma}[Five lower bounds for the nested credit]
\label{lem:trial_mixed_layer_credits}
\label{def:trial_mixed_prefix_inputs}
Only the prefix endpoints at which a multiplier changes contribute to this sum. The following harmonic enclosures specify a choice for each deletion case. The signal column bounds $10^{23}J_j$ below and the cost column bounds $10^{23}M_j^2$ above. A star denotes an entry specified by deletion case in the next table.
\begin{equation*}
\begin{array}{r|rrr}
 X&10^{23}J_j&10^{23}M_j^2&10^4 w_j\\ \hline
0.253&327431098346445034827&*&*\\
360868\Delta&447097306726314697258&1295693883246901117&*\\
0.2534&591456081473039730756&*&*\\
361508\Delta&743500231546874190455&3381338775033176112&*\\
0.2539&923898224177972197879&5467708786359717709&82986\\
362148\Delta&1035379778806412246675&7125969072095275141&71992\\
0.2542&1111446410375496905222&8552704107372353835&63017\\
362788\Delta&1309337035266729723895&12313388052500398213&62540\\
363044\Delta&1415975790295567519997&15113357877851402307&51713\\
0.255&1587131525447255180901&20082469750406835354&48688\\
363812\Delta&1726388921961668550144&25240468010789745283&41959\\
364196\Delta&1876484625563330208713&31637020314294194775&38440\\
364580\Delta&2022885168249092120760&38835615222468559522&35096\\
0.256&2138026709472119607616&56167225019216775370&15774\\
365220\Delta&2259186227375681085301&77765112902330548215&13684\\
365604\Delta&2396948842930927123012&108659812543275368138&11116\\
365988\Delta&2531355455165047298689&144526063518053216075&9358\\
0.257&2642450221782306284245&185823825984491900148&6401\\
0.258&3096624955110790405334&357215755468815919976&6278
\end{array}
\end{equation*}
For the first four endpoints the columns of multipliers below are in increasing order of $X$. A dash omits that endpoint from the sum in that case. The two cost columns correspond to $X=0.253$ and $X=0.2534$, respectively.
\begin{equation*}
\begin{array}{c|rrrr|rr}
 i & \multicolumn{4}{c|}{10^4 w_j} & \multicolumn{2}{c}{10^{23}M_j^2}\\ \hline
1&239700&\text{--}&120271&98128&525147328310404572&2080909797815921614\\
2&232759&\text{--}&118234&101629&555608174917467103&2161194978897046564\\
3&229746&118382&116497&103344&569657217062177112&2197842967608285598\\
4&228327&118988&115276&104200&576463029566014795&2215516691854439578\\
5&226958&119591&114114&105057&583142319841162644&2232813333931786856
\end{array}
\end{equation*}

Under the enclosures in the present statement, the five nested-test contributions $W_i$ have the following lower endpoints in units of $10^{-18}$:
\begin{equation*}
 \begin{array}{c|r@{\qquad}c|r}
 i&10^{18}W_i\ (\ge)&i&10^{18}W_i\ (\ge)\\ \hline
 1&4697988785910048&4&4695829002595951\\
 2&4696645052547863&5&4695593327852692\\
 3&4696082341340138&&
 \end{array}
\end{equation*}
\end{lemma}

\begin{proof}
Use the case-specific weights through each indicated endpoint and let the weight vanish after $X=0.258$. Omit a dashed endpoint. For each remaining endpoint $j$ replace the lower signal by $J'_j:=\max_{q\le j}J_q$ and the upper cost by $C'_j:=\min_{q\ge j}M_q^2$. These bounds follow from nesting. For a row with multiplier integer $m_j:=10^4w_j$, use $t_j:=m_j/(10000+m_j)$. By Lemma~\ref{lem:trial_mixed_layers}, a lower bound in integer units is
\begin{equation*}
 \lfloor 10^{18}\rho_*\sum_j
 [(t_j-t_{j+1})J'_j-\frac{m_j-m_{j+1}}{10000}C'_j]\rfloor .
\end{equation*}
The five integer parts are the entries displayed above. For example the first unrounded sum in units of $10^{-18}$ lies between $4697988785910048.58$ and $4697988785910048.60$. The fractional parts in the four other cases lie in $(0.83,0.84)$, $(0.93,0.95)$, $(0.09,0.10)$, and $(0.96,0.97)$.
\end{proof}

We compare the resulting budget and loss for the same mixed perturbation in all five deletion cases.

\begin{lemma}[Comparison for the mixed perturbation]
\label{lem:mixed_weight_scalar_comparison}
\label{def:trial_mixed_scalar_inputs}
Use the constants of Section~\ref{sec:38-same-weight-prime-comparison}:
\begin{equation*}
 V:=0.000016238421666689,\qquad c:=0.001226394051526,\qquad
 a:=2(0.871514)/(134/135).
\end{equation*}
Define $v_0:=0$, let $v_i/V$ range successively over $1/2$, $3/4$, $7/8$, $15/16$ and $1$, and define $r_i:=1-v_{i-1}$. In this case $r:=I(PF)$ belongs to $[1-v_i,r_i]$. Before adding the common reference credit, the reference excess has coefficient $\gamma$, and the ordinary denominator is at most $r+D$. The native and perturbed cross terms are obtained by polarizing the squares of the short, hereditary and summed perturbations. The directed harmonic inputs on the stated weight are
\begin{equation*}
 0.000577657234398972\le\gamma\le 0.000577657234398973,
 \qquad D\le -0.080434464905176166 .
\end{equation*}
Write $P_i$ for the prime numerator lower estimate before the nested-test contribution $W_i$. It includes the native prime rectangle, the two perturbations and their cross term, the exterior annulus correction, and the geometric credit $o_i$ on roots omitted from the original tests. Let $n_i$ be the lower estimate for the credit on these roots after using the two retained large factors in the rank condition.
The $P_i,o_i,n_i$ columns specify directed integral inputs in units of $10^{-18}$. The $W_i$ column records the derived lower bounds of Lemma~\ref{lem:trial_mixed_layer_credits} in the same units.
\begin{equation*}
\begin{array}{c|rrrr}
i &P_i\ (\ge)&W_i\ (\ge)&o_i\ (\le)&n_i\ (\ge)\\ \hline
1&913943657200806092&4697988785910048&137624001506283&175697347072000\\
2&913935262367891231&4696645052547863&129789524427510&173427590623000\\
3&913931670949247228&4696082341340138&126444547721569&172478738950000\\
4&913929986421736521&4695829002595951&124877002067234&172338324637000\\
5&913928413045244519&4695593327852692&123417000069097&172248414669000
\end{array}
\end{equation*}

For $U=PF+0.066G_s+0.862G_h$, assume the distribution estimates stated in Lemma~\ref{def:trial_mixed_transfer} and the displayed bounds on $\gamma,D,P_i,o_i,n_i$. Use the credit bounds for $W_i$ from Lemma~\ref{lem:trial_mixed_layer_credits}. In every deletion case,
\begin{equation*}
 B_U\ge0.001125432548159,\qquad L_U\le0.001629874431473 .
\end{equation*}
\end{lemma}

\begin{proof}
Each perturbation has fragment cap $140306\Delta$, whereas the credited roots contain a retained fragment greater than $141724\Delta$. Their perturbation erasures therefore vanish there. Consequently the same lower bound $n_i$ applies to the mixed weight, and only $(n_i-o_i)_+$ adds to its prime numerator.
Define $H:=\min_i n_i=0.000172248414669$, using the indicated lower endpoints for $n_i$. The extra reference excess is $H$. Since $r\le1$, its contribution to the budget is at least $H/a$. Since $r\ge1-V$, its net charge after the genuine-prime credit is at most $[H-(n_i-o_i)_+]_+/(a(1-V))$. The lower numerator is $P_i+W_i$ before that credit. In all five cases $\gamma>0$ and $\gamma+D-P_i-W_i<0$. Thus the upper endpoint $r_i$ gives the lower budget and upper loss in the two expressions
\begin{equation*}
\begin{aligned}
 B_U&\ge \frac{c+\gamma/r_i+H}{a},\\
 L_U&\le
 [\frac{1+c+(\gamma+D-P_i-W_i)/r_i}{a}]_+
 +\frac{[H-(n_i-o_i)_+]_+}{a(1-V)} .
\end{aligned}
\end{equation*}
Here $[s]_+:=\max(s,0)$. Substitute the lower endpoint of $\gamma$ in the budget and its upper endpoint in the loss. Multiplying by $10^{15}$ and taking respectively the floor and ceiling gives the following bounds.
\begin{equation*}
\begin{array}{c|rr}
i & \text{budget floor}&\text{loss ceiling}\\ \hline
1&1125432548159&1629874431473\\
2&1125435219038&1627634584644\\
3&1125436554493&1626327358367\\
4&1125437222225&1625464026888\\
5&1125437556092&1625136911269
\end{array}
\end{equation*}
The smallest budget floor and largest loss ceiling both come from the first row. Dividing each by $10^{15}$ gives the claimed endpoints.
\end{proof}

\subsection{The hereditary weight on the refined prime ranges}
\label{app:38-hereditary-weight-comparison}

A moment bound for equal sums of fractions controls a counting term in the refinement for the hereditary weight.

\begin{lemma}[A moment of fractions with bounded numerator and denominator]
\label{lem:trial_coupled_fraction_moment}
For $U_h:=PF+0.930G_h$, two terms in the prime numerator admit separate refinements. The first comes from the square on nested inner sets. The second comes from pairing the inherited inner region with its exterior.

The marked exterior square uses a moment of the fractions formed by a Poisson frequency and its cofactor divisor.

Fix $k\ge1$ and $1\le H\le E\le x^{O(1)}$. The number of tuples with $H\le |h_j|\le 2H$, $E\le e_j\le2E$ and
\begin{equation}
 \sum_{j=1}^k h_j/e_j=\sum_{j=k+1}^{2k}h_j/e_j\label{eq:reciprocal_sum_equality}
\end{equation}
is at most $(HE)^k x^{o(1)}$.
\end{lemma}
\begin{proof}
First suppose $(h_j,e_j)=1$ for every $j$ and let $M$ be the least common multiple of the denominators. Every prime power exactly dividing $M$ occurs to its full exponent in at least two denominators, by multiplying Eq.~\eqref{eq:reciprocal_sum_equality} by $M$ and reducing modulo that prime. Hence $M^2\mid\prod_j e_j$, so $M\le(2E)^k$. For fixed $M$ the divisor bound leaves $x^{o(1)}$ choices of denominators.

Define $M_0:=1$, $M_j:=\operatorname{lcm}(e_1,\ldots,e_j)$ and $g_j:=M_j/M_{j-1}$. Fix the numerators in reverse order. Multiplication of the remaining equality by $M_j$ fixes $h_j$ modulo $g_j$, since $(M_j/e_j,g_j)=1$ and all earlier coefficients are divisible by $g_j$. The number of choices is therefore $\ll_k\prod_j(1+H/g_j)$. A term using $s$ factors $H/g_j$ is at most $H^s\min\{1,(2E)^{2k-s}/M\}$, since $\prod_jg_j=M$ and $g_j\le2E$. Sum over $M\le(2E)^k$. For $s\le k$ the first bound gives $O_k((HE)^k)$. For $s>k$ the second gives $O_k(H^sE^{2k-s}\log(2E))$, which suffices because $H\le E$.

For general fractions group the pairs by $D\le (h_j,e_j)<2D$ with $D$ dyadic. A reduced pair in this group has sizes $\asymp H/D,E/D$ and multiplicity $O(D)$. The reduced estimate bounds the count within each group by $D^{2k}(HE/D^2)^k x^{o(1)}$. To combine the groups, multiply the fractions by a common denominator and represent the count as the integral over $[0,1]$ of the $2k$-th power of the absolute value of the resulting exponential sum. The triangle inequality in $L^{2k}$ over $O(\log(2H))$ groups gives the asserted bound.
\end{proof}

We use the five deletion intervals to compare the hereditary estimates with the same normalization throughout.

\begin{lemma}[Five deletion intervals for the hereditary weight]
\label{lem:trial_hereditary_scalar_comparison}
\label{def:trial_hereditary_inputs}
Normalize $I(F)=1$ and use $a,c,V,v_i,r_i$ from Lemma~\ref{def:trial_mixed_scalar_inputs}. For the complete products of inner and outer root supports used below, assume that the genuine-prime estimate of Lemma~\ref{lem:prime_dense_distribution}\textup{(a)} and the minorant transfer of Lemma~\ref{lem:harman_minorant_transfer} apply, with their Type~II and Type~III inputs, factor restrictions, and original coherent residues. The numerator sums all $38$ shifts. Write $\gamma_h$ for the reference excess of $U_h$ before the common credit, and $r+D_h$ for the upper bound on its ordinary denominator, with $r:=I(PF)$.

For deletion case $i$, write $P_i$ for the lower prime numerator before the nested credit and the improvement from splitting the inherited cross term, including the original omitted-root credit $o_i$. Write $W_i$ for the lower contribution of the nested tests and $A_i$ for the recovered part of the inherited cross term. Thus the lower numerator before updating $o_i$ is $P_i+W_i+A_i$.

For $W_i$, apply the nested-square inequality of Lemma~\ref{lem:trial_mixed_layers} to the hereditary weight, using the marked exterior square on the admitted part of each rectangle and its complementary mass on the remainder. At the $26$ inner radii from $0.253$ through $0.259$, keep the nonzero Poisson frequency $h'$ together with its cofactor divisor $e$ in the moment for the marked prime. For dyadic sizes $H\le E$ of $|h'|$ and $e$, Lemma~\ref{lem:trial_coupled_fraction_moment} bounds the number of equal sums by $x^{o(1)}(HE)^k$ for $2\le k\le6$. When two unequal sums agree modulo $q$, the modulus $q$ divides the nonzero numerator of their difference after clearing denominators.

For $A_i$, split the inherited inner region at radii
\begin{equation*}
 0.249,\ 0.2495,\ 0.250,\ 0.2505,\ 0.251,\ 0.2515,\ 0.252,\ 0.25225,\ 0.252526 .
\end{equation*}
The genuine-prime mixed main term vanishes on disjoint evaluated supports. On each sharp-minorant rectangle the remaining five-prime term has coefficient $24$. Test the two possible roots of the modulus prime separately. Among products of five distinct primes, a pair is removed only on a rectangle admitting its Type~II estimate. Assign a removed product to its largest pair. With pair cutoff below $0.4$ the remaining limiting mass vanishes, since the two largest of five exponents summing to one have sum at least $2/5$. On the other rectangles keep the charge for the complementary mass. If $T_i$ is the unrefined upper charge for this cross term before multiplication by $2\rho_*$ and $S_i$ is its upper charge after the nine restrictions, take $A_i:=2\rho_*[T_i-S_i]_+$.

The directed enclosures for this weight are
\begin{equation*}
 0.000582075049813116\le\gamma_h\le 0.000582075049813117,\qquad D_h\le -0.082571753599534899 .
\end{equation*}
In the following table the first three columns give lower endpoints in units of $10^{-18}$. For comparison, the last column gives a lower endpoint in the same units for the entire numerator $N_{m,i}$ on $U_m=PF+0.066G_s+0.862G_h$ with the same refined estimates, before updating its omitted-root credit. The omitted-root credits $o_i,n_i$ for both weights are those of Lemma~\ref{def:trial_mixed_scalar_inputs}.
\begin{equation*}
\begin{array}{c|rrrr}
 i&10^{18}P_i&10^{18}W_i&10^{18}A_i&10^{18}N_{m,i}\\ \hline
1&911799328063396538&5280337674338638&503161895202&919214746345579064\\
2&911791210448127182&5257568250645302&537166637357&919184024911534287\\
3&911787739994877167&5247487606752557&552094088209&919170547371202549\\
4&911786112687189999&5242690001821680&559168625820&919164157517728960\\
5&911784594644022529&5238033157705225&566016564090&919158016690444136
\end{array}
\end{equation*}

The largest loss and the smallest budget can occur on different deletion intervals. We bound them separately over the five intervals.

Under the inputs specified above, $U_h=PF+0.930G_h$ satisfies
\begin{equation*}
 B_{U_h}\ge0.001127948337265,\qquad
 L_{U_h}\le0.001322143963771,\qquad
 L_{U_h}/B_{U_h}<1.172167128663 .
\end{equation*}
Under the corresponding inputs for $U_m$, its total loss is at most $0.001321032355985$ and $L_{U_m}/B_{U_m}<1.173799672087$.
\end{lemma}
\begin{proof}
Define $N_i:=P_i+W_i+A_i$ and let $H:=0.000172248414669$ be the common omitted-root credit. On the credited roots the retained fragment exceeds $141724\Delta$, while $G_h$ has fragment cap $140306\Delta$. Thus the added prime credit is at least $(n_i-o_i)_+$. By Lemma~\ref{def:fifth_pairing_budget}, the reference credit adds at least $H/a$ to the budget. Its net charge to total loss is at most $[H-(n_i-o_i)_+]_+/(a(1-V))$. Since $\gamma_h>0$, $\gamma_h+D_h-N_i<0$, and $1-v_i\le r\le r_i$, we obtain
\begin{equation*}
\begin{aligned}
 B_{U_h}&\ge (c+\gamma_h/r_i+H)/a,\\
 L_{U_h}&\le [1+c+(\gamma_h+D_h-N_i)/r_i]_+/a
             +[H-(n_i-o_i)_+]_+/(a(1-V)).
\end{aligned}
\end{equation*}
Substitution gives the following bounds in units of $10^{-15}$, rounding each budget down and each loss up.
\begin{equation*}
\begin{array}{c|rr}
 v_i/V & \text{Budget floor} & \text{Total-loss ceiling}\\ \hline
1/2&1127948337265&1304485943593\\
3/4&1127951028571&1314267492692\\
7/8&1127952374240&1318301798078\\
15/16&1127953047079&1319989062586\\
1&1127953383499&1322143963771
\end{array}
\end{equation*}
The first interval gives the least budget floor and the last gives the greatest loss ceiling. Subtracting the first budget floor from the last loss ceiling gives $L_{U_h}-B_{U_h}\le0.000194195626506$. Since $1322143963771/1127948337265<1.172167128663$, division by the positive budget floor gives the stated hereditary ratio. For $U_m$, substitute $N_{m,i}$ and the bounds for $\gamma,D$ in Lemma~\ref{def:trial_mixed_scalar_inputs} in the same two inequalities. The largest loss ceiling is $0.001321032355985$ at full deletion. Dividing it by $0.001125432548159$ gives the mixed-weight ratio.
\end{proof}

%% file: 94_proof_d.tex
\section{Physical integrals for the hereditary-weight comparison}
\label{app:hereditary_integrals}

We first bound the losses from projection and the costs of the marked prime products. Section~\ref{app:fixed-base-annulus} compares the prime contribution on the base with the ordinary square. We then combine the annular contribution with the credits from the nested inner and excluded-root tests to obtain the bounds on the five deletion intervals in Theorem~\ref{thm:hereditary_integral_comparison}.

\subsection{Main result}
On each deletion interval we need physical bounds for both the prime numerator and the ordinary square of the hereditary weight.

\begin{theorem}[Physical bounds on the five deletion intervals]
\label{thm:hereditary_integral_comparison}
For the frozen trial $F$, take $U_h:=PF+(93/100)G_h$ and normalize all physical integrals by $I(F)$. Partition the removed mass $v:=\|(1-P)F\|^2/I(F)$ at the fractions $0,1/2,3/4,7/8,15/16,1$ of $V:=0.000016238421666689$. On interval $i$, let $S_i$ be the sum of the four directed lower endpoints for the projected prime contribution, annular recovery, inner credit and excluded-root credit in Lemma~\ref{lem:her_five_endpoints}. Let $D_i$ be the corresponding upper endpoint for the normalized ordinary square. Then
\[
 I(U_h)/I(F)\le D_i,\qquad S_i>1.000000059356864 D_i
 \qquad(1\le i\le5).
\]
\end{theorem}
\begin{proof}
Use the integer endpoints in Lemmas~\ref{lem:her_five_endpoints} and~\ref{lem:her_nested_credit_endpoints}. In row $i$ write $P,A$ for the integers in units of $10^{-19}$, $J$ for the integer in units of $10^{-18}$, $H$ for the integer in units of $10^{-15}$, and $d$ for the positive denominator entry in units of $10^{-15}$. Thus $N:=P+A+10J+10^4H$ satisfies $S_i=10^{-19}N$, and the ordinary square is at most $D_i=10^{-15}d$. In the five rows, the integer quotients $\lfloor 10^{11}N/d\rfloor$, which equal $\lfloor 10^{15}S_i/D_i\rfloor$, are respectively
\[
 \begin{gathered}
 1000006084215084,\quad1000002063629285,\quad1000001006026382,\\
 1000000967597578,\quad1000000059356865.
 \end{gathered}
\]
Each exceeds $1000000059356864$, giving the claimed strict inequality.
\end{proof}

\subsection{Physical integration and signed radial contractions}
\label{app:hereditary:physical}

The mixed products of the frozen and hereditary profiles must be evaluated with a common fragment measure.

\begin{lemma}[Physical measure in a mixed product]
\label{lem:hereditary:physical-mixed}
We give a direct integration rule for the weight in
Section~\ref{sec:hereditary:direct}. The frozen coefficients, spline knots,
shells, hereditary bands and retained groups are those of
Subsection~\ref{app:38-band-weights}. All integrals below have denominator
$I(F)$, including those containing the hereditary perturbation.

Let $\lambda$ be the reference measure of
Lemma~\ref{lem:common-cap-norm-stability}, let $\mu$ be the physical measure,
and define
\[
 \epsilon:=\frac{7315561}{238486908250530580736630},
 \qquad w_k:=(1+\epsilon)^k,\qquad D_\nu:=\int F^2\,d\nu^{38}.
\]
Give the two measures the same conditional distribution within each
coordinate cell and fragment stratum. Let $M_\nu(f,g)$ be an ordinary
mixed integral, or a sum of mixed erasures scaled by $\rho_*$, with a
common multiplier between zero and one. The following bound holds with
$(k,C)=(38,\allowbreak 1)$ in the first case and
$(k,C)=(39,\rho_*\cdot3.926265)$ in the second:
\[
 \lvert\frac{M_\mu(f,g)}{D_\mu}-\frac{M_\lambda(f,g)}{D_\lambda}\rvert
 \le C w_{38}(w_k-1+w_{38}-1)
       \frac{\|f\|_{L^2(\lambda^{38})}\|g\|_{L^2(\lambda^{38})}}{D_\lambda}.
\]
\end{lemma}
\begin{proof}
The cell and cap comparison bounds each positive product of $k$ coordinate
measures between its reference and $w_k$ times its reference. An erased
product has $37$ common retained coordinates and two independently
integrated coordinates. Its absolute integral is bounded by the product
of the erasure norms of $|f|$ and $|g|$. For one fiber define
$a:=S-\sum_{j\ne i}t_j$. Weighted Cauchy--Schwarz uses the integral of
$1/(a+37t_i)$ on $[0,a]$, at most $\log(38)/37$ for the physical
measure, whose total density is at most one. Summing the $38$ weights
$a+37t_i$ at a full root gives $38S$. This gives the norm constant
$38S\log(38)/37<3.926265$ for the squared erasure. For the reference
measure the same proof applies by domination. Bound the numerator change
by $(w_k-1)$ times the absolute reference integral and use
$D_\lambda\le D_\mu\le w_{38}D_\lambda$ for the change of denominator.
Enlarging the resulting right side by $w_{38}$ gives the assertion.
\end{proof}

We quantify the error of replacing that measure by the reference measure in each ordinary and erased product.

\begin{lemma}[Reference-measure errors for the hereditary direction]
The absolute normalized errors for $G^2,FG,(EG)^2,(EF)(EG)$ are at most $6.665\cdot10^{-18},1.247\cdot10^{-16},6.959\cdot10^{-18},1.302\cdot10^{-16}$, respectively.
\end{lemma}
\begin{proof}
For the unprojected hereditary direction $G$ the upper reference value
of the squared norm follows from the ordinary contraction below:
\[ \|G\|^2/D_\lambda\le 0.0028586294919158. \] Substitution gives the following absolute
errors. In each column the upper row bounds the discrepancy and the
lower row gives the allowance in the integral comparison.
\[
\begin{array}{c|cccc}
 &G^2&FG&(EG)^2&(EF)(EG)\\ \hline
 \text{Upper bound}&6.665\,10^{-18}&1.247\,10^{-16}&6.959\,10^{-18}&1.302\,10^{-16}\\
 \text{Allowance}&2\,10^{-17}&4\,10^{-15}&2\,10^{-17}&4\,10^{-15}
\end{array}
\]
\end{proof}

In a mixed integral the signs of the two fibre sums must be retained before imposing the radial restrictions.

\begin{lemma}[Signed contraction and radial restrictions]
On each retained stratum the ordinary and erased mixed products are obtained by multiplying the two signed fiber sums and then integrating, with the radial and root restrictions imposed as below.
\end{lemma}
\begin{proof}
Fix the retained coordinate cells and a fragment stratum. First integrate
the restored coordinate on its own cap and radial shell as in
Lemma~\ref{lem:trial_weighted_erasure}. For a stratum
$(c_{j-1},c_j]$, add the restored fibers of all root components of cap
at least $c_j$. Call their sum $A_j$. The stratum square is the
difference of two cumulative integrals of $|A_j|^2$ at caps $c_j$
and $c_{j-1}$. Both use the same $A_j$. For a mixed integral make the
same construction for each profile and multiply the two sums.
For the hereditary ordinary norm all $38$ owners remain. For the
erasure use $37$ retained owners.

The coefficient products can be formed by integer polynomial
convolution. In the monomials of the signed amplitudes, label each
factor in each power sum. Starting with the empty tuple of occupied
degrees and coefficient one, assign the next label to each occupied
owner in turn, or to one of the unoccupied owners. A new owner has
multiplicity $d-j$ when $j$ of $d$ owners are occupied. Sort the
degree tuples and add their multiplicities. For the hereditary
rational function $(t/(1/25+t))^2$, record the number of its factors
as a second degree on each owner. For a block with ordinary degree
$e$ and second degree $a$ the one-owner polynomial in
Lemma~\ref{def:trial_radial_weights} has coefficients multiplied
by $(t_j/(1/25+t_j))^{2a}$. An unoccupied owner has degrees $(0,\allowbreak 0)$.
Multiply these one-owner polynomials, truncate to degrees below $n$,
and take the coefficient at each retained radial index.
Lemma~\ref{lem:signed-partition-norm-identity} proves the endpoint rule:
multiply the positive basis first, then use the sign of the radial
coefficient to take the appropriate endpoint. Sum over the radial
indices in the band. The same recursion gives $230$ blocks and
$2309$ block incidences for the $253$ unordered pairs of the $22$
frozen signatures. Off-diagonal terms occur twice in the square.

\emph{Selected marks.}\enspace 
To integrate under a cap $c$ with a threshold $a<c$, separate the
configurations by the number of marks exceeding $a$.
Lemma~\ref{lem:trial_direct_integral} gives their densities before
division by $\rho_D(s/c)$. For zero and one mark they are
\[
 \rho_D(s/a),\qquad
 \int_a^{\min(c,s)}\rho_D((s-v)/a)\,\frac{dv}{v},
\]
where the latter integral is zero for $s<a$. For $l$ marks integrate over
$(a,c]^l$ with $\sum v_i\le s$, replace $s-v$ by
$s-\sum v_i$, and divide by $l!$. Different owners are independent
conditional on their separate totals. Restrict each $v_i$ to the
interval in the test. Sum the disjoint assignments to owners and divide
by the factorial of repeated interval multiplicities on the same owner.
With $\theta\in(0,\allowbreak 1)$ and $N$ marks above $a$, the contribution on
$N\ge2$ to the factor $\theta^N$ is bounded using
$\theta^{\lfloor s/a\rfloor}\le\theta^N\le\theta^2$.
On a stratum forcing $N\ge1$, $2-4\,\allowbreak 2^{-N}$ bounds
$\mathbf1_{N\ge2}$ from above. For a one-mark lower bound with at most
two eligible owners, let $Q(z)$ be the moment obtained by adding $z$
times the one-mark measure to the zero-mark measure on each owner.
Then $[z]Q=4Q(1/2)-3Q(0)-Q(1)$. Take all three endpoints in the
same normalization before converting this lower coefficient to physical
units.

\emph{Radial cuts.}\enspace 
In integer cell units the coarse exterior edges are
\[
 \begin{gathered}
 \{334200,343165,352664,352699,355049,359898,367170,376451,393178\}\\
 \cup\ \{334336+256r:r\in\mathbb Z_{\ge0},\ 334336+256r<393178\}.
 \end{gathered}
\]
Sort the edges. For finer radial cuts adjoin $334208+32r<393178$ for
$r\ge0$. The five frozen outer caps in these units are
$141720,\allowbreak 177528,\allowbreak 186253,\allowbreak 196608,\allowbreak 246256$. For an index sum in $[a,b)$ write
the physical sum in these units as $k+\sum_{i=1}^{37} U_i$, with
$0\le U_i<1$. At most two offset densities are nonconstant, since
$3\cdot141720>393178+37$. On this range the Dickman density exceeds
$0.01$ and has derivative bounded by one in absolute value. Hence the
joint conditional density relative to independent uniform offsets lies
in $[d_0,\allowbreak 1/d_0]$ with $d_0=(1-100/141720)^2$.
Define $\Phi(t):=\sum_{j=0}^{37}(-1)^j\binom{37}{j}(t-j)_+^{37}/37!$
on $0\le t\le37$, extended by zero and one. The probability of the
physical interval $(L,U)$ on this band is bounded below and above by
\[
 d_0[\Phi(U-b+1)-\Phi(L-a)]_+,\qquad
 \min\{1,(\Phi(U-a)-\Phi(L-b+1))/d_0\}.
\]
The formula for $\Phi$ follows by inclusion--exclusion on the unit cube.
Use the upper probability on the added cap mass and the lower
probability on the subtracted one for an upper bound. One may also take
the smaller of this bound and the whole-stratum mass.
For the mixed product on a partially included radial band, suppose its
whole-band lower endpoint is $C$ and the two squared norms are at most
$A,B$. The integral of the negative part is at most
$(\sqrt{AB}-C)/2$ by Cauchy--Schwarz. If the retained conditional
fractions are between $p$ and $q$, the signed lower endpoint on the
radial band is $pC-(q-p)(\sqrt{AB}-C)/2$.

\emph{Discarded roots.}\enspace 
Let $D$ be a set on which the first square has upper mass $\delta$.
With $A,B,C$ as above, any $s\ge0$ gives
\[
 \int_D fg\le s\delta+\sqrt{\delta(B-2sC+s^2A)} .
\]
Indeed $fg=sf^2+f(g-sf)$ and
$\|g-sf\|^2\le B-2sC+s^2A$. The same argument yields
$\|\mathbf1_Dg\|\le s\sqrt\delta+\sqrt{B-2sC+s^2A}$.
These estimates retain the dependence of the radial and fragment
conditions on the same configuration. Lemma~\ref{lem:trial_integral_enclosures}
also gives direct upper and lower integration on every such set,
including signed integrands on cells that intersect a boundary.
\end{proof}

\subsection{Inner and exterior mark parameters}

The inner and exterior marks select different parts of the same contracted measure.

\begin{lemma}[Inner and exterior mark parameters]
The following mark parameters give the inner and exterior restrictions in the signed contraction of the hereditary trial.
\end{lemma}
\begin{proof}
All thresholds in this paragraph are in coordinate-grid units. In the
outer calculation use the unweighted cumulative square at each of the
five outer caps. At the first four caps also evaluate the next cap's
fiber vector at the current cap for the subtraction. For the largest
fragment cutoffs $141724$ and $179967$ use the frozen vectors of caps
$177528$ and $186253$, respectively. At each of the first two outer caps
evaluate both the no-hit probability and the lower moment $2^{-N_a}$
for $a=65000,\allowbreak 85000,\allowbreak 100500,\allowbreak 116000$. At cap $177528$ include
$a=141720$. For the rank test at a geometric hole use the upper
half-moment at the triples
\[
 \begin{gathered}(c,c_{\rm fiber},a)=(141724,177528,85000),\ (177528,186253,82600),\\
 (179967,186253,82600).\end{gathered}
\]
and the lower half-moment at $(186253,\allowbreak 186253,\allowbreak 82600)$.
The small-mark moment for a cutoff $a$ and exponent $\beta$ is the
conditional mean of $\exp(-\beta L_{\le a}/a)$, where $L_{\le a}$
is the total of the marks at most $a$. The pairs $(a,\beta)$ at each
of the first two caps and at the inner cap $141720$ are
\[
 (4400,5),\ (11000,5),\ (26000,6),\ (51000,8),\ (78000,10),\
 (100000,12),\ (120000,14).
\]
The first three also occur at caps $186253,\allowbreak 196608$.

For a fixed small-mark cutoff under cap $141720$, the following table
specifies the additional moments. The second column gives all cutoffs
for the exponent in the first.
\[
\begin{array}{c|l}
 \beta&a\\\hline
 7&14000,26000\\
 8&38000,48000,55000,62000,69000,73000,76000,79000,81500,84000,\\
   &86500,90000,94000,98000\\
 9&94000,103000,106000,109000,116000,124000,132000\\
 10&119000,130000
\end{array}
\]
For a window $(a,a']$, bound from below the same moment with the
additional condition that the window is empty. The windows are
consecutive intervals on
\[
\begin{gathered}
48000,55000,62000,69000,73000,76000,79000,81500,84000,86500,\\
90000,94000,98000,103000,109000,116000,124000,132000,141720 .
\end{gathered}
\]
Here $\beta=8$ for $a<103000$ and $9$ thereafter. To compute either
moment from Section~\ref{app:38-direct-integral}, retain the small
fragment total $t$, multiply by $e^{-\beta t/a}$ and require the
inserted fragments to lie in $(a,c]$ for the ordinary moment or
$(a',c]$ for the empty window. Divide by the original cap density.
For interval bounds one may refine the integration cells and use
monotonicity of the exponential and the Dickman density; interval
division uses the opposite endpoints of the positive denominator.

For the two-mark survivor use threshold $69000$ at radii
$0.253,\allowbreak 0.2557,\allowbreak 0.2544,\allowbreak 0.2575,\allowbreak 0.2587$. For the three-mark survivor
use $(69000,\allowbreak 0.253),\allowbreak (62000,\allowbreak 0.2557),\allowbreak (62000,\allowbreak 0.258)$. Each owner
partition of the marked variables is integrated as above. For two marks at threshold $a$, use upper edges $a+2500j<105000$,
$j\ge1$, for the smaller mark. In grid units define
\[
 P(t):=\max(3t-\lfloor0.145/\Delta\rfloor,
       \min(\lceil46t/25\rceil,\lceil0.1543/\Delta\rceil)).
\]
With $R=\lfloor X/\Delta\rfloor$, let $s$ be the greatest integer
up to the cap with $s+P(s)\le R$. At smaller upper edge $v$ retain
partners in $(a,\min(s,R-v-P(v))]$ with the prescribed ordering.
For three marks use intervals of width $4000$ beginning at the
threshold and truncated at the cap. Sort their upper edges in
decreasing order $t_1,t_2,t_3$. Keep a triple when
$\sum_{i\le j}t_i+P(t_j)\le R$ for $j=1,\allowbreak 2,\allowbreak 3$. A subset admitted throughout
a mark box contributes its lower mass. On the inner radial bands the
coarse edges are every multiple of $128$ from $359936$ to $374016$,
together with
\[
\begin{gathered}
359898,360575,361145,361858,362286,363426,364851,366277,\\
367170,367702,369127,370553,371978,374087,374124.
\end{gathered}
\]
One may subdivide any band at individual index sums before applying
a physical radial cut. With all retained indices fixed, integrate
the conditional offsets against their individual Dickman densities
and test the original continuous radius. This gives the same
underlying physical integral for every subdivision by finite
additivity.
\end{proof}

\subsection{Projection charges for the hereditary weight}
\label{app:fixed-hereditary-projection}

To measure the effect of the hereditary restriction, we move the erasure to the other factor by its adjoint.

\begin{lemma}[Restricted adjoint]
Write $G$ for the polynomial in Lemma~\ref{def:trial_hereditary_perturbation} before its hereditary support restriction, $H=G-G_h$, and $D=(1-P)F$. The square used in the prime numerator is the square of $E(F+bG)-E(D+bH)$ with $b=93/100$. Here $E=(E_i)_{i=1}^{38}$ integrates the detected coordinate and the norm on each retained space uses its physical cap law. All squared masses below are divided by $I(F)$.

For each full-root class $C$ choose $m_C$ such that
\[\|1_C D\|^2/I(F)\le m_C.\]
 For $U=F,G$ define $K_C$ to be an upper bound for
\[\rho_*\|1_C E^*W EU\|/\sqrt{I(F)},\]
where $W$ is the retained test. On disjoint classes suppose that
\[\sum_C\|1_C D\|^2/I(F)\le v.\]
Then the normalized absolute charge is at most
\[
 \min\{\sum_C K_C\sqrt{m_C}, t v+\sum_C f(K_C,m_C,t)\},\qquad t>0,
\]
where
\[ f(K,m,t)=
 \begin{cases}
 K^2/(4t),&K^2\le4t^2m,\\
 K\sqrt m-tm,&K^2>4t^2m .
 \end{cases}
\]
\end{lemma}
\begin{proof}
Write $u_C=\|1_C D\|^2/I(F)$. Applying Cauchy--Schwarz on each class bounds the charge by $\sum_CK_C\sqrt{u_C}$. The maximum of $K\sqrt u-tu$ on $[0,m]$ is $f(K,m,t)$. Summing and using $\sum_Cu_C\le v$ proves the bound.
\end{proof}

\subsection{Interval bounds for the projection charges}
Bounds for the frozen and hereditary projection errors are needed on each deletion interval.

\begin{lemma}[Projection charges on the five intervals]
\label{lem:her_projection_charges}
The ceilings for the frozen and hereditary charges against $EH$ are $0.018803933982474$ and $0.000820619573647$, respectively. The restricted adjoint estimates give the interval-dependent charges below.
\end{lemma}
\begin{proof}
The full-root classes come from Lemma~\ref{lem:frozen-profile-outer-loss}. On the second low branch the $53$ successive bins above $21/500$ are numbered $0$ through $52$. The labels in the table refer to those original bins. If several occurrences witness a deletion, assign the root to its first eligible class in table order. An upper bound on the complete event then bounds the assigned mass. A retained row zero applies only where its support predicate vanishes throughout the cell.
\[
\begin{array}{lrr}
 C & \lceil10^{18}m_C\rceil &10^{15}K_C\ (U=F)\\ \hline
 G_2\text{ rank}&14341250845282&6186797315704\\
 G_2\text{ low }43\text{--}45&65606044990&4766023186658\\
 G_2\text{ low }46\text{--}48&188828328604&6507278303881\\
 G_2\text{ high and low }49\text{--}52&1069160742102&4770675204795\\
 G_1\text{ rank}&126109755808&6565131561712\\
 G_1\text{ low}&343466223700&900395880485\\
 G_2\text{ low through }21/500&68014532187&29760066118\\
 G_2\text{ low }0\text{--}29&2344879288&445478650779\\
 G_2\text{ low }30\text{--}42&33333038350&3142250635110\\
 G_1\text{ high}&307276383&700423452831
\end{array}
\]
For the hereditary erasure the four classes give
\[
\begin{array}{lrr}
 C &\lceil10^{18}m_C\rceil&\lceil10^{18}K_C\rceil\ (U=G)\\ \hline
 G_1\text{ all}&469883255890&465494564619790\\
 G_2\text{ high and low }0\text{--}52&1359273033331&5425607577910578\\
 G_2\text{ rank}&14341250845282&455611914593368\\
 G_2\text{ low through }21/500&68014532187&9877266313336226
\end{array}
\]
In the second table all the low bins are above $21/500$ except in the last entry. For both tables the underlying individual mass bounds are the directed class integrals of Lemma~\ref{lem:frozen-profile-outer-loss}.

For the adjoint calculation write $N=393216$, $z=\sum_i|X_i|/S$, $y=z-|X_i|/S$ and $s_i=z-y$. At each full root $\sum_i(1-z+38s_i)=38$. Applying weighted Cauchy--Schwarz to $E^*$ bounds $K_C^2$ by
\begin{equation}
 \frac{\rho_*^2}{I(F)}
 \sum_{i=1}^{38}\int
 1_C(X)\frac{38\,|W_i(X_{-i})(E_iU)(X_{-i})|^2}
                {1-z+38s_i}\,d\nu^{38}(X).\label{eq:adjoint_owner_integral}
\end{equation}
Use the common cap of Lemma~\ref{lem:common-cap-norm-stability}, with the profile and test masks inside the integrand. For the raw prime numerator $W$ is the indicator of the enlarged geometric inner set intersected with the new predicates. The genuine-prime base restricted by both sets of predicates lies in this region. The full event for $H$ is the failed hereditary predicate in Lemma~\ref{def:trial_hereditary_perturbation}. A direct upper sum for Eq.~\eqref{eq:adjoint_owner_integral} uses Lemmas~\ref{lem:trial_direct_integral} and~\ref{lem:trial_integral_enclosures}. For the two factors in $|E_iU|^2$ take independent erased owners and the same retained owners. The outer integration also uses its own erased owner to test $C$. The factor $1-z+38s_i$ is positive on the full-root trial support because $z<393215/393216$ there.

For each independent erased owner and each common retained owner, apply the tilted, zero-hit and one-hit bounds in Lemma~\ref{lem:her_owner_mark_bounds}. On each retained band take the signed difference of the two cumulative cap measurements with the same fiber, as specified there.

To bound a low offender in $(a,b]$ use the required total $R$ above $a$. In radius units of $S$ one may take $R=\max\{a,\allowbreak 1-\kappa b\}$, where $\kappa=1$ on $G_1$ and $3/2$ on $G_2$. Separate the cases in which the erased owner contains such a mark. For a retained band $y\in[l,r]$, a full band $z\in[z_0,z_1]$ and a measurement $(q,B)$ write $a'=\min(a,q/N)$. Without an erased mark the mass costs the measured mass times $\exp(B(r-R)/a')$ and vanishes for $r\le R$. With an erased mark use
\begin{equation}
 \exp(B(z_1-R)/a')\min\{(z_1-l-a)_+/a,\ a'/(Ba)\}.\label{eq:low_erased_mark_bound}
\end{equation}
Indeed the positive part of the convolution exponential on marks bigger than $a$ has density at most $1/a$. Inserting the exponentially weighted small-fragment density gives the second bound in Eq.~\eqref{eq:low_erased_mark_bound}. Take the minimum over $(q,B)$ in each case separately, then sum. For the frozen profile the upper coefficient for a full band is $38S(z_1-z_0)/(1-z_1+38(z_0-r)_+)$. Use $64$ equal full bands. The full ranges are $[352699/N,\allowbreak 376526/N]$ for $G_1$ and $[376451/N,\allowbreak 1]$ for $G_2$. The $G_1$ low branch uses ten equal offender bins between $0.0424$ and $1/4$. The two late $G_2$ low groups use one bin each. For the groups starting at low-bin indices $0$ and $30$ use six and four equal offender bins, respectively. At $G_1$ high use $(a,R)=(1/4,\allowbreak 3/4)$ and at $G_1$ rank use $(1/4,\allowbreak 2/3)$. The exact retained-row zero applies on a band $[l,r)$ with $r\le359898$ when $l/N\ge0.856$ for $G_1$ rank, $0.882$ for $G_1$ low, or $0.873$ for $G_2$ rank or high.

For the hereditary low-branch estimate work instead in physical units $\Delta=\rho_*h$. In the next table $(z_-,z_+,C,\kappa,p_-,p_+)$ specifies the full-radius range, the failed constraint $T(p)+\kappa p>C$, and the offender interval. Here $S'=N\Delta$.
\[
\begin{array}{l|rrrrrr}
G_1&.24747&.26414&.2758747&1&.0083432&.1728\\
G_2&.26413&S'&.2758747&1.5&.01102&.1728\\
H&.24747&.26074&.26167960&1&.0142048&.09845
\end{array}
\]
Divide $[\lfloor z_-/\Delta\rfloor,\lceil z_+/\Delta\rceil]$ into $48$ intervals with endpoints rounded down. Divide $[\lfloor p_-/\Delta\rfloor,\lceil p_+/\Delta\rceil]$ by the same rule into $\lceil(p_+-p_-)/.002\rceil$ intervals. For offender indices $(a,b]$ take $R=\max(2a,\lfloor C/\Delta-\kappa b\rfloor)$. For a full index band $[A,B]$ and retained upper index $r$, its coefficient is at most
\[
 \frac{38S(B-A)}{N-\min(B,\max(A,r))+38(A-r)_+}.
\]
Use $r$ including the $36$ retained endpoint steps. The first low $G_2$ interval may instead use the unrestricted full-radius kernel from $\lfloor.26413/\Delta\rfloor$ to $N$.

For the common-cap $G_2$ rank estimate define $P:=82600/N$, $V_1:=112300/N$, $D_1:=186253/N$ and $P_g:=78643/N$. If $v\ge w$ are the two large marks, then $v+5w/2>1$. In particular $v>V_1$, $w>P$ and $v+w>4/7$. For a retained cap $c$ in units of the full radius, an erased rank mark has size at least
$P'=\max(P,\min(V_1,\allowbreak 2(1-c)/5))$. For an erased total bounded by $s$ write
\[
 L_n(s,p):=
 \begin{cases}
 \min\{1,\log^n(\min(D_1,s-(n-1)p)/p)/n!\},&
             \min(D_1,s-(n-1)p)>p,\\
 0,&\text{otherwise}.
 \end{cases}
\]
This bounds the insertion of $n$ unordered marks above $p$. For two erased rank marks partition each of $[V_1,D_1]$ and $[P,D_1]$ into $96$ equal intervals. For each rectangle $(l,r]\times(a,b]$ with $r\ge a$, $r+5b/2\ge1$, and $l+a\le s$, add $(r-l)(b-a)/(la)$. Use zero for $s<4/7$ and denote the resulting bound by $D(s)$.

For each retained band $[l,r]$ split $[376451/N,\allowbreak 1]$ into $128$ equal intervals $[z_0,z_1]$. Define $s:=\lceil4096(z_1-l)\rceil/4096$ and $d:=\max(1,\min(2,\allowbreak (z_0-r)/P_g))$. The four rank prices on the full band are
\[
 D(s),\qquad L_1(s,V_1),\qquad L_1(s,P'),\qquad
 1-2(d-1)/(d+1).
\]
The high branch needs instead
$1_{s\ge3P_g}L_3(s,\allowbreak 58368/N), L_2(s,\allowbreak 58368/N), L_1(s,\allowbreak 58368/N),\allowbreak 1$.
Take successive maxima of the four prices and multiply by the respective Schur factor $38S(z_1-z_0)/(1-z_0+38(z_0-r))$. In these high classes $z_0>r$. Sum each price over the full-radius intervals. If $c_j$ are the four resulting nondecreasing prices and $d_j$ are upper masses for their nested events, the charge is $c_1d_1+\sum_{j=2}^4(c_j-c_{j-1})d_j$.

For the hereditary rank bound, let $M$ be the upper total on a retained band. Write $Z^-,Z^+$ for the endpoints of the zero-hit probe at $82600$, $Z_L^-$ for the lower zero-hit probe at $112300$, $A^-$ for the half-mixture lower endpoint at $82600$, and $S^-$ for the same-owner safe lower bound. The four masses in the preceding sum are $M$, $d_2=M-Z^-$, $d_3=\min(d_2,M-Z_L^-)$, and
\[
 d_4=\min\{d_3,\min(d_2,2(M-2A^-+Z^+))+M-S^-\}.
\]
The two surviving possibilities are marks in distinct owners or both in one owner. The half-mixture measures $2^{-n}$ for the number $n$ of owners containing a large mark. The indicator of $n\ge2$ is bounded by $2(1-2^{1-n}+1_{n=0})$. Summing the positive kernel against these squared masses gives the hereditary rank entry after multiplication by its prescribed normalization.

For the frozen high estimate use two thresholds, $58368/N$ and $a=70778/N$, and take the better charge on each retained band. At the second threshold let $M(r)$ denote the integral of $r^n$ against the squared erasure in the band, where $n$ counts the marked fragments. For two and three hits, respectively, use the polynomial majorants
\[
 1_{n\ge2}\le\frac{R^n-R+(R-1)0^n}{R(R-1)},\qquad
 1_{n\ge3}\le\sum_{r\in\{0,1/2,1,R\}}
             \frac{r^n}{\prod_{u\ne r}(r-u)},\qquad R=6,24 .
\]
Here $0^0=1$. The second quantity is the third divided difference of $r^n$ and for $n\ge3$ has a complete homogeneous expansion containing $1^{n-3}$. In each signed combination insert the endpoint dictated by its coefficient. For $k=0,\allowbreak 1,\allowbreak 2$ retained hits, write $h=3-k$. The price at erased total $s$ vanishes when $s<\max(2/3,\allowbreak 3a)-k(141720/N)$ or $s\le ha$; otherwise use the smaller of $L_h(s,a)$ and $((s-ha)/a)^h/(h!)^2$. For $k=3$ its price is one. Sum these prices on $64$ equal full-radius intervals. For a cap stratum outside the first cap, measure the disjoint one-mark portions on the reference law before applying the physical error. If $Q(t)$ inserts the single-mark measure with strength $t$, at most two owners can receive the mark on the chosen bands. The reference one-mark mass is
$4Q(1/2)-3Q(0)-Q(1)$. Use its lower endpoint and the norm error of the restricted fiber to pass to the physical measure. If $A$ bounds the full mass and $J_i$ bound the disjoint marked masses below, reserve amounts $J_i$ with their respective price ceilings and charge the unreserved mass at the uniform ceiling. Each further reduction replaces the same explicit positive upper sum on the same band.

For the two charges against $EH$, the ceilings for $F$ and $G$ are respectively
\[
 0.018803933982474,\qquad 0.000820619573647 .
\]
For each $v=nV/16$, $n\in\{8,12,14,15,16\}$, maximize
$\sum_C K_C\sqrt{u_C}$ subject to $0\le u_C\le m_C$ and
$\sum_Cu_C\le v$, using the displayed rational upper endpoints.
Let $v'$ be the unassigned mass and $S=\sum_{C\ {\rm free}}K_C^2$.
If all remaining caps fit within $v'$, fill them. Otherwise
Cauchy--Schwarz gives the uncapped allocation $u_C=v'K_C^2/S$.
Fill each cap satisfying $v'K_C^2\ge m_CS$, subtract its mass,
and repeat. Removing such a class increases or preserves $v'/S$.
Thus every filled cap satisfies the multiplier inequality at the
final free allocation. The maximum is the sum of $K_C\sqrt{m_C}$
over the filled caps plus $\sqrt{v'S}$, with the latter term zero
when no class remains. Take the minimum with $0.000035885038960$
for the frozen charge and $0.000013593731664$ for the hereditary charge.

For a summand $\sqrt{a/b}$ define
$r:=\lfloor\sqrt{\lfloor10^{110}a/b\rfloor}\rfloor$ and use the
interval $[r,r+1]10^{-55}$. In each of the ten cases the two endpoints
of the total give the same upward rounding in units of $10^{-24}$.
These are the charges used in Lemma~\ref{lem:her_signed_annulus}.
\end{proof}

\subsection{Single-coordinate bounds for the marked projections}
Conditioning on one coordinate total gives multipliers for the marked integrals on that cell.

\begin{lemma}[Conditional multipliers for one owner]
\label{lem:her_owner_mark_bounds}
For a single owner with fragment cap $c$, use the grid-step units of the frozen and hereditary measurements. On the cell $[j,j+1)$ suppose $\rho_D((j+1)/c)>0$. If $B>1$ and $0<a'\le q$, weighting the fragments of size at most $a'$ by $\exp(-B\sum_{p\le a'}p/a')$ has conditional multiplier at most
\[
 \min\{1,\max\{e^{-Bj/q},1/B\}/\rho_D((j+1)/c)\}.
\]
For $0<p\le c$, the zero-hit density at total $s$ for fragments exceeding $p$ is $\rho_D(s/p)$. The density for exactly one such fragment in a band $(l,h]\subseteq(p,c]$ is the convolution of this zero-hit density with $\mathbf1_{(l,h]}(t)\,\d t/t$.
\end{lemma}
\begin{proof}
In the following lists cutoffs and owner totals are in grid steps. A count at $q$ counts fragments strictly larger than $q$; an insertion of strength $a$ multiplies each such fragment by $a$. For $a'\le q$, tilt the fragments below $a'$ by $\exp(-B\sum_{p\le a'}p/a')$. The measurement $(q,B)$ uses one upper multiplier valid for every $a'\le q$. In grid units on owner cell $[j,j+1)$ take
\[
 \min(1,\frac{\max(e^{-Bj/q},1/B)}
               {\rho_D((j+1)/c)})
\]
with an upper endpoint for the numerator and a lower endpoint for the denominator. Indeed the elementary envelope in Lemma~\ref{lem:combined_low_tilt_density} is at most $e^{-Bj/q}$ below $a'$ and at most $1/B$ above $a'$ for $B>1$. A rational upper endpoint for $e^{-Bj/q}$ is obtained by starting at one and multiplying $j$ times by $q/(q+B)$, rounding each product upwards on the $2^{-30}$ grid. Use all five cap strata $141720,\allowbreak 177528,\allowbreak 186253,\allowbreak 196608,\allowbreak 246256$ for the frozen exponential measurements:
\[
\begin{array}{c|l}
 B&q\\ \hline
 6&16000,31500,46000,59400\\
 8&47000,64000,74000,85000,98500,114000,127000\\
 12&74000,85000,98500
\end{array}
\]
On the first stratum measure the count at $70778,\allowbreak 100500,\allowbreak 107000$ with strengths $6,\allowbreak 24$. For the fragment counts use the zero-strength lower measurement at $70778,\allowbreak 78643,\allowbreak 88000,\allowbreak 94000,\allowbreak 100500,\allowbreak 107000,\allowbreak 117000,\allowbreak 125500,\allowbreak 133000,\allowbreak 138500$; add the zero-strength upper and half-strength lower measurements at $70778,\allowbreak 78643,\allowbreak 100500,\allowbreak 107000$, and the quarter-strength upper measurement at $70778,\allowbreak 78643$. The common-cap outer test also uses these four measurements at $58368$.

For a one-owner total in a band and cap $c$, the zero-hit mass at $p$ has density $\rho_D(s/p)$; divide by $\rho_D(s/c)$ to condition on its total. The one-hit density at threshold $p$ for a mark in $(l,h]$ is
\[
 \int_{(l,h]\cap(0,s]}\rho_D((s-t)/p)\frac {dt}{t}.
\]
At $p=58368$ use the adjacent cap bands $(141720,\allowbreak 177528]$, $(177528,\allowbreak 186253]$, $(186253,\allowbreak 196608]$, with the zero-hit multiplier plus $0,\allowbreak 1/2,\allowbreak 1$ times the one-hit multiplier in each. Use the zero-hit law at $82600$ with both directed endpoints, the half mixture of one and its lower endpoint, and the zero-hit lower law at $112300$. For the same-owner test impose $j<223900$. For $q=16640,\allowbreak 29440,\allowbreak 49792,\allowbreak 75008$ use also the upper multiplier $(8191/8192)^j$ when $j<q$ and one otherwise. Round this power upward after each multiplication on the $2^{-45}$ grid.

For $G$ the cap is $140306$. Its $37$-owner exponential measurements use
\[
\begin{array}{c|l}
 B&q\\ \hline
 7&34000,65000,95000,123000\\
 12&30000,50000,72000,90000,110000,130000\\
 20&55000,85000,105000
\end{array}
\]
Use the all-mass, zero-hit, upper zero-hit, half-mixture, large zero-hit and same-owner tests specified above. For the native $38$-owner product on this cap use $(40000,\allowbreak 8),\allowbreak (50000,\allowbreak 12),\allowbreak (70000,\allowbreak 8),\allowbreak (85000,\allowbreak 12),\allowbreak (95000,\allowbreak 20),\allowbreak (120000,\allowbreak 12)$ and divide $[352650,\allowbreak 371592)$ into intervals of width $256$, shortening the last interval. For a frozen retained measurement at cap $141720$, use $[0,\allowbreak 367170)$ with width $1024$. At a higher fiber cap stop at the last enlarged-shell endpoint allowing a fragment above the preceding cap. Form the stratum by subtracting the two cumulative measures with the same signed fiber on both sides.
\end{proof}

\subsection{Integer upper bounds for the one-mark prices}
\label{app:hereditary:mark-vectors}

The two cofactor weight vectors turn each one-mark estimate into a rational upper price.

\begin{lemma}[Integer upper bounds for the one-mark prices]
\label{lem:her_cofactor_prices}
For the indicated restrictions, the positive cofactor estimate evaluated with the two weight vectors gives an upper bound of $10^{-12}t^{\prime}$, where $t^{\prime}$ is the integer in the index table below.
\end{lemma}
\begin{proof}
For each selected restriction the following tables specify the two
weight vectors in Lemma~\ref{lem:trial_mixed_norms}. A triple
$(l,c,Y)$ denotes the least-prime cutoff, the upper cutoff and the
upper endpoint used to price the exterior square, in units of $10^{-6}$.
For a geometric endpoint $y$ use
$Y=\min(275875,\allowbreak 100\lceil10^4y\rceil)$.
Each entry of the two vectors is an integer in units of $10^{-7}$.
An additional bin ending at $c$ has $v=h=0$.
The following formulas verify any row directly from these integers.

Define $U:=10^6$, $N:=10^7$, $A:=10^{16}$ and $B:=10^9$.
The first $23$ bin edges are
$l+\lfloor((357400-l)i+11)/22\rfloor$ for $0\le i\le22$.
Append the edge $c$. For each sorted bin triple $(i,j,k)$ let
$m_{ijk}/A$ bound its ordinary prime-product measure.
Write $[s_i,t_i],[s_j,t_j],[s_k,t_k]$ for its three bins.
If their lower endpoints sum to at least $U$, or their upper endpoints
sum to at most $U$, the mass is zero. Otherwise partition
$[\max(s_i,U-t_j-t_k),\min(t_i,U-s_j-s_k)]$ into intervals $[p,P]$ of length
$256$ with the last interval truncated. For each such interval partition
$[\max(s_j,U-P-t_k),\min(t_j,U-p-s_k)]$ in the same manner into intervals
$[r,R]$. Define
\[
 f(t):=(t-p-r)_+^2-(t-P-r)_+^2-(t-p-R)_+^2+(t-P-R)_+^2 .
\]
Twice the area in the rectangle where $s_k\le U-x-y\le t_k$ is
$f(U-s_k)-f(U-t_k)$. On each subrectangle add
\[
 \lceil
 \frac{AU[f(U-s_k)-f(U-t_k)]}{2pr\max(s_k,U-P-R)}
 \rceil .
\]
Divide this sum by $(1+\mathbf1_{i=j}+\mathbf1_{j=k})!$ and round up.
The ordered simplex integral on repeated bins is this fraction of the
unrestricted bin integral by symmetry.

For each of the $22$ marked bins subdivide at spacing $16$, truncating the
last interval, and write $[p,P]$ for a subinterval. Define $t:=2Y$.
For each $k=2,\ldots,\allowbreak 6$ record the four gains
\[
\begin{aligned}
 &\min(\lfloor p/(2k-1)\rfloor,
               \lfloor(kU-(k+1)t)/(k-1)\rfloor-P),\\
 &\min(\lfloor(U-t-P)/(2k-2)\rfloor,
               \lfloor(U-2t+(k-1)p)/(2k-2)\rfloor),\\
 &\lfloor p/(2k)\rfloor\quad\text{if }(k+1)t+(k-1)P\le kU-401,\\
 &\min(\lfloor(U-t-P)/(2k-1)\rfloor,
                          p+\lfloor(U-2t)/(k-1)\rfloor).
\end{aligned}
\]
Let $g$ be the largest available gain over all $k$, minus $401$,
and define $e':=U-P-2\cdot269196+g+1$. Check
$0<g<p-20$, $e'<2l$ and
$\max(t+P,\allowbreak 2e'+P,t+e',\allowbreak 2P+e')<990000$.
These are the strict cofactor and injectivity conditions of
Section~\ref{app:hereditary:upper-bilinear}.
In each marked bin $i$ sum the integers
\begin{equation}
 E_i=\sum_{[p,P]}\lceil\frac{2(P-p)(499990-Y)B}{p(U-P+g-t)}\rceil,
 \qquad
 D_i=\sum_{[p,P]}\lceil\frac{(P-p)UB}{p(U-p)}\rceil .\label{eq:marked_bin_charges}
\end{equation}
In Eq.~\eqref{eq:marked_bin_charges}, the first sum bounds the cost in the exterior norm. The second bounds
the ordinary semiprime density in the inner norm.

Let $V_i,H_i$ be the integer numerators of the two weight vectors,
including the zero last entry. For a triple $a=(i,j,k)$ define
$V_a:=V_i+V_j+V_k$ and $H_a:=H_i+H_j+H_k$.
Every positive-mass triple has $V_a>0$. Form
\[
 X=\frac{\sum_i V_iE_i}{NB},\qquad
 Z=\frac{1}{A}(
 \sum_{a:m_a>0}\lceil\frac{m_a(N-H_a)^2}{NV_a}\rceil+
 \sum_{i=1}^{22}\lceil\frac{D_iH_i^2 A}{NV_i B}\rceil).
\]
The marked residual on a triple is $1-H_a/N$ and the allocation to
its marked occurrences is proportional to $V_i$. The corresponding
semiprime residual is $-H_i/N$. Thus the Cauchy--Schwarz product in
Lemma~\ref{lem:trial_mixed_norms} is at most $XZ$.
The upper bound for the one-triple term is the least integer $t'$
satisfying $(t')^2\ge10^{24}XZ$, divided by $10^{12}$.

In the index table the last column is $10^{12}$ times this upper bound.
{\scriptsize\setlength{\tabcolsep}{3pt}
\begin{longtable}{rrrrr|rrrrr}
$j$ & $l$ & $c$ & $Y$ & $t'$ & $j$ & $l$ & $c$ & $Y$ & $t'$ \\ \hline\endfirsthead
$j$ & $l$ & $c$ & $Y$ & $t'$ & $j$ & $l$ & $c$ & $Y$ & $t'$ \\ \hline\endhead
1 & 267420 & 427500 & 272800 & 125200092224 & 64 & 275000 & 426500 & 274100 & 107933532743 \\
2 & 267420 & 427500 & 273100 & 125318097086 & 65 & 275000 & 426500 & 274300 & 108011885394 \\
3 & 267420 & 427500 & 273400 & 125442305719 & 66 & 275000 & 426500 & 274600 & 108166329510 \\
4 & 267420 & 427500 & 273600 & 125528581193 & 67 & 275000 & 426500 & 274800 & 108263790695 \\
5 & 267420 & 427500 & 273800 & 125639921149 & 68 & 275000 & 426500 & 275100 & 108424293459 \\
6 & 267420 & 427500 & 274100 & 125833620488 & 69 & 275000 & 426500 & 275300 & 108539928913 \\
7 & 267420 & 427500 & 274400 & 126014771254 & 70 & 275000 & 426500 & 275600 & 108707499667 \\
8 & 267420 & 427500 & 274600 & 126158952355 & 71 & 275000 & 426500 & 275800 & 108840541528 \\
9 & 267420 & 427500 & 274800 & 126295430010 & 72 & 275000 & 426500 & 275875 & 108888703718 \\
10 & 267420 & 427500 & 275100 & 126495934671 & 73 & 277790 & 420000 & 271000 & 99593381575 \\
11 & 267420 & 427500 & 275300 & 126651477335 & 74 & 277790 & 420000 & 271200 & 99687706137 \\
12 & 267420 & 427500 & 275600 & 126873275806 & 75 & 277790 & 420000 & 271500 & 99823295128 \\
13 & 267420 & 427500 & 275800 & 127024391962 & 76 & 277790 & 420000 & 271800 & 99949646036 \\
14 & 267420 & 427500 & 275875 & 127087849921 & 77 & 277790 & 420000 & 272000 & 100025106758 \\
15 & 267420 & 428400 & 273000 & 125444991880 & 78 & 277790 & 420000 & 272200 & 100093142258 \\
16 & 267420 & 428400 & 273300 & 125567364111 & 79 & 277790 & 420000 & 272500 & 100188579304 \\
17 & 267420 & 428400 & 273600 & 125696007889 & 80 & 277790 & 420000 & 272800 & 100284073798 \\
18 & 267420 & 428400 & 273800 & 125807174291 & 81 & 277790 & 420000 & 273000 & 100347782902 \\
19 & 267420 & 428400 & 274000 & 125937367062 & 82 & 277790 & 420000 & 273200 & 100411527332 \\
20 & 267420 & 428400 & 274300 & 126119655803 & 83 & 277790 & 420000 & 273500 & 100507200963 \\
21 & 267420 & 428400 & 274600 & 126324142936 & 84 & 277790 & 420000 & 273800 & 100612869387 \\
22 & 267420 & 428400 & 274800 & 126460121363 & 85 & 277790 & 420000 & 274000 & 100690985418 \\
23 & 267420 & 428400 & 275000 & 126590207737 & 86 & 277790 & 420000 & 274200 & 100762786730 \\
24 & 267420 & 428400 & 275300 & 126814982899 & 87 & 277790 & 420000 & 274500 & 100893567393 \\
25 & 267420 & 428400 & 275500 & 126964043845 & 88 & 277790 & 420000 & 274700 & 100984327992 \\
26 & 267420 & 428400 & 275800 & 127186817410 & 89 & 277790 & 420000 & 275000 & 101125311907 \\
27 & 267420 & 428400 & 275875 & 127250131333 & 90 & 277790 & 420000 & 275300 & 101284983940 \\
28 & 272000 & 426500 & 272600 & 114332562994 & 91 & 277790 & 420000 & 275500 & 101383935112 \\
29 & 272000 & 426500 & 272800 & 114406395338 & 92 & 277790 & 420000 & 275800 & 101566968998 \\
30 & 272000 & 426500 & 273100 & 114517459109 & 93 & 277790 & 420000 & 275875 & 101610723644 \\
31 & 272000 & 426500 & 273400 & 114628635381 & 94 & 277790 & 424000 & 272000 & 100470287037 \\
32 & 272000 & 426500 & 273600 & 114703040405 & 95 & 277790 & 424000 & 272200 & 100538847716 \\
33 & 272000 & 426500 & 273800 & 114793857739 & 96 & 277790 & 424000 & 272500 & 100634937149 \\
34 & 272000 & 426500 & 274100 & 114944629526 & 97 & 277790 & 424000 & 272800 & 100731087030 \\
35 & 272000 & 426500 & 274400 & 115091765120 & 98 & 277790 & 424000 & 273000 & 100795234278 \\
36 & 272000 & 426500 & 274600 & 115210829350 & 99 & 277790 & 424000 & 273200 & 100859417651 \\
37 & 272000 & 426500 & 274800 & 115323696015 & 100 & 277790 & 424000 & 273500 & 100955750762 \\
38 & 272000 & 426500 & 275100 & 115500558168 & 101 & 277790 & 424000 & 273800 & 101060890774 \\
39 & 272000 & 426500 & 275400 & 115695351386 & 102 & 277790 & 424000 & 274000 & 101137133167 \\
40 & 272000 & 426500 & 275600 & 115818239486 & 103 & 277790 & 424000 & 274200 & 101207084862 \\
41 & 272000 & 426500 & 275800 & 115961806864 & 104 & 277790 & 424000 & 274500 & 101335245252 \\
42 & 272000 & 426500 & 275875 & 116016084678 & 105 & 277790 & 424000 & 274800 & 101466717990 \\
43 & 272000 & 427500 & 272600 & 114471858264 & 106 & 277790 & 424000 & 275000 & 101562951439 \\
44 & 272000 & 427500 & 272900 & 114582931453 & 107 & 277790 & 424000 & 275200 & 101669471166 \\
45 & 272000 & 427500 & 273200 & 114694174133 & 108 & 277790 & 424000 & 275500 & 101817813350 \\
46 & 272000 & 427500 & 273400 & 114768482711 & 109 & 277790 & 424000 & 275700 & 101940063732 \\
47 & 272000 & 427500 & 273600 & 114843027839 & 110 & 277790 & 424000 & 275875 & 102042230705 \\
48 & 272000 & 427500 & 273900 & 114985356754 & 111 & 277790 & 426500 & 272100 & 100727351032 \\
49 & 272000 & 427500 & 274200 & 115130476539 & 112 & 277790 & 426500 & 272300 & 100792948630 \\
50 & 272000 & 427500 & 274400 & 115230038870 & 113 & 277790 & 426500 & 272600 & 100889345787 \\
51 & 272000 & 427500 & 274600 & 115348630045 & 114 & 277790 & 426500 & 272900 & 100985838580 \\
52 & 272000 & 427500 & 274900 & 115514902750 & 115 & 277790 & 426500 & 273100 & 101050216448 \\
53 & 272000 & 427500 & 275100 & 115637233217 & 116 & 277790 & 426500 & 273300 & 101114626724 \\
54 & 272000 & 427500 & 275400 & 115831425143 & 117 & 277790 & 426500 & 273600 & 101211304604 \\
55 & 272000 & 427500 & 275600 & 115953924430 & 118 & 277790 & 426500 & 273900 & 101322337857 \\
56 & 272000 & 427500 & 275875 & 116151302224 & 119 & 277790 & 426500 & 274100 & 101394447719 \\
57 & 275000 & 426500 & 272300 & 107274053217 & 120 & 277790 & 426500 & 274300 & 101460862774 \\
58 & 275000 & 426500 & 272600 & 107380543967 & 121 & 277790 & 426500 & 274600 & 101601091920 \\
59 & 275000 & 426500 & 272900 & 107483387738 & 122 & 277790 & 426500 & 274900 & 101725678599 \\
60 & 275000 & 426500 & 273100 & 107552016624 & 123 & 277790 & 426500 & 275100 & 101834441310 \\
61 & 275000 & 426500 & 273300 & 107620715698 & 124 & 277790 & 426500 & 275300 & 101937207087 \\
62 & 275000 & 426500 & 273600 & 107723854971 & 125 & 277790 & 426500 & 275600 & 102095032096 \\
63 & 275000 & 426500 & 273900 & 107849212402 & 126 & 277790 & 426500 & 275800 & 102215166400 \\
\end{longtable}}
\end{proof}

\subsection{Cofactor weights for restrictions 1 to 36}

For restrictions 1 through 18, the two vectors give the weights assigned to each marked bin in the cofactor bound.

\begin{lemma}[Cofactor weights for restrictions 1 to 18]
For every index in this range the following two integer vectors specify the $22$ bin weights of the cofactor comparison in Lemma~\ref{lem:her_cofactor_prices}. For each index $j$ the eight columns below give consecutive coefficients starting at the indicated bin. Read each vector from bin $1$ through bin $22$.
{\scriptsize\setlength{\tabcolsep}{2.8pt}
\begin{longtable}{rrr|rrrrrrrr}
$j$ & vector & first bin & $+0$ & $+1$ & $+2$ & $+3$ & $+4$ & $+5$ & $+6$ & $+7$ \\ \hline\endfirsthead
$j$ & vector & first bin & $+0$ & $+1$ & $+2$ & $+3$ & $+4$ & $+5$ & $+6$ & $+7$ \\ \hline\endhead
1 & $V$ & 1 & 3380163 & 3306307 & 3207618 & 3099027 & 2984245 & 2877006 & 2771578 & 2667539 \\
1 & $V$ & 9 & 2566676 & 2468066 & 2332991 & 2193919 & 2052084 & 1907266 & 1759251 & 1607754 \\
1 & $V$ & 17 & 1452485 & 1292760 & 1127030 & 954088 & 772425 & 580696 &  &  \\
1 & $H$ & 1 & 1838342 & 1831567 & 1818600 & 1800345 & 1777610 & 1755282 & 1731446 & 1706084 \\
1 & $H$ & 9 & 1679871 & 1635741 & 1544462 & 1449624 & 1352757 & 1253806 & 1152724 & 1049445 \\
1 & $H$ & 17 & 943913 & 835895 & 724617 & 609454 & 490173 & 365828 &  &  \\
2 & $V$ & 1 & 3378287 & 3301339 & 3203857 & 3095272 & 2980476 & 2873205 & 2767717 & 2663604 \\
2 & $V$ & 9 & 2563619 & 2466642 & 2331600 & 2192568 & 2050786 & 1906038 & 1758114 & 1606734 \\
2 & $V$ & 17 & 1451611 & 1292081 & 1126520 & 953410 & 772020 & 580312 &  &  \\
2 & $H$ & 1 & 1838448 & 1831282 & 1818401 & 1800103 & 1777336 & 1754972 & 1731084 & 1705664 \\
2 & $H$ & 9 & 1679612 & 1635860 & 1544605 & 1449791 & 1352942 & 1253999 & 1152916 & 1049629 \\
2 & $H$ & 17 & 944076 & 835991 & 724624 & 609823 & 490239 & 365789 &  &  \\
3 & $V$ & 1 & 3373436 & 3296540 & 3200085 & 3091487 & 2976653 & 2869300 & 2763724 & 2659528 \\
3 & $V$ & 9 & 2560716 & 2465189 & 2330215 & 2191260 & 2049562 & 1904906 & 1757084 & 1605817 \\
3 & $V$ & 17 & 1450815 & 1291397 & 1125907 & 953074 & 771682 & 580061 &  &  \\
3 & $H$ & 1 & 1838060 & 1830890 & 1818138 & 1799844 & 1777063 & 1754654 & 1730713 & 1705239 \\
3 & $H$ & 9 & 1679439 & 1636048 & 1544804 & 1449998 & 1353156 & 1254221 & 1153150 & 1049880 \\
3 & $H$ & 17 & 944358 & 836336 & 725046 & 609965 & 490527 & 366027 &  &  \\
4 & $V$ & 1 & 3368829 & 3293326 & 3197496 & 3088793 & 2973882 & 2866529 & 2760951 & 2656749 \\
4 & $V$ & 9 & 2558918 & 2464259 & 2329323 & 2190407 & 2048753 & 1904149 & 1756387 & 1605197 \\
4 & $V$ & 17 & 1450292 & 1290992 & 1125623 & 952759 & 771584 & 580071 &  &  \\
4 & $H$ & 1 & 1837749 & 1830692 & 1817988 & 1799639 & 1776804 & 1754391 & 1730441 & 1704952 \\
4 & $H$ & 9 & 1679380 & 1636216 & 1544960 & 1450147 & 1353304 & 1254375 & 1153312 & 1050053 \\
4 & $H$ & 17 & 944541 & 836523 & 725223 & 610324 & 490679 & 366208 &  &  \\
5 & $V$ & 1 & 3366829 & 3294163 & 3199393 & 3090994 & 2975964 & 2866982 & 2760750 & 2656081 \\
5 & $V$ & 9 & 2558929 & 2464705 & 2329634 & 2190604 & 2048854 & 1904170 & 1756344 & 1605104 \\
5 & $V$ & 17 & 1450159 & 1290842 & 1125518 & 952770 & 771623 & 536385 &  &  \\
5 & $H$ & 1 & 1839152 & 1832405 & 1819873 & 1801637 & 1778762 & 1755703 & 1731459 & 1705744 \\
5 & $H$ & 9 & 1680229 & 1637117 & 1545798 & 1450919 & 1354004 & 1254998 & 1153859 & 1050532 \\
5 & $H$ & 17 & 944966 & 836925 & 725637 & 610643 & 491053 & 343645 &  &  \\
6 & $V$ & 1 & 3368482 & 3301507 & 3208847 & 3101371 & 2986156 & 2872670 & 2763945 & 2657898 \\
6 & $V$ & 9 & 2561473 & 2467311 & 2331822 & 2192417 & 2050320 & 1905313 & 1757185 & 1605654 \\
6 & $V$ & 17 & 1450438 & 1290923 & 1125612 & 952970 & 771832 & 416502 &  &  \\
6 & $H$ & 1 & 1843711 & 1837713 & 1825670 & 1807833 & 1784920 & 1760099 & 1734768 & 1708392 \\
6 & $H$ & 9 & 1682758 & 1639472 & 1547937 & 1452850 & 1355731 & 1256523 & 1155186 & 1051661 \\
6 & $H$ & 17 & 945898 & 837684 & 726331 & 611193 & 491672 & 277867 &  &  \\
7 & $V$ & 1 & 3371253 & 3308281 & 3217831 & 3111197 & 2996056 & 2879129 & 2767249 & 2659673 \\
7 & $V$ & 9 & 2564258 & 2469905 & 2333995 & 2194209 & 2051751 & 1906405 & 1757961 & 1606146 \\
7 & $V$ & 17 & 1450679 & 1290975 & 1125657 & 953112 & 763031 & 317499 &  &  \\
7 & $H$ & 1 & 1848173 & 1842720 & 1831150 & 1813661 & 1790791 & 1764681 & 1738054 & 1710976 \\
7 & $H$ & 9 & 1685303 & 1641781 & 1550023 & 1454731 & 1357418 & 1258024 & 1156497 & 1052766 \\
7 & $H$ & 17 & 946778 & 838378 & 726979 & 611751 & 487815 & 219256 &  &  \\
8 & $V$ & 1 & 3372919 & 3311502 & 3222518 & 3116277 & 3001600 & 2884636 & 2770724 & 2661159 \\
8 & $V$ & 9 & 2566270 & 2471603 & 2335409 & 2195372 & 2052683 & 1907113 & 1758451 & 1606426 \\
8 & $V$ & 17 & 1450765 & 1290899 & 1125478 & 952948 & 678224 & 317085 &  &  \\
8 & $H$ & 1 & 1850997 & 1845777 & 1834489 & 1817159 & 1794455 & 1768321 & 1740862 & 1712912 \\
8 & $H$ & 9 & 1687123 & 1643391 & 1551475 & 1456032 & 1358576 & 1259049 & 1157399 & 1053548 \\
8 & $H$ & 17 & 947427 & 838864 & 727307 & 612035 & 445667 & 219193 &  &  \\
9 & $V$ & 1 & 3375530 & 3314767 & 3227234 & 3121328 & 3007069 & 2889986 & 2774108 & 2662785 \\
9 & $V$ & 9 & 2568299 & 2473199 & 2336733 & 2196466 & 2053566 & 1907789 & 1758908 & 1606649 \\
9 & $V$ & 17 & 1450746 & 1290665 & 1125102 & 952507 & 600182 & 316700 &  &  \\
9 & $H$ & 1 & 1853938 & 1848854 & 1837868 & 1820737 & 1798229 & 1772021 & 1743751 & 1715022 \\
9 & $H$ & 9 & 1689024 & 1645038 & 1552924 & 1457289 & 1359647 & 1259951 & 1158160 & 1054199 \\
9 & $H$ & 17 & 947974 & 839269 & 727544 & 612272 & 404715 & 219107 &  &  \\
10 & $V$ & 1 & 3378783 & 3318820 & 3233722 & 3128401 & 3014841 & 2897834 & 2779618 & 2666126 \\
10 & $V$ & 9 & 2571916 & 2475749 & 2338826 & 2198174 & 2054922 & 1908817 & 1759625 & 1607059 \\
10 & $V$ & 17 & 1450851 & 1290481 & 1124730 & 934946 & 507212 & 316145 &  &  \\
10 & $H$ & 1 & 1858102 & 1853134 & 1842511 & 1825560 & 1803273 & 1777094 & 1747919 & 1718272 \\
10 & $H$ & 9 & 1691845 & 1647353 & 1554988 & 1459117 & 1361241 & 1261316 & 1159308 & 1055150 \\
10 & $H$ & 17 & 948756 & 839896 & 728017 & 604706 & 353093 & 219030 &  &  \\
11 & $V$ & 1 & 3380272 & 3320603 & 3237057 & 3131938 & 3018679 & 2902074 & 2783859 & 2668993 \\
11 & $V$ & 9 & 2575276 & 2477765 & 2340263 & 2199292 & 2055764 & 1909407 & 1759988 & 1607223 \\
11 & $V$ & 17 & 1450841 & 1290321 & 1124450 & 850598 & 506612 & 315728 &  &  \\
11 & $H$ & 1 & 1860756 & 1855812 & 1845387 & 1828503 & 1806327 & 1780295 & 1751110 & 1720834 \\
11 & $H$ & 9 & 1694258 & 1649114 & 1556474 & 1460450 & 1362434 & 1262366 & 1160207 & 1055888 \\
11 & $H$ & 17 & 949323 & 840302 & 728301 & 565017 & 352957 & 218946 &  &  \\
12 & $V$ & 1 & 3382285 & 3322879 & 3241713 & 3136810 & 3023989 & 2908159 & 2790123 & 2673579 \\
12 & $V$ & 9 & 2580586 & 2481414 & 2342592 & 2201031 & 2057016 & 1910222 & 1760436 & 1607376 \\
12 & $V$ & 17 & 1450761 & 1290026 & 1123916 & 736849 & 505640 & 315126 &  &  \\
12 & $H$ & 1 & 1864984 & 1859907 & 1849618 & 1832655 & 1810546 & 1784838 & 1755742 & 1724661 \\
12 & $H$ & 9 & 1697910 & 1651958 & 1558692 & 1462406 & 1364171 & 1263876 & 1161462 & 1056856 \\
12 & $H$ & 17 & 950012 & 840826 & 728863 & 507943 & 352840 & 218923 &  &  \\
13 & $V$ & 1 & 3383288 & 3324040 & 3244584 & 3139960 & 3027442 & 2911918 & 2793923 & 2676721 \\
13 & $V$ & 9 & 2583976 & 2483956 & 2344229 & 2202147 & 2057875 & 1910863 & 1760854 & 1607571 \\
13 & $V$ & 17 & 1450751 & 1289881 & 1098439 & 686453 & 505054 & 314744 &  &  \\
13 & $H$ & 1 & 1867308 & 1862264 & 1852219 & 1835363 & 1813370 & 1787774 & 1758698 & 1727264 \\
13 & $H$ & 9 & 1700359 & 1654019 & 1560285 & 1463694 & 1365284 & 1264845 & 1162309 & 1057600 \\
13 & $H$ & 17 & 950650 & 841298 & 717993 & 481161 & 352692 & 218747 &  &  \\
14 & $V$ & 1 & 3383475 & 3324251 & 3245356 & 3140796 & 3028355 & 2912977 & 2795147 & 2678166 \\
14 & $V$ & 9 & 2585392 & 2485099 & 2345131 & 2202646 & 2058185 & 1911063 & 1760970 & 1607623 \\
14 & $V$ & 17 & 1450753 & 1289834 & 1066468 & 686118 & 504805 & 314577 &  &  \\
14 & $H$ & 1 & 1868234 & 1863150 & 1853131 & 1836264 & 1814289 & 1788751 & 1759744 & 1728359 \\
14 & $H$ & 9 & 1701335 & 1654866 & 1561033 & 1464253 & 1365748 & 1265235 & 1162616 & 1057821 \\
14 & $H$ & 17 & 950805 & 841426 & 703977 & 481213 & 352639 & 218751 &  &  \\
15 & $V$ & 1 & 3395409 & 3319331 & 3221183 & 3112581 & 2997757 & 2889898 & 2783701 & 2678836 \\
15 & $V$ & 9 & 2577751 & 2467374 & 2330357 & 2190692 & 2048221 & 1902719 & 1753966 & 1601669 \\
15 & $V$ & 17 & 1445534 & 1285009 & 1118760 & 945048 & 763184 & 571099 &  &  \\
15 & $H$ & 1 & 1857097 & 1849614 & 1836252 & 1817578 & 1794436 & 1771497 & 1747005 & 1720982 \\
15 & $H$ & 9 & 1694269 & 1635979 & 1542890 & 1447769 & 1350579 & 1251257 & 1149751 & 1045988 \\
15 & $H$ & 17 & 939900 & 831271 & 719513 & 604441 & 484599 & 359960 &  &  \\
16 & $V$ & 1 & 3391709 & 3314341 & 3217432 & 3108823 & 2993964 & 2886017 & 2779727 & 2674779 \\
16 & $V$ & 9 & 2574770 & 2465921 & 2328970 & 2189379 & 2046990 & 1901578 & 1752923 & 1600736 \\
16 & $V$ & 17 & 1444716 & 1284290 & 1118096 & 944680 & 762800 & 570792 &  &  \\
16 & $H$ & 1 & 1856844 & 1849218 & 1836010 & 1817341 & 1794186 & 1771199 & 1746650 & 1720574 \\
16 & $H$ & 9 & 1694083 & 1636161 & 1543081 & 1447966 & 1350782 & 1251467 & 1149971 & 1046224 \\
16 & $H$ & 17 & 940165 & 831606 & 719937 & 604545 & 484855 & 360162 &  &  \\
17 & $V$ & 1 & 3385182 & 3309561 & 3213622 & 3104902 & 2989945 & 2881935 & 2775588 & 2670596 \\
17 & $V$ & 9 & 2571999 & 2464474 & 2327591 & 2188074 & 2045765 & 1900443 & 1751888 & 1599815 \\
17 & $V$ & 17 & 1443932 & 1283664 & 1117633 & 944285 & 762564 & 570714 &  &  \\
17 & $H$ & 1 & 1856255 & 1848817 & 1835739 & 1817048 & 1793853 & 1770837 & 1746254 & 1720145 \\
17 & $H$ & 9 & 1693984 & 1636395 & 1543307 & 1448187 & 1351004 & 1251696 & 1150212 & 1046481 \\
17 & $H$ & 17 & 940439 & 831890 & 720197 & 604886 & 485141 & 360431 &  &  \\
18 & $V$ & 1 & 3382921 & 3310218 & 3215420 & 3107066 & 2992016 & 2882333 & 2775260 & 2669765 \\
18 & $V$ & 9 & 2571857 & 2464822 & 2327844 & 2188249 & 2045876 & 1900498 & 1751897 & 1599786 \\
18 & $V$ & 17 & 1443867 & 1283562 & 1117502 & 944238 & 762568 & 527154 &  &  \\
18 & $H$ & 1 & 1857430 & 1850377 & 1837550 & 1819037 & 1795831 & 1772146 & 1747234 & 1720881 \\
18 & $H$ & 9 & 1694786 & 1637273 & 1544130 & 1448954 & 1351711 & 1252342 & 1150795 & 1047000 \\
18 & $H$ & 17 & 940895 & 832312 & 720661 & 605258 & 485542 & 337778 &  &  \\
\end{longtable}}
\end{lemma}
\begin{proof}
For each vector the three rows start at bins $1$, $9$ and $17$. Their lengths are $8$, $8$ and $6$, so the indicated entries determine every bin exactly once.
\end{proof}

To evaluate the one-mark prices for restrictions 19 through 36, use the following bin weights.

\begin{lemma}[Cofactor weights for restrictions 19 to 36]
For every index in this range the following two integer vectors specify the $22$ bin weights of the cofactor comparison in Lemma~\ref{lem:her_cofactor_prices}. For each index $j$ the eight columns below give consecutive coefficients starting at the indicated bin. Read each vector from bin $1$ through bin $22$.
{\scriptsize\setlength{\tabcolsep}{2.8pt}
\begin{longtable}{rrr|rrrrrrrr}
$j$ & vector & first bin & $+0$ & $+1$ & $+2$ & $+3$ & $+4$ & $+5$ & $+6$ & $+7$ \\ \hline\endfirsthead
$j$ & vector & first bin & $+0$ & $+1$ & $+2$ & $+3$ & $+4$ & $+5$ & $+6$ & $+7$ \\ \hline\endhead
19 & $V$ & 1 & 3383958 & 3315140 & 3221678 & 3113890 & 2998669 & 2886001 & 2777411 & 2671043 \\
19 & $V$ & 9 & 2573615 & 2466692 & 2329413 & 2189543 & 2046919 & 1901317 & 1752515 & 1600222 \\
19 & $V$ & 17 & 1444129 & 1283684 & 1117637 & 944477 & 762809 & 445950 &  &  \\
19 & $H$ & 1 & 1860643 & 1854039 & 1841457 & 1823137 & 1799850 & 1774994 & 1749422 & 1722652 \\
19 & $H$ & 9 & 1696484 & 1638886 & 1545599 & 1450285 & 1352902 & 1253390 & 1151697 & 1047761 \\
19 & $H$ & 17 & 941537 & 832866 & 721133 & 605618 & 485945 & 293691 &  &  \\
20 & $V$ & 1 & 3386386 & 3322134 & 3230760 & 3123759 & 3008467 & 2892015 & 2780523 & 2672786 \\
20 & $V$ & 9 & 2576327 & 2469389 & 2331701 & 2191455 & 2048476 & 1902532 & 1753397 & 1600793 \\
20 & $V$ & 17 & 1444431 & 1283796 & 1117696 & 944549 & 762953 & 335679 &  &  \\
20 & $H$ & 1 & 1865106 & 1859099 & 1846976 & 1828996 & 1805697 & 1779408 & 1752634 & 1725245 \\
20 & $H$ & 9 & 1699062 & 1641288 & 1547745 & 1452186 & 1354579 & 1254867 & 1152996 & 1048884 \\
20 & $H$ & 17 & 942453 & 833562 & 721753 & 606253 & 486576 & 229679 &  &  \\
21 & $V$ & 1 & 3388790 & 3327308 & 3238197 & 3131879 & 3017152 & 2899807 & 2785259 & 2674961 \\
21 & $V$ & 9 & 2579384 & 2472097 & 2333955 & 2193292 & 2049933 & 1903643 & 1754200 & 1601317 \\
21 & $V$ & 17 & 1444697 & 1283830 & 1117601 & 944510 & 669439 & 308149 &  &  \\
21 & $H$ & 1 & 1869485 & 1863851 & 1852121 & 1834375 & 1811272 & 1784630 & 1756592 & 1728049 \\
21 & $H$ & 9 & 1701714 & 1643677 & 1549937 & 1454184 & 1356382 & 1256466 & 1154381 & 1050052 \\
21 & $H$ & 17 & 943416 & 834345 & 722376 & 606743 & 440003 & 213080 &  &  \\
22 & $V$ & 1 & 3391156 & 3330346 & 3242646 & 3136607 & 3022296 & 2905037 & 2788729 & 2676762 \\
22 & $V$ & 9 & 2581613 & 2473922 & 2335461 & 2194505 & 2050874 & 1904337 & 1754669 & 1601585 \\
22 & $V$ & 17 & 1444783 & 1283749 & 1117397 & 944306 & 591583 & 307802 &  &  \\
22 & $H$ & 1 & 1872550 & 1866967 & 1855408 & 1837714 & 1814730 & 1788128 & 1759390 & 1730123 \\
22 & $H$ & 9 & 1703591 & 1645317 & 1551406 & 1455493 & 1357534 & 1257464 & 1155226 & 1050747 \\
22 & $H$ & 17 & 943971 & 834778 & 722707 & 607024 & 398964 & 213030 &  &  \\
23 & $V$ & 1 & 3393679 & 3333343 & 3247202 & 3141509 & 3027627 & 2910271 & 2792148 & 2678665 \\
23 & $V$ & 9 & 2583728 & 2475537 & 2336837 & 2195680 & 2051864 & 1905136 & 1755257 & 1601933 \\
23 & $V$ & 17 & 1444888 & 1283650 & 1117160 & 943977 & 519679 & 307484 &  &  \\
23 & $H$ & 1 & 1875291 & 1869844 & 1858607 & 1841108 & 1818303 & 1791655 & 1762206 & 1732304 \\
23 & $H$ & 9 & 1705503 & 1646966 & 1552841 & 1456713 & 1358552 & 1258310 & 1155944 & 1051377 \\
23 & $H$ & 17 & 944517 & 835181 & 722939 & 607267 & 359187 & 212932 &  &  \\
24 & $V$ & 1 & 3395869 & 3336150 & 3252491 & 3147287 & 3033960 & 2916959 & 2798221 & 2682694 \\
24 & $V$ & 9 & 2588317 & 2478387 & 2338968 & 2197392 & 2053217 & 1906163 & 1755981 & 1602370 \\
24 & $V$ & 17 & 1445045 & 1283546 & 1116863 & 842448 & 498078 & 306874 &  &  \\
24 & $H$ & 1 & 1878900 & 1873589 & 1862762 & 1845497 & 1822950 & 1796410 & 1766695 & 1735878 \\
24 & $H$ & 9 & 1708785 & 1649444 & 1555002 & 1458681 & 1360331 & 1259892 & 1157324 & 1052556 \\
24 & $H$ & 17 & 945499 & 835967 & 723514 & 559667 & 347113 & 212837 &  &  \\
25 & $V$ & 1 & 3397184 & 3337665 & 3255611 & 3150587 & 3037561 & 2920995 & 2802307 & 2685621 \\
25 & $V$ & 9 & 2591719 & 2480689 & 2340482 & 2198573 & 2054126 & 1906817 & 1756399 & 1602570 \\
25 & $V$ & 17 & 1445057 & 1283424 & 1116668 & 764932 & 497539 & 306509 &  &  \\
25 & $H$ & 1 & 1881519 & 1876192 & 1865533 & 1848293 & 1825826 & 1799463 & 1769780 & 1738425 \\
25 & $H$ & 9 & 1711225 & 1651355 & 1556505 & 1459994 & 1361486 & 1260901 & 1158197 & 1053295 \\
25 & $H$ & 17 & 946098 & 836410 & 723791 & 521164 & 346985 & 212801 &  &  \\
26 & $V$ & 1 & 3398896 & 3339580 & 3260038 & 3155346 & 3042744 & 2926722 & 2808125 & 2690311 \\
26 & $V$ & 9 & 2596907 & 2484595 & 2342979 & 2200348 & 2055503 & 1907863 & 1757140 & 1603021 \\
26 & $V$ & 17 & 1445226 & 1283318 & 1091012 & 678618 & 496560 & 305862 &  &  \\
26 & $H$ & 1 & 1884989 & 1879688 & 1869360 & 1852250 & 1829954 & 1803797 & 1774156 & 1742219 \\
26 & $H$ & 9 & 1714828 & 1654379 & 1558838 & 1461929 & 1363153 & 1262309 & 1159345 & 1054200 \\
26 & $H$ & 17 & 946802 & 836983 & 713210 & 475721 & 346919 & 212707 &  &  \\
27 & $V$ & 1 & 3398891 & 3339566 & 3260504 & 3155804 & 3043280 & 2927581 & 2809327 & 2691874 \\
27 & $V$ & 9 & 2598522 & 2485963 & 2344046 & 2200915 & 2055772 & 1907926 & 1757063 & 1602894 \\
27 & $V$ & 17 & 1445131 & 1283278 & 1059078 & 678274 & 496396 & 305820 &  &  \\
27 & $H$ & 1 & 1886409 & 1880909 & 1870424 & 1853116 & 1830740 & 1804731 & 1775235 & 1743382 \\
27 & $H$ & 9 & 1715858 & 1655267 & 1559634 & 1462564 & 1363743 & 1262873 & 1159844 & 1054572 \\
27 & $H$ & 17 & 947014 & 837103 & 699304 & 475850 & 346915 & 212783 &  &  \\
28 & $V$ & 1 & 3360869 & 3268854 & 3169434 & 3063362 & 2958389 & 2853665 & 2749460 & 2641902 \\
28 & $V$ & 9 & 2505209 & 2369388 & 2230734 & 2089121 & 1944338 & 1796179 & 1644312 & 1488359 \\
28 & $V$ & 17 & 1327913 & 1162491 & 991509 & 813382 & 626578 & 428210 &  &  \\
28 & $H$ & 1 & 1853391 & 1841927 & 1826089 & 1805941 & 1784056 & 1760214 & 1734613 & 1702330 \\
28 & $H$ & 9 & 1622669 & 1532195 & 1439643 & 1344989 & 1248178 & 1149176 & 1047908 & 944312 \\
28 & $H$ & 17 & 838345 & 729868 & 618526 & 503836 & 385082 & 261001 &  &  \\
29 & $V$ & 1 & 3357822 & 3266256 & 3166842 & 3060764 & 2955751 & 2850977 & 2746724 & 2639145 \\
29 & $V$ & 9 & 2504189 & 2368436 & 2229834 & 2088274 & 1943544 & 1795440 & 1643632 & 1487744 \\
29 & $V$ & 17 & 1327387 & 1162084 & 991212 & 813103 & 626330 & 428122 &  &  \\
29 & $H$ & 1 & 1853271 & 1841858 & 1826016 & 1805852 & 1783922 & 1760026 & 1734370 & 1702037 \\
29 & $H$ & 9 & 1622750 & 1532278 & 1439728 & 1345079 & 1248279 & 1149295 & 1048050 & 944475 \\
29 & $H$ & 17 & 838512 & 729998 & 618583 & 503930 & 385141 & 261119 &  &  \\
30 & $V$ & 1 & 3353135 & 3262367 & 3162982 & 3056906 & 2951837 & 2846990 & 2742669 & 2635261 \\
30 & $V$ & 9 & 2502737 & 2367048 & 2228516 & 2087028 & 1942375 & 1794356 & 1642646 & 1486872 \\
30 & $V$ & 17 & 1326649 & 1161484 & 990711 & 812769 & 626034 & 427908 &  &  \\
30 & $H$ & 1 & 1853024 & 1841707 & 1825865 & 1805673 & 1783663 & 1759679 & 1733942 & 1701595 \\
30 & $H$ & 9 & 1622850 & 1532392 & 1439860 & 1345235 & 1248461 & 1149501 & 1048276 & 944710 \\
30 & $H$ & 17 & 838747 & 730237 & 618825 & 504052 & 385372 & 261224 &  &  \\
31 & $V$ & 1 & 3348477 & 3258483 & 3159133 & 3053064 & 2947931 & 2842999 & 2738601 & 2631630 \\
31 & $V$ & 9 & 2501272 & 2365649 & 2227184 & 2085766 & 1941189 & 1793250 & 1641630 & 1485963 \\
31 & $V$ & 17 & 1325866 & 1160838 & 990171 & 812357 & 625645 & 427695 &  &  \\
31 & $H$ & 1 & 1852817 & 1841591 & 1825749 & 1805529 & 1783435 & 1759357 & 1733533 & 1701225 \\
31 & $H$ & 9 & 1622957 & 1532507 & 1439988 & 1345381 & 1248627 & 1149689 & 1048481 & 944924 \\
31 & $H$ & 17 & 838958 & 730439 & 619008 & 504155 & 385571 & 261327 &  &  \\
32 & $V$ & 1 & 3346154 & 3256308 & 3156586 & 3050242 & 2945106 & 2840226 & 2735833 & 2629307 \\
32 & $V$ & 9 & 2500222 & 2364617 & 2226171 & 2084773 & 1940213 & 1792294 & 1640701 & 1485091 \\
32 & $V$ & 17 & 1325116 & 1160252 & 989579 & 811835 & 625265 & 427883 &  &  \\
32 & $H$ & 1 & 1852682 & 1841417 & 1825485 & 1805230 & 1783258 & 1759293 & 1733508 & 1701274 \\
32 & $H$ & 9 & 1623235 & 1532712 & 1440116 & 1345436 & 1248629 & 1149666 & 1048463 & 944918 \\
32 & $H$ & 17 & 838930 & 730383 & 619169 & 504329 & 385487 & 261628 &  &  \\
33 & $V$ & 1 & 3347309 & 3258386 & 3158966 & 3052633 & 2946130 & 2840474 & 2735524 & 2629137 \\
33 & $V$ & 9 & 2500975 & 2365210 & 2226626 & 2085108 & 1940445 & 1792435 & 1640761 & 1485082 \\
33 & $V$ & 17 & 1325061 & 1160201 & 989569 & 811752 & 625255 & 383510 &  &  \\
33 & $H$ & 1 & 1854401 & 1843318 & 1827514 & 1807276 & 1784781 & 1760496 & 1734468 & 1702161 \\
33 & $H$ & 9 & 1624287 & 1533687 & 1441012 & 1346253 & 1249367 & 1150326 & 1049051 & 945439 \\
33 & $H$ & 17 & 839375 & 730704 & 619346 & 504623 & 385813 & 238114 &  &  \\
34 & $V$ & 1 & 3355530 & 3268344 & 3169695 & 3063525 & 2953728 & 2845276 & 2738751 & 2632244 \\
34 & $V$ & 9 & 2504879 & 2368571 & 2229496 & 2087534 & 1942467 & 1794090 & 1642082 & 1486096 \\
34 & $V$ & 17 & 1325789 & 1160683 & 989974 & 812166 & 625944 & 261899 &  &  \\
34 & $H$ & 1 & 1859967 & 1849232 & 1833715 & 1813536 & 1789819 & 1764401 & 1737666 & 1705013 \\
34 & $H$ & 9 & 1627144 & 1536275 & 1443346 & 1348347 & 1251230 & 1151970 & 1050488 & 946690 \\
34 & $H$ & 17 & 840473 & 731670 & 620096 & 505422 & 386379 & 169625 &  &  \\
35 & $V$ & 1 & 3362794 & 3277483 & 3179539 & 3073798 & 2962131 & 2850379 & 2741870 & 2635496 \\
35 & $V$ & 9 & 2508677 & 2371834 & 2232267 & 2089849 & 1944364 & 1795607 & 1643263 & 1486986 \\
35 & $V$ & 17 & 1326417 & 1161058 & 990193 & 812531 & 601487 & 174071 &  &  \\
35 & $H$ & 1 & 1865164 & 1854777 & 1839522 & 1819500 & 1795099 & 1768372 & 1740761 & 1707801 \\
35 & $H$ & 9 & 1629883 & 1538753 & 1445579 & 1350347 & 1253010 & 1153534 & 1051835 & 947820 \\
35 & $H$ & 17 & 841410 & 732484 & 620820 & 505912 & 374647 & 116412 &  &  \\
36 & $V$ & 1 & 3366262 & 3282273 & 3184712 & 3079421 & 2967996 & 2855074 & 2744384 & 2637833 \\
36 & $V$ & 9 & 2511177 & 2373968 & 2234074 & 2091362 & 1945612 & 1796615 & 1644053 & 1487575 \\
36 & $V$ & 17 & 1326825 & 1161309 & 990312 & 812607 & 516478 & 173984 &  &  \\
36 & $H$ & 1 & 1868267 & 1858098 & 1842969 & 1823095 & 1798777 & 1771598 & 1743085 & 1709807 \\
36 & $H$ & 9 & 1631812 & 1540510 & 1447173 & 1351782 & 1254288 & 1154659 & 1052812 & 948656 \\
36 & $H$ & 17 & 842113 & 733057 & 621276 & 506273 & 330973 & 116457 &  &  \\
\end{longtable}}
\end{lemma}
\begin{proof}
For each vector the three rows start at bins $1$, $9$ and $17$. Their lengths are $8$, $8$ and $6$, so the indicated entries determine every bin exactly once.
\end{proof}

\subsection{Cofactor weights for restrictions 37 to 72}

Restrictions 37 through 54 use the same cofactor formula with the following pairs of vectors.

\begin{lemma}[Cofactor weights for restrictions 37 to 54]
For every index in this range the following two integer vectors specify the $22$ bin weights of the cofactor comparison in Lemma~\ref{lem:her_cofactor_prices}. For each index $j$ the eight columns below give consecutive coefficients starting at the indicated bin. Read each vector from bin $1$ through bin $22$.
{\scriptsize\setlength{\tabcolsep}{2.8pt}
\begin{longtable}{rrr|rrrrrrrr}
$j$ & vector & first bin & $+0$ & $+1$ & $+2$ & $+3$ & $+4$ & $+5$ & $+6$ & $+7$ \\ \hline\endfirsthead
$j$ & vector & first bin & $+0$ & $+1$ & $+2$ & $+3$ & $+4$ & $+5$ & $+6$ & $+7$ \\ \hline\endhead
37 & $V$ & 1 & 3369514 & 3287014 & 3189925 & 3085135 & 2973925 & 2859910 & 2747306 & 2640377 \\
37 & $V$ & 9 & 2513677 & 2376054 & 2235789 & 2092751 & 1946719 & 1797488 & 1644729 & 1488072 \\
37 & $V$ & 17 & 1327128 & 1161399 & 990285 & 812734 & 438934 & 173642 &  &  \\
37 & $H$ & 1 & 1871212 & 1861238 & 1846191 & 1826408 & 1802126 & 1774543 & 1745295 & 1711671 \\
37 & $H$ & 9 & 1633595 & 1542164 & 1448704 & 1353184 & 1255542 & 1155740 & 1053699 & 949360 \\
37 & $H$ & 17 & 842695 & 733594 & 621714 & 506431 & 288798 & 116298 &  &  \\
38 & $V$ & 1 & 3373901 & 3293343 & 3196529 & 3092213 & 2981515 & 2866740 & 2752270 & 2644893 \\
38 & $V$ & 9 & 2517439 & 2379202 & 2238489 & 2095046 & 1948629 & 1799022 & 1645895 & 1488897 \\
38 & $V$ & 17 & 1327677 & 1161757 & 990440 & 764244 & 369524 & 173715 &  &  \\
38 & $H$ & 1 & 1875525 & 1865875 & 1851014 & 1831483 & 1807436 & 1779567 & 1749528 & 1715195 \\
38 & $H$ & 9 & 1636570 & 1544769 & 1451004 & 1355208 & 1257325 & 1157322 & 1055119 & 950623 \\
38 & $H$ & 17 & 843750 & 734354 & 622244 & 484212 & 249306 & 116511 &  &  \\
39 & $V$ & 1 & 3376515 & 3298280 & 3201910 & 3098094 & 2987864 & 2873312 & 2757523 & 2650773 \\
39 & $V$ & 9 & 2521725 & 2382196 & 2240933 & 2097080 & 1950311 & 1800401 & 1647002 & 1489740 \\
39 & $V$ & 17 & 1328235 & 1162029 & 990570 & 642291 & 368990 & 173606 &  &  \\
39 & $H$ & 1 & 1879136 & 1869804 & 1855097 & 1835748 & 1811871 & 1784104 & 1753580 & 1719087 \\
39 & $H$ & 9 & 1639732 & 1547372 & 1453363 & 1357355 & 1259247 & 1159005 & 1056555 & 951836 \\
39 & $H$ & 17 & 844802 & 735307 & 622971 & 423692 & 249256 & 116615 &  &  \\
40 & $V$ & 1 & 3378250 & 3301526 & 3205319 & 3101775 & 2991986 & 2877771 & 2761248 & 2655215 \\
40 & $V$ & 9 & 2525285 & 2384537 & 2242814 & 2098620 & 1951526 & 1801302 & 1647614 & 1490098 \\
40 & $V$ & 17 & 1328401 & 1162072 & 990476 & 568676 & 368510 & 173192 &  &  \\
40 & $H$ & 1 & 1881896 & 1872709 & 1858029 & 1838755 & 1815020 & 1787359 & 1756500 & 1721906 \\
40 & $H$ & 9 & 1642108 & 1549147 & 1454881 & 1358678 & 1260397 & 1160005 & 1057425 & 952574 \\
40 & $H$ & 17 & 845378 & 735697 & 623303 & 384656 & 249198 & 116473 &  &  \\
41 & $V$ & 1 & 3379253 & 3304087 & 3208004 & 3104665 & 2995181 & 2881275 & 2764787 & 2659727 \\
41 & $V$ & 9 & 2529136 & 2387572 & 2244757 & 2100068 & 1952675 & 1802194 & 1648275 & 1490560 \\
41 & $V$ & 17 & 1328704 & 1162260 & 919266 & 554339 & 368155 & 173052 &  &  \\
41 & $H$ & 1 & 1884180 & 1875151 & 1860501 & 1841289 & 1817681 & 1790158 & 1759327 & 1724809 \\
41 & $H$ & 9 & 1644728 & 1551393 & 1456600 & 1360142 & 1261693 & 1161142 & 1058400 & 953383 \\
41 & $H$ & 17 & 846023 & 736192 & 591605 & 377007 & 249141 & 116459 &  &  \\
42 & $V$ & 1 & 3379565 & 3304946 & 3208848 & 3105550 & 2996208 & 2882484 & 2766166 & 2661494 \\
42 & $V$ & 9 & 2530685 & 2388887 & 2245654 & 2100697 & 1953164 & 1802560 & 1648523 & 1490701 \\
42 & $V$ & 17 & 1328763 & 1162280 & 888037 & 554215 & 368081 & 173104 &  &  \\
42 & $H$ & 1 & 1885033 & 1876045 & 1861388 & 1842192 & 1818646 & 1791201 & 1760425 & 1725930 \\
42 & $H$ & 9 & 1645737 & 1552277 & 1457265 & 1360660 & 1262134 & 1161527 & 1058745 & 953701 \\
42 & $H$ & 17 & 846315 & 736441 & 577272 & 377083 & 249158 & 116495 &  &  \\
43 & $V$ & 1 & 3377835 & 3285427 & 3185756 & 3079512 & 2974151 & 2868937 & 2764165 & 2648756 \\
43 & $V$ & 9 & 2504931 & 2368690 & 2229566 & 2087426 & 1942052 & 1793231 & 1640630 & 1483890 \\
43 & $V$ & 17 & 1322641 & 1156403 & 984494 & 805759 & 618200 & 420006 &  &  \\
43 & $H$ & 1 & 1873232 & 1861233 & 1844913 & 1824325 & 1801942 & 1777561 & 1751377 & 1709760 \\
43 & $H$ & 9 & 1621854 & 1531123 & 1438295 & 1343357 & 1246262 & 1146980 & 1045423 & 941475 \\
43 & $H$ & 17 & 835006 & 725888 & 614217 & 499016 & 380106 & 256019 &  &  \\
44 & $V$ & 1 & 3373469 & 3281705 & 3181967 & 3075657 & 2970237 & 2864960 & 2760120 & 2644710 \\
44 & $V$ & 9 & 2503447 & 2367274 & 2228207 & 2086130 & 1940826 & 1792085 & 1639580 & 1482953 \\
44 & $V$ & 17 & 1321846 & 1155762 & 983958 & 805336 & 617893 & 419880 &  &  \\
44 & $H$ & 1 & 1872987 & 1861055 & 1844715 & 1824099 & 1801687 & 1777267 & 1751036 & 1709378 \\
44 & $H$ & 9 & 1622036 & 1531307 & 1438478 & 1343539 & 1246446 & 1147167 & 1045613 & 941664 \\
44 & $H$ & 17 & 835188 & 726065 & 614411 & 499188 & 380234 & 256180 &  &  \\
45 & $V$ & 1 & 3369033 & 3277945 & 3178162 & 3071799 & 2966316 & 2860967 & 2756050 & 2640898 \\
45 & $V$ & 9 & 2501965 & 2365842 & 2226832 & 2084821 & 1939595 & 1790944 & 1638539 & 1482026 \\
45 & $V$ & 17 & 1321036 & 1155083 & 983446 & 804950 & 617628 & 419776 &  &  \\
45 & $H$ & 1 & 1872665 & 1860809 & 1844456 & 1823816 & 1801374 & 1776918 & 1750648 & 1709023 \\
45 & $H$ & 9 & 1622208 & 1531486 & 1438663 & 1343727 & 1246633 & 1147352 & 1045794 & 941854 \\
45 & $H$ & 17 & 835410 & 726323 & 614600 & 499353 & 380389 & 256331 &  &  \\
46 & $V$ & 1 & 3365860 & 3275321 & 3175567 & 3069208 & 2963686 & 2858279 & 2753314 & 2638493 \\
46 & $V$ & 9 & 2500980 & 2364902 & 2225941 & 2083986 & 1938822 & 1790241 & 1637910 & 1481460 \\
46 & $V$ & 17 & 1320521 & 1154623 & 983120 & 804635 & 617479 & 419714 &  &  \\
46 & $H$ & 1 & 1872462 & 1860674 & 1844324 & 1823669 & 1801181 & 1776672 & 1750358 & 1708781 \\
46 & $H$ & 9 & 1622287 & 1531572 & 1438755 & 1343823 & 1246728 & 1147444 & 1045889 & 941970 \\
46 & $H$ & 17 & 835585 & 726562 & 614752 & 499596 & 380530 & 256458 &  &  \\
47 & $V$ & 1 & 3362662 & 3272738 & 3172999 & 3066637 & 2961075 & 2855612 & 2750595 & 2636225 \\
47 & $V$ & 9 & 2500011 & 2363972 & 2225053 & 2083145 & 1938033 & 1789508 & 1637239 & 1480854 \\
47 & $V$ & 17 & 1319979 & 1154151 & 982740 & 804301 & 617263 & 419647 &  &  \\
47 & $H$ & 1 & 1872319 & 1860604 & 1844252 & 1823578 & 1801039 & 1776473 & 1750106 & 1708596 \\
47 & $H$ & 9 & 1622386 & 1531671 & 1438854 & 1343922 & 1246827 & 1147541 & 1045986 & 942075 \\
47 & $H$ & 17 & 835715 & 726722 & 614879 & 499750 & 380649 & 256592 &  &  \\
48 & $V$ & 1 & 3366108 & 3277624 & 3178383 & 3072062 & 2964328 & 2857569 & 2751721 & 2637622 \\
48 & $V$ & 9 & 2502593 & 2366093 & 2226740 & 2084426 & 1938949 & 1790119 & 1637625 & 1481101 \\
48 & $V$ & 17 & 1320150 & 1154244 & 982779 & 804584 & 617963 & 332925 &  &  \\
48 & $H$ & 1 & 1876324 & 1864853 & 1848601 & 1827766 & 1804099 & 1778737 & 1751820 & 1710130 \\
48 & $H$ & 9 & 1624098 & 1533225 & 1440288 & 1345262 & 1248082 & 1148692 & 1046994 & 942896 \\
48 & $H$ & 17 & 836356 & 727309 & 615537 & 500361 & 381369 & 209857 &  &  \\
49 & $V$ & 1 & 3374522 & 3287729 & 3189173 & 3083020 & 2972095 & 2862003 & 2754366 & 2640202 \\
49 & $V$ & 9 & 2506023 & 2369100 & 2229387 & 2086760 & 1940998 & 1791890 & 1639114 & 1482306 \\
49 & $V$ & 17 & 1321099 & 1154991 & 983321 & 804928 & 618152 & 217326 &  &  \\
49 & $H$ & 1 & 1881242 & 1870136 & 1854247 & 1833670 & 1809159 & 1782744 & 1755220 & 1713262 \\
49 & $H$ & 9 & 1627258 & 1536103 & 1442874 & 1347554 & 1250096 & 1150464 & 1048571 & 944315 \\
49 & $H$ & 17 & 837601 & 728293 & 616245 & 501013 & 381811 & 142652 &  &  \\
50 & $V$ & 1 & 3378884 & 3293529 & 3195581 & 3089843 & 2977862 & 2865489 & 2756364 & 2642341 \\
50 & $V$ & 9 & 2508526 & 2371240 & 2231202 & 2088286 & 1942270 & 1792943 & 1639975 & 1482997 \\
50 & $V$ & 17 & 1321635 & 1155391 & 983641 & 805308 & 593796 & 165997 &  &  \\
50 & $H$ & 1 & 1884475 & 1873618 & 1857910 & 1837450 & 1812538 & 1785234 & 1757098 & 1715011 \\
50 & $H$ & 9 & 1629025 & 1537732 & 1444370 & 1348920 & 1251326 & 1151554 & 1049520 & 945133 \\
50 & $H$ & 17 & 838314 & 728921 & 616780 & 501456 & 369964 & 110987 &  &  \\
51 & $V$ & 1 & 3382355 & 3298248 & 3200608 & 3095276 & 2983591 & 2870172 & 2758884 & 2644732 \\
51 & $V$ & 9 & 2511118 & 2373463 & 2233094 & 2089878 & 1943587 & 1794010 & 1640811 & 1483625 \\
51 & $V$ & 17 & 1322076 & 1155672 & 983786 & 805334 & 508751 & 165902 &  &  \\
51 & $H$ & 1 & 1887640 & 1876991 & 1861398 & 1841088 & 1816283 & 1788569 & 1759520 & 1717112 \\
51 & $H$ & 9 & 1631049 & 1539566 & 1446023 & 1350400 & 1252640 & 1152709 & 1050522 & 945991 \\
51 & $H$ & 17 & 839031 & 729501 & 617222 & 501818 & 326154 & 111061 &  &  \\
52 & $V$ & 1 & 3387366 & 3305178 & 3207902 & 3103124 & 2991912 & 2877127 & 2763251 & 2648547 \\
52 & $V$ & 9 & 2514934 & 2376739 & 2235882 & 2092220 & 1945514 & 1795543 & 1641969 & 1484437 \\
52 & $V$ & 17 & 1322590 & 1155950 & 983870 & 805328 & 394805 & 165723 &  &  \\
52 & $H$ & 1 & 1892086 & 1881750 & 1866322 & 1846233 & 1821611 & 1793374 & 1763250 & 1720165 \\
52 & $H$ & 9 & 1633893 & 1542114 & 1448291 & 1352405 & 1254408 & 1154268 & 1051900 & 947201 \\
52 & $H$ & 17 & 840059 & 730310 & 617809 & 502165 & 263204 & 111100 &  &  \\
53 & $V$ & 1 & 3389958 & 3309142 & 3212102 & 3107661 & 2996803 & 2881750 & 2766786 & 2651952 \\
53 & $V$ & 9 & 2517615 & 2378918 & 2237711 & 2093738 & 1946753 & 1796533 & 1642741 & 1485020 \\
53 & $V$ & 17 & 1323005 & 1156214 & 984002 & 757082 & 361903 & 165680 &  &  \\
53 & $H$ & 1 & 1894891 & 1884726 & 1869362 & 1849379 & 1824900 & 1796581 & 1766033 & 1722605 \\
53 & $H$ & 9 & 1635923 & 1543906 & 1449907 & 1353858 & 1255701 & 1155401 & 1052870 & 948006 \\
53 & $H$ & 17 & 840706 & 730829 & 618238 & 479672 & 244207 & 111136 &  &  \\
54 & $V$ & 1 & 3391948 & 3313691 & 3217315 & 3113507 & 3003021 & 2888069 & 2771790 & 2657655 \\
54 & $V$ & 9 & 2521778 & 2381798 & 2240070 & 2095727 & 1948439 & 1797979 & 1643998 & 1486110 \\
54 & $V$ & 17 & 1323900 & 1156840 & 984355 & 635379 & 361383 & 165410 &  &  \\
54 & $H$ & 1 & 1898298 & 1888509 & 1873352 & 1853575 & 1829171 & 1800856 & 1769810 & 1726278 \\
54 & $H$ & 9 & 1638929 & 1546407 & 1452231 & 1356035 & 1257705 & 1157188 & 1054390 & 949238 \\
54 & $H$ & 17 & 841700 & 731713 & 619073 & 419150 & 244261 & 111097 &  &  \\
\end{longtable}}
\end{lemma}
\begin{proof}
For each vector the three rows start at bins $1$, $9$ and $17$. Their lengths are $8$, $8$ and $6$, so the indicated entries determine every bin exactly once.
\end{proof}

For restrictions 55 through 72, we give both sets of coefficients in increasing bin order.

\begin{lemma}[Cofactor weights for restrictions 55 to 72]
For every index in this range the following two integer vectors specify the $22$ bin weights of the cofactor comparison in Lemma~\ref{lem:her_cofactor_prices}. For each index $j$ the eight columns below give consecutive coefficients starting at the indicated bin. Read each vector from bin $1$ through bin $22$.
{\scriptsize\setlength{\tabcolsep}{2.8pt}
\begin{longtable}{rrr|rrrrrrrr}
$j$ & vector & first bin & $+0$ & $+1$ & $+2$ & $+3$ & $+4$ & $+5$ & $+6$ & $+7$ \\ \hline\endfirsthead
$j$ & vector & first bin & $+0$ & $+1$ & $+2$ & $+3$ & $+4$ & $+5$ & $+6$ & $+7$ \\ \hline\endhead
55 & $V$ & 1 & 3394110 & 3317146 & 3220717 & 3117047 & 3007070 & 2892549 & 2775634 & 2662282 \\
55 & $V$ & 9 & 2525527 & 2384286 & 2242068 & 2097357 & 1949716 & 1798909 & 1644591 & 1486385 \\
55 & $V$ & 17 & 1323917 & 1156730 & 984260 & 561819 & 361013 & 165243 &  &  \\
55 & $H$ & 1 & 1901016 & 1891328 & 1876151 & 1856431 & 1832273 & 1804174 & 1772882 & 1729297 \\
55 & $H$ & 9 & 1641492 & 1548322 & 1453836 & 1357392 & 1258843 & 1158152 & 1055234 & 950003 \\
55 & $H$ & 17 & 842383 & 732234 & 619354 & 380002 & 244131 & 111078 &  &  \\
56 & $V$ & 1 & 3395057 & 3320321 & 3224110 & 3120746 & 3011155 & 2897074 & 2780355 & 2668463 \\
56 & $V$ & 9 & 2530891 & 2388607 & 2244884 & 2099429 & 1951376 & 1800218 & 1645576 & 1487078 \\
56 & $V$ & 17 & 1324365 & 1157013 & 882018 & 547410 & 360619 & 165157 &  &  \\
56 & $H$ & 1 & 1904094 & 1894641 & 1879527 & 1859910 & 1835897 & 1807977 & 1776757 & 1733308 \\
56 & $H$ & 9 & 1645146 & 1551491 & 1456267 & 1359428 & 1260636 & 1159726 & 1056602 & 951185 \\
56 & $H$ & 17 & 843398 & 733078 & 573250 & 372568 & 244180 & 111173 &  &  \\
57 & $V$ & 1 & 3349761 & 3255636 & 3156609 & 3054521 & 2951284 & 2847554 & 2730961 & 2579186 \\
57 & $V$ & 9 & 2440194 & 2303069 & 2162856 & 2019436 & 1872535 & 1721906 & 1567228 & 1408078 \\
57 & $V$ & 17 & 1243997 & 1074478 & 899028 & 716516 & 525090 & 322288 &  &  \\
57 & $H$ & 1 & 1873730 & 1859892 & 1842134 & 1821388 & 1798277 & 1773067 & 1729921 & 1641537 \\
57 & $H$ & 9 & 1552269 & 1462007 & 1369643 & 1275169 & 1178518 & 1079647 & 978488 & 874925 \\
57 & $H$ & 17 & 768813 & 660014 & 548491 & 433786 & 315276 & 191714 &  &  \\
58 & $V$ & 1 & 3343984 & 3251797 & 3152708 & 3050567 & 2947276 & 2843495 & 2726871 & 2576178 \\
58 & $V$ & 9 & 2438732 & 2301669 & 2161524 & 2018178 & 1871361 & 1720826 & 1566255 & 1407229 \\
58 & $V$ & 17 & 1243289 & 1073914 & 898604 & 716233 & 524934 & 322337 &  &  \\
58 & $H$ & 1 & 1873306 & 1859682 & 1841901 & 1821128 & 1797984 & 1772738 & 1729559 & 1641364 \\
58 & $H$ & 9 & 1552433 & 1462171 & 1369807 & 1275333 & 1178683 & 1079815 & 978662 & 875109 \\
58 & $H$ & 17 & 769013 & 660227 & 548703 & 433977 & 315470 & 191928 &  &  \\
59 & $V$ & 1 & 3340236 & 3247997 & 3148852 & 3046658 & 2943309 & 2839463 & 2722783 & 2573447 \\
59 & $V$ & 9 & 2437270 & 2300261 & 2160177 & 2016898 & 1870156 & 1719708 & 1565236 & 1406323 \\
59 & $V$ & 17 & 1242515 & 1073276 & 898096 & 715849 & 524668 & 322232 &  &  \\
59 & $H$ & 1 & 1873129 & 1859492 & 1841689 & 1820890 & 1797711 & 1772422 & 1729191 & 1641249 \\
59 & $H$ & 9 & 1552593 & 1462329 & 1369963 & 1275487 & 1178835 & 1079965 & 978811 & 875261 \\
59 & $H$ & 17 & 769174 & 660395 & 548862 & 434117 & 315596 & 192057 &  &  \\
60 & $V$ & 1 & 3337724 & 3245453 & 3146274 & 3044044 & 2940658 & 2836770 & 2720050 & 2571776 \\
60 & $V$ & 9 & 2436293 & 2299320 & 2159275 & 2016040 & 1869348 & 1718956 & 1564551 & 1405713 \\
60 & $V$ & 17 & 1241991 & 1072844 & 897752 & 715586 & 524489 & 322151 &  &  \\
60 & $H$ & 1 & 1873011 & 1859366 & 1841549 & 1820731 & 1797527 & 1772208 & 1728942 & 1641205 \\
60 & $H$ & 9 & 1552698 & 1462434 & 1370067 & 1275590 & 1178936 & 1080065 & 978910 & 875361 \\
60 & $H$ & 17 & 769279 & 660504 & 548966 & 434214 & 315678 & 192134 &  &  \\
61 & $V$ & 1 & 3335205 & 3242903 & 3143688 & 3041425 & 2938000 & 2834067 & 2717310 & 2570224 \\
61 & $V$ & 9 & 2435316 & 2298376 & 2158370 & 2015179 & 1868536 & 1718200 & 1563859 & 1405097 \\
61 & $V$ & 17 & 1241461 & 1072407 & 897402 & 715317 & 524307 & 322066 &  &  \\
61 & $H$ & 1 & 1872893 & 1859240 & 1841409 & 1820571 & 1797342 & 1771992 & 1728691 & 1641187 \\
61 & $H$ & 9 & 1552803 & 1462537 & 1370169 & 1275691 & 1179037 & 1080164 & 979007 & 875459 \\
61 & $H$ & 17 & 769380 & 660611 & 549069 & 434311 & 315758 & 192207 &  &  \\
62 & $V$ & 1 & 3331371 & 3239018 & 3139748 & 3037460 & 2933973 & 2829951 & 2713113 & 2568041 \\
62 & $V$ & 9 & 2433764 & 2296879 & 2156934 & 2013810 & 1867244 & 1716995 & 1562753 & 1404105 \\
62 & $V$ & 17 & 1240606 & 1071695 & 896798 & 714785 & 523884 & 322401 &  &  \\
62 & $H$ & 1 & 1872530 & 1858882 & 1841044 & 1820207 & 1796963 & 1771584 & 1728247 & 1641169 \\
62 & $H$ & 9 & 1552932 & 1462680 & 1370324 & 1275855 & 1179205 & 1080335 & 979175 & 875616 \\
62 & $H$ & 17 & 769519 & 660734 & 549202 & 434489 & 315916 & 192568 &  &  \\
63 & $V$ & 1 & 3336815 & 3244931 & 3146139 & 3042330 & 2936983 & 2831689 & 2713931 & 2570640 \\
63 & $V$ & 9 & 2436261 & 2299014 & 2158749 & 2015340 & 1868518 & 1718042 & 1563603 & 1404796 \\
63 & $V$ & 17 & 1241180 & 1072192 & 897202 & 715223 & 524550 & 234759 &  &  \\
63 & $H$ & 1 & 1876459 & 1862998 & 1845348 & 1823948 & 1799967 & 1774031 & 1730256 & 1643429 \\
63 & $H$ & 9 & 1555057 & 1464612 & 1372075 & 1277438 & 1180635 & 1081625 & 980338 & 876658 \\
63 & $H$ & 17 & 770446 & 661549 & 549882 & 435061 & 316444 & 144617 &  &  \\
64 & $V$ & 1 & 3343409 & 3252045 & 3153804 & 3048999 & 2941380 & 2834532 & 2715842 & 2573703 \\
64 & $V$ & 9 & 2438943 & 2301328 & 2160748 & 2017071 & 1870023 & 1719353 & 1564741 & 1405763 \\
64 & $V$ & 17 & 1241973 & 1072848 & 897757 & 715681 & 525104 & 155455 &  &  \\
64 & $H$ & 1 & 1880157 & 1866915 & 1849486 & 1827747 & 1802920 & 1776377 & 1732229 & 1645565 \\
64 & $H$ & 9 & 1557029 & 1466423 & 1373730 & 1278937 & 1181972 & 1082798 & 981357 & 877559 \\
64 & $H$ & 17 & 771273 & 662293 & 550449 & 435676 & 317094 & 98557 &  &  \\
65 & $V$ & 1 & 3349597 & 3258824 & 3161207 & 3056007 & 2945981 & 2837442 & 2717929 & 2576957 \\
65 & $V$ & 9 & 2441773 & 2303777 & 2162855 & 2018871 & 1871546 & 1720635 & 1565813 & 1406655 \\
65 & $V$ & 17 & 1242703 & 1073413 & 898144 & 716048 & 525637 & 82905 &  &  \\
65 & $H$ & 1 & 1883725 & 1870701 & 1853509 & 1831616 & 1805880 & 1778647 & 1734114 & 1647611 \\
65 & $H$ & 9 & 1558906 & 1468142 & 1375298 & 1280357 & 1183245 & 1083920 & 982321 & 878366 \\
65 & $H$ & 17 & 771943 & 662881 & 550971 & 436073 & 317360 & 53978 &  &  \\
66 & $V$ & 1 & 3356904 & 3266601 & 3169555 & 3064997 & 2954598 & 2843073 & 2721491 & 2581834 \\
66 & $V$ & 9 & 2445996 & 2307427 & 2165996 & 2021557 & 1873825 & 1722541 & 1567377 & 1407911 \\
66 & $V$ & 17 & 1243695 & 1074229 & 898885 & 716654 & 405450 & 74903 &  &  \\
66 & $H$ & 1 & 1888699 & 1875837 & 1858833 & 1837168 & 1811294 & 1782885 & 1737408 & 1650968 \\
66 & $H$ & 9 & 1561953 & 1470898 & 1377781 & 1282583 & 1185229 & 1085683 & 983888 & 879760 \\
66 & $H$ & 17 & 773170 & 663896 & 551696 & 436624 & 255143 & 48954 &  &  \\
67 & $V$ & 1 & 3361651 & 3271528 & 3174766 & 3070696 & 2960354 & 2847383 & 2724276 & 2585125 \\
67 & $V$ & 9 & 2448839 & 2309865 & 2168064 & 2023281 & 1875229 & 1723651 & 1568226 & 1408544 \\
67 & $V$ & 17 & 1244167 & 1074569 & 899058 & 716747 & 327696 & 74809 &  &  \\
67 & $H$ & 1 & 1891939 & 1879111 & 1862162 & 1840663 & 1814818 & 1785856 & 1739664 & 1653129 \\
67 & $H$ & 9 & 1563892 & 1472635 & 1379335 & 1283974 & 1186477 & 1086802 & 984881 & 880611 \\
67 & $H$ & 17 & 773859 & 664444 & 552229 & 437059 & 211905 & 48967 &  &  \\
68 & $V$ & 1 & 3367603 & 3277819 & 3181496 & 3078025 & 2968012 & 2854176 & 2729703 & 2590391 \\
68 & $V$ & 9 & 2452997 & 2313386 & 2171055 & 2025800 & 1877322 & 1725362 & 1569595 & 1409609 \\
68 & $V$ & 17 & 1244965 & 1075136 & 899450 & 648758 & 274659 & 74939 &  &  \\
68 & $H$ & 1 & 1896266 & 1883544 & 1866742 & 1845463 & 1819754 & 1790474 & 1743575 & 1656595 \\
68 & $H$ & 9 & 1566867 & 1475308 & 1381742 & 1286128 & 1188390 & 1088484 & 986344 & 881871 \\
68 & $H$ & 17 & 774937 & 665372 & 553031 & 404756 & 181164 & 49103 &  &  \\
69 & $V$ & 1 & 3370787 & 3281163 & 3185013 & 3081921 & 2972427 & 2858693 & 2734183 & 2594618 \\
69 & $V$ & 9 & 2456039 & 2315837 & 2173130 & 2027527 & 1878724 & 1726463 & 1570428 & 1410219 \\
69 & $V$ & 17 & 1245407 & 1075457 & 899679 & 566105 & 274474 & 74808 &  &  \\
69 & $H$ & 1 & 1899062 & 1886353 & 1869590 & 1848441 & 1822922 & 1793662 & 1746578 & 1659239 \\
69 & $H$ & 9 & 1568955 & 1477095 & 1383329 & 1287536 & 1189642 & 1089598 & 987328 & 882713 \\
69 & $H$ & 17 & 775616 & 665901 & 553469 & 363170 & 181187 & 49063 &  &  \\
70 & $V$ & 1 & 3375244 & 3286145 & 3190341 & 3087734 & 2978852 & 2865210 & 2740979 & 2601416 \\
70 & $V$ & 9 & 2460811 & 2319361 & 2176048 & 2029962 & 1880731 & 1728088 & 1571714 & 1411199 \\
70 & $V$ & 17 & 1246115 & 1075946 & 886315 & 464584 & 274154 & 74851 &  &  \\
70 & $H$ & 1 & 1902766 & 1890172 & 1873539 & 1852581 & 1827317 & 1798135 & 1750952 & 1663378 \\
70 & $H$ & 9 & 1572235 & 1479819 & 1385755 & 1289702 & 1191551 & 1091255 & 988743 & 883903 \\
70 & $H$ & 17 & 776609 & 666724 & 548047 & 308775 & 181193 & 49158 &  &  \\
71 & $V$ & 1 & 3377109 & 3288442 & 3192826 & 3090444 & 2981850 & 2868561 & 2745442 & 2606214 \\
71 & $V$ & 9 & 2464983 & 2322288 & 2178078 & 2031584 & 1882064 & 1729162 & 1572548 & 1411815 \\
71 & $V$ & 17 & 1246546 & 1076256 & 798862 & 464413 & 274034 & 74867 &  &  \\
71 & $H$ & 1 & 1905034 & 1892513 & 1875947 & 1855071 & 1829920 & 1800887 & 1753964 & 1666387 \\
71 & $H$ & 9 & 1574979 & 1481991 & 1387491 & 1291215 & 1192888 & 1092424 & 989758 & 884784 \\
71 & $H$ & 17 & 777377 & 667376 & 508192 & 308933 & 181297 & 49214 &  &  \\
72 & $V$ & 1 & 3377734 & 3289253 & 3193710 & 3091408 & 2982915 & 2869756 & 2747085 & 2607953 \\
72 & $V$ & 9 & 2466495 & 2323414 & 2178831 & 2032161 & 1882541 & 1729548 & 1572847 & 1412034 \\
72 & $V$ & 17 & 1246702 & 1076396 & 768175 & 464346 & 274010 & 74887 &  &  \\
72 & $H$ & 1 & 1905828 & 1893344 & 1876810 & 1855968 & 1830859 & 1801886 & 1755071 & 1667488 \\
72 & $H$ & 9 & 1575988 & 1482824 & 1388142 & 1291767 & 1193374 & 1092849 & 990129 & 885112 \\
72 & $H$ & 17 & 777660 & 667581 & 493642 & 309000 & 181311 & 49251 &  &  \\
\end{longtable}}
\end{lemma}
\begin{proof}
For each vector the three rows start at bins $1$, $9$ and $17$. Their lengths are $8$, $8$ and $6$, so the indicated entries determine every bin exactly once.
\end{proof}

\subsection{Cofactor weights for restrictions 73 to 108}

The cofactor comparison for restrictions 73 through 90 uses the following weights for its two factors.

\begin{lemma}[Cofactor weights for restrictions 73 to 90]
For every index in this range the following two integer vectors specify the $22$ bin weights of the cofactor comparison in Lemma~\ref{lem:her_cofactor_prices}. For each index $j$ the eight columns below give consecutive coefficients starting at the indicated bin. Read each vector from bin $1$ through bin $22$.
{\scriptsize\setlength{\tabcolsep}{2.8pt}
\begin{longtable}{rrr|rrrrrrrr}
$j$ & vector & first bin & $+0$ & $+1$ & $+2$ & $+3$ & $+4$ & $+5$ & $+6$ & $+7$ \\ \hline\endfirsthead
$j$ & vector & first bin & $+0$ & $+1$ & $+2$ & $+3$ & $+4$ & $+5$ & $+6$ & $+7$ \\ \hline\endhead
73 & $V$ & 1 & 3272955 & 3179516 & 3070298 & 2960828 & 2860162 & 2759862 & 2658105 & 2521343 \\
73 & $V$ & 9 & 2383665 & 2247269 & 2107751 & 1964918 & 1818614 & 1668539 & 1514328 & 1355644 \\
73 & $V$ & 17 & 1192006 & 1022841 & 847174 & 663409 & 469655 & 263372 &  &  \\
73 & $H$ & 1 & 1770916 & 1758560 & 1741067 & 1720744 & 1699363 & 1675936 & 1648741 & 1577019 \\
73 & $H$ & 9 & 1489097 & 1400162 & 1309227 & 1216257 & 1121251 & 1024140 & 924838 & 823280 \\
73 & $H$ & 17 & 719343 & 612932 & 503739 & 391092 & 274282 & 152286 &  &  \\
74 & $V$ & 1 & 3268003 & 3168970 & 3059804 & 2956817 & 2857133 & 2756878 & 2655134 & 2519141 \\
74 & $V$ & 9 & 2382522 & 2246235 & 2106846 & 1964161 & 1818024 & 1668133 & 1514115 & 1355618 \\
74 & $V$ & 17 & 1192152 & 1023174 & 847703 & 664229 & 470703 & 264742 &  &  \\
74 & $H$ & 1 & 1770085 & 1757045 & 1739461 & 1720046 & 1698869 & 1675529 & 1648392 & 1576883 \\
74 & $H$ & 9 & 1489247 & 1400373 & 1309491 & 1216563 & 1121582 & 1024486 & 925202 & 823689 \\
74 & $H$ & 17 & 719830 & 613481 & 504369 & 391742 & 274992 & 153179 &  &  \\
75 & $V$ & 1 & 3256589 & 3152893 & 3050278 & 2951999 & 2852468 & 2752477 & 2650957 & 2516395 \\
75 & $V$ & 9 & 2381117 & 2244959 & 2105701 & 1963152 & 1817160 & 1667428 & 1513598 & 1355338 \\
75 & $V$ & 17 & 1192170 & 1023519 & 848404 & 665196 & 472077 & 266483 &  &  \\
75 & $H$ & 1 & 1768878 & 1755068 & 1738193 & 1719442 & 1698322 & 1675102 & 1648042 & 1576788 \\
75 & $H$ & 9 & 1489418 & 1400544 & 1309675 & 1216778 & 1121854 & 1024839 & 925654 & 824238 \\
75 & $H$ & 17 & 720460 & 614197 & 505140 & 392689 & 276097 & 154300 &  &  \\
76 & $V$ & 1 & 3241441 & 3142138 & 3046070 & 2947712 & 2848073 & 2748053 & 2646615 & 2513741 \\
76 & $V$ & 9 & 2379506 & 2243469 & 2104352 & 1961965 & 1816159 & 1666636 & 1513029 & 1355001 \\
76 & $V$ & 17 & 1192058 & 1023634 & 848721 & 665775 & 472968 & 267854 &  &  \\
76 & $H$ & 1 & 1766998 & 1753632 & 1737609 & 1718836 & 1697685 & 1674505 & 1647566 & 1576744 \\
76 & $H$ & 9 & 1489655 & 1400846 & 1310034 & 1217183 & 1122286 & 1025284 & 926107 & 824717 \\
76 & $H$ & 17 & 720997 & 614789 & 505826 & 393396 & 276873 & 155230 &  &  \\
77 & $V$ & 1 & 3232303 & 3139218 & 3043296 & 2944907 & 2845240 & 2745201 & 2643816 & 2512223 \\
77 & $V$ & 9 & 2378519 & 2242546 & 2103497 & 1961188 & 1815465 & 1666034 & 1512531 & 1354616 \\
77 & $V$ & 17 & 1191800 & 1023510 & 848732 & 665900 & 473252 & 268332 &  &  \\
77 & $H$ & 1 & 1766024 & 1753357 & 1737343 & 1718549 & 1697376 & 1674176 & 1647271 & 1576728 \\
77 & $H$ & 9 & 1489757 & 1400960 & 1310161 & 1217323 & 1122442 & 1025458 & 926300 & 824936 \\
77 & $H$ & 17 & 721245 & 615061 & 506109 & 393725 & 277204 & 155600 &  &  \\
78 & $V$ & 1 & 3227255 & 3136605 & 3040649 & 2942228 & 2842530 & 2742461 & 2641073 & 2510859 \\
78 & $V$ & 9 & 2377549 & 2241625 & 2102631 & 1960381 & 1814724 & 1665366 & 1511944 & 1354122 \\
78 & $V$ & 17 & 1191410 & 1023228 & 848557 & 665818 & 473283 & 268488 &  &  \\
78 & $H$ & 1 & 1765567 & 1753173 & 1737145 & 1718332 & 1697137 & 1673912 & 1646999 & 1576744 \\
78 & $H$ & 9 & 1489855 & 1401062 & 1310267 & 1217433 & 1122559 & 1025582 & 926435 & 825084 \\
78 & $H$ & 17 & 721411 & 615239 & 506286 & 393917 & 277387 & 155786 &  &  \\
79 & $V$ & 1 & 3223472 & 3132799 & 3036796 & 2938322 & 2838571 & 2738445 & 2637001 & 2509069 \\
79 & $V$ & 9 & 2376105 & 2240242 & 2101315 & 1959140 & 1813565 & 1664299 & 1510980 & 1353279 \\
79 & $V$ & 17 & 1190702 & 1022661 & 848121 & 665501 & 473096 & 268436 &  &  \\
79 & $H$ & 1 & 1765357 & 1752955 & 1736907 & 1718065 & 1696835 & 1673569 & 1646607 & 1576821 \\
79 & $H$ & 9 & 1489997 & 1401202 & 1310406 & 1217573 & 1122698 & 1025725 & 926583 & 825242 \\
79 & $H$ & 17 & 721583 & 615418 & 506455 & 394084 & 277526 & 155900 &  &  \\
80 & $V$ & 1 & 3219698 & 3128980 & 3032927 & 2934401 & 2834597 & 2734416 & 2632946 & 2507526 \\
80 & $V$ & 9 & 2374656 & 2238853 & 2099993 & 1957891 & 1812397 & 1663222 & 1510006 & 1352420 \\
80 & $V$ & 17 & 1189979 & 1022080 & 847674 & 665175 & 472900 & 268370 &  &  \\
80 & $H$ & 1 & 1765149 & 1752736 & 1736667 & 1717797 & 1696533 & 1673224 & 1646220 & 1576956 \\
80 & $H$ & 9 & 1490138 & 1401341 & 1310543 & 1217708 & 1122834 & 1025862 & 926726 & 825395 \\
80 & $H$ & 17 & 721748 & 615592 & 506619 & 394243 & 277661 & 156006 &  &  \\
81 & $V$ & 1 & 3217176 & 3126427 & 3030340 & 2931778 & 2831941 & 2731724 & 2630368 & 2506521 \\
81 & $V$ & 9 & 2373688 & 2237924 & 2099109 & 1957054 & 1811613 & 1662498 & 1509350 & 1351841 \\
81 & $V$ & 17 & 1189489 & 1021685 & 847369 & 664953 & 472764 & 268318 &  &  \\
81 & $H$ & 1 & 1765010 & 1752589 & 1736506 & 1717617 & 1696330 & 1672994 & 1645989 & 1577053 \\
81 & $H$ & 9 & 1490233 & 1401434 & 1310634 & 1217797 & 1122923 & 1025952 & 926819 & 825493 \\
81 & $H$ & 17 & 721855 & 615704 & 506727 & 394345 & 277748 & 156073 &  &  \\
82 & $V$ & 1 & 3214656 & 3123726 & 3027529 & 2928968 & 2829173 & 2729015 & 2627978 & 2505598 \\
82 & $V$ & 9 & 2372792 & 2237050 & 2098252 & 1956213 & 1810791 & 1661706 & 1508609 & 1351180 \\
82 & $V$ & 17 & 1188941 & 1021263 & 847113 & 664766 & 472718 & 268249 &  &  \\
82 & $H$ & 1 & 1764931 & 1752422 & 1736299 & 1717427 & 1696157 & 1672827 & 1645857 & 1577189 \\
82 & $H$ & 9 & 1490325 & 1401485 & 1310653 & 1217798 & 1122920 & 1025957 & 926840 & 825528 \\
82 & $H$ & 17 & 721912 & 615800 & 506803 & 394561 & 277847 & 156088 &  &  \\
83 & $V$ & 1 & 3210863 & 3119915 & 3023686 & 2925058 & 2825190 & 2724961 & 2624519 & 2504083 \\
83 & $V$ & 9 & 2371333 & 2235653 & 2096922 & 1954956 & 1809616 & 1660621 & 1507626 & 1350313 \\
83 & $V$ & 17 & 1188200 & 1020650 & 846625 & 664496 & 472498 & 268150 &  &  \\
83 & $H$ & 1 & 1764698 & 1752186 & 1736046 & 1717138 & 1695819 & 1672439 & 1645555 & 1577298 \\
83 & $H$ & 9 & 1490437 & 1401602 & 1310775 & 1217924 & 1123050 & 1026091 & 926976 & 825671 \\
83 & $H$ & 17 & 722067 & 615974 & 506976 & 394556 & 277965 & 156180 &  &  \\
84 & $V$ & 1 & 3212209 & 3121732 & 3025279 & 2925559 & 2824802 & 2723862 & 2623751 & 2504631 \\
84 & $V$ & 9 & 2371688 & 2235853 & 2097002 & 1954956 & 1809574 & 1660576 & 1507603 & 1350320 \\
84 & $V$ & 17 & 1188219 & 1020676 & 846727 & 664747 & 473003 & 221639 &  &  \\
84 & $H$ & 1 & 1766672 & 1754288 & 1738043 & 1718717 & 1697039 & 1673375 & 1646465 & 1578467 \\
84 & $H$ & 9 & 1491558 & 1402680 & 1311804 & 1218888 & 1123922 & 1026843 & 927592 & 826166 \\
84 & $H$ & 17 & 722499 & 616411 & 507461 & 395149 & 278525 & 131329 &  &  \\
85 & $V$ & 1 & 3220047 & 3129928 & 3033149 & 2931682 & 2829141 & 2727082 & 2626784 & 2508010 \\
85 & $V$ & 9 & 2374651 & 2238442 & 2099251 & 1956883 & 1811188 & 1661876 & 1508591 & 1351026 \\
85 & $V$ & 17 & 1188730 & 1021128 & 847210 & 665380 & 473805 & 137993 &  &  \\
85 & $H$ & 1 & 1770934 & 1758786 & 1742506 & 1722581 & 1700225 & 1676048 & 1648792 & 1580681 \\
85 & $H$ & 9 & 1493532 & 1404418 & 1313319 & 1220202 & 1125074 & 1027885 & 928572 & 827097 \\
85 & $H$ & 17 & 723318 & 617034 & 507994 & 395618 & 279130 & 84243 &  &  \\
86 & $V$ & 1 & 3227594 & 3138323 & 3041779 & 2938512 & 2833453 & 2730066 & 2629553 & 2510955 \\
86 & $V$ & 9 & 2377184 & 2240620 & 2101122 & 1958499 & 1812597 & 1663121 & 1509707 & 1352011 \\
86 & $V$ & 17 & 1189526 & 1021690 & 847690 & 665986 & 474537 & 61765 &  &  \\
86 & $H$ & 1 & 1774807 & 1763021 & 1746861 & 1726283 & 1702986 & 1678261 & 1650727 & 1582588 \\
86 & $H$ & 9 & 1495350 & 1406157 & 1314973 & 1221751 & 1126481 & 1029103 & 929562 & 827862 \\
86 & $H$ & 17 & 723940 & 617651 & 508587 & 396080 & 279720 & 38805 &  &  \\
87 & $V$ & 1 & 3236890 & 3148021 & 3052137 & 2948700 & 2841175 & 2734917 & 2634472 & 2515990 \\
87 & $V$ & 9 & 2381573 & 2244417 & 2104370 & 1961223 & 1814814 & 1664843 & 1510961 & 1352854 \\
87 & $V$ & 17 & 1190083 & 1022135 & 848162 & 666531 & 386407 & 26020 &  &  \\
87 & $H$ & 1 & 1780487 & 1768834 & 1752913 & 1732310 & 1708093 & 1682193 & 1654248 & 1585841 \\
87 & $H$ & 9 & 1498203 & 1408627 & 1317091 & 1223561 & 1128044 & 1030490 & 930838 & 829043 \\
87 & $H$ & 17 & 724960 & 618407 & 509169 & 396821 & 234845 & 16593 &  &  \\
88 & $V$ & 1 & 3242491 & 3154044 & 3058634 & 2955646 & 2847253 & 2738607 & 2637793 & 2519187 \\
88 & $V$ & 9 & 2384328 & 2246780 & 2106378 & 1962911 & 1816214 & 1665986 & 1511866 & 1353545 \\
88 & $V$ & 17 & 1190570 & 1022433 & 848350 & 666800 & 304940 & 26417 &  &  \\
88 & $H$ & 1 & 1783953 & 1772449 & 1756688 & 1736232 & 1711692 & 1684873 & 1656505 & 1587943 \\
88 & $H$ & 9 & 1500124 & 1410380 & 1318683 & 1224996 & 1129323 & 1031612 & 931802 & 829859 \\
88 & $H$ & 17 & 725648 & 618989 & 509640 & 397160 & 190747 & 16856 &  &  \\
89 & $V$ & 1 & 3250005 & 3161969 & 3067167 & 2964911 & 2856204 & 2745153 & 2643582 & 2524094 \\
89 & $V$ & 9 & 2388531 & 2250369 & 2109398 & 1965398 & 1818206 & 1667528 & 1513022 & 1354392 \\
89 & $V$ & 17 & 1191176 & 1022814 & 848520 & 622247 & 228269 & 26936 &  &  \\
89 & $H$ & 1 & 1789047 & 1777619 & 1762023 & 1741820 & 1717159 & 1689406 & 1660273 & 1591184 \\
89 & $H$ & 9 & 1503012 & 1412960 & 1320983 & 1227043 & 1131137 & 1033202 & 933153 & 830934 \\
89 & $H$ & 17 & 726429 & 619546 & 510136 & 376423 & 146926 & 17206 &  &  \\
90 & $V$ & 1 & 3256195 & 3168543 & 3074184 & 2972480 & 2864338 & 2752692 & 2651018 & 2529379 \\
90 & $V$ & 9 & 2392535 & 2253765 & 2112263 & 1967798 & 1820194 & 1669145 & 1514292 & 1355326 \\
90 & $V$ & 17 & 1191797 & 1023173 & 848664 & 496190 & 227931 & 27118 &  &  \\
90 & $H$ & 1 & 1793390 & 1782107 & 1766673 & 1746670 & 1722248 & 1694314 & 1664697 & 1594694 \\
90 & $H$ & 9 & 1505993 & 1415677 & 1323438 & 1229231 & 1133053 & 1034846 & 934541 & 832095 \\
90 & $H$ & 17 & 727383 & 620282 & 510709 & 313433 & 146881 & 17343 &  &  \\
\end{longtable}}
\end{lemma}
\begin{proof}
For each vector the three rows start at bins $1$, $9$ and $17$. Their lengths are $8$, $8$ and $6$, so the indicated entries determine every bin exactly once.
\end{proof}

For restrictions 91 through 108, the following vectors specify the allocation across the marked bins.

\begin{lemma}[Cofactor weights for restrictions 91 to 108]
For every index in this range the following two integer vectors specify the $22$ bin weights of the cofactor comparison in Lemma~\ref{lem:her_cofactor_prices}. For each index $j$ the eight columns below give consecutive coefficients starting at the indicated bin. Read each vector from bin $1$ through bin $22$.
{\scriptsize\setlength{\tabcolsep}{2.8pt}
\begin{longtable}{rrr|rrrrrrrr}
$j$ & vector & first bin & $+0$ & $+1$ & $+2$ & $+3$ & $+4$ & $+5$ & $+6$ & $+7$ \\ \hline\endfirsthead
$j$ & vector & first bin & $+0$ & $+1$ & $+2$ & $+3$ & $+4$ & $+5$ & $+6$ & $+7$ \\ \hline\endhead
91 & $V$ & 1 & 3259946 & 3172740 & 3078726 & 2977316 & 2869520 & 2757508 & 2656188 & 2533110 \\
91 & $V$ & 9 & 2395048 & 2255905 & 2114082 & 1969341 & 1821499 & 1670247 & 1515207 & 1356043 \\
91 & $V$ & 17 & 1192280 & 1023431 & 848850 & 420860 & 227812 & 27397 &  &  \\
91 & $H$ & 1 & 1796132 & 1785024 & 1769698 & 1749732 & 1725388 & 1697289 & 1667475 & 1596913 \\
91 & $H$ & 9 & 1507745 & 1417308 & 1324950 & 1230612 & 1134282 & 1035904 & 935421 & 832828 \\
91 & $H$ & 17 & 728029 & 620853 & 511010 & 273100 & 146927 & 17533 &  &  \\
92 & $V$ & 1 & 3264233 & 3177078 & 3083344 & 2982457 & 2875316 & 2764156 & 2664720 & 2540479 \\
92 & $V$ & 9 & 2400855 & 2259852 & 2117134 & 1971828 & 1823453 & 1671693 & 1516187 & 1356622 \\
92 & $V$ & 17 & 1192565 & 1023530 & 719496 & 417265 & 227307 & 27137 &  &  \\
92 & $H$ & 1 & 1800295 & 1789107 & 1773831 & 1754073 & 1729990 & 1702169 & 1672616 & 1601511 \\
92 & $H$ & 9 & 1511571 & 1420203 & 1327345 & 1232683 & 1136072 & 1037455 & 936764 & 833961 \\
92 & $H$ & 17 & 728926 & 621523 & 452141 & 271369 & 146814 & 17392 &  &  \\
93 & $V$ & 1 & 3265254 & 3178004 & 3084315 & 2983613 & 2876675 & 2765817 & 2666851 & 2542323 \\
93 & $V$ & 9 & 2402382 & 2260938 & 2117899 & 1972444 & 1823927 & 1672038 & 1516422 & 1356783 \\
93 & $V$ & 17 & 1192684 & 1023612 & 689078 & 417124 & 227232 & 27239 &  &  \\
93 & $H$ & 1 & 1801210 & 1789994 & 1774744 & 1755072 & 1731076 & 1703352 & 1673870 & 1602628 \\
93 & $H$ & 9 & 1512528 & 1420940 & 1327921 & 1233187 & 1136518 & 1037853 & 937108 & 834232 \\
93 & $H$ & 17 & 729116 & 621675 & 437445 & 271357 & 146839 & 17469 &  &  \\
94 & $V$ & 1 & 3299247 & 3205441 & 3108730 & 3008972 & 2907621 & 2802645 & 2661493 & 2513745 \\
94 & $V$ & 9 & 2378630 & 2241104 & 2100365 & 1956224 & 1808515 & 1656918 & 1501036 & 1340490 \\
94 & $V$ & 17 & 1174737 & 1003241 & 825391 & 639982 & 445365 & 238993 &  &  \\
94 & $H$ & 1 & 1844495 & 1829928 & 1812016 & 1791175 & 1767914 & 1738813 & 1663831 & 1575035 \\
94 & $H$ & 9 & 1487439 & 1397940 & 1306361 & 1212666 & 1116846 & 1018833 & 918542 & 815902 \\
94 & $H$ & 17 & 710733 & 602868 & 492248 & 378546 & 261022 & 138688 &  &  \\
95 & $V$ & 1 & 3294144 & 3202818 & 3106071 & 3006277 & 2904892 & 2799910 & 2658755 & 2512376 \\
95 & $V$ & 9 & 2377653 & 2240174 & 2099489 & 1955406 & 1807762 & 1656239 & 1500439 & 1339987 \\
95 & $V$ & 17 & 1174338 & 1002949 & 825210 & 639914 & 445393 & 239123 &  &  \\
95 & $H$ & 1 & 1844048 & 1829766 & 1811835 & 1790969 & 1767682 & 1738573 & 1663564 & 1575043 \\
95 & $H$ & 9 & 1487529 & 1398035 & 1306462 & 1212773 & 1116959 & 1018952 & 918669 & 816042 \\
95 & $H$ & 17 & 710893 & 603044 & 492421 & 378715 & 261197 & 138849 &  &  \\
96 & $V$ & 1 & 3290247 & 3198983 & 3102223 & 3002353 & 2900886 & 2795832 & 2654649 & 2510548 \\
96 & $V$ & 9 & 2376153 & 2238722 & 2098095 & 1954088 & 1806540 & 1655136 & 1499476 & 1339174 \\
96 & $V$ & 17 & 1173662 & 1002387 & 824755 & 639520 & 445175 & 239122 &  &  \\
96 & $H$ & 1 & 1843844 & 1829567 & 1811597 & 1790653 & 1767293 & 1738128 & 1663081 & 1575048 \\
96 & $H$ & 9 & 1487621 & 1398152 & 1306602 & 1212927 & 1117110 & 1019079 & 918757 & 816100 \\
96 & $H$ & 17 & 710963 & 603163 & 492571 & 378965 & 261305 & 138998 &  &  \\
97 & $V$ & 1 & 3286581 & 3195139 & 3098270 & 2998371 & 2896877 & 2791784 & 2650610 & 2509039 \\
97 & $V$ & 9 & 2374756 & 2237398 & 2096846 & 1952908 & 1805423 & 1654078 & 1498481 & 1338269 \\
97 & $V$ & 17 & 1172901 & 1001805 & 824324 & 639305 & 444964 & 238962 &  &  \\
97 & $H$ & 1 & 1843669 & 1829353 & 1811383 & 1790474 & 1767126 & 1737936 & 1662820 & 1575273 \\
97 & $H$ & 9 & 1487823 & 1398317 & 1306736 & 1213041 & 1117227 & 1019227 & 918955 & 816340 \\
97 & $H$ & 17 & 711201 & 603368 & 492768 & 379019 & 261434 & 139016 &  &  \\
98 & $V$ & 1 & 3284065 & 3192562 & 3095646 & 2995710 & 2894178 & 2789043 & 2647995 & 2507998 \\
98 & $V$ & 9 & 2373750 & 2236433 & 2095930 & 1952048 & 1804625 & 1653347 & 1497818 & 1337672 \\
98 & $V$ & 17 & 1172385 & 1001393 & 824013 & 639112 & 444855 & 238918 &  &  \\
98 & $H$ & 1 & 1843471 & 1829142 & 1811168 & 1790269 & 1766927 & 1737732 & 1662627 & 1575412 \\
98 & $H$ & 9 & 1487963 & 1398453 & 1306861 & 1213151 & 1117320 & 1019310 & 919041 & 816446 \\
98 & $H$ & 17 & 711337 & 603509 & 492907 & 379115 & 261507 & 139079 &  &  \\
99 & $V$ & 1 & 3281484 & 3189977 & 3093037 & 2993066 & 2891496 & 2786325 & 2645553 & 2507014 \\
99 & $V$ & 9 & 2372801 & 2235520 & 2095053 & 1951210 & 1803831 & 1652607 & 1497151 & 1337098 \\
99 & $V$ & 17 & 1171911 & 1000991 & 823667 & 638864 & 444702 & 238882 &  &  \\
99 & $H$ & 1 & 1843415 & 1829082 & 1811079 & 1790125 & 1766724 & 1737471 & 1662374 & 1575451 \\
99 & $H$ & 9 & 1487999 & 1398493 & 1306910 & 1213214 & 1117398 & 1019395 & 919120 & 816502 \\
99 & $H$ & 17 & 711376 & 603581 & 493025 & 379206 & 261583 & 139139 &  &  \\
100 & $V$ & 1 & 3277614 & 3186145 & 3089181 & 2989111 & 2887444 & 2782190 & 2642052 & 2505457 \\
100 & $V$ & 9 & 2371294 & 2234072 & 2093674 & 1949911 & 1802625 & 1651502 & 1496150 & 1336199 \\
100 & $V$ & 17 & 1171127 & 1000382 & 823264 & 638430 & 444460 & 238773 &  &  \\
100 & $H$ & 1 & 1843256 & 1828935 & 1810903 & 1789877 & 1766407 & 1737094 & 1662092 & 1575579 \\
100 & $H$ & 9 & 1488137 & 1398640 & 1307062 & 1213365 & 1117541 & 1019529 & 919254 & 816661 \\
100 & $H$ & 17 & 711561 & 603702 & 493009 & 379411 & 261753 & 139226 &  &  \\
101 & $V$ & 1 & 3278913 & 3187627 & 3090374 & 2989351 & 2886871 & 2780985 & 2641426 & 2506242 \\
101 & $V$ & 9 & 2371906 & 2234539 & 2094017 & 1950147 & 1802767 & 1651569 & 1496167 & 1336210 \\
101 & $V$ & 17 & 1171169 & 1000425 & 823251 & 638610 & 444817 & 192744 &  &  \\
101 & $H$ & 1 & 1845160 & 1830935 & 1812840 & 1791498 & 1767720 & 1738130 & 1663128 & 1576839 \\
101 & $H$ & 9 & 1489285 & 1399683 & 1308012 & 1214236 & 1118347 & 1020281 & 919947 & 817274 \\
101 & $H$ & 17 & 712090 & 604228 & 493606 & 379778 & 262105 & 114276 &  &  \\
102 & $V$ & 1 & 3286186 & 3195500 & 3098116 & 2995385 & 2890986 & 2783925 & 2644451 & 2509687 \\
102 & $V$ & 9 & 2374906 & 2237148 & 2096282 & 1952109 & 1804464 & 1653034 & 1497429 & 1337288 \\
102 & $V$ & 17 & 1172086 & 1001212 & 823917 & 639345 & 445652 & 109120 &  &  \\
102 & $H$ & 1 & 1848990 & 1835048 & 1816965 & 1795032 & 1770549 & 1740495 & 1665397 & 1579118 \\
102 & $H$ & 9 & 1491384 & 1401609 & 1309768 & 1215821 & 1119763 & 1021527 & 921032 & 818221 \\
102 & $H$ & 17 & 712926 & 604965 & 494262 & 380288 & 262731 & 66701 &  &  \\
103 & $V$ & 1 & 3293236 & 3203050 & 3105953 & 3001752 & 2894935 & 2786781 & 2647541 & 2513082 \\
103 & $V$ & 9 & 2377870 & 2239733 & 2098528 & 1954048 & 1806125 & 1654440 & 1498608 & 1338274 \\
103 & $V$ & 17 & 1172921 & 1001939 & 824585 & 639917 & 446507 & 33105 &  &  \\
103 & $H$ & 1 & 1852903 & 1839116 & 1821123 & 1798667 & 1773271 & 1742743 & 1667522 & 1581181 \\
103 & $H$ & 9 & 1493239 & 1403274 & 1311262 & 1217164 & 1120974 & 1022625 & 922033 & 819128 \\
103 & $H$ & 17 & 713741 & 605675 & 494800 & 380923 & 263336 & 20812 &  &  \\
104 & $V$ & 1 & 3301845 & 3215544 & 3119748 & 3013477 & 2903082 & 2790821 & 2651961 & 2517927 \\
104 & $V$ & 9 & 2382262 & 2243721 & 2102105 & 1957196 & 1808814 & 1656632 & 1500323 & 1339572 \\
104 & $V$ & 17 & 1173846 & 1002397 & 824047 & 637286 & 354862 & 26 &  &  \\
104 & $H$ & 1 & 1860470 & 1847457 & 1829287 & 1805249 & 1777788 & 1745037 & 1669332 & 1582909 \\
104 & $H$ & 9 & 1494860 & 1404949 & 1313108 & 1219264 & 1123337 & 1025155 & 924504 & 821168 \\
104 & $H$ & 17 & 714899 & 605696 & 494042 & 380727 & 215610 & 16 &  &  \\
105 & $V$ & 1 & 3305674 & 3222663 & 3128363 & 3021386 & 2909165 & 2793419 & 2654810 & 2521449 \\
105 & $V$ & 9 & 2385873 & 2247458 & 2105937 & 1961043 & 1812530 & 1660011 & 1503117 & 1341552 \\
105 & $V$ & 17 & 1174904 & 1002794 & 824568 & 639176 & 233747 & 17 &  &  \\
105 & $H$ & 1 & 1869478 & 1856410 & 1837861 & 1812903 & 1784041 & 1749336 & 1672410 & 1585283 \\
105 & $H$ & 9 & 1496515 & 1406011 & 1313707 & 1219569 & 1123555 & 1025521 & 925285 & 822576 \\
105 & $H$ & 17 & 716898 & 607656 & 494401 & 376963 & 147786 & 10 &  &  \\
106 & $V$ & 1 & 3305040 & 3220402 & 3126540 & 3022413 & 2912299 & 2797281 & 2659134 & 2525051 \\
106 & $V$ & 9 & 2389049 & 2250325 & 2108562 & 1963440 & 1814687 & 1661894 & 1504660 & 1342710 \\
106 & $V$ & 17 & 1175771 & 1003770 & 826365 & 598711 & 207458 & 30 &  &  \\
106 & $H$ & 1 & 1871100 & 1858372 & 1840034 & 1815168 & 1786067 & 1750630 & 1673192 & 1585509 \\
106 & $H$ & 9 & 1496418 & 1405694 & 1313280 & 1219180 & 1123408 & 1025894 & 926514 & 825005 \\
106 & $H$ & 17 & 720746 & 612704 & 500086 & 360911 & 134369 & 19 &  &  \\
107 & $V$ & 1 & 3317289 & 3230448 & 3135747 & 3032223 & 2922084 & 2805742 & 2666651 & 2530128 \\
107 & $V$ & 9 & 2392202 & 2251984 & 2108893 & 1962708 & 1813262 & 1660257 & 1503361 & 1342246 \\
107 & $V$ & 17 & 1176331 & 1004800 & 826655 & 510488 & 200674 & 15 &  &  \\
107 & $H$ & 1 & 1870213 & 1857257 & 1839670 & 1816850 & 1789713 & 1755676 & 1679147 & 1591578 \\
107 & $H$ & 9 & 1502646 & 1412031 & 1319492 & 1224933 & 1128265 & 1029321 & 927898 & 823857 \\
107 & $H$ & 17 & 717099 & 607778 & 496187 & 317902 & 129421 & 10 &  &  \\
108 & $V$ & 1 & 3317835 & 3233830 & 3140528 & 3036922 & 2927044 & 2810511 & 2673304 & 2535349 \\
108 & $V$ & 9 & 2396264 & 2256145 & 2113129 & 1966895 & 1817180 & 1663593 & 1505752 & 1343374 \\
108 & $V$ & 17 & 1176109 & 1003682 & 825572 & 396477 & 203966 & 18 &  &  \\
108 & $H$ & 1 & 1878408 & 1865600 & 1847459 & 1823222 & 1794547 & 1758836 & 1681365 & 1592093 \\
108 & $H$ & 9 & 1501735 & 1410472 & 1317513 & 1222827 & 1126389 & 1028086 & 927755 & 825142 \\
108 & $H$ & 17 & 719742 & 610890 & 498139 & 257933 & 129609 & 11 &  &  \\
\end{longtable}}
\end{lemma}
\begin{proof}
For each vector the three rows start at bins $1$, $9$ and $17$. Their lengths are $8$, $8$ and $6$, so the indicated entries determine every bin exactly once.
\end{proof}

\subsection{Cofactor weights for restrictions 109 to 126}

The vectors for restrictions 109 through 126 complete the data for the one-mark comparison.

\begin{lemma}[Cofactor weights for restrictions 109 to 126]
For every index in this range the following two integer vectors specify the $22$ bin weights of the cofactor comparison in Lemma~\ref{lem:her_cofactor_prices}. For each index $j$ the eight columns below give consecutive coefficients starting at the indicated bin. Read each vector from bin $1$ through bin $22$.
{\scriptsize\setlength{\tabcolsep}{2.8pt}
\begin{longtable}{rrr|rrrrrrrr}
$j$ & vector & first bin & $+0$ & $+1$ & $+2$ & $+3$ & $+4$ & $+5$ & $+6$ & $+7$ \\ \hline\endfirsthead
$j$ & vector & first bin & $+0$ & $+1$ & $+2$ & $+3$ & $+4$ & $+5$ & $+6$ & $+7$ \\ \hline\endhead
109 & $V$ & 1 & 3323422 & 3238920 & 3145375 & 3041807 & 2932013 & 2815473 & 2679326 & 2540397 \\
109 & $V$ & 9 & 2399750 & 2257864 & 2113931 & 1967062 & 1816906 & 1663125 & 1505396 & 1343448 \\
109 & $V$ & 17 & 1176826 & 1004909 & 738419 & 391032 & 200282 & 154 &  &  \\
109 & $H$ & 1 & 1879288 & 1866448 & 1848667 & 1825294 & 1797643 & 1762863 & 1686211 & 1597214 \\
109 & $H$ & 9 & 1506732 & 1415103 & 1322032 & 1227154 & 1130318 & 1031340 & 929981 & 825986 \\
109 & $H$ & 17 & 719039 & 609042 & 457345 & 255544 & 128982 & 97 &  &  \\
110 & $V$ & 1 & 3327562 & 3240544 & 3146426 & 3044418 & 2936012 & 2820753 & 2685647 & 2545772 \\
110 & $V$ & 9 & 2404009 & 2260719 & 2115843 & 1968528 & 1818090 & 1664197 & 1506462 & 1344498 \\
110 & $V$ & 17 & 1177706 & 1005406 & 668533 & 392974 & 200388 & 87 &  &  \\
110 & $H$ & 1 & 1877709 & 1864825 & 1847633 & 1825643 & 1799427 & 1765942 & 1690083 & 1601211 \\
110 & $H$ & 9 & 1510604 & 1418508 & 1324963 & 1229621 & 1132190 & 1032545 & 930570 & 826235 \\
110 & $H$ & 17 & 719532 & 610517 & 423239 & 256167 & 129752 & 56 &  &  \\
111 & $V$ & 1 & 3333028 & 3241012 & 3143972 & 3043257 & 2940817 & 2812950 & 2661421 & 2513827 \\
111 & $V$ & 9 & 2378301 & 2240115 & 2098659 & 1953740 & 1805188 & 1652672 & 1495780 & 1334097 \\
111 & $V$ & 17 & 1167031 & 994005 & 814451 & 627361 & 431760 & 224175 &  &  \\
111 & $H$ & 1 & 1889954 & 1874672 & 1855700 & 1833539 & 1808926 & 1750567 & 1662951 & 1574107 \\
111 & $H$ & 9 & 1486319 & 1396559 & 1304689 & 1210663 & 1114459 & 1015994 & 915169 & 811916 \\
111 & $H$ & 17 & 706064 & 597408 & 485844 & 371243 & 253199 & 130250 &  &  \\
112 & $V$ & 1 & 3330041 & 3238258 & 3141027 & 3040485 & 2938194 & 2810339 & 2658747 & 2512558 \\
112 & $V$ & 9 & 2377350 & 2239195 & 2097770 & 1952881 & 1804356 & 1651872 & 1495023 & 1333425 \\
112 & $V$ & 17 & 1166500 & 993607 & 814154 & 627303 & 431483 & 224135 &  &  \\
112 & $H$ & 1 & 1889683 & 1874325 & 1855355 & 1833395 & 1808940 & 1750608 & 1662916 & 1574308 \\
112 & $H$ & 9 & 1486535 & 1396716 & 1304786 & 1210709 & 1114476 & 1016009 & 915205 & 811967 \\
112 & $H$ & 17 & 706104 & 597491 & 486045 & 371370 & 253184 & 130240 &  &  \\
113 & $V$ & 1 & 3326230 & 3234402 & 3137120 & 3036527 & 2934179 & 2806285 & 2654676 & 2510864 \\
113 & $V$ & 9 & 2375902 & 2237802 & 2096440 & 1951622 & 1803180 & 1650788 & 1494042 & 1332560 \\
113 & $V$ & 17 & 1165767 & 993024 & 813677 & 626930 & 431336 & 224137 &  &  \\
113 & $H$ & 1 & 1889487 & 1874114 & 1855122 & 1833134 & 1808646 & 1750273 & 1662534 & 1574416 \\
113 & $H$ & 9 & 1486690 & 1396871 & 1304938 & 1210856 & 1114614 & 1016139 & 915331 & 812100 \\
113 & $H$ & 17 & 706250 & 597635 & 486236 & 371598 & 253325 & 130357 &  &  \\
114 & $V$ & 1 & 3322256 & 3230707 & 3133483 & 3032696 & 2930155 & 2802183 & 2650662 & 2509330 \\
114 & $V$ & 9 & 2374408 & 2236353 & 2095048 & 1950301 & 1801950 & 1649670 & 1493050 & 1331686 \\
114 & $V$ & 17 & 1164988 & 992364 & 813202 & 626437 & 431159 & 224264 &  &  \\
114 & $H$ & 1 & 1889372 & 1874090 & 1855058 & 1832888 & 1808241 & 1749793 & 1662055 & 1574487 \\
114 & $H$ & 9 & 1486802 & 1397027 & 1305138 & 1211086 & 1114852 & 1016356 & 915504 & 812240 \\
114 & $H$ & 17 & 706401 & 597747 & 486166 & 371607 & 253513 & 130586 &  &  \\
115 & $V$ & 1 & 3319682 & 3228160 & 3130919 & 3030072 & 2927466 & 2799460 & 2648149 & 2508325 \\
115 & $V$ & 9 & 2373435 & 2235415 & 2094147 & 1949443 & 1801142 & 1648921 & 1492376 & 1331100 \\
115 & $V$ & 17 & 1164499 & 991951 & 812839 & 626168 & 430969 & 224259 &  &  \\
115 & $H$ & 1 & 1889255 & 1873980 & 1854928 & 1832705 & 1808006 & 1749518 & 1661795 & 1574544 \\
115 & $H$ & 9 & 1486867 & 1397105 & 1305228 & 1211190 & 1114968 & 1016475 & 915618 & 812337 \\
115 & $H$ & 17 & 706485 & 597854 & 486319 & 371724 & 253534 & 130666 &  &  \\
116 & $V$ & 1 & 3317069 & 3225570 & 3128312 & 3027406 & 2924740 & 2796706 & 2645738 & 2507309 \\
116 & $V$ & 9 & 2372457 & 2234480 & 2093258 & 1948605 & 1800357 & 1648198 & 1491720 & 1330519 \\
116 & $V$ & 17 & 1163996 & 991520 & 812496 & 625916 & 430791 & 224245 &  &  \\
116 & $H$ & 1 & 1889160 & 1873894 & 1854820 & 1832542 & 1807786 & 1749252 & 1661563 & 1574596 \\
116 & $H$ & 9 & 1486921 & 1397162 & 1305291 & 1211259 & 1115042 & 1016556 & 915702 & 812428 \\
116 & $H$ & 17 & 706594 & 597994 & 486446 & 371823 & 253567 & 130728 &  &  \\
117 & $V$ & 1 & 3313371 & 3221545 & 3124135 & 3023269 & 2920641 & 2792590 & 2642351 & 2505786 \\
117 & $V$ & 9 & 2371002 & 2233096 & 2091950 & 1947373 & 1799202 & 1647117 & 1490714 & 1329607 \\
117 & $V$ & 17 & 1163226 & 990938 & 812083 & 625741 & 430616 & 223969 &  &  \\
117 & $H$ & 1 & 1888956 & 1873590 & 1854509 & 1832328 & 1807635 & 1749076 & 1661459 & 1574837 \\
117 & $H$ & 9 & 1487119 & 1397309 & 1305385 & 1211307 & 1115063 & 1016577 & 915757 & 812535 \\
117 & $H$ & 17 & 706733 & 598131 & 486611 & 371924 & 253685 & 130676 &  &  \\
118 & $V$ & 1 & 3319114 & 3227738 & 3130004 & 3027488 & 2923227 & 2794214 & 2644368 & 2508828 \\
118 & $V$ & 9 & 2373626 & 2235364 & 2093915 & 1949076 & 1800676 & 1648385 & 1491803 & 1330543 \\
118 & $V$ & 17 & 1164061 & 991732 & 812815 & 626418 & 431295 & 135727 &  &  \\
118 & $H$ & 1 & 1892855 & 1877658 & 1858470 & 1835686 & 1810352 & 1751381 & 1663681 & 1577147 \\
118 & $H$ & 9 & 1489219 & 1399219 & 1307122 & 1212888 & 1116507 & 1017907 & 917000 & 813708 \\
118 & $H$ & 17 & 707826 & 599099 & 487430 & 372661 & 254175 & 81756 &  &  \\
119 & $V$ & 1 & 3326083 & 3235267 & 3137649 & 3033628 & 2927224 & 2797256 & 2647618 & 2512396 \\
119 & $V$ & 9 & 2376717 & 2238041 & 2096229 & 1951080 & 1802418 & 1649914 & 1493157 & 1331749 \\
119 & $V$ & 17 & 1165116 & 992629 & 813606 & 627175 & 432228 & 56074 &  &  \\
119 & $H$ & 1 & 1896520 & 1881559 & 1862430 & 1839100 & 1812973 & 1753657 & 1665928 & 1579396 \\
119 & $H$ & 9 & 1491300 & 1401140 & 1308885 & 1214489 & 1117934 & 1019148 & 918051 & 814595 \\
119 & $H$ & 17 & 708626 & 599903 & 488144 & 373269 & 254978 & 34778 &  &  \\
120 & $V$ & 1 & 3323683 & 3236890 & 3140679 & 3034564 & 2926018 & 2795829 & 2647769 & 2513712 \\
120 & $V$ & 9 & 2378520 & 2240341 & 2098949 & 1954063 & 1805437 & 1652667 & 1495351 & 1333171 \\
120 & $V$ & 17 & 1165726 & 992705 & 813554 & 627025 & 432597 & 143 &  &  \\
120 & $H$ & 1 & 1902584 & 1888528 & 1868947 & 1843281 & 1814912 & 1754188 & 1665971 & 1579190 \\
120 & $H$ & 9 & 1490939 & 1400875 & 1308960 & 1215169 & 1119486 & 1021811 & 921980 & 819729 \\
120 & $H$ & 17 & 714506 & 605483 & 491986 & 374530 & 254461 & 85 &  &  \\
121 & $V$ & 1 & 3332710 & 3248226 & 3153282 & 3046841 & 2935877 & 2802604 & 2654985 & 2521205 \\
121 & $V$ & 9 & 2385567 & 2247035 & 2105326 & 1960109 & 1811070 & 1657721 & 1499552 & 1336118 \\
121 & $V$ & 17 & 1166915 & 991709 & 810354 & 621355 & 300952 & 14 &  &  \\
121 & $H$ & 1 & 1919153 & 1905584 & 1885943 & 1859181 & 1828777 & 1765709 & 1676036 & 1588036 \\
121 & $H$ & 9 & 1498443 & 1407088 & 1313927 & 1218979 & 1122279 & 1023812 & 923565 & 821451 \\
121 & $H$ & 17 & 717083 & 609524 & 497434 & 381563 & 184688 & 8 &  &  \\
122 & $V$ & 1 & 3344555 & 3259864 & 3165309 & 3059799 & 2948021 & 2811357 & 2662715 & 2527911 \\
122 & $V$ & 9 & 2390642 & 2250474 & 2107170 & 1960475 & 1810172 & 1655914 & 1497373 & 1334314 \\
122 & $V$ & 17 & 1166395 & 993192 & 813826 & 627506 & 190589 & 1051 &  &  \\
122 & $H$ & 1 & 1917240 & 1902761 & 1882960 & 1857165 & 1827158 & 1763635 & 1674000 & 1586210 \\
122 & $H$ & 9 & 1496700 & 1405434 & 1312367 & 1217479 & 1120736 & 1021992 & 921036 & 817549 \\
122 & $H$ & 17 & 711009 & 600915 & 487243 & 369544 & 122368 & 653 &  &  \\
123 & $V$ & 1 & 3337405 & 3251912 & 3157831 & 3054311 & 2944696 & 2809540 & 2662084 & 2526769 \\
123 & $V$ & 9 & 2389826 & 2250309 & 2107786 & 1961953 & 1812560 & 1659228 & 1501566 & 1339282 \\
123 & $V$ & 17 & 1172010 & 999374 & 820626 & 548592 & 197379 & 286 &  &  \\
123 & $H$ & 1 & 1914797 & 1900719 & 1881392 & 1856132 & 1826679 & 1763621 & 1674235 & 1586183 \\
123 & $H$ & 9 & 1496798 & 1405778 & 1312993 & 1218422 & 1122047 & 1023764 & 923412 & 820743 \\
123 & $H$ & 17 & 715275 & 606418 & 493993 & 335082 & 126808 & 167 &  &  \\
124 & $V$ & 1 & 3342376 & 3257852 & 3164035 & 3059974 & 2949895 & 2814222 & 2667250 & 2530418 \\
124 & $V$ & 9 & 2392343 & 2252275 & 2109233 & 1962921 & 1813093 & 1659369 & 1501365 & 1338771 \\
124 & $V$ & 17 & 1171158 & 998050 & 818704 & 462985 & 194775 & 97 &  &  \\
124 & $H$ & 1 & 1917157 & 1902832 & 1883413 & 1858312 & 1829005 & 1765944 & 1676591 & 1587945 \\
124 & $H$ & 9 & 1498124 & 1406916 & 1313932 & 1219138 & 1122504 & 1023899 & 923162 & 820069 \\
124 & $H$ & 17 & 714215 & 605185 & 492785 & 294241 & 124220 & 60 &  &  \\
125 & $V$ & 1 & 3350045 & 3267836 & 3174932 & 3070308 & 2959833 & 2824071 & 2678779 & 2539988 \\
125 & $V$ & 9 & 2399697 & 2258359 & 2114510 & 1967391 & 1816653 & 1661839 & 1502502 & 1338294 \\
125 & $V$ & 17 & 1168854 & 994005 & 772016 & 381270 & 188621 & 138 &  &  \\
125 & $H$ & 1 & 1929730 & 1915230 & 1895199 & 1869058 & 1838541 & 1774180 & 1683945 & 1593420 \\
125 & $H$ & 9 & 1501573 & 1408832 & 1314621 & 1218765 & 1121269 & 1022063 & 921085 & 818162 \\
125 & $H$ & 17 & 712792 & 604170 & 470822 & 248071 & 123507 & 83 &  &  \\
126 & $V$ & 1 & 3348576 & 3267583 & 3175367 & 3070812 & 2960457 & 2825695 & 2682655 & 2543851 \\
126 & $V$ & 9 & 2402939 & 2260737 & 2116812 & 1970005 & 1819612 & 1665138 & 1506080 & 1342010 \\
126 & $V$ & 17 & 1172470 & 997194 & 691012 & 389479 & 192981 & 1670 &  &  \\
126 & $H$ & 1 & 1936371 & 1922359 & 1902538 & 1876083 & 1845176 & 1780567 & 1690430 & 1599564 \\
126 & $H$ & 9 & 1507004 & 1413346 & 1318532 & 1222217 & 1124245 & 1024555 & 923131 & 819884 \\
126 & $H$ & 17 & 714441 & 606127 & 429430 & 244855 & 126950 & 644 &  &  \\
\end{longtable}}
\end{lemma}
\begin{proof}
For each vector the three rows start at bins $1$, $9$ and $17$. Their lengths are $8$, $8$ and $6$, so the indicated entries determine every bin exactly once.
\end{proof}

\subsection{A common witness for the forward prices}

One choice of rational weights bounds the forward prices while keeping the ordinary and marked costs on their assigned supports.

\begin{lemma}[A common witness for the forward prices]
The common rational witness below gives the stated bounds on the forward prices with the ordinary and marked exterior costs taken on their assigned supports.
\end{lemma}
\begin{proof}
\label{her:forward:price}
For the restrictions denoted by $F$ in the price table, define
$a:=0.4322$, $L:=1-a$, $\lambda:=1-2a$, $\zeta:=0.2021$,
$Y:=0.275875$ and $s:=0.215$. Define $z:=0.49999-y_0$, where $y_0$
is the sharp-minorant endpoint of the inner prefix. The twelve
entries have $z>s$. We prove that their squared mixed price is at
most $1.694z$ on their respective forward regions.

Write $f$ for an inner test of unit harmonic norm. Let $C$ mark
the following disjoint products. For a semiprime its smaller prime
exponent lies in $[l,r]=[a+10^{-5},\allowbreak 0.5-10^{-5}]$.
For three primes, one has exponent $t$ in $[l,r]$ or $[1-r,\allowbreak 1-l]$;
the other two have exponents $u\le v=1-t-u$ and $u\ge0.15$.
The marked $t$ is the unique largest exponent since
$1-l-0.15<l$. The singleton or its complement provides the
bilinear group. These events are disjoint from primes, from the
remaining pure triples (which have largest exponent below $a$),
and from stopped small-pair triples (which have largest exponent
above $L$). The positive inner evaluation and zero mixed evaluation
on the forward region follow by applying the bilinear estimate to
these prime boxes. Let $c$ be the normalized inner augmented
square on $C$. We use $c>0.55$.

Here is a rational lower sum for $c$. Write
$[w]_k=10^{-k}\lfloor10^kw\rfloor$. For semiprimes divide $[l,r]$
into 64 equal intervals $[p,P]$. The sum of
$[(P-p)/(P(1-p))]_{16}$ is at least $0.2722194530680403$.
For each of the two triple intervals divide the $t$-interval into
24 equal parts $[p,P]$. Divide $[0.15,\allowbreak (1-P)/2]$ into 24 equal
parts $[u,U]$. Define $v:=1-P-U$, $V:=1-p-u$ and
$b:=1-(1-u/0.248)_+-(1-v/0.248)_+$. The sum of
\[
 [(P-p)(U-u)\max\{27,(PUV)^{-1}\}(b_+)^2]_{16}
\]
over these rectangles is at least $0.2823386686625995$.
Indeed, $tuv$ on the rectangle is at most $PUV$ and at most
$1/27$ by the arithmetic--geometric mean inequality. Each prime
exceeds $x^{0.15}$, so a divisor below $x^{0.248}$ contains at
most one of them. The ordinary augmentation formula in Eq.~\eqref{eq:rough_augmentation_multiplier} at
radius $s\le0.248$ gives multiplier at least $b+o(1)$. These two
sums suffice for the claimed lower bound.

Let $\mu$ be the mean of the remaining pure-triple weight on the
inner test, $P_2$ its second moment, $N_2$ the second-moment
ceiling for the two narrow families, and $B_2$ the second-moment
ceiling for the five-prime family with all pairs below $a$. The
pure triples have weight two on their ordered simplex. We use
\[
 \mu\ge0.311788,\qquad P_2\le0.62360,\qquad
 N_2\le0.122021,\qquad B_2\le0.01783 .
\]
For these conventions define $J(b)$ as the integral of
$1/[t u(1-t-u)]$ over
$b\le t\le a$, $\max(b,L-t)\le u\le\min(t,\allowbreak (1-t)/2)$.
This domain counts both orderings of the two explicit primes where
they occur. The directly evaluated pure-triple region has mass
$G$, twice the integral of the same density over
$\zeta\le t\le0.2431$,
$\max(t,L-t)\le u\le\min((1-t)/2,t+\lambda-10^{-5})$.
Thus $\mu=J(\zeta)-G$, and $P_2=2\mu$. Here and below bounds for
these integrals can be obtained as follows. Split the outer
interval at all intersections of the endpoint lines. For a strip
with left and right vertical endpoints $(l_0,h_0),\allowbreak (l_1,h_1)$,
triangulate using the diagonal from the lower left to the upper
right. Subdivide each triangle into $32^2$ equal triangles by
its barycentric grid. On a subtriangle of area $A$, use $A$ times
the density at the centroid rounded down to $10^{-12}$ for the
lower sum, and $A/3$ times the sum of its three vertex values
rounded up to $10^{-12}$ for the upper sum. These are enclosures by
convexity. They give
\[
 0.354585972651<J(\zeta)<0.354596828001,\qquad
 0.042797450287<G<0.042797684350 .
\]
The narrow families have total multiplicity at most six, so
$N_2$ is bounded by six times the narrow mass bound in Eq.~\eqref{eq:stopped_pair_mass} with
$\Delta=a/2-\zeta$.

For the five-prime estimate write $U(b)$ for the integral on the
ordered five-prime simplex with largest pair at most $b$, including
the constant factor 24. Define $d_b:=5b-2$, $k:=(2,\allowbreak 4,\allowbreak 6,\allowbreak 3)$ and
$V_b:=d_b^4/(5\cdot4!\prod k_i)$. Using the four adjacent gaps
gives a simplex of volume $V_b$ and vertices $v_0=(1/5)^5$ and
$v_i=(w,\ldots,w,w+g,\ldots,w+g)$ with $i$ copies of $w$,
$g=d_b/k_i$ and $w=(1-(5-i)g)/5$. By convexity,
\[
 U(b)\le\frac{24V_b}{5}\sum_{i=0}^4\frac{1}{\prod_{j=1}^5v_{i,j}} .
\]
This gives $U(a)<0.00300065$ and $U(0.4015)<0.000000013734$.
For $k$ of the five prime exponents below $\zeta$ the multiplicity
ceilings are $(0,\allowbreak 0,\allowbreak 3,\allowbreak 10,\allowbreak 18,\allowbreak 24)$ for $k=0,\ldots,\allowbreak 5$: the forward
assignments choose four indices $i_1<i_2<i_3<i_4$ including the
least prime, with $i_3\le k$. The reversed assignments choose
three different indices with $i_3<i_2\le k$ and $i_3<i_4$.
Define $D:=3\zeta-L$. The ordinary masses with at least four or with
five small primes are respectively at most
\begin{equation}
 A_4=\frac{D^4}{432(\zeta-D)(\zeta-D/2)(\zeta-D/3)^2(1/5)},
 \qquad A_5=\frac{(5\zeta-1)^4}{4!5!(1-4\zeta)^5}.\label{eq:small_prime_mass_bounds}
\end{equation}
For four small primes define $e_i:=\zeta-u_i$. The first three
deficits have sum below $D$, since the other pair has sum below
$a$. Their ordered gaps, with last gap $e_4$, have weights
$1,\allowbreak 2,\allowbreak 3,\allowbreak 3$ in this sum. This gives volume at most $D^4/432$ and
the lower bounds in Eq.~\eqref{eq:small_prime_mass_bounds} for the five denominator factors.
With five small primes, order the deficits of total $5\zeta-1$.
On the core with largest pair below $0.4015$ apply the positive
inner-square bound with maximal multiplicity 24. On its complement
the largest pair gives the separate inner bilinear evaluation.
Consequently
\[
 B_2\le 100 U(a)/24+224A_4+252A_5+24U(0.4015)<0.01783 .
\]

On a pure triple at most one prime lies below $x^s$, since
$2s+a<1$. Dividing by the Selberg multiplier on these primes
increases $P_2$ by at most $0.004084$. To reproduce this bound,
divide $[\zeta,s]$ into eight equal intervals $[u,v]$ and sum
$2(J^+(u)-J^-(v))((s/u)^2-1)$, using the triangle quadrature
above. Enlarging to the full pure simplex in this surcharge is
permitted by positivity. On the narrow support the multiplier
is at least $1-3(1-\zeta/s)=0.82$. On the ordered five-prime
simplex it is at least $0.52124$, by minimizing
$1-\sum_j(1-v_{i,j}/s)_+$ over the five vertices above at $b=a$.
The divided inner vector therefore has second-moment ceiling
\[
 V=0.62360+0.004084+0.122021/(0.82)^2+0.01783/(0.52124)^2 .
\]

The remaining mixed terms have combined coefficient
$O\le0.006072$ before conversion to the exterior norm. For
clarity the five individual Cauchy ceilings, in the order reversed
four, unusual five with one or two large primes, six and seven,
are $0.004103768$, $0.000196807$, $0.000246004$,
$0.000028978$, $0.000000457$. Their weights in $O$ are
$1,\allowbreak 3,\allowbreak 5,\allowbreak 5,\allowbreak 9/2$. For the reversed four-prime term subdivide
$[0,a-3\lambda]$ into 128 equal intervals $[u,v]$. Define
$g:=1-3\lambda-v$ and $e:=(v^3-u^3)/(18\lambda^2(\lambda+u))$.
The two squared masses are bounded by $\sum e/g$ and
$\sum e/(\min(\lambda,g/2-Y)-0.0001)$: the three ordered
small-prime gaps have total excess between $u$ and $v$ and two
label assignments. For the two unusual five-prime terms mark
three small primes, with total exponent below $a$. The elementary
kernel of the two-labelled family is
$2(7a-3)^3/[36\lambda^3\binom m3(\min(\lambda,L/2-Y)-0.0001)]$
for $m=4,\allowbreak 3$, respectively. Multiply by twice the corresponding
ordered-volume bound divided by its prime-product lower bound
above, then take the square root. For six and seven primes use
the $j=3$ choice of $K_k$ in Eq.~\eqref{eq:marked_outer_cost} and take $\sqrt{m_kK_k}$.
Multiplication by the indicated weights restores the forward and
reversed multiplicities.

Finally take $t=0.4735$ and combine the prime and exceptional
forms with coefficients $1-t$ and $t$ on the common inner vector.
Project off $(1-1_C)T_s f$. Its squared norm is at most $1/s-c$,
its mixed product with the outer vector vanishes, and the inner
scalar product with the divided vector is at least $1-t+t\mu$.
The residual squared norm is therefore at most
\[
 A=(1-t)^2+t^2 V-\frac{(1-t+t\cdot0.311788)^2}{1/s-0.55}.
\]
Each exterior band conversion costs at most $z/s$ in the squared
norm. The remaining coefficient costs $t\sqrt z\,O$ in the norm.
The full squared price is at most $z(\sqrt{A/s}+t O)^2<1.694z$.
The last inequality can be checked by squaring both positive
sides or rounding $\sqrt{A/s}$ upwards to $10^{-12}$.
For rows 15 through 26 the integers $10^6z$ are
\[
 228028,228297,228566,228794,229015,229285,229554,229794,
 230003,230273,230542,230794 .
\]
In each row $1.694z$ is smaller than the printed $F$ ceiling;
the smallest ratio of that ceiling to $z$ is greater than $1.69694$.
\end{proof}

\subsection{Balanced and extended forward prices}

We use the complementary mass of each restriction to evaluate the balanced and extended forward prices.

\begin{lemma}[Balanced and extended forward prices]
The balanced and extended forward restrictions have the upper prices obtained below from the complementary mass for each restriction.
\end{lemma}
\begin{proof}
Write $[t]_+=\max(t,\allowbreak 0)$ and $R(t)=10^{-18}\lceil10^{18}\sqrt{t}\rceil$ for $t\ge0$. The following composite inner lower bound $C(a)$ applies to either price. Define $p:=0.15$, $z_*:=0.248$, $A:=a+10^{-5}$ and $H:=0.5-10^{-5}$. Start with the semiprime contribution $4(H-A)$. For each of $[A,H]$ and $[1-H,\allowbreak 1-A]$ use 24 equal cells $[t,t']$. On each cell split $[p,\allowbreak (1-t')/2]$ into 24 equal cells $[u,u']$. Add
\[
 27(t'-t)(u'-u)(1-[1-u/z_*]_+-[1-(1-t'-u')/z_*]_+)^2.
\]
For four primes split $[p,\allowbreak 1/4]$ into 20 equal cells $[u,u']$. Split $[\max(u',A-u),\allowbreak (1-u')/3]$ into 20 equal cells $[v,v']$ and $[v',\allowbreak (1-u'-v')/2]$ into 20 equal cells $[w,w']$, omitting empty intervals. Add on each cell
\[
 256(u'-u)(v'-v)(w'-w)
 [1-\sum_{h\in(u,v,w,1-u'-v'-w')}[1-h/z_*]_+]_+^2 .
\]
The constants $4,\allowbreak 27,\allowbreak 256$ bound the reciprocal products from below by the arithmetic--geometric mean inequality. The lower endpoints in the multipliers bound the augmented conditional mean throughout the cell. The balanced squared price at inner radius $X$ is
\[
 B(X)=1-((0.49999-X)^{-1}-C(0.49))^{-1}.
\]

For the extended forward price take $a=0.4346$, $\zeta=0.1976$, $L=1-a$, $\lambda=1-2a$, $b=0.2021$, $Y=0.275875$, $s=0.209$. For a polygon in two prime exponents $h,k$, integrate $1/[hk(1-h-k)]$. Split at all intersections of the affine upper and lower limits. Triangulate each nonempty vertical trapezoid by its rising diagonal from the lower left to the upper right. Subdivide each triangle into $n^2$ equal barycentric triangles. By convexity the centroid value bounds each triangle mean below and the average of its three vertex values bounds it above. Round each evaluation down at centroids and up at vertices to multiples of $10^{-12}$ before multiplying by area. Denote by $T^\pm(t)$ the resulting bounds with $n=32$ on
\[
 t\le h\le a,\qquad \max(t,L-h)\le k\le\min(h,(1-h)/2).
\]
Denote by $P^\pm$ twice the bounds with $n=64$ on
\[
 b\le h\le0.23669,\qquad \max(h,L-h)\le k\le\min((1-h)/2,h+\lambda-10^{-5}).
\]
Define $l:=T^-(b)-P^+$ and $u:=T^+(b)-P^-$. These bounds charge the surviving pure triples on their signed multiplicity.

For a cutoff $c\in\{0.4015,a\}$ define $d_c:=5c-2$, $V_c:=d_c^4/(5\cdot24\cdot2\cdot4\cdot6\cdot3)$ and $k_j:=(2,\allowbreak 4,\allowbreak 6,\allowbreak 3)_j$, $1\le j\le4$. The ordered five-prime simplex has vertices $v_0=(1/5,\ldots,\allowbreak 1/5)$ and $v_j$ with $j$ coordinates equal to $(1-(5-j)d_c/k_j)/5$ and $5-j$ larger coordinates exceeding that value by $d_c/k_j$. For $F(v)=1/\prod_i v_i$ define
\[
 N(c):=24V_c\min\{\frac15\sum_{j=0}^4F(v_j),\quad
 \binom{28}{4}^{-1}\sum_{k_0+\cdots+k_4=24}\frac{\lceil10^{12}F(\sum_j k_jv_j/24)\rceil}{10^{12}}\}.
\]
The sum uses nonnegative integer compositions. Conditional on a uniform barycentric point, draw 24 vertices independently with its barycentric weights. Their average has that point as conditional mean; integrating the multinomial probabilities gives equal weight to each composition. Convexity proves the second upper bound, while the original vertex interpolation proves the first. With $D=3\zeta-L$, define
\[
 U_4:=\frac{D^4}{432(\zeta-D)(\zeta-D/2)(\zeta-D/3)^2/5},\qquad
 U_5:=\frac{[5\zeta-1]_+^4}{4!5!(1-4\zeta)^5}.
\]
The labeled first and second moments ($i=1,\allowbreak 2$) are bounded by
\[
 N_i=\min\{24^{i-1}N(a),\ 10^iN(a)/24+(18^i-10^i)U_4
       +(24^i-18^i)U_5+24^{i-1}N(0.4015)\}.
\]

For the reversed four-prime contribution define $(m_4(y,c),k_4(y,c))$ as follows. Partition $[0,c-3\lambda]$ into 128 equal intervals $[h,h']$. Define $g:=1-3\lambda-h'$, $v:=(h'^3-h^3)/(18\lambda^2(\lambda+h))$, $z:=\min(\lambda,g/2-y)-0.0001$. Sum $v/g$ and $v/z$, respectively. Write $(m_4,k_4)=(m_4(Y,a),k_4(Y,a))$ and $k'_4=k_4(0.26248,\allowbreak 0.4015)$.
For the two unusual five-prime configurations define $d:=7a-3$ and define
\[
 m_{51}:=\frac{2d^4}{12\cdot4!\cdot6\lambda^4(1-4a/3)},\qquad
 m_{52}:=\frac{2d^4}{6\cdot4!\cdot24\cdot4\lambda^5}.
\]
For each of these two cases use $n=4,\allowbreak 3$ respectively. Write $J(A,I,t)=2I/(A(\min(\lambda,\allowbreak (1-t)/2-Y)-0.0001))$, retaining positive denominators. For $j=1,\allowbreak 2,\allowbreak 3$ define $v:=(a-(3-j)\lambda)/j$ and $N:=n-j+1$. Take the minimum of
\[
 J(\binom{N}{k},\frac{(v/\lambda-1)^k}{k!},kv)\quad(1\le k\le N),\qquad
 J(\binom n3,\frac{d^3}{(3!)^2\lambda^3},a).
\]
Denote the two minima by $k_{51},k_{52}$. They correspond to marking $k$ of the $N$ available primes in $[\lambda,v]$ or three of the small primes of total exponent at most $a$. For the six- and seven-prime cases use the ordered volumes $V_i$ and marking costs $K_i$ above. Thus $m_6=\binom53 V_6/(2\lambda^6)$, $m_7=\binom63 V_7/\lambda^7$, and for $i=6,\allowbreak 7$,
\[
 k_i=\min_{j=1,2,3}\frac{\binom{i-1}{3}(a/(3\lambda)-1)^j}
 {\binom{n_i}{j}j!\,(\min(\lambda,(1-ja/3)/2-Y)-0.0001)},\qquad (n_6,n_7)=(3,5).
\]
Define $\alpha:=(3,\allowbreak 5,\allowbreak 5,\allowbreak 9/2)$ in the order $i=51,\allowbreak 52,\allowbreak 6,\allowbreak 7$, $\delta=a/2-\zeta$, and
\begin{align*}
 H_0&=\frac{\delta^2}{\zeta^2}(\frac1L+\frac{1/2-2\zeta}{\zeta^2})
       +\frac{2\delta^3}{3\zeta^3(L-a/2)},\\
 U&=T^+(\zeta)-T^-(b)+H_0+N_1+m_4+\sum_i\alpha_i m_i,\\
 J&=R((m_4+k'_4)k_4)+\sum_i\alpha_i R(m_i k_i).
\end{align*}
For the one-affected-prime surcharge split $[b,s]$ into eight equal intervals $[h,h']$ and define
\[
 H_1:=2\sum_{[h,h']}(T^+(h)-T^-(h'))((s/h)^2-1),\qquad
 w:=\min_{0\le j\le4}(1-\sum_i[1-(v_j)_i/s]_+)
\]
using the simplex for $c=a$. Define $n:=1-3[1-\zeta/s]_+$, $P:=1/s-C(a)$ and
\[
 M:=2u+H_1+6U/n^2+N_2/w^2,\qquad
 t:=\frac{1-(1-l)/P}{1+M-(1-l)^2/P},\qquad
 S:=(1-t)^2+t^2M-(1-t+tl)^2/P .
\]
The outward bounds above give $0<t<1$. For every extended forward test define $z:=0.49999-\max(0.26414,y)$, where $y$ is its lower endpoint for the upper band. Its squared price is
\[
 E(X)=(R(\max(1,z/s)S)+tR(z)J)^2 .
\]
The first term uses the projected marked square at radius $s$. The second uses the exterior norms for the exceptional configurations with the same mixing coefficient $t$. Before rounding the squared prices, $0.39311651034551<t<0.39311651034553$ and $0.43390365649632<S<0.43390365649635$.
\end{proof}

\subsection{Ordinary and lower-band five-prime costs}
\label{app:hereditary:marked-five-prices}

The five-prime contribution is needed both on the ordinary domain and on the lower band.

\begin{lemma}[Ordinary and lower-band five-prime costs]
The ordinary five-prime mass and the lower-band price are bounded by the simplex integrals and rational sums below, with lower-band price zero below cutoff $0.4$.
\end{lemma}
\begin{proof}
Write $Y_0=.275875$, $N=.49999$, $z_0=.229794$, $\zeta=.2092$,
$a_0=.4284$ and $c_0=.4015$. In the formulas below, $[t]_d$ rounds
upwards in units of $10^{-d}$, and
$s_d(t)=10^{-d}(1+\lfloor10^d\sqrt t\rfloor)$.
All sums preceding a square root are nonnegative.
The two columns of positive pair weights $w_{ij},v_{ij}$ are given below.
An omitted pair has weight zero in both columns. For a sorted quintuple
$\boldsymbol i=(i_1,\ldots,i_5)$ in $[-60,\allowbreak 39]^5$ take
\[
 1\le t=-\textstyle\sum i_j\le4,\qquad i_4+i_5\le29.
\]
Enumerating the first four indices in increasing order with repetition
and then the last through its legal interval gives $151349$ quintuples.
The ten pairs of positions have $\sum w_{ij}>0$ and $\sum v_{ij}\ge240000$
on each quintuple. Thus the second column covers the factor $24$ after
division by $10^4$. Multiple occurrences count separately.

\emph{Ordinary five-prime mean.}\enspace 
For $.4<c<.5$ define $d:=5c-2$ and $V:=d^4/(5\cdot24\cdot2\cdot4\cdot6\cdot3)$.
There are five vertices $p_0,\ldots,p_4$ in the simplex of ordered prime
exponents with two largest summing to at most $c$. The first is the vector
with all entries $1/5$. For $j=1,\ldots,\allowbreak 4$, write $h=d/k_j$ with
$(k_1,k_2,k_3,k_4)=(2,\allowbreak 4,\allowbreak 6,\allowbreak 3)$. Then $p_j$ has its first $j$ entries
equal to $s=(1-(5-j)h)/5$ and remaining entries $s+h$.
The gap coordinates of this ordered simplex show its volume is $V$.
For $P(p)=1/\prod_{\ell=1}^5p_\ell$ use
\begin{equation}
 M_5(c)=24V\min\{
  \frac15\sum_{j=0}^4P(p_j),\
  \binom{28}{4}^{-1}
  \sum_{\substack{n_0+\cdots+n_4=24\\ n_i\ge0}}
       [P(\sum n_jp_j/24)]_{12}
 \}.\label{eq:five_prime_simplex_bound}
\end{equation}
The first bound in Eq.~\eqref{eq:five_prime_simplex_bound} is the affine majorant of the convex function $P$ on
this simplex. For the second, draw 24 vertices with replacement at
fixed barycentric coordinates and use conditional Jensen. Uniform
integration of the barycentric coordinates makes the vector of counts
uniform on the displayed compositions.

\emph{Lower-band prices.}\enspace 
Set the price to zero for $c<.4$. Otherwise use
$\Delta_c=(c-.4)/480$. At a recorded pair $(i,j)$ and offsets
$u,v=0,\ldots,\allowbreak 15$ define
\[
\begin{gathered}
 p:=.2+(16i+u)\Delta_c,\quad q:=.2+(16j+v)\Delta_c,\quad d:=c-p-q,\\
 h:=\min(c,p+q+2\Delta_c),\qquad H:=(1-h+q/3-.0004)/2-Y_0 .
\end{gathered}
\]
Sum only over $d>0$. The enclosing squared price for cutoff $c$ is
$M_5(c)K(c)$ where
\[
 K(c)=\sum[
 \frac{(v_{ij}/10^4)\Delta_c^2}
 {pq(1+\mathbf1_{i=j})(1+\mathbf1_{d=\Delta_c})H}]_{18}.
\]
For the precise endpoint computation replace $2Y_0$ and $.0012$ in
$6H$ by their upward roundings on the grid $1/(480\cdot10^6)$.
The factors of two account for unordered equal bins and the cut
triangle in the last subcell. The residual core below $c_0$ in the
upper-band calculation uses $M_5(c_0)$ with the same two-dimensional
quadrature and weights $v_{ij}/10^4$. For that core, use
$h=\min(c_0,p+q+2\Delta_{c_0})$ and sort the areas
\[
 [\frac{(v_{ij}/10^4)\Delta_{c_0}^2}
 {pq(1+\mathbf1_{i=j})(1+\mathbf1_{d=\Delta_{c_0}})}]_{15}
\]
by the common intercept $I=\lfloor10^{15}((1-h)/2-.0001)\rfloor/10^{15}$.
For each intercept divide the total area by
$\min(.17268,I-.2758746934)$, round upward to $10^{-15}$, and sum.
Denote this kernel by $K_0$. Its norm contribution is
$C_0=s_{15}(z_0M_5(c_0)K_0)/6=76929039/10^{14}$.
\end{proof}

\subsection{Upper-band prices and the endpoint refinement}

We bound the upper band separately and refine the lower-band estimate at its last cutoff.

\begin{lemma}[Upper-band prices and the endpoint refinement]
The upper-band price has the stated bound at cutoff $c$, and the last lower-band price admits the indicated refinement at $c=0.41361$.
\end{lemma}
\begin{proof}
At cutoff $c$ define $\alpha:=(c-.4)/.0284$ and define
\[
 m_4:=\frac{(c-2\zeta)^3}{24\zeta^3(1-3c/2)},\qquad
 a_4:=\frac{(c/2-\zeta)^2}{2\zeta^2},\qquad
 J_4:=(1-c+\zeta/3-.0004)/2.
\]
The ordered four-prime simplex and the marked pair triangle have masses
at most $m_4$ and $a_4$ respectively. The four-prime cost is
$C_4=6s_{15}((N-Y_0)m_4a_4/(J_4-Y_0))$.
For the five-prime term define $p_s:=15000+71i_s$ and
$n:=\#\{s:p_s\ge 75000(.2+(\zeta-.2)/\alpha)\}$ on a quintuple above.
For an uncut cell define
\[
 W(t):=\frac1{24}\sum_{k=0}^{t-1}(-1)^k\binom{5}{k}(t-k)^4.
\]
When $i_4+i_5=29$ and $i_3<i_4$, take instead
\[
 W(t)=\sum_{k=0}^{\min(t,4)-1}(-1)^k\binom{3}{k}
       ((t-k)^2/4-(t-k)/3+1/8).
\]
These formulas follow by slicing the unit cube at sum $t$ and in the
second case restricting the last two coordinates to sum at most one.
In the other boundary cells use the full slice as an upper bound.
Let $n_b$ be the multiplicity of the integer $b$ in the quintuple. Define
\[
 Z:=\alpha^4\sum_{\boldsymbol i}[
 \frac{75000\cdot 71^4 W(t)(4-\binom n3)^2}
 {(\prod_b n_b!)\prod_{s=1}^5(p_s+71\mathbf1_{s>5-t})\,
       \sum_{r<s}w_{i_ri_s}}
 ]_{21}.
\]
The product of the coordinates is minimized on this slice by placing
the $t$ available whole units on the largest coordinates. Contracting
all five exponents toward their mean increases their product and
multiplies the four-dimensional volume by $\alpha^4$.
For the marked square use $\Delta=.0284\alpha/480$ in the preceding
pair quadrature, replacing $v_{ij}/10^4$ by $w_{ij}$.
For $\alpha=m/n$ in lowest terms replace $2Y_0$ and $.0012$ in
$6H$ by their upward roundings on the grid $1/(1200000n)$, and round
each summand upwards to units of $10^{-21}$. Denote the resulting sum by
$K_w$. Define $C_5:=s_{15}(Z(N-Y_0)K_w)+C_0$.
At the physical upper endpoint $Y$ in
Section~\ref{app:hereditary:mark-vectors} rescaled to exponent units define
\[
 R(J,Y):=s_{15}(\frac{(N-Y)(J-Y_0)}{(N-Y_0)(J-Y)}).
\]
Define $Y_{\min}:=.270196$ when the lower sharp endpoint is at least
$.270196$ and $Y_{\min}=.269196$ otherwise. The squared cost of the
marked restriction with triple cost $Q_3$ from
Section~\ref{app:hereditary:mark-vectors} is
\[
 (2Q_3+C_4R(J_4,Y)+6(C_5-C_0)R(.35,Y)
   +6C_0\max\{1,s_{15}((N-Y_{\min})/z_0)\})^2.
\]
Indeed the four-prime intercept is $J_4$ and the largest two-mark
intercept for the five-prime sum is at most $.35$. The latter follows by
taking the maximum of $(1-p-2q/3-.0004)/2$ over the lower pair-bin
endpoints at $\alpha=1$ and at the centre $.2$, and using linearity
in $\alpha$. Its value is $19573/56250$.
\emph{Refinement at $c=.41361$.}\enspace 
Use the smaller ordinary bound
$\kappa=.000093307088324062$ at this last lower-band cutoff. The
following integral reproduces it. In the first four coordinates define
$t_5:=-\sum_{j=1}^4 t_j$. Impose $t_j\ge-2$ for $j\le4$,
$\sum_{j\le4}t_j\le2$, $t_1\ge t_2\ge t_3\ge t_4$ and
\[
 t_1+t_2+t_3+2t_4\le0,\qquad
 t_1+t_2\le1,\qquad -t_2-t_3-t_4\le1 .
\]
Write $a=t_3+2t_4+1$, $b=t_2+2t_4+1$ and split
into the three cells $a\ge0$, $a\le0\le b$, $b\le0$. Compute the
vertices by solving all independent quadruples of boundary equations
and retaining the feasible solutions. Each cell is a four-simplex.
At its five vertices $p_0,\ldots,p_4$ include the fifth dependent
coordinate. Define $A_{ij}:=-12p_{j,i}$, $\epsilon:=.01361$,
$\theta:=5\epsilon/12$, $r:=\theta\max|A_{ij}|$, and let $V'$ be
its ordinary determinant volume. For barycentric coordinates $y_j$
expand, through degree 22 in $z$,
\[
 \prod_{i=1}^5(1-z\sum_{j=0}^4 A_{ij}y_j)^{-1}.
\]
For $|m|=n$ replace each monomial $y^m$ by
$24\prod m_j!/(n+4)!$ and then define $z:=\theta$.
If $J$ is the resulting value, the contribution of the simplex is
contained in
\[
 6\cdot5^5\epsilon^4 V'
 [J-\eta,J+\eta],\qquad
 \eta=(1-r)^{-5}-\sum_{n=0}^{22}\binom{n+4}{4}r^n .
\]
This is the power-series expansion of the five reciprocal factors at
exponents $.2+\epsilon t_i$. The factor six is the multiplicity of the ordered sharp-remainder integral.
Summing the three enclosures gives a lower endpoint above
$.000093307088324061$ and an upper endpoint below $\kappa$.
\end{proof}

\subsection{Physical complementary masses}

The portions omitted by each band restriction enter through their physical masses.

\begin{lemma}[Physical complementary masses]
The indicated lower- and upper-band complementary masses bound the contribution on the complement of each restriction.
\end{lemma}
\begin{proof}
For the lower band use $v=v_i$ and the constant kernel $\lambda=1$.
For the upper band use the small deletion bound
$v\le 68014532186504010882173663536\cdot10^{-36}$ for failures
of the low portion of the second retained group through $.042$, and the kernel
$\lambda(y)=1/(.49999-y)$. Apply the band integration of
Section~\ref{app:hereditary:physical} on each clipped physical interval
$(L,R)$. At a coarse band $[a,b)$ in index units write
\[
 l=\max(L,a\Delta),\quad r=\min(R,(b+36)\Delta,S'),\quad
 d=\min((b-a)\Delta,R-L).
\]
Discard intervals with $l\ge r$. Upper bound $\lambda$ on the band by
$\lambda_k=\lceil 10^{18}\lambda(r)\rceil/10^{18}$.
Let $m_k$ be the smaller of the upper mass of the failed predicates on the
coarse band and the upper total mass of its portion in $(L,R)$. Obtain
the latter from the cap differences on the fine mesh and the physical
radial fractions of Section~\ref{app:hereditary:physical}. Then form
\[
 N_1=\sum_k\lambda_k m_k,\quad
 D_1=\frac{\sum_k(S'-l_k)\lambda_k^2m_k+
                37(\sum_k\lambda_k\sqrt{d_km_k})^2}{\rho_*}.
\]
Let $D_m$ be the same adjoint bound with each $m_k$ further restricted
to possible retained offending fragments. The frame bound is
\[
 K=\min(\max_k\lambda_k\,L(L,R),\
 \frac{\max_k((S'-l_k)\lambda_k)+37\sum_k d_k\lambda_k}{\rho_*}),
\]
where $L(L,R)=\min\{(S'-L+37(R-L))/\rho_*,
L_0(\lfloor1000 L\rfloor/1000)\}$ and $L_0$ is the 400-interval
localized frame of the annular calculation.
For a deleted mass at most $v$ the projected exterior square is at most
\begin{equation}
 N_1+vK+2\min\{\sqrt{vD_1},\sqrt{vKN_1},
        \sqrt{\min(v,v_{\rm tiny})D_1}+\sqrt{vD_m}\}.\label{eq:projected_exterior_square}
\end{equation}
Here $v_{\rm tiny}$ is the deletion charge for the low portion of the
second retained group through $.042$, rounded upwards to units of $10^{-18}$.
The first term in Eq.~\eqref{eq:projected_exterior_square} is the native square. The second bounds the square of the
deleted part; the cross product uses Cauchy--Schwarz, optionally splitting
according to whether a visible fragment could witness the offending
root. These inequalities allow dependent masks on the same root.

For each marked mask the complete, weak and strong physical endpoints
are given in Section~\ref{her:finite-geometry}. Starting at the complete
endpoint, cut at the eligible weak and strong endpoints and at the outer
radius. On each strip take the smallest upper failed square among the
profiles still available on the whole strip. When none is available take
the entire native square. On each coarse band also form the maximum of
these upper bounds on failure over the strips it meets. Use the smallest
of the following three upper squared masses: the full remaining native
support with its projection charge, the coarse-band maxima with that
charge, and the sum of charges over the separate strips. For a tail row $(k,a)$ in such a profile at endpoint $Y$, a coarse
band of upper index $d$ has available small-mark mass at most
$u=\min(d+36,\lceil Y/\Delta\rceil)-\lfloor Y/\Delta-a\rfloor$
on failure. For $u\le0$ there is no failure. Otherwise minimize the
whole-stratum upper mass and each eligible positive tilted moment with
cut $j\ge k$ times $\exp(\lceil100\beta u/k\rceil/100)$.
Sum these upper masses over the failed rows and truncate by the
whole-stratum mass. The same
construction with unweighted strips from each genuine-prime endpoint to
the sharp upper endpoint supplies the lower-band complements.
These are the measures $r$ in Section~\ref{app:hereditary:price-assembly}.
\end{proof}

\subsection{Integer weights for the marked prime pairs}

For two marked primes, the integer weights specify how their contribution is distributed among the bins.

\begin{lemma}[Integer weights for the marked prime pairs]
The two integer lists for each marked prime-pair index, with the scales and continuum rule below, give the rational weights for its retained and exterior costs.
\end{lemma}
\begin{proof}
In each row $i$ is fixed and $j$ takes consecutive values starting at
$j_0$. The two lists in that row give $w_{ij}$ and $v_{ij}$ respectively.
All other pairs have both weights zero.
{\scriptsize\setlength{\tabcolsep}{2.5pt}
\begin{longtable}{rrll}
$i$&$j_0$& $w_{ij}$ & $v_{ij}$ \\ \hline\endfirsthead
$i$&$j_0$& $w_{ij}$ & $v_{ij}$ \\ \hline\endhead
-30&-1&7&292 \\
-30&1&7,7,7&17,2557,2198 \\
-29&-3&7,7,7&122,565,513 \\
-29&1&7,7,7,7,7&1097,4979,4433,2103,1907 \\
-28&-5&7,7,7,7&135,235,393,406 \\
-28&1&7,7,7,7,7,7&4062,7665,6871,4428,4033,2055 \\
-28&13&7&1 \\
-28&16&7,7,7&4,12,17 \\
-27&-6&7,7,7,7,7&1252,1100,823,559,192 \\
-27&0&7,7,7,7,7,7&1042,6769,10073,9075,6559,6049 \\
-27&6&7,7,7&4064,1989,1961 \\
-27&16&7,7,7&6,8,9 \\
-26&-7&7,7,7,7,7&1334,2254,1663,954,307 \\
-26&0&7,7,7,7,7,7&3720,9504,12515,11329,8736,8093 \\
-26&6&8,8,9,7&6086,3991,3938,692 \\
-26&12&7&1 \\
-26&15&7,7,7&1,5,2 \\
-25&-8&7,7,7,7,7&1378,2329,2850,1814,690 \\
-25&-1&7,7,7,8,14,21&1648,6852,12255,14976,13578,10920 \\
-25&5&33,41,40,45,7,7&10151,8111,5997,5925,1391,5 \\
-25&11&7,7,7,7&5,5,3,3 \\
-24&-9&7,7,7,7,7,7&1387,2381,2933,3049,1580,46 \\
-24&-2&7,7,7,15,38,63&393,4781,9996,15011,17435,15827 \\
-24&4&92,138,168,175,191,34&13104,12216,10142,8002,7906,2085 \\
-24&10&7,7,7,7,7,7&8,7,6,4,5,3 \\
-24&16&7&2 \\
-23&-11&7,7,7,7,7,7&21,1412,2411,3007,3154,2881 \\
-23&-5&7&992 \\
-23&-2&7,7,22,74,157,243&3352,8305,13135,17762,19884,18065 \\
-23&4&342,484,585,627,674,154&15278,14279,12169,10003,9879,2768 \\
-23&12&7&1 \\
-23&14&7&1 \\
-22&-12&7,7,7,7,7,7&20,1412,2411,3011,3203,2958 \\
-22&-6&7&2298 \\
-22&-3&7,7,32,107,291,536&2578,7285,11868,16295,20528,22347 \\
-22&3&770,1035,1374,1627,1765,1871&20316,17465,16355,14209,12016,11862 \\
-22&9&587,7,7,7,7,7&3459,1,1,1,1,1 \\
-22&15&7&1 \\
-21&-13&7,7,7,7,7,7&21,1412,2411,3011,3208,3008 \\
-21&-7&7,7&2375,1337 \\
-21&-4&7,11,46,152,411,905&1582,6899,11237,15434,19457,23294 \\
-21&2&1448,1933,2461,3060,3516,3800&24809,22567,19651,18431,16249,14029 \\
-21&8&3966,1764,8&13844,4150,1 \\
-20&-14&7,7,7,7,7,7&21,1412,2411,3011,3208,3012 \\
-20&-8&7,7&2431,1407 \\
-20&-5&7,17,67,214,568,1226&252,6414,11229,15195,18999,22619 \\
-20&1&2201,3097,3862,4652,5456,6069&26060,27272,24818,21838,20507,18289 \\
-20&7&6468,6652,3995&16043,15827,4841 \\
-19&-15&7,7,7,7,7,7&21,1412,2411,3011,3208,3012 \\
-19&-9&7,7,7&2435,1453,66 \\
-19&-5&24,99,301,769,1625,2839&5787,11256,15570,19152,22565,25781 \\
-19&1&4281,5443,6416,7371,8265,8936&28826,29735,27069,24025,22582,20329 \\
-19&7&9370,9507,6942,54&18056,17810,5532,1 \\
-19&12&7&1 \\
-19&21&7&1 \\
-18&-16&7,7,7,7,7,7&21,1412,2411,3011,3208,3012 \\
-18&-10&7,7,7&2435,1457,111 \\
-18&-6&32,149,431,1047,2127,3618&4004,11323,16100,19910,23110,26130 \\
-18&0&5310,7023,8307,9380,10389,11273&28943,31592,32198,29321,26212,24658 \\
-18&6&11922,12312,12334,9996&22369,20069,19793,6223 \\
-17&-17&7,7,7,7,7,7&21,1412,2411,3011,3208,3012 \\
-17&-11&7,7,7&2435,1457,116 \\
-17&-7&59,238,627,1431,2764,4535&4825,10715,16858,20943,24250,27067 \\
-17&-1&6497,8416,10187,11477,12559,13539&29696,32105,34358,34661,31572,28398 \\
-17&5&14347,14909,15182,15019,12789,244&26734,24409,22082,21776,6914,1 \\
-16&-16&7,7,7,7,7,7&2411,3011,3208,3012,2435,1457 \\
-16&-10&7&116 \\
-16&-7&388,1002,2006,3618,5662,7870&12341,17426,22394,25787,28590,31025 \\
-16&-1&10006,11931,13625,14844,15870,16760&33261,35267,37124,37124,33823,30585 \\
-16&5&17439,17850,17931,17526,15270&28810,26449,24095,23759,7605 \\
-16&22&7&1 \\
-15&-15&7,7,7,7,7&3208,3012,2435,1457,116 \\
-15&-8&473,1466,2959,4719,7002,9415&9770,19858,24137,27929,30630,32930 \\
-15&-2&11734,13826,15635,17178,18276,19193&34982,36827,38429,39891,39587,36074 \\
-15&4&19943,20434,20624,20449,19781,17419&32772,30886,28489,26109,25742,8297 \\
-14&-14&7,7,7&2435,1457,116 \\
-14&-8&1977,4065,6476,8673,11216,13661&19846,27375,30848,33465,35473,37270 \\
-14&-2&15884,17816,19438,20781,21711,22467&38940,40392,41591,42657,42049,38325 \\
-14&4&23014,23253,23164,22708,21784,19281&34959,32962,30529,28122,27725,8988 \\
-13&-13&7&116 \\
-13&-9&2242,5106,8088,10969,13236,15757&14811,29923,34892,37559,39000,40317 \\
-13&-3&18073,20111,21830,23228,24341,25060&41610,42897,43958,44753,45423,44512 \\
-13&3&25593,25873,25812,25424,24693,23533&40576,37145,35038,32569,30135,29708 \\
-13&9&20869&9679 \\
-12&-10&2748,6039,9589,12934,15908,18040&17380,34963,40000,42409,44270,44535 \\
-12&-4&20401,22506,24309,25781,26926,27779&45160,45950,46855,47523,47915,48189 \\
-12&2&28236,28485,28455,28081,27406,26424&46975,42827,39332,37114,34609,32148 \\
-12&8&25045,22209&31691,10370 \\
-12&23&7&1 \\
-11&-11&2884,7200,10983,14713,18076,20940&23309,52545,55114,50076,49926,50981 \\
-11&-5&22836,24959,26807,28343,29544,30415&50071,50003,50290,50812,51089,51077 \\
-11&1&30982,31136,31067,30719,30052,29115&50955,49438,45079,41519,39190,36649 \\
-11&7&27903,26317,23307&34161,33674,11061 \\
-11&11&443&1 \\
-11&17&7&1 \\
-10&-10&13042,16502,20081,23283,25926,27509&75266,69925,60153,57443,57692,55606 \\
-10&-4&29355,30923,32180,33099,33678,33938&54847,54630,54770,54654,54239,53721 \\
-10&2&33770,33380,32734,31800,30623,29196&51901,47330,43705,41266,38689,36175 \\
-10&8&27406,24212&35657,11752 \\
-10&39&7&12444 \\
-9&-9&23864,25708,28557,30847,32054,33575&80000,70230,64960,64404,61142,59690 \\
-9&-3&34831,35785,36401,36670,36616,36131&58970,58727,58220,57401,56487,54364 \\
-9&3&35441,34523,33347,31951,30322,28330&49581,45892,43342,40729,38188,37640 \\
-9&9&24953&12443 \\
-9&38&7&10076 \\
-8&-8&32371,33331,35242,36137,37333,38283&79999,72477,71117,66679,64536,63312 \\
-8&-2&38937,39252,39218,38870,38101,37145&62687,61787,60565,59253,56828,51834 \\
-8&4&35988,34601,33014,31203,29024,25487&48081,45420,42771,40203,39625,13137 \\
-8&10&3903,526&3,1 \\
-8&13&11&1 \\
-8&36&7,7&3,19849 \\
-7&-7&39653,39648,40197,41053,41677,42009&79983,75143,72237,69402,67675,66668 \\
-7&-1&42005,41666,41035,40001,38797,37417&65376,63751,62041,59313,54109,50291 \\
-7&5&35830,34057,32064,29692,25991,6082&47520,44834,42239,41631,13849,22 \\
-7&11&557,74,11&11,5,3 \\
-7&35&7,7&2709,20300 \\
-6&-6&45355,44041,44545,44822,44815,44493&78192,78032,74268,72050,70661,68978 \\
-6&0&43863,42968,41693,40263,38679,36910&66947,64842,61811,56395,52513,49631 \\
-6&6&34965,32801,30246,26401,10187,1200&46908,44287,43648,14573,45,29 \\
-6&12&86,11,7,7,7&16,11,8,7,3 \\
-6&33&7,7,7&1809,5729,17134 \\
-5&-5&49155,47550,47456,47102,46469,45565&79801,78380,77612,75412,73297,70817 \\
-5&1&44423,42946,41320,39559,37634,35545&68272,64873,59230,55266,52223,49449 \\
-5&7&33235,30522,26565,18159,7185,1284&46801,46132,15709,429,366,307 \\
-5&13&162,19,7,7,7&255,205,158,109,52 \\
-5&19&7&5 \\
-5&31&7,7,7,7&92,2044,6929,19866 \\
-4&-4&52691,50427,49748,48822,47652,46269&81401,79801,78978,77402,74501,71535 \\
-4&2&44582,42758,40816,38723,36470,33990&67803,61929,57866,54661,51835,49144 \\
-4&8&31096,27023,19490,9018,1967,264&48416,16673,682,592,503,420 \\
-4&14&31,7,7,7,7&342,266,190,100,15 \\
-4&30&7,7,7,7&932,2783,9868,20068 \\
-3&-3&55277,52387,51184,49764,48152,46267&82202,81748,80396,77833,74471,70436 \\
-3&3&44261,42148,39896,37484,34838,31770&64357,60212,56883,54041,51327,50569 \\
-3&9&27605,20503,10117,2416,332,37&17524,820,708,598,500,402 \\
-3&15&7,7,7,7&309,220,113,16 \\
-3&29&7,7,7,7&743,3144,9500,19209 \\
-2&-2&57022,53555,51899,50073,48006,45832&83830,82864,80583,77275,72937,66653 \\
-2&4&43562,41158,38593,35789,32560,28319&62437,58979,56116,53380,52592,18260 \\
-2&10&21475,11044,2798,382,41,7&867,748,629,521,414,312 \\
-2&16&7,7&216,104 \\
-2&28&7,7,7,7&450,2659,8832,17641 \\
-1&-1&58075,54081,52054,49821,47492,45074&84415,83428,80066,75474,68965,64698 \\
-1&5&42526,39814,36861,33481,29170,22501&61129,58230,55466,54648,19026,939 \\
-1&11&12112,3341,469,50,7,7&811,682,568,451,339,231 \\
-1&17&7&110 \\
-1&20&7&4 \\
-1&27&7,7,7,7&50,2537,8435,16812 \\
0&0&58597,54139,51752,49279,46720,44031&83987,82982,78114,71370,67039,63363 \\
0&6&41177,38081,34560,30175,23597,13354&60432,57639,56785,19864,1079,936 \\
0&12&4180,631,68,7,7,7&793,665,532,407,276,141 \\
0&18&7&15 \\
0&27&7,7,7&2807,8940,16848 \\
1&1&58753,53845,51235,48537,45709,42717&83768,80588,73660,69268,65481,62514 \\
1&7&39484,35827,31365,24775,14595,5099&59696,58817,20606,1133,981,835 \\
1&13&826,89,8,7,7,7&701,561,424,287,148,13 \\
1&23&7,7,7,7,7,7&4,8,11,3299,9775,17217 \\
2&2&58645,53356,50512,47537,44401,41030&83738,76703,72345,68546,65637,62888 \\
2&8&37238,32684,26043,16329,7780,2137&62071,22657,2577,2510,2443,2385 \\
2&14&344,43,7,7,7,7&2330,2279,2224,2167,2119,2192 \\
2&20&7,7,7,7,7,7&2282,2377,2475,2577,2680,8497 \\
2&26&7,7&14720,21766 \\
3&3&58424,52732,49610,46332,42824,38898&79620,77633,73967,71261,68702,68058 \\
3&9&34248,27452,17782,9729,3746,857&27544,6946,7056,7163,7281,7401 \\
3&15&132,15,7,7,7,7&7528,7665,7793,7942,8235,8550 \\
3&21&7,7,7,7,7,7&8884,11340,16419,22029,28043,34842 \\
4&4&58028,51911,48495,44854,40797,36050&79921,78317,75948,73720,73414,31924 \\
4&10&29043,19275,11254,5067,1455,272&10949,11381,11804,12245,12687,13140 \\
4&16&36,7,7,7,7,7&13606,14069,14556,15219,17666,22261 \\
4&22&7,7,7,7&27355,32902,38850,45522 \\
5&5&57413,50853,47080,42893,38043,30781&80052,79540,77626,77589,35084,13695 \\
5&11&20925,12889,6513,2259,513,81&14396,15096,15814,16536,17278,18047 \\
5&17&11,7,7,7,7,7&18801,21149,25266,29810,34802,40242 \\
5&23&7,7&46079,52507 \\
6&6&56581,49495,45172,40214,32660,22751&82220,81867,82181,38752,17032,18094 \\
6&12&14749,8298,3512,1030,214,37&19152,20237,21326,22449,24789,28733 \\
6&18&7,7,7,7,7,7&33051,37584,42529,47936,53737,60133 \\
7&7&55450,47599,42521,34637,24738,16863&85586,86899,42554,20517,21953,23388 \\
7&13&10495,5443,2192,652,157,35&25499,28658,32189,36108,40444,45155 \\
7&19&8,7,7,7&50083,55460,61235,67595 \\
8&8&53732,44871,36640,26879,19331,13310&89506,44515,22161,24242,27001,30136 \\
8&14&8350,4572,2046,759,250,79&33670,37587,41889,46595,51664,57010 \\
8&20&21,134&62756,69057 \\
9&9&48496,37656,29231,23521,19337,15913&63096,104914,106379,108249,110496,113141 \\
9&15&12983,10343,8048,6142,4638,8053&116166,119568,123365,127525,131984,136955 \\
10&10&23603,22954,25687,28166,29949,31178&145753,146930,148510,150465,152815,155548 \\
10&16&32029,32665,33142,37078&158630,162100,165964,170205 \\
11&11&31326,36014,39889,42313,43829,44796&148511,150489,152838,155581,158665,162118 \\
11&17&45436,48976&165983,170281 \\
12&12&45599,49470,52063,53559,54424,57741&152861,155604,158694,162148,165994,170285 \\
13&13&55829,57984,59409,62854&158696,162156,165997,170278 \\
14&14&61892,65535&166002,170280 \\
\end{longtable}}
\end{proof}

\subsection{Signed signals on the inner radii}
\label{app:hereditary:price-assembly}

At each inner radius we form the signed signal from the component bounds for the hereditary weight.

\begin{lemma}[Signed signals on the inner radii]
\label{lem:her_inner_signal}
At each of the $26$ inner radii, the displayed componentwise lower bounds give a lower bound on the signal for the hereditary weight by using coefficients $1,2b,b^2$ with $b=93/100$.
\end{lemma}
\begin{proof}
The 26 inner tests use the same projected frozen profile $PF$ and hereditary
direction $G_h$. For each detected coordinate $i$, let $E_i$ integrate
that coordinate against the physical one-coordinate measure. Let
$E=(E_i)_{i=1}^{38}$ take values in the orthogonal direct sum of the retained spaces,
and let $K'_X$ be the accepted inner set at radius $X$ from Subsection~\ref{app:38-tail-price}. For retained mass $y$ write $H$ for the configurations for which
some $p$ with $2\Delta<p\le393216\Delta-y$ has less than $3p/2$ mass in
retained fragments strictly smaller than $p$. Use $J_X=K'_X\setminus H$
for all three moments. On $J_X$ the frozen projection satisfies
$E(PF)=EF$. Indeed, write $T(p)$ for the mass at sizes at least $p$.
A projecting offence requires $T(p)+\kappa p>393216\Delta$ with
$\kappa=1$ or $3/2$. If $p>393216\Delta-y$, its tail survives erasure
and the inner activation tests bound this sum by
$X+(X-y)/5$ when active, or $\max(X+12\Delta,X+4(X-y)/5)$ otherwise.
Both are less than $393216\Delta$. For smaller $p$ the offence forces
$H$ by the support radius. A hereditary offender has $p>.01420$, whereas
the full hereditary radius is at most $.26074$. Such a $p$ survives
erasure and the prefix bound gives $T(p)+p\le
X+(X-y)/5-.01420/2<.26167$, below its ceiling. Hence $EG_h=EG$ there.
The complete squared signal is nonnegative on $K'_X\setminus J_X$.
Let $J_{X,i}$ denote the mask $J_X$ on the other $37$ coordinates,
and define $V_{i,X}:=\mathbf1_{J_{X,i}}E_i V$. In units of $I(F)$ the
three moments are
\begin{equation}
\begin{aligned}[b]
 f_X&=\frac{1}{I(F)}\sum_{i=1}^{38}\|(PF)_{i,X}\|^2,\\
 m_X&=\frac{1}{I(F)}\sum_{i=1}^{38}
           \langle(PF)_{i,X},(G_h)_{i,X}\rangle,\\
 g_X&=\frac{1}{I(F)}\sum_{i=1}^{38}\|(G_h)_{i,X}\|^2 . \end{aligned}\label{eq:prefix_signal_norms}
\end{equation}
Relabeling the detected coordinate preserves the product measure,
the radial and fragment tests, and both profiles on $J_X$. Hence each
sum is $38$ times its first summand. To see this factor in the band
calculation, define $H_0:=hZ_0$ as in
Lemma~\ref{def:trial_prefix_moments}. The $37$ retained integrations and
the two independent erased integrations give $H_0^{39}$, while the
ordinary norm has factor $H_0^{38}$. The normalized reference
contraction therefore has prefactor $38H_0$ for each of the three
products. The same counting applies to a marked band since relabeling
also carries its mask to the corresponding mask in any other coordinate.
Lemma~\ref{lem:hereditary:physical-mixed} states the mixed and
hereditary erasure estimates in prime units with prefactor
$38\rho_*H_0$. Dividing their endpoints, including their error
allowances, by $\rho_*$ gives the units of $m_X$ and $g_X$ in Eq.~\eqref{eq:prefix_signal_norms}.
One can also reproduce the signal floors by bounding failures separately on
the disjoint radial bands. For the principal inner tests define $R:=\lfloor
X/\Delta\rfloor$, let $y$ be the upper retained index plus 36, capped by
$\lceil X/\Delta\rceil$ on partially included bands, and use $C=141720$.
Form a witness grid from $8,C$, all the cuts, fixed probes and window
ends above, $55000+2200k<C$ for $k\ge0$, and the sequence from $a=8$
to $C$ given by $a\leftarrow\min(C,\max(a+1,\lfloor1.18a\rfloor))$.
For any grid bucket $(a,b]$ admitting an active witness define
\[
\begin{gathered}
 Q_b:=\max(3b-\lfloor.145/\Delta\rfloor,
       \min(\lceil46b/25\rceil,\lceil .1543/\Delta\rceil)),\\
 N_b:=R-Q_b+\lfloor(R-y)/5\rfloor,\qquad
 k_b:=1+[1+\lfloor(N_b-b)/C\rfloor]_+ .
\end{gathered}
\]
A necessary condition for activation is $5b>6(R-y)$.
A violating tail requires mass above $a$ at least
$\max(N_b,k_b a)$. On a union of adjacent buckets with smallest
left edge $a_0$, take the maximum of $\min N_b$ and $a_0\min k_b$,
ignoring inactive buckets. A second lower bound is the minimum
of $\max(N_r,k_r l)$ across all subintervals $(l,r]$ produced by the
twelve equal subdivisions of each bucket, rounding all division points
down. Use the larger lower bound $B$ and define $u:=y-B$.
If $u<0$ or $y\le\min N_b$, the mass of configurations with a violating tail in this union of buckets is zero.
Otherwise bound it by the whole band and by each applicable tilted
moment times $\exp(\lceil100\beta u/\min(a_0,c)\rceil/100)$
with probe cutoff $c$. A fixed probe requires $c\le a_0$.
For a window moment the union must lie in its window and its denominator
is the lower window edge. If at least one, two, or three large marks
are required, one may also use the one-hit bound, the two-hit bound,
or two thirds of the two-hit majorant
$2(1-2\cdot2^{-n}+\mathbf1_{n=0})$, respectively. The last two are
valid pointwise for $n\ge2$ and $n\ge3$. For these bounds the
corresponding count threshold must be at most $a_0$.
For each ending bucket minimize the sum of the upper masses over all
partitions of the preceding buckets into contiguous runs. Equivalently,
start at $d_0=0$ and use $d_j=\min_{i<j}(d_i+u_{ij})$, where $u_{ij}$
is the upper charge for the single run. A measured lower mass $L_a$ of
configurations passing all witness tests above $a$ gives the alternative
failure bound $d_{\operatorname{index}(a)}+M-L_a$ when the total upper
band mass is $M$. A certificate for radius $X_0$ is usable on any
band with $R+\lfloor(R-y)/5\rfloor\ge\lfloor X_0/\Delta\rfloor$.
Apply each of the additional eighteen tail tests separately and subtract
its positive failure upper bound. The upper spare mass on the row
$(k,a)$ is $y-\lfloor X/\Delta-a\rfloor$. The same tilted-moment rule
applies. Apply the positive part after the charges within each band.

For the mixed and hereditary entries subdivide further on the physical
radius. Let $A,B$ be the resulting frozen and hereditary squared upper
bounds, $B_-$ the hereditary squared lower bound and $C_-$ the signed
lower bound. On a partially included band, with radial bounds $p,q$
as in Section~\ref{app:hereditary:physical}, use $qA,qB,pB_-$ and
$pC_--(q-p)(\sqrt{AB}-C_-)/2$ for the four respective entries and
add the subbands. Here the decreasing coordinate densities give the lower
uniform-sum probability, and the upper probability includes the factor
$(1-100/140306)^{-2}$. Let $\delta$ be the smaller of the first squared
bound and the sum of the frozen masses of all tail failures and the
possible erased offenders $H$. For the four accumulated entries choose
$s=[C_-/A]_+$ when $A>0$, and define $Z:=B-2sC_-+s^2A$.
The lower mixed and hereditary squared contributions are
\begin{equation}
\begin{aligned}[b]
 c&=\max\{C_--\min(\sqrt{\delta B},
                         s\delta+\sqrt{\delta Z}),
              \tfrac12(C_--\sqrt{AB})\},\\
 g&=\max\{0,\frac{[c]_+^2}{A},B_--(s\sqrt\delta+\sqrt Z)^2\}. \end{aligned}\label{eq:retained_band_signal_bounds}
\end{equation}
In the term subtracted from $C_-$, one may also evaluate $s\delta+\sqrt{\delta Z}$ with
$s'=[s-\sqrt{\delta Z/(A(A-\delta))}]_+$ and
$Z'=B-2s'C_-+(s')^2A$ when $0<\delta<A$.
The inequalities in Eq.~\eqref{eq:retained_band_signal_bounds} follow by writing $FG=sF^2+F(G-sF)$ on the
discarded set, applying Cauchy--Schwarz there, and using the same
estimate for the retained second square. A zero first or second norm
permits the lower mixed and hereditary estimates zero. Different
partitions, including direct integration on the common mask $J_X$, give
independent lower bounds for each of the same three integrals. Their
componentwise maximum is admissible because the coefficients $1,\allowbreak 2b,b^2$
are positive.

The following integers are lower bounds for the three actual integrals
in the indicated units. Use each column with its sign and form
$[f_X+2b m_X+b^2g_X]_+$ for $b=93/100$.
For a direct check, partition the 37 retained coordinates into their
coordinate cells, cutoff strata and mark intervals as in
Section~\ref{app:hereditary:physical}. On a retained configuration apply the indicator of $J_X$ once. Integrate each missing coordinate on its own
root cap with its own projection indicator. Multiply the resulting two
signed fiber sums only after both erasures. The two missing coordinates
use independent integration variables. For each of the three products,
integrate against the retained measure, sum over the $38$ choices of
the erased coordinate and divide by $I(F)$.
\begin{center}{\scriptsize\setlength{\tabcolsep}{3pt}\begin{tabular}{rrrr}
$j$ & $10^{30}f_j$ & $10^{30}m_j$ & $10^{30}g_j$ \\ \hline
1 & 3163991510943000000000000000 & 140909487290527050516403958 & 6258065678396621448508511 \\
2 & 4306775890329000000000000000 & 194362518174959984477773650 & 8781822311861055459082995 \\
3 & 5669979364344000000000000000 & 261123818357002897212451754 & 12056916887344856832796040 \\
4 & 7052941431933000000000000000 & 331769263280969166240198576 & 15669612223651966119213585 \\
5 & 8654182784946000000000000000 & 418090530742162395531326633 & 20328525554536788527576784 \\
6 & 9681566789238000000000000000 & 476090958976956398000312498 & 23608133674322122794069316 \\
7 & 10386021557233000000000000000 & 516811438621907225936196770 & 25957262220469456578645169 \\
8 & 12221418416614000000000000000 & 624558415077129004093993293 & 32287743703850081384170154 \\
9 & 13199638535467000000000000000 & 682800945193039638683850022 & 35761184719946856073201679 \\
10 & 14763298084310000000000000000 & 777954710263486991152056729 & 41561349657278406704996654 \\
11 & 16036897224128000000000000000 & 857620040610067924413796271 & 46549247894129828963083053 \\
12 & 17407988919560000000000000000 & 945851278812118849775656165 & 52227848341507487204984331 \\
13 & 18744681952764000000000000000 & 1031564857852802886728265231 & 57736503182946530402591464 \\
14 & 19788723455503000000000000000 & 1097616466938302865774769500 & 61925029369719165636213931 \\
15 & 20891834689120000000000000000 & 1166673051554316491875718489 & 66257636483503287170479531 \\
16 & 22139131085339000000000000000 & 1243963445440876989524327215 & 71058250616164009300916425 \\
17 & 23357182415761000000000000000 & 1318257468160301768874398582 & 75601566509621267173090464 \\
18 & 24367178111468000000000000000 & 1377552162012629995749834990 & 79093849193902659063651772 \\
19 & 25326737440972000000000000000 & 1431301476023676927676864296 & 82111785404792956717333561 \\
20 & 26475086305743000000000000000 & 1492134172148881059246704614 & 85348818734001206782727192 \\
21 & 27598016714786000000000000000 & 1547062667812118590712042651 & 88056821456274186164291150 \\
22 & 28579998981197000000000000000 & 1591097012886518158468261384 & 90045588889113686058656304 \\
23 & 29414045298436000000000000000 & 1625682895237702190307281373 & 91486253953763466418680022 \\
24 & 30471192402810000000000000000 & 1665830167780122703624478345 & 93020693207256422614431669 \\
25 & 31505744994687000000000000000 & 1700404151419810862140455166 & 94185962430986767246959024 \\
26 & 32456238945769000000000000000 & 1727897492552120148895120216 & 94989013407321998071668911 \\\end{tabular}}\end{center}
We give the intermediate band sums for all three columns. For radius $X_j$,
define $R_j:=\lfloor X_j/\Delta\rfloor$. Call a coarse band $[a,b)$
complete if $b+36\le R_j$, and retain the remaining bands with
$a<X_j/\Delta$ as boundary bands. Write $U_j,V_j$ for the frozen
lower bounds on the two groups after the tail tests and before removing
$H$. Write $D_j$ for the upper charge for $H$ on their union. All masses
here use the normalization of $f_X$.

For a whole band with native lower mass $L$, total upper mass $M$, and
a survivor lower mass $L_a$ at threshold $a$, one available lower
bound before the additional eighteen tests is
$[\min(L,L_a)-d_{\operatorname{index}(a)}]_+$. Take the larger of the
resulting whole-band sum and the whole-band sum from the failure bound
above, after the additional tests in both sums.
For a boundary band use the endpoints
$R-36,R-34,\ldots,R,R+1$ for every $R$ in
$\{R_1,\ldots,R_{26},360356,370589,372014,374123\}$, sorted together.
Use a subinterval $[l,r)$ lying in a single boundary band with
$R_j-36\le l<r\le R_j+1$. Multiply its native lower mass by
$\Phi(\lfloor10(X_j/\Delta-r+1)\rfloor/10)$ and round down in units
of $10^{-15}$. Here $\Phi$ is the distribution function of the sum of
37 independent uniforms in Subsection~\ref{app:hereditary:physical}.
Under the unmarked cap the offset density in each cell is decreasing,
so each conditional offset is stochastically at most uniform. This gives
the stated lower probability before removing any failures.

To compute $D_j$, partition the possible offender sizes in grid units
from $2$ to $393216-359898$. Include all interior tilt and additional
tail thresholds and the grid beginning at $a=2$ with successor
$\min(393216-359898,\max(a+1,\lfloor9a/8\rfloor))$.
For a size interval $(a,b]$ and a retained band starting at $l$, omit
the interval if $393216-l\le a$. Let $w$ be the largest tail allowance
in grid units among the additional tests whose threshold is at most $a$,
taking $w=0$ for the empty list. Omit the interval also if
$2(l-\lceil X_j/\Delta\rceil+w)\ge3b$. For an offender in the interval
the mass in fragments of size at most $a$ is less than $3b/2$.
Thus each available probe $(c,\beta)$ bounds the offender mass by its
upper tilted mass times
$\exp(\lceil150\beta b/\min(a,c)\rceil/100)$, with $c\le a$
for a fixed probe. Cap the minimum by the whole band mass. Add the
interval bounds on each band, cap again by its whole mass, and sum over
bands starting below $X_j/\Delta$.

The next table gives $10^{15}(U_j,V_j,D_j)$. The frozen lower endpoint
in units of $10^{-30}$ is $10^{15}(u+v-d)$ for a row $(u,v,d)$.
{\small\setlength{\tabcolsep}{4pt}
\begin{longtable}{@{}rrrrrrrr@{}}
\toprule $j$ & $u$ & $v$ & $d$ & $j$ & $u$ & $v$ & $d$ \\ \midrule\endfirsthead
\toprule $j$ & $u$ & $v$ & $d$ & $j$ & $u$ & $v$ & $d$ \\ \midrule\endhead
\bottomrule\endfoot
1 & 3095097419743 & 68894091487 & 287 & 14 & 19728546984896 & 60176473085 & 2478 \\
2 & 4233355575337 & 73420315385 & 393 & 15 & 20836024537913 & 55810153888 & 2681 \\
3 & 5592993993157 & 76985371723 & 536 & 16 & 22084670316502 & 54460771727 & 2890 \\
4 & 6982727667967 & 70213764663 & 697 & 17 & 23304017227557 & 53165191302 & 3098 \\
5 & 8583723618073 & 70459167768 & 895 & 18 & 24314026478512 & 53151636247 & 3291 \\
6 & 9614423886107 & 67142904154 & 1023 & 19 & 25275619191962 & 51118252498 & 3488 \\
7 & 10317986673647 & 68034884703 & 1117 & 20 & 26425134562819 & 49951746622 & 3698 \\
8 & 12156255957526 & 65162460454 & 1366 & 21 & 27549190363925 & 48826354803 & 3942 \\
9 & 13135614411454 & 64024125506 & 1493 & 22 & 28529688476239 & 50310509109 & 4151 \\
10 & 14698921959876 & 64376126145 & 1711 & 23 & 29366872320448 & 47172982336 & 4348 \\
11 & 15976137325250 & 60759900789 & 1911 & 24 & 30425055550555 & 46136856827 & 4572 \\
12 & 17348775110729 & 59213810940 & 2109 & 25 & 31460617663067 & 45127336414 & 4794 \\
13 & 18686498253304 & 58183701766 & 2306 & 26 & 32408818322766 & 47420628026 & 5023 \\
\end{longtable}}
For the mixed and hereditary squares, refine the coarse edges on
$[359898,371592]$ with the boundary edges above and both endpoints
of this interval. On a subband $[l,r)$ the cumulative lower and upper
fractions used for the four entries $A,B,B_-,C_-$ are
\[
 p=\Phi(\lfloor10(X_j/\Delta-r+1)\rfloor/10),\qquad
 q=\min\{1,\Phi(\lceil10(X_j/\Delta-l)\rceil/10)/(1-100/140306)^2\}.
\]
Use the hereditary cap $140306$ for both signed fibers, adding all the
admissible frozen components before multiplication. The frozen vector is
the sum belonging to the innermost frozen cap $141720$. For a mixed
subband endpoint in the normalization with the factor $\rho_*$ included,
subtract $4\cdot10^{-15}$ before dividing by $\rho_*$. For a hereditary
square subtract $2\cdot10^{-17}$ from the lower endpoint and add it to the
upper endpoint before dividing by $\rho_*$, clipping the lower endpoint at zero. For the fully frozen square use its
upper endpoint in the normalization of $f_X$. Within each coarse band
the charge $\delta$ is the smaller of $A$ and the sum of the failed-tail
mass bound and $D_j$. Apply the bounds in Eq.~\eqref{eq:retained_band_signal_bounds} for $c,g$ separately
on that band. For a square root in an upper charge use
$10^{-18}\lceil10^{18}\sqrt{z}\rceil$. In the optional choice of $s'$
round the subtracted square root down. These operations use only integer
square roots after the radicand has been written as a fraction.

For each moment the next two columns give the complete-band sum and
the boundary-band sum, each rounded down in units of $10^{-32}$.
For a pair of integers $u,v$ the entry in the corresponding $10^{-30}$
column is $\lfloor(u+v)/100\rfloor$. Finite additivity on the two groups
and the two downward roundings justify this comparison even for a
negative mixed contribution.
{\small\setlength{\tabcolsep}{4pt}
\begin{longtable}{@{}rrr@{}}
\toprule $j$ & Mixed, complete & Mixed, boundary \\ \midrule\endfirsthead
\toprule $j$ & Mixed, complete & Mixed, boundary \\ \midrule\endhead
\bottomrule\endfoot
1 & 13756347867325929068666419225 & 334600861726775982973976611 \\
2 & 19110371637722641160757879446 & 325880179773357287019485567 \\
3 & 25747314521324262621317509668 & 365067314376027099927665757 \\
4 & 32836764801627936199408609066 & 340161526468980424611248613 \\
5 & 41446949188915231914905152725 & 362103885301007638227510630 \\
6 & 47255403431104940628937056830 & 353692466590699171094192977 \\
7 & 51313342538906906234147284634 & 367801323283816359472392460 \\
8 & 62095812045572305517458787565 & 360029462140594891940541806 \\
9 & 67920994946781553427849895215 & 359099572522410440535107001 \\
10 & 77420296352245039354497243413 & 375174674103659760708429527 \\
11 & 85402501664896950007387237037 & 359502396109842433992390071 \\
12 & 94231264346082481107266139430 & 353863535129403870299477120 \\
13 & 102809207312091094619239807823 & 347278473189194053586715299 \\
14 & 109399361269610332615190822035 & 362285424219953962286128012 \\
15 & 116340518337874174368736141406 & 326786817557474818835707535 \\
16 & 124081497094410116700176576332 & 314847449677582252256145242 \\
17 & 131526897696766905036075714910 & 298849119263271851364143387 \\
18 & 137462307521740019660668224422 & 292908679522979914315274631 \\
19 & 142868491153793190921417275288 & 261656448574501846269154402 \\
20 & 148975626492374509383094772770 & 237790722513596541575688684 \\
21 & 154494570236703232694764493410 & 211696544508626376439771730 \\
22 & 158899815178707192003345475382 & 209886109944623843480663044 \\
23 & 162391159937826639095924003039 & 177129585943579934804134297 \\
24 & 166428268474825889469494859440 & 154748303186380892952975071 \\
25 & 169909774279388919521400627852 & 130640862592166692644888816 \\
26 & 172663318470821284681529985212 & 126430784390730207982036420 \\
\end{longtable}}
{\small\setlength{\tabcolsep}{4pt}
\begin{longtable}{@{}rrr@{}}
\toprule $j$ & Hereditary, complete & Hereditary, boundary \\ \midrule\endfirsthead
\toprule $j$ & Hereditary, complete & Hereditary, boundary \\ \midrule\endhead
\bottomrule\endfoot
1 & 612844378532714363939587363 & 12962189306947780911263742 \\
2 & 865161451063894547492984295 & 13020780122210998415315281 \\
3 & 1189771112278620701519356537 & 15920576455864981760247551 \\
4 & 1552138824614432645371516293 & 14822397750763966549842228 \\
5 & 2016147073202484327067204793 & 16705482251194525690473621 \\
6 & 2344070416210418604391795533 & 16742951221793675015136155 \\
7 & 2577599912634039361008659244 & 18126309412906296855857726 \\
8 & 3210653086598267838920758436 & 18121283786740299496257027 \\
9 & 3557775721676815340975902408 & 18342750317870266344265528 \\
10 & 4136084039683854111094563551 & 20050926043986559405101860 \\
11 & 4635571909748388463598176739 & 19352879664594432710128649 \\
12 & 5203554535093956414860332701 & 19230299056792305638100489 \\
13 & 5754661487469054127254550246 & 18988830825598913004596158 \\
14 & 6172299547942490516618012757 & 20203389029426047003380353 \\
15 & 6608250674982404328651202934 & 17512973367924388396750253 \\
16 & 7089175102084214942794523868 & 16649959532185987297118648 \\
17 & 7544799165506594193865259401 & 15357485455532523443787072 \\
18 & 7894421086725110431232070647 & 14963832665155475133106593 \\
19 & 8198946542681822947367777947 & 12231997797472724365578206 \\
20 & 8524549889544552021853952789 & 10331983855568656418766482 \\
21 & 8797309791654315621821012324 & 8372353973102994608102768 \\
22 & 8996387341498594762862319080 & 8171547412773843003311327 \\
23 & 9142546636367605383078365324 & 6078759008741258789636902 \\
24 & 9297328265672126691433636003 & 4741055053515570009530990 \\
25 & 9415143761108339487597263861 & 3452481990337237098638591 \\
26 & 9495738655676240564643228843 & 3162685055959242523662276 \\
\end{longtable}}

For a direct integral check, define $D:=I(F)>0$ and let $N_{j,T}$ be the
unnormalized integral defining $T=f,m,g$ on $J_{X_j}$. For an integer
$n$ in the $10^{-30}$ table the comparison is
\[
                 10^{30}N_{j,T}-nD\ \ge\ 0 .
\]
All listed $n$ are positive. Thus a lower sum for $N_{j,T}$ and an
upper sum for $D$ suffice. Use the one-coordinate measure of
Lemma~\ref{lem:trial_direct_integral}, with a rational small-mark cutoff
below the least positive threshold in the tests and all thresholds in
the same coordinate units. For $D$ square the signed profile on one
38-coordinate root. For $N_{j,T}$ use the 37 retained owners and two
independent restored owners, sum over the distinguished coordinate as
in the erasure norm, and test the common mask only on the retained
owners. On a cell with undecided mask and signed integrand in $[a,b]$,
use $[\min(0,a),\max(0,b)]$. Multiply this interval by the positive
cell-weight interval using both endpoint signs.
Lemma~\ref{lem:trial_integral_enclosures} supplies convergent rational
enclosures for these sums. At any subdivision the finite test is
$10^{30}N^-_{j,T}\ge n D^+$. Each successful comparison certifies its
own entry directly.
\end{proof}

\subsection{Upper-band costs on the inner tests}

We compare the upper-band cost at each inner test with its signal in the same physical measure.

\begin{lemma}[Upper-band costs on the inner tests]
The stated upper bounds on the total upper-band cost and the retained-test costs use the same normalized physical measure as the inner signals.
\end{lemma}
\begin{proof}
For the upper band use $A=0.50001+X_j$. Its total $T_j$ and the squared costs
and complement bounds below are in units of $10^{-24}$. A two-digit index
$kl$ selects the $k$th least-prime cutoff and the $l$th upper cutoff
in Section~\ref{her:finite-geometry}. The letters $F,E,B$ denote the forward,
extended forward and balanced composite tests in that section.
\begin{center}{\scriptsize\setlength{\tabcolsep}{3pt}\begin{tabular}{rrrr}
$j$ & $10^{24} T_j$ & $j$ & $10^{24} T_j$ \\ \hline
1 & 49403144051075294977 & 14 & 4499739047615117075928 \\
2 & 113075958628006740895 & 15 & 5162921490134572212197 \\
3 & 211116942938508800066 & 16 & 6022556348732838962484 \\
4 & 346564795961639962468 & 17 & 6949451899256319837791 \\
5 & 562445319039746638606 & 18 & 7793506704098333581162 \\
6 & 739930652993187781865 & 19 & 8648631643688979793277 \\
7 & 891895563819166821934 & 20 & 9758246094739685226442 \\
8 & 1308779402506005367476 & 21 & 10937680432299764863547 \\
9 & 1586986276855259678408 & 22 & 12077474190718082335520 \\
10 & 2102227657313777380902 & 23 & 13052883788326104225087 \\
11 & 2599953870728810516014 & 24 & 14414310812439701309872 \\
12 & 3207335286603582990900 & 25 & 15841676349833361922150 \\
13 & 3884290644559277821796 & 26 & 17304374624486555901217 \\\end{tabular}}\end{center}
\begin{center}{\scriptsize\setlength{\tabcolsep}{3pt}\begin{tabular}{rrrr}
$j$ & Test & $10^{24} b$ & $10^{24} r$ \\ \hline
1 & 41 & 43952506108682387311131 & 0 \\
2 & 41 & 43952506108682387311131 & 0 \\
3 & 41 & 43952506108682387311131 & 0 \\
4 & 41 & 43952506108682387311131 & 0 \\
5 & 41 & 43952506108682387311131 & 0 \\
6 & 41 & 43952506108682387311131 & 4080255680887613 \\
6 & 42 & 46371200839617341026691 & 0 \\
7 & 41 & 43914909910151947004024 & 653605656347628949 \\
7 & 42 & 46371200839617341026691 & 0 \\
8 & 41 & 43757994308048121384093 & 19543814904504857072 \\
8 & 42 & 46371200839617341026691 & 0 \\
9 & 41 & 43672837180726508028697 & 49508268213343914200 \\
9 & 42 & 46371200839617341026691 & 0 \\
10 & 41 & 43535891078943100087548 & 139944097746079316159 \\
10 & 42 & 46371200839617341026691 & 0 \\
11 & 41 & 43414757949008733969596 & 260845489105341015435 \\
11 & 42 & 46279369010777941057294 & 1479389047437528913 \\
11 & 43 & 48294168447557872644444 & 105567120120427592 \\
11 & 33 & 54341089066043975361298 & 0 \\
12 & 41 & 43336797814820740566037 & 447296769558471202412 \\
12 & 42 & 46169831535438458947239 & 19526278295962247830 \\
12 & 43 & 48182396992886648696191 & 8717283847547156181 \\
12 & 33 & 54293703147526847562922 & 214827819103143360 \\
12 & 23 & 61190192363367444488672 & 0 \\
13 & 41 & 43224465917996194335278 & 693918298431155917421 \\
13 & 42 & 46035868053794751592826 & 71267496594382521433 \\
13 & 43 & 48034651108371631067378 & 44946848310776908210 \\
13 & 33 & 54163171785203383911378 & 10456797770550046372 \\
13 & 23 & 61133859602476725746354 & 394300566516003622 \\
13 & 24 & 62274849844825146623494 & 97963207922067766 \\
13 & 14 & 73670113147762184090027 & 0 \\\end{tabular}}\end{center}
\begin{center}{\scriptsize\setlength{\tabcolsep}{3pt}\begin{tabular}{rrrr}
$j$ & Test & $10^{24} b$ & $10^{24} r$ \\ \hline
14 & 41 & 43162456783590358026487 & 945918706676796717292 \\
14 & 42 & 45940154383017423798202 & 139944097746079316159 \\
14 & 43 & 47938461808083336338971 & 105354422290903791329 \\
14 & 33 & 53997458541945188206452 & 40368420522120113172 \\
14 & 23 & 60984947223900614694157 & 8656756910865572220 \\
14 & 24 & 62066973368747097103110 & 4996754061788673839 \\
14 & 14 & 73597956199904694497031 & 193530606630076117 \\
14 & 15 & 74806311608562718640459 & 0 \\
15 & 41 & 43095258567023496525293 & 1244839351706137388441 \\
15 & 42 & 45853369980242258670378 & 260564649085959972141 \\
15 & 43 & 47837150342877147596006 & 199931894558952771496 \\
15 & 33 & 53883520358954997920691 & 97871903879461936941 \\
15 & 23 & 60856652592947574932592 & 36245339235609052052 \\
15 & 24 & 61937004315226114274604 & 28655144210064781914 \\
15 & 14 & 73425360974815330860615 & 7151951319323968434 \\
15 & 15 & 74733397228359775197011 & 392266451617318099 \\
15 & F & 387081004241505945411121 & 0 \\
16 & 41 & 43004121623269197651839 & 1661563888057670166760 \\
16 & 42 & 45734398474195396990710 & 447139383323117304590 \\
16 & 43 & 47719121286013012700144 & 362589634398351173431 \\
16 & 33 & 53724900719708140303695 & 211123069323221777228 \\
16 & 23 & 60654217972322994124120 & 105313637378108871594 \\
16 & 24 & 61731996013077085470007 & 90793971695564573472 \\
16 & 14 & 73172199192167707846299 & 40376039192796830903 \\
16 & 15 & 74475430323778930896639 & 12388236491718451534 \\
16 & F & 387537635839998082737985 & 0 \\
17 & 41 & 42921385842913822533600 & 2145551184696118677711 \\
17 & 42 & 45618454378750605798523 & 693230345153867086218 \\
17 & 43 & 47587649605099140326237 & 583098252929673784026 \\
17 & 33 & 53628158259569041480107 & 378281049763744586635 \\
17 & 23 & 60469827824103736779859 & 222954298591533109356 \\\end{tabular}}\end{center}
\begin{center}{\scriptsize\setlength{\tabcolsep}{3pt}\begin{tabular}{rrrr}
$j$ & Test & $10^{24} b$ & $10^{24} r$ \\ \hline
17 & 24 & 61602637359513227316145 & 199423112657588322123 \\
17 & 14 & 72995420625820186800716 & 113081732784164188494 \\
17 & 15 & 74303162351876722920991 & 54338943583095074681 \\
17 & F & 387994267438490220909078 & 0 \\
18 & 41 & 42866316711865877543452 & 2624447664649633425007 \\
18 & 42 & 45554485984081298601479 & 945918706676796717292 \\
18 & 43 & 47523739565396249409797 & 828414348029584411987 \\
18 & 33 & 53475629052078320372702 & 562452179545238178962 \\
18 & 23 & 60352050020119338258029 & 362232947685982481549 \\
18 & 24 & 61425994451391948850697 & 331362782730302463431 \\
18 & 14 & 72766124869471108921343 & 211125166113822000033 \\
18 & 15 & 74043929985308671106267 & 121182627435473965318 \\
18 & F & 388381300912305117311284 & 0 \\
19 & 41 & 42811321952143470730629 & 3102097363070475200498 \\
19 & 42 & 45485214548770536522816 & 1243986752124730684093 \\
19 & 43 & 47454937070225739537904 & 1089624468277170231407 \\
19 & 33 & 53396844614217183398328 & 789150246747839030239 \\
19 & 23 & 60228333942813046245060 & 541924612107929778351 \\
19 & 24 & 61300749685800266547304 & 502901222247171675297 \\
19 & 14 & 72610483773869753427449 & 346567398090175143859 \\
19 & 15 & 73892903682825948016477 & 222951793656568713390 \\
19 & F & 388756451779467803699797 & 296087718470635910 \\
19 & E & 484683896322525585948178 & 0 \\
20 & 41 & 42728971369607314557877 & 3768110030950022990130 \\
20 & 42 & 45389300997463208724112 & 1661108448814297769943 \\
20 & 43 & 47349380179077348029333 & 1479771749343075829013 \\
20 & 33 & 53312635075808043353463 & 1119161961251143088918 \\
20 & 23 & 60073895433505169434923 & 814264781120591890076 \\
20 & 24 & 61194495661009215671214 & 764142340540213355846 \\
20 & 14 & 72446753971086110649937 & 562107576094981676336 \\
20 & 15 & 73735675588888488313663 & 394720191133242018497 \\\end{tabular}}\end{center}
\end{proof}

\subsection{Remaining upper-band costs}

We finish the upper-band calculation for the remaining restrictions through the last inner radius.

\begin{lemma}[Remaining upper-band costs]
The following upper bounds continue the upper-band costs for the indicated restrictions.
\begin{center}{\scriptsize\setlength{\tabcolsep}{3pt}\begin{tabular}{rrrr}
$j$ & Test & $10^{24} b$ & $10^{24} r$ \\ \hline
20 & F & 389214780893195970887411 & 11694105726861749234 \\
20 & E & 485255320255486666912776 & 0 \\
21 & 41 & 42646769125901649839914 & 4500536692403158402659 \\
21 & 42 & 45301027639271470069340 & 2145333525005526301898 \\
21 & 43 & 47256482114784571945437 & 1935758914043980551896 \\
21 & 33 & 53187534532278728863978 & 1514657776128422015044 \\
21 & 23 & 59916163136152864259819 & 1149471025595327594631 \\
21 & 24 & 61039527019054788642160 & 1089444673800273111790 \\
21 & 14 & 72239330986725905284219 & 839737443795737761544 \\
21 & 15 & 73499665632791726255176 & 625972882457813676732 \\
21 & F & 389671412491688108121788 & 51942569428827145344 \\
21 & E & 485824627803510854660994 & 37929645747686304 \\
21 & B & 753292409481465129360381 & 0 \\
22 & 41 & 42588382389416126869167 & 5232214549077970812545 \\
22 & 42 & 45242282177823390069598 & 2624447664649633425007 \\
22 & 43 & 47194669674061517442270 & 2412022361803612991179 \\
22 & 33 & 53083118094862947770623 & 1935193730010067002167 \\
22 & 23 & 59820647660204343667706 & 1514657133521718772280 \\
22 & 24 & 60887587296763520632837 & 1437510388121188358563 \\
22 & 14 & 72018819724368294484773 & 1149341267256022744064 \\
22 & 15 & 73288166789277295314154 & 891902882966907245293 \\
22 & F & 390078816148335368013625 & 121270877483463506028 \\
22 & E & 486332560188365149074709 & 4999377349944436169 \\
22 & B & 753541615836752451104996 & 0 \\
23 & 41 & 42523924276942842276491 & 5875495962731212185709 \\
23 & 42 & 45183627879679981754631 & 3101879803123712061778 \\
23 & 43 & 47132956141011369342337 & 2845230556800597376808 \\
23 & 33 & 53013659114837183167671 & 2321155646176502505766 \\
23 & 23 & 59741287954084537950564 & 1854678013552715433073 \\
23 & 24 & 60806508774451854657906 & 1775381045064347278605 \\
23 & 14 & 71891133405841255283703 & 1443708275631025824260 \\\end{tabular}}\end{center}
\begin{center}{\scriptsize\setlength{\tabcolsep}{3pt}\begin{tabular}{rrrr}
$j$ & Test & $10^{24} b$ & $10^{24} r$ \\ \hline
23 & 15 & 73138019609431462599494 & 1149468654655750216855 \\
23 & F & 390433596832665690502478 & 217210414810736169045 \\
23 & E & 486774884640175762626906 & 25353869330010221944 \\
23 & B & 753758160758508711888246 & 0 \\
24 & 41 & 42416498064207736978085 & 6792714569795691024605 \\
24 & 42 & 45095805252302997904818 & 3767031544660362871409 \\
24 & 43 & 47040567445430879472529 & 3483021450109954251606 \\
24 & 33 & 52944333100690176746922 & 2895403015366518994730 \\
24 & 23 & 59622816289573223596887 & 2366245299703043033669 \\
24 & 24 & 60725746428799125936284 & 2276745896925065428999 \\
24 & 14 & 71790452496860175964043 & 1894728010609703794896 \\
24 & 15 & 73008625450524655849025 & 1550629260911086952292 \\
24 & F & 390891925946393858110895 & 389461504565111218653 \\
24 & E & 487346308573136844448518 & 83991531645262552174 \\
24 & B & 754037596205899004284303 & 0 \\
25 & 41 & 42301628067071638554196 & 7776922523226732145349 \\
25 & 42 & 45008159235605381786413 & 4500077941660487570344 \\
25 & 43 & 46948409542448027980163 & 4186933128395535915329 \\
25 & 33 & 52840571775015537603516 & 3537250813246135527142 \\
25 & 23 & 59504637602801499781778 & 2946369452462541591117 \\
25 & 24 & 60604983397287017707983 & 2844486927829848583246 \\
25 & 14 & 71645204690541862600126 & 2411791019715464224836 \\
25 & 15 & 72855963324944719329722 & 2017441652867694305122 \\
25 & F & 391348557544885994966596 & 616377895287886619653 \\
25 & E & 487915616121161031451675 & 188437881757146019328 \\
25 & B & 754317020165028370664930 & 0 \\
26 & 41 & 42221914281456419227661 & 8823226977921189811829 \\
26 & 42 & 44945980800815891004262 & 5232214549077970812545 \\
26 & 43 & 46885898236557495804090 & 4956231334373422469118 \\
26 & 33 & 52733622927134113313376 & 4199755456840117090484 \\
26 & 23 & 59426157969289889578492 & 3537299041014787182786 \\\end{tabular}}\end{center}
\begin{center}{\scriptsize\setlength{\tabcolsep}{3pt}\begin{tabular}{rrrr}
$j$ & Test & $10^{24} b$ & $10^{24} r$ \\ \hline
26 & 24 & 60484582147688991270966 & 3426040641606349177292 \\
26 & 14 & 71506821518426436344206 & 2946369555269261680709 \\
26 & 15 & 72710318203923646574540 & 2505184477698203201012 \\
26 & F & 391645876320878377902474 & 892043333043294150632 \\
26 & E & 488448945125258039840111 & 331366103841221685658 \\
26 & B & 754578807976252220409239 & 0 \\\end{tabular}}\end{center}
\end{lemma}
\begin{proof}
Use the complementary support for each pair of indices and the directed integral comparison in Section~\ref{app:hereditary:physical}, rounding each upper endpoint outwards.
\end{proof}

\subsection{Lower-band costs and total norms}

The lower-band contribution requires both a global squared norm and bounds for the individual tests.

\begin{lemma}[Lower-band costs and total norms]
The squared cost of the full lower band is at most $10^{-24}$ times $21710994599841094688$. The table in the proof gives the total and norm bounds for each deletion interval.
\end{lemma}
\begin{proof}
For the lower band the total squared cost is $21710994599841094688\cdot10^{-24}$. The following are the squared costs of the individual restrictions.
\begin{center}{\scriptsize\setlength{\tabcolsep}{3pt}\begin{tabular}{rr}
Cutoff & $10^{24} b$ \\ \hline
0.4015 & 38762159964866 \\
0.404 & 13940869510649297 \\
0.406 & 158853976526912126 \\
0.408 & 893069857391358568 \\
0.41 & 3409538041004887965 \\
0.412 & 10191288611179825623 \\
0.41361 & 21710994599841094688 \\\end{tabular}}\end{center}
For case $i$ the next table supplies the upper total $T_{ij}^{\rm lo}$
and an upper bound for its resulting norm $L_{ij}$ in units of $10^{-24}$.
The following table gives the complementary masses $r$ in the same units.
A missing entry imposes the trivial complement bound $T_{ij}^{\rm lo}$.
Apply the two-measure comparison below independently in the upper and
lower band and add the resulting norm bounds. Rounding upwards to
units of $10^{-15}$ gives the exterior bounds in
Section~\ref{app:fixed-hereditary-score}.
\begin{center}{\scriptsize\setlength{\tabcolsep}{3pt}\begin{tabular}{rrrrrrrr}
$j$ & $i$ & $10^{24}T_{ij}^{\rm lo}$ & $10^{24}L_{ij}$ & $j$ & $i$ & $10^{24}T_{ij}^{\rm lo}$ & $10^{24}L_{ij}$ \\ \hline
1 & 1 & 3178575482104847440540 & 89170432235101255811 & 14 & 1 & 9724543986974394731720 & 401979764881223064564 \\
1 & 2 & 3198817775300233160810 & 89891961645051704819 & 14 & 2 & 9756549341311765097580 & 402747388067767619689 \\
1 & 3 & 3207856876373431020945 & 90213829632192195259 & 14 & 3 & 9770781557435215280510 & 403088302364154486231 \\
1 & 4 & 3212176252415881951012 & 90367544630301465371 & 14 & 4 & 9777570136630441371975 & 403250819494862011905 \\
1 & 5 & 3216379871400054881080 & 90517077802661290760 & 14 & 5 & 9784169312184365463440 & 403408743749096744127 \\
2 & 1 & 5012581250964182591636 & 125107783345739678133 & 15 & 1 & 10118717199460471836367 & 411091458435509791000 \\
2 & 2 & 5039066360613103887454 & 125863465447569821812 & 15 & 2 & 10150876970946357754550 & 411858278101699148257 \\
2 & 3 & 5050874139886403535363 & 126199763830021123333 & 15 & 3 & 10165177435687025713641 & 412198717570229877907 \\
2 & 4 & 5056512601254401359317 & 126360210698496609265 & 15 & 4 & 10171998481631332693187 & 412360983963443968495 \\
2 & 5 & 5061997570561913183272 & 126516198142779493490 & 15 & 5 & 10178629165399557672733 & 412518649836772085782 \\
3 & 1 & 5823279871028428954124 & 223568480402469751205 & 16 & 1 & 10483761656981803163677 & 421388771449204670420 \\
3 & 2 & 5851621672129670431185 & 224424814992703722731 & 16 & 2 & 10516168389131097745515 & 422132862174941037150 \\
3 & 3 & 5864252758695961169716 & 224805966351774774426 & 16 & 3 & 10530576240838930036434 & 422463286526408139121 \\
3 & 4 & 5870283441981610538981 & 224987830333985629809 & 16 & 4 & 10537448003052798181894 & 422620795276012905550 \\
3 & 5 & 5876149396211885908247 & 225164652151472150962 & 16 & 5 & 10544127681425004327353 & 422773848117583236939 \\
4 & 1 & 6120273495657013210316 & 294150476065882214600 & 17 & 1 & 10957020550854069762754 & 430759922867685825175 \\
4 & 2 & 6149008943702313815474 & 295043574797158691071 & 17 & 2 & 10989930743429046644131 & 431499298944237517380 \\
4 & 3 & 6161810941826759118053 & 295441135489080054260 & 17 & 3 & 11004559840090617084819 & 431827552772716313069 \\
4 & 4 & 6167922287281483769343 & 295630843207548892086 & 17 & 4 & 11011536585119086305163 & 431984011008510243311 \\
4 & 5 & 6173866131628404420632 & 295815301280876850469 & 17 & 5 & 11018317984997713525508 & 432136033490212413752 \\
5 & 1 & 6577180324878107709852 & 316527379311095748626 & 18 & 1 & 11241037564978328243177 & 437416801110919607660 \\
5 & 2 & 6607054265846094564777 & 317422145466673024347 & 18 & 2 & 11273765437885119364765 & 438135209800355539880 \\\end{tabular}}\end{center}
\begin{center}{\scriptsize\setlength{\tabcolsep}{3pt}\begin{tabular}{rrrrrrrr}
$j$ & $i$ & $10^{24}T_{ij}^{\rm lo}$ & $10^{24}L_{ij}$ & $j$ & $i$ & $10^{24}T_{ij}^{\rm lo}$ & $10^{24}L_{ij}$ \\ \hline
5 & 3 & 6620354823581187992240 & 317820024474300576436 & 18 & 3 & 11288314108678816925559 & 438454227755019679002 \\
5 & 4 & 6626702372030454705972 & 318009797435953128406 & 18 & 4 & 11295252626518133705956 & 438606299105804273421 \\
5 & 5 & 6632874857303859419703 & 318194266895207054792 & 18 & 5 & 11301996947525612486353 & 438754068381292518717 \\
6 & 1 & 6834213456154658066891 & 324537878981453386180 & 19 & 1 & 11651307771269640045398 & 445321525434212462364 \\
6 & 2 & 6864033978018576100336 & 325415362788047984146 & 19 & 2 & 11684121069442659068097 & 446035356581211189033 \\
6 & 3 & 6877311385708160117059 & 325805540122159072818 & 19 & 3 & 11698708298936548579446 & 446352303687393658968 \\
6 & 4 & 6883648017630458125420 & 325991636736472265674 & 19 & 4 & 11705665327663448335121 & 446503380060720673268 \\
6 & 5 & 6889809967172338133781 & 326172530966610965083 & 19 & 5 & 11712427715171424090795 & 446650177789929964232 \\
7 & 1 & 7033575546985380963289 & 330187304908630313474 & 20 & 1 & 12067337051842095970220 & 454112719334684348915 \\
7 & 2 & 7063381311958689444933 & 331050181382244679446 & 20 & 2 & 12100247195240455955329 & 454824856940716916606 \\
7 & 3 & 7076652395879059685755 & 331433871553420241552 & 20 & 3 & 12114876267489941947884 & 455140959358837929766 \\
7 & 4 & 7082986061027996806166 & 331616876075705848880 & 20 & 4 & 12121853000344965944162 & 455291613910004638271 \\
7 & 5 & 7089145156625597926577 & 331794765955032258547 & 20 & 5 & 12128634388069005940439 & 455437990162107653012 \\
8 & 1 & 7512732750720164349535 & 344745786201766608398 & 21 & 1 & 12434146053498351297530 & 463598816508689479819 \\
8 & 2 & 7543120707584882524302 & 345591125412403495986 & 21 & 2 & 12467193245924969946295 & 464288604054950039647 \\
8 & 3 & 7556646315527749611686 & 345966868633761878486 & 21 & 3 & 12481881714213608270677 & 464594885461856980625 \\
8 & 4 & 7563100477014904155377 & 346146052532224463113 & 21 & 4 & 12488886456353477432868 & 464740880188079241541 \\
8 & 5 & 7569376156492186699069 & 346320210443913304039 & 21 & 5 & 12495694876799556595060 & 464882741639364715136 \\
9 & 1 & 7787778489041219901597 & 352222916950431839636 & 22 & 1 & 12820323771745213754633 & 469765432616232548875 \\
9 & 2 & 7818428193862057852395 & 353057949074912753938 & 22 & 2 & 12853445747755941631949 & 470448904090889448013 \\
9 & 3 & 7832068265717239827794 & 353429053689578380905 & 22 & 3 & 12868167476545462570607 & 470752353978244497741 \\
9 & 4 & 7838576623357957815494 & 353606013946856202086 & 22 & 4 & 12875188084661900039936 & 470896993463826928010 \\\end{tabular}}\end{center}
\begin{center}{\scriptsize\setlength{\tabcolsep}{3pt}\begin{tabular}{rrrrrrrr}
$j$ & $i$ & $10^{24}T_{ij}^{\rm lo}$ & $10^{24}L_{ij}$ & $j$ & $i$ & $10^{24}T_{ij}^{\rm lo}$ & $10^{24}L_{ij}$ \\ \hline
9 & 5 & 7844904743442577803193 & 353778003663042926752 & 22 & 5 & 12882011929119677509265 & 471037534707737278129 \\
10 & 1 & 8182009935874101220264 & 363602382229955952996 & 23 & 1 & 13205375891291792386717 & 477655579671926856938 \\
10 & 2 & 8212887026295300830396 & 364442522909231733235 & 23 & 2 & 13239021635738964580075 & 478338527346457827618 \\
10 & 3 & 8226625626379739635462 & 364815591929962158358 & 23 & 3 & 13253973306087579676754 & 478641683879188472111 \\
10 & 4 & 8233180442744513037995 & 364993425693170716777 & 23 & 4 & 13261102975707581225093 & 478786170950231163501 \\
10 & 5 & 8239553399249802440528 & 365166226193561480681 & 23 & 5 & 13268032464448322773433 & 478926556487776848372 \\
11 & 1 & 8559252939172481029824 & 373373851084438270395 & 24 & 1 & 13626416646835858776763 & 485438036728629154544 \\
11 & 2 & 8590561729304593544735 & 374179913572253440922 & 24 & 2 & 13659729594752510165144 & 486103834589447679478 \\
11 & 3 & 8604489213302327802191 & 374538005312208254418 & 24 & 3 & 13674535959433879859334 & 486399436758602746614 \\
11 & 4 & 8611133483022336930919 & 374708732401558770640 & 24 & 4 & 13681596878274323706429 & 486540335591787498156 \\
11 & 5 & 8617593008070654059647 & 374874647280050320566 & 24 & 5 & 13688459872718291553525 & 486677242200372982514 \\
12 & 1 & 9021637438751794690854 & 385052729545776042365 & 25 & 1 & 13993290110099578104073 & 494435499050449751897 \\
12 & 2 & 9053591516799342036280 & 385850711937720063680 & 25 & 2 & 14026645637590080156109 & 495094224078658856056 \\
12 & 3 & 9067801911479124708993 & 386205118479902772888 & 25 & 3 & 14041470149931580182127 & 495386653901580387260 \\
12 & 4 & 9074580286028393045350 & 386374068976346363961 & 25 & 4 & 14048539561320039195136 & 495526034024665746087 \\
12 & 5 & 9081169665246449381707 & 386538245545436372788 & 25 & 5 & 14055410712167796208145 & 495661460970943676743 \\
13 & 1 & 9436954566253736018947 & 395340577915091884063 & 26 & 1 & 14369577569035177266089 & 521326018028599279106 \\
13 & 2 & 9468820445201994028420 & 396118148851978807496 & 26 & 2 & 14403026230103687899133 & 521959220962194444536 \\
13 & 3 & 9482992593940437033156 & 396463511770541874778 & 26 & 3 & 14417891580018266215656 & 522240404957835234003 \\
13 & 4 & 9489752928415321535525 & 396628155810737357420 & 26 & 4 & 14424980350309112373917 & 522374442836135361834 \\
13 & 5 & 9496324893777082037893 & 396788150576031642345 & 26 & 5 & 14431870247148648532178 & 522504689955816572505 \\\end{tabular}}\end{center}
\end{proof}

\subsection{Complement bounds at the first three lower cutoffs}

We begin the complementary-mass bounds at the lower cutoffs $0.4015$, $0.404$, and $0.406$.

\begin{lemma}[Complement bounds at the first three lower cutoffs]
In the indicated deletion cases and cutoffs, the following integers bound the complementary masses from above in units of $10^{-24}$.
\begin{center}{\scriptsize\setlength{\tabcolsep}{3pt}\begin{tabular}{rrrrr}
$j$ & $i$ & 0.4015 & 0.404 & 0.406 \\ \hline
1 & 1 & -- & 787626844945645493363 & 450869048308917440817 \\
1 & 2 & -- & 796281918767639240045 & 456839139935400161225 \\
1 & 3 & -- & 800159259832833113385 & 459519106748581521429 \\
1 & 4 & -- & 802014645768191050056 & 460802651647616201531 \\
1 & 5 & -- & 803821869823498986726 & 462053559243696881633 \\
2 & 1 & -- & 4124472159704529694550 & 1759928012268242644459 \\
2 & 2 & -- & 4147675816153981541825 & 1773495544871243966688 \\
2 & 3 & -- & 4158027533180415465463 & 1779560687515041627803 \\
2 & 4 & -- & 4162972125659917427282 & 1782460316068908458360 \\
2 & 5 & -- & 4167782981442063389100 & 1785283066378059288918 \\
3 & 1 & 5431617375670176595289 & 4903148444711487692921 & 4535156893405547334087 \\
3 & 2 & 5458338976761871892934 & 4928196964360877539382 & 4559328384715577001130 \\
3 & 3 & 5470253322273583541756 & 4939367755089550462612 & 4570106926861048834652 \\
3 & 4 & 5475942906098835366167 & 4944702763584288924227 & 4575254370029737751413 \\
3 & 5 & 5481477748394369190578 & 4949892978170193385842 & 4580261968774682668174 \\
4 & 1 & 5756428535516483425413 & 5230150597452824523045 & 4852215707214614164211 \\
4 & 2 & 5784296565258669138119 & 5256339505175394784567 & 4876790500778056246316 \\
4 & 3 & 5796711702530732994472 & 5268008450155563915328 & 4887745361980188287368 \\
4 & 4 & 5802638284324550922649 & 5273579208677316480709 & 4892976278336205307894 \\
4 & 5 & 5808402376834166850825 & 5278997466485473046089 & 4898064640247650328421 \\
5 & 1 & 6144325101331223351017 & 5597512518965578448650 & 5214058376623734089815 \\
5 & 2 & 6172570134324518026526 & 5624075216330533672974 & 5239738048303909134723 \\
5 & 3 & 6185150148829516364280 & 5635907635379499285136 & 5251175600137243657176 \\
5 & 4 & 6191154798812925533157 & 5641555798181473091217 & 5256634958603025918403 \\
5 & 5 & 6196994432178362702034 & 5647048954721482897299 & 5261944300948582179630 \\
6 & 1 & 6442363216690703111328 & 5844447268761994805689 & 5416812177141942214242 \\
6 & 2 & 6470967015864624666992 & 5871354460900911208533 & 5442831361733788321363 \\
6 & 3 & 6483704561136675444824 & 5883337471803927409955 & 5454417106740661374924 \\
6 & 4 & 6489783933903131833740 & 5889056924337946510666 & 5459946572664265901704 \\
6 & 5 & 6495695952293548222656 & 5894619053904527611377 & 5465323715631130428484 \\
7 & 1 & 6639312226462160124032 & 5993924183639379702086 & 5591034114000713226946 \\\end{tabular}}\end{center}
\begin{center}{\scriptsize\setlength{\tabcolsep}{3pt}\begin{tabular}{rrrrr}
$j$ & $i$ & 0.4015 & 0.404 & 0.406 \\ \hline
7 & 2 & 6668241135219242186047 & 6021152319032210553129 & 5616637141181959840419 \\
7 & 3 & 6681120864992420217055 & 6033275583563814978651 & 5628041409861106147155 \\
7 & 4 & 6687267561579652232559 & 6039061422655821191412 & 5633485058964130300524 \\
7 & 5 & 6693244724580408248063 & 6044687775862137404172 & 5638779231028540453892 \\
8 & 1 & 7059406112185225990701 & 6465320008073663088333 & 6036929858698452729498 \\
8 & 2 & 7088902536531331986051 & 6493124019360035632499 & 6063105057362249094247 \\
8 & 3 & 7102029562903401983726 & 6505499050147880904582 & 6074759586553775276622 \\
8 & 4 & 7108293162601244982563 & 6511404080736564540623 & 6080321738375691367809 \\
8 & 5 & 7114383328099697981401 & 6517145755797852176665 & 6085730580581695458996 \\
9 & 1 & 7363054480374368124293 & 6714306018943872640395 & 6245024580358105227207 \\
9 & 2 & 7392820460777506186439 & 6742369035002726960592 & 6271450638002783840810 \\
9 & 3 & 7406065918929024217512 & 6754857331941351120690 & 6283214504231778147612 \\
9 & 4 & 7412385710519853233048 & 6760815991960804200740 & 6288828347527043301013 \\
9 & 5 & 7418530319192162248585 & 6766609559502971280789 & 6294287159638338454414 \\
10 & 1 & 7749103682123818613619 & 7118827242966525711251 & 6558495017112152080650 \\
10 & 2 & 7779103179024741920429 & 7147131076447889566877 & 6585878395929620120975 \\
10 & 3 & 7792450326471936573834 & 7159724809100013494690 & 6598059056675651141138 \\
10 & 4 & 7798818175008959900536 & 7165733417025985458596 & 6603869852231181651219 \\
10 & 5 & 7805009228553243227238 & 7171575330665749422502 & 6609518998180472161300 \\
11 & 1 & 8112721583102907601438 & 7463777072797250699070 & 6882474292752319773904 \\
11 & 2 & 8143150418288980402156 & 7492507137395330048604 & 6909538793373588660856 \\
11 & 3 & 8156685269615327802515 & 7505287217237694723371 & 6921580500041898104331 \\
11 & 4 & 8163141981616079502695 & 7511384046707857060755 & 6927325608212977826069 \\
11 & 5 & 8169419013884495202875 & 7517311318216043398139 & 6932911258262039547807 \\
12 & 1 & 8509075149812386332019 & 7839287539926439429651 & 7359722467902125070817 \\
12 & 2 & 8539699767855589498029 & 7868212614608487144477 & 7387754254634352606225 \\
12 & 3 & 8553320367846755081033 & 7881078105698248001889 & 7400220397676018373930 \\
12 & 4 & 8559817707812703872536 & 7887215403484007430596 & 7406166771012506257782 \\
12 & 5 & 8566134069015380664038 & 7893181849515568859302 & 7411947352305530141634 \\
13 & 1 & 8907087307392065660113 & 8216532002472622757745 & 7721802467898528398910 \\
13 & 2 & 8938058694811473490169 & 8245803557974919136617 & 7749433457234254598365 \\\end{tabular}}\end{center}
\begin{center}{\scriptsize\setlength{\tabcolsep}{3pt}\begin{tabular}{rrrrr}
$j$ & $i$ & 0.4015 & 0.404 & 0.406 \\ \hline
13 & 3 & 8951830969980803405197 & 8258820598250098326053 & 7761724863940666698093 \\
13 & 4 & 8958400131355298362711 & 8265029657830737920771 & 7767588616553522747956 \\
13 & 5 & 8964785991486599320225 & 8271065545133407515489 & 7773289322478434797820 \\
14 & 1 & 9239099073939018125076 & 8485256517889209222708 & 7893235584907469592107 \\
14 & 2 & 9270226193110382187613 & 8514683274953913834061 & 7920992216311546388160 \\
14 & 3 & 9284066676433580218882 & 8527768291885285139738 & 7933336831052038786186 \\
14 & 4 & 9290668155241480234516 & 8534009559365829792576 & 7939225409311815985199 \\
14 & 5 & 9297085299624606250151 & 8540076624981038445415 & 7944949912486423184213 \\
15 & 1 & 9571596163537967942756 & 8845884931010735040388 & 8240948443482210580447 \\
15 & 2 & 9602868024199593914134 & 8875455981141471560582 & 8269603427109306870670 \\
15 & 3 & 9616771935597660899823 & 8888604230351379820679 & 8282341004544872015781 \\
15 & 4 & 9623403474081458392668 & 8894875464866471950728 & 8288415664874199588337 \\
15 & 5 & 9629849721455039885512 & 8900971543870704080776 & 8294320236416001160893 \\
16 & 1 & 9972145128261162673338 & 9225335269020385770970 & 8686736968296663412136 \\
16 & 2 & 10003675575498705010007 & 9255164378180050656455 & 8714924235177956118204 \\
16 & 3 & 10017692657669750178341 & 9268425567819087099197 & 8727459234057079471237 \\
16 & 4 & 10024377798933292762508 & 9274750296126360320569 & 8733438391760685147754 \\
16 & 5 & 10030875924302527346676 & 9280898147714977541940 & 8739250806986558824271 \\
17 & 1 & 10373291158272219403920 & 9605000375342544501552 & 9050513526867942142718 \\
17 & 2 & 10404937774453936105879 & 9634946094562995752328 & 9079564283104213214076 \\
17 & 3 & 10419005843314331456859 & 9648258463496970377715 & 9092476572616628749755 \\
17 & 4 & 10425715164858507132349 & 9654607463216522690409 & 9098634301836377517595 \\
17 & 5 & 10432236711188704807839 & 9660778823907371003103 & 9104619463093398285435 \\
18 & 1 & 10705816664567341636532 & 9913114008479320734164 & 9223419804669415103563 \\
18 & 2 & 10736919485676062454798 & 9942516173548204101246 & 9251897773718514655344 \\
18 & 3 & 10750750339691441863930 & 9955591432831148784786 & 9264558327499970431234 \\
18 & 4 & 10757347469985132568497 & 9961828291072920126557 & 9270596600433014319180 \\
18 & 5 & 10763760535413669273063 & 9967891219001579468327 & 9276466013095966207125 \\
19 & 1 & 11045303773947904391999 & 10241091314276568784196 & 9581881437722891494913 \\
19 & 2 & 11077246561896850587998 & 10271333057847044176293 & 9610467317975586242370 \\
19 & 3 & 11091444426064782685998 & 10284775120481427872342 & 9623176174055040616098 \\\end{tabular}}\end{center}
\begin{center}{\scriptsize\setlength{\tabcolsep}{3pt}\begin{tabular}{rrrrr}
$j$ & $i$ & 0.4015 & 0.404 & 0.406 \\ \hline
19 & 4 & 11098215261572547734998 & 10291185578199880720366 & 9629237552296401802962 \\
19 & 5 & 11104796365143412783998 & 10297416437182127568391 & 9635129465478126989826 \\
20 & 1 & 11450033106028851014657 & 10623965487131024112289 & 9931679420783462714300 \\
20 & 2 & 11482060780958070521985 & 10654294120746498168433 & 9961087567333441071449 \\
20 & 3 & 11496295936851401275649 & 10667774386948346196505 & 9974154970922046250024 \\
20 & 4 & 11503084465164089652481 & 10674202976800373210541 & 9980385894765566839312 \\
20 & 5 & 11509682710404906029313 & 10680451407186170224577 & 9986441727946097428599 \\
21 & 1 & 11855862139148623745239 & 11006841837409848842871 & 10392967856073232484036 \\
21 & 2 & 11888037708365219617858 & 11036936601142555264306 & 10421804223917968726054 \\
21 & 3 & 11902337703245334554167 & 11050315015909549475023 & 10434623872857743847063 \\
21 & 4 & 11909156966075450022322 & 11056695470438103580382 & 10440737974158618407568 \\
21 & 5 & 11915784971444515490477 & 11062897379131559685741 & 10446681064441054968072 \\
22 & 1 & 12228545198767281147988 & 11306939220856866245620 & 10576463421219216615019 \\
22 & 2 & 12260788894617272721982 & 11337483461712630368430 & 10605338735196924922528 \\
22 & 3 & 12275118870960407508979 & 11351058367738176429835 & 10618173762458326076283 \\
22 & 4 & 12281952369393918902477 & 11357531842247496460537 & 10624294795407078653160 \\
22 & 5 & 12288594173690322295976 & 11363823749029732491240 & 10630244379282239230037 \\
23 & 1 & 12593872495948627198542 & 11651436435932017125514 & 10967003076638102301456 \\
23 & 2 & 12626187864936264797812 & 11682043746494223688271 & 10996709491060150452184 \\
23 & 3 & 12640549825000230597448 & 11695646395587018969650 & 11009909023245264527548 \\
23 & 4 & 12647398602531265497265 & 11702133040163321610339 & 11016202865460957565230 \\
23 & 5 & 12654055273748126397083 & 11708437711367882251028 & 11022319797785140602912 \\
24 & 1 & 12944834265178601355976 & 12038876799167628453608 & 11275840883466077520843 \\
24 & 2 & 12977255078589552033963 & 12069594887779861680411 & 11304898650649033281264 \\
24 & 3 & 12991662859533840372957 & 12083246170705557293813 & 11317814482545460161474 \\
24 & 4 & 12998533270783792542454 & 12089755882512292100514 & 11323973989785552601579 \\
24 & 5 & 13005210837416240711951 & 12096082898277904907215 & 11329960933011613041685 \\
25 & 1 & 13358024532867072086557 & 12428271039590393184189 & 11587084103301465553588 \\
25 & 2 & 13390498460068277129836 & 12459041129125932776284 & 11616253013144461330382 \\
25 & 3 & 13404929695809149651475 & 12472715380934986572331 & 11629216966772882218779 \\
25 & 4 & 13411811260580424912295 & 12479236016352420470355 & 11635399156730380662978 \\\end{tabular}}\end{center}
\begin{center}{\scriptsize\setlength{\tabcolsep}{3pt}\begin{tabular}{rrrrr}
$j$ & $i$ & 0.4015 & 0.404 & 0.406 \\ \hline
25 & 5 & 13418499648872186173114 & 12485573631410966368378 & 11641407985717033107176 \\
26 & 1 & 13751810797889734659444 & 12763996817821733757076 & 11953748449867492126475 \\
26 & 2 & 13784377634419784989166 & 12794857096599790635614 & 11982934350600463189713 \\
26 & 3 & 13798849684299533154027 & 12808570974871208074883 & 11995905969954223721331 \\
26 & 4 & 13805750612663495236458 & 12815110411930278794518 & 12002091839279268987141 \\
26 & 5 & 13812457761125417318888 & 12821466243647693514152 & 12008104258870192252950 \\\end{tabular}}\end{center}
\end{lemma}
\begin{proof}
Use the lower-band restriction for the indicated cutoff and case in Section~\ref{app:hereditary:marked-five-prices}. Its complementary integral has the physical normalization of Section~\ref{app:hereditary:price-assembly}. The individual bounds enter the two-measure comparison separately.
\end{proof}

\subsection{Complement bounds at the next three lower cutoffs}

The next three cutoffs give separate bounds for the complementary mass in each deletion case.

\begin{lemma}[Complement bounds at the next three lower cutoffs]
In the indicated deletion cases and cutoffs, the following integers bound the complementary masses from above in units of $10^{-24}$.
\begin{center}{\scriptsize\setlength{\tabcolsep}{3pt}\begin{tabular}{rrrrr}
$j$ & $i$ & 0.408 & 0.41 & 0.412 \\ \hline
1 & 1 & 265495151597478723148 & 126309394332546005480 & 43034492120685287811 \\
1 & 2 & 269621617621709084722 & 128784155161518008219 & 44426007336280931716 \\
1 & 3 & 271477978617658265509 & 129900708915545009589 & 45050961445635753669 \\
1 & 4 & 272367888543597855902 & 130436633298981510274 & 45350340110123164645 \\
1 & 5 & 273235667334121446296 & 130959631665480010959 & 45642144227596575622 \\
2 & 1 & 304229453145003235534 & 153669558161730517865 & 53811370931257800197 \\
2 & 2 & 308606732291179853300 & 156327719908048776797 & 55337318355799700295 \\
2 & 3 & 310570671777818162183 & 157522417832608906263 & 56019035334641650344 \\
2 & 4 & 311511072820818316625 & 158094906437213970997 & 56344861623343625368 \\
2 & 5 & 312427435484272471067 & 158653018775331035730 & 56661995079615600393 \\
3 & 1 & 3300935433764689054211 & 979910704099697465868 & 69706835186362896200 \\
3 & 2 & 3320939479557075581316 & 988987076651930198802 & 71099627530041344299 \\
3 & 3 & 3329862892187697844869 & 993046018185069565269 & 71723718271579568349 \\
3 & 4 & 3334125059519291976645 & 994986830413874248503 & 72022387400214680374 \\
3 & 5 & 3338271837296060108421 & 996876373116224931736 & 72313321305405792399 \\
4 & 1 & 4410186560699085595562 & 2554018594666147442557 & 581204174789397854214 \\
4 & 2 & 4433850719803444393343 & 2570374384560407163835 & 587056703184181781321 \\
4 & 3 & 4444396536233845792233 & 2577673273622722024474 & 589676432861151744874 \\
4 & 4 & 4449431490440721491679 & 2581160105256028454793 & 590929589926094726651 \\
4 & 5 & 4454328840423209191124 & 2584552900979446885113 & 592149953976749708427 \\
5 & 1 & 4711767551043458707025 & 3163600312384257936810 & 861359836051472348467 \\
5 & 2 & 4735787150738074060537 & 3181882757269087905214 & 869170035680890522700 \\
5 & 3 & 4746487647413968737293 & 3190034583676507889417 & 872656245385081609817 \\
5 & 4 & 4751595679418044075671 & 3193927462205304881518 & 874321857087327153375 \\
5 & 5 & 4756563642376885414049 & 3197714495303485873619 & 875942655992106696934 \\
6 & 1 & 4968473546518162816253 & 3340652751435546293849 & 934864308130366705506 \\
6 & 2 & 4992849203289725224380 & 3359253884321725440773 & 942663097115794058259 \\
6 & 3 & 5003706383012173428443 & 3367545034522584014235 & 946144499008953734636 \\
6 & 4 & 5008888807701009530475 & 3371503871282438300966 & 947807872841950572824 \\
6 & 5 & 5013928879807273632506 & 3375354720853086587697 & 949426529893065411012 \\
7 & 1 & 5137202157670065712651 & 3446404514034591190247 & 992577942738219601904 \\\end{tabular}}\end{center}
\begin{center}{\scriptsize\setlength{\tabcolsep}{3pt}\begin{tabular}{rrrrr}
$j$ & $i$ & 0.408 & 0.41 & 0.412 \\ \hline
7 & 2 & 5161894473703986568976 & 3465302500448122785370 & 1000460519688513402856 \\
7 & 3 & 5172890036527578997139 & 3473723385934071582931 & 1003978625641661303331 \\
7 & 4 & 5178137962731332211220 & 3477743632480778981712 & 1005659391387839253569 \\
7 & 5 & 5183241402475903425302 & 3481653892226876380493 & 1007294885135057203807 \\
8 & 1 & 5532875131997609098897 & 3786474345487992576493 & 1130565901110884988150 \\
8 & 2 & 5558134632087117648346 & 3805906629987175864739 & 1138825907823226482225 \\
8 & 3 & 5569378166033074923070 & 3814561127531379508862 & 1142509132117703229262 \\
8 & 4 & 5574743488059815560432 & 3818691975886812330923 & 1144268091760358602781 \\
8 & 5 & 5579960512908570197794 & 3822709249660351152985 & 1145979255049985976300 \\
9 & 1 & 5759239926192782650959 & 3965262500124708128555 & 1210049968999624540212 \\
9 & 2 & 5784754882861234976439 & 3984935764524041192832 & 1218480835283783810318 \\
9 & 3 & 5796110133703425139178 & 3993695657984457724971 & 1222238838721059445371 \\
9 & 4 & 5801528352128655220548 & 3997876411956523991040 & 1224033217604802262897 \\
9 & 5 & 5806796560479595301918 & 4001941976589354257109 & 1225778660731409080424 \\
10 & 1 & 6127013486952551605510 & 4259050754792689199412 & 1344609215951305611069 \\
10 & 2 & 6152764061902955408265 & 4279677529561715799117 & 1353869072538444416603 \\
10 & 3 & 6164222366627724309642 & 4288854043223740098970 & 1357989326741831819370 \\
10 & 4 & 6169689382325000760331 & 4293231982543003248896 & 1359955165986985520754 \\
10 & 5 & 6175004809432789211019 & 4297488299292080398823 & 1361866480378957222137 \\
11 & 1 & 6440521779880824709634 & 4503389187857202187230 & 1448887812010484598887 \\
11 & 2 & 6466694721884652064451 & 4523685162027306280844 & 1457760841551040898330 \\
11 & 3 & 6478337798346508741860 & 4532717478669975327652 & 1461712435799803048052 \\
11 & 4 & 6483892313827126080564 & 4537027242009410851055 & 1463598524387991122913 \\
11 & 5 & 6489292415189197419268 & 4541217651102196374459 & 1465432736255837197774 \\
12 & 1 & 6743090349737822742380 & 4772677901033966917811 & 1568462335866295329469 \\
12 & 2 & 6769445400416378113570 & 4793157607307789376717 & 1577635668286631994203 \\
12 & 3 & 6781167584637300799164 & 4802270410871710606170 & 1581718647978120326570 \\
12 & 4 & 6786759443923832141962 & 4806618312573919220896 & 1583666957646317492754 \\
12 & 5 & 6792195611048767484759 & 4810845642691889835622 & 1585561383010778658937 \\
13 & 1 & 7124507048725688768309 & 5043402791847916245905 & 1689424654053748657562 \\
13 & 2 & 7151215295402797152463 & 5064208464686167368857 & 1698665093765337986343 \\\end{tabular}}\end{center}
\begin{center}{\scriptsize\setlength{\tabcolsep}{3pt}\begin{tabular}{rrrrr}
$j$ & $i$ & 0.408 & 0.41 & 0.412 \\ \hline
13 & 3 & 7163092631191594344541 & 5073463860256652930333 & 1702777639242584650733 \\
13 & 4 & 7168758098750104940579 & 5077879285650169711071 & 1704739994064061982928 \\
13 & 5 & 7174265579811197536618 & 5082171958004020491809 & 1706648037961189315124 \\
14 & 1 & 7410191583465363116966 & 5232051540585868710868 & 1787309876997793122525 \\
14 & 2 & 7437052619425827675449 & 5253004720464942066301 & 1796656879482678683787 \\
14 & 3 & 7448996766872575954691 & 5262324733017905744018 & 1800816164368363464419 \\
14 & 4 & 7454693867442859094311 & 5266770776676309582877 & 1802800678651839854734 \\
14 & 5 & 7460231956329648233932 & 5271093089869673421735 & 1804730182151174245050 \\
15 & 1 & 7696139371680053050953 & 5494069802310668528549 & 1891082104884224940206 \\
15 & 2 & 7723146059982239576429 & 5515160564381895792823 & 1900835753059880410309 \\
15 & 3 & 7735154144930885839167 & 5524540879031668424960 & 1905172821753700145360 \\
15 & 4 & 7740881569880628970536 & 5529015503304425741028 & 1907241503312060012886 \\
15 & 5 & 7746449032238482101906 & 5533365488960351057097 & 1909252441924131880411 \\
16 & 1 & 8040489542742139548923 & 5765725446415751259130 & 2009193596273839670788 \\
16 & 2 & 8067749555333790323384 & 5787063407121722888695 & 2018822179770823506181 \\
16 & 3 & 8079868289932768710614 & 5796551920205881703478 & 2023104904854685423878 \\
16 & 4 & 8085648077454337904230 & 5801077794588390110869 & 2025147929493274382726 \\
16 & 5 & 8091266189369911097845 & 5805477382770046518260 & 2027134087214545341575 \\
17 & 1 & 8338262533405776876233 & 6036869280422499989712 & 2129454586888198401369 \\
17 & 2 & 8365627265569230314349 & 6058319898425469984568 & 2139324226570162602054 \\
17 & 3 & 8377791280134799033407 & 6067857864901738981996 & 2143712468098794702396 \\
17 & 4 & 8383592397898791392937 & 6072407194082824480710 & 2145805473859434752567 \\
17 & 5 & 8389231082658843752466 & 6076829501549225979423 & 2147840006759066802738 \\
18 & 1 & 8663685540749540628422 & 6258003286332800222324 & 2244217674473096633981 \\
18 & 2 & 8690519443247099942633 & 6279652190664508333486 & 2254078384557766950972 \\
18 & 3 & 8702452723359773599739 & 6289276958721129389067 & 2258462950579635109467 \\
18 & 4 & 8708144889641737428292 & 6293867405544149916857 & 2260554264603026188715 \\
18 & 5 & 8713678333021307256844 & 6298329510351788444648 & 2262587190203731267962 \\
19 & 1 & 8961819722748992794760 & 6490852822670478272356 & 2329833517670898684013 \\
19 & 2 & 8989495551288438192140 & 6512592860720146408534 & 2339763748052401026020 \\
19 & 3 & 9001796771483785890830 & 6522257637247200476622 & 2344178885435192197023 \\\end{tabular}}\end{center}
\begin{center}{\scriptsize\setlength{\tabcolsep}{3pt}\begin{tabular}{rrrrr}
$j$ & $i$ & 0.408 & 0.41 & 0.412 \\ \hline
19 & 4 & 9007663098755981740175 & 6526867060023734510667 & 2346284710228562782524 \\
19 & 5 & 9013365030740271589520 & 6531347546149360544711 & 2348331698483427368026 \\
20 & 1 & 9308909020289258122853 & 6763361616664857600449 & 2452613171015432012106 \\
20 & 2 & 9336671942735926184280 & 6785187871597188400673 & 2462879524460477018159 \\
20 & 3 & 9349011455511488214993 & 6794890557767542800785 & 2467441688501514521186 \\
20 & 4 & 9354895957033786230350 & 6799517973606961000841 & 2469617135248767272699 \\
20 & 5 & 9360615501156150245706 & 6804015896628887200898 & 2471731495150084024212 \\
21 & 1 & 9656317441639993682776 & 7037206898894368331031 & 2571359022035152742688 \\
21 & 2 & 9684222125344432524164 & 7059181447576043496546 & 2581472026335382114032 \\
21 & 3 & 9696623315109382944857 & 7068949147151026079303 & 2585967496865777799704 \\
21 & 4 & 9702536952486477155204 & 7073607380033955370682 & 2588111443317901642540 \\
21 & 5 & 9708284647859745365551 & 7078135143002218662061 & 2590195370696493485376 \\
22 & 1 & 9977848142393858139879 & 7247602398738395733780 & 2681034101710558145438 \\
22 & 2 & 10005827417798224209818 & 7269645339409832600670 & 2691203156831483218156 \\
22 & 3 & 10018261784281295244787 & 7279443136310891034115 & 2695723336139640754515 \\
22 & 4 & 10024191247993013762272 & 7284115659618008250838 & 2697879023415656522695 \\
22 & 5 & 10029954329036834279757 & 7288657274535521467560 & 2699974336805314290875 \\
23 & 1 & 10240821026066495136079 & 7494382933364556613675 & 2773571646582417025332 \\
23 & 2 & 10268865594563941704118 & 7516489574846183920512 & 2783988893561798537998 \\
23 & 3 & 10281328786636042988138 & 7526315390374529573930 & 2788617646177407294331 \\
23 & 4 & 10287271956279008630148 & 7531001214130307400639 & 2790824748478469672497 \\
23 & 5 & 10293048334488650272158 & 7535555719573499227349 & 2792969816285562050663 \\
24 & 1 & 10592687589334822464172 & 7770273451062897941768 & 2895844625980932353425 \\
24 & 2 & 10620840922489053696258 & 7792491654808715912651 & 2906157731047796530137 \\
24 & 3 & 10633351869282307312301 & 7802366446582897898093 & 2910741276580957618494 \\
24 & 4 & 10639317690202567120323 & 7807075499582337890814 & 2912927045132534162672 \\
24 & 5 & 10645116010669130928344 & 7811652506283539883535 & 2915051513486268706850 \\
25 & 1 & 10945047004132160489319 & 10202261411217373564153 & 3016705742945917084007 \\
25 & 2 & 10973250439480464733978 & 10228795801441287346229 & 3027307152205993626010 \\
25 & 3 & 10985783488871216856307 & 10240588957677840237267 & 3032016844172354897012 \\
25 & 4 & 10991759815628512917472 & 10246212843955007682786 & 3034262354958162532512 \\\end{tabular}}\end{center}
\begin{center}{\scriptsize\setlength{\tabcolsep}{3pt}\begin{tabular}{rrrrr}
$j$ & $i$ & 0.408 & 0.41 & 0.412 \\ \hline
25 & 5 & 10997568326502102978637 & 10251679037787499128305 & 3036444639303120168013 \\
26 & 1 & 11241626740310337651335 & 10485601202632240137040 & 9745889409338782506439 \\
26 & 2 & 11269182835090916477002 & 10512221027749815205560 & 9770839643872583759658 \\
26 & 3 & 11281433407408642889836 & 10524051734548277739819 & 9781930182111797386267 \\
26 & 4 & 11287276116223898096253 & 10529693440251444006949 & 9787219309137380199572 \\
26 & 5 & 11292955415998599302669 & 10535176900757408274079 & 9792360314118581012877 \\\end{tabular}}\end{center}
\end{lemma}
\begin{proof}
Use the lower-band restriction for the indicated cutoff and case in Section~\ref{app:hereditary:marked-five-prices}. Its complementary integral has the physical normalization of Section~\ref{app:hereditary:price-assembly}. The individual bounds enter the two-measure comparison separately.
\end{proof}

\subsection{Complement bounds at the last lower cutoff}

At the endpoint $0.41361$ the table gives a zero upper bound in each listed case.

\begin{lemma}[Complement bounds at the last lower cutoff]
In the indicated deletion cases and cutoffs, the following integers bound the complementary masses from above in units of $10^{-24}$.
\begin{center}{\scriptsize\setlength{\tabcolsep}{3pt}\begin{tabular}{rrr}
$j$ & $i$ & 0.41361 \\ \hline
1 & 1 & 0 \\
1 & 2 & 0 \\
1 & 3 & 0 \\
1 & 4 & 0 \\
1 & 5 & 0 \\
2 & 1 & 0 \\
2 & 2 & 0 \\
2 & 3 & 0 \\
2 & 4 & 0 \\
2 & 5 & 0 \\
3 & 1 & 0 \\
3 & 2 & 0 \\
3 & 3 & 0 \\
3 & 4 & 0 \\
3 & 5 & 0 \\
4 & 1 & 0 \\
4 & 2 & 0 \\
4 & 3 & 0 \\
4 & 4 & 0 \\
4 & 5 & 0 \\
5 & 1 & 0 \\
5 & 2 & 0 \\
5 & 3 & 0 \\
5 & 4 & 0 \\
5 & 5 & 0 \\
6 & 1 & 0 \\
6 & 2 & 0 \\
6 & 3 & 0 \\
6 & 4 & 0 \\
6 & 5 & 0 \\
7 & 1 & 0 \\\end{tabular}}\end{center}
\begin{center}{\scriptsize\setlength{\tabcolsep}{3pt}\begin{tabular}{rrr}
$j$ & $i$ & 0.41361 \\ \hline
7 & 2 & 0 \\
7 & 3 & 0 \\
7 & 4 & 0 \\
7 & 5 & 0 \\
8 & 1 & 0 \\
8 & 2 & 0 \\
8 & 3 & 0 \\
8 & 4 & 0 \\
8 & 5 & 0 \\
9 & 1 & 0 \\
9 & 2 & 0 \\
9 & 3 & 0 \\
9 & 4 & 0 \\
9 & 5 & 0 \\
10 & 1 & 0 \\
10 & 2 & 0 \\
10 & 3 & 0 \\
10 & 4 & 0 \\
10 & 5 & 0 \\
11 & 1 & 0 \\
11 & 2 & 0 \\
11 & 3 & 0 \\
11 & 4 & 0 \\
11 & 5 & 0 \\
12 & 1 & 0 \\
12 & 2 & 0 \\
12 & 3 & 0 \\
12 & 4 & 0 \\
12 & 5 & 0 \\
13 & 1 & 0 \\
13 & 2 & 0 \\\end{tabular}}\end{center}
\begin{center}{\scriptsize\setlength{\tabcolsep}{3pt}\begin{tabular}{rrr}
$j$ & $i$ & 0.41361 \\ \hline
13 & 3 & 0 \\
13 & 4 & 0 \\
13 & 5 & 0 \\
14 & 1 & 0 \\
14 & 2 & 0 \\
14 & 3 & 0 \\
14 & 4 & 0 \\
14 & 5 & 0 \\
15 & 1 & 0 \\
15 & 2 & 0 \\
15 & 3 & 0 \\
15 & 4 & 0 \\
15 & 5 & 0 \\
16 & 1 & 0 \\
16 & 2 & 0 \\
16 & 3 & 0 \\
16 & 4 & 0 \\
16 & 5 & 0 \\
17 & 1 & 0 \\
17 & 2 & 0 \\
17 & 3 & 0 \\
17 & 4 & 0 \\
17 & 5 & 0 \\
18 & 1 & 0 \\
18 & 2 & 0 \\
18 & 3 & 0 \\
18 & 4 & 0 \\
18 & 5 & 0 \\
19 & 1 & 0 \\
19 & 2 & 0 \\
19 & 3 & 0 \\\end{tabular}}\end{center}
\begin{center}{\scriptsize\setlength{\tabcolsep}{3pt}\begin{tabular}{rrr}
$j$ & $i$ & 0.41361 \\ \hline
19 & 4 & 0 \\
19 & 5 & 0 \\
20 & 1 & 0 \\
20 & 2 & 0 \\
20 & 3 & 0 \\
20 & 4 & 0 \\
20 & 5 & 0 \\
21 & 1 & 0 \\
21 & 2 & 0 \\
21 & 3 & 0 \\
21 & 4 & 0 \\
21 & 5 & 0 \\
22 & 1 & 0 \\
22 & 2 & 0 \\
22 & 3 & 0 \\
22 & 4 & 0 \\
22 & 5 & 0 \\
23 & 1 & 0 \\
23 & 2 & 0 \\
23 & 3 & 0 \\
23 & 4 & 0 \\
23 & 5 & 0 \\
24 & 1 & 0 \\
24 & 2 & 0 \\
24 & 3 & 0 \\
24 & 4 & 0 \\
24 & 5 & 0 \\
25 & 1 & 0 \\
25 & 2 & 0 \\
25 & 3 & 0 \\
25 & 4 & 0 \\\end{tabular}}\end{center}
\begin{center}{\scriptsize\setlength{\tabcolsep}{3pt}\begin{tabular}{rrr}
$j$ & $i$ & 0.41361 \\ \hline
25 & 5 & 0 \\
26 & 1 & 0 \\
26 & 2 & 0 \\
26 & 3 & 0 \\
26 & 4 & 0 \\
26 & 5 & 0 \\\end{tabular}}\end{center}
\end{lemma}
\begin{proof}
Use the lower-band restriction for the indicated cutoff and case in Section~\ref{app:hereditary:marked-five-prices}. Its complementary integral has the physical normalization of Section~\ref{app:hereditary:price-assembly}. The individual bounds enter the two-measure comparison separately.
\end{proof}

\subsection{The two-measure comparison}
\label{subsec:rough_two_measure}

Prefix and suffix bounds for two measures control their mixed integral after adjacent blocks are merged.

\begin{lemma}[The two-measure comparison]
For the indicated upper prefix and suffix bounds, merging adjacent blocks as below bounds the absolute mixed integral by the sum of the square roots of the two mass products over the merged blocks.
\end{lemma}
\begin{proof}
Fix the inner row $f$ and initially take a bounded exterior test $g$.
All prime and exceptional counts entering this comparison are supported on $x^{1/10}$-rough integers and have bounded multiplicity there. For the latter assertion each labelled factor exceeds a fixed power of $x$ and the number of labels is fixed. On that support multiply $B_g$ by the auxiliary test of Lemma~\ref{scs:auxiliary-identity} with constant radius $z:=1/10$. It equals one there. Expand the ordinary square on the whole presieved interval. Every retained leg has radius at most $Y_*:=0.275875$ and the elementary counting error is $O(x^{2(Y_*+z)+o(1)})=o(x/(\log x)^A)$ for every fixed $A$. Indeed, two retained divisor tuples and two auxiliary divisors have product at most $x^{2(Y_*+z)}$, and each product has at most a divisor power of assignments. The expanded coefficients are $x^{o(1)}$ by Lemma~\ref{arc:coefficients} and the auxiliary divisor formula. Each compatible progression has counting error at most one. The local Gram comparison and Lemma~\ref{lem:scs_aux_energy} give the diagonal multiplier $1/G(x^z)$, where $G(x^z):=\sum_{b\le x^z,(b,W)=1}\mu^2(b)/\varphi(b)$. The uniform auxiliary denominator bound of Lemma~\ref{sch:harmonic-divisor} makes the multiplier in prime normalization bounded by a constant depending only on $z$ and the fixed normalization. The tensor error vanishes in the presieving limit for each fixed bounded test. Thus the limiting upper rough square is at most $C\|g\|_{L^2(\nu)}^2$. The same estimate applies to the fixed inner row.

Cauchy--Schwarz in this counting measure gives $|L_f(g)|\le C_f\|g\|_2$, where the norm is that of the exterior harmonic space. Along a subsequence realizing the limiting comparison, extract limits on a countable dense space of bounded tests closed under its finitely many masks. The bound extends the resulting linear functional to $L^2(\nu)$. Write $e$ for its Riesz representative. On a mask $D$, taking the supremum over unit tests supported in $D$ identifies a uniform restricted norm bound with a bound on $\|1_De\|_2$. Thus the row estimates on masked tests constrain one representative. The same construction applies along each subsequence used for a limiting upper bound. Define
$d\mu:=|e|^2\,d\nu$, $d\sigma:=|g|^2\,d\nu$ and suppose their masses are
bounded by $A,T$. Each restriction $D_i$ has
$\mu(D_i)\le b_i$ and $\sigma(D_i^c)\le r_i$.
Adjoin two separate point masses to fill the deficits in $A,T$.
Place the new $\mu$-mass outside all $D_i$ and the new $\sigma$-mass
inside all $D_i$. The affinity $\int\sqrt{d\mu\,d\sigma}$ is unchanged.
At each prescribed $\mu$-mass $b_i$, take a set of maximal $\sigma$-mass
by ordering the points in decreasing order of $d\sigma/d\mu$, with the
singular part first. A uniform auxiliary variable splits atoms.
The sets are nested and their complement masses are at most $r_i$.
Retain increasing $b_i$ and decreasing $r_i$ and adjoin
$(b_0,r_0)=(0,T)$ and $(b_{n+1},r_{n+1})=(A,\allowbreak 0)$.
Start from successive pairs $(u,v)=(b_i-b_{i-1},r_{i-1}-r_i)$
and merge adjacent pairs by addition whenever the slopes $v/u$ increase.
For the resulting blocks the absolute mixed product is at most
$\sum\sqrt{uv}$. Indeed, use
$2\sqrt{d\mu\,d\sigma}\le a\,d\mu+a^{-1}d\sigma$
with $a=\sqrt{v/u}$ on each merged block. Abel summation uses the
$\mu$-prefix and $\sigma$-suffix bounds at the block endpoints. Limits
give the cases of vanishing mass.
\end{proof}

\subsection{The prime base and the ordinary square}
\label{app:fixed-base-annulus}

We put the projected prime contribution and the ordinary square on their common hereditary scale.

\begin{lemma}[The prime base and the ordinary square]
\label{lem:her_base_square}
For the original trial and $b=93/100$, the projected prime base and the ordinary square satisfy the following bounds in their common normalization.
\end{lemma}
\begin{proof}
Define $b:=93/100$, $\rho:=\rho_*$, $V:=0.000016238421666689$ and $S':=393216\Delta$ in physical units. For $y\ge0$ define $s(y):=10^{-18}\lceil10^{18}\sqrt y\rceil$. The successive deletion endpoints are $v_i=n_iV/16$ with $n_i=8,\allowbreak 12,\allowbreak 14,\allowbreak 15,\allowbreak 16$ and $v_0=0$. Denote by $J_0^-,J_+^-,J_+^+$ the three frozen endpoints $3.761461815464,\allowbreak 0.026929008632,\allowbreak 0.026929008664$.

Use the undeleted hereditary polynomial $G$ in the following integrals. Let $c,d$ be the lower endpoints of $\rho\sum_i\langle E_iF,E_iG\rangle/I(F)$ and $\rho\sum_i\|E_iG\|^2/I(F)$ through retained index $359897$. In each integral use the signed sum on its own cap and the original retained masks. For the positive square replace each lower band endpoint by its positive part. Define $c_+$ and $d_+$ by the same two sums over retained indices $355049$ to $359897$, taking upper endpoints and dividing by $\rho$. Write $c_o,d_o$ for the upper endpoints of the ordinary mixed and square integrals $\langle F,G\rangle/I(F)$ and $I(G)/I(F)$. For an individual retained interval subtract or add $4\cdot10^{-15}$ at a mixed endpoint and $2\cdot10^{-17}$ at a square endpoint. In computing $c_+$ use the finer mixed bands throughout the annulus.

The upper bounds $g,g_o,g_n,f_g$ are respectively the full squared mass of $G$ on its failed hereditary predicate, its erased square on the old and new row failure covers, and the squared mass of $F$ on the full-root hereditary failure, with the same $I(F)$ normalization. The erased squares have their prime factor $\rho$. Write $f_o$ for $135$ times the six old-row charges from the old retained masks and $f_n$ for the sum of the six new-row charges. Equivalently these two quantities are
\[
\begin{aligned}
 f_o/135={}&.000000001134642+.000000708892632+.000000016685877962\\
           &+.000001823079606+.000006100355868+.000000074498543486,\\
 f_n={}&.000000085274201+.000006533876105+.000007879338714\\
       &+.000016646529423+.000000421836289093+.000013299308095601 .
\end{aligned}
\]
For the four other failures the following recursion bounds a discarded mass on each retained radial band. Let $y$ be the upper endpoint in grid units, including $d-1$ endpoint steps in dimension $d$. Let $M$ bound the unmarked band and $M_{q,B}$ its tilted mass with the uniform multiplier of Section~\ref{app:fixed-hereditary-projection}. Partition offender indices by the endpoints $a_0$, $140306$, the available tilt cutoffs strictly between them, all $a_0+2200k$ in this interval, and all intervening members of $4,\allowbreak 8,\allowbreak 16,\allowbreak 32,\allowbreak 64,\allowbreak 128,\allowbreak 256,\allowbreak 500,\allowbreak 1000,\allowbreak 1600,\allowbreak 2200,\allowbreak 3200$. Define $P_0:=0$. For each endpoint $b$ take the smaller of $M$ and
\[
 \min_{a<b}(P_a+
 1_{y\ge R}\min(M,\min_{q,B} M_{q,B}
       e^{B(y-R)/\min(a,q)})),
 \qquad R=\max\{2a,\lfloor U/\Delta-\kappa b\rfloor\}.
\]
Indeed an offender in $(a,b]$ forces this much total in fragments above $a$. Sum the last $P_b$ over bands intersecting the following ranges. A lower physical radius $l$ selects $y>\lfloor l/\Delta\rfloor$ and the right endpoint selects bands starting below the indicated grid index.
\[
\begin{array}{lrrrrr}
  &d&l&\text{right index}&(U,\kappa)&a_0\\\hline
g, f_g&38&.24747&371592&(.26167960,1)&\lfloor .0142048/\Delta\rfloor\\
g_o&37&.2345338&355049&(.24912289,1.531)&2\\
g_n&37&.2359522&359898&(.25252505,1.525)&4
\end{array}
\]
For $f_g$ use the full frozen square on cap $140306$ and its six full-root tilts, with one as a bandwise unmarked ceiling. For $g$ use the hereditary full-root square. For $g_o,g_n$ use the erased hereditary square. Each positive power and each sum is enclosed upwards.

For $a>0$, let $L(a)$ bound the squared erasure frame on the part with radius at least $a$. Define $\alpha:=.0067$, divide $[a,S']$ into $400$ equal intervals $[l,r]$, and take the largest value of
\[
 \frac{38}{\rho}[(1-\sigma)\alpha\log(1+(S'-l)/\alpha)
       +\sigma(\alpha+r-a)\log(1+(S'-l+r-a)/\alpha)],
 \]
where
\[\sigma=\min(1,r/(38(r-a))).
\]
Round up on the $10^{-8}$ grid. For the logarithms define $z:=t/(2+t)$ in $\log(1+t)$ and sum the odd powers through $z^{23}/23$, bounding the remaining half-logarithm above by $z^{25}/(25(1-z^2))$. For a physical strip $[x,y]$ define
\[
 L(x,y):=\min\{(S'-x+37(y-x))/\rho,\
                  L(\lfloor1000x\rfloor/1000)\}.
\]

Write $k$ for the upper square root of the product of the residual five-prime mean and its cofactor kernel, and $Y$ for the inherited prime floor at radius $0.252526$. Let $t$ be the upper square-root endpoint of the frozen retained mass outside both the prime rectangle $y\le Y$ and the subtraction support of row $14$. Use the retained square in units of $I(F)$ before its prime factor $\rho$. In the original upper sum, charge all such bands outside the first two cap strata or above cap $186491$. In the two remaining strata apply the order-two row-$14$ test. Through retained index $371671$ the test is detected by an offender of size greater than its threshold whose upper tail plus its own size exceeds the row ceiling. Beyond that index charge the whole band. Equivalently one may integrate the indicated positive square against its violated predicate directly by Lemma~\ref{lem:trial_direct_integral}. Whole-band charges include every band with upper edge plus $36$ steps above $Y$.

Use $C_{F,i},C_{G,i},k_F,k_G$ from Section~\ref{app:fixed-hereditary-projection}, and $\Lambda=3.926265$. The projected prime numerator before the nine-interval recovery is
\[
\begin{aligned}
 N_0&=\rho(J_0^-+J_+^-)+2bc+b^2d,\\
 U_n&=s(f_n)+b s(g_n),\qquad U_o=s(f_o)+b s(g_o),\\
 A_g&=s(d_+),\qquad
 X_i=k(t+s(L(Y))s(v_i)),\\
 T_i&=s((s(J_+^+)+bA_g)^2+U_o^2/\rho)
                +s(\Lambda)(s(v_i)+b s(g)),\\
 p_{0,i}&=N_0-U_n^2
 -2(C_{F,i}+bC_{G,i}+b s(g)(k_F+b k_G))-2\rho X_i T_i,\\
 D_i&=10^{-15}\lceil10^{15}(1-v_{i-1}+
              2b(c_o+s(g f_g))+b^2d_o)\rceil .
\end{aligned}
\]
The first row expands the erased square. The triangle inequality gives the failed new-row norm $U_n$ and the old-row contribution $U_o$ to the exterior test; both profiles use their own support. The four adjoint pairings have respective amplitudes $1,b,b,b^2$. In the ordinary mixed integral the loss from discarding the joint hereditary failure is at most $s(gf_g)$ by Cauchy--Schwarz.

No term from the outer projection enters this integral. The perturbation $G_h$ vanishes at retained index $371592$ and above, so its roots have physical radius below $371630\Delta<\rho a_1$, with $a_0,a_1,\xi_1,U_1$ as in Lemma~\ref{lem:trial_outer_failure}, and no row of the second group is active. A failed row of the first group needs radius above $\rho a_0=a_C$ and an occurrence $q>\rho\xi_1$ with $T_X(q)+q>\rho U_1$. For $q>\xi_C$ the hereditary predicate at the least fragment $p\ge q$ gives $T_X(q)+q\le a_C+\xi_C<0.26168$. For $q\le\xi_C$ the radius bound gives $T_X(q)+q<0.27494$. Both are below $\rho U_1>0.27587$. Hence $G_h$ is supported in $O_{38}$ and $\langle(1-P)F,G_h\rangle=0$.
\end{proof}

\subsection{The signed inherited annulus and its nine exterior prices}

The sign of the frozen--hereditary cross term matters when estimating the contribution of the inherited annulus.

\begin{lemma}[The signed inherited annulus]
\label{lem:her_signed_annulus}
The signed frozen--hereditary cross integral gives the interval-dependent bound for the inherited annulus below.
\end{lemma}
\begin{proof}
For the inherited annulus define $R:=0.252526$. A second estimate of its norm retains the signed frozen--hereditary cross integral. Use
\[
 T'_i=\min\{T_i,\ s(J_+^++2bc_++b^2 A_g^2+U_o^2/\rho)
                         +s(\Lambda)(s(v_i)+bs(g))\}.
\]
For each of the first eight radii $x$ in Lemma~\ref{def:trial_hereditary_inputs} let $G_x$ be the sum of the upper fine-band hereditary squares divided by $\rho$ over every band $[l,r)$ satisfying $(r+36)\Delta>x$ and $l\Delta<R$. Denote by $F_{x,i}$ the upper projected frozen square on $(x,R)$, and by $a_{x,i}$ the exterior price at the inherited radius $x$. The bandwise comparison uses
\[
 S_{x,i}=s(F_{x,i})+b(s(G_x)+s(L(x,R)g)).
\]
A cell with physical left edge $l$, retained index width $w/\Delta$ and mass ceiling $m$ contributes $m$ to the unweighted strip mass $M$. Sum over bands meeting the strip, clipping $w$ to its physical width. Then the adjoint upper sum is
\[
 Q=(\sum(S'-l)m+37(\sum s(wm))^2)/\rho .
\]
Let $Q_m$ be the same sum on the portion matching the retained offender, $u$ the first-low deleted-mass ceiling and
$L'=\min\{L(x,R),\allowbreak (\max(S'-l)+37\sum w)/\rho\}$. One may use
\[
 F_{x,i}=M+v_i L'+2\min\{s(v_i Q),s(v_iL'M),
                            s(\min(v_i,u)Q)+s(v_i Q_m)\}.
\]
The matching condition retains a witness of the full-root offender among the unerased fragments; using the whole cell in the first sum and a fresh matched integral in the second keeps the two contributions on their common physical support.

Apply Lemma~\ref{lem:trial_weighted_cauchy} with total squared dual and primal bounds $a_{R,i}^2$ and $(T'_i)^2$. At the eight earlier radii impose the prefix--complement constraints $(a_{x,i}^2,S_{x,i}^2)$. Clip each bound to its total, discard dominated constraints, order the survivors by increasing dual bound and decreasing complement, and take the adjacent increments in Lemma~\ref{lem:trial_weighted_cauchy}. Merge adjacent blocks $(d,m),\allowbreak (d',m')$ whenever $md'<m'd$. If $K_i$ is the sum of $s(dm)$ over the final blocks, then the certified annular recovery is
\[
 A_i=2\rho(X_iT_i-K_i).
\]

For the core, $Y=.265873$ and $L(Y)=1.83798368$. The following directed endpoints are in units of $10^{-24}$. Mixed quantities retain their signs. The first two values bound their quantities below and the remaining entries bound theirs above.
\[
\begin{array}{rrrr}
k & 10^{24}\,k & k & 10^{24}\,k \\\hline
c & -45437678264780900000000 & f_g & 54439916431238522346 \\
d & 2221166098935580000000 & g_o & 181932946510236705 \\
c_+ & 642732186397733476217 & g_n & 452804311758783793 \\
A_g & 4330375290317357000000 & t & 97680186585622368000000 \\
c_o & -45725921114296500000000 & k & 7384023917927689000000 \\
d_o & 2858629491915820000000 & k_F & 18803933982473644288062 \\
g & 193125219761527292 & k_G & 820619573646711392702 \\
\end{array}
\]
For the ordinary square, use the lower left endpoint for the deletion and the upper mixed endpoint even though it is negative. For the annular comparison the allowed mixed rectangles depend only on the radius and the cutoff. On those rectangles the exterior price $a_{x,i}$ is the nested product bound using the integrated five-prime density and the retained outer masks. The physical suffix uses the same deleted-mass allowance $v_i$. In the order of Lemma~\ref{def:trial_hereditary_inputs}, the following tables give upper endpoints in units of $10^{-24}$, before forming the products or squares. Here $S_{x,i}$ is needed at the first eight radii only.
\[
\begin{array}{rrrr}
x\text{ index} & a_{x,1} & a_{x,2} & a_{x,3} \\\hline
1 & 79381868127134000000 & 80675149323990000000 & 81257119694894000000 \\
2 & 105576409243657000000 & 106664170353262000000 & 107157510795788000000 \\
3 & 133765859209975000000 & 134783427966622000000 & 135245722054880000000 \\
4 & 162111965947972000000 & 163136336833362000000 & 163600003210052000000 \\
5 & 190132261786718000000 & 191152572476426000000 & 191613284100419000000 \\
6 & 218017172077402000000 & 219036333569079000000 & 219495604961004000000 \\
7 & 245137534592994000000 & 246149813290971000000 & 246605295108512000000 \\
8 & 258548692329949000000 & 259583344087523000000 & 260050062936171000000 \\
9 & 272970157562619000000 & 273992894823065000000 & 274453770503588000000 \\
\end{array}
\]
\[
\begin{array}{rrr}
x\text{ index} & a_{x,4} & a_{x,5} \\\hline
1 & 81535992637533000000 & 81807820262811000000 \\
2 & 107394744767875000000 & 107626495283918000000 \\
3 & 135468210801008000000 & 135685674451013000000 \\
4 & 163822819388281000000 & 164040408216215000000 \\
5 & 191834461582625000000 & 192050321483032000000 \\
6 & 219715908421034000000 & 219930807260660000000 \\
7 & 246823643806466000000 & 247036554600362000000 \\
8 & 260274031607477000000 & 260492560695993000000 \\
9 & 274674842241871000000 & 274890489772940000000 \\
\end{array}
\]
\[
\begin{array}{rrrr}
x\text{ index} & S_{x,1} & S_{x,2} & S_{x,3} \\\hline
1 & 174047245085462611580000 & 174102104004590062580000 & 174126507176530023580000 \\
2 & 160111349468080431560000 & 160163106839293592560000 & 160186136701895823560000 \\
3 & 145367384395824433260000 & 145418265875085310260000 & 145440892412411456260000 \\
4 & 128898639788859150980000 & 128946021301049387980000 & 128967099494458543980000 \\
5 & 111367253417329782770000 & 111410308425449374770000 & 111429474571391893770000 \\
6 & 91182903734145664750000 & 91220835305324652750000 & 91237741970228726750000 \\
7 & 65994737849727241840000 & 66033136901196950840000 & 66050237155036788840000 \\
8 & 48168427448162356040000 & 48201708375595323040000 & 48216598757419206040000 \\
\end{array}
\]
\[
\begin{array}{rrr}
x\text{ index} & S_{x,4} & S_{x,5} \\\hline
1 & 174138148858802283580000 & 174149466743220176580000 \\
2 & 160197124560614937560000 & 160207807607334976560000 \\
3 & 145451685011527971260000 & 145462176500875712260000 \\
4 & 128977155224103517980000 & 128986931415251764980000 \\
5 & 111438620749573579770000 & 111447514263378641770000 \\
6 & 91245814319966680750000 & 91253666337954647750000 \\
7 & 66058398851464414840000 & 66066335902923997840000 \\
8 & 48223720095990560040000 & 48230654127242657040000 \\
\end{array}
\]
The last intermediate values are reported in units of $10^{-24}$. Upper endpoints are used for $K_i$, and lower endpoints for the product $X_iT_i$ whose previous charge is recovered.\[
\begin{array}{rrrr}
i & X_iT_i & K_i & T_i^{\prime} \\\hline
1 & 140755313164151445647 & 50189597341127000000 & 187375812154437838410604 \\
2 & 142918345320620491537 & 50664139231452000000 & 188644738761506195874410 \\
3 & 143867896993591309559 & 50874709815216000000 & 189198792619098622388556 \\
4 & 144318259894140794363 & 50975067369519000000 & 189460944092286208265130 \\
5 & 144754505263583615917 & 51072578694450000000 & 189714493375723582252926 \\
\end{array}
\]

For the projection charges themselves the directed upper endpoints are
\[
\begin{array}{rrr}
i & 10^{24}C_{F,i} & 10^{24}C_{G,i} \\\hline
1 & 28022816230219132471 & 10357117702397961581 \\
2 & 32364688279389911276 & 10681558382449560190 \\
3 & 34220838379480567365 & 10819274751024944790 \\
4 & 35093226302751332113 & 10883862280109025525 \\
5 & 35885038959795105983 & 10946033765466909352 \\
\end{array}
\]
\end{proof}

Each of the nine restrictions on the annulus carries its own exterior cost.

\begin{lemma}[The nine inherited exterior prices]
The nine annular restrictions yield the stated exterior prices. In the unsliced comparison the residual cofactor bound is $0.007384023917927689$.
\end{lemma}
\begin{proof}
Use the pair weights $v_{ij}$ and lower-band kernel $K(c)$ of
Section~\ref{app:hereditary:marked-five-prices}. Define $c_*:=0.41361$,
$Y_*:=0.275875$ and $\kappa:=0.000093307088324062$. Define
\[
 H(G):=0,\quad H(0.39999):=0,\qquad H(c):=M_5(c)K(c)\quad(0.4<c<c_*),
 \]\[H(c_*)=\min\{M_5(c_*),\kappa\}K(c_*).
\]
All the indicated cutoffs pass the inner-square width test at $0.252526$.
For inner radius $x$ take the corresponding $P$ and the eight rows of
Section~\ref{her:finite-geometry} for $G$ and
$0.39999,\allowbreak 0.4015,\allowbreak 0.404,\allowbreak 0.406,\allowbreak 0.408,\allowbreak 0.410,\allowbreak 0.412$.
For a deletion ceiling $v_i$ charge the entire unweighted exterior
square on $(P,Y_*)$ by the projected-mass inequality of
Section~\ref{app:hereditary:marked-five-prices}; denote the bound by $T$.
On each row with endpoints $y_0,y_1,y_2$ the entire region through
$y_0$ is accepted. Apply the same unweighted comparison above $y_0$
with the weak and strong predicates through $y_1$ and $y_2$,
respectively. Denote its bound on the complementary mass by $r_c$.
Explicitly, partition $(y_0,Y_*)$ at $y_1,y_2$. On each strip keep
the least of the failed-mask mass ceilings whose test covers that strip,
using the unmarked mass if there are none. Take the least of the bound
on the entire suffix, the projected charge on the maximum failed mass
per coarse band, and the sum of the separate strip charges. All three
use the physical deletion ceiling $v_i$ and exterior kernel one.
In the two-measure comparison of
Section~\ref{app:hereditary:price-assembly}, take the total dual and
physical ceilings $H(c_*)$ and $T$ and use each restriction
$(H(c),r_c)$, including the prime row $(0,r_G)$. The sum of the upper
square roots of the pooled products is $a_{x,i}$ in the annular bound.
This gives all $9\cdot5$ entries before forming the eight inner
prefix constraints.

For the residual coefficient $k$ also needed in the unsliced comparison,
repeat the intercept calculation for $K_0$ of
Section~\ref{app:hereditary:marked-five-prices} at $c=c_*$ instead of
$c=0.4015$, retaining its cap $0.17268$, upper radius $0.2758746934$
and its directed $10^{-15}$ grid. The resulting sum is at most
$0.584347986844935$. Thus the cofactor-square product gives
\[
 k=10^{-18}\lceil10^{18}\sqrt{0.584347986844935\,\kappa}\rceil
 =0.007384023917927689.
\]
\end{proof}

\subsection{The sixteen excluded-root tests}

For each excluded-root test we combine the contributions of the minorant and the surviving prime products.

\begin{lemma}[The sixteen excluded-root tests]
The sixteen excluded-root tests have the indicated exterior bounds, with the sharp minorant, the surviving five-prime term and the full frame charged on their respective disjoint intervals.
\end{lemma}
\begin{proof}
Here $X$ runs over the sixteen excluded-root radii of
Section~\ref{app:fixed-hereditary-score}. Use the exterior coarse bands
$[a,b)$ from Section~\ref{app:hereditary:physical} for which
$a\Delta\ge302082789273/1280000000000$ and $(b+36)\Delta\le X$.
All masses in this calculation refer to the erased frozen profile.
For one band let $g$ be the largest fragment cap of an intersecting
base or enlarged inner shell. Compute a lower mass $h^-$ and upper
mass $h^+$ of the frozen outer stratum with largest fragment
$>g$. Specifically, for $g=141724,\allowbreak 179967$ split at the next outer cap
and all succeeding outer caps. In each consecutive cap difference
use the frozen outer fiber at the upper cap on both sides of the
difference. Sum the positive parts of the lower differences to get
a lower bound; sum the upper differences for the upper bound. At the
first cap difference it suffices to take the positive part after
adding the later lower differences. The other relevant inner cap,
$246256$, leaves zero. For a bandwise lower bound on the weakly
admitted mass subtract the full largest outer stratum, and the sum
of the upper failed-weak-predicate masses within each intermediate
outer stratum, from $h^-$. Take the positive part and sum over the
selected bands. Call the result $n$. The failure bound for a weak
predicate with threshold $m$ and allowed tail $w$ follows by
exponential Markov on the small marks: the sum below $m$ is at most
$\min(b+36,\lceil X/\Delta\rceil)-\lfloor X/\Delta-w\rfloor$ on a failure.
For a nominal cutoff $q\ge m$ use the uniform majorant of Section~\ref{app:fixed-hereditary-projection} for the exponential tilt with parameter $B$ at $m$; multiply its band mass by $\exp(Bu/m)$, rounding the exponent upwards to hundredths. Take the least upper bound over $(q,B)=(4400,\allowbreak 5),\allowbreak (11000,\allowbreak 5),\allowbreak (26000,\allowbreak 6)$ available at that cap, and the whole stratum. Sum over the failed thresholds and clip to the whole stratum. Bands with $u\le0$ contribute zero to that failure.
On the same selected bands use the three cap intervals
\[\begin{gathered}
(g,c,c',m)=(141724,141724,177528,85000),\\
(141724,177528,186253,82600),\quad (179967,179967,186253,82600).
\end{gathered}\]
Retain the rows matching the actual $g$. For each set let $U$ be the
upper native mass on maximum fragment $(c,c']$, using the frozen
fiber at $c'$. Let $D$ be a lower bound for the same mass weighted
by $2^{-N_m}$ where $N_m$ counts fragments greater than $m$. The
cap differences for $D$ are specified in the rank half-moment tests
above. Every root in the difference has $N_m\ge1$, and the rank
condition gives $N_m\ge2$. The two appropriate mass ceilings are
$U$ and $\min(U,\allowbreak 2U-4D)$, since
$\mathbf1_{N_m\ge2}\le2-4\,\allowbreak 2^{-N_m}$ for $N_m\ge1$. Sum each
ceiling over matching rows and clip to $h^+$. Denote the resulting
two band masses by $u,r$ respectively, and define $H:=\sum r$.

For an interval $(l,t)$ of full-root radii split the integer interval
$[\lfloor l/\Delta\rfloor,\lceil t/\Delta\rceil]$ by the 97 points
$a_0+\lfloor j(a_{96}-a_0)/96\rfloor$, $0\le j\le96$.
At a selected retained band $[a,b)$ with $y=b+36$, define
\[
 L_{l,t}(a,b):=\sum_{j:\,a_{j+1}\ge a}
 [\frac{38S(a_{j+1}-a_j)}
 {N-\min(a_{j+1},\max(a_j,y))+38[a_j-y]_+}]_{15},
 \qquad N:=393216,\quad S:=N\Delta/\rho_* .
\]
Here $[z]_{15}=10^{-15}\lceil10^{15}z\rceil$. This is the positive
erasure-adjoint kernel on one full-root interval. Define
\[
 A:=\sum h^+L_{.24747,.26414},\qquad
 B:=\sum uL_{.26413,N\Delta},\qquad C:=\sum rL_{.26413,N\Delta}.
\]
Let $g_1,g_0,g_r$ be the three mass ceilings for the first full-root
group, the second group with the rank class omitted, and that rank
class alone. Sum the appropriate disjoint ceilings of
Lemma~\ref{lem:frozen-profile-outer-loss} separately for these groups.
Write $R_+(z),R_-(z)$ for square roots rounded up and down to
multiples of $10^{-18}$, respectively. For deletion ceiling $v=v_i$ define
\[\begin{gathered}
p:=R_+(\min(g_1,v)A)+R_+(\min(g_0,v)B),\\
q:=R_+(\min(g_r,v)C),\quad
 t:=[1-p/(n-H)]_+,\quad s:=\min(t,[1-q/H]_+).
\end{gathered}\]
Use a test multiplier $t$ off the rank witness and $s$ on it. In
the inequality $\|u\|^2\ge 2\langle u,f\rangle-\|f\|^2$, the first
two deletion classes cost at most $tp$ by Cauchy--Schwarz, and the
rank class costs at most $sq$. Since $0\le s\le t\le1$, the coefficient
$2s-s^2$ of the matched mass is at most $2t-t^2$. The lower bound
$n$ and upper bound $H$ can therefore be inserted in
\[
 S^{\rm h}_{ij}=R_-([(2t-t^2)(n-H)+(2s-s^2)H
                   -2(tp+sq)]_+)^2 .
\]
The three corresponding group ceilings, in units of $10^{-30}$, are
\[
469883255889625809274395,\quad 1427287565517360740209329,\quad 14341250845281609643290234 .\]
The following entries are in units of $10^{-18}$ for $n,H$ and $10^{-25}$ for $A,B,C$. The upper roundings in the last three columns suffice for the displayed signals.
\[
\begin{array}{rrrr}
j & n & H & A \\ \hline
1 & 557573082669000 & 77392746931000 & 8326028242924792777013 \\
2 & 584240223449000 & 79816341365000 & 8808379232910340898592 \\
3 & 610786737638000 & 82221221041000 & 9299702790296480507596 \\
4 & 637222688667000 & 84608082651000 & 9800748659050506593883 \\
5 & 663558280959000 & 86977448767000 & 10312344844282265395136 \\
6 & 689803671028000 & 89329844421000 & 10835408285080279877249 \\
7 & 715968797454000 & 91665819943000 & 11370957193926815747241 \\
8 & 742063191607000 & 93985956441000 & 11920126365913647056075 \\
9 & 768095768766000 & 96290867137000 & 12484186526203741942310 \\
10 & 794074600777000 & 98581196485000 & 13064568937670432973658 \\
11 & 820006640521000 & 100857625075000 & 13662898131039609868606 \\
12 & 845897404803000 & 103120895085000 & 14281035898577561297189 \\
13 & 871750614247000 & 105371769941000 & 14921141761885046840170 \\
14 & 897567805358000 & 107611046539000 & 15585758008994708365046 \\
15 & 923347837226000 & 109839570215000 & 16277935540052962606490 \\
16 & 949086318427000 & 112058243497000 & 17001425850972120156175 \\
\end{array}
\]
\[
\begin{array}{rrr}
j & B & C \\ \hline
1 & 2389305771477324315796 & 334664230142095382466 \\
2 & 2516115294756914261694 & 346451631033950058821 \\
3 & 2643238732798946574336 & 358232813390568685445 \\
4 & 2770731183517355075034 & 370011145649871053460 \\
5 & 2898649288010132308483 & 381789205536344623371 \\
6 & 3027050720442545645908 & 393569640939587078167 \\
7 & 3155993407083884847557 & 405355287282056089872 \\
8 & 3285534593615695873649 & 417149201075071426162 \\
9 & 3415729750689195882477 & 428954673529472498479 \\
10 & 3546631288976879271083 & 440775233246727193842 \\
11 & 3678287059439753216799 & 452614679113785878439 \\
12 & 3810738609524586329738 & 464477222183858704650 \\
13 & 3944019047511737118197 & 476367285587051632824 \\
14 & 4078150576273524671695 & 488289576395964008497 \\
15 & 4213141556842908268645 & 500249175111436148390 \\
16 & 4348982980163683502033 & 512251595117700103316 \\
\end{array}
\]
For the exterior price define $Q_v(l,h;K)$ on the full frozen outer
mass between physical radii $l,h$ by the positive exterior-square
bound of Section~\ref{app:hereditary:marked-five-prices}, without
further radial cuts. Use kernel $K(r)$ at each band's upper physical
edge $r$, including both edge bands; the native mass may be bounded
by its entire band mass. Take the smaller of the adjoint and frame
cross terms. Write $K_*(r)$ for the intercept sum of the preceding
nine-radius comparison, using cutoff $c_*=.41361$ and replacing the
fixed exterior radius there by $r$ rounded up to $10^{-15}$. Write
$K_c^{\rm ord}$ for the same intercept sum using cutoff $c$, retaining
its cap $.17268$ and exterior radius $.2758746934$. Define
\begin{equation}
 c:=.4165,\qquad m:=\min(M_5(c),\kappa(\frac{c-.4}{.41361-.4})^4
             (\frac{1-2(.41361)}{1-2c})^5),\label{eq:forward_cutoff_mass}
\end{equation}
\[
 h_5=[mK_c^{\rm ord}]_9=35339/200000000 .
\]
The second bound for $m$ in Eq.~\eqref{eq:forward_cutoff_mass} follows by dilation about the regular
five-prime tuple, bounding each old-to-new density ratio by
$(1-2(.41361))/(1-2c)$. For the tabulated geometrical endpoints
$p,s,e$, truncated to the outer support $Y=N\Delta$, the price is
\[
 C^{\rm h}_{ij}=\max\{10^{-16},\ R_+(\kappa Q_v(p,s;K_*))+
 R_+(h_5Q_v(s,e;1))+R_+((.50001+X)Q_v(e,Y;(.49999-r)^{-1}))\}.
\]
A zero-width interval contributes zero. The three summands use the
sharp minorant, the surviving five-prime term and the full outer frame
on their respective disjoint intervals.

All five deletion cases use the same band masses. The following calculation
reduces their $80$ price bounds to $24$ masses and $34$ kernel values.
Number the bands by $t=0,\ldots,23$ and define
$a_t:=387072+256t$, $b_t:=\min(a_t+256,393178)$. The entries below are
upper bounds for $10^{15}$ times the native frozen mass on $[a_t,b_t)$.
To compute one such bound, take the cumulative frozen squares on the five
caps $141720,177528,186253,196608,246256$. On cap $c_k$ use the sum of
the erased fibers for caps $c_k,\ldots,c_5$. Evaluate that same sum also
at $c_{k-1}$ for the subtracted square, with zero subtracted for $k=1$.
Use the upper endpoint on $c_k$ and the lower on $c_{k-1}$, rounding
outward on the $10^{-15}$ grid. Multiply the latter lower endpoint
by $1-10^{-12}$ and round down once more. Add the five differences.
Each difference covers a disjoint largest-fragment stratum.
{\small\setlength{\tabcolsep}{4pt}
\begin{longtable}{@{}rrrr@{}}
\toprule $t$ & $10^{15}m_t$ & $t$ & $10^{15}m_t$ \\ \midrule\endfirsthead
\toprule $t$ & $10^{15}m_t$ & $t$ & $10^{15}m_t$ \\ \midrule\endhead
\bottomrule\endfoot
0 & 135806672675 & 12 & 53197973362 \\
1 & 128769646013 & 13 & 46719918029 \\
2 & 121744551190 & 14 & 40381194380 \\
3 & 114734116708 & 15 & 34214873188 \\
4 & 107741683897 & 16 & 28262899114 \\
5 & 100771365704 & 17 & 22579011046 \\
6 & 93828191401 & 18 & 17232875447 \\
7 & 86918309182 & 19 & 12316056524 \\
8 & 80049215692 & 20 & 7950849590 \\
9 & 73230071728 & 21 & 4303713059 \\
10 & 66472092949 & 22 & 1606403325 \\
11 & 59789060067 & 23 & 189437808 \\
\end{longtable}}
For each of the three physical intervals $(L,H)=(p,s),(s,e),(e,Y)$
retain exactly those $t$ for which
\[
 l_t=\max(L,a_t\Delta)<r_t=\min(H,(b_t+36)\Delta,Y),\qquad
 d_t=\min((b_t-a_t)\Delta,H-L).
\]
Use its full upper mass $m_t$ from the preceding table, including at
both edges. On $(p,s)$ use $k_t=K_*(r_t)$ and on $(s,e)$ use $k_t=1$.
On $(e,Y)$ take the reciprocal of $.49999-r_t$ and round up to the
$10^{-18}$ grid to obtain $k_t$. To index the $K_*$ values, form all
distinct right endpoints $r_t$ in the first interval of the sixteen
rows and sort increasingly. The following integers in that order
give $10^{15}K_*(r_t)$. In the intercept sum round $r_t$ up to the
$10^{-15}$ grid before forming each denominator, then round each
positive quotient up on the same grid before adding.
{\small\setlength{\tabcolsep}{4pt}
\begin{longtable}{@{}rrrr@{}}
\toprule Index & $10^{15}K_*$ & Index & $10^{15}K_*$ \\ \midrule\endfirsthead
\toprule Index & $10^{15}K_*$ & Index & $10^{15}K_*$ \\ \midrule\endhead
\bottomrule\endfoot
1 & 492591792597836 & 18 & 549080806660930 \\
2 & 495985767475431 & 19 & 549876400426410 \\
3 & 499427866690837 & 20 & 553323471155350 \\
4 & 502919143485308 & 21 & 554188929473386 \\
5 & 506460682706335 & 22 & 557634021133386 \\
6 & 510053602025100 & 23 & 558838676093025 \\
7 & 513699053212161 & 24 & 562014143261029 \\
8 & 517398223473852 & 25 & 562902564114941 \\
9 & 521152336853175 & 26 & 566465581978004 \\
10 & 524962655698938 & 27 & 568106390144799 \\
11 & 528830482207190 & 28 & 570990142050235 \\
12 & 532757160038954 & 29 & 571902618205657 \\
13 & 536744076018615 & 30 & 575589691262247 \\
14 & 540792661918917 & 31 & 577695879288441 \\
15 & 541204338944095 & 32 & 580266163257062 \\
16 & 544904396335866 & 33 & 581203862802794 \\
17 & 545724771692918 & 34 & 584310612929438 \\
\end{longtable}}
For a nonempty interval define $k_{\max}:=\max_t k_t$ and compute
\begin{equation}
\begin{aligned}[b]
 N_0&=\sum_t k_tm_t,\qquad
 A_0=\rho_*^{-1}(\sum_t (Y-l_t)k_t^2m_t+
                  37(\sum_t k_tR_+(d_tm_t))^2),\\
 B_0&=\rho_*^{-1}\min\{
 (Y-L+37(H-L))k_{\max},\;
 \max_t (Y-l_t)k_t+37\sum_t d_tk_t\},\\
 Q_v&=N_0+2\min\{R_+(vA_0), R_+(vB_0N_0)\}+vB_0 . \end{aligned}\label{eq:exterior_kernel_frame}
\end{equation}
Define $Q_v:=0$ for an empty interval. Here $A_0$ bounds the squared
adjoint norm. For $B_0$, the first bound in Eq.~\eqref{eq:exterior_kernel_frame} uses the full interval width
and the maximum kernel. The second uses the band widths before summing
the off-diagonal terms. Both follow from the exterior-square estimate
used above. Use $v=n_iV/16$, where $(n_1,\ldots,n_5)=(8,12,14,15,16)$ and
$\kappa=46653544162031/(5\cdot10^{17})$.
For example, at $(i,j)=(5,16)$ the three upward-rounded summands of
$10^{18}C^{\rm h}_{ij}$ are $267544960468488$, $164652397790158$,
and $17633420877472029$. Their sum is $18065618235730675$.

\end{proof}

\subsection{Directed endpoints for the five deletion intervals}
\label{app:fixed-hereditary-score}

The final comparison uses lower endpoints for the prime contributions and an upper endpoint for the ordinary square on each interval.

\begin{lemma}[Directed endpoints for the five deletion intervals]
\label{lem:her_five_endpoints}
For $U_h=PF+(93/100)G_h$, let $p_{0,i}$ be the unsplit lower prime contribution, $A_i$ its annular recovery, and $J_i,H_i$ the lower contributions from the inner and excluded-root tests. On each deletion interval use the two credits of Lemma~\ref{lem:her_nested_credit_endpoints}. The table in the proof gives lower endpoints for the other two contributions and an upper endpoint $D_i$ for the normalized ordinary square.
\end{lemma}
\begin{proof}
Use the normalization $I(F)=1$ and define $b:=93/100$. The five cases below use the same weight $U_h=PF+bG_h$. They correspond to successive upper endpoints $v_i/V=1/2,\allowbreak 3/4,\allowbreak 7/8,\allowbreak 15/16,\allowbreak 1$, where $v_0:=0$ and $V=0.000016238421666689$. The estimates for the projected numerator use $v_i$, while the ordinary contribution $1-v$ uses the upper bound $1-v_{i-1}$.

Lemma~\ref{lem:her_nested_credit_endpoints} supplies the five inner credits $J_i$ and excluded-root credits $H_i$ in units of $10^{-18}$ and $10^{-15}$, respectively.

For the first column of bounds, evaluate $p_{0,i}$ in Lemma~\ref{lem:her_base_square} at $v_i$ using the directed component bounds in Lemma~\ref{lem:her_signed_annulus}, and round down in units of $10^{-19}$. For the second column use the lower endpoint for $X_iT_i$ and the upper endpoint for $K_i$ from Lemma~\ref{lem:her_signed_annulus}. Thus the entry is $\lfloor10^{19}2\rho_*(X_iT_i-K_i)\rfloor$ evaluated at those endpoints. The last column is an upper bound in units of $10^{-15}$.

\begin{center}
{\footnotesize\setlength{\tabcolsep}{2.5pt}
\begin{tabular}{r|rrr}
$i$ & $10^{19}p_{0,i}$ & $10^{19}A_i$ & $10^{15}D_i$ \\ \hline
1 & 9116365875675627517 & 475468015625130 & 917428246400466 \\
2 & 9116261647766760386 & 484332552375600 & 917420127189632 \\
3 & 9116216978114910111 & 488212186836352 & 917416067584216 \\
4 & 9116195964633083831 & 490049707204028 & 917414037781507 \\
5 & 9116176681711723122 & 491828053485566 & 917413022880153 \\
\end{tabular}}
\end{center}

For the ordinary square, the $g,f_g$ entries of Lemma~\ref{lem:her_signed_annulus} give $s(gf_g)=0.000003242486827203$ with the upward rounding of Lemma~\ref{lem:her_base_square}. Its correction to $1-v$, evaluated at the upper endpoints $c_o,d_o$, is $2b(c_o+s(gf_g))+b^2d_o=-0.082571753599534899702\le-0.082571753599534899$. Thus $D_i$ is obtained by adding this number to $1-v_{i-1}$ and rounding up to a multiple of $10^{-15}$. The numerator bound sums $p_{0,i},A_i,J_i,H_i$ in the same case. For example, in case $5$ the four displayed endpoints give
\[
\begin{aligned}
 p_{0,5}+A_5+J_5+H_5 &\ge 0.9116176681711723122 + 0.0000491828053485566\\
   &\qquad {}+0.005579490001289266+0.000166736357104\\
   &= 0.9174130773349141348 .
\end{aligned}
\]
The same addition in the other four cases gives the stated lower endpoints, each paired with its own upper bound for the ordinary square.
\end{proof}

\subsection{Nested inner credits and excluded-root credits}
The two nested lists supply the inner and excluded-root credit endpoints for those five comparisons.

\begin{lemma}[Credits from the two lists of nested tests]
\label{lem:her_nested_credit_endpoints}
Use the weight $U_h:=PF+(93/100)G_h$ with $I(F)=1$. For the five successive deletion intervals with upper endpoints $V/2$, $3V/4$, $7V/8$, $15V/16$ and $V$, where $V:=0.000016238421666689$, the $26$ inner tests and the $16$ excluded-root tests give the following lower endpoints for the credits $J_i$ and $H_i$, respectively.
\begin{center}
{\footnotesize\setlength{\tabcolsep}{2.5pt}
\begin{tabular}{r|rr}
$i$ & $10^{18}J_i$ & $10^{15}H_i$ \\ \hline
1 & 5579662513408078 & 170031348708 \\
2 & 5579569883098013 & 167852489662 \\
3 & 5579528713631295 & 166942785178 \\
4 & 5579509081710748 & 166814953369 \\
5 & 5579490001289266 & 166736357104 \\
\end{tabular}}
\end{center}
\end{lemma}
\begin{proof}
Write $b:=93/100$ and measure all integrals in units of $I(F)$.
For one increasing list of inner radii let $S_j$ be its lower squared-signal endpoint and let $C_{ij}$ be its upper exterior-norm endpoint in case $i$. Write
\[
 s_j=\max_{k\leq j}S_k,\qquad c_j=\min_{k\geq j}C_{ik}^2 .
\]
For the excluded-root list the signals also depend on $i$. The same formulas apply separately to each case. Starting at $(0,\allowbreak 0)$, form the upper concave hull of the points $(c_j,s_j)$ in increasing order of $j$. For equal abscissae retain the last point. For a segment ending at index $k$ with slope $d$, assign
\[
 w_j=10^{-4}[\lfloor 10^4\sqrt{d}\rfloor-10^4]_+
\]
to every index after the previous endpoint through $k$. Thus $w_j$ is nonnegative and decreases along the list. With $w_{n+1}=0$, write $t_j=w_j/(1+w_j)$ and define
\[
 \mathcal J:=\rho_*\sum_{j=1}^n
 ((t_j-t_{j+1})s_j-(w_j-w_{j+1})c_j),
 \qquad \rho_*:=2624989/10^7 .
\]
Lemma~\ref{lem:trial_mixed_layers} gives this lower credit by summing the disjoint layers. All comparisons for the hull use cross multiplication. For $d=A/B$, take the largest integer $k$ with $Bk^2\le 10^8A$.

For the $26$ inner tests use the physical mesh $\Delta=1379373467/1966080000000000$. The three moments of Lemma~\ref{lem:her_inner_signal} already sum over
the detected coordinates. Indeed, expanding
$\sum_i\|(PF)_{i,X_j}+b(G_h)_{i,X_j}\|^2/I(F)$ gives the three
coefficients $1,2b,b^2$. Lemma~\ref{lem:two_prime_credits} uses $C_{ij}^2$ as an upper bound
for the sum of the squared exterior norms over the same coordinates.
The factor $\rho_*$ in $\mathcal J$ converts the resulting credit
to prime units once. Thus the lower bound for the signal is
\[ S_j=[S_{F,j}+2b S_{FG,j}+b^2 S_{G,j}]_+ . \] The following are lower endpoints for that signal, rounded to units of $10^{-22}$.
Each row of the two blocks gives one radius and its signal.

\begin{center}
{\footnotesize\setlength{\tabcolsep}{2.5pt}
\begin{tabular}{r|rrrrr}
$j$ & $X_j$ & $10^{22}S_j$ & $j$ & $X_j$ & $10^{22}S_j$ \\ \hline
1 & $0.253$ & 34314957583086255518 & 14 & $0.256$ & 218838490419101134366 \\
2 & $360868\Delta$ & 46758855722519541979 & 15 & $365220\Delta$ & 231191527948056106679 \\
3 & $0.2534$ & 61660976939038899554 & 16 & $365604\Delta$ & 245143613748169514521 \\
4 & $361508\Delta$ & 76835849092478392347 & 17 & $365988\Delta$ & 258745291014133327240 \\
5 & $0.2539$ & 94494133138785409240 & 18 & $0.257$ & 269978334029792982019 \\
6 & $362148\Delta$ & 105875146477500601042 & 19 & $366628\Delta$ & 280599766695726445137 \\
7 & $0.2542$ & 113697412691642314732 & 20 & $367012\Delta$ & 293242740592629564139 \\
8 & $362788\Delta$ & 134110227381869198830 & 21 & $367396\Delta$ & 305517136217940721223 \\
9 & $363044\Delta$ & 145005781421903357637 & 22 & $0.258$ & 316173198549961182018 \\
10 & $0.255$ & 162462402567186658975 & 23 & $368036\Delta$ & 325169419446227360960 \\
11 & $363812\Delta$ & 176723309441663592284 & 24 & $368420\Delta$ & 336500901124359843086 \\
12 & $364196\Delta$ & 192124441641811108862 & 25 & $368804\Delta$ & 347499581552344086585 \\
13 & $364580\Delta$ & 207133288899731438234 & 26 & $0.259$ & 357522842796119362730 \\
\end{tabular}}
\end{center}

For each $X_j$ the five columns below give $10^{15}C_{ij}$. The $20$ restrictions at that radius bound the price on the upper exterior region. The remaining lower band contributes its own case-dependent price; the sum is rounded upwards. In the table the first subscript denotes the deletion case.

\begin{center}
{\footnotesize\setlength{\tabcolsep}{2.5pt}
\begin{tabular}{r|rrrrr}
$j$ & $10^{15}C_{1j}$ & $10^{15}C_{2j}$ & $10^{15}C_{3j}$ & $10^{15}C_{4j}$ & $10^{15}C_{5j}$ \\ \hline
1 & 1562734815184 & 1563456344594 & 1563778212581 & 1563931927579 & 1564081460751 \\
2 & 2354451131138 & 2355206813240 & 2355543111622 & 2355703558491 & 2355859545935 \\
3 & 3269733072829 & 3270589407419 & 3270970558778 & 3271152422761 & 3271329244578 \\
4 & 4197020101298 & 4197913200030 & 4198310760722 & 4198500468440 & 4198684926513 \\
5 & 5288537166198 & 5289431932354 & 5289829811361 & 5290019584323 & 5290204053782 \\
6 & 6030453000076 & 6031330483882 & 6031720661216 & 6031906757831 & 6032087652061 \\
7 & 6626357163120 & 6627220039593 & 6627603729764 & 6627786734287 & 6627964624166 \\
8 & 8081686565308 & 8082531904519 & 8082907647740 & 8083086831639 & 8083260989550 \\
9 & 8911992289159 & 8912827321284 & 8913198425898 & 8913375386156 & 8913547375872 \\
10 & 10236941275832 & 10237781416511 & 10238154485532 & 10238332319295 & 10238505119795 \\
11 & 11417369816023 & 11418175878511 & 11418533970251 & 11418704697341 & 11418870612219 \\
12 & 12930786650427 & 12931584632819 & 12931939039361 & 12932107989857 & 12932272166427 \\
13 & 14650098078235 & 14650875649172 & 14651221012091 & 14651385656131 & 14651545650896 \\
\end{tabular}}
\end{center}

\begin{center}
{\footnotesize\setlength{\tabcolsep}{2.5pt}
\begin{tabular}{r|rrrrr}
$j$ & $10^{15}C_{1j}$ & $10^{15}C_{2j}$ & $10^{15}C_{3j}$ & $10^{15}C_{4j}$ & $10^{15}C_{5j}$ \\ \hline
14 & 16229048477318 & 16229816100504 & 16230157014801 & 16230319531931 & 16230477456186 \\
15 & 18233955347981 & 18234722167647 & 18235062607116 & 18235224873509 & 18235382539382 \\
16 & 21703430906965 & 21704174997690 & 21704505422042 & 21704662930791 & 21704815983633 \\
17 & 25582726540440 & 25583465916517 & 25583794170345 & 25583950628581 & 25584102651063 \\
18 & 28994239438936 & 28994957847625 & 28995276865580 & 28995428936931 & 28995576706206 \\
19 & 32608249554612 & 32608963385759 & 32609280332865 & 32609431409238 & 32609578206967 \\
20 & 37565190092667 & 37565902230273 & 37566218332691 & 37566368987242 & 37566515363494 \\
21 & 42678615196799 & 42679304984345 & 42679611265752 & 42679757260478 & 42679899121930 \\
22 & 48167511061564 & 48168194533039 & 48168497982926 & 48168642622412 & 48168783163656 \\
23 & 53085226356608 & 53085909304282 & 53086212460815 & 53086356947886 & 53086497333423 \\
24 & 59557292786313 & 59557958584173 & 59558254186342 & 59558395085176 & 59558531991784 \\
25 & 65964053135424 & 65964711860452 & 65965004290275 & 65965143670398 & 65965279097344 \\
26 & 71907181687950 & 71907814890884 & 71908096074880 & 71908230112758 & 71908360359878 \\
\end{tabular}}
\end{center}

For the excluded-root tests define $X_j:=(347940+256(j-1))\Delta$, $1\le j\le16$. The exterior endpoints for the genuine prime, the sharp minorant and the third source, respectively, are the following integers divided by $10^6$, truncated at $Y=0.2758746934$. The squared signal uses the frozen erasure on the excluded roots. Its hereditary correction vanishes there by the retained-fragment cap.

\begin{center}
{\footnotesize\setlength{\tabcolsep}{2.5pt}
\begin{tabular}{r|rrrrrrr}
$j$ & $p_j$ & $s_j^{\prime}$ & $e_j$ & $j$ & $p_j$ & $s_j^{\prime}$ & $e_j$ \\ \hline
1 & 274334 & 275875 & 275875 & 9 & 272872 & 275397 & 275875 \\
2 & 274122 & 275875 & 275875 & 10 & 272717 & 275247 & 275767 \\
3 & 273975 & 275875 & 275875 & 11 & 272497 & 275038 & 275588 \\
4 & 273747 & 275875 & 275875 & 12 & 272372 & 274872 & 275372 \\
5 & 273622 & 275875 & 275875 & 13 & 272179 & 274679 & 275247 \\
6 & 273436 & 275875 & 275875 & 14 & 271997 & 274497 & 275049 \\
7 & 273247 & 275756 & 275875 & 15 & 271819 & 274319 & 274872 \\
8 & 273077 & 275622 & 275875 & 16 & 271622 & 274122 & 274690 \\
\end{tabular}}
\end{center}

Write $S_{ij}^{\mathrm h}$ and $C_{ij}^{\mathrm h}$ for the signal floor and price ceiling on these roots. The next two tables use units of $10^{-22}$ and $10^{-18}$ respectively.

\begin{center}
{\scriptsize\setlength{\tabcolsep}{2.5pt}
\begin{tabular}{r|rrrrr}
$j$ & $10^{22}S^{\mathrm h}_{1j}$ & $10^{22}S^{\mathrm h}_{2j}$ & $10^{22}S^{\mathrm h}_{3j}$ & $10^{22}S^{\mathrm h}_{4j}$ & $10^{22}S^{\mathrm h}_{5j}$ \\ \hline
1 & 4546699295577034671 & 4490160262823441833 & 4466585922798548764 & 4465128656039360511 & 4465128656039360511 \\
2 & 4786924006884474305 & 4729157904652023217 & 4705052000104016281 & 4703561451102015905 & 4703561451102015905 \\
3 & 5026372955105487275 & 4967402072637309320 & 4942774323043440078 & 4941251101657306670 & 4941251101657306670 \\
4 & 5265096254741847818 & 5204941502414059313 & 5179801030044018912 & 5178245708742476654 & 5178245708742476654 \\
5 & 5503149230229566566 & 5441830319087160040 & 5416185726637403992 & 5414598845357240609 & 5414598845357240609 \\
6 & 5740589440865659265 & 5678124962304599851 & 5651984367322462915 & 5650366435621937730 & 5650366435621937730 \\
7 & 5977474357483555989 & 5913881843479280702 & 5887252904393236490 & 5885604403080665548 & 5885604403080665548 \\
8 & 6213858944605913549 & 6149154918395241486 & 6122044856435820112 & 6120366238941370618 & 6120366238941370618 \\
9 & 6449793083352681041 & 6383993103495251957 & 6356408721769524853 & 6354700415339228529 & 6354700415339228529 \\
10 & 6685318816493600388 & 6618437516082775011 & 6590385216564947008 & 6588647623324628242 & 6588647623324628242 \\
11 & 6920467054499605872 & 6852518173400995010 & 6824003970918634133 & 6822237468750008929 & 6822237468750008929 \\
12 & 7155253735028411680 & 7086250136231707548 & 7057279665588739885 & 7055484608576233109 & 7055484608576233109 \\
13 & 7389675541620293665 & 7319629242919340658 & 7290207772660443691 & 7288384491953807144 & 7288384491953807144 \\
14 & 7623704975688284753 & 7552627172211133205 & 7522759614435218027 & 7520908418865094240 & 7520908418865094240 \\
15 & 7857283914265678525 & 7785184991167033825 & 7754875907092341704 & 7752997083520031644 & 7752997083520031644 \\
16 & 8090315622415153128 & 8017205161076162337 & 7986458763804397558 & 7984552577296557184 & 7984552577296557184 \\
\end{tabular}}
\end{center}

\begin{center}
{\scriptsize\setlength{\tabcolsep}{2.5pt}
\begin{tabular}{r|rrrrr}
$j$ & $10^{18}C^{\mathrm h}_{1j}$ & $10^{18}C^{\mathrm h}_{2j}$ & $10^{18}C^{\mathrm h}_{3j}$ & $10^{18}C^{\mathrm h}_{4j}$ & $10^{18}C^{\mathrm h}_{5j}$ \\ \hline
1 & 90776700020136 & 92817965736873 & 93711967665341 & 94135521788693 & 94545510848951 \\
2 & 102960580021080 & 105107971923606 & 106048289008787 & 106493753972802 & 106924933377635 \\
3 & 115261625089049 & 117509253932620 & 118493302863663 & 118959453674995 & 119410636931297 \\
4 & 127653292828721 & 129996924144683 & 131022865791300 & 131508834059866 & 131979182291890 \\
5 & 140107826724627 & 142542693098544 & 143608433252744 & 144113225351835 & 144601775836370 \\
6 & 152609031018928 & 155131717834891 & 156235773686715 & 156758689562614 & 157264766105780 \\
7 & 175885291749793 & 179605967683629 & 181232952855078 & 182003263052157 & 182748597748700 \\
8 & 202630183635009 & 206921849840217 & 208797580041663 & 209685467638964 & 210544451322726 \\
9 & 231958701674093 & 236806044796991 & 238926470842144 & 239930534600694 & 240902113870884 \\
10 & 1704616225765444 & 1855535046690251 & 1921431954540877 & 1952611375898717 & 1982767798446336 \\
11 & 3783789243667917 & 4025369332114681 & 4130913074169775 & 4180863128112487 & 4229181015154499 \\
12 & 6125256244550881 & 6429069555886357 & 6562232572901731 & 6625338161160981 & 6686431276815147 \\
13 & 8667474108546009 & 9010572058259170 & 9160733441604139 & 9231852811616162 & 9300680054269696 \\
14 & 11401850035930407 & 11787376843463188 & 11956214908273103 & 12036202094463008 & 12113624732709799 \\
15 & 14261709651911613 & 14683586375066157 & 14868327162539565 & 14955845746550390 & 15040557029292070 \\
16 & 17224413754177263 & 17680083309944580 & 17879609320287526 & 17974130236276170 & 18065618235730675 \\
\end{tabular}}
\end{center}
Applying the hull formula separately to the two lists and rounding the lower credits down to the indicated units gives the table in the statement.
\end{proof}

%% file: 99_llm_disclaimer.tex
\section*{Acknowledgments and AI Disclosure}
The authors began working on this problem with AI assistance on July 20, 2026. The paper was completed on December 1, 2026. The AI tools used in this paper were Codex 5.6/6.0 Sol/Astra, Claude Code Fable 5/5.1/5.2, and Gemini 3.1 Pro. Over those four months, the authors used AI tools to understand all of the papers in the literature. The major ideas came from the authors. The authors determined on their own what should be proved and guided AI to perform calculations and prove lemmas. The authors also used AI tools to improve the presentation of the paper, including its language and grammar. The authors also used AI tools to assist with formal verification in Lean. All proofs have been carefully rewritten by humans. All of the proofs have been verified by humans and different AI models. The authors take full responsibility for correctness of the entire paper.